\documentclass{article}
\makeatletter
\renewcommand\paragraph{\@startsection{paragraph}{4}{\z@}%
                                    {1ex \@plus1ex \@minus.2ex}%
                                    {-1em}%
                                    {\normalfont\normalsize\bfseries}}
\makeatother

{\begin{list}               
    {$\bullet$ \hfill}{
        \setlength{\leftmargin}{\parindent}
        \setlength{\parsep}{0.04\baselineskip}
        \setlength{\itemsep}{0.5\parsep}
        \setlength{\labelwidth}{\leftmargin}
        \setlength{\labelsep}{0em}}
    }
{\end{list}}

\usepackage{amsmath}
\usepackage{amssymb}
\usepackage{amsthm}
\usepackage{bbm} 
\usepackage{fancybox}
\usepackage[margin=1in]{geometry}
\usepackage[sort&compress,numbers]{natbib} 
\usepackage{color}
\usepackage[shortlabels]{enumitem}
\usepackage{hyperref}
 \hypersetup{
     colorlinks=true,
     linkcolor=blue,
     filecolor=blue,
     citecolor = blue,      
     urlcolor=black,
     }
\usepackage{bm}
\usepackage{mathrsfs}
\usepackage[scr=boondox]{mathalpha}

\usepackage{extarrows}
\usepackage{graphicx}
\usepackage{subfig}
\usepackage{mathrsfs}
\usepackage{cmll}
\usepackage{mathtools}
\usepackage[cmyk]{xcolor} 
\usepackage[title]{appendix}
\usepackage{mleftright}
\usepackage{caption}
\usepackage{float}
\DeclareCaptionType{algorithm}

\usepackage{xcolor}
\usepackage{tikz}
\usetikzlibrary{arrows.meta}

\newcommand{\graphEdgeWidth}{1.2pt}
\newcommand{\graphDotDiameter}{5pt}

\newcommand{\graphPalette}{%
    \definecolor{gBlue}{rgb}{0.1490,0.3294,0.4863}%
    \definecolor{gRed}{rgb}{0.9373,0.2784,0.4353}%
    \definecolor{gYellow}{rgb}{1.0000,0.8196,0.4000}%
    \definecolor{gPurple}{rgb}{0.5765,0.5059,1.0000}%
    \definecolor{gTeal}{rgb}{0.0235,0.8392,0.6275}%
}

\graphPalette

\tikzset{
    graph drawing/.style={
        line width=\graphEdgeWidth,
        line cap=round,
        line join=round
    },
    graph arrow/.style={
        line width=\graphEdgeWidth,
        -{Triangle[angle=60:2.1mm,line width=0pt]}
    }
}

\newcommand{\gmarks}[2][black]{%
    \foreach \v in {#2}{
        \node[
            circle,
            fill=#1,
            draw=none,
            inner sep=0pt,
            outer sep=0pt,
            minimum size=\graphDotDiameter
        ] at (\v) {};
    }
}

\newcommand{\ngDots}{\gmarks}

\newenvironment{notegraphs}[1][10.6]{%
    \selectcolormodel{rgb}%
    \graphPalette

    \pgfmathsetmacro{\ngScale}{
        min(1.30,(\linewidth-12pt)/#1cm)
    }%

    \begin{tikzpicture}[
        graph drawing,
        scale=\ngScale,
        black,
        dash edge/.style={
            dash pattern=on 2.8pt off 3.2pt
        },
        ghost/.style={
            dash pattern=on 2pt off 2.9pt
        },
        bLow/.style={},
        bInner/.style={},
        rTop/.style={},
        rLeft/.style={},
        rLow/.style={},
        rEnd/.style={},
        armA/.style={},
        armB/.style={}
    ]
}{
    \end{tikzpicture}
}

\newcommand{\ngRoot}[2][solid]{%
    \node[
        circle,
        draw=black,
        fill=white,
        line width=.75pt,
        inner sep=0pt,
        minimum size=\dimexpr\graphDotDiameter+5pt\relax,
        #1
    ] at (#2) {};

    \ngDots{#2}
}

\newcommand{\ngArm}[1]{%
    \draw[armA]
        (#1) -- ++(28:.78) coordinate (M);

    \draw[armB]
        (M) -- ++(118:.78) coordinate (N);

    \ngDots{#1,M,N}
}

\newcommand{\ngBlue}{%
    \path
        (60:.67872) coordinate (U)
        (180:.67872) coordinate (W)
        (300:.67872) coordinate (V);

    \draw[gBlue]
        (U) arc (60:180:.67872);

    \draw[gBlue,bLow]
        (W) arc (180:300:.67872);

    \draw[gBlue,bInner]
        (V) arc (300:420:.67872);

    \ngDots{U,V,W}
}

\newcommand{\ngRed}{%
    \foreach \v/\a in {A/0,B/72,C/144,D/216,E/288}
        \coordinate (\v) at (\a:1);

    \draw[gRed]
        (A) arc (0:72:1);

    \draw[gRed,rTop]
        (B) arc (72:144:1);

    \draw[gRed,rLeft]
        (C) arc (144:216:1);

    \draw[gRed,rLow]
        (D) arc (216:288:1);

    \draw[gRed,rEnd]
        (E) arc (288:360:1);

    \ngDots{A,B,C,D,E}
}

\newcommand{\ngPair}{%
    \begin{scope}[shift={(-1.14838,0)}]
        \ngBlue
    \end{scope}

    \ngRed
}

\newtheorem{theorem}{Theorem}
\newtheorem{proposition}{Proposition}
\newtheorem{lemma}{Lemma}
\newtheorem{corollary}{Corollary}

\newtheorem{fact}{Fact} 
 
\theoremstyle{definition}
\newtheorem{claim}{Claim}
\newtheorem{definition}{Definition}
\newtheorem{assumption}{Assumption}
\newtheorem{example}{Example}
\theoremstyle{remark}
\newtheorem{remark}{Remark}

\usepackage{cleveref}
\usepackage{crossreftools}

\usepackage[normalem]{ulem}
\usepackage{wrapfig}

\crefname{claim}{claim}{claims}
\crefname{assumption}{assumption}{assumptions}
\crefname{fact}{fact}{facts}
\crefname{conjecture}{conjecture}{conjectures}
\crefname{observation}{observation}{observations}
\crefname{remark}{remark}{remarks}
\crefname{question}{question}{questions}
\crefname{algorithm}{Algorithm}{Algorithms}

\providecommand{\R}{\ensuremath{\mathbb{R}}}
\providecommand{\N}{\ensuremath{\mathbb{N}}}
\renewcommand{\O}{\mathbb{O}} 

\newcommand{\F}{\mathbb{F}}
\newcommand{\C}{\mathbb{C}}

\providecommand{\calH}{\mathcal{H}}
\providecommand{\calG}{\mathcal{G}}
\providecommand{\calK}{\mathcal{K}}
\providecommand{\calR}{\mathcal{R}}
\providecommand{\calS}{\mathcal{S}}
\providecommand{\calT}{\mathcal{T}}
\providecommand{\calP}{\mathcal{P}}
\providecommand{\calH}{\mathcal{H}}

\providecommand{\calN}{\mathcal{N}}

\providecommand{\calW}{\mathcal{W}}

\providecommand{\calC}{\mathcal{C}}

\renewcommand{\vec}[1]{\ensuremath{{#1}}}
\providecommand{\mat}[1]{\ensuremath{{#1}}}
\providecommand{\mA}{\mat{A}} 
\providecommand{\mB}{\mat{B}}
\providecommand{\mC}{\mat{C}} 
\providecommand{\mD}{\mat{D}}
\providecommand{\mE}{\mat{E}}

\providecommand{\mG}{\mat{G}}

\providecommand{\mI}{\mat{I}}

\providecommand{\mL}{\mat{L}} 
\providecommand{\mM}{\mat{M}} 
 
\providecommand{\mO}{\mat{O}} 
 
\providecommand{\mQ}{\mat{Q}} 

\providecommand{\mS}{\mat{S}} 
 
\providecommand{\mU}{\mat{U}}

\providecommand{\mX}{\mat{X}}

\providecommand{\mZ}{\mat{Z}}
\providecommand{\mGamma}{\mat{\Gamma}}

\providecommand{\va}{\vec{a}} 
\providecommand{\vb}{\vec{b}}

\providecommand{\ve}{\vec{e}}

\providecommand{\vm}{\vec{m}}

\providecommand{\vq}{\vec{q}}

\providecommand{\vu}{\vec{u}} 
\providecommand{\vv}{\vec{v}}

\providecommand{\vx}{\vec{x}}

\providecommand{\vzero}{\vec{0}}

\providecommand{\vzero}{\vec{0}}

\providecommand{\vv}{\vec{v}}

\providecommand{\sa}{{a}}

\providecommand{\st}{{t}}

\providecommand{\rvar}[1]{\ensuremath{\bm{#1}}}
\providecommand{\rA}{\rvar{A}} 
\providecommand{\rB}{\rvar{B}}
 
\providecommand{\rD}{\rvar{D}}
\providecommand{\rE}{\rvar{E}}
\providecommand{\rF}{\rvar{F}}
\providecommand{\rG}{\rvar{G}}
\providecommand{\rH}{\rvar{H}}

\providecommand{\rM}{\rvar{M}} 
 
\providecommand{\rO}{\rvar{O}} 
\providecommand{\rP}{\rvar{P}} 
\providecommand{\rQ}{\rvar{Q}} 
\providecommand{\rR}{\rvar{R}}
\providecommand{\rS}{\rvar{S}} 
\providecommand{\rT}{\rvar{T}} 
\providecommand{\rU}{\rvar{U}} 
\providecommand{\rV}{\rvar{V}}
\providecommand{\rW}{\rvar{W}}
\providecommand{\rX}{\rvar{X}}
\providecommand{\rY}{\rvar{Y}}
\providecommand{\rZ}{\rvar{Z}}

\providecommand{\rDelta}{\rvar{\Delta}} 
\providecommand{\ra}{\rvar{a}} 
\providecommand{\rb}{\rvar{b}}
 
\providecommand{\rd}{\rvar{d}}

\providecommand{\rg}{\rvar{g}}

\renewcommand{\rq}{\rvar{q}} 
\providecommand{\rr}{\rvar{r}}
\providecommand{\rs}{\rvar{s}}
\providecommand{\rt}{\rvar{t}}
\providecommand{\ru}{\rvar{u}} 
\providecommand{\rv}{\rvar{v}}
\providecommand{\rw}{\rvar{w}}
\providecommand{\rx}{\rvar{x}} 
\providecommand{\ry}{\rvar{y}}
\providecommand{\rz}{\rvar{z}} 
\providecommand{\ralpha}{\rvar{\alpha}}
\providecommand{\rbeta}{\rvar{\beta}}

\providecommand{\rchi}{\rvar{\chi}}
\newcommand{\ip}[2]{\left\langle {#1}, {#2} \right\rangle} 
\DeclareMathOperator{\diag}{Diag}
\DeclareMathOperator{\Tr}{Tr}
\DeclareMathOperator{\fr}{Fr}

\DeclareMathOperator{\op}{op}

\newcommand{\explain}[2]{\overset{\text{{#1}}}{#2}} 

\providecommand{\bydef}{\explain{def}{=}}

\DeclareMathOperator*{\argmin}{\arg\min}

\newcommand*\diff{\mathop{}\!\mathrm{d}}

\newcommand{\unif}[1]{\mathsf{Unif}(#1)} 
\newcommand{\E}{\mathbb{E}} 
\renewcommand{\P}{\mathbb{P}} 
\newcommand{\Var}{\mathrm{Var}}

\newcommand{\gauss}[2]{\mathsf{N}\!\left( #1,#2 \right)} 
\newcommand{\SC}[1]{\mu_{\mathsf{SC}(#1)}} 
\newcommand{\ov}[2]{\mu_{#1,#2}} 

\newcommand{\effgauss}{{\mathsf{Gauss}}} 

\newcommand{\GOE}[1]{\mathsf{GOE}(#1)} 

\newcommand{\pc}{\overset{\P}{\longrightarrow}} 
\newcommand{\dc}{\explain{d}{\longrightarrow}}
\newcommand{\wc}{\overset{\calW_2}{\longrightarrow}} 
\newcommand{\momc}{\explain{mom.}{\longrightarrow}} 

\newcommand{\tfeq}{\explain{traffic}{\simeq}} 
\newcommand{\stareq}{\explain{$\star$}{\simeq}} 

\newcommand{\lmp}{\underset{\pol\rightarrow\infty}{\lim}} 
\newcommand{\lm}{\lim_{\dim\rightarrow\infty}} 
\DeclareMathOperator*{\plim}{\mathrm{plim}}

\renewcommand{\tilde}{\widetilde}
\renewcommand{\hat}{\widehat}
\DeclareFontFamily{U}{mathx}{\hyphenchar\font45}
\DeclareFontShape{U}{mathx}{m}{n}{
      <5> <6> <7> <8> <9> <10>
      <10.95> <12> <14.4> <17.28> <20.74> <24.88>
      mathx10
      }{}
\DeclareSymbolFont{mathx}{U}{mathx}{m}{n}
\DeclareFontSubstitution{U}{mathx}{m}{n}
\DeclareMathAccent{\widecheck}{0}{mathx}{"71}
\DeclareMathAccent{\wideparen}{0}{mathx}{"75}

\renewcommand{\bar}{\overline}

\providecommand{\ind}{\mathbbm{1}}

\renewcommand{\dim}{N}
\newcommand{\rnk}{n}
\newcommand{\der}{m}
\newcommand{\pol}{n}

\providecommand{\mSigma}{\mat{\Sigma}}
\providecommand{\rSigma}{\bm{\Sigma}}
\providecommand{\mLambda}{\mat{\Lambda}}

\providecommand{\rchi}{\bm{\chi}}

\newcommand{\indep}{\perp\!\!\!\perp}

\newcommand{\ii}{i} 
 
\newcommand{\kk}{k} 
\renewcommand{\ll}{\ell} 
\renewcommand{\rr}{r} 

\newcommand{\sym}{\mathrm{sym}}

\newcommand{\sphint}{\mathscr{I}}
\newcommand{\sphintlim}{\mathscr{R}}

\newcommand{\sphintlimb}{\overline{\mathscr{R}}}
\newcommand{\err}{\mathscr{E}}
\newcommand{\frcum}{\mathscr{c}}
\newcommand{\grTr}[2]{\mathscr{p}_{#1}(#2)}
\newcommand{\grmat}[2]{\mathscr{P}_{#1}(#2)}
\newcommand{\grmom}[3]{\mathscr{M}_{#1}(#2,#3)}

\newcommand{\s}{\mathrm{s}} 

\newcommand{\cc}{\mathsf{cc}}
\renewcommand{\path}{\mathsf{Path}}
\newcommand{\cactus}{\mathsf{Cactus}}

\newcommand{\cyc}{\mathsf{Cyc}} 
\newcommand{\cwk}{\mathsf{cwk}}
\newcommand{\grt}{\mathsf{rt}}
\newcommand{\mult}[2]{\mathsf{m}_{#1}(#2)} 
\newcommand{\mults}[1]{\mathsf{m}(#1)} 
\renewcommand{\deg}[2]{\mathsf{deg}_{#1}(#2)}
\newcommand{\degs}[1]{\mathsf{deg}(#1)}
\newcommand{\graphs}{\calG}
\newcommand{\evengraphs}{\calG_{\mathrm{even}}}
\newcommand{\cutedges}{E_{\mathsf{cut}}}
\newcommand{\eulnum}[1]{{\varepsilon}(#1)}
\newcommand{\euldecomp}[1]{\mathscr{D}(#1)}
\newcommand{\ceuldecomp}[1]{\bar{\mathscr{D}}(#1)}
\newcommand{\csp}{\mathsf{CSp}} 

\DeclarePairedDelimiter{\norm}{\lVert}{\rVert}

\newcommand{\poldeg}[1]{\mathsf{deg}(#1)}

\newcommand{\approxN}{\overset{N}{\approx}}
\newcommand{\approxB}{\overset{N,n}{\approx}}

\renewcommand{\varphi}{\psi}

\newcommand{\finishwrap}{%
  \par
  \ifnum\value{WF@wrappedlines}>1\relax
    \addtocounter{WF@wrappedlines}{-1}%
    \vspace{\value{WF@wrappedlines}\baselineskip}%
  \fi
  \WFclear
}
\newcommand{\fatodot}[1][0.7]{%
  \mathbin{\vphantom{\odot}\mathpalette\fatodotaux{#1}}%
}
\newcommand{\fatodotaux}[2]{%
  \ooalign{%
    \hfil$#1\odot$\hfil\cr
    \hfil$#1\vcenter{\hbox{%
      \scalebox{#2}{$#1\bullet\vphantom{\odot}$}%
    }}$\hfil\cr
  }%
}

\usepackage{minitoc}
\title{Denoising Rotationally Invariant Matrices beyond Gaussian Noise}
\author{Youngjoo Yun\thanks{Department of Statistics, University of Wisconsin–Madison. Email: \tt{yyun25@wisc.edu}} \and Rishabh Dudeja\thanks{Department of Statistics, University of Wisconsin–Madison. Email: \tt{rdudeja@wisc.edu}}}

\begin{document}
\maketitle
\begin{abstract} This paper studies the problem of recovering a high-rank $N \times N$  symmetric, rotationally invariant signal matrix $\mathbf{X}$  from a symmetric matrix of observations $\mathbf{Y}$ whose entries are independently generated by passing the corresponding entries of $\mathbf{X}$ through a possibly non-Gaussian noise channel. We study a natural class of 3-step estimators for this problem that estimate the signal by applying alternating entrywise and spectral denoising steps to the observed matrix $\mathbf{Y}$. We characterize the estimation error of such estimators in the high-dimensional limit $\dim \rightarrow \infty$ and use the results to derive the optimal choices for the spectral and entrywise denoisers. Our results are a consequence of new random matrix theory results that characterize the asymptotic behavior of scalar and matrix graph polynomials of a random matrix obtained by an entrywise nonlinear transformation of a rotationally invariant matrix, which could be of independent interest. 
\end{abstract}
\doparttoc 
\faketableofcontents 
\part{} 
\parttoc 
\section{Introduction}
Consider the problem of recovering an unknown $\dim \times \dim$ symmetric signal matrix $\rX$ from a noisy observed matrix $\rY \in\R^{\dim\times\dim}_{\sym}$, whose upper triangular entries are sampled independently from the model:
\begin{align} \label{eq:intro-model}
    \sqrt{\dim}\rY[i,j] \mid  \rX & \sim \nu(\cdot \mid \sqrt{\dim} \rX[i,j]) \quad \forall \; i,j \in [\dim], \; i < j.
\end{align}
We complete the observations into a symmetric matrix $\rY$ by setting the diagonal entries of $\rY$ to $0$ and the lower triangular entries to match the upper triangular ones. In the display above, for each $x \in \R$, $\nu(\cdot \mid x)$ is a probability measure on $\R$ that represents the conditional distribution of an entry of the observed matrix given the corresponding entry $x$ of the signal matrix. We refer to $\nu(\cdot \mid \cdot)$ as the output or the noise channel. This general model captures many interesting matrix denoising problems that arise in various applications:
\begin{itemize}
    \item In the matrix completion problem arising in recommendation systems (see, e.g., \citep{davenport2016overview} for a review), only some entries of $\rX$ are observed, and the goal is to fill in the missing entries to reconstruct $\rX$. This problem is a special case of our model where the output channel is the erasure channel.
    \item In network science, one is interested in modeling a network of connections between $N$ individuals. A popular model is the random geometric graph model \citep{penrose2003random,hoff2002latent}, which posits that two individuals $i,j$ are connected if and only if their similarity exceeds a threshold. A common goal is to estimate the similarity matrix $\rX$ given the observed network of connections, represented using $\rY$. This problem is a special case of our model, where the output channel $\nu(\cdot \mid x)$ outputs $1$ if $x$ exceeds a threshold and $0$ otherwise. 
    \item In photon-limited imaging \citep{mcrae2021low,epca}, the unknown signal $\rX$ represents the structure of the molecule of interest, and the observed matrix $\rY$ corresponds to the photon counts captured by detectors at different spatial locations, which are often modeled using a Poisson distribution, where entries of $\rX$ determine the rate parameter for the different entries of $\rY$. This problem corresponds to a non-symmetric variant of our model, where the signal is a rectangular matrix, and the noise channel is the Poisson channel. 
\end{itemize}
\paragraph{Denoising Low-Rank Signals.} A rich line of work in high-dimensional or mean-field asymptotics has studied this problem under the assumption that the rank of the signal $\rX$ is held fixed as the dimension $\dim \to \infty$. Several works have obtained sharp characterizations of the estimation error for spectral estimators \citep{benaych2011eigenvalues,gavish2017optimal,leeb2021matrix,guionnet2023spectral,feldman2025spectral} and popular iterative algorithms such as approximate message passing \citep{fletcher2018iterative,montanari2021estimation,li2023approximate,pmlr-v247-mergny24a}, gradient-based methods \citep{bodin2021rank}, and Langevin dynamics \citep{gheissari2026mixing,chen2026non}. Under suitable assumptions on the prior, the performance of Bayes-optimal estimators has also been characterized \citep{deshpande2014information,dia2016mutual,lelarge2017fundamental,el2018estimation,behne2022fundamental,pmlr-v247-mergny24a}. These results reveal that a gap often exists between the performance of the information-theoretically optimal estimator (which may require prohibitive computational resources to compute) and the best-known computationally efficient estimator for this problem. These computational-statistical gaps have been characterized under various computational models \citep{celentano2020estimation,montanari2022equivalence}, demonstrating fundamental trade-offs between statistical efficiency and computational complexity.  

\paragraph{Matrix Denoising in the High-Rank Regime.} In this paper, we study the matrix denoising problem in the high- or extensive-rank regime, where the rank of the signal $\rX$ is comparable to its dimension. This regime is much less understood. \citet{bun2016rotational} initiated the study of the matrix denoising problem in the high-rank regime under the \emph{additive Gaussian noise model}. Assuming the signal matrix is a rotationally invariant random matrix, \citet{bun2016rotational} characterize the performance of estimators of the form $\psi(\rY)$ obtained by applying a spectral denoiser $\psi:\R \to \R$ to the eigenvalues of the observed matrix $\rY$, while keeping the eigenvectors unchanged. 
\citet{bun2016rotational} use their results to identify the optimal spectral denoiser, and the resulting estimator is information-theoretically optimal \citep{pourkamali2024matrix}. Their results have also been extended to the rectangular setting \citep{landau2023singular,pourkamali2025rectangular}. \looseness=-1
\paragraph{Our Contributions.} This paper studies the problem of denoising a high-rank rotationally invariant signal matrix with general, possibly \emph{non-Gaussian noise channels}. In the non-Gaussian setting, many natural optimization- and sampling-based algorithms estimate the signal by alternating applications of entrywise and spectral denoising steps: 
\begin{align*}
      \hat{\rX}_1 \bydef f_1 \bullet (\rY), \quad \hat{\rX}_2 \bydef  \psi(\hat{\rX}_1), \quad \hat{\rX}_3  \bydef  f_2 \bullet (\hat{\rX}_2, \rY), \dotsc 
\end{align*}
where $f_1 \bullet(\cdot), f_2 \bullet(\cdot)$ denote the entrywise application of the denoisers $f_1: \R \to \R, f_2: \R^2 \to \R$ to their input matrices and $\psi(\cdot)$ represents the application of the spectral denoiser $\psi: \R \to \R$ to the eigenvalues of its input matrix (keeping the eigenvectors unchanged). Recent work by \citet*{he2026extensive} studied such iterative algorithms for matrix denoising with additive-noise channels and proposed several interesting predictions characterizing their performance, which were supported using numerical simulations. Taking inspiration from their work, we consider the problem of denoising a rotationally invariant signal matrix with a general noise channel (possibly non-additive and non-Gaussian) and study the predictions of \citet{he2026extensive}  from a random matrix theory perspective. Our main contributions are as follows. 
\begin{itemize}
    \item We characterize the limiting empirical entry distribution of $(\rX,\rY)$ and use this result to characterize the estimation error of the 1-step estimator (\Cref{prop:step1}). 
    \item We prove a Gaussian equivalence result (\Cref{thm:step2}) showing, in a certain spectral sense, that the joint distribution of the signal and the 1-step estimator $(\rX, \hat{\rX}_1)$ is asymptotically equivalent to the joint distribution of $(\rX, \rho \rX + \sigma \rZ)$ for a suitable choice of $(\rho,\sigma)$, where $\rZ$ is a GOE matrix sampled independently of $\rX$. As a corollary, we obtain the following characterization of the estimation error of the 2-step estimator $\hat{\rX}_2 \bydef \psi(\hat{\rX}_1)$:
    \begin{align*}
        \lm \frac{\E \|\psi(\hat{\rX}_1) - \rX \|_{\fr}^2}{\dim} & =  \lm \frac{\E \|\psi(\rho \rX + \sigma \rZ) - \rX \|_{\fr}^2}{\dim},
    \end{align*}
    which confirms a prediction of \citet{he2026extensive} and generalizes it to non-additive noise channels. An explicit formula for the right-hand-side limit is available thanks to prior results on matrix denoising with the additive Gaussian noise model \citep{bun2016rotational,potters2020first,fevrier2024free}. Our result generalizes a Gaussian equivalence result by \citet{speicher2024entrywise} in several ways necessary for application to the matrix denoising problem.  \looseness=-1
\item We design a simple debiasing procedure for the 2-step estimator $\hat{\rX}_2$ and show that for a suitable choice of the debiasing coefficients $(\alpha,\beta)$, the limiting joint empirical entry distribution of $\rX, \rY$ and the debiased 2-step estimator $\hat{\rX}_2^{\mathrm{(db)}} \bydef \psi(\hat{\rX}_1) - \alpha I_\dim- \beta \hat{\rX}_1$ has a simple characterization (\Cref{thm:step3}). We exploit this result to obtain a formula for the limiting estimation error of the 3-step estimator.  This result also confirms a prediction of \citet{he2026extensive} and generalizes it to non-additive noise channels.
\end{itemize}
As a corollary of these statistical results, we identify the optimal choice for the spectral and entrywise denoisers. Our statistical results follow from the following random matrix theory results, which could be of independent interest.
\begin{itemize}
    \item We characterize the asymptotic behavior of scalar- and matrix-valued graph polynomials \citep{male2020traffic,gorini2026universality} of random matrices obtained by applying an entrywise nonlinear transformation to a rotationally invariant matrix (\Cref{thm:traffic,thm:inner,thm:matrix-graph-poly}). These results generalize prior results \citep{maillard2019high,cebron2024traffic,gorini2026universality} that characterize the asymptotic behavior of scalar graph polynomials (or the traffic distribution) of a rotationally invariant matrix to the nonlinear setting. 
    \item Prior rigorous approaches to characterizing the asymptotic behavior of graph polynomials of a rotationally invariant random matrix were based on the Weingarten formula, a combinatorial formula for the joint moments of the entries of a uniformly random orthogonal matrix (see, e.g., \citep{collins2022weingarten}). We pursue a different strategy to obtain these results based on the statistical physics approach of \citet{maillard2019high}, which analyzes the joint moments of the entries of a rotationally invariant matrix by differentiating the spherical integrals studied by \citet{guionnet2005fourier}. Some aspects of this approach were not rigorous. We formalize these aspects and show that this approach extends naturally to the nonlinear setting (\Cref{prop:key-estimate}). \looseness=-1
\end{itemize}
\paragraph{Related Work.} Lastly, we mention a related line of work \citep{semerjian2024matrix,barbier2022statistical,camilli2024decimation,barbier2025phase} which also studies high-rank matrix denoising problems for additive Gaussian noise channels, where the signal $\rX$ is not rotationally invariant but takes the form $\rX = \rS \rS^\top$, where $\rS$ is a $\dim \times M$ matrix with i.i.d. and possibly non-Gaussian entries. Although this problem bears similarities to the one studied in this work, we are not aware of analogous results in this line of work. 

\paragraph{Acknowledgement.} The authors thank Junjie Ma for introducing the second author to this problem in Jun. 2025. We also thank him for helpful discussions when we started working on this project in Jan. 2026. \looseness=-1
\paragraph{Notations.} We end the introduction by defining some notations we use throughout this paper.\\
\textit{Sets.} We let $\R,\C$ denote the set of real numbers and the set of complex numbers, respectively. We let $\N,\N_0$ denote the set of natural numbers excluding zero, and the set of natural numbers including zero, respectively. For $n \in \N,$  we use $\R^{n \times n}$ to denote the set of $n\times n$ symmetric matrices, and $\O(n)$ to denote the set of $n \times n$ orthogonal matrices. We use the notation $[n]$ to represent the set $\{1,2,\dotsc,n \},$ and we often use the shorthand notation $\va_{1:n}$ to represent the ordered elements $\va_1,\va_2,\dotsc,\va_{n}.$ \\
\textit{Linear algebra.} For a sequence of real numbers $a_1,a_2,\dotsc,a_{n},$ $\diag(a_1,a_2,\dotsc,a_{n})$ denotes the diagonal matrix whose $i$th diagonal entry is $a_i$ for all $i \in [n]$. We index the $i$th entry of a vector $\va$ as $\va[i],$ and the $i,j$th entry of a matrix $\mA$ as $\mA[i,j].$ For a matrix $\mA$, $\|\mA\|$ denotes its operator norm and $\|\mA\|_{\fr}$ its Frobenius norm. For two matrices $A,B$ of the same dimension, we use $\langle A. B\rangle=\sum_{i,j}\mA[i,j]\mB[i,j]$ to denote the Frobenius inner product. If $\mA$ is symmetric, we use $\lambda_i(\mA)$ and $\vu_i(\mA)$ to refer to its $i$th largest eigenvalue and the corresponding eigenvector, respectively. For $m,n \in \N,$ $\mI_n$ denotes the $n \times n$ identity matrix, $0_{n}$ denotes the zero vector in $\R^n,$ and $0_{m \times n}$ denotes the $m \times n$ zero matrix; if the dimensions are clear from the context, we sometimes omit the subscripts for brevity. For a function $f$ and a measure $\mu,$ $\|f\|_{L^2(\mu)}$ denotes the $L^2$ norm of $f$ with respect to $\mu.$  \\
\textit{Probability.} We use the boldface font (e.g., $\rz,\rw,\ry$) to represent random variables to distinguish them from deterministic quantities. We use  $\indep$ to indicate independent sampling of random variables. That is, for distributions $\nu_{1}, \dotsc, \nu_n$, the notation $\rz_i\overset{\indep}{\sim}\nu_i $ for all $ i \in [n]$ indicates that the random variables $\rz_1, \dotsc, \rz_n$ are independent with marginal distributions $\nu_1, \dotsc, \nu_n,$ respectively. We also write $\rz\indep\rw$ for two random variables $\rz,\rw$ to denote that they are independent. $\mathsf{Bern}(p)$ denotes the Bernoulli distribution with success probability $p$, $\gauss{\vm}{\mC}$ denotes the Gaussian distribution with mean vector $\vm$ and covariance matrix $\mC$, and $\delta_x$ denotes the point mass at $x \in \R^n$. Moreover, $\unif{\O(\dim)}$ denotes the uniform (or Haar) distribution on $\O(\dim),$ and we say that a $\dim\times\dim$ random matrix $\rZ$ is a Gaussian orthogonal ensemble (GOE) matrix, denoted as $\rZ\sim\GOE{\dim},$ if it is a symmetric matrix with upper triangular entries sampled independently as: $\rZ[i,j]\sim\gauss{0}{\frac{1}{\dim}} $ if $i<j$ and $\rZ[i,j]\sim\gauss{0}{\frac{2}{\dim}} $ if $i = j$. \\
\textit{Asymptotics.} For an arbitrary sequence $\{a_n:n\in\N\}$ and a positive sequence $\{b_n:n\in\N\},$ we write $a_n \lesssim b_n$ or $a_n = O(b_n)$ if $\limsup_{n \rightarrow \infty} \tfrac{|a_n|}{b_n} < \infty$. We write $a_n = o(b_n)$ if $\lim_{n \rightarrow \infty} \tfrac{|a_n|}{b_n} = 0.$ We use the notations $\pc, \dc, \wc$ to denote the convergence of a sequence of random variables in probability, in distribution, and with respect to the Wasserstein-2 metric, respectively. For a sequence of random variables $\{\rx_n: n \in \N\}$, we say that $\plim_{n \rightarrow \infty} \rx_n$ exists if $\rx_n \pc c$ for some non-random constant $c$.

\section{Model and Assumptions}\label{sec:model}
\paragraph{Observation Model.} As discussed in the introduction, we study the problem of recovering an unknown $\dim \times \dim$ symmetric signal matrix $\rX\in\R^{\dim\times\dim}_{\sym}$ from an observed matrix $\rY \in\R^{\dim\times\dim}_{\sym}$, whose upper triangular entries are sampled independently from the model:
\begin{subequations} \label{eq:model}
\begin{align} 
    \sqrt{\dim}\rY[i,j] \mid  \rX & \sim \nu(\cdot \mid \sqrt{\dim} \rX[i,j]) \quad \forall \; i,j \in [\dim], \; i < j.
\end{align}
We complete the observations into a symmetric matrix by setting the diagonal entries of $\rY$ to $0$, and the lower triangular entries to those of the upper triangular ones:
\begin{align}
 \rY[j,i] \bydef \begin{cases} \rY[i,j] &\text{if } i < j \\ 0 &\text{if } i = j\end{cases}.
\end{align}
\end{subequations}
In the above display, for each $x \in \R$, $\nu(\cdot \mid x)$ is a probability measure on $\R$, which represents the conditional distribution of an entry $\sqrt{\dim} \rY[i,j]$ of the observed matrix given the corresponding entry $\sqrt{\dim} \rX[i,j]=x$ of the signal matrix. We will frequently refer to $\nu(\cdot \mid \cdot)$ as the \emph{output or noise channel}. We assume that the output channel satisfies the following regularity conditions.
\begin{assumption}\label{assump:outputchannel} The output channel $\nu(\cdot \mid \cdot)$ satisfies:
\begin{enumerate}[(a)]
    \item $x\mapsto \nu(\cdot\mid x)$ is continuous in the sense that for Lebesgue almost every $x \in \R$ and for any sequence $x_n \rightarrow x$, we have $\nu(\cdot \mid x_n) \rightarrow \nu(\cdot \mid x)$ weakly as $n \rightarrow \infty.$
    \item There exist constants $\epsilon,L \in (0,\infty)$ such that $\int_{\R} |y|^{2 + \epsilon} \nu(\diff y \mid x) \leq  L (1+|x|^L)$ for any $x \in \R$.
\end{enumerate}
\end{assumption}
Various noise models that arise in applications satisfy the requirements above. We provide examples below that we use as illustrations throughout the paper. 
\begin{example}[Additive Noise Channels] \label{ex:additive-noise} The simplest example is an additive noise channel, where for any $x \in \R$, $\nu(\cdot \mid x)$ represents the law of $x + \rz$ where $\rz$ is a random variable representing the noise. This channel satisfies \Cref{assump:outputchannel} as long as $\E |\rz|^{2 + \epsilon} < \infty$. This assumption is satisfied not only by the well-studied Gaussian noise model ($\rz \sim \gauss{0}{1}$), but also by noise models with heavier tails like Laplace noise or Student's $t$ noise (with degrees of freedom $>2$). An example that we frequently use in our simulations is the Gaussian channel with outliers:
\begin{align*}
    \nu(\cdot \mid x) & = (1-\epsilon) \cdot \gauss{x}{\sigma_0} + \epsilon \cdot \gauss{x}{\sigma_1^2},
\end{align*}
where $\epsilon$ fraction of the entries (representing outliers) have been corrupted with noise with a larger variance $\sigma_1^2$ compared to the remaining entries. 
\end{example}
\begin{example}[Erasure Channel] \label{ex:erasure} In applications like the matrix completion problem, the signal matrix $\rX$ is a rectangular matrix, whose $ij$th entry represents user $i$'s latent rating for movie $j$.  If user $i$ watches movie $j$, we observe their rating. However, since not every user watches every movie, some entries in the matrix are unobserved and represented as $0$. A simple example of an output channel that incorporates the missingness aspect of this problem is:
\begin{align*}
    \nu(\cdot \mid x) & = p(x)  \cdot \delta_{x} + (1-p(x)) \cdot \delta_{0} \quad \forall \; x\in  \R,
\end{align*}
where  $p: \R \to [0,1]$ is a continuous function that determines the probability of observing an entry with value $x$. When $p$ is a constant function $p(x) = 1-\epsilon$ for all $ x \in \R$ for some $\epsilon \in [0,1]$, this model reduces to the well-studied matrix completion problem where the entries are missing with probability $\epsilon$ (see, e.g., \citep{candes2010power,candes2012exact,chatterjee2015matrix}). This is called the missing completely at random (or MCAR) model.  In applications like movie recommendation systems, the MCAR assumption is unrealistic because users tend to watch movies they expect to like, creating an implicit dependence between whether a user watches a movie and their rating. The model studied in this paper is general enough to include such situations where the probability of observing a particular entry depends on the entry value. This is called the missing not at random (MNAR) model (see, e.g., \citep{ma2019missing,bhattacharya2022matrix,agarwal2023causal}). In applications such as recommendation systems, where one expects the probability of observing an entry to increase with the entry value, a natural choice for $p$ is the logistic function:
\begin{align} \label{eq:logistic}
    p(x) & = \frac{e^{b (x-\tau)}}{1 + e^{b (x-\tau)}} \quad \; \forall \;  x \in \R
\end{align}
for some slope $b\in \R$ and threshold $\tau \in \R$. 
\end{example}
\begin{example}[Random Geometric Graph Model] \label{ex:rgm} Another interesting output channel arises in the random geometric graph model \citep{penrose2003random,hoff2002latent}, where we observe a graph with $\dim$ vertices. Each vertex $i \in [\dim]$ is represented using an $M$-dimensional unknown latent feature vector $\ru_i \in \R^{M}$, where: $$\ru_1, \dotsc, \ru_{\dim} \explain{i.i.d.}{\sim} \gauss{0}{ \mI_{M}}.$$ 
One assumes that, conditioned on the latent vectors $\ru_{1:\dim}$, the edges are sampled independently and that the probability of observing an edge between vertices $ i$ and $ j$ depends on the similarity between the two vertices, as measured by the inner product $\ip{\ru_i}{\ru_j}$. Specifically, conditioned on $\ru_{1:\dim}$, the adjacency matrix of the graph $\rA \in \R^{\dim \times \dim}_{\sym}$ is sampled according to:
\begin{align*}
    \rA[i,j] & \explain{$\indep$}{\sim} \mathrm{Bern}( p(\sqrt{N} \rX[i,j])), \quad \text{ where } \quad  \rX[i,j] \bydef \frac{\ip{\ru_i}{\ru_j}}{\sqrt{\dim M}} \quad \forall \; i,j \in [\dim], \;i < j,
\end{align*}
In the above display, $p: \R \to [0,1]$ is a continuous (and often increasing) function, such as the logistic function in \eqref{eq:logistic}. The goal is to estimate the unknown similarity matrix $\rX$.  In this problem, the normalized adjacency matrix $\rY = \tfrac{1}{\sqrt{\dim}} \rA$ is drawn from the model in \eqref{eq:model}, where the output channel is given by: $$\nu(\cdot \mid x) =  \mathsf{Bern} \left( p\left( x \right) \right) \quad \forall \; x\in  \R.$$
In the proportional high-dimensional scaling regime $\dim \rightarrow \infty$ with $M = \dim \theta$ for some fixed aspect ratio $\theta \in (0,\infty)$, this model satisfies our assumptions and is a special case of the matrix denoising problem studied in this work. This model has also been studied in various recent works (see, e.g., \citep{bubeck2016testing,brennan2020phase,liu2022testing,du2026resolution,liu2023probabilistic,mao2026random,mao2026recovery,fernandez2026spectral}) under various scaling regimes. A particularly clean setting is the \emph{hard random geometric graph model}, where  $p$ is the logistic function in \eqref{eq:logistic} with slope $b \rightarrow \infty$, in which case the output channel simplifies to:
\begin{align*}
    \nu(\cdot \mid x) =  \begin{cases} \delta_1 &\text{if } x > \tau \\ \delta_0 &\text{if } x< \tau \end{cases}.
\end{align*}
In this model, two vertices are connected only if their similarity exceeds the threshold $\tau$. We will often use this output channel in our simulations. 
\end{example}
\begin{wrapfigure}[14]{r}{0.38\linewidth}
  \centering
  \vspace{-10mm}
  \includegraphics[width=0.8\linewidth]{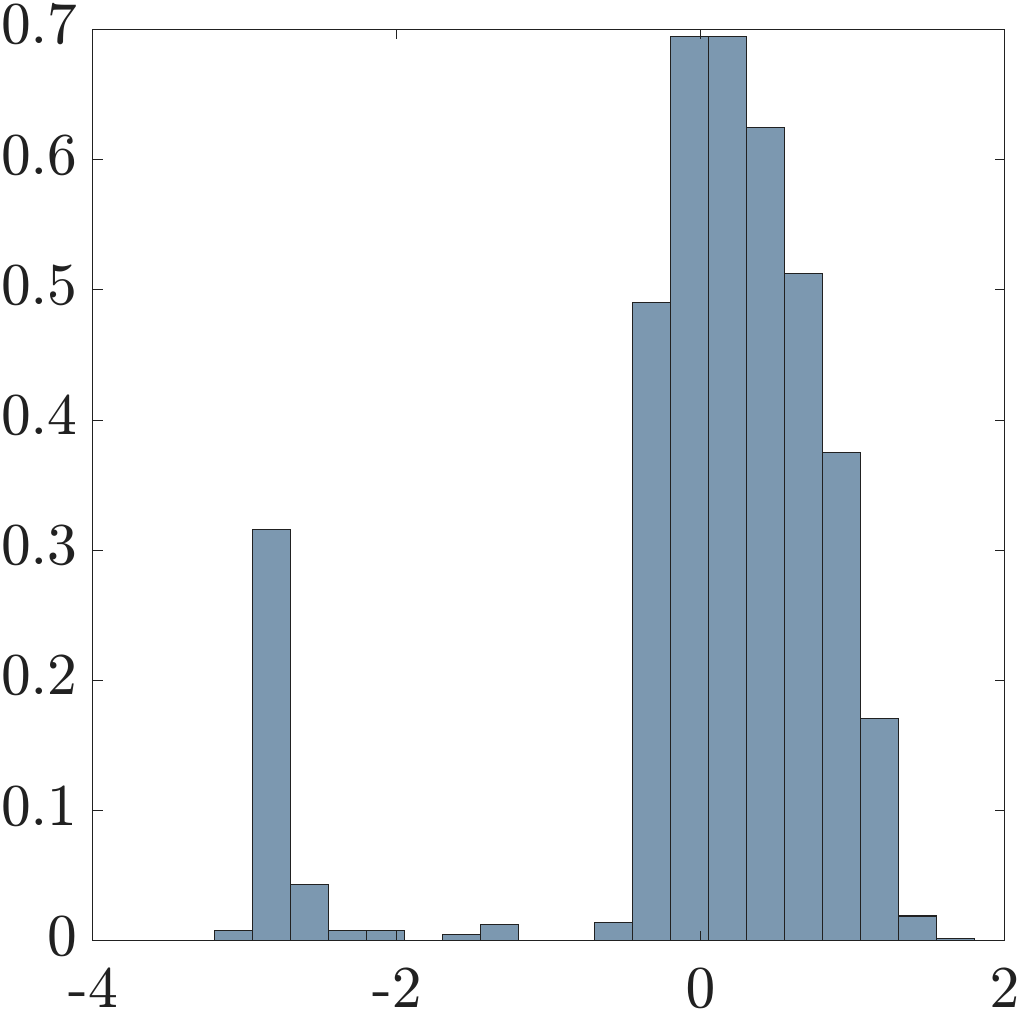}
    \caption{Empirical spectral distribution of a genetic similarity matrix between $\dim = 2504$ individuals obtained from the 1000 Genomes dataset \citep{10002015global}.}\label{fig:spectrum}
\end{wrapfigure}
\paragraph{Signal Model.} We assume that the unknown signal matrix $\rX$ is a random matrix which satisfies the following assumptions. 
\begin{assumption}[Signal Model]\label{assump:signal} The signal matrix $\rX \in\R^{\dim\times\dim}$ is a symmetric matrix with eigendecomposition $\rO \diag(\lambda_{1:\dim}) \rO^\top$, where:
\begin{enumerate}[(a)]
    \item The matrix $\rO \sim \unif{\O(\dim)}$ is a uniformly random orthogonal matrix. 
    \item The eigenvalues $\lambda_{1:\dim}(\rX)$ of $\rX$ are deterministic and satisfy $\limsup_{\dim \rightarrow \infty} \max_{i\in [\dim]} |\lambda_i(\rX)| < \infty$. Moreover, the empirical spectral measure $$\mu_{\rX} \bydef \frac{1}{\dim}\sum_{i=1}^{\dim}\delta_{\lambda_i(\rX)}$$ converges to some limiting spectral measure $\mu$ in  moments.  The limiting spectral measure $\mu$ has zero mean and unit variance: $ \int_{\R} \lambda \diff\mu( \lambda) = 0$ and $\int_{\R} \lambda^2 \diff \mu(\lambda) = 1$.
\end{enumerate}
\end{assumption}
A random matrix satisfying this requirement is called rotationally (or orthogonally) invariant. This assumption requires the eigenvectors of the signal matrix to be ``generic'' enough to be modeled as a uniformly random orthogonal matrix, but allows the signal matrix to have an arbitrary eigenvalue spectrum. This gives the rotationally invariant model the flexibility to capture the different eigenvalue spectra seen in real-world data matrices, and various works have used this model in a variety of statistical settings (see, e.g.,  \citep{benaych2011eigenvalues,ma2017orthogonal,takeuchi2019rigorous,rangan2019vector,opper2016theory,fan2022approximate,barbier2023fundamental,li2026spectrum,zhang2026optimal}). 
In \Cref{fig:spectrum}, we illustrate the eigenvalue spectrum of a genetic similarity matrix between $\dim = 2504$ individuals obtained from the 1000 Genomes dataset \citep{10002015global} after following the preprocessing steps described in the appendix (\Cref{app:implementation}). We use this eigenvalue spectrum to construct rotationally invariant signal matrices in our simulations. 
\paragraph{Our Estimators.} In this paper, we analyze some simple estimators for $\rX$ obtained by applying entrywise and spectral denoising operations to $\rY$. We formally define these denoising operations below. 
\finishwrap
\begin{definition}[Entrywise and Spectral Denoising] \begin{itemize} 
    \item For a function $\psi: \R \to \R$ and a symmetric matrix $\mM \in \R^{\dim \times \dim}_{\sym}$ with eigendecomposition $\mM = \mU \diag(\lambda_{1:\dim}) \mU^\top$, we define $\psi(M)$ as the matrix obtained by applying $\psi$ to the eigenvalues of $\mM$, keeping the eigenvectors unchanged:  $$\psi(\mM) \bydef \mU \diag(\psi(\lambda_1), \psi(\lambda_2), \dotsc, \psi(\lambda_\dim)) \mU^\top.$$  When a function $\psi$ is applied to a matrix in this way, we refer to $\psi$ as a \emph{spectral denoiser}.
    \item For a function $f: \R^k \to \R$ and $k$ symmetric matrices $\mM_1, \dotsc, \mM_k \in \R^{\dim \times \dim}_\sym$, we define  $f \bullet(\mM_1,  \dotsc, \mM_k)$ as the matrix formed by applying $f$ entrywise to $\mM_{1:k}$ as follows:
\begin{align*}
    f\bullet (\mM_1,\dotsc, \mM_k)[i,j]\bydef \begin{cases}
        \frac{f(\sqrt{\dim}\mM_1[i,j], \dotsc, \sqrt{\dim} \mM_k[i,j])}{\sqrt{\dim}}&\text{if }i\neq j\\
        0&\text{if }i=j
    \end{cases}.
\end{align*} 
When a function $f$ is applied entrywise to a matrix in the above way, we refer to $f$ as an \emph{entrywise denoiser}. 
\end{itemize}
\end{definition}
Our motivation for studying estimators obtained by applying entrywise and spectral denoising steps comes from the observation that many natural iterative algorithms for the matrix denoising problem estimate $\rX$ by alternating between entrywise and spectral denoising steps. The entrywise denoising step exploits information about the output channel $\nu(\cdot \mid \cdot)$, while the spectral denoising step exploits information about $\mu$, the signal matrix's eigenvalue spectrum. Some examples include:
\begin{itemize}
    \item For the additive noise channel introduced in \Cref{ex:additive-noise}, if one has prior information that the signal matrix has rank $M$ (say, $M = \theta \dim$ for some $\theta \in (0,1)$), a natural estimator is the regularized maximum likelihood estimator, with the nuclear norm penalty (which induces sparsity in eigenvalues):
    \begin{align} \label{eq:poisson-reg-mle}
        \hat{\rX} \bydef  \argmin_{\mX \in \R^{\dim \times \dim}_{\sym}} \left( \frac{1}{\dim (\dim - 1)}  \sum_{i \neq j} \ell(\sqrt{\dim} \mX[i,j] , \sqrt{\dim} \rY[i,j]) \right) + \frac{\gamma}{\dim-1}  \sum_{i=1}^\dim |\lambda_i(\mX)|,
    \end{align}
    where for a symmetric matrix $\mX \in \R^{\dim \times \dim}_{\sym}$, $\lambda_{1:\dim}(\mX)$ denote the eigenvalues of $\mX$, $\gamma \geq 0$ denotes the regularization level, and $\ell: \R^2 \to \R$ denotes the negative log-likelihood for the channel: $\ell(x,y) \bydef - \ln \nu(y \mid x)$. Here, we overload the notation $\nu(\cdot\mid x)$ to denote both the distribution and its density with respect to the Lebesgue measure. A popular iterative algorithm to solve the optimization problem is the proximal gradient method, which generates iterates $(\hat{\rX}_t)_{t \in \N}$ according to the update rule (see, e.g., \citep[Corollary 28.9]{bauschke2020correction}):
    \begin{align*}
        \hat{\rX}_{t+1} & = \mathrm{sthres}_{\gamma \eta} \left( \hat{\rX}_t - \eta \cdot  \partial_x \ell \bullet(\rX_{t}, \rY) \right).
    \end{align*}
    In the above display, $\eta > 0$ denotes the step size, $\partial_x \ell$ denotes $x$-derivative of the negative log-likelihood, and $\mathrm{sthres}_{\gamma \eta}(\lambda) \bydef \mathrm{sign}(\lambda) \cdot (|\lambda| - \gamma \eta)_+$ denotes the soft-thresholding function. In particular, the proximal method alternates between entrywise and spectral denoising steps. 
    \item For the random geometric graph model in \Cref{ex:rgm}, the signal matrix $\rX$ is sampled from a Wishart prior, so one can write the posterior distribution of $\rX$ given $\rY$ as:
    \begin{align} \label{eq:rgm-post}
        \pi(\diff X \mid \rY) \propto \exp\left( - \sum_{i < j} \ell(\sqrt{\dim} \mX[i,j], \sqrt{\dim} \rY[i,j]) + \frac{M - N - 1}{2} \cdot \ln \det(\mX) - \frac{\sqrt{M\dim}}{2} \cdot \Tr[\mX] \right) \cdot \ind_{X \succeq 0},
    \end{align}
    where $\ell(x,y): \R \times \{0,1\}$ denotes the negative log-likelihood for the Bernoulli channel with the logistic link from \Cref{ex:rgm}:
    \begin{align*}
        \ell(x,y) \bydef \ln(1 + e^{b (x-\tau)}) -  b(x-\tau)y.
    \end{align*}
    When the aspect ratio $\theta \bydef \tfrac{M}{\dim} > 1$, a natural algorithm to sample from the posterior distribution in \eqref{eq:rgm-post} is the proximal gradient Langevin algorithm \citep[Algorithm 2]{durmus2019analysis}, which generates $(\hat{\rX}_t)_{t \in \N}$ according to the update rule:
    \begin{align*}
        \hat{\rX}_{t+1} & = \mathrm{\psi}_{\eta} \left( \hat{\rX}_t - \eta \cdot  \partial_x \ell \bullet(\hat{\rX}_{t}, \rY) + \sqrt{2\eta} \cdot \rZ_t \right),
    \end{align*}
    where $(\rZ_t)_{t \in \N}$ are a collection of independent $\GOE{\dim}$ matrices, $\eta > 0$ is a step-size parameter, and $\psi_\eta: \R \to (0,\infty)$ is the proximal function:
    \begin{align*}
        \psi_\eta(\lambda) \bydef \argmin_{\gamma > 0} \left(\gamma\sqrt{\theta}   - (\theta-1) \ln(\gamma) + \frac{(\gamma - \lambda)^2}{2\eta} \right).
    \end{align*}
\end{itemize}
In this paper, we take inspiration from these practical algorithms and study a class of simple estimators $\hat{\rX}_1, \hat{\rX}_2, \hat{\rX}_3$ of the form:
\begin{align} \label{eq:3-steps-algo}
    \hat{\rX}_1 = f_1 \bullet (\rY), \quad \hat{\rX}_2 = \psi(\hat{\rX}_1), \quad \hat{\rX}_3  = f_2 \bullet (\hat{\rX}_2, \rY),
\end{align} 
where $f_1: \R \to \R, f_2: \R^2 \to \R$ are two entrywise denoisers and $\psi: \R \to \R$ is a spectral denoiser. We will analyze these estimators in the high-dimensional limit $\dim \rightarrow \infty$ from a random matrix theory perspective and determine the optimal choices for these denoisers.  Our analysis requires the following regularity assumptions on these denoisers. 
\begin{assumption}\label{assump:denoisers} \begin{enumerate}[(a)]
    \item The spectral denoiser $\psi: \R \to \R$ is a compactly supported continuous function.
    \item The entrywise denoisers $f_1: \R \to \R, f_2: \R^2 \to \R$  are Lipschitz continuous. 
    \item The entrywise denoiser $f_1$ is centered to satisfy $\E f_1(\ry)=0$ when $\rx\sim\gauss{0}{1}$ and $\ry\mid \rx\sim \nu(\cdot\mid \rx).$
\end{enumerate} 
\end{assumption}

\section{Main Results}
\subsection{Warmup: The 1-Step Estimator}  Analyzing the estimation error of the 1-step estimator $\hat{\rX}_1 \bydef f_1 \bullet(\rY)$ requires analyzing the limit of the joint empirical distribution of the off-diagonal entries of $(\rX, \rY)$ in the Wasserstein-2 sense (see, e.g., \citep[Definition 6.8 and Theorem 6.9]{villani2021topics}), which we define below.
\begin{definition}[Convergence of Empirical Entry Distribution of Random Matrices]\label{def:conv-entry} Let $(\rA_1, \rA_2, \dotsc, \rA_k)$ be a collection of $\dim \times \dim$ matrices. We say that the joint empirical entry distribution of $(\rA_1, \dotsc, \rA_k)$ converges to the law of $k$ real-valued random variables $(\ra_1, \dotsc, \ra_k)$ in Wasserstein-2 distance if for any continuous test function $h: \R^k \to \R$ which satisfies the quadratic growth condition $|h(a)| \leq C (1 + \|a\|^2)$ for all $ a \in \R^k$ for some constant $C \in [0,\infty)$, we have: 
\begin{align} \label{eq:W2conv-test}
    \lim_{\dim \rightarrow \infty} \E \left[ \frac{1}{\dim(\dim-1)} \sum_{i \neq j} h(\sqrt{\dim} \rA_1[i,j], \dotsc, \sqrt{\dim} \rA_k[i,j]) \right] & = \E h(\ra_1, \dotsc, \ra_k).
\end{align}
We use the shorthand notation $(\rA_1, \dotsc, \rA_k) \wc (\ra_1, \dotsc, \ra_k)$ to denote convergence in the above sense. If \eqref{eq:W2conv-test} holds for any polynomial function $h:\R^k \to \R$, we say that the empirical entry distribution of $(\rA_1, \dotsc, \rA_k)$ converges in moments to $(\ra_1, \dotsc, \ra_k)$, which we denote using the notation $(\rA_1, \dotsc, \rA_k) \momc (\ra_1, \dotsc, \ra_k).$
\end{definition}
The rationale behind studying the limiting empirical entry distribution of $(\rX,\rY)$ comes from observing that if we can show that $(\rX, \rY) \wc (\rx,\ry)$ for some pair of random variables $(\rx,\ry)$, we immediately obtain a formula for the limiting estimation error for the 1-step estimator. Indeed, we have:
\begin{align*}
    \frac{\E\|\rX - f_1 \bullet(\rY) \|_{\fr}^2}{\dim} & = \E\left[ \frac{1}{\dim} \sum_{i=1}^\dim \rX[i,i]^2 \right] +  \E\left[ \frac{1}{\dim^2} \sum_{i\neq j} (\sqrt{\dim} \rX[i,j] - f_1(\sqrt{\dim} \rY[i,j]))^2 \right].
\end{align*}
We will show that \Cref{assump:signal} guarantees that the diagonal entries of $\rX$ are asymptotically negligible, so the first term vanishes. Since $(\rX, \rY) \wc (\rx,\ry)$, we can apply \eqref{eq:W2conv-test} with the test function $h(x,y) = (x-f_1(y))^2$ to conclude that the second term converges to $\E |\rx - f_1(\ry)|^2$, which gives us a formula for the limiting estimation error. The following proposition identifies the distribution of the limiting random variables $(\rx,\ry)$ and formalizes this argument. 
\begin{proposition}\label{prop:step1} We have $(\rX, \rY) \wc (\rx, \ry),$ where $\rx \sim \gauss{0}{1}$ and $\ry \mid\rx \sim \nu(\cdot \mid \rx)$. Moreover, the asymptotic estimation error of the 1-step estimator $\hat{\rX}_1 \bydef f_1 \bullet (\rY)$ is given by:
\begin{align} \label{eq:step1-lim-error}
    \lim_{\dim \rightarrow \infty}  \frac{\E \| \hat{\rX}_1 - \rX \|_{\fr}^2 }{\dim} & = \E | f_1(\ry) - \rx|^2.
\end{align}
\end{proposition}
\paragraph{Optimal Choice for the Entrywise Denoiser $f_1$.} One consequence of \Cref{prop:step1} is that it suggests a natural choice for the entrywise denoiser in the first step, namely the one that minimizes the limiting estimation error on the RHS of \eqref{eq:step1-lim-error}. This minimization problem has an explicit solution: 
\begin{align} \label{eq:f1-explicit}
    f_1^\star \in \arg\min_{f_1} \E | f_1(\ry) - \rx|^2 \iff f_1^\star(\ry) \explain{a.s.}{=} \E[\rx\mid\ry], \quad \text{ where } \rx \sim \gauss{0}{1}, \; \ry\mid\rx \sim \nu(\cdot \mid \rx). 
\end{align}
Any such $f_1^\star$ is a valid choice for the entrywise denoiser in the first step, provided that it satisfies the regularity conditions in \Cref{assump:denoisers}. 
\subsection{The 2-Step Estimator} 
Next, we characterize the limiting estimation error of the 2-step estimator $\hat{\rX}_2 \bydef \psi( f_1 \bullet(\rY))$. This will require studying the overlap measure of the two random matrices $(\rX, f_1\bullet(\rY))$, introduced in the definition below. This definition is due to \citet{bai2007}. The importance of the overlap measure for matrix denoising problems was highlighted in the works of \citet{ledoit2011eigenvectors} and \citet{bun2016rotational} (see \citet{potters2020first} for a textbook treatment of these results). We also refer the reader to \citet{fevrier2024free} for a free-probabilistic perspective on the overlap measure. 
\begin{definition}[Spectral Measure and Overlap Measure] For a symmetric matrix $\mA \in \R^{\dim \times \dim}$, its spectral measure, denoted as $\mu_{\mA}$, is a probability measure on $\R$ and is defined as:
\begin{align*}
    \mu_{\mA} \bydef  \frac{1}{\dim} \sum_{i=1}^\dim \delta_{\lambda_i(\mA)},
\end{align*}
where $\lambda_{1:\dim}(\mA)$ denote the eigenvalues of $\mA$. For two symmetric matrices $\mA, \mB \in \R^{\dim \times \dim}$, the overlap measure of $\mA, \mB$, denoted as $\mu_{\mA, \mB}$, is a probability measure on $\R^2$ and is defined as:
\begin{align*}
    \mu_{\mA, \mB} \bydef \frac{1}{\dim} \sum_{i,j=1}^\dim \ip{u_i(\mA)}{u_j(\mB)}^2 \delta_{(\lambda_i(\mA), \lambda_j(\mB))},
\end{align*}
where $\{(\lambda_i(\mA), u_i(\mA)): i \in [\dim]\}$ and $\{(\lambda_i(\mB), u_i(\mB)): i \in [\dim]\}$ denote the eigenvalue-eigenvector pairs of $\mA,\mB$. \looseness=-1
\end{definition}

The following lemma collects some elementary properties of the overlap measure. 

\begin{lemma} \label{lem:overlap-measure-prop} Let $\mA,\mB$ be two symmetric $\dim \times \dim$ matrices. 
\begin{enumerate}[(a)]
\item If $(\rs,\rt) \sim \mu_{\mA, \mB}$, then the marginal distributions of $\rs, \rt$ are $\rs \sim \mu_{A}$ and $\rt \sim \mu_{B}$.
    \item For any two functions $h_1,h_2: \R \to \R$, 
    \begin{align*}
        \frac{\ip{h_1(\mA)}{h_2(\mB)}}{\dim} & = \int_{\R^2} h_1(s) h_2(t) \diff\mu_{\mA,\mB}(s,t), \quad \frac{\|h_1(A) - h_2(B) \|_{\fr}^2}{\dim} = \int_{\R^2} (h_1(s) - h_2(t))^2 \diff\mu_{\mA,\mB}(s,t).
    \end{align*}
\end{enumerate}
\end{lemma}
\begin{proof} For the first claim, we use the definition of the overlap measure $\mu_{\mA,\mB}$ to observe that the joint probability mass function of $(\rs, \rt) \sim \mu_{\mA,\mB}$ is given by:
\begin{align*}
    \P(\rs = \lambda_i(\mA), \rt = \lambda_j(\mB)) & = \frac{\ip{\vu_i(\mA)}{\vu_j(\mB)}^2}{\dim} \quad \forall \; i,j \in [\dim],
\end{align*}
from which we can readily obtain the probability mass function of $\rs$ by marginalization:
\begin{align*}
    \P(\rs = \lambda_i(\mA)) & = \frac{1}{\dim}\sum_{j=1}^\dim \ip{\vu_i(\mA)}{\vu_j(\mB)}^2 = \frac{\|\vu_i(\mA)\|^2}{\dim} = \frac{1}{\dim} \quad \forall \; i \in [\dim],
\end{align*}
which implies $\rs \sim \mu_{\mA}$. An analogous argument shows $\rt \sim \mu_{\mB}$. To prove the first identity stated in item (b), we simply consider the eigendecompositions of $\mA,\mB$, from which we readily obtain the formula:
\begin{align*}
    \frac{\ip{h_1(\mA)}{h_2(\mB)}}{\dim} &= \frac{1}{\dim} \ip{ \sum_{i=1}^\dim h_1(\lambda_i(\mA)) \cdot  u_i(\mA) u_i(\mA)^\top}{ \sum_{j=1}^\dim h_2(\lambda_j(\mB)) \cdot u_j(\mB) u_j(\mB)^\top  }  \nonumber \\
    & =   \frac{1}{\dim} \sum_{i,j=1}^\dim h_1(\lambda_i(\mA)) \cdot h_2(\lambda_j(\mB)) \cdot  \ip{u_i(\mA)}{u_j(\mB)}^2  
    = \int_{\R^2} h_1(s) h_2(t) \diff\mu_{\mA, \mB}(s,t).
\end{align*}
The second identity in item (b) is proved analogously. 
\end{proof}
The overlap measure plays an important role in this paper since the estimation error of the 2-step estimator $\hat{\rX}_2 \bydef \psi( f_1 \bullet(\rY))$ can be written in terms of the overlap measure of $(\rX, \rF_1 \bydef f_1 \bullet(\rY))$ using  \Cref{lem:overlap-measure-prop}(b) stated above:
\begin{align*}
    \frac{\|\rX - \psi(\rF_1)\|_{\fr}^2}{\dim} = \int_{\R^2} (s-\psi(t))^2 \diff\mu_{\rX, \rF_1}(s,t).
\end{align*}
Hence, analyzing the asymptotic estimation error of the 2-step estimator $\hat{\rX}_2$ boils down to analyzing the asymptotics of the overlap measure of $(\rX, \rF_1)$. For this asymptotic analysis, we will use the following notion of convergence for random measures. 
\begin{definition}[Wasserstein-2 Convergence in Probability]\label{def:Wass-rand-meas} A sequence of possibly random probability measures $\rchi_\dim$ on $\R^k$ converges in probability with respect to the Wasserstein-2 distance ($\calW_2$ distance)  to a non-random probability measure $\chi$ on $\R^k$ as $\dim \rightarrow \infty$ if for any continuous test function $h:\R^k \to \R$ which satisfies the quadratic growth condition $|h(x)| \leq C(1+\|x\|^2) $ for all $ x \in \R^k$ for some $C \in (0,\infty)$, we have:
\begin{align} \label{eq:weak-conv-P}
    \int_{\R^k} h(x) \diff \rchi_\dim(x)  \pc \int_{\R^k} h(x) \diff \chi(x) \quad \text{ as } \dim \rightarrow \infty. 
\end{align}
We use the notation $\rchi_\dim \wc \chi$ to denote this mode of convergence.
\end{definition}
\paragraph{A Gaussian Equivalence Result.} The following theorem provides a Gaussian equivalence result which shows that the limiting overlap measure of $(\rX, \rF_1 \bydef f_1\bullet(\rY))$ is identical to the limiting overlap measure of $(\rX, \rho \rX + \sigma \rZ)$ for some suitable choice of $(\rho,\sigma),$ where $\rZ \sim \GOE{\dim}$ is a GOE matrix sampled independently of $\rX$. The overlap measure of the Gaussian equivalent model $(\rX, \rho \rX + \sigma \rZ)$ is much easier to analyze because it does not involve an entrywise nonlinear function, which breaks the problem's rotational invariance. 

\begin{figure}[H]
    \centering
    \includegraphics[width=0.83\linewidth]{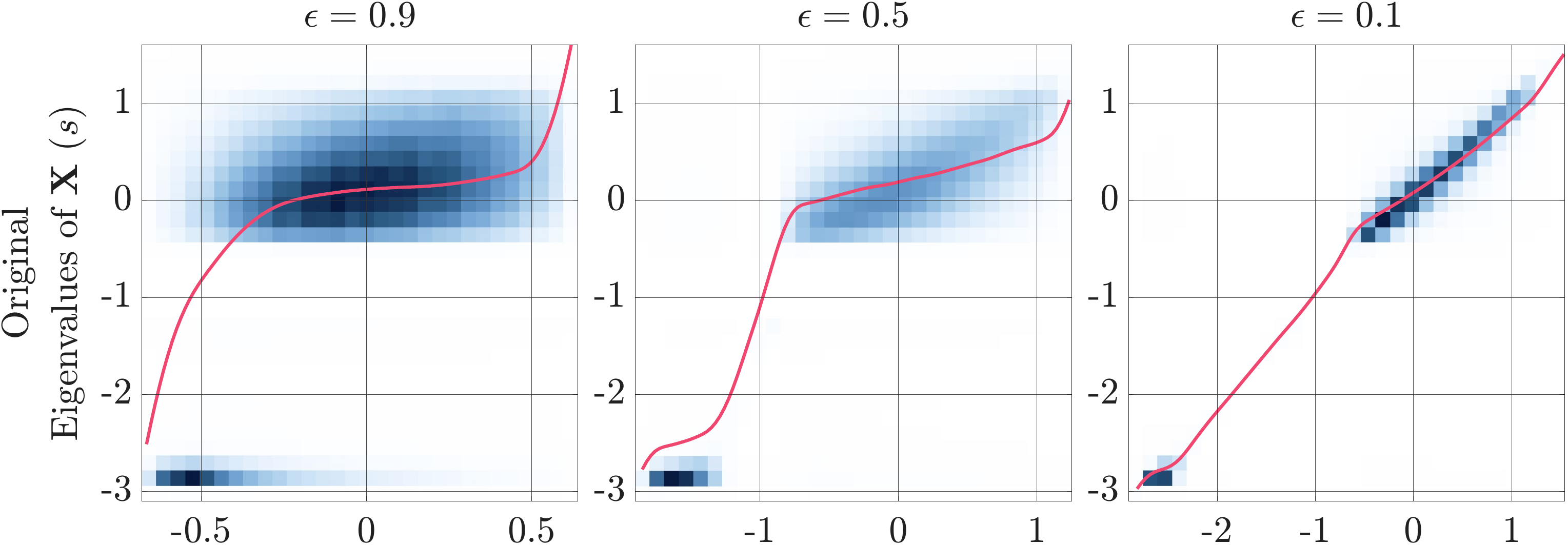}\\
    \includegraphics[width=0.83\linewidth]{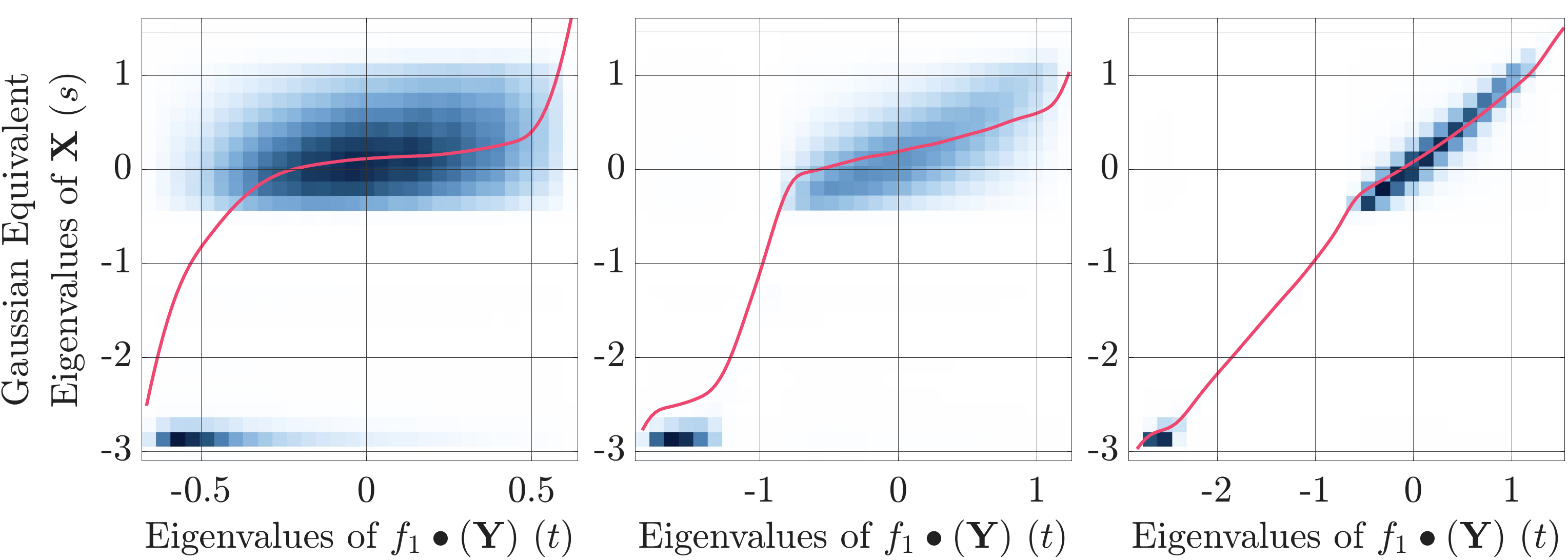}
    \caption{Overlap measures of $(\rX, f_1 \bullet(\rY))$ (top) and its Gaussian equivalent $(\rX, \rho(f_1) \cdot  \rX + \sigma(f_1) \cdot \rZ)$ (bottom) when the observed matrix $\rY$ is sampled from the erasure channel (\Cref{ex:erasure}) with $\nu(\cdot \mid x) = (1-\epsilon) \delta_x + \epsilon \delta_0$ for $\epsilon \in \{0.9, 0.5, 0.1\}$. As the missingness probability $\epsilon$ decreases the overlap measure concentrates around the function $t \mapsto \psi^\star(t)$  plotted in red, suggesting that $\rX$ can be reliably recovered from $f_1 \bullet(\rY)$ using $\psi^\star$ as the spectral denoiser. This function is the optimal spectral denoiser introduced  in \eqref{eq:psi-explicit}.}
    \label{fig:GaussEquiv}
\end{figure}

\begin{theorem} \label{thm:step2} Let $\rZ \sim \GOE{\dim}$ be a GOE matrix, sampled independently of $\rX$. Then, the overlap measures of $(\rX, f_1 \bullet(\rY))$ and $(\rX, \rho(f_1) \cdot  \rX + \sigma(f_1) \cdot \rZ)$ converge in probability with respect to the $\calW_2$ distance to the same limiting overlap measure as $\dim \rightarrow \infty$, where $\rho(f_1), \sigma(f_1)$ are defined as:
\begin{align*}
    \rho(f_1)  \bydef \E[\rx f_1(\ry)], \quad   \sigma^2(f_1) \bydef \E f_1^2(\ry) - \rho^2(f_1), \quad \text{where } \rx \sim \gauss{0}{1},\; \ry \mid \rx \sim \nu(\cdot \mid \rx).
\end{align*}
\end{theorem}
\Cref{fig:GaussEquiv} illustrates this Gaussian equivalence by visualizing the overlap measure of $(\rX, f_1\bullet(\rX))$ and the Gaussian equivalent $(\rX, \rho(f_1) \cdot \rX + \sigma(f_1) \cdot \rZ)$. 
\paragraph{Related Prior Work.} A key source of inspiration behind this result comes from the work of \citet{speicher2024entrywise}, which shows that for any (suitably centered) polynomial function  $f:\R \to \R$, the limiting spectral measures of $f \bullet(\rX)$ and $\rho(f) \cdot \rX + \sigma(f) \cdot \rZ$ are identical, where $\rho(f),\sigma(f)$ are defined analogously as in \Cref{thm:step2}. Analyzing the matrix denoising problem requires extending their result in two important ways. First, the 1-step estimator $f_1 \bullet(\rY)$ is not a deterministic entrywise polynomial function of $\rX$, but rather a more complicated, non-polynomial, randomized entrywise function of $\rX$. Furthermore, analyzing the estimation error for the 2-step estimator requires information beyond the spectral measure of $f_1\bullet(\rY)$, which is provided by the overlap measure of $(\rX, f_1 \bullet(\rY))$. \citet{speicher2024entrywise} derive their result using the Weingarten calculus (see \citep{collins2022weingarten} for a survey), which provides a combinatorial formula for the joint moments of the entries of a uniformly random orthogonal matrix. We develop an alternative route to prove such results by formalizing the statistical physics approach of \citet{maillard2019high}, which analyzes the joint moments of the entries of a rotationally invariant matrix by differentiating the spherical integrals studied by \citet{guionnet2005fourier}.    

\paragraph{Analysis of the Gaussian Equivalent Model.} \Cref{thm:step2} shows that in the high-dimensional limit, the error of the 2-step estimator $\hat{\rX}_2 \bydef \psi(f_1 \bullet (\rY))$ in estimating $\rX$ is identical to the estimation error in an equivalent matrix denoising problem with Gaussian noise, where one seeks to estimate the signal $\rX$ based on the observation $\rY_{\effgauss} \bydef \rho \rX + \sigma \rZ$, using the estimator $\psi(\rY_{\effgauss})$. \citet{bun2016rotational,potters2020first}, and \citet{fevrier2024free} study exactly this equivalent Gaussian problem. The following fact collects their results and some well-known results in random matrix theory \citep{biane1997free,anderson2010introduction} that will be useful for our analysis. To state this fact, we first recall the definition of the Hilbert transform.

\begin{definition}[see, e.g., \citep{poltoratski2010hilbert}] For any compactly supported probability measure $\chi$ on $\R$, the Hilbert transform $\calH_\chi: \R \to \R$ of $\chi$ is defined as:
\begin{align*}
    \calH_\chi(x) \bydef \lim_{\epsilon \rightarrow 0} \Re\left[\frac{1}{\pi}  \int_{\R} \frac{\diff \chi(\lambda)}{x + i \epsilon  - \lambda} \right],
\end{align*}
where $i \bydef \sqrt{-1}$ and $\Re(\cdot)$ represents the real part of a complex number. The limit in the display above exists for Lebesgue almost every $x \in \R$.
\end{definition}

\begin{fact}[\citep{biane1997free,bun2016rotational,potters2020first,fevrier2024free}] \label{fact:RMT} Let $\rX$ be a signal matrix which satisfies \Cref{assump:signal} with limiting spectral measure $\mu,$ and let $\rZ \sim \GOE{\dim}$ denote a GOE matrix sampled independently of $\rX$. For any $\rho \in \R$ and $\sigma > 0$ which do not change with $\dim$:
\begin{enumerate}[(a)]
    \item The spectral measure $\mu_{\sigma \rZ}$ of $\sigma \rZ$ converges to  $\SC{\sigma}$, the semicircle distribution with support $[-2\sigma, 2 \sigma]$, which has the following density with respect to the Lebesgue measure:
    \begin{align*}
        \frac{\diff \SC{\sigma}}{\diff t}(t) & = \frac{\sqrt{4 \sigma^2 - t^2}}{2\pi \sigma^2} \cdot \ind_{ t\in [-2\sigma, 2 \sigma]}. 
    \end{align*}
    This convergence holds in the sense that for any continuous and polynomially bounded test function $h:\R \to \R$:
    \begin{align} \label{eq:W-all}
        \plim_{\dim \rightarrow \infty} \int_{\R} h(t) \diff \mu_{\sigma \rZ}(t) &=  \lim_{\dim \rightarrow \infty} \E\left[\int_{\R} h(t) \diff \mu_{\sigma \rZ}(t)  \right] = \int_{\R} h(t) \diff \SC{\sigma}(t).
    \end{align}
    \item The spectral measure of $\rho \rX + \sigma \rZ$ converges to a compactly supported measure called the free additive convolution of $\mu_{\rho}$ and $\SC{\sigma}$, denoted by $\mu_\rho \boxplus \SC{\sigma}$, where $\mu_{\rho}$ denotes the limiting spectral measure of $\rho \rX$ and $\SC{\sigma}$ denotes the semi-circle distribution with support $[-2\sigma, 2 \sigma]$. This convergence holds in the same sense as \eqref{eq:W-all}.
    \item The overlap measure $\mu_{\rX, \rho \rX +  \sigma \rZ}$ converges to a compactly supported measure on $\R^2$, denoted by $\ov{\rho}{\sigma}$, in the sense that for any continuous and polynomially bounded test function $h:\R^2 \to \R$:
    \begin{align*}
       \plim_{\dim \rightarrow \infty}  \int_{\R^2} h(s,t) \diff \mu_{\rX, \rho \rX + \sigma \rZ}(s,t) & = \lim_{\dim \rightarrow \infty} \E\left[ \int_{\R^2} h(s,t) \diff \mu_{\rX, \rho \rX + \sigma \rZ}(s,t) \right] = \int_{\R^2} h(s,t) \diff \ov{\rho}{\sigma}(s,t).
    \end{align*}
    \item The limiting overlap measure $\mu_{\rho, \sigma}$ satisfies the following properties:
   \begin{enumerate}[(i)] \item  If $(\rs,\rt) \sim \ov{\rho}{\sigma}$, then the marginal distributions of $\rs, \rt$ are given by $\rs \sim \mu$ and $ \rt \sim \mu_\rho \boxplus \SC{\sigma}$, where $\mu,\mu_{\rho}$ denote the limiting spectral measures of $\rX, \rho \rX$ respectively.  Moreover, 
   \begin{align*}
       \E[\rs \mid \rt] & = \tfrac{1}{\rho} \cdot (\rt - 2 \pi \sigma^2  \cdot \calH_{\mu_\rho \boxplus \SC{\sigma}}(\rt) ),
   \end{align*}
   where $\calH_{\mu_\rho \boxplus \SC{\sigma}}$ denotes the Hilbert transform of $\mu_\rho \boxplus \SC{\sigma}$, which is a continuous function. 
    \item If $\rho_\pol \rightarrow \rho \in \R$ and $\sigma_\pol^2 \rightarrow \sigma^2 \in [0,\infty)$ as $\pol \rightarrow \infty$, then $\ov{\rho_n}{\sigma_n} \rightarrow \ov{\rho}{\sigma}$ and $\mu_{\rho_\pol} \boxplus \SC{\sigma_\pol}\rightarrow\mu_\rho \boxplus \SC{\sigma}$ in moments as $\pol \rightarrow \infty$. 
    \end{enumerate}
\end{enumerate}
\end{fact}

Combining \Cref{thm:step2} and \Cref{fact:RMT}(c) gives the following formula for the estimation error of the 2-step estimator.

\begin{corollary} \label{cor:step2}The asymptotic estimation error of the 2-step estimator $\hat{\rX}_2 \bydef  \psi(f_1 \bullet (\rY))$ is given by:
\begin{align*} 
   \plim_{\dim \rightarrow \infty}  \frac{ \| \rX - \hat{\rX}_2 \|_{\fr}^2}{\dim} =  \lim_{\dim \rightarrow \infty}  \frac{\E \|\rX- \hat{\rX}_2 \|_{\fr}^2}{\dim}& =   \int_{\R^2} ( s- \psi(t))^2 \diff\ov{\rho}{\sigma}(s,t),
\end{align*}
where $\rho\bydef\rho(f_1),\sigma\bydef\sigma(f_1)$ are as defined in \Cref{thm:step2}, and $\ov{\rho}{\sigma}$ denotes the limiting overlap measure from \Cref{fact:RMT}(c).
\end{corollary}
\begin{proof}
Let $\rZ \sim \GOE{\dim}$ be a GOE matrix sampled independently of $\rX$. We have,
\begin{align*}
    \plim_{\dim \rightarrow \infty}  \frac{ \|\hat{\rX}_2- \rX \|_{\fr}^2}{\dim}  \explain{(a)}{=} \plim_{\dim \rightarrow \infty}  \int_{\R^2} (\psi(t) - s)^2 \diff\ov{\rX}{f_1 \bullet (\rY)}(s,t) &\explain{(b)}{=} \plim_{\dim \rightarrow \infty}  \int_{\R^2} (\psi(t) - s)^2 \diff\ov{\rX}{\rho \rX + \sigma \rZ}(s,t) \\
    & \explain{(c)}{=} \int_{\R^2} (\psi(t) - s)^2 \diff\ov{\rho}{\sigma}(s,t),
\end{align*}
where in step (a), we expressed the estimation error in terms of the overlap measure of $(\rX, f_1\bullet(\rY))$ (\Cref{lem:overlap-measure-prop}(b)), in step (b) we appealed to the Gaussian equivalence principle from \Cref{thm:step2}, and in step (c) we used the formula for the limiting measure of $(\rX, \rho \rX + \sigma \rZ)$ from \Cref{fact:RMT}(c). Moreover, since the spectral denoiser $\psi$ is compactly supported (\Cref{assump:denoisers}) and $\|\rX\|_{\op}$ is assumed to be bounded (\Cref{assump:signal}), the estimation error $\|\hat{\rX}_2- \rX \|_{\fr}^2/\dim$ is a bounded random variable. Hence, by the dominated convergence theorem,
\begin{align}\label{eq:step2-lim-error}
    \lim_{\dim \rightarrow \infty}  \frac{\E \|\hat{\rX}_2- \rX \|_{\fr}^2}{\dim}& =   \int_{\R^2} (s-\psi(t))^2 \diff\ov{\rho}{\sigma}(s,t). 
\end{align}
\end{proof}
\paragraph{Optimal Choice for Spectral Denoiser $\psi$.} One consequence of \Cref{cor:step2} is that it suggests a natural choice for the spectral denoiser $\psi$, namely the one that minimizes the limiting estimation error on the RHS of \eqref{eq:step2-lim-error}. This minimization problem has an explicit solution: 
\begin{align} \label{eq:psi-explicit}
    \psi^\star \in \arg\min_{\psi} \int_{\R^2} (s-\psi(t))^2 \diff\ov{\rho}{\sigma}(s,t) \iff \psi^\star(\rt) &\; \explain{a.s.}{=} \; \E[\rs\mid\rt], \quad \text{where } (\rs,\rt) \sim \ov{\rho}{\sigma} \nonumber\\
    &\; \explain{\Cref{fact:RMT}(d)}{=} \; \tfrac{1}{\rho} \cdot (\rt - 2 \pi \sigma^2  \cdot \calH_{\mu_\rho \boxplus \SC{\sigma}}(\rt) ).
\end{align}
Any such $\psi^\star$ is a valid choice for the spectral denoiser, provided it satisfies the regularity conditions in \Cref{assump:denoisers}. Implementing this optimal spectral denoiser requires estimating the Hilbert transform $\calH_{\mu_\rho \boxplus \SC{\sigma}}$ from the observed matrix $\rY$. Since $\mu_\rho \boxplus \SC{\sigma}$ is the marginal distribution of the limiting overlap measure of $(\rX, f_1 \bullet(\rY))$ (see \Cref{fact:RMT}(d)), $\mu_\rho \boxplus \SC{\sigma}$ can be seen as the limiting spectral measure of $f_1\bullet(\rY)$. Hence, one can hope to estimate this Hilbert transform empirically from the eigenvalues of $f_1\bullet(\rY)$. Indeed, \citet{ledoit2020analytical} have proposed a nonparametric estimator for the Hilbert transform of the limiting spectral measure of a matrix, which we use in our numerical experiments; see \Cref{app:implementation} in the appendix for details.
\subsection{The 3-Step Estimator} 
\begin{figure}[H]
    \centering
    \includegraphics[width=0.6\linewidth]{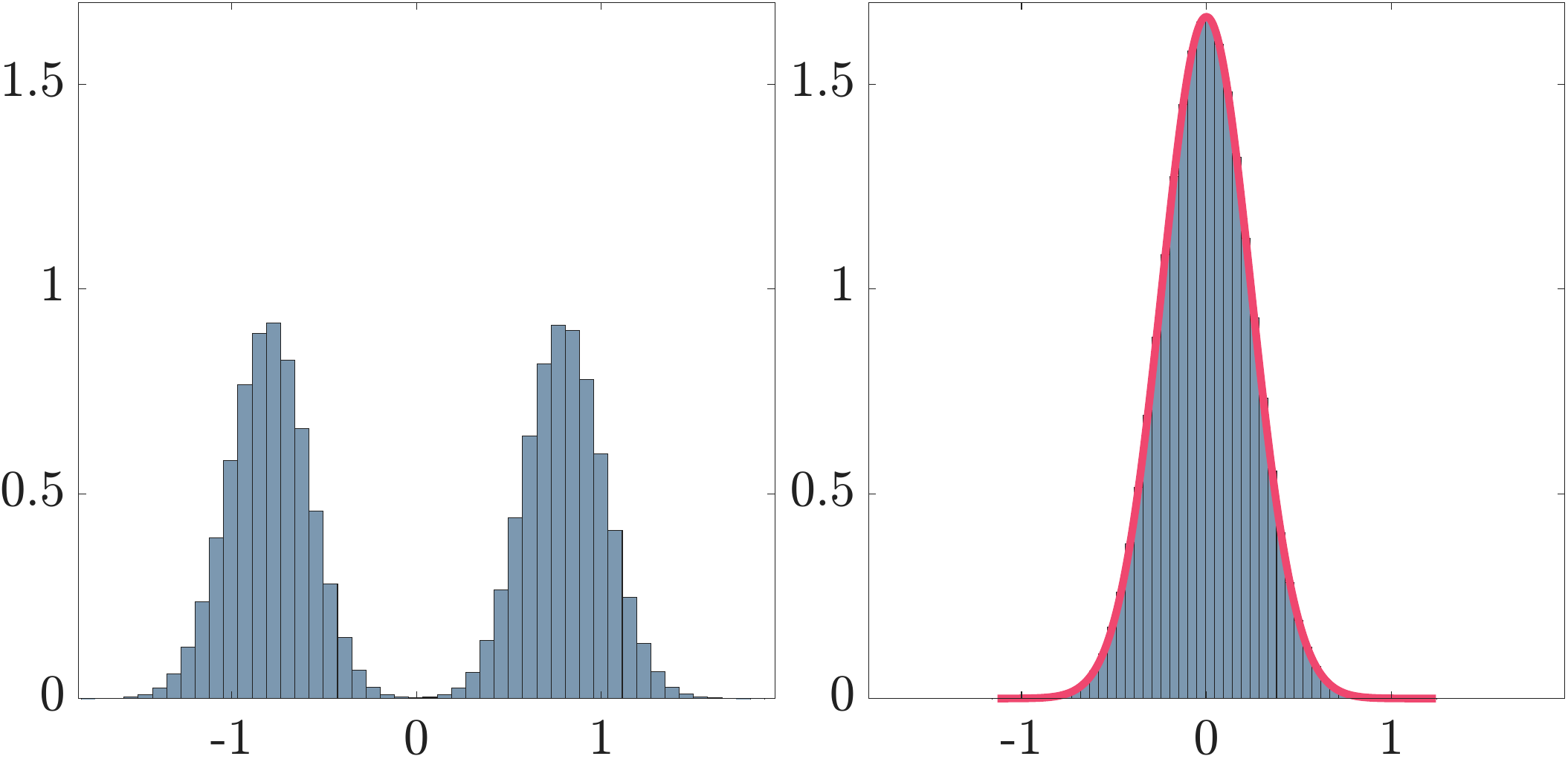}
    \caption{Histogram of off-diagonal entries of $\sqrt{\dim}\hat{\rX}_2$ (left) and $\sqrt{\dim}\hat{\rX}_2^{(\mathrm{db})}$ (right) generated using the optimal estimators $f_1^\star$ and $\psi^\star$ for Example 3 with $\tau=0.$ The red curve in the right-hand plot represents the limit empirical entry distribution of $\hat{\rX}_2^{(\mathrm{db})}$ from \Cref{thm:step3}.}
    \label{fig:debiased}
\end{figure}

Recall that the 3-step estimator ${f}_2 \bullet (\hat{\rX}_2, \rY)$ is obtained by applying an entrywise denoiser to $(\hat{\rX}_2, \rY)$. Analyzing the estimation error of the 3-step estimator requires understanding the joint empirical entry distribution of the random matrices $(\rX, \hat{\rX}_2, \rY)$. As depicted in the left-hand plot of \Cref{fig:debiased}, the empirical entry distribution of the matrix $\hat{\rX}_2$ can be complicated. To address this issue, we will construct a debiased 2-step estimator $\hat{\rX}_2^{\mathrm{(db)}}$ as follows:
\begin{align} \label{eq:debiasing-step}
    \hat{\rX}_2^{\mathrm{(db)}}\bydef \hat{\rX}_2 - \alpha \mI_\dim -  \beta f_1\bullet(\rY)
\end{align}
for some $\alpha,\beta\in\R.$ In the following theorem, we show that with a suitable choice of the debiasing coefficients $\alpha, \beta$, the limiting entry distribution of $\hat{\rX}_2^{\mathrm{(db)}}$ can be made Gaussian (see the right-hand plot of \Cref{fig:debiased} for an illustration) and the joint empirical entry distribution of $(\rX, \rY,  \hat{\rX}_2^{\mathrm{(db)}})$ also has a simple characterization. This will allow us to obtain a simple formula for the asymptotic estimator error of the 3-step estimator. Since the debiasing step in \eqref{eq:debiasing-step} is invertible in the sense that one can recover the off-diagonal entries of the 2-step estimator $\hat{\rX}_2$ from $(\hat{\rX}_2^{\mathrm{(db)}}, \rY),$ we will find it convenient to view
the 3-step estimator $\hat{\rX}_3$ as a function of $(\hat{\rX}_2^{\mathrm{(db)}},\rY)$ rather than $(\hat{\rX}_2,\rY).$ Hence, with a slight abuse of notation, in the remainder of the paper we let $\hat{\rX}_3 \bydef f_2 \bullet(\hat{\rX}_2^{\mathrm{(db)}},\rY).$

\begin{theorem} \label{thm:step3} Let $\alpha, \beta, \Sigma$ be defined as:
\begin{align*}
    \alpha \bydef \int_{\R} \psi(t) \diff \mu_\rho \boxplus \SC{\sigma}(t), \quad   \beta \bydef \frac{1}{\sigma^2}\int_{\R^2} \psi(t) (t-\rho s)\diff\mu_{\rho,\sigma}(s,t), \\ \mSigma \bydef \frac{1}{\rho} \int_{\R} \begin{bmatrix} \rho & {t(\psi(t)  - \beta t)}  \\ {t(\psi(t) - \beta t)} & \rho (\psi(t) - \alpha - \beta t)^2 \end{bmatrix} \diff \mu_\rho \boxplus \SC{\sigma}(t),   
\end{align*}
where $\rho\bydef \rho(f_1),\sigma\bydef\sigma(f_1)$ are as defined in \Cref{thm:step2}.  Then, we have:
\begin{align*}
    (\rX, \hat{\rX}_2^{\mathrm{(db)}} \bydef \hat{\rX}_2 - \alpha \mI_\dim - \beta f_1\bullet(\rY), \rY) \wc (\rx, \tilde{\rx}, \ry), \quad \text{ where } (\rx, \tilde{\rx}) \sim \gauss{0}{\Sigma},\; \ry \mid (\rx, \tilde{\rx}) \sim \nu(\cdot \mid \rx).
\end{align*}
Moreover, the asymptotic estimation error of the 3-step estimator $\hat{\rX}_3 \bydef f_2(\hat{\rX}_2^{\mathrm{(db)}}, \rY)$ is given by:
\begin{align} \label{eq:step3-lim-error}
    \lim_{\dim \rightarrow \infty}  \frac{\E \| \hat{\rX}_3 - \rX \|_{\fr}^2 }{\dim} & =\E | f_2(\tilde{\rx}, \ry) - \rx|^2.
\end{align}
\end{theorem}
\paragraph{Optimal Choice for Entrywise Denoiser $f_2$.} \Cref{thm:step3} suggests a natural choice for the entrywise denoiser $f_2$, namely the one that minimizes the limiting estimation error on the RHS of \eqref{eq:step3-lim-error}. This minimization problem has an explicit solution: 
\begin{align*} 
    f_2^\star \in \arg\min_{f_2} \E | f_2(\tilde{\rx}, \ry) - \rx|^2 \iff f_2^\star(\tilde{\rx},\ry) &\; \explain{a.s.}{=} \; \E[\rx\mid\tilde{\rx}, \ry],  \text{ where } (\rx, \tilde{\rx}) \sim \gauss{0}{\Sigma},\; \ry \mid (\rx, \tilde{\rx}) \sim \nu(\cdot \mid \rx). 
\end{align*}
Any such $f_2^\star$ is a valid choice for the spectral denoiser, provided it satisfies the regularity conditions in \Cref{assump:denoisers}. 

\paragraph{Data-Driven Estimation of $(\alpha,\beta,\mSigma)$.} Implementing this optimal entrywise denoiser requires estimating the debiasing coefficient $\beta$ and the covariance $\mSigma$ from the observed matrix $\rY$. The following lemma constructs data-driven estimates of these quantities. 
\begin{lemma}\label{lem:beta-Sigma} If spectral denoiser $\psi: \R \to \R$ is continuously differentiable, then the estimators:
\begin{align*}
     \hat{\ralpha} \bydef \frac{\Tr \psi(\rF)}{\dim} , \;  \hat{\rbeta}  \bydef\sum_{i,j=1}^\dim \frac{\psi^{[1]}(\lambda_i(\rF), \lambda_j(\rF))}{\dim^2},  \; \hat{\rSigma} \bydef \frac{1}{\rho\dim }\begin{bmatrix} \rho \dim & \ip{\rF}{\psi(\rF) -    \hat{\rbeta}\rF} \\ \ip{\rF}{\psi(\rF)  - \hat{\rbeta}\rF} &  \rho \|\psi(\rF) - \hat{\ralpha} \mI_\dim -\hat{\rbeta}\rF \|_{\fr}^2 \end{bmatrix}
\end{align*}
are consistent estimators for $(\alpha, \beta, \Sigma)$ in the sense that $(\hat{\ralpha}, \hat{\rbeta}, \hat{\rSigma}) \pc (\alpha, \beta, \mSigma)$ as $\dim \rightarrow \infty$. In the above display, $\rF \bydef f_1\bullet(\rY),$ and $\psi^{[1]}:\R^2 \to \R$ denotes the first divided difference of $\psi$:
\begin{align*}
\psi^{[1]}(s,t)\bydef\begin{cases}
        \frac{\psi(s)-\psi(t)}{s-t}&\text{if }s\neq t\\
        \psi'(s)&\text{if }s= t
    \end{cases}\quad \forall\;s,t\in\R.
\end{align*}
\end{lemma}
\subsection{Simulations} 
\begin{figure}[H]
    \centering
    \includegraphics[width=0.99\linewidth]{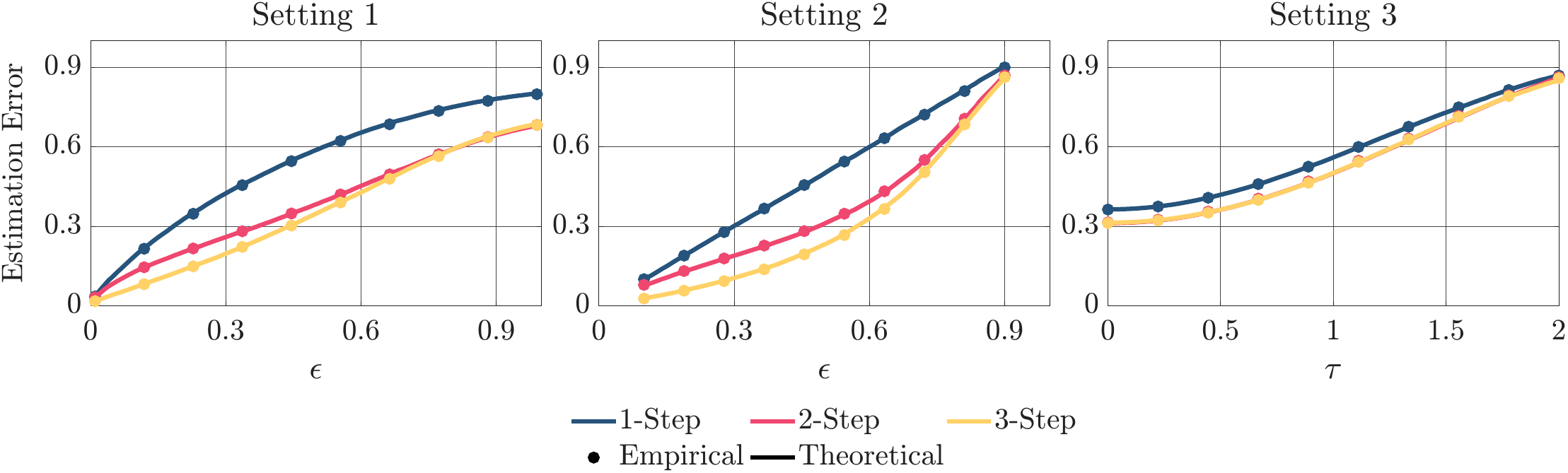}
    \caption{Estimation error of 1-step, 2-step, and 3-step estimators with optimal choices of the entrywise and spectral denoisers for Settings 1-3 described above.}
    \label{fig:ee}
\end{figure}

In \Cref{fig:ee}, we compare the empirical performance (plotted using circular markers) of the 1-step (blue), 2-step (red), and 3-step (yellow) estimators  with our theoretical predictions (plotted using a solid line) in three settings:
\begin{description}
    \item[Setting 1: Gaussian Noise with Outliers.] This is the setting described in \Cref{ex:additive-noise} with noise channel $\nu(\cdot \mid x) = (1-\epsilon) \cdot \gauss{x}{0.1^2} + \epsilon \cdot \gauss{x}{2^2}$. We plot the estimation error as a function of the fraction of outliers $\epsilon$.  
    \item[Setting 2: Erasure Channel.] This is the setting described in \Cref{ex:erasure} with the noise channel $\nu(\cdot \mid x) = (1-\epsilon) \cdot \delta_{x} + \epsilon \delta_0$. We plot the estimation error as a function of the missingness probability $\epsilon$. \looseness=-1
     \item[Setting 3: Hard Random Geometric Graph Model.] This is the setting described in \Cref{ex:rgm} with the noise channel $\nu(\cdot \mid x) = \delta_0$ if $x < \tau$ and $\nu(\cdot \mid x) = \delta_1$ if $x > \tau$. We set the aspect ratio as $\theta = 1$. Here, we plot the estimation error as a function of the threshold $\tau$. 
\end{description}
In each setting, we used data-driven estimates of the optimal choices of the entrywise and spectral denoisers. For Settings 1 and 2, we use a synthetic rotationally invariant signal matrix constructed using the eigenvalue spectrum of the 1000 Genomes similarity matrix (\Cref{fig:spectrum}). In Setting 3, we use the similarity matrix derived from standard Gaussian latent vectors, as discussed in \Cref{ex:rgm} (with $M = \dim$).  See \Cref{app:implementation} in the appendix for more details on our implementation. 
\section{Random Matrix Theory Results} \label{sec:RMT}
Our statistical results are derived from two random matrix theory results describing the behavior of scalar and matrix-valued polynomials of the normalized signal matrix $\rW$ obtained from the rotationally invariant signal matrix $\rX$ as follows:
\begin{align} \label{eq:normalized-signal}
    \rW \bydef \frac{\rX - \tfrac{\Tr[\rX]}{\dim}\cdot \mI_\dim}{\sqrt{ \tfrac{\Tr[\rX^2]}{\dim}- \left(\tfrac{\Tr[\rX]}{\dim} \right)^2}}.
\end{align}
This normalization ensures that $\Tr[\rW] = 0$ and $\Tr[\rW^2] = \dim$. We call a rotationally invariant matrix that satisfies these conditions a normalized rotationally invariant matrix, defined below.
\begin{definition}[Normalized Rotationally Invariant Matrix] \label{def:normalized-inv} A symmetric random matrix $\rW \in \R^{\dim \times \dim}$ is a normalized rotationally invariant matrix if its eigendecomposition is given by $\rW = \rO \diag(\bar{\lambda}_{1:\dim}) \rO^\top$, where:
\begin{enumerate}[(a)]
    \item The eigenvector matrix $\rO \sim \unif{\O(\dim)}$ is a uniformly random orthogonal matrix. 
    \item The eigenvalues $\bar{\lambda}_{1:\dim}$ are deterministic and satisfy:
    \begin{align*}
        \limsup_{\dim \rightarrow \infty} \max_{i\in [\dim]} |\bar{\lambda}_i| < \infty, \quad \frac{1}{\dim} \sum_{i=1}^\dim \bar{\lambda}_i =0, \quad \frac{1}{\dim} \sum_{i=1}^\dim \bar{\lambda}_i^2 =1.
    \end{align*}
    Moreover, the empirical spectral measure $\frac{1}{\dim}\sum_{i=1}^{\dim}\delta_{\bar{\lambda}_i}$ converges in moments to some limiting spectral measure $\mu$.
\end{enumerate}
\end{definition}
\begin{remark} Recall from \Cref{assump:signal} that the limiting spectral measure of the signal matrix $\rX$ was denoted by $\mu$. Since the signal matrix $\rX$ already satisfied the requirements $\Tr[\rX]/\dim \rightarrow 0$ and $\Tr[\rX^2]/\dim \rightarrow 1$ (\Cref{assump:signal}), so the limiting spectral measure of $\rW$ is also $\mu$, which is why we overload the notation for the limiting spectral measure in \Cref{assump:signal} and \Cref{def:normalized-inv}. 
\end{remark}
We will also need to introduce the following definition of a centered function, which we use throughout this paper. \looseness=-1
\begin{definition} A function $f: \R^k \to \R$ is said to be centered if $\E_{\rz \sim \gauss{0_k}{\mI_k}}[f(\rz)] = 0$. 
\end{definition}

\paragraph{Organization of This Section.} After a suitable polynomial approximation, proving our statistical results on the asymptotic estimation errors of the first and second step estimators boils down to analyzing  the asymptotic behavior of scalar (real-valued) polynomial functions of the normalized signal $\rW$. On the other hand, characterizing the entry distribution of the 3-step estimator requires analyzing matrix-valued polynomial functions of $\rW$. Because of the permutation symmetry in the problem, these polynomials are invariant  to permuting the rows and columns of $\rW$. This section is devoted to presenting our random matrix theory results on the asymptotic behavior of such permutation-invariant polynomials and is organized as follows.
\begin{itemize}
    \item In \Cref{sec:prelim-prob}, we introduce a convenient basis for permutation-invariant scalar polynomials called scalar graph polynomials, which were first studied by \citet{male2020traffic}. We also introduce their matrix-valued generalization called matrix graph polynomials, introduced in the recent work of \citet{gorini2026universality}. 
    \item In \Cref{sec:scalar-graph-results}, we state our result characterizing the asymptotic behavior of scalar graph polynomials. 
    \item In \Cref{sec:matrix-graph-results}, we state our results on the limiting entry distribution of matrix graph polynomials. 
\end{itemize}
Our characterizations of the asymptotic properties of scalar and matrix graph polynomials are stated in terms of the free cumulants of $\mu$, the limiting spectral measure of $\rW$. We recall the definition of free cumulants below, for the reader's convenience. 

\begin{definition}[$R$-Transform and Free Cumulants; see, e.g., {\citep[Theorem 17]{mingo2017free}}] \label{def:R-transform} Let $\mu$ be a probability measure on $\R$, whose support is contained in the interval $[-r,r]$ for some finite $r>0$. The $R$-transform of $\mu$, denoted by $\calR_{\mu},$ is an analytic function on $\{z \in \C: |z| < \tfrac{1}{6r}\}$ which satisfies:
\begin{align*}
    \calS_\mu \left( \calR_{\mu}(z)+ \frac{1}{z} \right)=z \quad \forall \; |z|\in\left(0, \frac{1}{6r} \right),
\end{align*}
where $\calS_\mu$ denotes the Stieltjes transform of $\mu$:
    \begin{align*}
        \calS_\mu(z)\bydef\int\frac{\diff\mu(\lambda)}{z-\lambda}\quad \forall \;  z \in \C\backslash\mathrm{supp}(\mu).
    \end{align*}
For any $z \in \C$ with $|z| < \tfrac{1}{6r}$, $\calR_\mu$ has the convergent power series expansion $\calR_\mu(z)  = \sum_{\ii=1}^\infty \frcum_i(\mu)z^{i-1}$, where the coefficients $\{\frcum_i(\mu): i \in \N\}$ are called the free cumulants of $\mu$.
\end{definition}

\subsection{Preliminaries} \label{sec:prelim-prob}

\subsubsection{Scalar Graph Polynomials and Traffic Distributions} To introduce scalar graph polynomials, we will need to recall some basic definitions from graph theory. 
\begin{definition}[Graphs] \label{def:graphs}\begin{itemize} 
\item A graph  $G$ is specified using a finite set of vertices $V(G)$ and a finite set of edges $E(G)$. The edges are undirected, and each edge $e \in E(G)$ connects two vertices. We allow graphs to have multi-edges (a collection of two or more edges incident on the same pair of vertices) and self-loops (edges whose two ends are incident on the same vertex). We denote the set of all graphs by $\graphs$.  
\item We use $\cc(G)$ to denote the number of connected components of $G$.  
\item For an edge $e \in E(G)$, $\partial_G(e)$  denotes the multiset consisting of the two vertices it is incident on (so if $e$ is a self-loop on a vertex $v$, $\partial_G(e) = \{v,v\}$). Analogously, the multiset of edges incident on a vertex $v$ is denoted by $\partial_G(v)$ (so if $v$ has a self-loop $e$, two copies of $e$ appear in $\partial_G(v)$).  When the graph is clear from the context, we omit the subscript and use the shorthands $\partial e, \partial v$ for $\partial_G(e),\partial_G(v),$ respectively. 
\item For a vertex $v \in V(G)$, we use $\deg{G}{v} = |\partial_G (v)|$ to denote the number of edges incident on $v$. When the graph is clear from the context, we omit the subscript and use the shorthand $\degs{v}.$  A graph is called even if all of its vertices have even degrees. We use $\evengraphs$ to denote the set of all even graphs.
\item We say that $H$ is a subgraph of $G$, denoted as $H \subset G$, if $E(H) \subset E(G)$ and $V(H) = \bigcup_{e \in E(H)} \partial_G 
(e)$. Equivalently, $H$ is  obtained by deleting all edges not present in $E(H)$ from $G$, and then removing all zero-degree vertices from the resulting graph.
\item We say that a graph $H$ is a restriction of $G$, denoted by $H \subset_r G,$ if $E(H) \subset E(G)$ and $V(H) = V(G)$. Equivalently, $H$ is formed by deleting a subset of edges from $G$, while retaining all of the vertices. 
\end{itemize}
\end{definition}
Scalar graph polynomials, introduced by \citet{male2020traffic}, form a convenient basis for permutation-invariant scalar-valued polynomial functions of a collection of matrices. 
\begin{definition}[Scalar Graph Polynomials, Traffic distribution, and $\star$-Distribution \citep{male2020traffic}] \label{def:scalar-graph-pol} Let $(\mA_1, \mA_2, \dotsc, \mA_k)$ be a collection of $\dim \times \dim$ symmetric matrices. Let $G$ be a graph, and let $\omega: E(G) \to [k]$ be an indexing function which associates each edge $e \in E(G)$ with the matrix $\mA_{\omega(e)}$.
\begin{itemize}
\item The scalar graph polynomial $\grTr{G,\omega}{\mA_1, \dotsc, \mA_k}$ is defined as:
\begin{align*}
    \grTr{G,\omega}{\mA_1, \dotsc, \mA_k} \bydef \frac{1}{\dim^{\cc(G)}}\sum_{\phi: V(G) \hookrightarrow [\dim]} \prod_{ \substack{e \in E(G) \\ \partial e = \{u,v\}}} \mA_{\omega(e)}[\phi(u), \phi(v)],
\end{align*}
where the sum is over all \emph{injective}  vertex labeling functions $\phi: V(G) \hookrightarrow [\dim]$ (we use $\hookrightarrow$ to denote injective functions). When $k = 1,$ which corresponds to having a single input matrix $\mA_1$, we often omit explicitly indicating the trivial indexing function (which assigns index $1$ to each edge) and simply use the notation $\grTr{G}{\mA_1}$ to denote the corresponding scalar graph polynomial.
\item We say that a collection of $\dim \times \dim$ random symmetric matrices $(\rA_1, \dotsc, \rA_k)$ has a limiting traffic distribution if the following limits exist and are identical:
\begin{align} \label{eq:lim-tf-existance}
  \lim_{\dim \rightarrow \infty}  \E \grTr{G,\omega}{\rA_1, \dotsc, \rA_k} & = \plim_{\dim \rightarrow \infty}  \grTr{G,\omega}{\rA_1, \dotsc, \rA_k} \quad \forall \;  G \in \graphs, \; \omega: E(G) \to [k],
\end{align}
where $\plim$ denotes the limit in probability.  If the above holds only for even graphs $G \in \evengraphs$, then we say that the collection $(\rA_1, \dotsc, \rA_k)$ has a limiting $\star$-distribution. 
\item  We say that two collections of $\dim \times \dim$ random symmetric matrices $(\rA_1, \dotsc, \rA_k)$ and $(\rA_1^\prime, \dotsc, \rA_k^\prime)$ have the same limiting traffic distribution (or are equivalent in traffic distribution), denoted using the notation $(\rA_1, \dotsc, \rA_k) \tfeq (\rA_1^\prime, \dotsc, \rA_k^\prime),$ if both collections have a limiting traffic distribution and satisfy:
\begin{align} \label{eq:tf-eq}
  \lim_{\dim \rightarrow \infty}  \E\grTr{G,\omega}{\rA_1, \dotsc, \rA_k} & = \lim_{\dim \rightarrow \infty}  \E \grTr{G,\omega}{\rA_1', \dotsc, \rA_k'} \quad \forall \;  G \in \graphs, \; \omega: E(G) \to [k].
\end{align}
 If \eqref{eq:tf-eq} holds only for even graphs $G \in \evengraphs$, then we say that $(\rA_1, \dotsc, \rA_k)$ and $(\rA_1^\prime, \dotsc, \rA_k^\prime)$ have the same limiting $\star$-distribution (or are equivalent in $\star$-distribution), which we denote using the notation $(\rA_1, \dotsc, \rA_k) \stareq (\rA_1^\prime, \dotsc, \rA_k^\prime)$.
\end{itemize}
\end{definition}

It turns out that if two collections of random matrices have the same traffic or $\star$-distribution, they have identical asymptotic ``behaviors'' in many statistical contexts. This is formalized in the following fact. 
\begin{fact}[\citep{male2020traffic,wang2024universality,gorini2026universality}] \label{fact:application} Let $(\rA_1, \rA_2, \dotsc, \rA_k)$ and $(\rA_1^\prime, \rA_2^\prime, \dotsc, \rA_k^\prime)$ be two collections of $\dim \times \dim$ random symmetric random matrices.
\begin{enumerate}
    \item[(a)] Suppose that $(\rA_1, \dotsc, \rA_k) \stareq (\rA_1^\prime, \dotsc, \rA_k^\prime)$. Then for any non-commutative polynomial $q(a_1, \dotsc, a_k)$ in the indeterminates $a_1, \dotsc, a_k$, we have:
    \begin{align} \label{eq:star-equiv-def-male}
       {\plim_{\dim \rightarrow \infty}} \frac{\Tr[q(\rA_{1:k})]}{\dim}  = {\lim_{\dim \rightarrow \infty}} \frac{\E\Tr[q(\rA_{1:k})]}{\dim} = {\plim_{\dim \rightarrow \infty}} \frac{\Tr[ q(\rA_{1:k}^\prime)]}{\dim} =  {\lim_{\dim \rightarrow \infty}} \frac{\E\Tr[q(\rA_{1:k}^\prime)]}{\dim}.
    \end{align}
    \item[(b)] Suppose that $(\rA_1,\dotsc, \rA_k) \tfeq (\rA_1^\prime,  \dotsc, \rA_k^\prime)$. Consider an iterative algorithm which takes as input a collection of $\dim \times \dim$ matrices $(\mM_1, \dotsc, \mM_k)$ and generates the iterates $\{\vv_t: t \in \N \} \in \R^\dim$ with initialization $v_1 = (1, \dotsc, 1)^\top$ according to the update rule:
    \begin{align} \label{eq:gfom}
    \vv_{t+1} & = \mM_{\omega(t)} \cdot f_t(v_1, \dotsc, v_{t}),
    \end{align}
    where at each iteration $t \in \N$, $\omega(t) \in [k]$ picks one of the matrices in the input collection $\{\mM_{1:k}\},$ and $f_t(v_1, \dotsc, v_{t}) \in \R^\dim$ denotes the vector obtained by applying a polynomial $f_t:\R^t \to \R$ entrywise to the previous iterates. If $\{\rv_t : t \in \N\}$ and $\{\rv_{t}^\prime: t \in \N\}$ denote the iterates generated by the algorithm on inputs $(\rA_1, \dotsc, \rA_k)$ and $(\rA_1^\prime, \dotsc, \rA_k^\prime),$ respectively, then for any $t \in \N$ and any polynomial $h:\R^t \to \R$, we have: 
    \begin{align} \label{eq:lln-gfom}
        {\plim_{\dim \rightarrow \infty}}  \frac{1}{\dim} \sum_{i=1}^\dim h(\rv_{1:t}[i])  & = {\lim_{\dim \rightarrow \infty}}  \frac{1}{\dim} \sum_{i=1}^\dim \E h(\rv_{1:t}[i]) = {\plim_{\dim \rightarrow \infty}}  \frac{1}{\dim} \sum_{i=1}^\dim h(\rv_{1:t}^\prime[i]) = {\lim_{\dim \rightarrow \infty}}  \frac{1}{\dim} \sum_{i=1}^\dim \E h(\rv_{1:t}^\prime[i]).
    \end{align}
\end{enumerate}
\end{fact}
\begin{proof} Item (a) is from \citep[Section 3.5]{male2020traffic}. Item (b) is from \citep[Claim 1.5]{gorini2026universality}, and a closely related result appears in \citep[Lemma 2.12]{wang2024universality}.\footnote{These references actually show convergence in expectation, but a straightforward modification of their arguments gives convergence in probability.} 
\end{proof}

\begin{remark} We note that our definition of $\star$-equivalence is slightly different from the one used by \citet{male2020traffic}, who takes \eqref{eq:star-equiv-def-male} as the definition and states our definition of $\star$-equivalence in \Cref{def:scalar-graph-pol} as a sufficient criterion for \eqref{eq:star-equiv-def-male}. 
\end{remark}

\paragraph{Applications of Traffic and $\star$-Distributions.} The $\star$-distribution is often useful if one is interested in analyzing the spectral measure $\mu_{\rQ}$ of a symmetric matrix $\rQ = q(\rA_1, \dotsc, \rA_k)$, where $q$ is a matrix polynomial of $(\rA_1, \rA_2, \dotsc, \rA_k)$ (such as $\rQ = \rA_1 \rA_2 \rA_1$). A commonly used strategy to show that $\mu_{\rQ}$ converges in expected moments to a limiting spectral measure involves computing:
\begin{align*}
    \lim_{\dim \rightarrow \infty} \E\left[ \frac{1}{\dim} \sum_{i=1}^\dim \lambda_i^\ell(\rQ)\right] = \lim_{\dim \rightarrow \infty} \frac{\E\Tr[q^{\ell}(\rA_1, \dotsc, \rA_k)]}{\dim} \quad \forall \; \ell \in \N.
\end{align*}
If the limiting $\star$-distribution of $(\rA_1, \dotsc, \rA_k)$ is identical to that of an easier-to-analyze collection of random matrices $(\rA_1^\prime, \dotsc, \rA_k^\prime)$, then \Cref{fact:application}(a) shows that analyzing the spectral measure of $\rQ$ boils down to analyzing the spectral measure of $\rQ^\prime \bydef q(\rA_1^\prime, \dotsc, \rA_k^\prime)$, which might be a much easier problem. Similarly, traffic distributions are useful when one is interested in analyzing the asymptotic behavior of iterative algorithms like gradient descent or approximate message passing algorithms, which can often be written in the form of \eqref{eq:gfom}. Analyzing the estimation error of the iterates generated by these algorithms boils down to computing limiting expectations such as those in \eqref{eq:lln-gfom}. For this reason, traffic distributions play an important role in several recent works analyzing the dynamics of iterative algorithms, either implicitly \citep{dudeja2023universality,fan2022approximate,dudeja2024spectral} or explicitly \citep{jones2024fourier,gorini2026universality}. In particular, \citet{wang2024universality}, \citet{jones2024fourier}, and \citet{gorini2026universality} were key sources of inspiration for this paper.  \looseness=-1

\subsubsection{Matrix Graph Polynomials}
Matrix graph polynomials provide a convenient basis for matrix-valued polynomial functions of a collection of matrices, which are equivariant to shuffling rows and columns of the matrices. The elements of this basis are indexed by bi-rooted graphs, defined below. 
\begin{definition}[Bi-rooted Graphs and Relevant Bi-Rooted Graphs]\label{def:bi-rooted} A bi-rooted graph is a graph $G$ with two distinct,  distinguished vertices which are designated as roots and are denoted by $\grt_1(G), \grt_2(G)$. A bi-rooted graph is called relevant if it is connected, its root vertices have odd degrees, and all non-root vertices have even degrees.  \looseness=-1
\end{definition}
The following definition, due to \citet{gorini2026universality}, introduces matrix graph polynomials.
\begin{definition}[Matrix Graph Polynomials \citep{gorini2026universality}]\label{def:matrix-graph-poly} Let $(\mA_1, \mA_2, \dotsc, \mA_k)$ be a collection of $\dim \times \dim$ symmetric matrices. Let $G$ be a relevant bi-rooted graph, and let $\omega: E(G) \to [k]$ be an indexing function which associates each edge $e \in E(G)$ with the matrix $\mA_{\omega(e)}$. The matrix graph polynomial $\grmat{G,\omega}{\mA_1, \dotsc, \mA_k} \in \R^{\dim \times \dim}$ is the matrix with off-diagonal entries:
\begin{align*}
    \grmat{G,\omega}{\mA_1, \dotsc, \mA_k}[i,j] \bydef \sum_{\substack{\phi: V(G) \hookrightarrow [\dim] \\ \phi(\grt_1(G)) = i \\ \phi(\grt_2(G)) = j}} \prod_{ \substack{e \in E(G) \\ \partial e = \{u,v\}}} \mA_{\omega(e)}[\phi(u), \phi(v)] \quad \forall \; i,j \in [\dim], \; i \neq j,
\end{align*}
where the sum is over all \emph{injective}  vertex labeling functions $\phi: V(G) \hookrightarrow [\dim]$ that satisfy the condition $\phi(\grt_1(G)) = i, \phi(\grt_j(G)) = j$. The diagonal entries of $\grmat{G,\omega}{\mA_1, \dotsc, \mA_k}$ are set to $0$.  When $k = 1,$ which corresponds to having a single input matrix $\mA_1$, we often omit explicitly indicating the trivial indexing function (which assigns index $1$ to each edge) and simply use the notation $\grmat{G}{\mA_1}$.
\end{definition}

\begin{remark} One can also study matrix graph polynomials corresponding to bi-rooted graphs which are not relevant in the sense of \Cref{def:bi-rooted}. We do not study such matrix graph polynomials since they do not play a role in this paper. Specifically, our analysis will only require analyzing matrix graph polynomials corresponding to bi-rooted graphs obtained by merging the vertices of a bi-rooted path graph (rooted at its starting and ending vertices) according to some partition, which is not permitted to merge the two root vertices. Since the path graph is connected and has odd-degree roots and even-degree non-root vertices, the bi-rooted graphs obtained after the vertex mergings will continue to satisfy the requirement.  
\end{remark}

\subsection{Traffic Distribution of Nonlinear Transforms of a Rotationally Inv. Matrix} \label{sec:scalar-graph-results} Our first main probabilistic result characterizes the limiting traffic distribution of a collection of matrices obtained by applying polynomial functions entrywise to a normalized rotationally invariant matrix, under certain orthogonality assumptions on the polynomials. To state this result, we first recall standard terminology and notations for graphs and partitions.  

\begin{definition}[Paths, Cycles, Cut Edges] \label{def:path-cycle-cutedge} \begin{itemize} \item A subset $S \subset E(G)$ is a path of length $k \in \N$ between two distinct vertices $a,b \in V(G)$ if $|S| = k$ and it is possible to order the edges in $S$ as $e_1, e_2, \dotsc, e_k$ for some vertices $u_{1:k-1}$ such that $\partial e_1 = \{a, u_1\}, \partial e_2 = \{u_1, u_2\}, \dotsc, \partial e_{k-1} = \{u_{k-2}, u_{k-1}\}, \partial e_k = \{u_{k-1},b\}$ and the vertices $a, u_1, \dotsc, u_{k-1}, b$ are all distinct.  On the other hand, if $a = b$ and the vertices $a, u_1, \dotsc, u_{k-1}$ are distinct, then $S$ is a simple cycle of length $k$. In this paper, we will refer to a simple cycle as a cycle, and all cycles refer to simple cycles. We use the notation $\cyc(G)$ to denote the set of all cycles in $G$.
\item An edge of a graph is a cut edge if removing it increases the number of connected components by $1$. Equivalently, an edge is a cut edge if it is not part of any cycle in the graph.  We use $\cutedges(G)$ to denote the set of all cut edges in a graph $G$.
\end{itemize}
\end{definition}
\begin{definition}[Partitions and Pairings] Let $S$ be a finite set.
\begin{itemize}
    \item A partition $\pi $ of $S$ is a set of non-empty disjoint subsets $\{B_1, B_2, \dotsc, B_k\}$ of $S$ which satisfy $\cup_{i=1}^k B_i = S$. The disjoint subsets $B_1, B_2, \dotsc, B_k$ are called the blocks of $\pi$.  We use $|\pi|$ to denote the number of blocks in a partition $\pi$ and $\calP(S)$ to denote the set of all partitions of $S$. 
    \item A partition $\pi$ of the set $S$ is called a pairing or a matching of $S$ if each block of $\pi$ consists of exactly two elements. We use $\calP_2(S)$ to denote the set of all pairings of $S$. 
\end{itemize}
\end{definition}
In addition, we will also need to introduce two special types of graphs called cactus and partial cactus graphs, which correspond to asymptotically non-negligible scalar graph polynomials. 
\begin{definition}[Partial Cactus and Cactus Graphs] \label{def:cactus} A graph $G$ is a partial cactus if each edge is part of at most one cycle in $G$. It is a cactus if each edge is part of exactly one cycle in $G$. 
\end{definition}

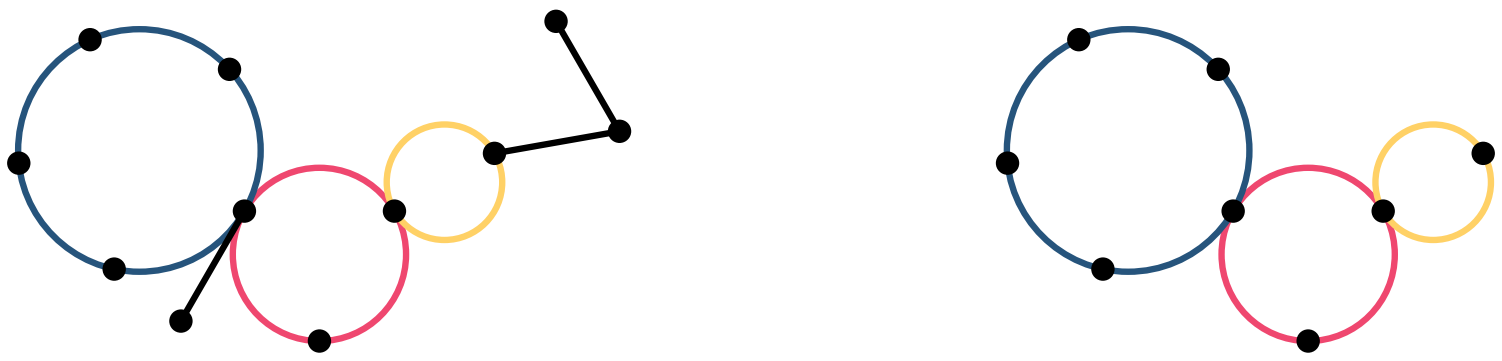
\begin{figure}[htbp]
\centering
\selectcolormodel{rgb}

\definecolor{gBlue}{rgb}{0.1490,0.3294,0.4863}
\definecolor{gRed}{rgb}{0.9373,0.2784,0.4353}
\definecolor{gYellow}{rgb}{1.0000,0.8196,0.4000}

\def\dotSize{4.4pt}
\def\panelStep{5.45}

\pgfmathsetmacro{\edgeLen}{
  min(1.20,(\linewidth-12pt)/8cm)
}

\pgfmathsetmacro{\blueRadius}{4.20*\edgeLen/(2*pi)}
\pgfmathsetmacro{\redRadius}{3*\edgeLen/(2*pi)}
\pgfmathsetmacro{\yellowRadius}{2*\edgeLen/(2*pi)}

\begin{tikzpicture}[
  line width=1.2pt,
  line cap=round,
  line join=round,
  dot/.style={
    circle,
    fill=black,
    draw=none,
    inner sep=0pt,
    outer sep=0pt,
    minimum size=\dotSize
  }
]

\foreach \i in {0,1}{

  \begin{scope}[shift={({\i*\panelStep*\edgeLen},0)}]

    \draw[gRed]
      (0,0) circle[radius=\redRadius cm];

    \coordinate (J) at (150:\redRadius);
    \coordinate (K) at (30:\redRadius);
    \coordinate (C) at (270:\redRadius);

    \path (J) ++(150:\blueRadius)
      coordinate (blueCenter);

    \draw[gBlue]
      (blueCenter) circle[radius=\blueRadius cm];

    \foreach \v/\ang in {
      B/42,
      A/114,
      E/186,
      D/258
    }{
      \path (blueCenter) ++(\ang:\blueRadius)
        coordinate (\v);
    }

    \path (K) ++(30:\yellowRadius)
      coordinate (yellowCenter);

    \draw[gYellow]
      (yellowCenter) circle[radius=\yellowRadius cm];

    \path (yellowCenter) ++(30:\yellowRadius)
      coordinate (T);

\ifnum\i=0

  \pgfmathsetmacro{\branchLen}{0.70*\edgeLen}

  \draw[black]
    (J) -- ++(240:\branchLen) coordinate (F);

  \draw[black]
    (T) -- ++(10:\branchLen) coordinate (I)
        -- ++(120:\branchLen) coordinate (H);

  \foreach \v in {F,I,H}{
    \node[dot] at (\v) {};
  }

\fi

    \foreach \v in {A,B,C,D,E,J,K,T}{
      \node[dot] at (\v) {};
    }

  \end{scope}

}
\end{tikzpicture}
\caption{Illustrations of a partial cactus (left) and a cactus (right). The cycles are differentiated by color, and the cut edges of the partial cactus in the left-hand panel are represented in black.}\label{fig:partial-cactus}
\end{figure}
Lastly, we define the (univariate) Hermite polynomials, which play an important role throughout this paper.
\begin{definition}[see e.g., \citep{o2014analysis}] The Hermite polynomials $\{H_i: i \in \N_0\}$ are the polynomial functions from $\R \to \R$, obtained by orthogonalizing (using the Gram-Schmidt process) the monomials $\{1, w, w^2, w^3, \dotsc \}$ with respect to the inner product $\ip{f}{g} \bydef \E[f(\rw) g(\rw)]$ where ${\rw \sim \gauss{0}{1}}$. In particular, for any $i,j \in \N_0$, $H_i: \R \to \R$ is a degree-$i$ polynomial and $\E[ H_i(\rw) H_j(\rw)] = 1$ if $i = j$ and is $0$ otherwise. The first few Hermite polynomials are $H_0(w) = 1, H_1(w) = w, H_2(w) = \frac{w^2-1}{\sqrt{2}}$. 
\end{definition}
We can now state our first main random matrix theory result. 
\begin{theorem} \label{thm:traffic} Let $\rW$ be a normalized rotationally invariant matrix with limiting spectral measure $\mu,$ and let $\rZ_1, \rZ_2, \dotsc, \rZ_k \explain{i.i.d.}{\sim} \GOE{\dim}$ be i.i.d. GOE matrices sampled independently of $\rW$. Consider centered polynomial functions $f_1, f_2, f_3, \dotsc, f_k: \R^{k+1} \to \R$ with:
\begin{align*}
    f_1(w, z_1, \dotsc, z_k) = H_1(w) = w, \quad f_2(w, z_1, \dotsc, z_k) = H_2(w) \quad \forall \; w, z_1, \dotsc, z_k\in \R,
\end{align*}
which satisfy the orthogonality constraints:
\begin{align} \label{eq:orthogonality}
    \E[ f_i(\rw, \rz_1, \dotsc, \rz_k) f_j(\rw,\rz_1, \dotsc, \rz_k)] = \begin{cases} 1 & \text{if } i = j \\ 0 & \text{if } i \neq j \end{cases}, \quad \text{ where } \rw,\rz_{1:k} \explain{i.i.d.}{\sim} \gauss{0}{1}.
\end{align}
Then, for any graph $G\in\calG$ and any indexing function $\omega: E(G) \to [k]$, the limit: $$\lim_{\dim \rightarrow \infty} \E \grTr{G,\omega}{f_1 \bullet(\rW, \rZ_{1:k}), \dotsc, f_k \bullet(\rW, \rZ_{1:k})}$$ exists and is finite. This limit is non-zero only if the graph $G$ satisfies the following requirements:
\begin{enumerate}[(a)]
    \item The graph $G$ is a partial cactus with no self-loops.
    \item Each cut edge $e \in E(G)$ satisfies $\omega(e) = 2$. 
    \item Any 2-cycle $C \in \cyc(G)$ with $C = \{e,e^\prime\}$ satisfies $\omega(e) = \omega(e^\prime)$.
    \item Any cycle $C \in \cyc(G)$ of length $|C| \geq 3$ satisfies $\omega(e) = 1$ for all $e \in C$.
\end{enumerate}
If the graph $G$ satisfies all of the above requirements, then:
\begin{align*} 
    \lim_{\dim \rightarrow \infty} \E \grTr{G,\omega}{f_1 \bullet(\rW, \rZ_{1:k}), \dotsc, f_k \bullet(\rW, \rZ_{1:k})} & = m(\cutedges(G)) \cdot \frcum_{4}^{\frac{|\cutedges(G)|}{2}}(\mu) \cdot \prod_{\substack{C \in \cyc(G) \\ |C| \geq 3}} \frcum_{|C|}(\mu),
\end{align*}
where $\{\frcum_{i}(\mu): i \in \N\}$ denote the free cumulants of $\mu$ and $m(\cutedges(G))$ denotes the number of ways to pair the cut edges of $G$ so that each pair of edges is incident on a common vertex:
\begin{align*}
    m(\cutedges(G)) \bydef | \{\pi \in \calP_2(\cutedges(G)) : \forall \; \{e,e^\prime\} \in \pi, |\partial e \cap \partial e^\prime| = 1  \}|.
\end{align*}
\end{theorem}
The above theorem characterizes the traffic distribution of $(f_{1} \bullet(\rW, \rZ_{1:k}), \dotsc, f_{k} \bullet(\rW, \rZ_{1:k}))$ in expectation. We complement this result with the following variance bound which guarantees that the scalar graph polynomials converge in probability to their limiting expectations. 
\begin{proposition}\label{prop:var} Under the setup of \Cref{thm:traffic}, for any graph $G$ and any indexing function $\omega:E(G) \to [k]$,  \begin{align*}
   \Var[ \grTr{G,\omega}{f_1 \bullet(\rW, \rZ_{1:k}), \dotsc, f_k \bullet(\rW, \rZ_{1:k})}] &\longrightarrow 0 \text{ and} \\
    \grTr{G,\omega}{f_1 \bullet(\rW, \rZ_{1:k}), \dotsc, f_k \bullet(\rW, \rZ_{1:k})}  &\pc \lim_{\dim \rightarrow \infty} \E[\grTr{G,\omega}{f_1 \bullet(\rW, \rZ_{1:k}), \dotsc, f_k \bullet(\rW, \rZ_{1:k})}].
\end{align*}
\end{proposition}
\paragraph{Connection to Prior Work.} Observe that since the first Hermite polynomial ($H_1(w) = w$) is the identity function, $H_1 \bullet (\rW)$ corresponds to the hollow matrix obtained by zeroing out the diagonal entries of the rotationally invariant matrix $\rW$. Hence, in the special case where $k=1$, \Cref{thm:traffic} provides the limiting traffic distribution of the normalized rotationally invariant matrix $\rW$ restricted to the off-diagonal entries. The limiting traffic distribution of rotationally invariant matrices was known from prior work \citep{maillard2019high,cebron2024traffic,gorini2026universality} (in fact, these works also consider the diagonal entries) and it was known that non-negligible scalar graph polynomials correspond to \emph{cactus graphs}. In this respect, \Cref{thm:traffic} extends these existing results by characterizing the limiting traffic distribution of  matrices obtained from entrywise transformation of the rotationally invariant matrices $(\rW, \rZ_{1:k})$. In the  setting, the non-negligible scalar graph polynomials correspond to \emph{partial cacti}, which can be viewed as a right generalization of cacti. Next, we discuss some important interpretations of \Cref{thm:traffic}. 
\paragraph{Gaussian Equivalence in Traffic Distribution.} An important feature of \Cref{thm:traffic} is that the limiting traffic distribution does not depend on the choice of functions $f_3, \dotsc, f_k$ provided they satisfy the constraints in \eqref{eq:orthogonality}. In particular, by applying \Cref{thm:traffic} with the following two valid choices of $f_{3:k}$ (both satisfy \eqref{eq:orthogonality}):
\begin{align*}
    f_i(w, g_1, \dotsc, g_k) = H_i(w) \quad \forall \; i \in \{3, 4, \dotsc, k\} \quad \text{ and } \quad f_i(w, g_1, \dotsc, g_k) = g_i \quad \forall \; i \in \{3, 4, \dotsc, k\},
\end{align*}
we obtain the following limiting traffic distribution equivalence:
\begin{align} \label{eq:gaussian-tf-eq}
    (H_1 \bullet(\rW), H_2 \bullet (\rW), \underbrace{H_3 \bullet(\rW), \dotsc, H_k \bullet(\rW)}_{\text{higher-order Hermite matrices}}) & \tfeq (H_1 \bullet(\rW), H_2 \bullet (\rW), \underbrace{H_1 \bullet(\rZ_3), \dotsc, H_1 \bullet(\rZ_k)}_{\text{i.i.d. hollow GOE matrices}}).
\end{align}
This shows that matrices obtained by applying the higher-order Hermite polynomials $H_3, H_4, \dotsc$ to $\rW$ effectively behave like independent hollow GOE matrices (with zeroed-out diagonals) in terms of their limiting traffic distributions, even though their entries are not independent. The same is not true for the lower-order Hermite matrices $H_1 \bullet (\rW)$ and $H_2 \bullet (\rW)$, which do not have the same limiting traffic distribution as hollow GOE matrices. 

\paragraph{Gaussian Equivalence in $\star$-Distribution.}
If one relaxes the notion of equivalence to $\star$-equivalence rather than traffic equivalence, one can obtain a Gaussian equivalence result for $H_2 \bullet(\rW)$  as well, as shown in the following corollary, which is obtained by specializing \Cref{thm:traffic} to even graphs (where all vertices have even degrees). 

\begin{corollary} \label{cor:star-gauss-eq}  Under the setup of \Cref{thm:traffic}, we have:
\begin{align} \label{eq:star-gauss-eq} (H_1\bullet(\rW), H_2 \bullet (\rW), f_3 \bullet(\rW, \rZ_{1:k}), \dotsc, f_k \bullet(\rW, \rZ_{1:k}))  & \stareq  (H_1 \bullet(\rW), H_1 \bullet(\rZ_2), \dotsc, H_1\bullet(\rZ_k))  \\ &\stareq (\rW, \rZ_2, \dotsc, \rZ_k).
\end{align}
\end{corollary}

The first equivalence in \eqref{eq:star-gauss-eq} shows that the matrices $H_{2} \bullet (\rW), f_3 \bullet(\rW, \rZ_{1:k}) \dotsc, f_{k} \bullet (\rW, \rZ_{1:k})$ can be replaced by i.i.d. hollow GOE matrices without changing their $\star$-distribution.  The second equivalence shows that zeroing out the diagonal entries does not change the limiting $\star$-distribution of $(\rW, \rZ_2, \dotsc, \rZ_k)$.  Applying \Cref{cor:star-gauss-eq} with $f_i(w, g_1, \dotsc, g_k) = H_i(w)$ for all $i \geq 2$  gives the equivalence:\begin{align} 
    (H_1 \bullet (\rW), H_2 \bullet (\rW), \dotsc, H_k \bullet(\rW)) & \stareq (\rW, \rZ_2, \dotsc, \rZ_k),
\end{align}
which shows that even the second-order Hermite matrix $H_2 \bullet (\rW)$ behaves like a GOE matrix, provided one relaxes the notion of equivalence to $\star$-equivalence. In particular, the first Hermite matrix $H_1 \bullet (\rW)$ is the only exception that is not $\star$-equivalent to a hollow GOE matrix. This is because the spectral measure of a hollow GOE matrix converges to the semicircle distribution $\SC{1}$, whereas the spectral measure of $H_1 \bullet (\rW)$ converges to $\mu$, which can be an arbitrary compactly supported probability measure on $\R$ (see  \Cref{def:normalized-inv}). 

\paragraph{Some Useful Consequences.} We will also find it helpful to record some useful consequences of \Cref{thm:traffic}. The first is the following corollary, which provides a Gaussian equivalence result for the limiting $\star$-distribution of the two random matrices:
\begin{align}
    (H_1 \bullet(\rW), \rF \bydef f\bullet(\rW, \rZ)),
\end{align}
where $\rW$ is a normalized rotationally invariant matrix, $H_1 \bullet(\rW)$ is the hollow matrix obtained by zeroing out the diagonal entries of $\rW$, $\rZ \sim \GOE{\dim}$ is a GOE matrix sampled independently of $\rW$, and $f: \R^2 \to \R$ is a centered polynomial function.
\begin{corollary} \label{ex:star-gauss-eq} Under the setup above, we have the $\star$-equivalence:
\begin{align*}
     (H_1 \bullet (\rW), \rF) & \stareq (\rW, \rho  \cdot \rW +   \sigma \cdot  \rZ), \quad \text{ where } \rho \bydef \E[\rw f(\rw,\rz)], \; \sigma^2 \bydef \E[f^2(\rw,\rz)] - \rho^2.
\end{align*}
In the above display, $\rw,\rz \explain{i.i.d.}{\sim} \gauss{0}{1}$. 
\end{corollary}
\begin{proof} Since the function $f: \R^2 \to \R$ does not satisfy the orthogonality conditions imposed in \Cref{thm:traffic} and \Cref{cor:star-gauss-eq}, we first decompose $f$ into a linear combination of the first two Hermite polynomials and an orthogonal remainder term:
\begin{align} \label{eq:f-decomp}
    f(w,z) & = \rho \cdot H_1(w) + \beta \cdot H_2(w) + \sqrt{v - \rho^2 - \beta^2} \cdot f^\perp(w,z) \quad \forall \; w,z \in \R, 
\end{align}
where:
\begin{align*}
    \rho = \E[H_1(\rw) f(\rw,\rz)], \; \beta = \E[H_2(\rw) f(\rw,\rz)], \; v = \E[f^2(\rw,\rz)], \; f^\perp(w,z) = \frac{f(w,z)  -  \rho \cdot H_1(w) - \beta \cdot H_2(w)}{\sqrt{v - \rho^2 - \beta^2}}. 
\end{align*}
By construction, $f^\perp$ satisfies the orthonormality requirement of \Cref{cor:star-gauss-eq}: 
\begin{align*}
    \E[ {f^\perp}^2(\rw,\rz)] = 1, \quad \E[H_1(\rw) f^\perp(\rw,\rz)] = \E[H_2(\rw) f^\perp(\rw,\rz)] = 0.
\end{align*}
Hence, by \Cref{cor:star-gauss-eq}, we obtain the following $\star$-equivalence:
\begin{align} \label{eq:cor-app}
(H_1 \bullet(\rW), H_2 \bullet(\rW), f^\perp \bullet(\rW, \rZ)) &\stareq (\rW, \rZ_1, \rZ_2),
\end{align}
where $\rZ_1, \rZ_2$ are i.i.d. $\GOE{\dim}$ matrices sampled independently of $\rW,\rZ$. From this, we can deduce a Gaussian equivalence for $(H_1 \bullet (\rW), f\bullet(\rW,\rZ))$ as follows:
\begin{align*} 
    (H_1 \bullet (\rW), f\bullet(\rW,\rZ)) & \explain{\eqref{eq:f-decomp}}{=} (H_1 \bullet (\rW), \rho H_1 \bullet(\rW) + \beta H_2 \bullet(\rW) + \sqrt{v- \rho^2 - \beta^2} \cdot f^\perp\bullet(\rW,\rZ)) \\
    & \stareq (\rW, \rho \cdot \rW + \beta \cdot \rZ_2 + \sqrt{v- \rho^2 - \beta^2} \cdot \rZ_3) \quad \text{ [by \eqref{eq:cor-app}]} \\
    & \explain{d}{=} (\rW, \rho  \cdot \rW +  \sqrt{v- \rho^2}\cdot  \rZ) \quad \text{ [since $\beta \cdot \rZ_2 + \sqrt{v- \rho^2 - \beta^2} \cdot \rZ_3 \explain{d}{=} \sqrt{v - \rho^2} \cdot \rZ$]},
\end{align*}
as claimed in the statement of the corollary. 
\end{proof}



By combining the orthogonal decomposition argument \eqref{eq:f-decomp} used above with \Cref{thm:traffic}, we can also derive an explicit formula for the limiting $\star$-distribution of  matrices $(\rF_1, \dotsc, \rF_k) \bydef (f_{1:k}\bullet(\rW, \rZ))$ obtained by applying centered polynomial functions $f_{1:k}: \R \to \R$ entrywise to a normalized rotationally invariant matrix $\rW$ and an independent $\GOE{\dim}$ matrix $\rZ$, without assuming these functions satisfy the orthogonality requirement in \Cref{thm:traffic}. This formula is presented in the following corollary and will play an important role in analyzing the limiting entry distribution of the 3-step estimator. 
\begin{corollary}\label{cor:F-lim} Under the setup above, the limiting $\star$-distribution of $(\rF_1, \dotsc, \rF_k)$  is given by: \looseness=-1
    \begin{align*}
        \grmom{G,\omega}{f_1, \dotsc, f_k}{\mu} &\bydef \lm \E \grTr{G,\omega}{\rF_{1:k}} = \begin{cases} \prod_{C \in \cyc(G)} \grmom{C,\omega}{f_1, \dotsc, f_k}{\mu} &\text{if $G$ is a cactus} \\  0&\text{if $G$ is not a cactus}   \end{cases}
    \end{align*}
    for any even graph $G \in \evengraphs$ and any indexing function $\omega:E(G) \to [k]$. In the above display, for a cycle $C \in \cyc(G)$, we define $\grmom{C,\omega}{f_1, \dotsc, f_k}{\mu}$ as:
    \begin{align*}
         \grmom{C,\omega}{f_1, \dotsc, f_k}{\mu} \bydef \begin{cases} \frcum_{|C|}(\mu) \cdot \prod_{e \in C} \E[\rw f_{\omega(e)}(\rw, \rz)] &  \text{if } |C| \geq 3 \\ \E[f_{\omega(e_1)}(\rw,\rz)f_{\omega(e_2)}(\rw,\rz)] &\text{if } C = \{e_1,e_2\} \text{ for some } e_1,e_2 \in E(G)
         \end{cases},
    \end{align*}
    where $\rw,\rz\explain{i.i.d.}{\sim}\gauss{0}{1}$ and $\{\frcum_{i}(\mu): i \in \N\}$ denote the free cumulants of $\mu$, the limiting spectral measure of $\rW$. \looseness=-1
\end{corollary}
\begin{remark} We will often refer to $\{\grmom{G,\omega}{f_{1:k}}{\mu}: G \in \evengraphs, \omega:E(G) \to [k]\}$ as the limiting graphical moments of the  matrices $(\rF_1, \dotsc, \rF_k)$. They are determined by $\mu$, the limiting spectral measure of $\rW$, and the polynomial functions $f_{1:k}: \R \to \R$ used to construct $\rF_{1:k}$, and our notation makes this dependence explicit. When dealing with a single  matrix $\rF_1 \bydef f_1\bullet(\rW, \rZ)$, we omit explicitly indicating the trivial indexing function (which assigns index $1$ to each edge) and simply use the notation $\{\grmom{G}{f_1}{\mu}: G \in \evengraphs\}$ to denote limiting graphical moments. 
\end{remark}

\subsection{Entry Distribution of Matrix Graph Polynomials} \label{sec:matrix-graph-results}
\paragraph{Setup.} Our next set of probabilistic results characterize the limiting entry distribution of matrix graph polynomials $\{\grmat{G}{\rF}\}$ in the  matrix $\rF \bydef f\bullet(\rW,\rZ)$ constructed by applying a centered polynomial $f: \R^2 \to \R$ entrywise to a normalized rotationally invariant matrix $\rW$ and an independent GOE matrix $\rZ$. This section characterizes the joint limiting entry distribution of $(\rW, \grmat{G_1}{\rF}, \dotsc, \grmat{G_k}{\rF})$ for an arbitrary collection of relevant bi-rooted graphs $G_1, \dotsc, G_k$. 
\paragraph{Correlation between Matrix Graph Polynomials.} As a first step towards characterizing the limiting entry distribution of matrix graph polynomials, we first compute the pairwise correlation between different matrix graph polynomials. To state this correlation formula, we need to introduce a few graph operations: disjoint unions of graphs, grafts of bi-rooted graphs, and graph quotients. 

\begin{definition}[Disjoint Unions and Grafts]\label{def:graph-union}  Let $G_1, G_2, \dotsc, G_k$ be a collection of graphs. \begin{itemize} \item 
We use $G_1 \sqcup G_2 \sqcup \dotsb \sqcup G_k$ to denote the disjoint union of $G_{1}, \dotsc, G_k$, whose vertex set and edge set are given by:
\begin{align*}
    V(G_1 \sqcup \dotsb \sqcup G_k) & = \bigsqcup_{i=1}^k V(G_i), \quad E(G_1 \sqcup\dotsb \sqcup G_k)  = \bigsqcup_{i=1}^k E(G_i),
\end{align*}
where $\sqcup$ indicates that the vertices and edges of $G_1, \dotsc, G_k$ are treated as distinct elements when computing the union. 
\item If $G_1, \dotsc, G_k$ are bi-rooted graphs, the graft of $G_{1:k}$, denoted as $G_1 \cup G_2 \cup \dotsb \cup G_k$, is the bi-rooted graph obtained from the disjoint union $G_1 \sqcup \dotsb \sqcup G_k$ by merging all the first roots $\{\grt_1(G_{1}), \dotsc, \grt_1(G_k)\}$ into a single vertex, designated to be the first root $\grt_1(G_1 \cup \dotsb \cup G_k)$ of the graft, and analogously for the second root vertices. In other words, $G_1 \cup \dotsb \cup G_k$ is the graph obtained by ``grafting'' $G_{1:k}$ at the two roots. 
\end{itemize}
\end{definition}

\begin{definition}[Quotient Graphs]\label{def:quotient-graph} \begin{itemize} \item Let $G$ be a graph, and let $\pi \in \calP(V(G))$ be a partition of its vertices.  The $\pi$-quotient graph of $G$, denoted as $G_{\pi}$, is the graph obtained by merging all vertices of $G$ in the same block of $\pi$ into a single vertex. Formally, $G_\pi$ is the graph whose vertices correspond to the blocks of $\pi$ and has the same edge set as $G$, where an edge connecting the vertices $u,v$ in $G$ is understood to connect the vertices $\pi(u), \pi(v)$ in $G_\pi$. If the graph $G$ has root vertices, then the blocks of $\pi$ containing the root vertices are designated as the roots of $G_\pi$. 
\item Let $G_{1}, \dotsc, G_k$ be bi-rooted graphs, and let $G_1 \cup \dotsb \cup G_k$ denote their graft.  We say that a partition $\pi \in \calP(V(G_1 \cup \dotsb \cup G_k))$ is a disassortative partition for the graft if it has the property that any two vertices $u,v \in V(G_i)$ which are part of the same constituent graph $G_i$ for some $i \in [k]$ lie in different blocks of $\pi$ (i.e., $\pi(u) \neq \pi(v)$). Here, we consider the root vertices of the graft to be part of all constituent graphs $G_{1:k}$ (since we obtained them by merging the roots of the constituent graphs). We use $\calP_\times(G_1, \dotsc, G_k)$ to denote the set of all disassortative partitions of  $G_1 \cup \dotsb \cup G_k,$ and for any $\pi\in \calP_\times(G_1, \dotsc, G_k),$ we refer to the $\pi$-quotient graph of $G_1 \cup \dotsb \cup G_k$ as a disassortative quotient graph of the $G_1 \cup \dotsb \cup G_k.$
\end{itemize}
\end{definition}

\begin{figure}[htbp]
\centering
\selectcolormodel{rgb}

\definecolor{gBlue}{rgb}{0.1490,0.3294,0.4863}
\definecolor{gRed}{rgb}{0.9373,0.2784,0.4353}
\definecolor{gYellow}{rgb}{1.0000,0.8196,0.4000}
\definecolor{gPurple}{rgb}{0.5765,0.5059,1.0000}
\definecolor{gTeal}{rgb}{0.0235,0.8392,0.6275}

\def\panelStep{4.92}

\pgfmathsetlengthmacro{\graphUnit}{
  (0.96*\linewidth-30pt)/(2*\panelStep+2*sqrt(3))
}

\begin{tikzpicture}[
  x=\graphUnit,y=\graphUnit,
  line width=1.2pt,
  line cap=round,
  line join=round,
  dot/.style={
    circle,draw=none,fill=#1,
    inner sep=0pt,outer sep=0pt,
    minimum size=5pt
  },
  rim/.style={
    circle,draw=black,fill=white,
    line width=.8pt,
    inner sep=0pt,outer sep=0pt,
    minimum size=9pt
  },
  graphlabel/.style={
    anchor=east,
    xshift=-9pt,
    inner sep=0pt,outer sep=0pt,
    font=\small
  },
  matching/.style={
    line width=.9pt,
    dash pattern=on 2pt off 2.3pt
  }
]

\foreach \k/\gap in {0/.65,1/0,2/0}{
  \begin{scope}[shift={({\k*\panelStep},0)}]

    \coordinate (L) at ({-sqrt(3)},0);
    \coordinate (R) at ({ sqrt(3)},0);


    \draw (L) -- (R)
      coordinate[pos=.25] (M)
      coordinate[pos=.50] (N)
      coordinate[pos=.75] (O);

    \ifnum\k<2


      \path (L) ++(0,\gap) coordinate (LT)
            (L) ++(0,-\gap) coordinate (LB);

      \draw (LT)
        arc (150:120:2) coordinate (U)
        arc (120:90:2)  coordinate (V)
        arc (90:60:2)   coordinate (W)
        arc (60:30:2)   coordinate (RT);

      \draw (U)
        arc (240:180:.9) coordinate (T)
        arc (60:0:.9);

      \draw (LB)
        arc (210:270:2) coordinate (B)
        arc (270:330:2) coordinate (RB);

      \ifnum\k=0


        \node[graphlabel] at (LT) {$G_1$};
        \node[graphlabel] at (L)  {$G_2$};
        \node[graphlabel] at (LB) {$G_3$};

        \foreach \v in {U,V,W,T,M,N,O,B}{
          \node[dot=black] at (\v) {};
        }

        \foreach \v in {LT,RT,LB,RB}{
          \node[rim] at (\v) {};
          \node[dot=black] at (\v) {};
        }

      \else


        \draw[matching,gRed]
          (N) -- (V)
          (N) -- (B);

        \draw[matching,gTeal]
          (W) -- (O);

        \node[dot=gRed] at (V) {};
        \node[dot=gRed] at (B) {};
        \node[dot=gTeal] at (W) {};

      \fi

    \else


      \draw (L)
        arc (150:90:1) coordinate (U)
        arc (90:30:1);

      \foreach \start in {N,O}{
        \draw (\start) arc (150:30:.5);
      }

      \foreach \start in {L,N}{
        \draw (\start) arc (210:330:1);
      }

      \draw (U)
        arc (210:150:.9) coordinate (T)
        arc (30:-30:.9);

    \fi


    \ifnum\k>0
      \node[dot=gBlue] at (U) {};
      \node[dot=gPurple] at (T) {};
      \node[dot=gYellow] at (M) {};
      \node[dot=gRed] at (N) {};
      \node[dot=gTeal] at (O) {};
    \fi


    \foreach \v in {L,R}{
      \node[rim] at (\v) {};
      \node[dot=black] at (\v) {};
    }

  \end{scope}
}

\end{tikzpicture}
\caption{Left: Disjoint union of three bi-rooted graphs $G_1,G_2,G_3,$ with roots marked with $\fatodot$. Middle: The graft $G_1 \cup G_2 \cup G_3$ of $G_1, G_2, G_3$ and a disassortative partition $\pi$, where vertices in the same block are represented by the same (non-black) color and connected by a dashed line.  Right: The  quotient graph $(G_1 \cup G_2 \cup G_3)_\pi$ obtained by merging vertices of the graft $G_1 \cup G_2 \cup G_3$ according to $\pi$. }\label{fig:graft}
\end{figure}
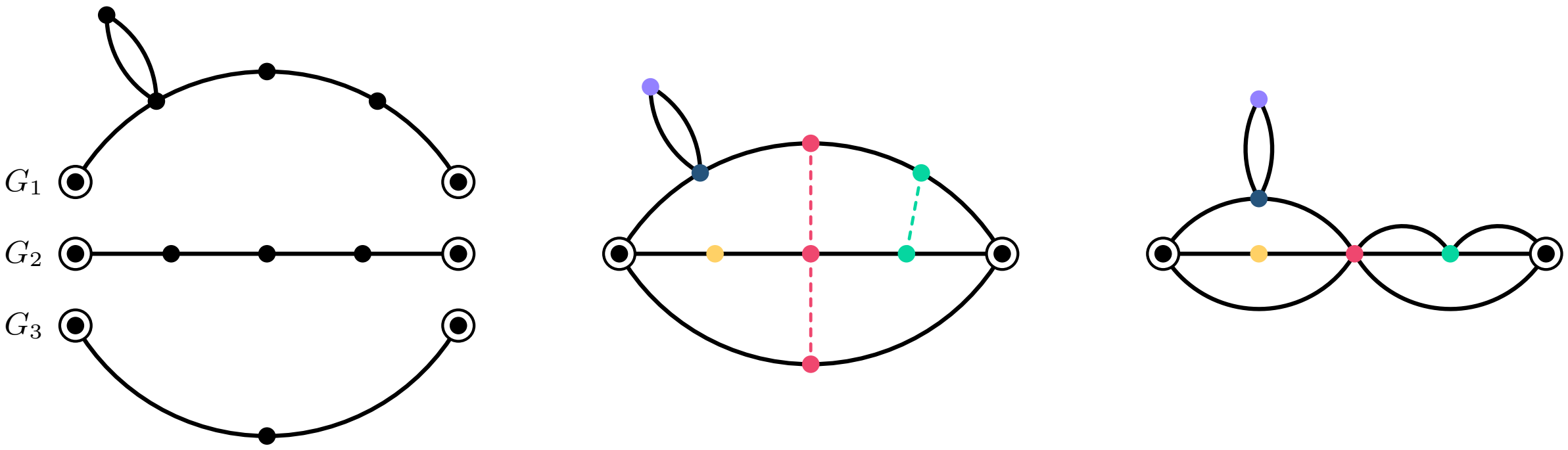

We will also need to introduce two special kinds of bi-rooted graphs, called bi-rooted paths and open cacti, which will correspond to non-negligible matrix graph polynomials. Open cacti also play an important role in the recent work of \citet{gorini2026universality}, from whom we borrow this term. 
\begin{definition}[Bi-rooted Paths and Open Cacti]\label{def:open-cactus}
\begin{itemize}
    \item  A relevant bi-rooted graph $G$ is a path of length $\ell$ if its edge set $E(G)$ forms a path (cf. \Cref{def:path-cycle-cutedge}) of length $\ell$ between $\grt_1(G)$ and $\grt_2(G)$.
    \item A relevant bi-rooted graph $G$ is an open cactus if it is a partial cactus (cf. \Cref{def:cactus}) and its cut edges form a path between $\grt_1(G)$ and $\grt_2(G)$. For an open cactus, we use the notation $\path(G)$ to denote the subgraph formed by the cut edges of $G$ and $\cactus(G)$ to denote the subgraph formed by the non-cut edges of $G$.
\end{itemize}
\end{definition}

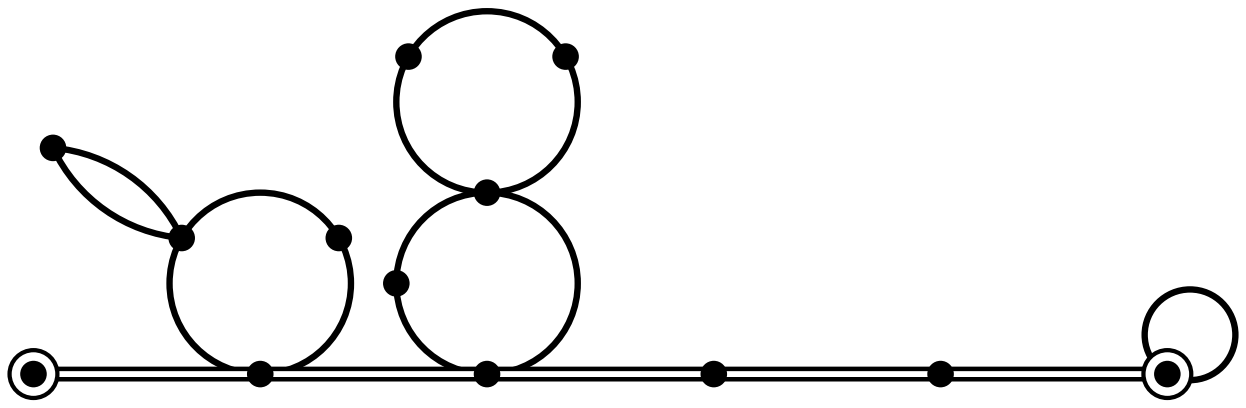
\begin{figure}[htbp]
\centering
\selectcolormodel{rgb}

\pgfmathsetmacro{\plotScale}{
  min(1,(\linewidth-12pt)/8.1cm)
}

\begin{tikzpicture}[
  scale=\plotScale,
  black,
  line width=1.2pt,
  line cap=round,
  line join=round,
  doublepath/.style={
    double=white,
    double distance=1.1pt,
    line width=.85pt
  },
  dot/.style={
    circle,fill=black,draw=none,
    inner sep=0pt,outer sep=0pt,
    minimum size=5pt
  },
  rim/.style={
    circle,draw=black,fill=white,
    line width=.8pt,
    inner sep=0pt,outer sep=0pt,
    minimum size=9pt
  }
]

\foreach \v/\i in {A/0,B/1,C/2,D/3,E/4,F/5}{
  \coordinate (\v) at ({1.5*\i},0);
}


\path (B) ++(90:.6) coordinate (O);
\draw (O) circle[radius=.6cm];

\path (O) ++(150:.6) coordinate (P)
      (O) ++(30:.6)  coordinate (Q);

\pgfmathsetmacro{\arcRadius}{.6*sqrt(3)}

\draw (P)
  arc (25:85:\arcRadius) coordinate (S)
  arc (205:265:\arcRadius);


\path (C) ++(90:.6) coordinate (O1);
\draw (O1) circle[radius=.6cm];

\path (O1) ++(180:.6) coordinate (V)
      (O1) ++(90:.6)  coordinate (W);

\path (W) ++(90:.6) coordinate (O2);
\draw (O2) circle[radius=.6cm];

\path (O2) ++(150:.6) coordinate (X)
      (O2) ++(30:.6)  coordinate (Y);


\draw (F) ++(60:.3) circle[radius=.3cm];


\draw[doublepath]
  (A) -- (B) -- (C) -- (D) -- (E) -- (F);


\foreach \v in {A,F}{
  \node[rim] at (\v) {};
}

\foreach \v in {A,B,C,D,E,F,P,Q,S,V,W,X,Y}{
  \node[dot] at (\v) {};
}

\end{tikzpicture}

\caption{An open cactus $G$ with the edges of $\path(G)$ represented using double lines. The remaining edges form $\cactus(G)$.}\label{fig:path}
\end{figure}
The following theorem states the correlation formula. 
\begin{theorem}\label{thm:inner} Let $(\rF_1,\rF_2) \bydef (f_1 \bullet(\rW,\rZ), f_2\bullet(\rW,\rZ))$, where $f_1,f_2:\R^2 \to \R$ are two centered polynomials, $\rW$ is a normalized rotationally invariant matrix, and $\rZ$ is a $\GOE{\dim}$ matrix independent of $\rW.$ Then, for any two relevant bi-rooted graphs, the limit:
\begin{align*}
     \lm\frac{\E \ip{\grmat{G_1}{\rF_1}}{\grmat{G_2}{\rF_2}}}{\dim}
\end{align*}
exists and is finite. This limit can be non-zero only if $G_1, G_2$ are open cacti, in which case it is given by:
\begin{align*}
    \lm\frac{\E\ip{\grmat{G_1}{\rF_1}}{\grmat{G_2}{\rF_2}}}{\dim}&=\grmom{K_1}{f_1}{\mu}\cdot \grmom{K_2}{f_2}{\mu} \cdot \sum_{\substack{\tau\in\calP_\times(P_1,P_2)}}\grmom{(P_1\cup P_2)_{\tau},\omega}{f_1,f_2}{\mu}.
\end{align*} 
In the above display, 
\begin{itemize}
    \item $K_1 \bydef \cactus(G_1), P_1 \bydef \path(G_1), K_2 \bydef \cactus(G_2), P_2 \bydef \path(G_2)$.
    \item $\omega:E(G_1 \cup G_2) \to \{1,2\}$ denotes the indexing function which takes the value $1$ on edges coming from $G_1$ and $2$ on edges coming from $G_2$. 
    \item $\{\grmom{G,\kappa}{f_1,f_2}{\mu}: G \in \evengraphs, \kappa:E(G) \to \{1,2\}\}$ denote the limiting graphical moments of $(\rF_1,\rF_2)$ introduced in \Cref{cor:F-lim}.
\end{itemize}
\end{theorem}
A simple consequence of the above correlation formula is the following corollary. 
\begin{corollary}\label{cor:inner} Let $\rF \bydef f\bullet(\rW,\rZ), $ where $f:\R^2 \to \R$ is a centered polynomial, $\rW$ is a normalized rotationally invariant matrix, and $\rZ$ is a $\GOE{\dim}$ matrix independent of $\rW.$ For any relevant bi-rooted graph $G:$
    \begin{itemize}
        \item If $G$ is not an open cactus, $$\lim_{\dim \rightarrow \infty} \frac{\E \| \grmat{G}{\rF}\|_{\fr}^2}{\dim} = 0.$$
    \item For any open cactus $G$, there is a constant $a(G)$ (which does not change with $\dim$) such that  $$\lim_{\dim \rightarrow \infty}\frac{\E \|\grmat{G}{\rF} - a(G) \cdot \grmat{\path(G)}{\rF}\|_{\fr}^2}{\dim} = 0.$$
    \end{itemize}
\end{corollary}
This corollary shows that the only non-negligible matrix graph polynomials are those that correspond to open cacti. Moreover, the matrix graph polynomial corresponding to an open cactus $G$ can be approximated by a scalar multiple of the matrix graph polynomial corresponding to $\path(G).$ This significantly simplifies the task of characterizing the limiting entry distribution of matrix graph polynomials to that of characterizing the limiting entry distribution of bi-rooted paths. 
\begin{proof}[Proof of \Cref{cor:inner}.]  The first claim is an immediate consequence of the correlation formula in \Cref{thm:inner} since  $\frac{\E \| \grmat{G}{\rF}\|_{\fr}^2}{\dim}= \frac{\E \ip{ \grmat{G}{\rF}}{\grmat{G}{\rF}}}{\dim}$, which converges to $0$ as $\dim \rightarrow \infty$ if $G$ is not an open cactus by \Cref{thm:inner}. Next, we assume that $G$ is an open cactus and prove the second claim, which is equivalent to showing:
\begin{align*}
    \underset{a\in \R}{\min}\lm\frac{\E\|\grmat{G}{\rF} - a\cdot \grmat{\path(G)}{\rF}\|^2_{\fr}}{\dim} & = 0.
\end{align*}
We can simplify the LHS by explicitly expanding the squared norm and solving the quadratic optimization problem in $a$ to obtain: 
\begin{align}
    &\underset{a\in \R}{\min}\lm\frac{\E\|\grmat{G}{\rF} - a\cdot \grmat{\path(G)}{\rF}\|^2_{\fr}}{\dim}\notag\\
    =& \underset{a\in \R}{\min}\lm a^2\frac{\E\|\grmat{\path(G)}{\rF}\|^2_{\fr}}{\dim}-2a\frac{\E\langle \grmat{G}{\rF},\grmat{\path(G)}{\rF}\rangle}{\dim}+\frac{\E\|\grmat{G}{\rF} \|^2_{\fr}}{\dim}\notag\\
    =& \lm \frac{\E\|\grmat{G}{\rF} \|^2_{\fr}}{\dim} \cdot \Bigg(1-\underbrace{\frac{\E\langle \grmat{G}{\rF},\grmat{\path(G)}{\rF}\rangle^2}{\E\|\grmat{G}{\rF} \|^2_{\fr}\E\|\grmat{\path(G)}{\rF}\|^2_{\fr}}}_{(\star)}\Bigg),\label{eq:opt}
\end{align}
Next, we apply \Cref{thm:inner} to compute all the norms and inner products on the RHS of the above display, using $P \bydef \path(G), K \bydef \cactus(G)$ as convenient shorthands for the path and cactus subgraphs of $G$:
\begin{align*}
    \lm \frac{\E\ip{\grmat{G}{\rF}}{\grmat{P}{\rF}}}{\dim}&=\grmom{K}{f}{\mu} \cdot \sum_{\substack{\tau\in\calP_\times(P,P)}}\grmom{(P\cup P)_\tau}{f}{\mu}, \\ \lm\frac{\E\|\grmat{G}{\rF} \|^2_{\fr}}{\dim}&=\grmom{K}{f}{\mu}^2 \cdot \sum_{\substack{\tau\in\calP_\times(P,P)}}\grmom{(P \cup P)_\tau}{f}{\mu}\\
    \lm \frac{\E\|\grmat{P}{\rF}\|^2_{\fr}}{\dim}&=\sum_{\substack{\tau\in\calP_\times(P,P)}}\grmom{(P \cup P)_\tau}{f}{\mu}.
\end{align*}
Plugging the above formulae into $(\star)$ in \eqref{eq:opt} immediately gives  $\lm(\star)=1.$ Finally, since  \Cref{thm:inner} guarantees that $\lm \E\|\grmat{G}{\rF} \|^2_{\fr}/\dim$ in \eqref{eq:opt} exists, we conclude:
\begin{align*}
    \underset{a\in \R}{\min}\lm\frac{\|\grmat{G}{\rF} - a\cdot \grmat{\path(G)}{\rF}\|^2_{\fr}}{\dim}=0, \text{ as claimed.}
\end{align*} 
\end{proof}
\paragraph{Limiting Entry Distribution for Matrix Path Polynomials.} In light of \Cref{cor:inner}, we only need to study the limiting entry distribution for matrix graph polynomials corresponding to bi-rooted paths, which is the content of the following theorem. 
\begin{theorem}\label{thm:matrix-graph-poly} Let $G_1, G_2, \dotsc, G_{k}$ be a collection of bi-rooted path graphs of length $\geq 2$. Then, 
    \begin{align*}
        (\rW, \rZ, \grmat{G_1}{\rF}, \grmat{G_2}{\rF}, \dotsc, \grmat{G_{k}}{\rF}) \momc (\rw, \rz, \rg_1, \dotsc, \rg_{k}),
    \end{align*}
    where $(\rw, \rz, \rg_1, \dotsc, \rg_k)$ is a collection of zero-mean, jointly Gaussian random variables with $\rw \sim \gauss{0}{1}$, $\rz \sim \gauss{0}{1}$, and $\rz \indep (\rw, \rg_1, \dotsc, \rg_k)$.
\end{theorem}

\section{Proofs of Statistical Results}
In this section, we use the random matrix theory results introduced in \Cref{sec:RMT} to prove our main statistical results for the matrix denoising problem. This requires approximating the observed matrix $\rY$ and the estimators $\hat{\rX}_1, \hat{\rX}_2, \hat{\rX}_3$ by polynomial functions of the normalized signal matrix $\rW$.

\paragraph{Inverse-Transform Sampling.} We start by sampling the observations $\rY$ given $\rX$ through inverse transform sampling, using a GOE matrix $\rZ \sim \GOE{\dim}$ that is sampled independently of $\rX$ as our source of randomness. This allows us to express $\rY$ as a deterministic function of $(\rX,\rZ)$, which we then approximate with a polynomial.  Specifically, for each $x\in\R$, we define $F_{x}$ as the CDF of $\nu(\cdot\mid x)$ and  $F^-_{x}:[0,1]\rightarrow \R\cup\{\infty\}$ as its generalized inverse: $F_{x}^-(u)\bydef \inf\{y\in\R:F_{x}(y)\geq u\}$. We introduce the function:
\begin{align} \label{eq:inverse-transform-sampling}
g(x,y)\bydef F_x^{-}(\Phi(y)),
\end{align}
where $\Phi: \R \to [0,1]$ denotes the standard Gaussian CDF. Now, we can sample $\rY$ given $\rX$ by setting $\rY$ as:
\begin{align*}
    \rY & = g\bullet (\rX,\rZ),
\end{align*}
where $\rZ \sim \GOE{\dim}$ is a GOE matrix sampled independently of $\rX$. Going forward, we assume without loss of generality that the observed matrix $\rY$ has been sampled in this way.

\paragraph{Polynomial Approximation.} Next, we approximate $(\rY, \hat{\rX}_1, \hat{\rX}_2)$ by polynomials. It will be convenient to introduce the following notion of approximation. 

\begin{definition}[Approximation]\label{def:approxseq} \begin{itemize}
    \item  We say that a pair of $\dim \times \dim$  random matrices $\rA$ and $\hat{\rA}$  approximate each other as $\dim\rightarrow\infty$,   which we denote as $\hat{\rA} \approxN  \rA$, if $$\lim_{\dim \rightarrow \infty} \frac{\E \| \rA - \hat{\rA}\|_{\fr}^2}{\dim}=0.$$ Likewise, we say that $\dim\times \dim$ matrices $(\rA_1, \rA_2, \dotsc, \rA_k)$ and $(\hat{\rA}_1, \hat{\rA}_2, \dotsc, \hat{\rA}_k)$ approximate each other, which we denote as  $(\hat{\rA}_1, \hat{\rA}_2 \dotsc, \hat{\rA}_k) \approxN (\rA_1, \rA_2, \dotsc, \rA_k)$, if $\hat{\rA}_i \approxN \rA_i$ for each $i \in [k].$ 
    \item We say that a sequence of $\dim \times \dim$ random matrices $(\hat{\rA}_\pol: n \in \N)$ approximates a $\dim \times \dim$ random matrix $\rA$ as $\dim,\pol\rightarrow\infty$, denoted as $\hat{\rA}_\pol \approxB \rA,$ if $$\lim_{\pol \rightarrow \infty} \limsup_{\dim \rightarrow \infty} \frac{\E \| \rA - \hat{\rA}_\pol\|_{\fr}^2}{\dim}=0.$$ 
    Likewise, we say that a sequence of $\dim\times \dim$  random matrices   $(\hat{\rA}_{1,\pol}, \hat{\rA}_{2,\pol},\dotsc, \hat{\rA}_{k, \pol})$ approximates $\dim\times \dim$  random matrices $(\rA_1, \rA_2, \dotsc, \rA_k)$ as $\dim,\pol\rightarrow\infty$, which we denote as $(\hat{\rA}_{1,\pol},\hat{\rA}_{2,\pol}, \dotsc, \hat{\rA}_{k, \pol}) \approxB (\rA_1, \rA_2, \dotsc, \rA_k)$,  if $\hat{\rA}_{i,\pol}  \approxB \rA_i$ for each $i \in [k]$.
\end{itemize}
\end{definition}
We now construct convenient approximations for $(\rX, \rY, \hat{\rX}_1, \hat{\rX}_2)$ in the following proposition.
\begin{proposition}\label{prop:poly} \begin{enumerate}[(a)]    \item  The normalized signal matrix $\rW$, defined as:
\begin{align*}
     \rW \bydef \frac{1}{\sqrt{v_\dim}} \cdot  \left( \rX - \frac{\Tr[\rX]}{\dim}\cdot \mI_\dim \right), \quad \text{ where } v_\dim \bydef  \frac{\Tr[\rX^2]}{\dim}- \left(\frac{\Tr[\rX]}{\dim} \right)^2,
\end{align*}
satisfies: $H_1\bullet(\rW) \approxN \rW \approxN H_1 \bullet(\rX) \approxN \rX$. Moreover, $\mu_{\rW}$ (the spectral measure of $\rW$) converges in moments to $\mu$, the limiting spectral measure of $\rX.$
    \item There exists a sequence of polynomials $\hat{g}_n:\R^2 \to \R$ such that $\rY_\pol \bydef \hat{g}_\pol \bullet(\rW, \rZ) \approxB \rY.$ Moreover,
    \begin{align} \label{eq:g-approx}
        \lmp\E|g(\rw,\rz)-\hat{g}_\pol(\rw,\rz)|^2=0,\quad \text{where } \rw, \rz \explain{i.i.d.}{\sim} \gauss{0}{1}.
    \end{align}
    \item There exists a sequence of polynomials $\hat{f}_{n}:\R^2 \to \R$ such that $\hat{\rX}_{1,n} \bydef \hat{f}_n \bullet(\rW, \rZ) \approxB \hat{\rX}_1.$ Moreover, 
    \begin{align} \label{eq:f-approx}
        \E\hat{f}_{\pol}(\rw, \rz)=0,\quad\E[\rw\hat{f}_{\pol}(\rw, \rz)] = \E[\rw f_1(\ry)] \quad \forall \; \pol \in \N, &\quad \lim_{\pol \rightarrow \infty} \E\hat{f}^2_{\pol}(\rw, \rz) = \E f_1^2(\ry), 
    \end{align}
    where $\rw, \rz \explain{i.i.d.}{\sim} \gauss{0}{1}, \; \ry \mid \rw \sim \nu(\cdot \mid \rw)$. 
    \item There exists a sequence of polynomials $\hat{\psi}_n:\R \to \R$ such that $\hat{\rX}_{2,n} \bydef \hat{\psi}_\pol(\hat{\rX}_{1,\pol})  \approxB \hat{\rX}_2.$ Moreover,
    \begin{align} \label{eq:psi-approx}
        \lim_{\pol \rightarrow \infty} \int_{\R}  |\hat{\psi}_\pol(t) - \psi(t)|^2 \; \diff \mu_\rho \boxplus {\SC{\sigma_\pol}} (t) & = 0,
    \end{align}
    where $\rho \bydef \E[\rw f_1(\ry)]$ and $\sigma_\pol^2 =  \E\hat{f}^2_{\pol}(\rw, \rz) - \rho^2$ when $\rw, \rz \explain{i.i.d.}{\sim} \gauss{0}{1}, \; \ry \mid \rw \sim \nu(\cdot \mid \rw)$. 
\end{enumerate}
\end{proposition}
Item (a) of the above proposition shows that the signal matrix can be approximated by a normalized rotationally invariant matrix $\rW$, to which our random matrix theory results from \Cref{sec:RMT} apply. Moreover, it also guarantees that the diagonal entries of $\rW$ and $\rX$ are small, so deleting them does not introduce significant errors. This will be useful since we often neglect the diagonal entries in our random matrix theory results.  Items (b-d) provide the promised polynomial approximations for the observed matrix $\rY, \hat{\rX}_1, \hat{\rX}_2$, respectively. \looseness=-1 

Our high-level strategy for analyzing the estimators $\hat{\rX}_1, \hat{\rX}_2, \hat{\rX}_3$ is to study the asymptotic properties of the polynomial approximations $\rY_\pol, \hat{\rX}_{1,\pol}, \hat{\rX}_{2,\pol}$ using the random matrix theory results from \Cref{sec:RMT} and then to transfer the obtained conclusions to the actual estimators using the following convenient properties of our notion of approximation defined in \Cref{def:approxseq}.
\begin{lemma}\label{lem:poly}  Suppose that  $(\hat{\rA}_{1,\pol}, \hat{\rA}_{2,\pol}, \dotsc, \hat{\rA}_{k,\pol})$ approximate  $(\rA_1, \rA_2,  \dotsc, \rA_k)$ as $\dim, \pol \rightarrow \infty$.
\begin{enumerate}[(a)]
    \item  If a sequence of non-random vectors $\vv_\pol \in \R^k$ converges to a limit $\vv \in \R^k$ with finite norm as $\pol \rightarrow \infty,$ then 
    \begin{align*}
        \sum_{i=1}^k \vv_\pol[i] \cdot \hat{\rA}_{i, \pol} & \approxB \sum_{i=1}^k \vv[i] \cdot \rA_i,
    \end{align*}
    provided that $\E \|\rA_i\|_{\fr}^2 \lesssim \dim$ for all $i \in [k]$.
    \item If $(\hat{\rA}_{1,\pol}, \hat{\rA}_{2,\pol}, \dotsc, \hat{\rA}_{k,\pol})$ and  $(\rA_1, \rA_2,  \dotsc, \rA_k)$ are symmetric matrices and $h_1, h_2, \dotsc, h_k: \R \to \R$ are Lipschitz continuous functions, then $$(h_1(\hat{\rA}_{1,\pol}), h_2(\hat{\rA}_{2,\pol}), \dotsc, h_k(\hat{\rA}_{k, \pol})) \approxB (h_1(\rA_1), h_2(\rA_2), \dotsc, h_k(\rA_k)).$$
    \item For each $i,j\in [k],$ 
    \begin{align*}
        \plim_{\dim \rightarrow \infty} \frac{\ip{\rA_i}{\rA_j}}{\dim}  = \lim_{\pol \rightarrow \infty}   \plim_{\dim \rightarrow \infty} \frac{\langle \hat{\rA}_{i,\pol},\hat{\rA}_{j,\pol}\rangle}{\dim}\quad\text{and}\quad\lim_{\dim \rightarrow \infty} \frac{\E\ip{\rA_i}{\rA_j}}{\dim} = \lim_{\pol \rightarrow \infty}   \lim_{\dim \rightarrow \infty} \frac{\E\langle\hat{\rA}_{i,\pol},\hat{\rA}_{j,\pol}\rangle}{\dim},
    \end{align*}
    provided that the limits 
    \begin{align*}
        \lim_{\pol \rightarrow \infty}   \plim_{\dim \rightarrow \infty}\frac{\langle \hat{\rA}_{r,\pol},\hat{\rA}_{s,\pol}\rangle}{\dim}\quad\text{and}\quad\lim_{\pol \rightarrow \infty}   \lim_{\dim \rightarrow \infty} \frac{\E\langle\hat{\rA}_{r,\pol},\hat{\rA}_{s,\pol}\rangle}{\dim}
    \end{align*}
    exist for all $r,s\in[k],$ respectively.
    \item Suppose that for each $\pol \in \N$, $(\hat{\rA}_{1,\pol}, \hat{\rA}_{2,\pol}, \dotsc, \hat{\rA}_{k,\pol}) \wc (\ra_{1,\pol}, \ra_{2,\pol}, \dotsc, \ra_{k,\pol})$ as $\dim \rightarrow \infty$. If the sequence of random variables $(\ra_{1,\pol}, \ra_{2,\pol}, \dotsc, \ra_{k,\pol})$ converges in $\calW_2$ as $\pol \rightarrow \infty$ to limit random variables $(\ra_1, \ra_2, \dotsc, \ra_{k}),$ then $(\rA_1, \rA_2,  \dotsc, \rA_k) \wc (\ra_1, \ra_2, \dotsc, \ra_k)$ as $\dim \rightarrow \infty$. 
\end{enumerate}
\end{lemma}
We prove \Cref{lem:poly} in the appendix (\Cref{sec:poly-proof}). Items (a) and (b) of the above lemma show that our notion of approximation is stable under linear combinations and Lipschitz transformations. Item (c) gives us a way to deduce the limiting inner products between $(\rA_1, \dotsc, \rA_k)$ from the limiting inner products between their approximations. Likewise, item (d) lets us deduce the limiting entry distribution of $(\rA_1, \dotsc, \rA_k)$ from the limiting entry distribution of their approximations. 
    
\begin{remark}\label{rem:lem-poly} If $(\rA_1, \dotsc, \rA_k) \approxN (\hat{\rA}_1, \dotsc, \hat{\rA}_k)$ as $\dim \rightarrow \infty$, one can deduce natural counterparts of the claims of \Cref{lem:poly} by treating $(\hat{\rA}_1, \dotsc, \hat{\rA}_k)$ as an approximating sequence for $(\rA_1, \dotsc, \rA_k)$ which does not change with $\pol$. For instance, if $(\hat{\rA}_1, \dotsc, \hat{\rA}_k) \wc (\hat{\ra}_1, \dotsc, \hat{\ra}_k)$ as $\dim \rightarrow \infty$, then item (d) implies that $(\rA_1, \dotsc, \rA_k) \wc (\hat{\ra}_1, \dotsc, \hat{\ra}_k)$ as $\dim \rightarrow \infty$.
\end{remark}
In the following subsections, we present the proofs of \Cref{prop:step1}, \Cref{thm:step2}, and \Cref{thm:step3}. 

\subsection{Proof of \texorpdfstring{\Cref{prop:step1}}{prop:step1}} Recall that our goal is to analyze the limiting entry distribution $(\rX, \rY)$ and derive the limit estimation error of the 1-step estimator $\hat{\rX}_1\bydef f_1\bullet(\rY).$ We divide the proof into a few steps.

\paragraph{Step 1: Polynomial Approximation.} Recall from \eqref{eq:inverse-transform-sampling} that we had sampled $\rY =g\bullet (\rX,\rZ)$ via inverse-transform sampling using a $\GOE{\dim}$ matrix $\rZ$, sampled independently of $\rX,$ as our source of randomness. Moreover, \Cref{prop:poly}(a,b) provide us with a sequence of polynomial functions $\hat{g}_\pol$ such that: 
\begin{align} \label{eq:step1-polyapprox}
    (\rX,\rY)\approxB (\rW,\hat{g}_\pol\bullet (\rW,\rZ)),
\end{align}
where $\rW$ is the normalized signal matrix. 
\paragraph{Step 2: Analysis of the Polynomial Approximation.} Next, we analyze the limiting entry distribution of the polynomial approximation on the RHS of \eqref{eq:step1-polyapprox}. To this end, consider any polynomial test function $h:\R^2\rightarrow\R.$ By the definition of the convergence of empirical entry distribution of random matrices (see \Cref{def:conv-entry}), it suffices to compute the limit (as $\dim\rightarrow\infty$) of the expectation 
\begin{align*}
    T_{\dim}\bydef\E\left[\frac{1}{\dim(\dim-1)}\sum_{i\neq j} h(\sqrt{\dim}\rW[i,j],\hat{g}_\pol (\sqrt{\dim}\rW[i,j],\sqrt{\dim}\rZ[i,j]))\right].
\end{align*}
Since $\rW$ and $\rZ$ are independent, we can simplify $T_\dim$ by first taking the expectation with respect to $\rZ:$ 
\begin{align}\label{eq:stats-E}
    T_{\dim}&= \E\left[\frac{1}{\dim(\dim-1)}\sum_{i\neq j} \bar{h}_\pol(\sqrt{\dim}\rW[i,j])\right],\quad\text{where}\quad \bar{h}_\pol (w)\bydef \E_{\rz\sim \gauss{0}{1}} h(w, \hat{g}_\pol(w, \rz))\quad\forall\;w\in \R.
\end{align}
Next, we expand $\bar{h}_\pol$ in the basis of Hermite polynomials as:
\begin{align*}
    \bar{h}_\pol(x)=\sum_{\ell=0}^{\poldeg{\bar{h}_\pol}} \E[\bar{h}_\pol(\rw) H_\ell(\rw)]\cdot  H_\ell(x)\quad\text{when }\rw\sim \gauss{0}{1}.
\end{align*} 
Plugging the above expansion into the RHS of \eqref{eq:stats-E} gives:
\begin{align*}
    T_{\dim}&=\E\bar{h}_\pol(\rw) + \sum_{\ell=1}^{\poldeg{\bar{h}_\pol}} \E[\bar{h}_\pol(\rw) H_\ell(\rw)]\cdot\E\Bigg[\underbrace{\frac{1}{\dim(\dim-1)}\sum_{i\neq j} H_\ell(\sqrt{\dim}\rW[i,j])}_{(\star)}\Bigg].
\end{align*}
The random variable $(\star)$ inside the expectation corresponds to the scalar graph polynomial $\grTr{G,\omega_\ell}{H_{1:\ell}(\rW)}$ for graph $G$ with two vertices and a single edge $e$ between them, with index $\omega_\ell(e) = \ell$ for all $e\in E(G).$ Hence, 
\begin{align*}
    T_\dim &=\E\bar{h}_\pol(\rw) + \frac{\sqrt{\dim}}{\dim-1}\sum_{\ell=1}^{\poldeg{\bar{h}_\pol}} \E[\bar{h}_\pol(\rw) H_\ell(\rw)]\cdot\E\grTr{G,\omega}{H_1\bullet (\rW), H_2\bullet (\rW),\dotsc, H_\ell\bullet (\rW)}.
\end{align*}
Now, taking limits (as $\dim\rightarrow\infty$) of both sides of the equality above gives:
\begin{align*}
    \lm T_{\dim}&=\E\bar{h}_\pol(\rw)+ \lm\frac{\sqrt{\dim}}{\dim-1}\sum_{\ell=1}^{\poldeg{\bar{h}_\pol}} \E[\bar{h}_\pol(\rw) H_\ell(\rw)]\cdot\E\grTr{G,\omega}{H_1\bullet (\rW), H_2\bullet (\rW),\dotsc, H_\ell\bullet (\rW)}\\
    &=\E\bar{h}_\pol(\rw)\qquad \qquad \qquad \text{[since $\E\grTr{G,\omega}{H_{1:\ell}\bullet (\rW)}\lesssim 1$ by  \Cref{thm:traffic}]}\\
    &\explain{\eqref{eq:stats-E}}{=}\E h(\rw, \hat{g}_\pol(\rw, \rz)),\qquad\text{where }\rw,\rz\explain{i.i.d.}{\sim}\gauss{0}{1}.
\end{align*}
Since the above convergence holds for any polynomial $h,$ we  conclude that:
\begin{align} \label{eq:step1-polapprox-analysis}
    (\rW,\hat{g}_\pol\bullet (\rW,\rZ))\momc (\rw, \hat{g}_\pol(\rw,\rz))\quad\text{as }\dim\rightarrow\infty\quad\forall\;\pol\in\N,\quad\text{where }\rw,\rz\explain{i.i.d.}{\sim}\gauss{0}{1}.
\end{align}
Moreover, \Cref{prop:poly}(b) immediately implies:
\begin{align} \label{eq:step1-polapprox-lim}
    (\rw, \hat{g}_\pol(\rw,\rz))\wc (\rw,\ry)\quad\text{as }\pol\rightarrow\infty,\quad\text{where }\rw\sim \gauss{0}{1},\; \ry\mid \rw\sim \nu(\cdot\mid \rw).
\end{align}
\paragraph{Step 3: Conclusion.} To summarize our conclusions from \eqref{eq:step1-polyapprox}, \eqref{eq:step1-polapprox-analysis}, \eqref{eq:step1-polapprox-lim}, we have shown that:
\begin{align*}
    (\rX,\rY)\approxB(\rW,\hat{g}_\pol\bullet (\rW,\rZ))\underset{\dim\rightarrow\infty}{\momc} (\rw, \hat{g}_\pol(\rw,\rz))\underset{\pol\rightarrow\infty}{\wc} (\rw,\ry),\quad\text{where }\rw,\rz\explain{i.i.d.}{\sim}\gauss{0}{1},\;\ry\mid \rw\sim \nu(\cdot\mid \rw).
\end{align*}
Combining these asymptotic approximations using \Cref{lem:poly}(d) gives $(\rX,\rY)\wc (\rw,\ry),$ as claimed in \Cref{prop:step1}. Finally, we can compute the asymptotic estimation error of the 1-step estimator $\hat{\rX}_1 = f_1 \bullet(\rY)$ as follows:
\begin{align*}
    &\lm \frac{\E\|\rX - f_1 \bullet(\rY) \|_{\fr}^2}{\dim}  = \underbrace{\lm  \E\left[ \frac{1}{\dim} \sum_{i=1}^\dim \rX[i,i]^2 \right]}_{(i)} + \lm  \E\left[ \frac{1}{\dim^2} \sum_{i\neq j} (\sqrt{\dim} \rX[i,j] - f_1(\sqrt{\dim} \rY[i,j]))^2 \right] \\  & \qquad \qquad \qquad  \explain{(a)}{=} \lm  \E\left[ \frac{1}{\dim^2} \sum_{i\neq j} (\sqrt{\dim} \rX[i,j] - f_1(\sqrt{\dim} \rY[i,j]))^2 \right] \explain{(b)}{=} \E |\rw - f_1(\ry) |^2.
\end{align*}
In step (a) of the above display, we used the fact that the diagonal entries of $\rX$ are negligible in the sense that $\rX \approxN H_1\bullet(\rX)$ (\Cref{prop:poly}(a)) to deduce that the first term $(i)$ vanishes. In step (b) we used that $(\rX,\rY)\wc (\rw,\ry)$.  This proves the claimed formula for the limiting estimation error for $\hat{\rX}_1$ and concludes the proof of \Cref{prop:step1}. 
\subsection{Proof of \texorpdfstring{\Cref{thm:step2}}{thm:step2}} 
Recall that our goal is to show that the overlap measures of $(\rX, \rF \bydef f_1 \bullet(\rY))$ and $(\rX, \rho \rX + \sigma \rZ)$ converge in probability with respect to the $\calW_2$ distance to the same limiting overlap measure as $\dim \rightarrow \infty$, where:
\begin{align} \label{eq:rho-sig-def-recall}
    \rho  \bydef \E[\rx f_1(\ry)], \quad   \sigma^2 \bydef \E f_1^2(\ry) - \rho^2, \quad \text{where } \rx \sim \gauss{0}{1},\; \ry \mid \rx \sim \nu(\cdot \mid \rx).
\end{align}
Throughout this section, we use $\rF$ as a convenient shorthand for $f_1 \bullet(\rY)$. Since $\ov{\rX}{\rho \rX + \sigma \rZ}$ converges to the limiting overlap measure $\ov{\rho}{\sigma}$ introduced in \Cref{fact:RMT}, the proof boils down to showing that $\ov{\rX}{\rF}$ also converges to the same limit. We divide the proof into a few steps. 
\paragraph{Step 1: A Convenient Criterion for Convergence of Overlap Measures.} The following fact gives a simple criterion for convergence in Wasserstein-2 probability for random measures (see \Cref{def:Wass-rand-meas}).

\begin{fact}\label{fact:W2} A sequence of possibly random probability measures $\rchi_\dim$ on $\R^k$ converges in probability with respect to $\calW_2$ distance to a non-random probability measure $\chi$ if and only if the following two conditions hold:
\begin{enumerate}[(a)]
    \item For any compactly supported and Lipschitz functions $h_1, h_2, \dotsc, h_k: \R \to \R$, we have:
    \begin{align*}
        \int_{\R^k} h_1(x_1) \cdot h_2(x_2) \cdot \dotsb \cdot  h_k(x_k) \diff \rchi_\dim (x_1, \dotsc, x_k) \pc   \int_{\R^k} h_1(x_1) \cdot h_2(x_2) \cdot \dotsb \cdot  h_k(x_k) \diff \chi (x_1, \dotsc, x_k).
    \end{align*}
    \item Moreover, $\int_{\R^k} \|\vx\|^2 \diff \rchi_\dim (\vx) \pc   \int_{\R^k} \|\vx\|^2 \diff \chi (\vx)$. 
\end{enumerate}
\end{fact}
\begin{proof} The proof follows by standard approximation arguments, and we include a proof in the appendix (\Cref{appendix:W2-proof}) for completeness. 
\end{proof}
In light of \Cref{fact:W2}, to show that $\ov{\rX}{\rF}$ converges to $\ov{\rho}{\sigma}$, it suffices to show that for any two compactly supported Lipschitz continuous functions $\phi,\varphi:\R\rightarrow\R,$
\begin{align}
   \plim_{\dim \rightarrow \infty} \int_{\R^2} \phi(s)\varphi(t) \diff \mu_{\rX, \rF}(s,t) & \explain{(a)}{=}  \plim_{\dim \rightarrow \infty} \frac{\Tr[\phi(\rX) \varphi(\rF)]}{\dim}  = \int_{\R^2} \phi(s)\varphi(t) \diff \mu_{\rho,\sigma}(s,t) \label{eq:iter-2-toshow-orig-a}\\
   \plim_{\dim \rightarrow \infty}  \int_{\R^2} (s^2 + t^2) \diff \mu_{\rX, \rF}(s,t) & \explain{(a)}{=}  \plim_{\dim \rightarrow \infty} \frac{\Tr[\rX^2]}{\dim} + \frac{\Tr[\rF^2]}{\dim} = \int_{\R^2} (s^2 + t^2) \diff \mu_{\rho,\sigma}(s,t), \label{eq:iter-2-toshow-orig-b}
\end{align}
where the equalities marked (a) follow from the definition of the overlap measure (\Cref{lem:overlap-measure-prop}). The remainder of the proof is devoted to proving \eqref{eq:iter-2-toshow-orig-a} and \eqref{eq:iter-2-toshow-orig-b}. 
\paragraph{Step 2: Polynomial Approximation.} To compute the LHS of \eqref{eq:iter-2-toshow-orig-a} and \eqref{eq:iter-2-toshow-orig-b}, we construct polynomial approximations for the matrices $(\phi(\rX), \rF, \varphi(\rF))$:
\begin{itemize}
    \item  \Cref{prop:poly}(c,d) already guarantees the existence of polynomials $\hat{\varphi}_\pol,\hat{f}_\pol$ such that:
    \begin{align} \label{eq:step2-polapprox-partial}
       (\rW, \rF_\pol \bydef \hat{f}_\pol \bullet (\rW, \rZ), \hat{\varphi}_\pol(\rF_\pol)) \approxB (\rX, \rF, \varphi(\rF)). 
    \end{align}
    where $\rW$ is the normalized signal matrix and $\rZ \sim \GOE{\dim}$ is the GOE matrix used as the source of randomness to sample $\rY$ via inverse-transform sampling. We also record that \Cref{prop:poly}(c) also guarantees that the polynomials $\hat{f}_\pol, \hat{\varphi}_\pol$ satisfy: 
\begin{subequations}\label{eq:iter2-varphi}
\begin{align}
&\E\hat{f}_\pol(\rw,\rz)=0,\quad \E[\rw\hat{f}_{\pol}(\rw, \rz)] = \rho, \quad \sigma_\pol^2 \bydef  \E[\hat{f}_{\pol}(\rw, \rz)^2] - \rho^2 \overset{\pol \rightarrow \infty}{\longrightarrow} \sigma^2, \\
&\lim_{\pol \rightarrow \infty} \int_{\R}  |\hat{\varphi}_\pol(t) - \varphi(t)|^2 \; \diff \mu_\rho \boxplus {\SC{\sigma_\pol}}(t) = 0,
\end{align}
\end{subequations}
 which we will use later in the proof.  In the above display, $\rw,\rz \explain{i.i.d.}{\sim} \gauss{0}{1}$, $\rho, \sigma^2$ are as defined in \eqref{eq:rho-sig-def-recall}, and $\mu_\rho \boxplus \SC{\sigma}$ denotes the free additive convolution of the limiting spectral measure of $\rho X$ and the semi-circle distribution with support $[-2\sigma, 2 \sigma]$. This gives us the desired polynomial approximations for $(\rF, \varphi(\rF))$. 
\item Next we construct the polynomial approximation $\phi(\rX)$. Recall from \eqref{eq:step2-polapprox-partial} that $\rW \approxN \rX$ and since $\approxN$ is stable under Lipschitz transformations   (\Cref{lem:poly}(b)), we have $\phi(\rX) \approxN \phi(\rW)$. This reduces our task to constructing a polynomial approximation for $\phi(\rW)$.  Recall that our assumptions guarantee that $\|\rW\|_{\op} \leq C$ for some constant $C$ for sufficiently large $\dim$ (\Cref{def:normalized-inv}(b)). Hence, using the Stone-Weierstrass theorem, we can find a sequence of polynomials $\hat{\phi}_\pol$ satisfying 
\begin{align} \label{eq:stone-step2}
    \lmp\sup_{x\in [-C,C]}|\phi(x)-\hat{\phi}_\pol(x)|=0.
\end{align}
This immediately implies that the matrix $\hat{\phi}_{\pol}(\rW)$ approximates $\phi(\rW)$ as $\dim,\pol \rightarrow \infty$ since:  
\begin{align*}
    \lmp\lim_{\dim \rightarrow \infty} \frac{\E\|\phi(\rW)-\hat{\phi}_\pol(\rW)\|_{\fr}^2}{\dim} &\leq  \lmp\lim_{\dim \rightarrow \infty} \E\|\phi(\rW)-\hat{\phi}_\pol(\rW)\|_{\op}^2 \\ &\leq \lmp\sup_{x\in [-C,C]}|\phi(x)-\hat{\phi}_\pol(x)|^2=0.
\end{align*}
Since $\hat{\phi}_{\pol}(\rW) \approxB \phi(\rW) \approxN \phi(\rX)$, we conclude that $\hat{\phi}_{\pol}(\rW) \approxB \phi(\rX)$ by transitivity of $\approxB$. 
\end{itemize}
We now have the desired polynomial approximations needed to prove \eqref{eq:iter-2-toshow-orig-a} and \eqref{eq:iter-2-toshow-orig-b}:
\begin{align} \label{eq:step2-all-approx}
    (\rW, \hat{\phi}_{\pol}(\rW), \rF_\pol, \hat{\varphi}_{\pol}(\rF_\pol)) \approxB (\rX, \phi(\rX), \rF, \varphi(\rF)).
\end{align}
\paragraph{Step 3: Proof of \eqref{eq:iter-2-toshow-orig-a}.} Since $(\hat{\phi}_{\pol}(\rW), \hat{\varphi}_{\pol}(\rF_\pol)) \approxB (\phi(\rX), \varphi(\rF))$, we can compute the LHS of \eqref{eq:iter-2-toshow-orig-a} by exploiting the fact that the approximation $\approxB$ preserves limiting inner products (\Cref{lem:poly}(c)):
\begin{align*}
    \plim_{\dim \rightarrow \infty} \frac{\Tr[\phi(\rX) \varphi(\rF)]}{\dim} & = \lim_{\pol \rightarrow \infty} \plim_{\dim \rightarrow \infty} \frac{\Tr[\hat{\phi}_{\pol}(\rW) \hat{\varphi}_{\pol}(\rF_\pol)]}{\dim} \explain{(a)}{=} \lim_{\pol \rightarrow \infty} \plim_{\dim \rightarrow \infty} \frac{\Tr[\hat{\phi}_{\pol}(\rW) \hat{\varphi}_{\pol}(\rho \rW + \sigma_\pol \rZ)]}{\dim}, 
\end{align*}
where step (a) follows from the Gaussian equivalence $(\rW, \rF_\pol \bydef \hat{f}_\pol(\rW,\rZ)) \stareq (\rW, \rho \rW + \sigma_\pol \rZ)$ provided by \Cref{ex:star-gauss-eq} (recall from \eqref{eq:iter2-varphi} that $\hat{f}_\pol$ is centered). Continuing from the above display and recalling that the overlap measure of $(\rW, \rho \rW + \sigma_\pol \rZ)$ converges to $\ov{\rho}{\sigma_\pol}$ (see \Cref{fact:RMT}(c)), we conclude that:
\begin{align}
     \plim_{\dim \rightarrow \infty} \frac{\Tr[\phi(\rX) \varphi(\rF)]}{\dim} & =\lim_{\pol \rightarrow \infty} \plim_{\dim \rightarrow \infty} \frac{\Tr[\hat{\phi}_{\pol}(\rW) \hat{\varphi}_{\pol}(\rho \rW + \sigma_\pol \rZ)]}{\dim} \nonumber\\
     & =\lim_{\pol \rightarrow \infty}  \int_{\R^2} \hat{\phi}_{\pol}(s) \hat{\varphi}_{\pol}(t) \diff \ov{\rho}{\sigma_\pol}(s,t)  \explain{(b)}{=} \lim_{\pol \rightarrow \infty}  \int_{\R^2} \phi(s) \varphi(t) \diff \ov{\rho}{\sigma_\pol}(s,t), \label{eq:step2-continue-here}
\end{align}
where the equality in step (b) follows by bounding the error introduced by replacing $(\hat{\phi}_\pol, \hat{\varphi}_\pol)$ with $(\phi,\varphi)$ by:
\begin{align*}
    &\left|  \int_{\R^2} (\hat{\phi}_{\pol}(s) \hat{\varphi}_{\pol}(t) -  \phi(s) \varphi(t)) \diff \ov{\rho}{\sigma_\pol}(s,t)\right| \\ & \qquad \qquad  \leq  \|\hat{\varphi}_\pol - \varphi\|_{L^2(\mu_\rho \boxplus \SC{\sigma_\pol})} \cdot (\|\phi\|_{L^2(\mu)} + \|\hat{\phi}_\pol-\phi\|_{L^2(\mu)}) +  \|\hat{\phi}_\pol - \phi\|_{L^2(\mu)} \cdot \|\varphi\|_{L^2(\mu_\rho \boxplus \SC{\sigma_\pol})}.
\end{align*}
Here, we used the Cauchy-Schwarz inequality and recalled that the marginal distributions of $\ov{\rho}{\sigma_\pol}$ are given by $\mu, \mu_\rho \boxplus \SC{\sigma_\pol}$ (\Cref{fact:RMT}(d)). This bound indeed vanishes as $\pol \rightarrow \infty$, justifying step (b) in \eqref{eq:step2-continue-here}. This can be seen by observing:
\begin{itemize}
    \item  \eqref{eq:iter2-varphi} guarantees that the error term $\|\hat{\varphi}_\pol - \varphi\|_{L^2(\mu_\rho \boxplus \SC{\sigma_\pol})} \rightarrow 0$.
    \item The polynomial $\hat{\phi}_\pol$ was designed to uniformly approximate $\phi$ on the spectrum of $\rW$ (see \eqref{eq:stone-step2}). Since $\mu$ is the limiting spectral measure of $\rW$, we can deduce that $\|\hat{\phi}_\pol - \phi\|_{L^2(\mu)} \rightarrow 0$ as well.
\end{itemize}
Resuming our analysis from \eqref{eq:step2-continue-here}, we find that:
\begin{align*}
      \plim_{\dim \rightarrow \infty} \frac{\Tr[\phi(\rX) \varphi(\rF)]}{\dim} & = \lim_{\pol \rightarrow \infty}  \int_{\R^2} \phi(s) \varphi(t) \diff \ov{\rho}{\sigma_\pol}(s,t) =  \int_{\R^2} \phi(s) \varphi(t) \diff \ov{\rho}{\sigma}(s,t),
\end{align*}
where the last equality follows by recalling that $\sigma_\pol \rightarrow \sigma$ (see \eqref{eq:iter2-varphi}), and so $\ov{\rho}{\sigma_\pol} \rightarrow \ov{\rho}{\sigma}$ in moments (see \Cref{fact:RMT}(d)). This proves \eqref{eq:iter-2-toshow-orig-a} and concludes Step 3.
\paragraph{Step 4: Proof of \eqref{eq:iter-2-toshow-orig-b}.} We can compute the LHS of \eqref{eq:iter-2-toshow-orig-b} via the same arguments used in Step 2:
\begin{align*}
    \plim_{\dim \rightarrow \infty} \frac{\Tr[\rX^2]}{\dim} + \frac{\Tr[\rF^2]}{\dim} & \explain{(a)}{=} \int_{\R} s^2 \diff \mu(s) + \lim_{\pol \rightarrow \infty}  \plim_{\dim \rightarrow \infty}  \frac{\Tr[\rF^2_\pol]}{\dim} \nonumber\\ & \explain{(b)}{=}  \int_{\R} s^2 \diff \mu(s) + \lim_{\pol \rightarrow \infty}  \plim_{\dim \rightarrow \infty}  \frac{\Tr[(\rho \rW + \sigma_\pol \rZ)^2]}{\dim} \\
    & \explain{(c)}{=} \int_{\R} s^2 \diff \mu(s) + \lim_{\pol \rightarrow \infty}  \int_{\R} t^2 \diff\mu_\rho \boxplus \SC{\sigma_\pol}(t) \\
    & \explain{(d)}{=}  \lim_{\pol \rightarrow \infty} \int_{\R^2} (s^2 + t^2) \diff \ov{\rho}{\sigma_\pol}(s,t) \explain{(e)}{=} \int_{\R^2} (s^2 + t^2) \diff \ov{\rho}{\sigma}(s,t).
\end{align*}
In the above display, step (a) used the fact that $\mu_{\rX}$ converges to $\mu$ in moments (\Cref{assump:signal}) and the approximation $\rF_\pol \approxB \rF$  from \eqref{eq:step2-all-approx}, along with \Cref{lem:poly}(c). In step (b), we used the Gaussian equivalence $\rF_\pol \stareq \rho \rW + \sigma_\pol \rZ$ from \Cref{ex:star-gauss-eq}. In steps (c) and (d), we used the fact that the spectral measure of $\rho \rW + \sigma_\pol \rZ$ converges to $\mu_\rho \boxplus \SC{\sigma_\pol}$ and that the marginal distributions of $\ov{\rho}{\sigma_\pol}$ are $\mu, \mu_\rho \boxplus \SC{\sigma_\pol}$ (see \Cref{fact:RMT}(b,d)). Finally, step (e) follows by recalling $\ov{\rho}{\sigma_\pol} \rightarrow \ov{\rho}{\sigma}$ in moments.  This completes the proof of \eqref{eq:iter-2-toshow-orig-b} and hence, the proof of \Cref{thm:step2}. 

\subsection{Proof of \texorpdfstring{\Cref{thm:step3}}{thm:step3}}
Recall that our goal is to design the debiased 2-step estimator $\hat{\rX}_2^{\mathrm{(db)}} \bydef \hat{\rX}_2 -\alpha\mI_\dim-\beta f_1 \bullet(\rY)$ so that it has a Gaussian limiting entry distribution and to characterize the limiting joint entry distribution of $(\rX, \hat{\rX}_2^{\mathrm{(db)}}, \rY)$, which we will then use to compute the limiting estimation error of the 3-step estimator $\hat{\rX}_3\bydef f_2 \bullet(\hat{\rX_2}^{\mathrm{(db)}},\rY).$ We will divide the proof into three steps, each stated as a lemma. We first explain how they fit together to complete the proof of \Cref{thm:step3}, and then prove each of these intermediate lemmas. 
\paragraph{Step 1: Polynomial Approximation.} Recall that  \Cref{prop:poly} already provides polynomial functions $\hat{g}_\pol, \hat{f}_\pol, \hat{\psi}_\pol$ which yield the following polynomial approximations for $(\rX, \hat{\rX}_2\bydef \psi(\rF), \rY)$: 
\begin{align}\label{eq:3-step-approx}
   (\rW, \hat{\rF}_\pol, \hat{\psi}_\pol(\hat{\rF}_\pol),  \hat{\rY}_\pol) \approxB  (\rX, \rF, \psi(\rF), \rY), \;  \text{ where } \; \hat{\rF}_\pol \bydef \hat{f}_\pol\bullet (\rW,\rZ), \;  \hat{\rY}_\pol \bydef  \hat{g}_\pol\bullet(\rW, \rZ), \;  \rF \bydef f_1 \bullet(\rY),
\end{align}
where $\rZ$ is the $\GOE{\dim}$ matrix sampled independently of $\rX$, which was used to sample the observed matrix $\rY \bydef g\bullet(\rX,\rZ)$ via inverse-transform sampling, and $\rW$ is the normalized signal matrix.  We also record that \Cref{prop:poly} also guarantees that the polynomial functions $\hat{g}_\pol, \hat{f}_\pol, \hat{\psi}_\pol$ satisfy:
\begin{subequations} \label{eq:f-prop2}
\begin{align}\E[\rw\hat{f}_{\pol}(\rx, \rz)] = \rho \bydef \E[\rx f_1(\ry)], \quad \sigma_\pol^2  \bydef  \E[\hat{f}_{\pol}(\rx, \rz)^2] - \rho^2 \overset{\pol \rightarrow \infty}{\longrightarrow} \sigma^2 \bydef \E[f_1^2(\ry)] - \rho^2,\\ 
    \lim_{\pol \rightarrow \infty} \E |\hat{g}_\pol(\rx, \rz) - g(\rx,\rz)|^2 = 0, \quad  \lim_{\pol \rightarrow \infty} \int_{\R}  |\hat{\varphi}_\pol(t) - \varphi(t)|^2 \; \diff \mu_\rho \boxplus {\SC{\sigma_\pol}}(t) = 0,
\end{align}
\end{subequations}
where $(\rx,\rz)\explain{i.i.d.}{\sim}\gauss{0}{1}, \ry \bydef g(\rx,\rz),$ and the function $g$ was designed (via inverse-transform sampling) to ensure that $\ry \bydef g(\rx, \rz) \mid  \rx \sim \nu(\cdot \mid \rx)$. As before, we will derive the limiting entry distribution for the polynomial approximations of the matrices $(\rX, \hat{\rX}_2\bydef \psi(\rF), \rY)$ and use that to deduce the limiting entry distribution of the original matrices. We already characterized the limiting entry distribution of $(\rX, \rY)$ in \Cref{prop:step1}. The main challenge now is to analyze the limiting entry distribution of $\hat{\rX}_2$ via its polynomial approximation $\hat{\psi}_\pol (\hat{\rF}_\pol)$, which is a complicated matrix polynomial function of the nonlinear matrix $\hat{\rF}_\pol$. To address this, the following lemma further approximates $\hat{\psi}_\pol (\hat{\rF}_\pol)$ by matrix graph polynomials introduced in \Cref{def:matrix-graph-poly}. This will allow us to deduce the limiting entry distribution of $\hat{\psi}_\pol (\hat{\rF}_\pol)$ and $\hat{\rX}_2$ by appealing to our results on the limiting entry distribution of matrix graph polynomials (\Cref{thm:matrix-graph-poly}). \looseness=-1

\begin{lemma} \label{lem:step2-decomp} For each $\pol \in \N$, 
\begin{align} \label{eq:step2-approx-decomp}
    \hat{\psi}_\pol(\hat{\rF}_\pol) & \approxN \alpha_n \cdot \mI_\dim + \beta_n \cdot \hat{\rF}_\pol + \sum_{\ell = 2}^{\poldeg{\hat{\psi}_\pol}} c_{\ell,\pol} \cdot \grmat{P_\ell}{\hat{\rF}_\pol}, \quad \text{where }  \alpha_\pol \bydef \int_{\R} \hat{\psi}_\pol(t) \diff \mu_\rho \boxplus \SC{\sigma_\pol}(t),
\end{align}
and $\beta_\pol, \{c_{\ell,\pol}\}$ are some constants that do not depend on $\dim$. In the above display, for any $\ell \geq 2$, $P_\ell$ denotes the bi-rooted path of length $\ell,$ and $\poldeg{\hat{\psi}_\pol}$ denotes the degree of $\hat{\psi}_\pol$.
\end{lemma}
\paragraph{Step 2: Construction of the Debiased Estimator.} Recall that \Cref{thm:matrix-graph-poly} guarantees that the limiting entry distribution of the matrix graph polynomials $\{\grmat{P_\ell}{\hat{\rF}_\pol}: \ell \geq 2\}$ appearing in the decomposition of $\hat{\psi}_\pol(\hat{\rF}_\pol)$ in \eqref{eq:step2-approx-decomp} is Gaussian. In contrast, the limiting entry distribution of the term corresponding to $\rF_\pol \bydef \hat{f}_\pol \bullet(\rW, \rZ)$ is unlikely to be Gaussian, since this matrix is an entrywise nonlinear transform of a Gaussian matrix. In light of the decomposition in \eqref{eq:step2-approx-decomp}, a natural way to Gaussianize the entry distribution of $\hat{\psi}_\pol(\hat{\rF}_\pol)$ is to subtract the non-Gaussian terms and define the debiased polynomial approximation:
\begin{align*}
    \hat{\rX}_{2,\pol}^{(\mathrm{db})} \bydef  \hat{\psi}_\pol(\hat{\rF}_\pol)  - \alpha_n \cdot \mI_\dim - \beta_n \cdot \hat{\rF}_\pol.
\end{align*}
The following lemma provides a formula for the debiasing coefficient $\beta_\pol$ and uses our result on the limiting entry distribution of matrix graph polynomials to characterize the limiting entry distribution of the polynomial approximations $(\rW,  \hat{\psi}_\pol(\hat{\rF}_\pol), \hat{\rY}_\pol \bydef \hat{g}_\pol(\rW, \rZ))$. 
\begin{lemma} \label{lem:deb-poly-entry-lim} We have $ (\rW,  \hat{\rX}_{2,\pol}^{(\mathrm{db})} \bydef \hat{\psi}_\pol(\hat{\rF}_\pol)  - \alpha_n \mI_\dim - \beta_n \hat{\rF}_\pol, \hat{\rY}_\pol) \wc (\rx, \tilde{\rx}_\pol, \hat{g}_\pol(\rx,\rz))$, where $(\rx, \tilde{\rx}_\pol,\rz) \sim \gauss{0_2}{\Sigma_\pol} \otimes \gauss{0}{1},$ and $\beta_\pol, \Sigma_\pol$ are given by:
\begin{align*}
    \beta_\pol \bydef \frac{1}{\sigma^2_\pol}\int_{\R^2} \hat{\psi}_\pol(t) (t-\rho s)\diff\mu_{\rho,\sigma_\pol}(s,t), \quad \Sigma_\pol  \bydef \frac{1}{\rho} \int_{\R} \begin{bmatrix} \rho & {t(\hat{\psi}_\pol(t) - \beta_\pol t)}  \\ {t(\hat{\psi}_\pol(t)  - \beta_\pol t)} & \rho (\hat{\psi}_\pol(t) - \alpha_\pol - \beta_\pol t)^2 \end{bmatrix} \diff \mu_\rho \boxplus \SC{\sigma_\pol}(t),
\end{align*}
where $\rho, \sigma_\pol$ are as defined in \eqref{eq:f-prop2} and $\alpha_\pol$ is as defined in \eqref{eq:step2-approx-decomp}. 
\end{lemma}
\paragraph{Step 3: Large $\pol$ Asymptotics.} The final ingredient needed to complete the proof of \Cref{thm:step3} is the following lemma, which provides the limiting values of $(\alpha_\pol, \beta_\pol, \Sigma_\pol)$ as $\pol \rightarrow \infty$.
\begin{lemma} \label{lem:alpha-beta-lim} We have $(\alpha_\pol, \beta_\pol, \Sigma_\pol) \rightarrow (\alpha, \beta, \Sigma)$ as $\pol \rightarrow \infty$, where $(\alpha, \beta, \Sigma)$ are defined as:
\begin{align*}
    \alpha &\bydef \int_{\R} \psi(t) \diff \mu_\rho \boxplus \SC{\sigma}(t), \quad   \beta \bydef \frac{1}{\sigma^2}\int_{\R^2} \psi(t) (t-\rho s)\diff\mu_{\rho,\sigma}(s,t), \\ \Sigma  &\bydef \frac{1}{\rho} \int_{\R} \begin{bmatrix} \rho & {t(\psi(t)  - \beta t)}  \\ {t(\psi(t) - \beta t)} & \rho (\psi(t) - \alpha - \beta t)^2 \end{bmatrix} \diff \mu_\rho \boxplus \SC{\sigma}(t),
\end{align*}
and $\rho, \sigma$ are as defined in \eqref{eq:f-prop2}. 
\end{lemma}
We can now complete the proof of \Cref{thm:step3}, taking these intermediate results for granted.
\begin{proof}[Proof of \Cref{thm:step3}] Since our goal is to analyze the limiting entry distribution $(\rX, \hat{\rX}_{2}^{\mathrm{(db)}}, \rY)$, we first construct a polynomial approximation for it by combining the polynomial approximation \eqref{eq:3-step-approx} with \Cref{lem:alpha-beta-lim}:
\begin{align*}
    &\left\{
\begin{array}{ll}
   (\rW, \hat{\rF}_\pol, \hat{\psi}_\pol(\hat{\rF}_\pol),  \hat{\rY}_\pol) \approxB  (\rX, \rF, \psi(\rF), \rY) & \text{by \eqref{eq:3-step-approx}} \\
    (\alpha_\pol, \beta_\pol) \rightarrow (\alpha, \beta)  & \text{by Lem.\ref{lem:alpha-beta-lim}} 
\end{array}
\right\} \\ & \qquad \qquad \explain{(a)}{\implies} (\rW, \hat{\rX}_{2,\pol}^{\mathrm{(db)}} \bydef \hat{\psi}_\pol(\hat{\rF}_\pol) - \alpha_\pol \mI_\dim - \beta_\pol \hat{\rF}_\pol, \hat{\rY}_\pol) \approxB (\rX, \hat{\rX}_2^{\mathrm{(db)}} \bydef \psi(\rF) - \alpha \mI_\dim - \beta \rF, \rY),
\end{align*}
where the implication in step (a) follows from the fact that the approximation $\approxB$ is stable under linear combinations (\Cref{lem:poly}(a)).  Now, we can use \Cref{lem:deb-poly-entry-lim} to obtain the limiting entry distribution of this polynomial approximation, and take $\pol \rightarrow \infty$ to deduce the limiting entry distribution of $(\rX, \hat{\rX}_2^{\mathrm{(db)}}, \rY)$, thanks to \Cref{lem:poly}(d):
\begin{align*}
    &(\rX, \hat{\rX}_2^{\mathrm{(db)}}, \rY) \approxB (\rW, \hat{\rX}_{2,\pol}^{\mathrm{(db)}}, \hat{\rY}_\pol) \\
    & \qquad \qquad \wc (\rx, \tilde{\rx}_\pol,  \hat{g}_\pol(\rx, \rz)) \text{ as $\dim \rightarrow \infty,$}\quad\text{where $(\rx, \tilde{\rx}_\pol, \rz) \sim \gauss{0_2}{\Sigma_\pol} \otimes \gauss{0}{1}$} &&\text{[by \Cref{lem:deb-poly-entry-lim}]} \\
    & \qquad \qquad \wc (\rx, \tilde{\rx}, {g}(\rx, \rz)) \text{ as $\pol \rightarrow \infty,$}\quad \text{where $(\rx, \tilde{\rx}, \rz) \sim \gauss{0_2}{\Sigma} \otimes \gauss{0}{1}$}  \\
    & \qquad \qquad \explain{d}{=} (\rx, \tilde{\rx}, \ry),\quad \text{where $(\rx, \tilde{\rx}) \sim \gauss{0_2}{\Sigma}, \; \ry \mid (\rx, \tilde{\rx}) \sim \nu(\cdot \mid \rx)$}.
\end{align*}
In the above display, the $\calW_2$ convergence in the second to the last step follows by recalling that $\Sigma_\pol \rightarrow \Sigma$ (\Cref{lem:alpha-beta-lim}) and $\E|g(\rx, \rz) - \hat{g}_\pol(\rx,\rz)|^2 \rightarrow 0$ (see \eqref{eq:f-prop2}), which guarantees that $ (\rx, \tilde{\rx}_\pol, \hat{g}_\pol(\rx, \rz)) \wc  (\rx, \tilde{\rx}, {g}(\rx, \rz))$. The distributional equality in the last step follows by recalling that the function $g$ was designed to sample $\ry \mid \rx \sim \nu(\cdot \mid \rx)$ via inverse-transform sampling using $\rz \sim \gauss{0}{1}$ as the source of randomness. Combining the asymptotic approximations in the above display using \Cref{lem:poly}(d) immediately gives us the characterization of the limiting entry distribution of $(\rX, \hat{\rX}_2^{\mathrm{(db)}}, \rY)$ claimed in \Cref{thm:step3}:
\begin{align*}
    (\rX, \hat{\rX}_2^{\mathrm{(db)}}, \rY) \wc (\rx, \tilde{\rx}, \ry),\quad \text{where $(\rx, \tilde{\rx}) \sim \gauss{0}{\Sigma}, \; \ry\mid (\rx, \tilde{\rx}) \sim \nu(\cdot \mid \rx)$}.
\end{align*}
From this result, we can derive the estimation error of the 3-step estimator $\hat{\rX}_3 \bydef f_2 \bullet(\hat{\rX}_2^{\mathrm{(db)}}, \rY)$ as follows:
\begin{align*}
    &\lm \frac{\E\|\rX - f_2 \bullet(\hat{\rX}_2^{\mathrm{(db)}}, \rY) \|_{\fr}^2}{\dim}  \\& \qquad \qquad \qquad = \underbrace{\lm  \E\left[ \frac{1}{\dim} \sum_{i=1}^\dim \rX[i,i]^2 \right]}_{(i)} + \lm  \E\left[ \frac{1}{\dim^2} \sum_{i\neq j} |\sqrt{\dim} \rX[i,j] - f_2(\sqrt{\dim} \hat{\rX}_2^{\mathrm{(db)}}[i,j],\sqrt{\dim} \rY[i,j])|^2 \right] \\  & \qquad \qquad \qquad  \explain{(a)}{=} \lm  \E\left[ \frac{1}{\dim^2} \sum_{i\neq j} |\sqrt{\dim} \rX[i,j] - f_2(\sqrt{\dim} \hat{\rX}_2^{\mathrm{(db)}}[i,j],\sqrt{\dim} \rY[i,j])|^2 \right] \explain{(b)}{=} \E |\rx - f_2(\tilde{\rx}, \ry) |^2.
\end{align*}
In step (a) of the above display, we used the fact that the diagonal entries of $\rX$ are negligible in the sense that $\rX \approxN H_1\bullet(\rX)$ (\Cref{prop:poly}(a)) to deduce that the first term $(i)$ vanishes, and in step (b) we used our result that $ (\rX, \hat{\rX}_2^{\mathrm{(db)}}, \rY) \wc (\rx, \tilde{\rx}, \ry)$.  This proves all the claims made in \Cref{thm:step3}. 
\end{proof}
The remainder of this subsection proves \Cref{lem:step2-decomp,lem:deb-poly-entry-lim,lem:alpha-beta-lim}. 
\subsubsection{Proof of \texorpdfstring{\Cref{lem:step2-decomp}}{lem:step2-decom}}
Since any polynomial can be written as a linear combination of monomials, it suffices to prove this result when $\hat{\psi}_\pol(\hat{\rF}_\pol) = \hat{\rF}_\pol^m$ for some $m \in \N_0.$ We decompose $\hat{\rF}_n^m$ into diagonal and off-diagonal parts:
\begin{align*}
    \hat{\rF}_n^m & = H_1 \bullet(\hat{\rF}_n^m) + \diag(\hat{\rF}_n^m),
\end{align*}
where we recall that $H_1$ represents the first Hermite polynomial, which is simply the identity function $H_1(x) = x$, and so $H_1 \bullet(\hat{\rF}_n^m)$ is the hollow matrix obtained by zeroing out the diagonals of $\hat{\rF}_n^m$. We will approximate the off-diagonal and diagonal parts separately and show that:
\begin{align}
     H_1 \bullet(\hat{\rF}_n^m) & \approxN \beta_{n} \hat{\rF}_n + \sum_{\ell = 2}^m c_{\ell,\pol} \cdot \grmat{P_\ell}{\hat{\rF}_n}, \label{eq:step2-decomp-1}\\  \diag(\hat{\rF}_n^m) &\approxN \alpha_\pol  \mI_\dim\label{eq:step2-decomp-2}
\end{align}
for suitable constants $\alpha_\pol,\beta_\pol, \{c_{\ell,\pol}\}$, where $P_\ell$ denotes a bi-rooted path of lengths $\ell$ for any $\ell \in \N$. Note that since $\approxN$ is stable under linear combinations (\Cref{lem:poly}), these two claims immediately give the approximation claimed in \Cref{lem:step2-decomp}:
\begin{align*}
     \hat{\rF}_n^m & \approxN \alpha_\pol \cdot \mI_\dim +  \beta_{n} \hat{\rF}_n + \sum_{\ell = 2}^m c_{\ell,\pol} \cdot \grmat{P_\ell}{\hat{\rF}_n}. 
\end{align*}
Thus, the proof reduces to proving \eqref{eq:step2-decomp-1} and \eqref{eq:step2-decomp-2}. Note that if $m=0,$ then $\hat{\rF}_\pol^m=\mI_\dim$ and so $H_1 \bullet(\hat{\rF}_n^m)=0_{\dim\times\dim}$ and $\diag(\hat{\rF}_n^m)=\mI_\dim.$ In this case, \eqref{eq:step2-decomp-1}, \eqref{eq:step2-decomp-2} trivially hold, with $\beta_\pol=0,c_{2:m,\pol}=0,$ and $\alpha_\pol=0$ for all $\pol\in\N.$ Hence, we assume that $m\geq 1$ in the remainder of the proof. 
\paragraph{Step 1: Approximation of the Off-Diagonal Part.} We first prove \eqref{eq:step2-decomp-1}. We observe that we can express each non-diagonal entry of $\hat{\rF}_\pol^m$ in terms of a ``non-injective'' analog of the matrix graph polynomial corresponding to a  length-$m$ bi-rooted path graph $P_m$:
\begin{align*}
    \hat{\rF}_\pol^m[i,j]&= \sum_{\substack{\phi: V(P_m) \rightarrow [\dim] \\ \phi(\grt_1(P_m)) = i \\ \phi(\grt_2(P_m)) = j}} \prod_{ \substack{e \in E(P_m) \\ \partial e = \{u,v\}}} \hat{\rF}_\pol[\phi(u), \phi(v)].
\end{align*}
Unlike the matrix graph polynomials introduced in \Cref{def:matrix-graph-poly}, the sum in the display above ranges over all functions $\phi: V(P_m) \to [\dim]$, including non-injective ones. To express $\hat{\rF}_\pol^m[i,j]$ in terms of the (injective) matrix graph polynomials, we proceed as follows:
\begin{itemize}
    \item First, we can associate any function $\phi: V(P_m) \to [\dim]$ with a partition $\pi \in \calP(V(P_m))$ obtained by placing two vertices in the same block if and only if they are assigned the same label by $\phi$.
    \item We can then sum over $\phi: V(P_m) \to [\dim]$ in two steps: first, we sum over all partitions $\pi \in \calP(V(P_m))$ and then over the labels assigned to the blocks of $\pi$, which can be viewed as an injective labeling function from $V(G_\pi)$ to $[\dim]$, where $G_\pi \bydef (P_m)_\pi$ denotes the $\pi$-quotient of $P_m$ (see \Cref{def:quotient-graph}). 
\end{itemize}
This gives the following formula for the off-diagonal part in terms of the matrix graph polynomials:
\begin{align} \label{eq:F-matpol}
    H_1 \bullet(\hat{\rF}^m) & = \sum_{\pi\in \mathcal{P}(V(P_m))} \grmat{G_\pi}{\hat{\rF}_\pol}.
\end{align}
We can approximate the RHS by appealing to \Cref{cor:inner}, which showed that: 
\begin{align*}
    \grmat{G}{\hat{\rF}_\pol} \approxN \begin{cases}
        0_{\dim\times\dim}&\text{if }G\text{ is not an open cactus}\\
        a_\pol(G) \cdot \grmat{\path(G)}{\hat{\rF}_\pol}\text{ for some $\dim$-indep. const. $a(G)$} &\text{if }G\text{ is an open cactus}
    \end{cases}.
\end{align*}
This gives:
\begin{align*}
       H_1 \bullet(\hat{\rF}_\pol^m) \explain{\eqref{eq:F-matpol}}{=}\sum_{\pi\in \mathcal{P}(V(P_m))} \grmat{G_\pi}{\hat{\rF}_\pol}\approxN \sum_{\substack{\pi\in \mathcal{P}(V(P_m))\\G_\pi\text{ is an open cactus}}} \grmat{G_\pi}{\hat{\rF}_\pol}&\approxN \sum_{\substack{\pi\in \mathcal{P}(V(P_m))\\G_\pi\text{ is an open cactus}}} a_\pol(G_\pi)\grmat{\path(G_\pi)}{\hat{\rF}_\pol} \\
       & \explain{(a)}{=} \beta_n \hat{\rF}_\pol + \sum_{\ell = 2}^m c_{\ell,\pol} \cdot \grmat{P_\ell}{\hat{\rF}_n}
\end{align*}
for suitable $\dim$-independent constants $\beta_\pol, \{c_{\ell,\pol}\}$. In step (a) in the above display, we grouped terms corresponding to paths of the same length together and noted that for the path $P_1$ of length $1$, $\grmat{P_1}{\hat{\rF}_\pol} = \hat{\rF}_\pol$. This completes our approximation of the off-diagonal part of $\hat{\rF}_\pol^m$ and proves \eqref{eq:step2-decomp-1}. 
\paragraph{Step 2: Approximation of the Diagonal Part.} Next, we approximate the diagonal part and prove \eqref{eq:step2-decomp-2}: $\diag(\hat{\rF}_\pol^m) \approx \alpha_\pol \mI_\dim$ for a suitable choice of the constant $\alpha_\pol$. In fact, to ensure that this approximation holds, we will find a value of $\alpha_\pol$ such that:
\begin{align*}
    \lim_{\dim \rightarrow \infty} \frac{\E \| \diag(\hat{\rF}_\pol^m) - \alpha_\pol \mI_\dim  \|_{\fr}^2}{ \dim} & = 0.
\end{align*}
Expanding the squared norm on the LHS, we find that:
\begin{align} \label{eq:diag-approx-error}
     \lim_{\dim \rightarrow \infty} \frac{\E \| \diag(\hat{\rF}_\pol^m) - \alpha_\pol \mI_\dim  \|_{\fr}^2}{ \dim} & = \lim_{\dim \rightarrow \infty} \Bigg(   \alpha_\pol^2 - 2 \alpha_\pol \underbrace{\frac{\E \Tr[\hat{\rF}_\pol^m]}{\dim}}_{(i)}  + \underbrace{\E \left[ \frac{1}{\dim} \sum_{i=1}^\dim \hat{\rF}_\pol^m[i,i]^2 \right]}_{(ii)}\Bigg).
\end{align}
To further simplify the RHS, we exploit the Gaussian equivalence result of \Cref{cor:star-gauss-eq}:
\begin{align} \label{eq:diag-approx-gauss-eq}
    \hat{\rF}_\pol \bydef \hat{f}_\pol \bullet(\rW, \rZ) \stareq \rho \rW + \sigma_\pol \rZ \; \text{ with } \rho \bydef \E_{\rw,\rz \explain{i.i.d.}{\sim}\gauss{0}{1}}[\rw \hat{f}_\pol(\rw,\rz)], \; \sigma^2_\pol \bydef \E_{\rw,\rz \explain{i.i.d.}{\sim}\gauss{0}{1}}\hat{f}_\pol^2(\rw,\rz) - \rho^2,
\end{align}
where $\rW$ is the normalized signal matrix, and $\rZ$ is a $\GOE{\dim}$ matrix sampled independently of $\rW$.  Using this Gaussian equivalence, we can write the limiting values of the expectations $(i)$ and $(ii)$ in \eqref{eq:diag-approx-error} as follows:
\begin{itemize}
    \item Combining the Gaussian equivalence with \Cref{fact:application}(a) gives the following formula for the limiting value of $(i)$: 
    \begin{subequations} \label{eq:diag-approx-gauss-eq-conseq}
    \begin{align} 
        (i) \bydef \lim_{\dim \rightarrow \infty} \frac{\E \Tr[\hat{\rF}_\pol^m]}{\dim} & =  \lim_{\dim \rightarrow \infty} \frac{\E \Tr[(\rho \rW + \sigma_\pol \rZ)^m]}{\dim}.
    \end{align}
    \item For the expectation $(ii)$ in \eqref{eq:diag-approx-error}, we observe that we can write this as the expectation of a ``non-injective'' analog of the scalar graph polynomial (introduced in \Cref{def:scalar-graph-pol}) corresponding to the graph $H$ consisting of two $m$-cycles fused at a single shared vertex (thus forming an ``8'' shape):
    \begin{align*}
       \frac{1}{\dim} \sum_{i=1}^\dim \hat{\rF}_\pol^m[i,i]^2  & = \frac{1}{\dim} \sum_{\phi: V(H) \to [\dim]} \prod_{\substack{e \in E(H) \\ \partial e = \{u,v\}}} \hat{\rF}_\pol[\phi(u), \phi(v)]  \explain{(a)}{=} \sum_{\pi \in \calP(V(H))} \grTr{H_\pi}{\hat{\rF}_\pol},
    \end{align*}
    where the equality marked (a) is obtained by using $H_\pi$ to denote the $\pi$-quotient of $H$ (\Cref{def:quotient-graph}) and following the same line of reasoning used to obtain \eqref{eq:F-matpol}. Since $H$ is an even graph, all quotient graphs arising in the expansion above are also even. Hence, the $\star$-Gaussian equivalence in \eqref{eq:diag-approx-gauss-eq} allows us to safely replace $\hat{\rF}_\pol$ with the Gaussian equivalent $\rho \rW + \sigma_\pol \rZ$ to obtain:
    \begin{align}
        (ii) \bydef \lim_{\dim \rightarrow \infty} \E\left[  \frac{1}{\dim} \sum_{i=1}^\dim \hat{\rF}_\pol^m[i,i]^2 \right] & =  \lim_{\dim \rightarrow \infty} \E\left[  \frac{1}{\dim} \sum_{i=1}^\dim (\rho \rW + \sigma_\pol \rZ)^m[i,i]^2 \right]
    \end{align}
    \end{subequations}
\end{itemize}
Plugging the formulas for the terms $(i),(ii)$ obtained \eqref{eq:diag-approx-gauss-eq-conseq} into \eqref{eq:diag-approx-error}, we obtain:
\begin{align}
    \lim_{\dim \rightarrow \infty} \frac{\E \| \diag(\hat{\rF}_\pol^m) - \alpha_\pol \mI_\dim  \|_{\fr}^2}{ \dim} & = \lim_{\dim \rightarrow \infty} \Bigg(   \alpha_\pol^2 - 2 \alpha_\pol \underbrace{ \frac{\E \Tr[(\rho \rW + \sigma_\pol \rZ)^m]}{\dim}}_{(i)}  + \underbrace{\E\left[  \frac{1}{\dim} \sum_{i=1}^\dim (\rho \rW + \sigma_\pol \rZ)^m[i,i]^2 \right]}_{(ii)}\Bigg) \nonumber \\
    & \explain{(a)}{=} \lim_{\dim \rightarrow \infty} \Bigg(   \alpha_\pol^2 - 2 \alpha_\pol \underbrace{ \frac{\E \Tr[(\rho \rW + \sigma_\pol \rZ)^m]}{\dim}}_{(i)}  + \Bigg(\frac{\E \Tr[(\rho \rW + \sigma_\pol \rZ)^m]}{\dim}\Bigg)^2\Bigg), \label{eq:diag-approx-almost-there}
\end{align}
where in step (a), we used the following concentration property of rotationally invariant random matrices to simplify the term (ii).
\begin{claim} \label{claim:local-law} For any $\rho,\sigma\in\R$ and $m\in\N,$ $\E\left[  \frac{1}{\dim} \sum_{i=1}^\dim (\rho \rW + \sigma \rZ)^m[i,i]^2 \right] =  \left(\frac{\E \Tr[(\rho \rW + \sigma \rZ)^m]}{\dim}\right)^2 + o_\dim(1)$. 
\end{claim}
\begin{proof} The proof follows by an application of a textbook concentration result for the sum of a $\GOE{\dim}$ matrix $\rZ$ and an independent random matrix $\rW$ \citep[Lem. 5.4.9]{anderson2010introduction}. See \Cref{sec:local-law} in the appendix for details. \looseness=-1 
\end{proof}
Continuing our analysis from \eqref{eq:diag-approx-almost-there}, we obtain:
\begin{align*}
    \lim_{\dim \rightarrow \infty} \frac{\E \| \diag(\hat{\rF}_\pol^m) - \alpha_\pol \mI_\dim  \|_{\fr}^2}{ \dim} &= \lim_{\dim \rightarrow \infty} \Bigg(   \alpha_\pol^2 - 2 \alpha_\pol \underbrace{ \frac{\E \Tr[(\rho \rW + \sigma_\pol \rZ)^m]}{\dim}}_{(i)}  + \Bigg(\frac{\E \Tr[(\rho \rW + \sigma_\pol \rZ)^m]}{\dim}\Bigg)^2\Bigg) \\
    & = \left( \alpha_\pol - \int_{\R} t^m \diff \mu_\rho \boxplus \SC{\sigma_\pol}(t) \right)^2,
\end{align*}
where in the last step we simplified the term (i) by recalling that the spectral measure of $\rho \rX + \sigma_\pol \rZ$ converges in expected moments to $\mu_\rho \boxplus \SC{\sigma_\pol}$ (\Cref{fact:RMT}(b)). In particular, taking $\alpha_\pol$ as: $$\alpha_\pol = \int_{\R} t^m \diff \mu_\rho \boxplus \SC{\sigma_\pol}(t)  = \int_{\R}\hat{\psi}_\pol(t) \diff \mu_\rho \boxplus \SC{\sigma_\pol}(t)$$ guarantees that $\diag(\hat{\rF}_\pol^m) \approxN \alpha_\pol \mI_\dim$, which proves \eqref{eq:step2-decomp-2}. This concludes the proof of \Cref{lem:step2-decomp}.  
\subsubsection{Proof of \texorpdfstring{\Cref{lem:deb-poly-entry-lim}}{lem:deb-poly-entry-lim}}
We now prove \Cref{lem:deb-poly-entry-lim}. Recall that from \Cref{lem:step2-decomp}, we have the following approximation for $\hat{\rX}_{2,\pol}^{(\mathrm{db})}$:
\begin{align} \label{eq:step2-decomp-recall}
    \hat{\rX}_{2,\pol}^{\mathrm{(db)}} \bydef \hat{\psi}_\pol(\hat{\rF}_\pol) - \alpha_\pol \mI_\dim - \beta_\pol \hat{\rF}_\pol & \approxN \sum_{\ell = 2}^{\poldeg{\hat{\psi}_\pol}} c_{\ell,\pol} \cdot \grmat{P_{\ell}}{\hat{\rF}_\pol},
\end{align}
where for any $\ell \in \N$, $P_\ell$ denotes the bi-rooted path of length $\ell$. We first derive an explicit formula for $\beta_\pol$, and then analyze the limiting entry distribution of $\hat{\rX}_{2,\pol}^{(\mathrm{db})}$. 
\paragraph{Step 1: Computing $\beta_\pol$.} Since the approximation $\approxN$ preserves high-dimensional limits of inner products (see \Cref{lem:poly}(c)), the basic idea will be to compute the limiting inner product of both sides of the approximation in \eqref{eq:step2-decomp-recall} with two convenient matrices and obtain two equations,  which we will use to solve for $\beta_\pol$. \looseness=-1
\begin{enumerate}
    \item First, we take inner products of both sides of \eqref{eq:step2-decomp-recall} with $\hat{\rF}_\pol$ to obtain:
\begin{align} \label{eq:beta-eq1-LHS}
    \lim_{\dim \rightarrow \infty} \frac{\E\ip{\hat{\psi}_\pol(\hat{\rF}_\pol) - \beta_\pol \hat{\rF}_\pol}{\hat{\rF}_\pol}}{\dim} & = \lim_{\dim \rightarrow \infty}  \sum_{\ell = 2}^{\poldeg{\hat{\psi}_\pol}}  c_{\ell,\pol} \cdot \frac{\E\ip{\grmat{P_{\ell}}{\hat{\rF}_\pol}}{\hat{\rF}_\pol}}{\dim},
\end{align}
where we note that $\langle{\hat{\rF}_\pol},{\mI_\dim}\rangle = 0$ because $\hat{\rF}_\pol \bydef \hat{f}_\pol \bullet(\rW, \rZ)$ has zero diagonals.  To compute the inner product on the left-hand side, we use the Gaussian equivalence $\hat{\rF}_\pol \bydef \hat{f}_\pol \bullet(\rW, \rZ) \stareq (\rho \rW + \sigma_\pol \rZ)$ from \Cref{cor:star-gauss-eq}:
\begin{align*}
    \lim_{\dim \rightarrow \infty} \frac{\E\ip{\hat{\psi}_\pol(\hat{\rF}_\pol) - \beta_\pol \hat{\rF}_\pol}{\hat{\rF}_\pol}}{\dim} & \explain{Cor. \ref{cor:star-gauss-eq}}{=}  \lim_{\dim \rightarrow \infty} \frac{\E\ip{\hat{\psi}_\pol(\rho \rW + \sigma_\pol \rZ) - \beta_\pol \cdot (\rho \rW + \sigma_\pol \rZ)}{\rho \rW + \sigma_\pol \rZ}}{\dim} \\
    & =  \int_{\R} (\hat{\psi}_\pol(t) - \beta_\pol t) \cdot t \diff \mu_\rho \boxplus \SC{\sigma_\pol}(t),
\end{align*}
where the last step follows from recalling that the spectral measure of $\rho \rW + \sigma_\pol \rZ$ converges to the free additive convolution $\mu_\rho \boxplus \SC{\sigma_\pol}$ (\Cref{fact:RMT}(b)). To compute the inner product on the right-hand side of \eqref{eq:beta-eq1-LHS}, we interpret $\hat{\rF}_\pol$ as a matrix graph polynomial corresponding to a path of length $1$ and use the correlation formula for matrix graph polynomials from \Cref{thm:inner}. This leads to the equation:
\begin{align} \label{eq:debiasing-eq1}
    \int_{\R} (\hat{\psi}_\pol(t) - \beta_\pol t) \cdot t \diff \mu_\rho \boxplus \SC{\sigma_\pol}(t) & = \sum_{\ell = 2}^{\poldeg{\hat{\psi}_\pol}} c_{\ell,\pol} \cdot \frcum_{\ell + 1}(\mu) \cdot \rho^{\ell+1}. 
\end{align}
\item Next, we take inner products of both sides of \eqref{eq:step2-decomp-recall} with $H_1\bullet(\rW)$ (the hollow matrix obtained by zeroing out the diagonal entries of $\rW$) to obtain:
\begin{align} \label{eq:reuse-calc-corr}
    \lim_{\dim \rightarrow \infty} \frac{\E\ip{\hat{\psi}_\pol(\hat{\rF}_\pol) - \beta_\pol \hat{\rF}_\pol}{H_1\bullet(\rW)}}{\dim} & = \lim_{\dim \rightarrow \infty} \sum_{\ell = 2}^{\poldeg{\hat{\psi}_\pol}}   c_{\ell,\pol} \cdot  \frac{\E\ip{\grmat{P_{\ell}}{\hat{\rF}_\pol}}{\rW}}{\dim},
\end{align}
where we noted that $\ip{H_1 \bullet(\rW)}{\mI_\dim} = 0$ and $\ip{\grmat{P_{\ell}}{\hat{\rF}_\pol}}{H_1 \bullet(\rW)} = \ip{\grmat{P_{\ell}}{\hat{\rF}_\pol}}{\rW}$ since both $H_1 \bullet(\rW), \grmat{P_{\ell}}{\hat{\rF}_\pol}$ have zero diagonals. 
As before, we use the Gaussian equivalence $$(H_1 \bullet(\rW), \hat{\rF}_\pol \bydef \hat{f}_\pol \bullet(\rW, \rZ)) \stareq (\rW, \rho \rW + \sigma_\pol \rZ)$$ from \Cref{cor:star-gauss-eq} to compute the inner product on the left-hand side and the correlation formula for matrix graph polynomials from \Cref{thm:inner} to compute the RHS. This leads to the equation:
\begin{align} \label{eq:debiasing-eq2}
    \int_{\R}  (\hat{\psi}_\pol(t) - \beta_\pol t) \cdot s \diff \ov{\rho}{\sigma_\pol}(s,t) & = \sum_{\ell = 2}^{\poldeg{\hat{\psi}_\pol}} c_{\ell,\pol} \cdot \frcum_{\ell + 1}(\mu) \cdot \rho^{\ell}. 
\end{align}
\end{enumerate}
Comparing the RHS of \eqref{eq:debiasing-eq1} and \eqref{eq:debiasing-eq2}, we obtain:
\begin{align} \label{eq:debiasing-eq}
    \int_{\R} t (\hat{\psi}_\pol(t) - \beta_\pol t) \diff \mu_\rho \boxplus \SC{\sigma_\pol}(t) & = \rho  \int_{\R} s (\hat{\psi}_\pol(t) - \beta_\pol t) \diff \ov{\rho}{\sigma_\pol}(s,t).
\end{align}
Solving this equation for $\beta_\pol$ gives:
\begin{align} \label{eq:beta_pol-final-formula}
    \beta_\pol & = \frac{\int_{\R^2} \hat{\psi}_\pol(t) \cdot (t - \rho s) \diff \ov{\rho}{\sigma_\pol}(s,t) }{\int_{\R^2} t (t- \rho s)  \ov{\rho}{\sigma_\pol}(s,t)} = \frac{1}{\sigma_\pol^2} \int_{\R^2} \hat{\psi}_\pol(t) \cdot (t - \rho s) \diff \ov{\rho}{\sigma_\pol}(s,t),
\end{align}
where the last inequality follows by recalling from \Cref{fact:RMT}(c) that $\ov{\rho}{\sigma_\pol}$ represents the limiting overlap measure for $(\rW, \rho \rW + \sigma_\pol \rZ)$, and so:
\begin{align*}
    \int_{\R^2} t (t- \rho s)  \ov{\rho}{\sigma_\pol}(s,t) & = \lim_{\dim \rightarrow \infty} \frac{\E \ip{\rho \rW + \sigma_\pol \rZ}{\sigma_\pol \rZ}}{\dim} \explain{(a)}{=} \sigma_\pol^2,
\end{align*}
where we explicitly computed $\E \|\rZ\|_{\fr}^2 = \dim+1$ for a $\GOE{\dim}$ matrix $\rZ$ to obtain the equality (a). The formula for $\beta_\pol$ in \eqref{eq:beta_pol-final-formula} is precisely the one claimed in \Cref{lem:deb-poly-entry-lim}. This concludes step (1). 
\paragraph{Step 2: Characterization of the Limiting Entry Distribution.} Lastly, we characterize the limiting entry distribution of $(\rW, \hat{\rX}_{2,\pol}^{(\mathrm{db})} \bydef \hat{\psi}_\pol(\hat{\rF}_\pol) - \alpha_\pol \mI_\dim - \beta_\pol \hat{\rF}_\pol, \hat{\rY}_\pol \bydef \hat{g}_\pol \bullet(\rW,\rZ))$. Again, our starting point is the approximation from \Cref{lem:step2-decomp}:
\begin{align*}
    (\rW, \hat{\rX}_{2,\pol}^{(\mathrm{db})} \bydef \hat{\psi}_\pol(\hat{\rF}_\pol) - \alpha_\pol \mI_\dim - \beta_\pol \hat{\rF}_\pol, \hat{\rY}_\pol \bydef \hat{g}_\pol \bullet(\rW,\rZ)) & \approxN \left( \rW, \sum_{\ell=2}^{\poldeg{\hat{\psi}_\pol}} c_{\ell,\pol} \cdot \grmat{P_{\ell}}{\hat{\rF}_\pol},  \;\; \hat{g}_\pol \bullet(\rW,\rZ)\right). 
\end{align*}
Since the approximation $\approxN$ preserves the limiting entry distribution (\Cref{lem:poly}(d)), it suffices to determine the limiting entry distribution of the matrices on the RHS of the above display, which can be done by appealing to our result on the limiting entry distribution of matrix graph polynomials (\Cref{thm:matrix-graph-poly}), which states that:
\begin{align*}
    \left( \rW, \sum_{\ell=2}^{d_\pol} c_{\ell,\pol} \cdot \grmat{P_{\ell}}{\hat{\rF}_\pol},  \;\; \hat{g}_\pol \bullet(\rW,\rZ)\right) \momc (\rx, \rg_2, \rg_3, \dotsc, \rg_{d_\pol}, \rz), \quad \text{where } d_\pol \bydef \poldeg{\hat{\psi}_\pol}. 
\end{align*}
In the above display, $(\rw, \rg_{2}, \dotsc, \rg_{d_\pol} \rz)$ are a collection of jointly Gaussian random variables with $\rw, \rz \explain{i.i.d.}{\sim} \gauss{0}{1}$ and $\rz \indep (\rw, \rg_{2}, \dotsc, \rg_{d_\pol})$. From this result we can immediately deduce that:
\begin{align} \label{eq:path-mom-conv}
    (\rW, \hat{\rX}_{2,\pol}^{(\mathrm{db})}, \hat{\rY}_\pol) & \approxN \left( \rW, \sum_{\ell=2}^{d_\pol} c_{\ell,\pol} \cdot \grmat{P_{\ell}}{\hat{\rF}_\pol},  \;\; \hat{g}_\pol \bullet(\rW,\rZ)\right) \momc \left(\rx, \tilde{\rx}_\pol \bydef \sum_{\ell=2}^{d_\pol} c_{\ell,\pol} \cdot \rg_\ell, \; \;  \hat{g}_\pol(\rx,\rz) \right). 
\end{align}
In particular, this means that $ (\rW, \hat{\rX}_{2,\pol}^{(\mathrm{db})}, \hat{\rY}_\pol) \wc (\rx, \tilde{\rx}_\pol, \hat{g}_\pol(\rx,\rz))$, where $(\rx, \tilde{\rx}_\pol, \rz)$ are jointly Gaussian with $\rx,\rz \explain{i.i.d.}{\sim} \gauss{0}{1}$ and $\rz \indep (\rx, \tilde{\rx}_\pol)$,  as claimed in \Cref{lem:deb-poly-entry-lim}. To complete the proof of \Cref{lem:deb-poly-entry-lim}, we only need to characterize the covariance of $(\rx, \tilde{\rx}_\pol)$, which we can do by exploiting the fact that they represent the limiting entry distribution (in moments) of the matrices $(\rW, \sum_{\ell\in [d_\pol]\backslash\{1\}} c_{\ell,\pol} \cdot \grmat{P_{\ell}}{\hat{\rF}_\pol})$:
\begin{itemize} \item We can compute $\E[\tilde{\rx}_n^2]$ from the empirical second moment of the entries of $\sum_{\ell\in [d_\pol]\backslash\{1\}}  c_{\ell,\pol} \cdot \grmat{P_{\ell}}{\hat{\rF}_\pol}$.
\begin{align}
   \E[\tilde{\rx}_\pol^2] & \explain{\eqref{eq:path-mom-conv}}{=} \lim_{\dim \rightarrow \infty} \frac{1}{\dim(\dim - 1)} \cdot \E \left[ \sum_{i\neq j} \left( \sum_{\ell = 2}^{d_\pol} c_{\ell,\pol} \cdot \sqrt{\dim} \cdot \grmat{P_{\ell}}{\hat{\rF}_\pol}[i,j] \right)^2\right] =  \lim_{\dim \rightarrow \infty} \frac{\E \left\|\sum_{\ell = 2}^{d_\pol} c_{\ell,\pol} \cdot  \grmat{P_{\ell}}{\hat{\rF}_\pol} \right\|_{\fr}^2}{\dim}  \nonumber \\
   & \explain{(a)}{=}  \lim_{\dim \rightarrow \infty} \frac{\E \left\|\hat{\psi}_\pol(\hat{\rF}_\pol) - \alpha_\pol \mI_\dim - \beta_\pol \hat{\rF}_\pol\right\|_{\fr}^2}{\dim} \nonumber \\
   & \explain{(b)}{=} \lim_{\dim \rightarrow \infty} \frac{\E \left\|\hat{\psi}_\pol(\rho \rW + \sigma_\pol \rZ) - \alpha_\pol \mI_\dim - \beta_\pol \cdot (\rho \rW + \sigma_\pol \rZ)\right\|_{\fr}^2}{\dim} \nonumber  \\ &\explain{(c)}{=} \int_{\R} (\hat{\psi}_\pol(t)-\alpha_\pol -  \beta_{\pol} t)^2\diff\mu_{\rho}\boxplus \mu_{\mathrm{SC}(\sigma_\pol)}(t). \label{eq:result1-comb}
\end{align}
In step (a) in the above display, we used the approximation in \eqref{eq:path-mom-conv} and the fact that the approximation $\approxN$ preserves the limiting squared Frobenius norm (\Cref{lem:poly}(c)). In Step (b), we used the Gaussian equivalence $\hat{\rF}_\pol \stareq \rho \rW + \sigma_\pol \rZ$ from \Cref{cor:star-gauss-eq}, and in Step (c) we used the fact that the spectral measure of $\rho \rW + \sigma_\pol \rZ$ converges to $\mu_\rho \boxplus \SC{\sigma_\pol}$ in expected moments. 
\item Similarly, we can compute $\E[\tilde{\rx}_\pol {\rx}]$ by analyzing the empirical correlation between the entries of $(\sum_{\ell\in [d_\pol]\backslash\{1\}} c_{\ell,\pol} \cdot \grmat{P_{\ell}}{\hat{\rF}_\pol}, \rW)$.
\begin{align}
    \E[\tilde{\rx}_\pol \rx] & \explain{\eqref{eq:path-mom-conv}}{=} \lim_{\dim \rightarrow \infty} \frac{1}{\dim(\dim - 1)} \cdot \E \left[ \sum_{i\neq j} \bigg( \sum_{\ell = 2}^{d_n}c_{\ell,\pol} \cdot \sqrt{\dim} \cdot \grmat{P_{\ell}}{\hat{\rF}_\pol}[i,j] \bigg) \cdot (\sqrt{\dim} \rW[i,j])\right] \nonumber \\ &=  \lim_{\dim \rightarrow \infty} \sum_{\ell = 2}^{d_n}   c_{\ell,\pol} \cdot  \frac{\E\ip{\grmat{P_{\ell}}{\hat{\rF}_\pol}}{\rW}}{\dim}   \explain{(d)}{=}  \int_{\R^2}  s(\hat{\psi}_\pol(t) - \beta_\pol t)  \diff\ov{\rho}{\sigma_\pol}(s,t) \nonumber \\ &\explain{\eqref{eq:debiasing-eq}}{=}  \frac{1}{\rho}\int_{\R} t (\hat{\psi}_\pol(t) - \beta_\pol t) \diff \mu_\rho \boxplus \SC{\sigma_\pol}(t), \label{eq:result2-comb}
\end{align}
where in step (d), we reused our calculations from \eqref{eq:reuse-calc-corr} and \eqref{eq:debiasing-eq2}. 
\end{itemize}Combining our results from \eqref{eq:result1-comb} and \eqref{eq:result2-comb}, we have shown that $(\rx, \tilde{\rx}_\pol) \sim \gauss{0}{\mSigma_\pol}$, where:
\begin{align*}
    \mSigma_\pol \bydef \frac{1}{\rho} \int_{\R} \begin{bmatrix} \rho & {t(\psi(t)  - \beta_\pol t)}  \\ {t(\psi(t)- \beta_\pol t)} & \rho (\psi(t) - \alpha_\pol - \beta_\pol t)^2 \end{bmatrix} \diff \mu_\rho \boxplus \SC{\sigma_\pol}(t),
\end{align*}
as claimed in \Cref{lem:deb-poly-entry-lim}. This completes the proof of \Cref{lem:deb-poly-entry-lim}.
\subsubsection{Proof of \texorpdfstring{\Cref{lem:alpha-beta-lim}}{lem:alpha-beta-lim}}
Lastly, we complete the proof of \Cref{lem:alpha-beta-lim} by computing $\lim_{\pol \rightarrow \infty} (\alpha_\pol, \beta_\pol, \Sigma_\pol)$. We focus on computing $\lim_{\pol \rightarrow \infty} \beta_\pol$; the limit values of $(\alpha_\pol,\Sigma_\pol)$ follow from an analogous argument. Recalling the definition of $\beta_\pol$ from \Cref{lem:deb-poly-entry-lim}, we have:
\begin{align*}
    \lmp\beta_{\pol}& \bydef \lmp\frac{1}{\sigma_\pol^2}\int \hat{\psi}_\pol(t)(t-\rho s)\diff\mu_{\rho,\sigma_{\pol}}(s,t)\\
    &=\frac{1}{\sigma^2}\lmp\int \hat{\psi}_\pol(t)(t-\rho s)\diff\mu_{\rho,\sigma_{\pol}}(s,t)\qquad\text{[since $\sigma_\pol \rightarrow \sigma$ by \Cref{prop:poly}(c)]}\\
    &= \frac{1}{\sigma^2}\lmp\left(\int \psi(t)(t-\rho s)\diff\mu_{\rho,\sigma_{\pol}}(s,t)+\int (\hat{\psi}_\pol(t)-\psi(t))(t-\rho s)\diff\mu_{\rho,\sigma_{\pol}}(s,t)\right)\\
    &\explain{(a)}{=} \frac{1}{\sigma^2}\int \psi(t)(t-\rho s)\diff\mu_{\rho,\sigma}(s,t)+\frac{1}{\sigma^2} \cdot \lmp\underbrace{\int (\hat{\psi}_\pol(t)-\psi(t))(t-\rho s)\diff\mu_{\rho,\sigma_\pol}(s,t)}_{\bydef e_\pol}\\
    &\explain{(b)}{=}\frac{1}{\sigma^2}\int \psi(t)(t-\rho s)\diff\mu_{\rho,\sigma}(s,t) \bydef\beta. 
\end{align*}
In step (a) of the above display, we recalled that $\ov{\sigma}{\rho_\pol} \rightarrow \ov{\rho}{\sigma}$ in moments (\Cref{fact:RMT}(d)). In step (b), we controlled the error introduced by replacing the polynomial approximation $\hat{\psi}_\pol$ by $\psi$ using the Cauchy-Schwarz inequality:
\begin{align*}
    e_\pol^2\leq \left( \int (\hat{\psi}_\pol(t)-\psi(t))^2\diff\mu_{\rho}\boxplus \mu_{\mathrm{SC}(\sigma_\pol)}(t) \right) \cdot \underbrace{\left( \int(t-\rho s)^2\diff\mu_{\rho,\sigma_\pol}(s,t) \right)}_{(\spadesuit)},
\end{align*}
which indeed vanishes as $\pol \rightarrow \infty$ since $\|\hat{\psi}_\pol - \psi\|_{L^2(\mu_\rho \boxplus \SC{\sigma_\pol})} \rightarrow 0$ as $\pol \rightarrow \infty$ (\Cref{prop:poly}(d)), and the second term $(\spadesuit)$ in the above display remains bounded since $\ov{\sigma}{\rho_\pol} \rightarrow \ov{\rho}{\sigma}$ in moments.  An analogous argument gives:
\begin{align*}
    \alpha_\pol &\bydef \int_{\R}\hat{\psi}_\pol(t) \diff\mu_{\rho}\boxplus \mu_{\mathrm{SC}(\sigma_\pol)}(t) \rightarrow \int_{\R}\psi(t) \diff\mu_{\rho}\boxplus \mu_{\mathrm{SC}(\sigma)}(t) \bydef \alpha \\ 
   \mSigma_\pol &\bydef \frac{1}{\rho} \int_{\R} \begin{bmatrix} \rho & {t(\psi(t)  - \beta_\pol t)}  \\ {t(\psi(t) - \beta_\pol t)} & \rho (\psi(t) - \alpha_\pol - \beta_\pol t)^2 \end{bmatrix} \diff \mu_\rho \boxplus \SC{\sigma_\pol}(t)  \\ &\rightarrow   {\frac{1}{\rho}\int \begin{bmatrix}
        \rho &t(\psi(t)-\beta t) \\
        t(\psi(t)-\beta t) & \rho(\psi(t)-\alpha -\beta t)^2
    \end{bmatrix}\diff \mu_\rho \boxplus \SC{\sigma}} {\bydef \mSigma},
\end{align*}
which concludes the proof of \Cref{lem:alpha-beta-lim}.

\subsection{Proof of \texorpdfstring{\Cref{lem:beta-Sigma}}{lem:beta-Sigma}} Recall that our goal is to construct consistent estimators for the parameters $(\alpha, \beta, \mSigma)$ introduced in \Cref{thm:step3}. We first design estimators for $(\alpha,\mSigma),$ which is straightforward, and then for $\beta$, which requires a bit more work. 
\paragraph{Step 1: Estimating $\alpha,\mSigma$.} The formulas for $\alpha, \mSigma$ suggest natural consistent estimators for them. Indeed, since $\mu_\rho \boxplus \SC{\sigma}$ represents the limiting spectral measure of $\rho \rX + \sigma \rZ$ where $\rZ$ is a $\GOE{\dim}$ matrix sampled independently of $\rX$ (\Cref{fact:RMT}(b)), we have:
\begin{align*}
     \alpha \bydef \int_{\R} \psi(t) \diff \mu_\rho \boxplus \SC{\sigma}(t) = \plim_{\dim \rightarrow \infty} \frac{\Tr[\psi(\rho \rX + \sigma \rZ)]}{\dim} \explain{(a)}{=} \plim_{\dim \rightarrow \infty} \hat{\ralpha}_\dim \bydef  {\frac{\Tr[\psi(\rF)]}{\dim}} \quad \text{ where } \rF \bydef f_1 \bullet(\rY),
\end{align*}
where in step (a), we used the fact that $\rF$ and $(\rho \rX + \sigma \rZ)$ have the same limiting spectral measure  (which was proved in \Cref{thm:step2}). This calculation suggests $\hat{\ralpha}_\dim$ as a natural consistent estimator for $\alpha$. If we also have a consistent estimator $\hat{\rbeta}_\dim$ for $\beta$, then we can derive a consistent estimator for $\mSigma$ by the same logic: 
\begin{align*}
    \mSigma &\bydef \frac{1}{\rho} \int_{\R} \begin{bmatrix} \rho & {t(\psi(t)  - \beta t)}  \\ {t(\psi(t) - \beta t)} & \rho (\psi(t) - \alpha - \beta t)^2 \end{bmatrix} \diff \mu_\rho \boxplus \SC{\sigma}(t) \\ & \explain{(a)}{=} \plim_{\dim \rightarrow \infty}  \frac{1}{\rho \dim}\begin{bmatrix} \rho \dim & {\ip{\rT}{\psi(\rT) - \beta \rT}} \\  {\ip{\rT}{\psi(\rT) - \beta \rT}} &  {\rho \|{\psi(\rT) - \alpha \mI_\dim -  \beta \rT}\|_{\fr}^2} \end{bmatrix}, \quad \text{where } \rT \bydef \rho \rX + \sigma \rZ \\
    & \explain{(b)}{=} \plim_{\dim \rightarrow \infty} \frac{1}{\rho \dim} \begin{bmatrix} \rho \dim  & {\ip{\rF}{\psi(\rF) - \beta \rF}} \\  {\ip{\rF}{\psi(\rF) - \beta \rF}} & {\rho \|{\psi(\rF) - \alpha \mI_\dim - \beta \rF}\|_{\fr}^2}\end{bmatrix}, \quad \text{where } \rF \bydef f_1 \bullet(\rY),\\
    & \explain{(c)}{=} \plim_{\dim \rightarrow \infty} \hat{\rSigma}_\dim \bydef {\frac{1}{\rho \dim} \begin{bmatrix} \rho \dim & {\ip{\rF}{\psi(\rF) - \hat{\rbeta}_\dim \rF}} \\ {\ip{\rF}{\psi(\rF) - \hat{\rbeta}_\dim  \rF}} & {\rho \|{\psi(\rF) - \hat{\ralpha}_\dim  \mI_\dim - \hat{\rbeta}_\dim \rF}\|_{\fr}^2}\end{bmatrix}},
\end{align*}
which suggests $\hat{\rSigma}_\dim$ as a natural consistent estimator for $\mSigma$. In step (a) in the above display, we again used the fact that $\mu_\rho \boxplus \SC{\sigma}$ is the limiting spectral measure for $\rT \bydef \rho \rX + \sigma \rZ$  (\Cref{fact:RMT}(b)) and that $\rF \bydef f_1\bullet(\rY)$ and $\rT$ have the same limiting spectral measures (\Cref{thm:step2}) in step (b). In step (c), we used Slutsky's theorem to justify replacing $\alpha, \beta$ by their consistent estimators.  
\
\paragraph{Step 2: Estimating $\beta$.} Recall from \Cref{thm:step3} that $\beta$ was defined as:
\begin{align*}
    \beta \bydef \frac{1}{\sigma^2}\int \psi(t)(t-\rho s)\diff\mu_{\rho,\sigma}(s,t). 
\end{align*}
The fact that $\ov{\rho}{\sigma}$ represents the limiting overlap measure of $(\rX, \rho \rX + \sigma \rZ)$ (\Cref{fact:RMT}(c)) and that $(\rX, \rho \rX + \sigma \rZ)$ and $(\rX, f_1\bullet(\rY))$ have the same  limiting overlap measure (\Cref{thm:step2}) suggests the following consistent ``estimator'' for $\beta$:
\begin{align*}
    \beta \bydef \frac{1}{\sigma^2}\int \psi(t)(t-\rho s)\diff\mu_{\rho,\sigma}(s,t) = \plim_{\dim \rightarrow \infty} \rb_\dim \bydef {\frac{\ip{\psi(\rF)}{\rF - \rho \rX}}{\dim\sigma^2}}.
\end{align*}
Unfortunately $\hat{\rb}_\dim$ is not a practical estimator for $\beta$ since it requires the knowledge of the unknown signal $\rX$. To address this issue, we exploit the following alternative formula for $\beta$.
\begin{claim} \label{claim:NC-stein} If the spectral denoiser $\psi : \R \to \R$ is continuously differentiable, $$
\beta \bydef \frac{1}{\sigma^2}\int \psi(t)(t-\rho s)\diff\mu_{\rho,\sigma}(s,t) = \int_{\R}\int_{\R} \psi^{[1]}(s,t) \diff \mu_\rho \boxplus \SC{\sigma} (s) \diff \mu_\rho \boxplus \SC{\sigma} (t),$$
where $\psi^{[1]}: \R^2 \to \R$ denotes the first divided difference of $\psi$:
\begin{align*}
    \psi^{[1]}(s,t)\bydef\begin{cases}
        \frac{\psi(s)-\psi(t)}{s-t}&\text{if }s\neq t\\
        \psi'(s)&\text{if }s= t
    \end{cases}\quad \forall\;s,t\in\R.
\end{align*}
\end{claim}
The advantage of the alternative formula in \Cref{claim:NC-stein} is that it readily suggests a data-driven estimator for $\beta$. Indeed, since the spectral measure of $\rF \bydef f_1 \bullet(\rY)$  satisfies $\mu_{\rF} \wc \mu_\rho \boxplus \SC{\sigma}$ (\Cref{thm:step2}), one can use the criterion for $\calW_2$ convergence in terms of product functions provided by \Cref{fact:W2} to deduce that:
\begin{align} \label{eq:mu-F-prod}
    \mu_{\rF} \otimes \mu_{\rF} \wc (\mu_\rho \boxplus \SC{\sigma}) \otimes (\mu_\rho \boxplus \SC{\sigma}).
\end{align}
Since the first divided difference of a compactly supported and continuously differentiable function is  a bounded continuous function, we obtain:
\begin{align*}
    \beta &\explain{\Cref{claim:NC-stein}}{=} \int_{\R}\int_{\R} \psi^{[1]}(s,t) \diff \mu_\rho \boxplus \SC{\sigma} (s) \diff \mu_\rho \boxplus \SC{\sigma} (t) \explain{\eqref{eq:mu-F-prod}}{=} \plim_{\dim \rightarrow \infty} \int_{\R}\int_{\R}  \psi^{[1]}(s,t) \diff \mu_{\rF}(s) \diff \mu_{\rF}(t) \\ &= \plim_{\dim \rightarrow \infty} \hat{\rbeta}_\dim \bydef {\frac{1}{\dim^2} \sum_{i,j=1}^\dim \psi^{[1]}(\lambda_i(\rF),\lambda_j(\rF))},
\end{align*}
which gives us the desired consistent estimator for $\beta$. 
\paragraph{Step 3: Proof of \Cref{claim:NC-stein}.} To finish the proof of \Cref{lem:beta-Sigma}, we only need to prove \Cref{claim:NC-stein}. \Cref{claim:NC-stein} appears to be closely related to well-known identity for the semi-circular distribution $\SC{\sigma}$ (see, e.g.  \citep[Section 1.6]{guionnet2014free}, \citep[Section 4]{fathi2017free},  \citep[Theorem 1.1]{goldstein2024bias}):
\begin{align*}
    \int_{\R} s\psi(s) \diff\SC{\sigma}(s) & = \sigma^2 \int_{\R}\int_{\R} \psi^{[1]}(s,t) \diff\SC{\sigma}(s) \diff\SC{\sigma}(t).
\end{align*}
This identity is sometimes viewed as an analog of Stein's lemma for the semi-circular distribution \citep{goldstein2024bias}. Here, we provide a self-contained derivation of the identity claimed in \Cref{claim:NC-stein} using Stein's lemma for the Gaussian distribution and a well-known derivative formula in matrix analysis. Since $\ov{\rho}{\sigma}$ represents the limiting overlap measure of $(\rX, \rho \rX + \sigma \rZ)$ (\Cref{fact:RMT}(c)), we can express $\beta$ as:
\begin{align}
    \beta &\bydef \frac{1}{\sigma^2}\int \psi(t)(t-\rho s)\diff\mu_{\rho,\sigma}(s,t) =  \lm\frac{\E\Tr[\psi(\rho\rX + \sigma\rZ)\rZ]}{\dim \sigma} \nonumber \\
    & =\lm\frac{1}{\dim \sigma}\sum_{i,j=1}^\dim \E[\rZ[i,j]\psi(\rho\rX + \sigma\rZ)[i,j]] \nonumber \\
    & \explain{(a)}{=} \lm \frac{1}{\dim^2 \sigma} \Bigg( 2\sum_{i=1}^\dim \E \partial_{ii} \psi(\rho\rX+\sigma\rZ)[i,i] + \sum_{\substack{i,j=1 \\ i \neq j}}^\dim \E \partial_{ij}  \psi(\rho\rX+\sigma\rZ)[i,j] \Bigg), \label{eq:dd-beta-E}
\end{align}
where we used  Stein's lemma (see, e.g., \citep[Lemma 7.2.4]{Vershynin_2026}) in step (a). In the above display, we use the short hand $\partial_{ij}$ to denote the derivative:
\begin{align*}
    \partial_{ij} \psi(\rho\mX+\sigma\mZ)[i,j] & = \lim_{t \rightarrow 0} \frac{\psi(\rho\mX+\sigma (\mZ + t E_{ij}) )[i,j] - \psi(\rho\mX+\sigma\mZ)[i,j]}{t} 
\end{align*}
with
\begin{align*}
    E_{ij} \bydef \begin{cases} e_i e_j^\top + e_j e_i^\top & \text{if } i \neq j \\ e_i e_i^\top & \text{if } i = j \end{cases},
\end{align*}
where $e_{1:\dim}$ denote the standard basis vectors for $\R^\dim$. 
Next, to compute the derivatives $\partial_{ij}\psi(\rho\rX+\sigma\rZ)[i,j]$ appearing on the RHS of \eqref{eq:dd-beta-E}, we appeal to the Daleckii–Krein formula (see, e.g. \citep[Theorem V.3.3]{bhatia2013matrix}), which provides a general formula for the derivative of a spectral function $\psi(\mM)$ of a matrix $\mM$ with respect to its entries. If $\rU\rD\rU^\top$ is the eigendecomposition of $\rho\rX+\sigma\rZ$, then the Daleckii–Krein formula gives:
\begin{align}\label{eq:Frechet}
    \partial_{ij} \psi(\rho\rX+\sigma\rZ)[i,j]=\begin{cases}
        \sigma\ru_i^\top [\psi^{[1]}(\rD)\odot (\ru_i \ru_j^\top + \ru_j \ru_i^\top)]\ru_j &\text{if }i\neq j\\
        \sigma\ru_i^\top[\psi^{[1]}(\rD)\odot (\ru_i\ru_i^\top)]\ru_i &\text{if }i= j
    \end{cases},
\end{align}
where $\odot$ denotes the entrywise product (or Hadamard product) of two matrices, $\ru_{1}, \dotsc, \ru_{\dim}$ denote the \emph{rows} of the eigenvector matrix $\rU$, and $\psi^{[1]}(\rD)\in\R^{\dim\times\dim}$ is a matrix whose $k,\ell$th entry is given by:
\begin{align*}
    \psi^{[1]}(\rD)[k,\ell] \bydef \psi^{[1]}(\rd_k,\rd_\ell) \bydef \begin{cases}
        \frac{\psi(\rd_k)-\psi(\rd_\ell)}{\rd_k-\rd_\ell}&\text{if }\rd_k\neq \rd_\ell\\
        \psi'(\rd_k)&\text{if }\rd_k=\rd_\ell 
    \end{cases},\quad\text{where }\rd_k\bydef \rD[k,k].
\end{align*}
Plugging the derivative formula from \eqref{eq:Frechet} into the RHS of \eqref{eq:dd-beta-E} gives:
\begin{align}
    \beta  
    &\explain{}{=} \lim_{\dim \rightarrow \infty} \E\left[ \frac{1}{\dim^2} \sum_{i,j} \ru_i^\top [\psi^{[1]}(\rD)\odot (\ru_i\ru_j^\top + \ru_j\ru_i^\top)]\ru_j \right] \nonumber \\ &\explain{}{=} \lim_{\dim \rightarrow \infty} \E\left[ \frac{1}{\dim^2} \sum_{i,j=1}^\dim \sum_{k,l=1}^\dim  \ru_i[k] \cdot \psi^{[1]}(\rd_k,\rd_\ell)  \cdot (\ru_i[k] \ru_j[\ell] + \ru_j[k]\ru_i[\ell]) \cdot \ru_j[\ell] \right] \nonumber \\
    & \explain{(a)}{=} \lim_{\dim \rightarrow \infty} \underbrace{\E\left[ \frac{1}{\dim^2}  \sum_{k,\ell=1}^\dim   \psi^{[1]}(\rd_k,\rd_\ell) \right]}_{(i)} + \underbrace{\E\left[ \frac{1}{\dim^2} \sum_{k=1}^{\dim}\psi'(\rd_k)\right]}_{(ii)}\notag\\
    & \explain{(b)}{=}  \lim_{\dim \rightarrow \infty} \E \int_{\R}\int_{\R} \psi^{[1]}(s,t)\diff \mu_{\rho\rX+\sigma\rZ}(s) \diff\mu_{\rho\rX+\sigma\rZ}(t)\label{eq:Tropp},
\end{align}
where in step (a) we exchanged the two summations and simplified the resulting expression by exploiting the orthogonality property of the eigenvector matrix: $\sum_{i} \ru_i[\ell] \ru_i[k] = \ind_{\{k=\ell\}}$. In step (b), we observed that $\psi^\prime$ is bounded, so the term $(ii)$ vanishes as $\dim \rightarrow \infty$. Moreover, we recalled that $\rd_{1:\dim}$ represent the eigenvalues of $\rho \rX + \sigma \rZ$, and expressed term $(i)$ in terms of the spectral measure of $\rho \rX + \sigma \rZ$. Since $\mu_{\rho \rX + \sigma \rZ} \wc \mu_\rho \boxplus \SC{\sigma}$, we can deduce that $\mu_{\rho \rX + \sigma \rZ}^{\otimes 2} \wc (\mu_\rho \boxplus \SC{\sigma})^{\otimes 2}$ by \Cref{fact:W2}. The regularity conditions imposed on $\psi$ guarantee that $\psi^{[1]}$ is a bounded continuous function, and hence:
\begin{align*}
    \plim_{\dim \rightarrow \infty} \int_{\R^2} \psi^{[1]}(s,t)\diff \mu_{\rho\rX+\sigma\rZ}(s) \diff\mu_{\rho\rX+\sigma\rZ}(t) = \int_{\R}\int_{\R} \psi^{[1]}(s,t)\diff \mu_{\rho} \boxplus \SC{\sigma}(s) \diff \mu_{\rho} \boxplus \SC{\sigma}(t).
\end{align*}
Since the random variable on the LHS is bounded, dominated convergence guarantees that its expectation also has the same limit. Combining this with \eqref{eq:Tropp} gives:
\begin{align*}
    \beta &= \int_{\R}\int_{\R} \psi^{[1]}(s,t)\diff \mu_{\rho} \boxplus \SC{\sigma}(s) \diff \mu_{\rho} \boxplus \SC{\sigma}(t),
\end{align*}
which is precisely the formula claimed in \Cref{claim:NC-stein}. This completes the proof of \Cref{lem:beta-Sigma}. 

\section{Proof Framework for Random Matrix Theory Results}
In this section, we state and prove a key result on the asymptotic behavior of scalar graph polynomials, from which all of our random matrix theory results are derived. 
To state this result, we first define a simple graph and a few related concepts.

 \begin{definition}[Simple Graphs, Simplification and Multiplicity-1 Restriction of a Graph]\label{def:simplification} \begin{itemize} \item[]
     \item For a graph $G$ and an edge $e \in E(G)$ incident on two vertices $\{u,v\}$, the multiplicity of $e$, denoted by $\mult{G}{e}$, is the number of edges connecting $\{u,v\}$: $\mult{G}{e} \bydef |\{e^\prime \in E(G): \partial e^\prime = \partial e\}|$. When the graph is clear from the context, we omit the subscript $G$ and use the simplified notation $\mults{e}$ for the multiplicity of $e$. 
     \item A graph is simple if each edge has multiplicity $1$ and if it has no self-loops. 
     \item   The simplification of a graph $G$, denoted as $G_\s$, is any restriction of $G$ formed by retaining exactly one edge between each pair of connected vertices. When multiple edges connect two vertices, the choice of which edge to retain in $G_\s$ can be made arbitrarily.  
     \item The multiplicity-$1$ restriction of a graph, often denoted as $G_1$, is the restriction of $G$ obtained by keeping only the edges with multiplicity $1$. That is, $E(G_{1}) = \{e \in E(G): \mult{G}{e} = 1\}$.
 \end{itemize}
 \end{definition}
We will also need the following definition for the Euler decomposition of a graph. 
\begin{definition}[Closed Walks and Euler Decomposition]\label{def:euler-decomp} Let $G$ be a simple graph. \begin{itemize} \item A \emph{closed walk} of  $G$ of length $k$ is a sequence of $k+1$ vertices $v_0, v_1, v_2, \dotsc, v_{k} \in  V(G)$ (not necessarily distinct) such that:
\begin{itemize}
    \item Every consecutive pair of vertices $\{v_i, v_{i+1}\}$ are connected by an edge. 
    \item The starting and terminating vertices are identical ($v_0 = v_{k}$). 
\end{itemize}
 \item For a function $\kappa:E(G) \to \N_0$, we say that $G$ has a $\kappa$-closed walk if it has a closed walk that visits every edge $e \in E(G)$ exactly $\kappa(e)$ times.  Note that the length of the walk is $\|\kappa\| \bydef \sum_{e \in E(G)} \kappa(e)$. We use $\cwk(G,\kappa)$ to denote the number of $\kappa$-closed walks in $G$.
 \item Let $\omega: E(G) \to \N_0$ be a function on the edge set of $ G$. A multi-set of  functions $\calK = \{\kappa_1, \kappa_2, \dotsc, \kappa_k\}$ where each $\kappa_i: E(G) \to \N_0$ is a Euler decomposition of $\omega$ into $k=|\calK|$ walks if:
 \begin{itemize}
     \item For each edge $e \in E(G)$, $\sum_{\kappa \in \calK} \kappa(e) \leq \omega(e)$. 
     \item For each $\kappa \in \calK$, $G$ has a $\kappa$-closed walk of length $\|\kappa\| \geq 3$. 
 \end{itemize}
 We refer to the elements of $\calK$ as walks in the Euler decomposition, and we consider $\calK = \emptyset$ a valid Euler decomposition of $(G,\omega)$ into $0$ walks. We use $\euldecomp{G,\omega}$ to denote the collection of all Euler decompositions of $(G,\omega)$. 
 \item If an  Euler decomposition $\calK$ of $(G,\omega)$ satisfies $\sum_{\kappa \in \calK} \kappa(e) = \omega(e)$ for all edges $e \in E(G)$, then it is called a complete Euler decomposition. We use $\ceuldecomp{G,\omega}$ to denote the collection of all complete Euler decompositions of $(G,\omega)$. 
 \item The Euler number of $(G,\omega)$, which we denote using  $\eulnum{G,\omega},$ is the maximum number of walks across all Euler decompositions of $(G,\omega)$: $\eulnum{G,\omega} \bydef \max_{\calK \in \euldecomp{G,\omega}} |\calK|$. Moreover, an Euler decomposition $\calK$ of $(G,\omega)$ is said to be optimal if it has $|\calK| = \eulnum{G,\omega}$ walks.
 \end{itemize}
 \end{definition}

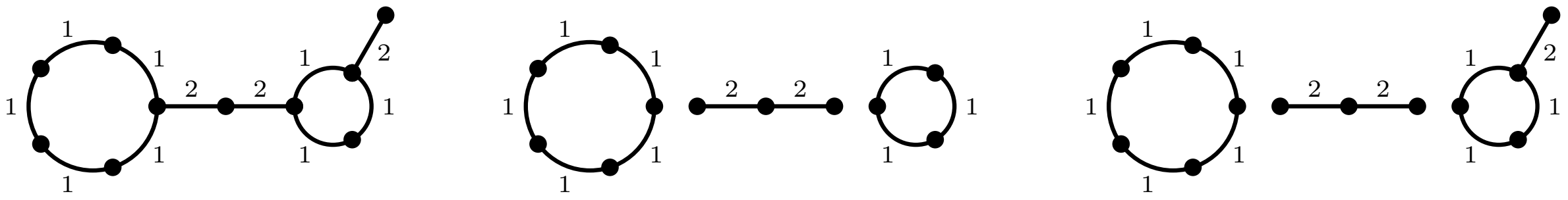
\begin{figure}[htbp]
    \centering
    \selectcolormodel{rgb}
    \color{black}

    \pgfmathsetmacro{\plotScale}{min(1,(\linewidth-12pt)/18.7cm)}
    \pgfmathsetlengthmacro{\weightOffset}{5pt/\plotScale}

    \begin{tikzpicture}[
        graph drawing,
        scale=\plotScale,
        font=\scriptsize,
        every node/.style={inner sep=1.3pt}
    ]


        \newcommand{\fiveCycle}[1]{%
            \begin{scope}[xshift=#1]

                \draw (0,0) circle[radius=.75cm];

                \foreach \ang in {0,72,144,216,288}{
                    \coordinate (P) at (\ang:.75);
                    \gmarks{P}

                    \node at
                        ({\ang+36}:{.75cm+\weightOffset})
                        {$1$};
                }

            \end{scope}
        }

        \newcommand{\threeCycle}[1]{%
            \begin{scope}[xshift=#1]

                \draw (0,0) circle[radius=.45cm];

                \foreach \ang in {60,180,300}{
                    \coordinate (P) at (\ang:.45);
                    \gmarks{P}

                    \node at
                        ({\ang+60}:{.45cm+\weightOffset})
                        {$1$};
                }

                \coordinate (U) at (60:.45);

            \end{scope}
        }

        \newcommand{\weightedPath}{%
            \draw (-.50,0) coordinate (L)
                  -- coordinate[midway] (A)
                     (.30,0) coordinate (M)
                  -- coordinate[midway] (B)
                     (1.10,0) coordinate (R);

            \foreach \midpoint in {A,B}{
                \path (\midpoint) ++(90:\weightOffset)
                    node {$2$};
            }

            \gmarks{L,M,R}
        }

        \newcommand{\pendantEdge}{%
            \draw (U) -- coordinate[midway] (V)
                      ++(60:.78) coordinate (T);

            \path (V) ++(-30:\weightOffset)
                node {$2$};

            \gmarks{U,T}
        }


        \begin{scope}[xshift=-6.30cm]

            \fiveCycle{-1.25cm}
            \weightedPath
            \threeCycle{1.55cm}
            \pendantEdge

        \end{scope}


        \fiveCycle{-1.75cm}
        \weightedPath
        \threeCycle{2.05cm}


        \begin{scope}[xshift=6.80cm]

            \fiveCycle{-1.75cm}
            \weightedPath
            \threeCycle{2.05cm}
            \pendantEdge

        \end{scope}

    \end{tikzpicture}

    \caption{Left: graph $G$ and a function $\omega:E(G)\rightarrow\N_0,$ where the number on each edge indicates the value of $\omega$ on that edge. Middle: An optimal Euler decomposition of $(G,\omega)$ into $k=3$ walks. This decomposition is not complete. Right: An optimal, complete Euler decomposition of $(G,\omega)$ into $k=3$ walks.}\label{fig:Euler}
\end{figure}
We can now state the key result. 
\begin{proposition}\label{prop:key-estimate} Consider a normalized rotationally invariant matrix $\rW$ with limiting spectral measure $\mu$ and i.i.d. $\GOE{\dim}$ matrices $\rZ_{1:k}$ sampled independently of $\rW$. Let $G$ be a graph with no self-loops and $\omega: E(G) \to [k]$ an indexing function on $G$. 
\begin{enumerate}[(a)]
\item If $f_{1:k}$ are polynomials such that $\E_{\rw,\rz_{1:k}\explain{i.i.d.}{\sim}\gauss{0}{1}} f_i(\rw,\rz_{1:k})=0$ for all $i\in [k]$, then:  
\begin{align*}
    \E\grTr{G,\omega}{f_{1:k}\bullet(\rW,\rZ_{1:k})} = \sum_{G_1\subset_r H\subset_r G_\s}\sum_{\kappa:E(H)\rightarrow[D]}\alpha(H, \kappa)\cdot \frac{\dim^{\cc(H)+\frac{|E(H)|}{2}}}{\dim^{\cc(G)+\frac{|E(G)|}{2}}}\cdot \E \grTr{H,\kappa}{H_{1:D}\bullet(\rW)}.
\end{align*}
In the above display, $G_\s$ and $G_1$ denote the simplification and multiplicity-$1$ restriction of $G$ (\Cref{def:simplification}), and the outer sum ranges over all restrictions $H$ of $G$ which satisfy: $G_1 \subset_r H \subset_r G_\s$. Moreover,  $D\bydef\sum_{e\in E(G)}\mathrm{deg}(f_{\omega(e)}),$ and 
\begin{align*}
    \alpha(H,\kappa)\bydef\Bigg(\prod_{\substack{e\in E(H)\\\partial e=\{u,v\}}}\E\Bigg[\prod_{ \substack{e' \in E(G) \\ \partial e' = \partial e}}f_{\omega(e')}(\rw,\rz_{1:k})H_{\kappa(e)}(\rw)\Bigg]\Bigg) \cdot \Bigg(\prod_{\substack{e\in E(G_\s)\cap E(H)^c\\\partial e=\{u,v\}}}\E\Bigg[\prod_{ \substack{e' \in E(G) \\ \partial e' = \partial e}}f_{\omega(e')}(\rw,\rz_{1:k})\Bigg]\Bigg),
\end{align*}
where $\rw,\rz_{1:k}\explain{i.i.d.}{\sim}\gauss{0}{1}.$
 \item $\E \grTr{G,\omega}{H_1 \bullet (\rW), \dotsc, H_k \bullet(\rW)}$ is non-zero only if for any vertex $v \in V(G)$, $\sum_{e \in \partial v} \omega(e)$ is even. 
    \item If $G$ is a simple graph,
    \begin{align*}
    \E \grTr{G,\omega}{H_1 \bullet (\rW), \dotsc, H_k \bullet(\rW)}  & \lesssim \frac{\dim^{|V(G)| + \eulnum{G,\omega}}}{\dim^{\frac{|E(G)| + \|\omega\|}{2} + \cc(G)}}.
    \end{align*}
    \item If $G$ is simple and  every optimal Euler decomposition of $(G,\omega)$ is complete, then:
    \begin{align} \label{eq:key-est-leading-order}
       \E \grTr{G,\omega}{H_{1:k} \bullet(\rW)} & = \frac{\dim^{|V(G)| + \eulnum{G,\omega}}}{\dim^{\frac{|E(G)| + \|\omega\|}{2} + \cc(G)}} \cdot \sqrt{\omega!} \cdot \Bigg( \sum_{\substack{\calK \in \ceuldecomp{G,\omega} \\ |\calK| = \eulnum{G,\omega}}} \frac{\mathrm{perm}(\calK)}{|\calK|!}   \prod_{\kappa \in \calK} \frac{\frcum_{\|\kappa\|}(\mu) \cdot \cwk(G,\kappa)}{2\|\kappa\|}  + o_\dim(1) \Bigg),
    \end{align}
where $\omega! \bydef \prod_{e \in E(G)} \omega(e) !$ and $\mathrm{perm}(\calK)$ is the number of permutations of the multi-set\footnote{If $\calK$ contains $t$ distinct functions (walks) with multiplicities $m_1, \dotsc, m_t$, then $\mathrm{perm}(\calK) = \tfrac{|\calK|!}{m_1! \dotsc m_t!}$.} $\calK$. 
\end{enumerate}
\end{proposition}
Before going forward, we provide some context regarding this result:
\begin{itemize}
    \item Our random matrix theory results boil down to computing expectations of scalar graph polynomials in the nonlinear matrices $f_{1:k} \bullet(\rW, \rZ_{1:k})$. Part (a) of the proposition shows that these expectations can be expressed as a linear combination of expectations of scalar graph polynomials in the Hermite matrices $H_{1:D} \bullet(\rW)$ corresponding to simple graphs, which are easier to analyze. This result follows by simply expanding $f_{1:k}$ in the Hermite basis. 
    \item Item (b) further simplifies our task to analyzing scalar graph polynomials which satisfy the stated parity property. This result follows directly from the fact that the distribution of $\rW$ is sign-invariant. 
    \item Item (c) provides a general estimate for the expectation of scalar graph polynomials corresponding to simple graphs. We will use this estimate to argue that the dominant contribution comes from graphs whose every optimal Euler decomposition is complete. For such graphs, item (d) characterizes the leading order behavior of the corresponding scalar graph polynomial, with the sharp constant. 
\end{itemize}
The remainder of this section is devoted to the proof of \Cref{prop:key-estimate}. We present the key ideas involved in the proof in a few intermediate lemmas, whose proofs are deferred to the end of this section. 

\paragraph{Background on Spherical Integrals.} We prove \Cref{prop:key-estimate} by exploiting a connection to spherical integrals studied by \citet{guionnet2005fourier}, which we introduce next.  Let $\rW$ be a normalized rotationally invariant matrix. The rank-$\rnk$ spherical integral $\sphint_{\dim}: \R_{\sym}^{\rnk \times \rnk} \to \R$ is the function:
\begin{subequations} \label{eq:sphint}
\begin{align}
    \sphint_{\dim}(\mB) \bydef  \E \left[ e^{\frac{\dim}{2} \sum_{\kk,\ll=1}^\rnk \rW[\kk,\ll] \mB[\kk,\ll]} \right] \quad \forall \; \mB \in \; \R_{\sym}^{\rnk \times \rnk}.
\end{align}
Note that $\sphint_{\dim}(\mB)$ is essentially the MGF of the $\rnk \times \rnk$ principal submatrix of $\rW$. 
\citet{guionnet2005fourier} have studied the asymptotics of $\sphint_{\dim}(\mB)$ as $\dim \rightarrow \infty$, with the rank $\rnk \in \N$ and the matrix $\mB$ held fixed. They show that for sufficiently small $\|\mB\|$, $\sphint_{\dim}(\cdot)$ can be approximated by the function $\mB\mapsto e^{\dim \sphintlim_{\dim}(\mB)}$ in the sense that:
\begin{align}\label{eq:R-def}
    \lm \frac{1}{\dim}\log \sphint_{\dim}(\mB) - \sphintlim_\dim (\mB) & = 0,\quad\text{ where } \sphintlim_{\dim} (\mB)\bydef\frac{1}{2} \sum_{\ii = 1}^\infty \frac{\frcum_i(\mu_{\rW})}{\ii} \cdot \Tr[\mB^i],
\end{align}
where $\{\frcum_i(\mu_{\rW}): i \in \N \}$ denote the free cumulants of the spectral measure $\mu_{\rW}$ of $\rW$.  We will also need to control the multiplicative error in this approximation, which we denote using the function $\err_\dim : \R^{\rnk \times \rnk}_{\sym} \to \R$ defined as follows: 
\begin{align}\label{eq:error-def}
    \err_{\dim}(\mB)\bydef \frac{\sphint_{\dim}(B)}{e^{\dim\sphintlim_{\dim}(\mB)}}\quad\forall\;\mB\in \R^{\rnk \times \rnk}_{\sym}.
\end{align}
\end{subequations}
\paragraph{Connection between Scalar Graph Polynomials and Spherical Integrals.} The starting point of our analysis is the work of \citet{maillard2019high}, which developed a statistical physics approach to study scalar graph polynomials of a rotationally invariant matrix $\rW$ (with no nonlinear transformation) by exploiting the results of \citet{guionnet2005fourier}. To explain their idea simply, consider the trivial case where $G$ is a graph with two vertices connected by a single edge. Then, we can compute $\E \grTr{G}{\rW}$ as follows:
\begin{align} \label{eq:maillard-argument}
    \E \grTr{G}{\rW} & \bydef \frac{1}{\dim} \sum_{\substack{\phi_1,\phi_2 = 1 \\ \phi_1 \neq \phi_2}}^\dim \E \rW[\phi_1, \phi_2] \explain{(a)}{=} (\dim-1) \cdot \E\rW[1,2] \explain{(b)}{=} \frac{(\dim-1)}{\dim} \cdot \partial_{B[1,2]} \sphint_\dim(\mB) \bigg|_{B = 0},
\end{align}
where in step (a) we used the permutation symmetry of the problem to deduce that each term in the sum over $\phi_{1}, \phi_2$ has the same expectation. In step (b), we observed that the rank-$2$ spherical integral $\sphint_\dim(\mB)$ is essentially the MGF of $(\rW[1,1], \rW[1,2])$, and the derivative of the MGF at $0$ gives the expectation of a random variable. This reduces the problem of analyzing scalar graph polynomials to analyzing derivatives of the spherical integral. This argument generalizes naturally to the nonlinear setting where one would like to compute $\E \grTr{G}{H_k \bullet(\rW)}$ for some $k \in \N$, thanks to the generating function formula for the Hermite polynomials stated in the fact below.  
\begin{fact}[{see e.g., \citep[Chapter 11]{rainville1960special}}] \label{fact:gf-hermite} For any $k \in \N$, $c \in \R$ such that $c \neq 0$,  $H_k(x) = \frac{1}{c^k\sqrt{k!}}\partial_{b}^k e^{bcx - \frac{ b^2c^2}{2}} \bigg|_{b = 0}$.
\end{fact}
Indeed, again for graph $G$ with two vertices connected by a single edge, we can repeat the chain of arguments in \eqref{eq:maillard-argument} to obtain:
\begin{align*}
      \E \grTr{G}{H_k \bullet (\rW)}  &\bydef \frac{1}{\dim \sqrt{\dim}} \sum_{\substack{\phi_1,\phi_2 = 1 \\ \phi_1 \neq \phi_2}}^\dim \E H_k(\sqrt{\dim}\rW[\phi_1, \phi_2]) \explain{}{=}  \frac{(\dim-1)}{\sqrt{\dim}} \cdot \E H_k(\sqrt{\dim}\rW[1,2]) \\ &\explain{(a)}{=}\frac{(\dim-1)}{\sqrt{\dim^{k+1}k!} } \cdot \partial_{B[1,2]}^k  \E e^{\frac{\dim\ip{\rW}{\mB}}{2} - \frac{\dim \|\mB\|_{\fr}^2}{4}}  \bigg|_{B = 0} \explain{\eqref{eq:sphint}}{=} \frac{(\dim-1)}{\sqrt{\dim^{k+1} k!} } \cdot \partial_{B[1,2]}^k \left( \sphint_\dim(\mB) e^{-\dim\frac{\|\mB\|_{\fr}^2}{4}} \right),
\end{align*}
where in step (a) we applied the generating function formula for Hermite polynomials in \Cref{fact:gf-hermite} with $c = \sqrt{\dim}$. Generalizing this argument gives the following formula for $\E \grTr{G,\omega}{H_{1:k} \bullet(\rW)}$ for an arbitrary simple graph $G$ in terms of the derivatives of the spherical integral.  
\begin{lemma} \label{lem:deriv-formula} For any \underline{simple} graph $G$ and any indexing function $\omega: E(G) \to [k]$, we have:
\begin{align} \label{eq:deriv-formula}
    \E \grTr{G,\omega}{H_{1:k} \bullet(\rW)} & = \frac{1}{\dim^{\cc(G) + \frac{|E(G)|+\|\omega\|}{2}}}\cdot\frac{\dim!}{(\dim - |V(G)|)!} \cdot \frac{1}{\sqrt{\omega!}} \cdot  \partial^{G,\omega, \phi}_{B} \left( \sphint_\dim(\mB)  \cdot e^{- \frac{\dim \|\mB\|_{\fr}^2}{4}} \right) \bigg|_{\mB = 0}.
\end{align}
In the above display,
\begin{itemize} 
\item $\sphint_\dim: \R^{|V(G)| \times |V(G)|}_{\sym} \to \R$ denotes the rank-$|V(G)|$ spherical integral.
\item $\phi: V(G) \hookrightarrow [|V(G)|]$ is an arbitrary injective function which assigns the labels in $[|V(G)|]$ to the vertices of $G$. 
\item For any function $f:  \R^{|V(G)| \times |V(G)|}_{\sym} \to \R$, we use the notation $\partial^{G,\omega, \phi}_{B} f(\mB)$ as a shorthand for the derivative:
\begin{align*}
    \partial^{G,\omega, \phi}_{B} f(\mB) \bydef \prod_{\substack{e \in E(G) \\ \partial e = \{u,v\}}} \partial_{B[\phi(u),\phi(v)]}^{\omega(e)}\; f(\mB).
\end{align*}
\end{itemize}
\end{lemma}

\paragraph{Derivatives of Spherical Integrals.} Thanks to the formula in \eqref{eq:deriv-formula}, proving \Cref{prop:key-estimate} boils down to analyzing the derivatives of the function $\mB \mapsto \sphint_\dim(\mB)  \cdot e^{- \dim \|\mB\|_{\fr}^2/4}$. Recalling \eqref{eq:sphint}, we factorize this function as a product of its leading-order approximation $e^{\dim \sphintlim_\dim(\mB)}$ and the multiplicative error $\err_\dim$:
\begin{align}\label{eq:sphint-def}
    \sphint_\dim(\mB)  \cdot e^{- \frac{\dim\|\mB\|_{\fr}^2}{4}} & = e^{\dim \sphintlim_\dim(\mB) - \frac{ \dim \|\mB\|_{\fr}^2}{4}} \cdot \err_\dim(\mB) \text{ where }  \err_{\dim}(\mB)\bydef \frac{\sphint_{\dim}(B)}{e^{\dim\sphintlim_{\dim}(\mB)}},\;  \sphintlim_{\dim} (\mB)\bydef\frac{1}{2} \sum_{\ii = 1}^\infty \frac{\frcum_i(\mu_{\rW})}{\ii} \cdot \Tr[\mB^i].
\end{align}
Hence, differentiating $\mB \mapsto \sphint_\dim(\mB)  \cdot e^{- \frac{\|\dim \mB\|_{\fr}^2}{4}}$ boils down to differentiating the leading-order term and the multiplicative error.  Since $\sphintlim_\dim(\mB)$ has an explicit formula, a straightforward application of the chain rule yields the following derivative formula for the leading-order term. 

\begin{lemma}\label{lem:chain-rule} For any graph $G$, any function $\omega: E(G) \to \N_0$, and any injective labeling function $\phi: V(G) \hookrightarrow [|V(G)|]$, 
\begin{align}
     \partial^{G,\omega,\phi}_{\mB}  e^{\dim \sphintlim_{\dim}(\mB) - \frac{\dim \|\mB\|_{\fr}^2}{4}}  \bigg|_{\mB=0} =  \omega! \cdot \sum_{\calK \in \ceuldecomp{G,\omega}} \frac{\mathrm{perm}(\calK)}{|\calK|!}  \cdot \dim^{|\calK|}\cdot   \prod_{\kappa \in \calK}  \frac{\frcum_{\|\kappa\|}(\mu_{\rW})\cdot \cwk(G,\kappa)}{2\|\kappa\|},
\end{align}
where the sum ranges over $\calK \in \ceuldecomp{G,\omega}$, the set of all complete Euler decompositions of $(G,\omega)$.
\end{lemma}
On the other hand, a commonly used heuristic argument in the statistical physics literature \citep{maillard2019high} suggests that one can neglect the multiplicative error $\err_\dim$ during differentiation. To justify this heuristic, we need the following estimate on the derivatives of the multiplicative error. 
\begin{proposition} \label{prop:sphint} For any graph $G$, any function $\omega: E(G) \to \N_0$, and any injective labeling function $\phi: V(G) \hookrightarrow [|V(G)|]$, we have: $$\limsup_{\dim \rightarrow \infty}\left|\partial_{\mB}^{G,\omega,\phi} \; \err_{\dim}(\mB) \big|_{\mB = 0} \right| < \infty.$$ 
\end{proposition}
\begin{proof}[Proof Sketch] We prove this estimate by extracting an explicit formula for the multiplicative error $\err_\dim$ from the proof of \citet{guionnet2005fourier} and then analyzing its derivatives. Since these arguments are tangential to the rest of the paper, we defer this proof to the appendix (\Cref{app:sphint}).
\end{proof}

We now present the proof of \Cref{prop:key-estimate}, taking these intermediate results for granted. We defer the proofs of \Cref{lem:deriv-formula} and \Cref{lem:chain-rule} to the end of this section.

\begin{proof}[Proof of \Cref{prop:key-estimate}] We prove the claims (a-d) separately. We use $\rH_{i} \bydef H_i \bullet(\rW)$ for any $i \in \N$ and $\rF_{1:k} \bydef f_{1:k} \bullet(\rW, \rZ_{1:k})$ as convenient shorthands to simplify our notation.
\paragraph{Step 1: Proof of Item (a).} We begin our analysis of $\E \grTr{G,\omega}{\rF_{1:k}}$ by recalling the definition of scalar graph polynomials (\Cref{def:scalar-graph-pol}):
\begin{align*}
    &\grTr{G,\omega}{\rF_{1:k}}  = \frac{1}{\dim^{\cc(G)+\frac{|E(G)|}{2}}}\sum_{\phi: V(G) \hookrightarrow [\dim]}\prod_{\substack{e\in E(G)\\\partial e=\{u,v\}}} f_{\omega(e)}(\sqrt{\dim}\rW[\phi(u), \phi(v)],\sqrt{\dim}\rZ_{1:k}[\phi(u), \phi(v)]) \\
    & = \frac{1}{\dim^{\cc(G)+\frac{|E(G)|}{2}}} \sum_{\phi: V(G_\s) \hookrightarrow [\dim]} \prod_{\substack{e\in E(G_\s)\\\partial e=\{u,v\}}}\prod_{ \substack{e' \in E(G) \\ \partial e' = \partial e}}f_{\omega(e')}(\sqrt{\dim}\rW[\phi(u), \phi(v)],\sqrt{\dim}\rZ_{1:k}[\phi(u), \phi(v)]),
\end{align*}
where, in the last step, we introduced $G_\s$ to denote the simplification of the graph $G$ and grouped terms corresponding to edges incident on the same pair of vertices. This reorganization allows us to exploit the independence between the entries of $\rZ_{1:k}$ when computing expectation to obtain the following formula for $\E \grTr{G,\omega}{\rF_{1:k}}$: \looseness=-1
\begin{align} \label{eq:graph-pol-prehermite}
    \E \grTr{G,\omega}{\rF_{1:k}} & = \frac{1}{\dim^{\cc(G)+\frac{|E(G)|}{2}}}\sum_{\phi: V(G_\s) \hookrightarrow [\dim]}\E\Bigg[\prod_{\substack{e\in E(G_\s)\\\partial e=\{u,v\}}} \bar{h}_e(\sqrt{\dim}\rW[\phi(u), \phi(v)])\Bigg],
\end{align}
where for each edge $e\in E(G_s)$, we defined the function $\bar{h}_e:\R \to \R$ as:
\begin{subequations}\label{eq:hbar-expand}
\begin{align}
    \bar{h}_e(w)\bydef \E_{\rz_{1:k} \explain{i.i.d.}{\sim} \gauss{0}{1}} \Bigg[\prod_{ \substack{e' \in E(G) \\ \partial e' = \partial e}}f_{\omega(e')}(w,\rz_{1:k}) \Bigg]\quad\forall \;w\in \R.
\end{align}
To further simplify the RHS of \eqref{eq:graph-pol-prehermite}, we expand the functions $\bar{h}_e$ in the Hermite basis:
\begin{align}
    \bar{h}_e(w)= \sum_{\kappa=0}^{D} \ip{\bar{h}_e}{H_{\kappa}} H_\kappa(w)\; \forall\; w\in\R, \text{ where } \ip{\bar{h}_e}{H_\kappa} \bydef \E_{\rw\sim\gauss{0}{1}}[\bar{h}_e(\rw) H_\kappa(\rw)], \; D\bydef \max_{e \in E(G_\s)}\poldeg{\bar{h}_e}.
\end{align}
\end{subequations}
Plugging the expansion above into the RHS of \eqref{eq:graph-pol-prehermite} gives:
\begin{align}
    &\E\grTr{G,\omega}{\rF_{1:k}} = \frac{1}{\dim^{\cc(G)+\frac{|E(G)|}{2}}}\sum_{\kappa: E(G_\s)\rightarrow \N_0}\sum_{\phi: V(G_\s) \hookrightarrow [\dim]}\E \Bigg[\prod_{\substack{e\in E(G_\s)\\\partial e=\{u,v\}}}\ip{\bar{h}_e}{H_{\kappa(e)}} H_{\kappa(e)}(\sqrt{\dim}\rW[\phi(u), \phi(v)]) \Bigg].\notag
\end{align}
We can compute the sum over $\kappa: E(G_\s) \to \N_0$ in two steps: first, we pick the subset of edges where $\kappa(e) \neq 0$ and use these edges to define a restriction $H$ of $G_\s$. Then, we determine the non-zero values of $\kappa$ on these edges by picking a function $\kappa: E(H) \to \N$. This gives:
\begin{align}
      \E\grTr{G,\omega}{\rF_{1:k}} &\explain{(a)}{=} \frac{1}{\dim^{\cc(G)+\frac{|E(G)|}{2}}}\sum_{H\subset_r G_\s}\sum_{\kappa: E(H)\rightarrow [D]}\alpha(H, \kappa)\sum_{\phi: V(H) \hookrightarrow [\dim]}\E\prod_{\substack{e\in E(H)\\\partial e=\{u,v\}}}H_{\kappa(e)}(\sqrt{\dim}\rW[\phi(u), \phi(v)])\notag\\
    &\explain{(b)}{=}\sum_{H\subset_r G_\s}\sum_{\kappa: E(H)\rightarrow [D]}\alpha(H, \kappa)\cdot \frac{\dim^{\cc(H)+\frac{|E(H)|}{2}}}{\dim^{\cc(G)+\frac{|E(G)|}{2}}}\cdot \E\grTr{H,\kappa}{H_{1:D}\bullet(\rW)} \nonumber \\ & \explain{(c)}{=} \sum_{G_1\subset_r H\subset_r G_\s}\sum_{\kappa: E(H)\rightarrow [D]}\alpha(H, \kappa)\cdot \frac{\dim^{\cc(H)+\frac{|E(H)|}{2}}}{\dim^{\cc(G)+\frac{|E(G)|}{2}}}\cdot \E\grTr{H,\kappa}{H_{1:D}\bullet(\rW)},\label{eq:H}
\end{align}
where:
\begin{enumerate}[(a)]
    \item In step (a), we defined the coefficients:
\begin{align*}
    &\alpha(H,\kappa)\bydef \Bigg( \prod_{\substack{e\in E(H)\\\partial e=\{u,v\}}} \ip{\bar{h}_e}{H_{\kappa(e)}} \Bigg) \cdot \Bigg( \prod_{\substack{e\in E(G_\s)\cap E(H)^c}} \ip{\bar{h}_e}{1}\Bigg)\\
    &\explain{\eqref{eq:hbar-expand}}{=}\Bigg(\prod_{\substack{e\in E(H)}}\E\Big[\prod_{ \substack{e' \in E(G) \\ \partial e' = \partial e}}f_{\omega(e')}(\rw,\rz_{1:k})H_{\kappa(e)}(\rw)\Big]\Bigg) \cdot \Bigg(\prod_{\substack{e\in E(G_\s)\cap E(H)^c}}\E\Big[\prod_{ \substack{e' \in E(G) \\ \partial e' = \partial e}}f_{\omega(e')}(\rw,\rz_{1:k})\Big]\Bigg),
\end{align*}
where $\rw,\rz_{1:k}\explain{i.i.d.}{\sim}\gauss{0}{1}$.
\item In step (b), we used the definition of $\grTr{H}{H_{1:D} \bullet(\rW)}$ (\Cref{def:scalar-graph-pol}). 
\item In step (c), we observed that we can restrict the sum over $H$ to restrictions which satisfy $G_1 \subset_r H$. Indeed, if there were a multiplicity-$1$ edge that is not a part of $H$, this edge would contribute a factor of $\E[f_{\omega}(e)(\rw,\rz_{1:k})] = 0$ to $\alpha(H,\kappa)$, making its contribution zero due to the centering assumption on $f_{1:k}$. \looseness=-1
\end{enumerate}
The formula for $\E \grTr{G,\omega}{\rF_{1:k}}$ obtained in \eqref{eq:H} is precisely the one claimed in item (a) of \Cref{prop:key-estimate}. 
\paragraph{Step 2: Proof of Item (b).}  Next, we show that $\E \grTr{G,\omega}{H_{1:k} \bullet (\rW)}$ is zero if there exists a vertex $v_\star \in V(G)$ such that $\sum_{e \in \partial v_\star} \omega(e)$ is odd. Suppose that there exists such a vertex and recall that:
\begin{align}\label{eq:E-odd}
    \E \grTr{G,\omega}{\rH_{1:k}} \bydef \frac{1}{\dim^{\cc(G)+\frac{|E(G)|}{2}}}\sum_{\phi: V(G) \hookrightarrow [\dim]} \E m_\phi(\rW) \; \text{ where } \; m_\phi(\rW)\bydef \prod_{ \substack{e \in E(G)\\ \partial e = \{u,v'\}}} H_{\omega(e)}(\sqrt{\dim}(\rW)[\phi(u), \phi(v')]).
\end{align}
We will show that $\E m_\phi(\rW) = 0$ for any labeling function $\phi:V(G)\hookrightarrow[\dim].$ Note that the rotational invariance of $\rW$ implies that $\rW \explain{d}{=} \mS \rW \mS$ for any sign diagonal matrix $\mS = \diag(s_{1:\dim})$ with $s_{1:\dim} \in \{\pm 1\}$. Picking $\mS$ as the diagonal matrix whose $\phi(v_\star)$th diagonal entry is $-1$, and all of the others are $1$, we obtain:
\begin{align*}
    \E  m_\phi(\rW) &\explain{(a)}{=} \E\prod_{ \substack{e \in E(G)\\ \partial e = \{u,v'\}}} H_{\omega(e)}(\sqrt{\dim}(\mS\rW\mS)[\phi(u), \phi(v')])\\
    &\explain{(b)}{=} \E\prod_{ \substack{e \in E(G)\\ \partial e = \{u,v'\}}} s_{\phi(u)}^{\omega(e)} \cdot H_{\omega(e)}(\sqrt{\dim}(\rW)[\phi(u), \phi(v')]) \cdot s_{\phi(v)}^{\omega(e)} \\
    & \explain{(c)}{=} (-1)^{\sum_{e \in \partial(v_\star)}\omega(e)} \E m_\phi(\rW) \explain{(d)}{=} -\E m_\phi(\rW),
\end{align*}
where we observed that $\rW \explain{d}{=} \mS \rW \mS$ in step (a). Step (b) holds since Hermite polynomials satisfy $H_\omega(s w) = s^w H_\omega(w)$ for any $s \in \{\pm 1\},$ $ w \in \R,$ $ \omega:E(G)\rightarrow \N_0$. In step (c), we observed that each edge connected to $v_\star$ contributes a factor of $(-1)^{\omega(e)},$ and in step (d) we used the assumption that $\sum_{e \in \partial(v_\star)} \omega(e)$ is odd. Comparing the leftmost and rightmost sides of the above display, we conclude that $\E m_\phi(\rW) = - \E m_\phi(\rW)$, which means that $\E m_\phi(\rW) = 0$ for any labeling function $\phi: V(G) \hookrightarrow [\dim]$. This guarantees $\E \grTr{G}{\rH_{1:k}} = 0$, as claimed in item (b) of \Cref{prop:key-estimate}. 
\paragraph{Step 3: Proof of Item (c).} Our goal is to estimate $\E  \grTr{G,\omega}{\rH_{1:k}}$ for a simple graph $G$. We start by applying \Cref{lem:deriv-formula} to express the LHS in terms of the derivatives of the spherical integral:
\begin{align}\label{eq:traffic-bound}
    \E \grTr{G,\omega}{H_1 \bullet (\rW), \dotsc, H_k \bullet(\rW)}=\frac{\dim^{|V(G)|}}{\dim^{\frac{|E(G)| + \|\omega\|}{2} + \cc(G)}}\cdot \frac{1}{\sqrt{\omega!}} \cdot  \underbrace{\partial^{G,\omega, \phi}_{B} \left( \sphint_\dim(\mB)  \cdot e^{- \frac{\dim \|\mB\|_{\fr}^2}{4}} \right) \bigg|_{\mB = 0}}_{(\star)},
\end{align}
where $\phi$ is any injective labeling functions which labels the vertices of $G$ using labels the labels in $[|V(G)|]$. Next, we simplify the derivative $(\star)$ using the product rule of derivatives: 
\begin{subequations} \label{eq:refine-analysis}
\begin{align}
    &(\star)= \sum_{\substack{\tilde{\omega}: E(G) \to \N_0 \\ \tilde{\omega}\leq \omega}}\binom{\omega}{\tilde{\omega}} \cdot \partial^{G,\tilde{\omega},\phi}_{B}\Big( e^{\dim \sphintlim_\dim(\mB) - \frac{ \dim \|\mB\|_{\fr}^2}{4}}\Big) \Big|_{\mB = 0}\cdot\partial^{G,\omega-\tilde{\omega},\phi}_{B} \err_\dim(\mB)\Big|_{\mB = 0} \\ & \explain{(a)}{=}\sum_{\tilde{\omega}\leq \omega}\binom{\omega}{\tilde{\omega}}\tilde{\omega}!  \left(\sum_{\calK \in \ceuldecomp{G,\tilde{\omega}}} \frac{\mathrm{perm}(\calK)}{|\calK|!}  \cdot{\dim^{|\calK|} }\cdot  \prod_{\kappa \in \calK}  \frac{\frcum_{\|\kappa\|}(\mu_{\rW})\cdot \cwk(G,\kappa)}{2\|\kappa\|} \right)\cdot\partial^{G,\omega-\tilde{\omega}}_{B}  \cdot \err_\dim(\mB)\Big|_{\mB = 0}&&\text{[by Lem. \ref{lem:chain-rule}]} \\
    &\explain{(b)}{\lesssim} \sum_{\tilde{\omega}\leq \omega} \sum_{\calK \in \ceuldecomp{G,\tilde{\omega}}} \dim^{|\calK|} &&\text{[by Prop. \ref{prop:sphint}]} \\ & \explain{(c)}{\lesssim} \dim^{\eulnum{G,\omega}}.
\end{align}
\end{subequations}
In step (a) in the above display, we used the derivative formula for $e^{\dim \sphintlim_\dim(\mB) - \frac{ \dim \|\mB\|_{\fr}^2}{4}}$ provided in \Cref{lem:chain-rule}. In step (b), we used the estimate on the derivatives of $\err_\dim$ from \Cref{prop:sphint}. In step (c), we noted that any Euler decomposition of $(G,\tilde{\omega})$ is also an Euler decomposition of $(G,\omega)$ (since $\tilde{\omega} \leq \omega$). Hence, $|\calK|$ can be bounded by $\eulnum{G,\omega}$, the number of walks in the optimal Euler decomposition of $(G,\omega)$. Plugging the above estimate into $(\star)$ in \eqref{eq:traffic-bound} immediately gives the bound claimed in item (c) of \Cref{prop:key-estimate}:
\begin{align*}
    \E \grTr{G,\omega}{H_1 \bullet (\rW), \dotsc, H_k \bullet(\rW)}
    \lesssim\frac{\dim^{|V(G)|+\eulnum{G,\omega}}}{\dim^{\frac{|E(G)| + \|\omega\|}{2} + \cc(G)}}.
\end{align*}
\paragraph{Step 4: Proof of Item (d).} Finally, we consider the case where $G$ is a simple graph with the additional property that every optimal Euler decomposition of $(G,\omega)$ is complete and refine our analysis in \eqref{eq:traffic-bound} and \eqref{eq:refine-analysis} to characterize the leading order term in $\E \grTr{G,\omega}{\rH_{1:k}}$ with the sharp constant. Revisiting our analysis in \eqref{eq:refine-analysis}, we observe that the leading order contribution to the derivative $(\star)$ in \eqref{eq:traffic-bound} is made by complete Euler decompositions of $(G,\tilde{\omega})$ which satisfy $|\calK| = \eulnum{G,\omega}$, and hence by optimal Euler decompositions for $(G,\omega)$. This means that:
\begin{align*}
    \tilde{\omega}(e) \explain{(a)}{=} \sum_{\kappa \in \calK} \kappa(e) \explain{(b)}{=} \omega(e) \quad \forall \; e \; \in \; E(G),
\end{align*}
where the equality (a) holds because $\calK$ is a complete Euler decomposition of $(G,\tilde{\omega}),$ and (b) holds because of our assumption that every optimal Euler decomposition of $(G,\omega)$ is complete. In particular, this means that the dominant contribution to the derivative $(\star)$ in \eqref{eq:refine-analysis} comes from $\tilde{\omega} = \omega$, which implies:
\begin{align*}
    (\star) & = \Bigg({{\omega}!} \cdot \sum_{\substack{\calK \in \ceuldecomp{G,{\omega}}\\ |\calK| = \eulnum{G,\omega}}} \frac{\mathrm{perm}(\calK)}{|\calK|!}  \cdot\prod_{\kappa \in \calK}  \frac{\frcum_{\|\kappa\|}(\mu_{\rW})\cdot \cwk(G,\kappa)}{2\|\kappa\|}  + o_\dim(1) \Bigg)  \cdot \dim^{\eulnum{G,\omega}}. 
\end{align*}
Plugging this estimate into \eqref{eq:traffic-bound} immediately gives the claimed formula in item (d) of \Cref{prop:key-estimate}:
\begin{align*}
     \E \grTr{G,\omega}{\rH_{1:k}} & = \frac{\dim^{|V(G)| + \eulnum{G,\omega}}}{\dim^{\frac{|E(G)| + \|\omega\|}{2} + \cc(G)}} \Bigg({\sqrt{\omega}!}\sum_{\substack{\calK \in \ceuldecomp{G,{\omega}}\\ |\calK| = \eulnum{G,\omega}}} \frac{\mathrm{perm}(\calK)}{|\calK|!}  \cdot\prod_{\kappa \in \calK}  \frac{\frcum_{\|\kappa\|}(\mu_{\rW})\cdot \cwk(G,\kappa)}{2\|\kappa\|}  + o_\dim(1) \Bigg).
\end{align*}

\end{proof}

The remainder of this section is devoted to the proofs of \Cref{lem:deriv-formula} and \Cref{lem:chain-rule}.

\subsection{Proof of \texorpdfstring{\Cref{lem:deriv-formula}}{lem:deriv-formula}} Fix any simple graph $G$ and indexing function $\omega: E(G) \to [k],$ and recall that our goal is to relate $ \E \grTr{G,\omega}{H_{1:k} \bullet(\rW)}$ to derivatives of the spherical integral. 
From the definition of scalar graph polynomials (see  \Cref{def:scalar-graph-pol}), we have: \looseness=-1
\begin{align*}
   &\E\grTr{G,\omega}{H_{1:k}\bullet(\rW)}  \explain{Def. \ref{def:scalar-graph-pol}}{=}\frac{1}{\dim^{\cc(G) + \frac{|E(G)|}{2}}} \sum_{\phi: V(G) \hookrightarrow [\dim]} \E \prod_{\substack{e \in E(G)\\ \partial e = \{u,v\}}} H_{\omega(e)}(\sqrt{\dim} \rW[\phi(u), \phi(v)]) \nonumber \\
  & \explain{(a)}{=}\frac{1}{\dim^{\cc(G) + \frac{|E(G)|+\|\omega\|}{2}}}
   \frac{1}{\sqrt{\omega!}} \sum_{\phi: V(G) \hookrightarrow [\dim]} \E\left[ \partial^{G,\omega.\phi}_{B} e^{\frac{\dim}{2} \sum_{u,v\in V(G)}  B[\phi(u),\phi(v)] \rW[\phi(u),\phi(v)]  - \tfrac{B[\phi(u),\phi(v)]^2}{2} } \Bigg|_{B = 0} \right]\\
   &=\frac{1}{\dim^{\cc(G) + \frac{|E(G)|+\|\omega\|}{2}}}\cdot \frac{\dim!}{(\dim - |V(G)|)!}\cdot \frac{1}{\sqrt{\omega!}}   \cdot \partial^{G,\omega,\phi}_{B} \Bigg( \underbrace{\E\left[e^{\frac{\dim}{2} \sum_{k,\ell=1}^{|V(G)|} B[k,\ell] \rW[k,\ell]} \right]}_{\bydef \sphint_\dim(\mB)} e^{-\frac{\dim\|B\|_{\fr}^2}{4}} \Bigg) \Bigg|_{B = 0},
\end{align*}
which is precisely the formula claimed in \Cref{lem:deriv-formula}. In  step (a) of the above display, we used the generating function representation of Hermite polynomials given in \Cref{fact:gf-hermite} (with $c = \sqrt{\dim}$).

\subsection{Proof of \texorpdfstring{\Cref{lem:chain-rule}}{lem:chain-rule}} Fix any graph $G,$ indexing function $\omega: E(G) \to \N$, and injective labeling function $\phi: V(G) \hookrightarrow [|V(G)|]$, and recall that our goal is to compute the derivative $\partial^{G,\omega,\phi}_{\mB}  e^{\dim \sphintlim_{\dim}(\mB) - \frac{\dim \|\mB\|_{\fr}^2}{4}}$. For notational convenience, we define $\sphintlimb_{\dim}(\mB) \bydef \sphintlim_{\dim}(\mB) - \frac{\|\mB\|_{\fr}^2}{4}$. 
%
We start by expanding $e^{\dim \sphintlimb_{\dim}(\mB)}$ using Taylor's theorem to obtain:
\begin{align} \label{eq:taylor}
     \partial^{G,\omega,\phi}_{\mB} \; e^{\dim \sphintlimb_{\dim}(\mB)}  \big|_{\mB = \vzero} & = \sum_{k = 0}^{\infty} \frac{\dim^k}{k!} \cdot  \partial^{G,\omega,\phi}_{\mB} \; \sphintlimb_{\dim}(\mB)^k \big|_{\mB = \vzero}.
\end{align}
Next, we simplify the RHS by using the product rule of derivatives to compute: 
$\partial^{G,\omega,\phi}_{\mB} \; \sphintlimb_{\dim}(\mB)^k:$ 
\begin{align}\label{eq:prod-rule-final}
    \partial^{G,\omega,\phi}_{\mB} \; \sphintlimb_{\dim}(\mB)^k & =\sum_{\substack{\kappa_{1:k}: E(G) \to \N_0 \\ \omega = \kappa_1 + \dotsb + \kappa_k}} \binom{\omega}{\kappa_1, \dotsc, \kappa_k}\cdot\prod_{i=1}^k \partial^{G,\kappa_i,\phi}_{\mB} \; \sphintlimb_{\dim}(\mB),
\end{align}
where the summation ranges over all functions $\kappa_1,\dotsc,\kappa_k:E(G)\rightarrow\N_0$ that satisfy $\omega(e)=\kappa_1(e)+\cdots+\kappa_k(e)$ for all $e\in E(G),$ and we defined the multinomial coefficient $\binom{\omega}{\kappa_1, \dotsc, \kappa_k}$ as:
\begin{align*}
    \binom{\omega}{\kappa_1, \dotsc, \kappa_k} \bydef \prod_{e \in E(G)} \binom{\omega(e)}{\kappa_1(e), \dotsc, \kappa_k(e)}.
\end{align*}
Next, we recall that $\sphintlimb_{\dim}(\mB) \bydef \sphintlim_{\dim}(\mB) - \frac{\|\mB\|_{\fr}^2}{4}$, where  $\sphintlim_{\dim} (\mB)$ is the leading-order approximation to the spherical integral defined in \eqref{eq:R-def}, which gives us the following formula for $\sphintlimb_{\dim}(\mB)$:
\begin{align*}
   \sphintlimb_{\dim}(\mB) \bydef \underbrace{\frac{1}{2} \sum_{j = 1}^\infty \frac{\frcum_j(\mu_{\rW})}{j} \cdot \Tr[\mB^j]}_{\bydef \sphintlim_{\dim}(\mB)} - \frac{\|\mB\|_{\fr}^2}{4}= \frac{1}{2}\sum_{j=3}^\infty \frac{\frcum_j(\mu_{\rW})}{j} \cdot \Tr[\mB^j],
\end{align*}
where the last equality holds since  $\rW$ is normalized rotationally invariant matrix (\Cref{def:normalized-inv}) which guarantees that  $\frcum_1(\mu_{\rW}) = 0$ and $\frcum_2(\mu_{\rW}) = 1.$ Using this formula, we can compute the derivative $\partial^{G,\kappa_i,\phi}_{\mB} \; \sphintlimb_{\dim}(\mB)$ in \eqref{eq:prod-rule-final}  for each $i\in[k]$:
\begin{align}
    \partial^{G,\kappa_i,\phi}_{\mB} \; \sphintlimb_{\dim}(\mB)& = \frac{1}{2}\sum_{j=3}^\infty \frac{\frcum_j(\mu_{\rW})}{j} \cdot  \partial^{G,\kappa_i,\phi}_{\mB}  \Tr[\mB^j] \big|_{\mB = 0}\notag\\
    &\explain{(a)}{=} \frac{1}{2}\sum_{j=3}^\infty \frac{\frcum_j(\mu_{\rW})}{j} \cdot \sum_{\ell_1,\dotsc,\ell_{j}=1}^{[|V(G)|]}\underbrace{\partial^{G,\kappa_i,\phi}_{\mB} \mB[\ell_1,\ell_2]\mB[\ell_2,\ell_3]\cdots \mB[\ell_j,\ell_1]\big|_{\mB = 0}}_{(\star)}\notag\\
    &\explain{(b)}{=}\frac{1}{2}\ind\{ \|\kappa_i\| \geq 3\}\cdot \frac{\frcum_{\|\kappa_i\|}(\mu_{\rW})\cdot \cwk(G,\kappa_i)}{\|\kappa_i\|}\cdot \kappa_i!,\label{eq:ps}
\end{align}
where in step (a) we expanded the matrix product $\mB^j$. In step (b) we observed that the derivative $(\star)$ is non-zero if and only if $(\ell_1,\ell_2,\dotsc,\ell_{j})$ is a $\kappa_i$-closed walk, in which case $(\star)$ evaluates to $\kappa_i!$. We also recalled that $\cwk(G,\kappa_i)$ is the number of $\kappa_i$-closed walks in $G$.   Combining \eqref{eq:ps},\eqref{eq:prod-rule-final}, and \eqref{eq:taylor} gives:
\begin{align}
    \partial^{G,\omega,\phi}_{\mB}  e^{\dim \sphintlimb_{\dim}(\mB)}  \big|_{\mB=0} &=\sum_{k = 0}^{\infty} \frac{\dim^k}{k!} \cdot  \sum_{\substack{\kappa_{1:k}: E(G) \to \N_0 \\ \omega = \kappa_1 + \dotsb + \kappa_k}} \binom{\omega}{\kappa_1, \dotsc, \kappa_k} \cdot \prod_{i=1}^k \ind\{ \|\kappa_i\| \geq 3\}\cdot \frac{\frcum_{\|\kappa_i\|}(\mu_{\rW})\cdot \cwk(G,\kappa_i) }{2\|\kappa_i\|}\cdot \kappa_i! \nonumber\\
    &=\omega! \sum_{\calK \in \ceuldecomp{G,\omega}}\frac{\mathrm{perm}(\calK)}{|\calK|!}  \cdot\dim^{|\calK|}\cdot\prod_{\kappa \in \calK}\frac{\frcum_{\|\kappa\|}(\mu_{\rW})\cdot \cwk(G,\kappa)}{2\|\kappa\|}, \label{eq:deriv-formula-conclusion}
\end{align}
where the last step follows from viewing $\calK \bydef \{\kappa_1, \dotsc, \kappa_k\}$ as a complete Euler decomposition of $(G,\omega)$. Note that  \eqref{eq:deriv-formula-conclusion} is precisely the derivative formula claimed in \Cref{lem:deriv-formula}. 
\section{Proofs of Random Matrix Theory Results}
This section presents the proofs of the random matrix theory results. The results on scalar graph polynomials (\Cref{thm:traffic}, \Cref{cor:F-lim}, \Cref{cor:star-gauss-eq}) are proved in \Cref{sec:scalar-graph-proof}, and the results on matrix graph polynomials (\Cref{thm:inner}, \Cref{cor:inner}, \Cref{thm:matrix-graph-poly}) are proved in \Cref{sec:mat-graph-proof}. 
\subsection{Analysis of Scalar Graph Polynomials} \label{sec:scalar-graph-proof}
\subsubsection{Proof of \texorpdfstring{\Cref{thm:traffic}}{thm:traffic}}
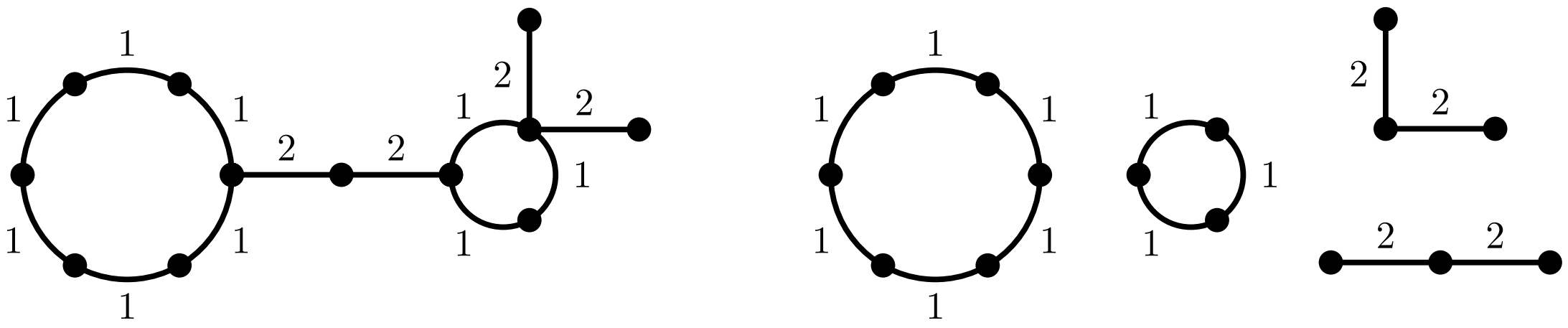
\begin{figure}[H]
\centering
\selectcolormodel{rgb}
\color{black}

\def\bigN{6}
\def\labelGap{.245}
\def\groupGap{1.75}

\pgfmathsetmacro{\bigR}{\bigN/(2*pi)}
\pgfmathsetmacro{\smallR}{3/(2*pi)}

\resizebox{.87\linewidth}{!}{%
\begin{tikzpicture}[
  line width=1.45pt,
  line cap=round,
  line join=round,
  dot/.style={
    circle,
    fill=black,
    inner sep=0pt,
    outer sep=0pt,
    minimum size=6.3pt
  },
  wt/.style={
    font=\normalsize,
    inner sep=0pt,
    outer sep=0pt
  }
]

\newcommand{\unitCycle}[3]{%
  \begin{scope}[shift={#1}]

    \pgfmathsetmacro{\rr}{#2/(2*pi)}

    \draw (0,0) circle[radius=\rr cm];

    \foreach \j in {1,...,#2}{

      \node[dot] at
        ({#3+360*\j/#2}:\rr) {};

      \node[wt] at
        ({#3+360*(\j-.5)/#2}:{\rr+\labelGap})
        {$1$};

    }

  \end{scope}
}

\newcommand{\straightPair}[1]{%
  \begin{scope}[shift={#1}]

    \draw (0,0) -- (2,0);

    \foreach \x in {0,1,2}{
      \node[dot] at (\x,0) {};
    }

    \foreach \x in {.5,1.5}{
      \node[wt] at (\x,\labelGap) {$2$};
    }

  \end{scope}
}

\newcommand{\cornerPair}[1]{%
  \begin{scope}[shift={#1}]

    \draw (0,1) -- (0,0) -- (1,0);

    \foreach \p in {(0,1),(0,0),(1,0)}{
      \node[dot] at \p {};
    }

    \node[wt] at (-\labelGap,.5) {$2$};
    \node[wt] at (.5,\labelGap) {$2$};

  \end{scope}
}


\coordinate (O) at ({\bigR+2+\smallR},0);

\path (O) ++(60:\smallR)
  coordinate (J);

\unitCycle{(0,0)}{\bigN}{0}

\straightPair{(\bigR,0)}

\unitCycle{(O)}{3}{180}

\cornerPair{(J)}


\pgfmathsetmacro{\secondX}{
  2*\bigR+3+1.5*\smallR+\groupGap
}

\begin{scope}[shift={(\secondX,0)}]

  \unitCycle{(0,0)}{\bigN}{0}

  \unitCycle{({\bigR+.90+\smallR},0)}{3}{180}

  \pgfmathsetmacro{\pathX}{
    \bigR+.90+2*\smallR+.80
  }

  \cornerPair{({\pathX+.5},.42)}

  \straightPair{(\pathX,-.80)}

\end{scope}

\end{tikzpicture}%
}

\caption{Left: graph $G$ and an indexing function $\omega:E(G)\rightarrow\N,$ where the number on each edge indicates the value of $\omega$ on that edge. Right: An optimal, complete Euler decomposition of $(G,\omega)$ into $k=4$ walks.}\label{fig:simple}
\end{figure}

We first prove a special case of \Cref{thm:traffic}, which characterizes the limiting value of $\E \grTr{G,\omega}{f_{1:k}(\rW, \rZ_{1:k}})$ assuming that the graph $G$ is simple and that the functions $f_{1:k}$ correspond to the Hermite polynomials, and then extend this result to the general case. 
\begin{proposition}\label{prop:traffic-special-case} Let $\rW$ be a normalized rotationally invariant matrix with limiting spectral measure $\mu$. For any \underline{simple} graph $G$ and any labeling function $\omega: E(G) \to [k]$, the limit: $$\lim_{\dim \rightarrow \infty} \E \grTr{G,\omega}{H_1 \bullet(\rW),H_2 \bullet(\rW), \dotsc, H_k \bullet(\rW)}$$ exists and is finite. Moreover, this limit is non-zero only if the graph $G$ satisfies the following requirements:
\begin{enumerate}[(a)]
    \item The graph $G$ is a partial cactus.
    \item Each cut edge $e \in E(G)$ satisfies $\omega(e) = 2$.
    \item Any cycle $C \in \cyc(G)$ satisfies $\omega(e) = 1$ for all $e \in C$.
\end{enumerate}
If the graph $G$ satisfies all of the above requirements, then
\begin{align} \label{eq:traffic-distr-formula}
    \lim_{\dim \rightarrow \infty} \E \grTr{G,\omega}{H_{1:k} \bullet(\rW)} & =  m(\cutedges(G)) \cdot \frcum_{4}^{\frac{|\cutedges(G)|}{2}}(\mu) \cdot \prod_{\substack{C \in \cyc(G)}} \frcum_{|C|}(\mu),
\end{align}
where $\{\frcum_{i}(\mu): i \in \N\}$ denote the free cumulants of $\mu$ and $m(\cutedges(G))$ denotes the number of ways to pair the cut edges of $G$ so that each pair of edges is incident on a common vertex:
\begin{align*}
    m(\cutedges(G)) \bydef |\{\pi \in \calP_2(\cutedges(G)) : \forall \; \{e,e^\prime\} \in \pi, |\partial e \cap \partial e^\prime| = 1  \}|.
\end{align*}
\end{proposition}
The proof of this special case of \Cref{thm:traffic} requires a graph-theoretic estimate on the Euler number of a simple graph, which we state below.
\begin{proposition}\label{prop:euler} Let $G$ be a \underline{simple} graph, and let $\omega: E(G) \to \N$ be an indexing function. Then, the Euler number of $(G,\omega)$ is bounded by:
\begin{align*}
    \eulnum{G,\omega} & \leq  \cc(G) + \frac{|E(G)| + \|\omega\|}{2}  - |V(G)|.
\end{align*}
Moreover, if $(G,\omega)$ satisfies the requirement that for any vertex $v \in V(G)$, $\sum_{e \in \partial v} \omega(e)$ is even, then this bound is saturated if and only if (see \Cref{fig:simple}):
\begin{enumerate}[(a)]
    \item $G$ is a partial cactus. 
     \item For any edge $e \in E(G)$, $\omega(e) = 2$ if $e$ is a cut edge of $G$ and $\omega(e) = 1$ otherwise.
    \item Every optimal Euler decomposition $\calK$ of $(G,\omega)$ is complete and takes the form:
    \begin{align*}
        \calK & = \{\ind_{C}: C \in \cyc(G)\} \cup \{2 \cdot \ind_P: P \in \pi\}
    \end{align*}
    for some pairing $\pi \in \calP_2(\cutedges(G))$ of the cut edges of $G$ with the property that any two paired edges $\{e, e^\prime\} \in \pi$ are incident on exactly one shared vertex: $|\partial e \cap \partial e^\prime | = 1$. In the above display, for any subset $S \subset E(G)$ of edges, $\ind_S$ denotes the indicator function which satisfies $\ind_S(e) = 1$ if $e \in S$ and $\ind_S(e) = 0$ otherwise.   
\end{enumerate}
\end{proposition}
\begin{proof} The proof of this result is provided in the appendix (\Cref{app:graph}), along with other graph-theoretic results used in this paper. 
\end{proof}

We can now present the proof of \Cref{prop:traffic-special-case}.
\begin{proof}[Proof of \Cref{prop:traffic-special-case}] Recall that our goal is to compute $\lim_{\dim \rightarrow \infty} \E \grTr{G,\omega}{H_{1:k} \bullet(\rW)}$. We first observe that \Cref{prop:key-estimate}(b) shows that $\E \grTr{G,\omega}{H_{1:k} \bullet(\rW)} = 0$ unless $(G,\omega)$ satisfy:
\begin{align} \label{eq:parity-req}
    \sum_{e \in \partial(v)} \omega(e) \text{ is even }\quad \forall \; v  \in V(G).
\end{align}
Hence, in the remainder of the proof, we assume that $(G,\omega)$ satisfies this parity requirement. Moreover, \Cref{prop:key-estimate}(c) also provides the following estimate:
\begin{align*}
\E \grTr{G,\omega}{H_{1:k} \bullet (\rW)}  & \lesssim \frac{\dim^{|V(G)| + \eulnum{G,\omega}}}{\dim^{\frac{|E(G)| + \|\omega\|}{2} + \cc(G)}}.
\end{align*}
Combining this estimate with the Euler number bound from Prop. \ref{prop:euler} shows that $\lim_{\dim \rightarrow \infty} \E \grTr{G,\omega}{H_{1:k} \bullet (\rW)}$ is zero, unless $(G,\omega)$ saturate the Euler number bound: 
\begin{align}\label{eq:euler-tight}
    \eulnum{G,\omega}=\cc(G) + \frac{|E(G)| + \|\omega\|}{2}  - |V(G)|.
\end{align}
Hence, we are only left to compute $\lim_{\dim \rightarrow \infty} \E \grTr{G,\omega}{H_{1:k} \bullet (\rW)}$ when $(G,\omega)$ satisfy the parity requirement in \eqref{eq:parity-req} and saturate the Euler number bound in \eqref{eq:euler-tight}. In this case, \Cref{prop:euler} tells us that $(G,\omega)$ must satisfy the following properties:
\begin{enumerate}
    \item[P1)] The graph $G$ is a partial cactus.
    \item[P2)] The indexing function is given by $\omega(e) = 2$ for any cut edge $e \in \cutedges(G)$ and $\omega(e) = 1$ otherwise.
    \item[P3)] Every optimal Euler decomposition of $(G,\omega)$ is complete and takes the form:
     \begin{align*}
        \calK & = \{\ind_{C}: C \in \cyc(G)\} \cup \{2 \cdot \ind_P: P \in \pi\}
    \end{align*}
    for some pairing $\pi \in \calP_2(\cutedges(G))$ of the cut edges of $G$ with the property that any two paired edges $\{e, e^\prime\} \in \pi$ are incident on exactly one shared vertex.
\end{enumerate}
Since every optimal Euler decomposition $\calK$ of $(G,\omega)$ is complete (see (P3) above), we can apply \Cref{prop:key-estimate}(d) to obtain the following asymptotic formula for $ \E \grTr{G,\omega}{H_{1:k} \bullet (\rW)}$:
\begin{align}
    \E \grTr{G,\omega}{H_{1:k} \bullet (\rW)} & = \frac{\dim^{|V(G)| + \eulnum{G,\omega}}}{\dim^{\frac{|E(G)| + \|\omega\|}{2} + \cc(G)}} \cdot \Bigg( \frac{\sqrt{\omega!}}{2^{\eulnum{G,\omega}}} \sum_{\substack{\calK \in \ceuldecomp{G,\omega} \\ |\calK| = \eulnum{G,\omega}}}  \prod_{\kappa \in \calK} \frac{\frcum_{\|\kappa\|}(\mu) \cdot \cwk(G,\kappa)}{\|\kappa\|}  + o_\dim(1) \Bigg) \nonumber \\
    &\explain{\eqref{eq:euler-tight}}{=}{\sqrt{\omega!}}\sum_{\substack{\calK \in \ceuldecomp{G,\omega} \\ |\calK| = \eulnum{G,\omega}}} \frac{\mathrm{perm}(\calK)}{|\calK|!}  \cdot  \prod_{\kappa \in \calK} \frac{\frcum_{\|\kappa\|}(\mu) \cdot \cwk(G,\kappa)}{2\|\kappa\|}  + o_\dim(1). \label{eq:simplify-this-form}
\end{align}
We can simplify this formula by exploiting the structural properties of $(G,\omega)$ identified in items (P1-P3) above:
\begin{itemize}
    \item First, we can compute $\omega! \bydef \prod_{e \in E(G)} \omega(e)!$ using property (P2), which gives $\omega! = 2^{|\cutedges(G)|}$. 
    \item Next, we consider an optimal Euler decomposition $\calK$ and compute the contribution of each walk $\kappa \in \calK$ to \eqref{eq:simplify-this-form} using Property (P3). If $\kappa$ is of the form $\kappa = \ind_{C}$ for some cycle $C \in \cyc(G)$, then:
    \begin{align*}
        \frac{\frcum_{\|\kappa\|}(\mu) \cdot \cwk(G,\kappa)}{2\|\kappa\|} & = \frac{\frcum_{|C|}(\mu)\cwk(G,\ind_C)}{2|C|} \explain{(a)}{=} \frcum_{|C|}(\mu),
    \end{align*}
    where step (a) follows by observing that there are $2|C|$ ways to walk along a cycle $C$ in the graph, obtained by selecting a starting vertex ($|C|$ choices) and the direction (either clockwise or anti-clockwise). When $\kappa$ takes the form $\kappa = 2 \ind_{P}$ for some pair of cut edges incident on a common vertex, a similar argument gives:
    \begin{align*}
        \frac{\frcum_{\|\kappa\|}(\mu) \cdot \cwk(G,\kappa)}{2\|\kappa\|} & = \frac{\frcum_{4}(\mu)\cwk(G,2\ind_P)}{8} =  \frac{\frcum_{4}(\mu)}{2}.
    \end{align*}
\end{itemize}
Plugging these into \eqref{eq:simplify-this-form} and observing that all walks in $\calK$ are distinct, and so $\mathrm{perm}(\calK) = |\calK|!$, we deduce that: \looseness=-1
\begin{align}
    \lm \E \grTr{G,\omega}{H_{1:k} \bullet (\rW)}&=
\frcum^\frac{|\cutedges(G)|}{2}_{4}(\mu)\cdot \left(\prod_{\substack{C \in \cyc(G)}}  \frcum_{|C|}(\mu) \right) \cdot |\{\calK \in \ceuldecomp{G,\omega}: |\calK| = \eulnum{G,\omega}\}| \nonumber \\
& = \frcum^\frac{|\cutedges(G)|}{2}_{4}(\mu)\cdot \left(\prod_{\substack{C \in \cyc(G)}}  \frcum_{|C|}(\mu) \right) \cdot    m(\cutedges(G)), \label{eq:traffic-special-case-formula}
\end{align}
where in the last step we used property (P3) above to deduce that the number of optimal Euler decompositions of $(G,\omega)$ is the number of ways to pair the cut edges of $G$ so that each pair of cut edges is incident on one shared vertex, which is precisely the definition of $m(\cutedges(G))$. This concludes the proof since \eqref{eq:traffic-special-case-formula} is exactly the formula claimed in \Cref{prop:traffic-special-case}.
\end{proof}

\paragraph{Proof of \Cref{thm:traffic}.} We now present the proof of \Cref{thm:traffic} in the general case. To compute $\lim_{\dim \rightarrow \infty} \E \grTr{G,\omega}{f_{1:k} \bullet(\rW, \rZ_{1:k})}$, we use \Cref{prop:key-estimate}(a) to express the expectation $\E \grTr{G,\omega}{f_{1:k} \bullet(\rW, \rZ_{1:k})}$ in terms of traffic distributions of the Hermite matrices $H_{1:D}\bullet(\rW)$, which was characterized in \Cref{prop:traffic-special-case}. We will find it convenient to use the notational shorthands $\rF_{1:k} \bydef f_{1:k} \bullet(\rW, \rZ_{1:k})$.   Applying \Cref{prop:key-estimate}(a) gives:
\begin{align}\label{eq:E-traffic}
    \E\grTr{G,\omega}{\rF_{1:k}} = \sum_{G_1\subset_r H\subset_r G_\s}\sum_{\kappa:E(H)\rightarrow[D]} \underbrace{\E \grTr{H,\kappa}{H_{1:D}\bullet(\rW)}}_{(i)} \cdot \underbrace{\frac{\dim^{\cc(H)+\frac{|E(H)|}{2}}}{\dim^{\cc(G)+\frac{|E(G)|}{2}}}}_{(ii)} \cdot \underbrace{\alpha(H, \kappa)}_{(iii)},
\end{align}
where $D\bydef\sum_{e\in E(G)}\mathrm{deg}(f_{\omega(e)}),$ and 
\begin{align}\label{eq:def-alpha}
    \alpha(H,\kappa)\bydef\Bigg(\prod_{\substack{e\in E(H)}}\E\Bigg[\prod_{ \substack{e' \in E(G) \\ \partial e' = \partial e}}f_{\omega(e')}(\rw,\rz_{1:k})H_{\kappa(e)}(\rw)\Bigg]\Bigg) \cdot \Big(\prod_{\substack{e\in E(G_\s)\cap E(H)^c}}\E\Big[\prod_{ \substack{e' \in E(G) \\ \partial e' = \partial e}}f_{\omega(e')}(\rw,\rz_{1:k})\Big]\Big),
\end{align}
where $\rw,\rz_{1:k}\explain{i.i.d.}{\sim}\gauss{0}{1}$. Now, the proof boils down to computing and simplifying the large-$\dim$ limits of the three terms $(i), (ii), (iii)$ in the above display. 
\paragraph{Step 1: Analysis of Term $(i)$.} We can compute $\lim_{\dim \rightarrow \infty} \E \grTr{H,\kappa}{H_{1:D}\bullet(\rW)}$ using \Cref{prop:traffic-special-case}:
\begin{align*}
    \lim_{\dim \rightarrow \infty} \E \grTr{H,\kappa}{H_{1:D}\bullet(\rW)} & = \begin{cases} m(\cutedges(H)) \frcum^\frac{|\cutedges(H)|}{2}_{4}(\mu)\prod_{\substack{C \in \cyc(H)}}  \frcum_{|C|}(\mu)    & \text{if $H$ is  partial cactus, $\kappa = \kappa_H$} \\ 0 & \text{otherwise}\end{cases},
\end{align*}
where the indexing function $\kappa_H: E(H) \to [D]$ is defined as:
\begin{align} \label{eq:kappa-H}
    \kappa_H(e) & \bydef \begin{cases} 2 & \text{if } e \in \cutedges(H) \\ 1 & \text{otherwise} \end{cases} \quad \forall \; e \in E(H).
\end{align}
In light of this formula, we can simplify \eqref{eq:E-traffic} by noticing that only the terms corresponding to partial cacti $H$ with $\kappa = \kappa_H$ will have a non-vanishing contribution in the large-$\dim$ limit:
\begin{align}
     \lim_{\dim \rightarrow \infty} \E\grTr{G,\omega}{\rF_{1:k}} & = \sum_{\substack{G_1\subset_r H\subset_r G_\s \\ \text{$H$ is partial cactus}}} \underbrace{\lim_{\dim \rightarrow \infty}\E \grTr{H,\kappa_H}{H_{1:D}\bullet(\rW)}}_{(i)}  \underbrace{\lim_{\dim \rightarrow \infty} \left(\frac{\dim^{\cc(H)+\frac{|E(H)|}{2}}}{\dim^{\cc(G)+\frac{|E(G)|}{2}}} \right)}_{(ii)}  \underbrace{\alpha(H, \kappa_H)}_{(iii)}. \label{eq:E-traffic-poststep1}
\end{align}
\paragraph{Step 2: Analysis of Term $(ii)$.} To analyze the term $(ii)$, we use the following graph-theoretic lemma.
\begin{lemma} \label{lem:cc-edge} Let $G$ be an arbitrary graph with simplification $G_\s$  and  multiplicity-$1$ restriction $G_1$. For any restriction $H$ which satisifes $G_1 \subset_r H \subset_r G_\s$, we have: $$\cc(H) + \frac{|E(H)|}{2} \leq \cc(G) + \frac{|E(G)|}{2}.$$ If $H$ is a partial cactus, then this bound is saturated if and only if $G$ is a partial cactus and $H = G_1$. 
\end{lemma}
\begin{proof} The proof of this lemma is presented in the appendix (\Cref{appendix:cc-edge-proof}).
\end{proof}
From this lemma, we can deduce that $(ii) \bydef \lim_{\dim \rightarrow \infty} {\dim^{\cc(H)+\frac{|E(H)|}{2}}}/{\dim^{\cc(G)+\frac{|E(G)|}{2}}}$ is either $0$ or $1$. The limit is $1$ if and only if $(H,G)$ saturate the bound in \Cref{lem:cc-edge}, which happens only if $G$ is the partial cactus $H = G_1$.  Hence, only the term corresponding to $H = G_1$ has a non-vanishing contribution to the sum in \eqref{eq:E-traffic-poststep1}, which allows us to further simplify the formula \eqref{eq:E-traffic-poststep1} as:
\begin{align} \label{eq:E-traffic-step2}
    \lim_{\dim \rightarrow \infty} \E\grTr{G,\omega}{\rF_{1:k}}= \begin{cases}  \alpha(G_1, \kappa_{G_1}) \cdot  m(\cutedges(G_1)) \cdot \frcum^\frac{|\cutedges(G_1)|}{2}_{4}(\mu) \cdot \prod_{\substack{C \in \cyc(G_1)}}  \frcum_{|C|}(\mu) &\text{if $G$ is partial cactus} \\ 0 &\text{otherwise}\end{cases}.
\end{align}
\paragraph{Step 3: Analysis of Term $(iii)$.} To finish our analysis, we now only need to simplify the coefficient $\alpha(G_1, \kappa_{G_1})$ appearing in \eqref{eq:E-traffic-step2}. To do so, we first relate the set of cut edges and cycles of $G_1$ to that of $G$. When $G$ is a partial cactus, we can partition its edges into cut edges and edges that are part of a unique cycle:
\begin{align} \label{eq:G-edge-partition}
    E(G) & = \cutedges(G) \sqcup \left( \bigsqcup_{C \in \cyc(G)} C \right),
\end{align}
where $\sqcup$ signifies that the sets in the union above are disjoint. Since $G$ is a partial cactus, it cannot have edges of multiplicity $\geq 3$ (otherwise, these edges would be a part of at least two cycles of length $2$). Hence, the multiplicity-$1$ restriction $G_1$ is obtained by simply deleting the double edges or 2-cycles of $G$. Consequently, in light of \eqref{eq:G-edge-partition}, edges of $G_1$ can be partitioned as:
\begin{align} \label{eq:G_1-edge-partition}
    E(G_1) & = \cutedges(G) \sqcup  \Bigg( \bigsqcup_{\substack{C \in \cyc(G) \\ |C| \geq 3}} C \Bigg).
\end{align}
From this partition, we can deduce that:
\begin{align*}
    \cutedges(G_1) = \cutedges(G), \quad \cyc(G_1) = \{C \in \cyc(G): |C| \geq 3\},
\end{align*}
which simplifies \eqref{eq:E-traffic-step2} to:
\begin{align} \label{eq:E-traffic-penult}
     \lim_{\dim \rightarrow \infty} \E\grTr{G,\omega}{\rF_{1:k}}= \begin{cases}  \alpha(G_1, \kappa_{G_1}) \cdot  m(\cutedges(G)) \cdot  \frcum^\frac{|\cutedges(G)|}{2}_{4}(\mu) \cdot  \prod_{\substack{C \in \cyc(G) \\ |C| \geq 3}}  \frcum_{|C|}(\mu) &\text{if $G$ is partial cactus} \\ 0 &\text{otherwise}\end{cases}.
\end{align}
Lastly, we compute $\alpha(G_1, \kappa_{G_1})$ by recalling the definition of this coefficient from \eqref{eq:def-alpha}:
\begin{align*}
     \alpha(G_1,\kappa_{G_1})&\bydef\Bigg(\prod_{\substack{e\in E(G_1)}}\E\Bigg[f_{\omega(e)}(\rw,\rz_{1:k})H_{\kappa_{G_1}(e)}(\rw)\Bigg]\Bigg) \cdot \Bigg(\prod_{\substack{C \in \cyc(G) \\ C = \{e, e^\prime\}}}\E\Big[f_{\omega(e)}(\rw,\rz_{1:k}) f_{\omega(e')}(\rw,\rz_{1:k})\Big]\Bigg).
\end{align*}
To simplify this formula, we will find it convenient to use the shorthand $\ip{f}{g} \bydef \E[f(\rw, \rz_{1:k}) g(\rw, \rz_{1:k})]$ for notational convenience. We have:
\begin{align}
      \alpha(G_1,\kappa_{G_1})&\explain{(a)}{=} \Bigg(\prod_{\substack{e\in \cutedges(G)}}\ip{f_{\omega(e)}}{H_{2}}\Bigg) \cdot \Bigg(\prod_{\substack{e\in E(G_1) \cap \cutedges(G)^c}}\ip{f_{\omega(e)}}{H_{1}}\Bigg) \cdot \Bigg(\prod_{\substack{C \in \cyc(G) \\ C = \{e, e^\prime\}}}\ip{f_{\omega(e)}}{f_{\omega(e')}}\Bigg) \nonumber \\
      & \explain{(b)}{=} \Bigg(\prod_{\substack{e\in \cutedges(G)}}\ind_{\omega(e) = 2}\Bigg) \cdot \Bigg(\prod_{\substack{e\in E(G_1) \cap \cutedges(G)^c }}\ind_{\omega(e)=1}\Bigg) \cdot \Bigg(\prod_{\substack{C \in \cyc(G) \\ C = \{e, e^\prime\}}} \ind_{\omega(e) = \omega(e^\prime)}\Bigg). \label{eq:alpha-simplified}
\end{align}
In step (a), we partitioned the edges of $G_1$ according to \eqref{eq:G_1-edge-partition} and recalled from \eqref{eq:kappa-H} that $\kappa_{G_1}(e) = 2$ for any cut edge of $G_1$ and is $1$ otherwise. In step (b), we used the orthogonality assumptions made on $f_{1:k}$ in the statement of \Cref{thm:traffic}:
\begin{align*}
    f_1(w,z_{1:k}) = H_1(w), \quad f_2(w,z_{1:k}) = H_2(w), \quad \ip{f_i}{f_j} = \ind_{i=j} \quad \forall\; w, z_{1:k} \in \R, \; i,j \in [k].
\end{align*}
\paragraph{Step 4: Conclusion.} Combining \eqref{eq:E-traffic-penult} and \eqref{eq:alpha-simplified}, we conclude that $\lim_{\dim \rightarrow \infty} \E\grTr{G,\omega}{\rF_{1:k}}$ is nonzero only if $G$ is a partial cactus, and if $\omega(e) = 2$ for all cut edges of $G$ and $\omega(e) = 1$ for any edge which is part of a cycle of length $\geq 3$, and $\omega(e) = \omega(e^\prime)$ for any pair of double edges $e,e^\prime$. When these conditions are met, we have:
\begin{align*}
    \lim_{\dim \rightarrow \infty} \E\grTr{G,\omega}{\rF_{1:k}} & =   m(\cutedges(G)) \cdot  \frcum^\frac{|\cutedges(G)|}{2}_{4}(\mu) \cdot  \prod_{\substack{C \in \cyc(G) \\ |C| \geq 3}}  \frcum_{|C|}(\mu),
\end{align*}
which is precisely the formula claimed in \Cref{thm:traffic}. This concludes the proof of \Cref{thm:traffic}. 

\subsubsection{Proof of \texorpdfstring{\Cref{prop:var}}{prop:var}} Recall that our goal is to show:
\begin{align*}
    \lim_{\dim \rightarrow \infty} \Var \grTr{G,\omega}{\rF_1, \dotsc, \rF_k}= 0,\quad\text{where }\rF_i\bydef f_i \bullet(\rW, \rZ_{1:k})\quad\forall\; i\in [k],
\end{align*}
where $\rW$ is a normalized rotationally invariant matrix, $\rZ_{1:k}\explain{i.i.d.}{\sim} \GOE{\dim}$ are i.i.d. GOE matrices sampled independently of $\rW,$ and $f_{1:k}: \R^{k+1} \to \R$ are polynomials satisfying the assumptions of \Cref{thm:traffic}. Since $\Var[\grTr{G,\omega}{\rF_{1:k}}] = \E[\grTr{G,\omega}{\rF_{1:k}}^2] - (\E[\grTr{G,\omega}{\rF_{1:k}}])^2 $, we begin by computing $\E[\grTr{G,\omega}{\rF_{1:k}}^2]$. We have:
\begin{align*}
    &\grTr{G,\omega}{\rF_{1:k}}^2= \Bigg(\frac{1}{\dim^{\cc(G)}}\sum_{\phi: V(G) \hookrightarrow [\dim]} \prod_{ \substack{e \in E(G) \\ \partial e = \{u,v\}}} \rF_{\omega(e)}[\phi(u), \phi(v)]\Bigg)^2 \hspace{1cm} \text{[by \Cref{def:scalar-graph-pol}]}\\
    & = \frac{1}{\dim^{2\cc(G)}} \sum_{\phi_1: V(G_1) \hookrightarrow [\dim]}  \sum_{\phi_2: V(G_2) \hookrightarrow [\dim]} \Bigg( \prod_{ \substack{e \in E(G_1) \\ \partial e = \{u,v\}}} \rF_{\omega(e)}[\phi_1(u), \phi_1(v)] \Bigg) \cdot \Bigg(   \prod_{ \substack{e \in E(G_2) \\ \partial e = \{u,v\}}} \rF_{\omega(e)}[\phi_2(u), \phi_2(v)] \Bigg),
\end{align*}
where we use $G_1, G_2$ to represent two identical copies of the original graph $G$. Observe that we can naturally identify $\phi_1: V(G_1) \hookrightarrow [\dim], \phi_2: V(G_2) \hookrightarrow [\dim]$ with a single function $\Phi: V(G_1 \sqcup G_2) \to [\dim]$, where $G_1 \sqcup G_2$ represents the disjoint union of $G_1, G_2$ (see \Cref{def:graph-union}). Likewise, the indexing function $\omega$ can be naturally extended to $E(G_1 \sqcup G_2)$ by defining $\omega(e_1) = \omega(e_2) = \omega(e)$ if $e_1 \in E(G_1)$ and $e_2 \in E(G_2)$ denote the two copies of the edge $e \in E(G)$ from the original graph $G$. While the restrictions of $\Phi$ to $V(G_1)$ and to $V(G_2)$ are injective functions, $\Phi$ need not be an injective function on its entire domain $V(G_1 \sqcup G_2)$ since it may assign the same label to some vertex of $G_1$ and some vertex of $G_2$. We can encode which vertices of $G_1 \sqcup G_2$ are assigned identical labels using a disassortative partition $\pi \in \calP_{\times}(G_1, G_2)$ (introduced in \Cref{def:quotient-graph}) obtained by grouping vertices assigned the same label into a single block of $\pi$. Now, we can sum over such ``partially injective'' labeling functions $\Phi: V(G_1 \sqcup G_2) \to [\dim]$ in two steps: 1) First, we sum over the associated disassortative partition $\pi \in \calP_{\times}(G_1, G_2)$. 2) Next, we sum over the distinct labels assigned to the blocks of $\pi$, represented using an injective labeling function $\phi: V((G_1 \sqcup G_2)_\pi) \hookrightarrow [\dim]$, where $(G_1 \cup G_2)_\pi$ denotes the $\pi$-quotient of $G_1 \sqcup G_2$. Hence, \looseness=-1
\begin{align*}
    \E [\grTr{G,\omega}{\rF_{1:k}}^2]&= \frac{1}{\dim^{\cc(G_1 \sqcup G_2)}}\sum_{\pi\in \calP_\times(G_1,G_2)} \E\Bigg[\sum_{\phi:V((G_1 \sqcup G_2)_\pi)\hookrightarrow[\dim]}\prod_{\substack{e\in E((G_1 \sqcup G_2)_\pi)\\\partial e=\{u,v\}}}\rF_{\omega(e)}[\phi(u),\phi(v)] \Bigg]\\
    &= \sum_{\pi\in \calP_\times(G,G')}\frac{\dim^{\cc((G_1 \sqcup G_2)_\pi)}}{\dim^{\cc(G_1 \sqcup G_2)}} \cdot \E \grTr{(G_1 \sqcup G_2)_\pi,\omega}{\rF_{1:k}} \hspace{1cm} \text{[by \Cref{def:scalar-graph-pol}]}.
\end{align*}
Next, we take $\dim \rightarrow \infty$ of both sides of the above equation. Note that:
\begin{itemize}
    \item \Cref{thm:traffic} guarantees that  $\lm\E\grTr{(G_1 \sqcup G_2)_\pi,\omega}{\rF_{1:k}}$ exists for each $\pi\in \calP_\times(G_1,G_2)$. 
    \item Since $(G_1 \sqcup G_2)_\pi$ is obtained by merging vertices of $G_1 \sqcup G_2$,  $\cc((G_1 \sqcup G_2)_\pi)\leq \cc(G_1 \sqcup G_2)$. Hence, $\lim_{\dim \rightarrow \infty} {\dim^{\cc((G_1 \sqcup G_2)_\pi)}}/{\dim^{\cc(G_1 \sqcup G_2)}} \in \{0,1\}$. In fact, since $ G_1$ and $G_2$ are two disjoint copies of $G$, any disassortative partition $\pi\in \calP_\times (G_1,G_2)$ that merges a vertex of $G_1$ with a vertex in $G_2$ decreases the number of connected components of $G_1 \sqcup G_2$ by at least one. Hence, $\lim_{\dim \rightarrow \infty} {\dim^{\cc((G_1 \sqcup G_2)_\pi)}}/{\dim^{\cc(G_1 \sqcup G_2)}}$ is nonzero only for the trivial partition which does not merge any vertices of $G_1 \sqcup G_2$. 
\end{itemize}  
Hence, we have:
\begin{align*}
    &\lm\E[\grTr{G,\omega}{\rF_{1:k}}^2]  = \lm\E\grTr{G_1\sqcup G_2,\omega}{\rF_{1:k}}\\
    &\explain{(a)}{=} \begin{cases}  m(\cutedges(G_1\sqcup G_2)) \cdot \frcum_{4}^{\frac{|\cutedges(G_1\sqcup G_2)|}{2}}(\mu) \cdot \prod_{\substack{C \in \cyc(G_1\sqcup G_2) \\ |C| \geq 3}} \frcum_{|C|}(\mu) & \text{if $G_1 \sqcup G_2$ is partial cactus} \\ 0 &\text{otherwise} \end{cases}\\
    &\explain{(b)}{=} \begin{cases}  \left(m(\cutedges(G)) \cdot \frcum_{4}^{\frac{|\cutedges(G)|}{2}}(\mu) \cdot \prod_{\substack{C \in \cyc(G) \\ |C| \geq 3}} \frcum_{|C|}(\mu) \right)^2 &: \text{if $G$ is partial cactus} \\ 0 &: \text{otherwise} \end{cases}\\
    &\explain{(a)}{=} (\lm\E\grTr{G,\omega}{\rF_{1:k}})^2,
\end{align*}
where the steps marked (a) follow from plugging in the explicit formulas for the limiting traffic distribution provided by \Cref{thm:traffic}, and step (b) holds by recalling that $G_1 \sqcup G_2$ represents the union of two disjoint copies of the graph $G$ and are a partial cactus if and only if $G$ is a partial cactus. Moreover, if $G$ is a partial cactus,
\begin{align*}
    |\cutedges(G_1\sqcup G_2)|=2|\cutedges(G)|,\quad m(\cutedges(G_1\sqcup G_2)) = m(\cutedges(G))^2, \quad \cyc(G_1\sqcup G_2)= \cyc(G_1)\cup \cyc(G_2).
\end{align*}
Hence,
\begin{align*}
    \lm \Var\grTr{G,\omega}{\rF_{1:k}}=\lm \E[(\grTr{G,\omega}{\rF_{1:k}})^2]-(\lm\E\grTr{G,\omega}{\rF_{1:k}})^2=0,
\end{align*}
as claimed. 

\subsubsection{Proof of \texorpdfstring{\Cref{cor:star-gauss-eq}}{cor:star-gauss-eq}}\label{app:cor-star-gauss-eq} Recall that our goal is to show the $\star$-equivalences:
\begin{align}
    (H_1\bullet(\rW), H_2 \bullet (\rW), f_3 \bullet(\rW, \rZ_{1:k}), \dotsc, f_k \bullet(\rW, \rZ_{1:k})) &\stareq (H_1 \bullet(\rW), H_1 \bullet(\rZ_2), \dotsc, H_1\bullet(\rZ_k)) \label{eq:star-eq-1} \\
    (H_1 \bullet(\rW), H_1 \bullet(\rZ_2), \dotsc, H_1\bullet(\rZ_k)) & \stareq (\rW, \rZ_2, \dotsc, \rZ_k). \label{eq:star-eq-2}
\end{align}
We show \eqref{eq:star-eq-1} and \eqref{eq:star-eq-2} in order. 

\paragraph{Proof of \eqref{eq:star-eq-1}.} Recalling the definition of $\star$-equivalence from \Cref{def:scalar-graph-pol}, proving \eqref{eq:star-eq-1} boils down to showing that for any even graph $G$ and any indexing function $\omega:E(G) \to [k]$, we have:
\begin{align}
    \lm \E \grTr{G,\omega}{H_1\bullet(\rW), H_2 \bullet (\rW), f_{3:k} \bullet(\rW, \rZ_{1:k}))} & = \lm \E \grTr{G,\omega}{H_1 \bullet(\rW), H_1 \bullet(\rZ_2), \dotsc, H_1\bullet(\rZ_k)}. \label{eq:rmt-cor-toshow1}
\end{align}
We start by applying \Cref{thm:traffic} to compute the LHS of the above display. Since $G$ is an even graph, by Veblen's theorem (see \Cref{fact:veblen}), its edges can be partitioned into disjoint cycles. In particular, the graph $G$ cannot have any cut edges, so \Cref{thm:traffic} gives:
\begin{align} \label{eq:star-eq-LHS}
    &\lm \E \grTr{G,\omega}{H_1\bullet(\rW), H_2 \bullet (\rW), f_3 \bullet(\rW, \rZ_{1:k}), \dotsc, f_k \bullet(\rW, \rZ_{1:k})}\\
    =&\begin{cases}
        0&\text{if $G$ is not a cactus}\\
        \Big(\prod_{\substack{C\in \cyc(G)\\|C|\geq 3}}\frcum_{|C|}(\mu)\ind\{\omega(e)=1\;\forall e\in C\}\Big)\Big(\prod_{\substack{C\in \cyc(G)\\|C|=2}}\ind\{\omega(e)=\omega(e')\;\forall e,e'\in C\}\Big)&\text{if $G$ is a cactus}
    \end{cases}. \nonumber
\end{align}
We next compute the RHS of \eqref{eq:rmt-cor-toshow1}, again using \Cref{thm:traffic}:
\begin{align}
    &\lm \E \grTr{G,\omega}{H_1 \bullet(\rW), H_1 \bullet(\rZ_2), \dotsc, H_1\bullet(\rZ_k)} \nonumber \\
    \explain{(a)}{=}&\lm \E \grTr{G,\kappa}{H_1 \bullet(\rW), H_2 \bullet(\rW), H_1 \bullet(\rZ_2), \dotsc, H_1\bullet(\rZ_k)},\quad \text{where } 
    \kappa(e)\bydef \begin{cases}
    \omega(e)&\text{if }\omega(e)=1\\
    \omega(e)+1&\text{if }\omega(e)>1
    \end{cases} \label{eq:def-tau} \\
    \explain{(b)}{=}&\begin{cases}
        0&\text{if $G$ is not a cactus}\\
        \Big(\prod_{\substack{C\in \cyc(G)\\|C|\geq 3}}\frcum_{|C|}(\mu)\ind\{\kappa(e)=1\;\forall e\in C\}\Big)\Big(\prod_{\substack{C\in \cyc(G)\\|C|=2}}\ind\{\kappa(e)=\kappa(e')\;\forall e,e'\in C\}\Big)&\text{if $G$ is a cactus}
    \end{cases} \nonumber \\
    \explain{(c)}{=}&\begin{cases}
        0&\text{if $G$ is not a cactus}\\
        \Big(\prod_{\substack{C\in \cyc(G)\\|C|\geq 3}}\frcum_{|C|}(\mu)\ind\{\omega(e)=1\;\forall e\in C\}\Big)\Big(\prod_{\substack{C\in \cyc(G)\\|C|=2}}\ind\{\omega(e)=\omega(e')\;\forall e,e'\in C\}\Big)&\text{if $G$ is a cactus}
    \end{cases}, \label{eq:star-eq-RHS}
\end{align}
where in step (a) we introduced the matrix $H_2\bullet(\rW)$ to satisfy the assumptions of \Cref{thm:traffic}, and step (b) holds by \Cref{thm:traffic}. In step (c), we recalled the definition of $\kappa$ from \eqref{eq:def-tau}. Comparing \eqref{eq:star-eq-LHS} and \eqref{eq:star-eq-RHS}, we find that the LHS and RHS of \eqref{eq:rmt-cor-toshow1} are indeed equal, which proves \eqref{eq:star-eq-1}.
\paragraph{Proof of \eqref{eq:star-eq-2}.} Next, we prove \eqref{eq:star-eq-2}, which is a consequence of the following perturbation bound for the limiting $\star$-distribution of a collection of random matrices.
\begin{lemma}\label{lem:pert-star-dist} Suppose that $(\rA_1, \rA_2, \dotsc, \rA_k)$ and $(\rE_1, \rE_2, \dotsc,  \rE_k)$ are two collections of symmetric $\dim \times \dim$ random matrices such that:
\begin{enumerate}
    \item  $(\rA_1, \dotsc, \rA_k)$ have a limiting $\star$-distribution and satisfy $\limsup_{\dim \rightarrow \infty} \E\|\rA_i\|^q < \infty$ for any $i \in [k], q \in \N$. 
    \item $(\rE_1, \dotsc, \rE_k)$ satisfy  $\lm\E\|\rE_i\|^q=0$ for any $i \in [k], q \in \N$. 
\end{enumerate}
Then, $(\rA_1 + \rE_1, \rA_2 + \rE_2, \dotsc, \rA_k + \rE_k) \stareq (\rA_1, \rA_2, \dotsc, \rA_k)$. 
\end{lemma}
\begin{proof} This perturbation bound is a simple consequence of a general bound on scalar graph polynomials due to \citet[Theorem 6]{mingo2012sharp}. A derivation is provided in the appendix (\Cref{sec:pert-star-dist-proof}).
\end{proof}
In light of this lemma, to prove \eqref{eq:star-eq-2}, we  write the RHS of \eqref{eq:star-eq-2} as:
\begin{align*}
    (\rW, \rZ_{2:k})  & = (H_1\bullet(\rW) + \rE_1, H_1 \bullet(\rZ_{2:k}) + \rE_{2:k}) \; \text{ where } \; \rE_i \bydef \begin{cases} \rW - H_1 \bullet(\rW) &: \text{if } i = 1 \\ \rZ_i - H_1 \bullet(\rZ_i) &: \text{if } i \geq 2 \end{cases} \\
    & \stareq (H_1\bullet(\rW), H_1 \bullet(\rZ_{2}), \dotsc,  H_1 \bullet(\rZ_{k})),
\end{align*}
where the $\star$-equivalence in the last step follows from \Cref{lem:pert-star-dist}, using the following concentration estimates to verify the requirements on the error terms $\rE_{1:k}$. 
\begin{claim} \label{claim:concentration} Let $\rW$ be a normalized rotationally invariant matrix, and let $\rZ \sim \GOE{\dim}$. Then, for any $q \in \N$,
\begin{align*}
    \limsup_{\dim \rightarrow \infty} \E \|H_1 \bullet(\rW)\|^q &< \infty, \; \lim_{\dim \rightarrow \infty} \E \|\rW - H_1 \bullet(\rW)\|^q = 0, \\  \limsup_{\dim \rightarrow \infty} \E \|H_1 \bullet(\rZ)\|^q &< \infty, \; \lim_{\dim \rightarrow \infty} \E \|\rZ - H_1 \bullet(\rZ)\|^q = 0.
\end{align*}
\end{claim}
\begin{proof} This claim follows from routine concentration arguments presented in the appendix (\Cref{sec:concentration-proof}). \looseness=-1
\end{proof}
This wraps up the proof of \Cref{cor:star-gauss-eq}. 
\subsubsection{Proof of \texorpdfstring{\Cref{cor:F-lim}}{cor:F-lim}} Recall that our goal is to compute $\lm \E \grTr{G,\omega}{\rF_{1:k}}$ for any even graph $G$ and any indexing function $\omega:E(G) \to [k]$, where $\rF_{1:k} \bydef f_{1:k} \bullet(\rW, \rZ),$ $\rW$ is a normalized rotationally invariant matrix, and $\rZ$ is an independent $\GOE{\dim}$ matrix. The basic idea will be to apply \Cref{thm:traffic}. Since $f_{1:k}$ need not satisfy the orthonormality requirements imposed in \Cref{thm:traffic}, we first orthogonalize the functions $H_1, H_2, f_{1:k}$ with respect to the inner product 
\begin{align*}
    \ip{h_1}{h_2} \bydef \E_{\rw,\rz \explain{i.i.d.}{\sim} \gauss{0}{1}}[h_1(\rw,\rz) h_2(\rw,\rz)] 
\end{align*}
using Gram-Schmidt orthogonalization to obtain orthonormal polynomial functions: 
\begin{align*}
    \hat{f}_1, \hat{f}_2,   \dotsc, \hat{f}_{\ell}:\R^2 \to \R \quad \text{with } \hat{f}_1(w,z) \bydef H_1(w), \; \hat{f}_2(w,z) \bydef H_2(w) \quad \forall \; w,z \; \in \; \R
\end{align*} with respect to the above inner product for some $\ell \leq k+2$. By construction, $(H_1, H_2, \hat{f}_{3:\ell})$ satisfy the orthonormality requirement imposed in \Cref{thm:traffic}. Moreover, we can decompose the original functions $f_{1:k}$ as a linear combination of these orthonormal functions:
\begin{align*}
    f_i(w,z) & = \sum_{t = 1}^{\ell} v_{i}[t] \cdot \hat{f}_t(w,z) \quad \forall \; w,z \in \R, \; i \in [k]
\end{align*}
for some coefficient vectors $\vv_{1:k} \in \R^{\ell}.$ Since we will find it useful later in the proof, we also record that the orthonormality of $H_1,H_2, \hat{f}_{3:\ell}$ ensures that:
\begin{align}\label{eq:rho-beta-v-def}
    \E[\rw f_i(\rw,\rz)] = \vv_i[1], \quad \E[f_i(\rw, \rz)f_j(\rw, \rz)] & = \ip{\vv_i}{\vv_j} \quad \forall \; i,j \in [k], \quad \text{where } {\rw,\rz \explain{i.i.d.}{\sim} \gauss{0}{1}}.
\end{align}

With this orthogonal decomposition and the shorthands $(\rH_1, \rH_2, \hat{\rF}_{3:\ell}) \bydef (H_1\bullet(\rW), H_2\bullet(\rW), \hat{f}_{3:\ell}\bullet(\rW,\rZ))$, we can now compute:
\begin{align}
    \E\grTr{G,\omega}{\rF_{1:k}} &=  \E\Bigg[\frac{1}{\dim^{\cc(G)}}\sum_{\phi: V(G) \hookrightarrow [\dim]} \prod_{ \substack{e \in E(G) \\ \partial e = \{u,v\}}} \Big(\vv_{\omega(e)}[1] \cdot \rH_1 + \vv_{\omega(e)}[2] \cdot \rH_2 + \sum_{t = 3}^\ell \vv_{\omega(e)}[t] \cdot \hat{\rF}_{t}\Big)[\phi(u), \phi(v)] \Bigg] \nonumber\\
    &=\sum_{\kappa:E(G)\rightarrow[\ell]}\alpha(\kappa) \cdot  \E \grTr{G,\kappa}{\rH_1,\rH_2,\hat{\rF}_{3:\ell}},   \quad \text{where } \alpha(\kappa) \bydef \prod_{e\in E(G)}\Bigg( \sum_{t=1}^{\ell} v_{\omega(e),t}  \cdot \ind_{\kappa(e)=t}\Bigg). \label{eq:kappa-fix}
\end{align}
Now, \Cref{thm:traffic} guarantees that $\E \grTr{G,\kappa}{\rH_1, \rH_2, \hat{\rF}_{3:\ell}}$ is asymptotically non-negligible only if $(G,\kappa)$ satisfy:
\begin{itemize}
    \item[(P1)] $G$ is a partial cactus. Since $G$ is assumed to be an even graph, it cannot have any cut edges;\footnote{This is a consequence of Veblen's theorem (\Cref{fact:veblen}), which states that the edges of an even graph can be partitioned into a union of disjoint cycles. In particular, $G$ cannot have any cut edges.} thus, it must be a cactus.  
    \item[(P2)] $\kappa(e) = 1$ for any edge $e$ which lies on a cycle of length $\geq 3$. 
    \item[(P3)] $\kappa(e_1) = \kappa(e_2)$ for any pair of edges $e_1,e_2$ which form a 2-cycle. 
\end{itemize}
When these requirements are met, 
\begin{align*}
    \lm \E \grTr{G,\kappa}{\rH_1,\rH_2,\hat{\rF}_{3:\ell}} & = \prod_{\substack{C \in \cyc(G) \\ |C| \geq 3}} \frcum_{|C|}(\mu). 
\end{align*}
Property (P1) above immediately guarantees that $\lm \E \grTr{G}{\rF} = 0$, unless $G$ is a cactus. Hence, in the remainder of the proof, we assume that $G$ is a cactus. Since Property (P2) constrains $\kappa$ to be $1$ on cycles of length $\geq 3$, the sum over $\kappa:E(G) \to [\ell]$ in \eqref{eq:kappa-fix} reduces to a sum over the $\kappa$ values on the set of 2-cycles of $G$: $\cyc_2(G) \bydef \{C \in \cyc(G): |C| = 2\}$. Hence, 
\begin{align*}
    &\lm\E\grTr{G,\omega}{\rF_{1:k}} =\Bigg(\prod_{\substack{C \in \cyc(G) \\ |C| \geq 3}}  \cdot \frcum_{|C|}(\mu) \cdot \prod_{e \in C}\vv_{\omega(e)}[1] \Bigg)  \sum_{\kappa:\cyc_2(G) \to [\ell]} \prod_{\substack{C \in \cyc_2(G) \\ C = \{e_1,e_2\}}} \Bigg(\sum_{t=1}^\ell \vv_{\omega(e_1)}[t] \vv_{\omega(e_2)}[t] \cdot \ind_{\kappa(C) = t}\Bigg) \\
    &\explain{}{=} \Bigg(\prod_{\substack{C\in \cyc(G)\\ |C|\geq 3}}\frcum_{|C|}(\mu)\cdot \prod_{e \in C}\vv_{\omega(e)}[1]\Bigg) \cdot \Bigg(\prod_{\substack{C\in \cyc(G)\\ C=\{e_1,e_2\}}}\ip{\vv_{\omega(e_1)}}{\vv_{\omega(e_2)}}\Bigg) \quad \quad \text{[by interchanging sum and product]}\\
    &\explain{\eqref{eq:rho-beta-v-def}}{=} \Bigg(\prod_{\substack{C\in \cyc(G)\\ |C|\geq 3}}\frcum_{|C|}(\mu)\cdot \prod_{e \in C}\E[\rw f_{\omega(e)}(\rw,\rz)]\Bigg) \cdot \Bigg(\prod_{\substack{C\in \cyc(G)\\ C=\{e_1,e_2\}}}\E[f_{\omega(e_1)}(\rw,\rz)f_{\omega(e_2)}(\rw,\rz)]\Bigg)\text{ with }\rw,\rz\explain{i.i.d.}{\sim}\gauss{0}{1}.
\end{align*}
This is exactly the formula claimed in \Cref{cor:F-lim}.
\subsection{Analysis of Matrix Graph Polynomials} \label{sec:mat-graph-proof}
We now present the proofs of our results on matrix graph polynomials: \Cref{thm:inner} and \Cref{thm:matrix-graph-poly}. 
\subsubsection{Proof of \texorpdfstring{\Cref{thm:inner}}{thm:inner}}
\begin{proof}[Proof of \Cref{thm:inner}.]
Recall that our goal is to compute the limiting correlation between the matrix graph polynomials $\grmat{G_1}{\rF_1},\grmat{G_2}{\rF_2}$ corresponding to two relevant bi-rooted graphs. The overall strategy will be to express $\ip{\grmat{G_1}{\rF_1}}{\grmat{G_2}{\rF_2}}$ in terms of the $\star$-distribution of $(\rF_1,\rF_2)$, which was characterized in \Cref{cor:F-lim}. Towards this goal, we recall the definition of matrix graph polynomials (Def. \ref{def:matrix-graph-poly}) and compute: \looseness=-1
\begin{align}
    &\frac{\langle \grmat{G_1}{\rF_1},\grmat{G_2}{\rF_2}\rangle}{\dim}=\frac{1}{\dim}\sum_{i\neq j} \sum_{\substack{\phi_1:V(G_1)\hookrightarrow[\dim]\\\phi_1(\grt_1(G_1))=i \notag\\
    \phi_1(\grt_2(G_1))=j}}\sum_{\substack{\phi_2:V(G_2)\hookrightarrow[\dim]\\\phi_2(\grt_1(G_2))=i\notag\\
    \phi_2(\grt_2(G_2))=j}}  \prod_{ \substack{e \in E(G_1) \\ \partial e = \{u,v\}}} \rF_1[\phi_1(u), \phi_1(v)]\prod_{ \substack{e \in E(G_2) \\ \partial e = \{u,v\}}} \rF_2[\phi_2(u), \phi_2(v)] \\
    &= \frac{1}{\dim}\sum_{\pi\in\calP_\times(G_1,G_2)}\sum_{\substack{\phi:V((G_1\cup G_2)_\pi)\hookrightarrow[\dim]}} \prod_{\substack{e\in E( (G_1\cup G_2)_\pi )\\\partial e=\{u,v\}}}\rF_{\omega(e)}[\phi(u),\phi(v)], \quad \text{where } \omega(e) \bydef \begin{cases} 1 &\text{if } e \in E(G_1) \\ 2 &\text{if } e \in E(G_2) \end{cases} , \label{eq:F}
\end{align}
where in the last step we observed that since $\phi_1,\phi_2$ are constrained to assign identical labels to the roots of $G_1, G_2$, the pair $(\phi_1,\phi_2)$ can be viewed as a labeling function $\Phi$ for the vertices of the graft $G_1 \cup G_2$ (\Cref{def:graph-union}). This labeling function need not be injective on $V(G_1 \cup G_2)$ since it may assign the same label to a vertex from $G_1$ and a vertex from $G_2$. Hence, we can identify $\Phi$ with a disassortative partition $\pi \in \calP_{\times}(G_1, G_2)$ (Def. \ref{def:quotient-graph}; obtained by placing vertices assigned the same label into the same block of $\pi$) and an injective labeling function $\phi$ on the $\pi$-quotient of $G_1 \cup G_2$. Hence, summing over $\Phi$ is equivalent to summing over $(\pi,\phi)$. These observations lead to the final formula in \eqref{eq:F}. Recalling the definition of scalar graph polynomials, we can rewrite the formula in \eqref{eq:F} as:
\begin{align}
    \lm \frac{\E\langle \grmat{G_1}{\rF_1},\grmat{G_2}{\rF_2}\rangle}{\dim} & = \sum_{\pi\in\calP_\times(G_1,G_2)} \lm \E \grTr{(G_1 \cup G_2)_\pi,\omega}{\rF_1, \rF_2}, \quad \text{where }  \omega(e) \bydef \begin{cases} 1 &\text{if } e \in E(G_1) \\ 2 &\text{if } e \in E(G_2) \end{cases}\nonumber \\
    & = \sum_{\pi\in\calP_\times(G_1,G_2)} \grmom{(G_1 \cup G_2)_\pi,\omega}{f_1, f_2}{\mu}, \label{eq:pre-correlation-formula}
\end{align}
where in the last step, we recalled from \Cref{cor:F-lim} that $\{\grmom{G,\omega}{f_1, f_2}{\mu}\}$ represent the limiting graphical moments of $(\rF_1, \rF_2)$. Moreover, \Cref{cor:F-lim} guarantees that $ \grmom{(G_1 \cup G_2)_\pi,\omega}{f_1, f_2}{\mu}$ is asymptotically non-negligible only when $(G_1 \cup G_2)_\pi$ is a cactus. In the following proposition, we characterize the triples $(G_1, G_2,\pi)$ that lead to a cactus quotient graph.  
\begin{proposition}\label{prop:cactus-graft} Let $G_1$ and $G_2$ be any two relevant bi-rooted graphs.  Let $H$ be a graph obtained by merging the vertices of the graft $G_1 \cup G_2$ according to a disassortative partition $\pi \in \calP_\times(G_1, G_2)$. Then, $H$ is a cactus if and only if $(G_1, G_2, \pi)$ satisfy the following requirements (see \Cref{fig:path-quotient}):
\begin{enumerate}[(a)]
    \item $G_1$ and $G_2$ are open cacti. 
    \item There exists a disassortative partition $\tau \in \calP_\times(\path(G_1), \path(G_2))$ for the graft $\path(G_1) \cup \path(G_2)$ such that:
    \begin{align} \label{eq:partial-cactus-pi}
        \pi & = \pi_\tau \bydef \tau \cup \left( \bigcup_{u \in V(G_1) \backslash V(\path(G_1))} \{u\} \right) \cup \left( \bigcup_{v \in V(G_2) \backslash V(\path(G_2))} \{v\} \right).
    \end{align}
    This means that $\pi$ merges the path vertices $V(\path_1(G) \cup \path_2(G))$ according to the disassortative partition $\tau$ and does not merge the remaining vertices with any other vertex. 
    \item The $\tau$-quotient graph of $\path(G_1) \cup \path(G_2)$ is a cactus. 
\end{enumerate}
If all of these requirements are met, then: 
\begin{align}\label{eq:open-cactus-cycle-partition}
\cyc(H) = \cyc(\cactus(G_1)) \cup \cyc(\cactus(G_2)) \cup \cyc((\path(G_1) \cup \path(G_2))_\tau).
\end{align}
\end{proposition}

\begin{figure}[htbp]
\centering
\selectcolormodel{rgb}

\definecolor{gBlue}{rgb}{0.1490,0.3294,0.4863}
\definecolor{gRed}{rgb}{0.9373,0.2784,0.4353}
\definecolor{gYellow}{rgb}{1.0000,0.8196,0.4000}

\def\panelStep{6.20}

\pgfmathsetlengthmacro{\graphUnit}{
  (0.84*\linewidth-30pt)/(2*\panelStep+3.30)
}

\begin{tikzpicture}[
  x=\graphUnit,y=\graphUnit,
  black,
  line width=1.15pt,
  line cap=round,
  line join=round,
  doublepath/.style={
    double=white,
    double distance=1.1pt,
    line width=.85pt
  },
  matching/.style={
    line width=.9pt,
    dash pattern=on 2pt off 2.3pt
  },
  dot/.style={
    circle,draw=none,fill=#1,
    inner sep=0pt,outer sep=0pt,
    minimum size=4.8pt
  },
  rim/.style={
    circle,draw=black,fill=white,
    line width=.77pt,
    inner sep=0pt,outer sep=0pt,
    minimum size=8.65pt
  },
  sideLabel/.style={
    font=\small,
    anchor=east,
    inner sep=0pt,
    xshift=-9pt
  },
  belowLabel/.style={
    font=\small,
    anchor=base,
    inner sep=0pt,
    yshift=-1pt
  }
]


\newcommand{\markRoot}[1]{%
  \node[rim] at (#1) {};
  \node[dot=black] at (#1) {};
}


\pgfmathsetmacro{\centerDist}{.5+1.25pt/\graphUnit}

\newcommand{\attachedCycles}[1]{%

  \path (U) ++({90+#1}:\centerDist) coordinate (P);
  \draw (P) circle[radius=.5];

  \path (P) ++(145:.5) coordinate (J)
        (P) ++(25:.5) coordinate (K);

  \draw (J) to[bend left=48] ++(135:.76)
            coordinate (H)
            to[bend left=48] (J);

  \path (F) ++({-90+#1}:\centerDist) coordinate (Z);
  \draw (Z) circle[radius=.5];

  \path (Z) ++({-30+#1}:.5) coordinate (X)
        (Z) ++({210+#1}:.5) coordinate (Y);

  \foreach \v in {J,K,H,X,Y}{
    \node[dot=black] at (\v) {};
  }
}


\foreach \k/\gap/\redMark/\blueMark/\yellowMark in
  {0/.55/black/black/black,1/0/gRed/gBlue/gYellow}{

  \begin{scope}[shift={({\k*\panelStep},0)}]

    \coordinate (L) at (-1.65,\gap);
    \coordinate (R) at ( 1.65,\gap);
    \coordinate (S) at (-1.65,-\gap);
    \coordinate (T) at ( 1.65,-\gap);

    \draw[doublepath]
      (L) to[bend left=41]
      coordinate[pos=.31] (U)
      coordinate[pos=.69] (V) (R);

    \draw[doublepath]
      (S) to[bend right=33]
      coordinate[pos=.25] (D)
      coordinate[pos=.50] (E)
      coordinate[pos=.75] (F) (T);

    \attachedCycles{16}

    \ifnum\k=0


      \node[sideLabel] at (L) {$G_1$};
      \node[sideLabel] at (S) {$G_2$};

      \markRoot{S}
      \markRoot{T}

    \else


      \draw[matching,gRed] (U) -- (D);
      \draw[matching,gBlue] (V) -- (F);

      \node[belowLabel] at (0,-1.93)
        {$G_1\cup G_2$};

    \fi

    \node[dot=\redMark] at (U) {};
    \node[dot=\redMark] at (D) {};
    \node[dot=\blueMark] at (V) {};
    \node[dot=\blueMark] at (F) {};
    \node[dot=\yellowMark] at (E) {};

    \markRoot{L}
    \markRoot{R}

  \end{scope}
}


\begin{scope}[shift={({2*\panelStep},0)}]

  \coordinate (L) at (-1.65,-.21);
  \coordinate (U) at (-0.68, .37);
  \coordinate (F) at ( 0.68,-.23);
  \coordinate (R) at ( 1.65, .35);

  \draw[doublepath]
    (L) to[bend left=25] (U)
        to[bend left=25] (L);

  \draw[doublepath]
    (U) to[bend left=22] (F)
        to[bend left=22]
        coordinate[midway] (E) (U);

  \draw[doublepath]
    (F) to[bend left=25] (R)
        to[bend left=25] (F);

  \attachedCycles{0}

  \node[dot=gRed] at (U) {};
  \node[dot=gYellow] at (E) {};
  \node[dot=gBlue] at (F) {};

  \markRoot{L}
  \markRoot{R}

  \node[belowLabel] at (0,-1.93)
    {$(G_1\cup G_2)_\pi$};

\end{scope}

\end{tikzpicture}

\caption{Left: two open cacti $G_1,G_2,$ with $\path(G_1),\path(G_2),$ respectively, represented in double lines. The roots of $G_1,G_2$ are marked with $\fatodot$. Middle: $G_1 \cup G_2$, the graft of $G_1,G_2$ and a disassortative partition $\pi$ which satisfies the requirement \eqref{eq:partial-cactus-pi} in \Cref{prop:cactus-graft}. The vertices in the same block of $\pi$ are connected by a dash line and have the same (non-black) color. The remaining black vertices are not merged with any other vertices.  Right: disassortative quotient graph of $G_1\cup G_2,$  corresponding to $\pi$.  }\label{fig:path-quotient}
\end{figure}
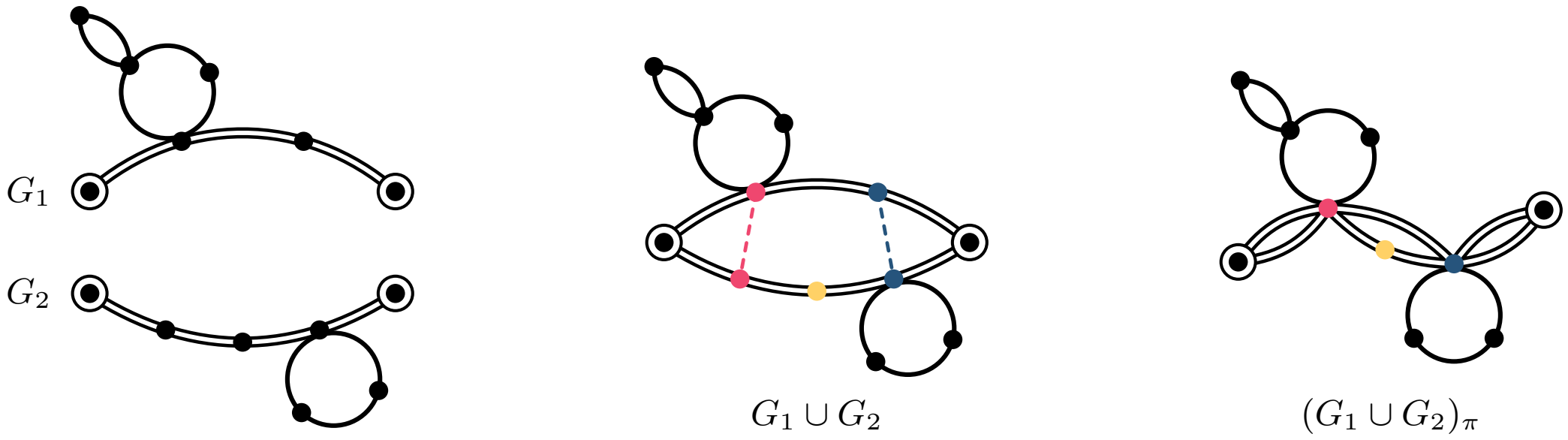
    
From \eqref{eq:pre-correlation-formula} and the above proposition, we can immediately deduce that the limiting correlation between $\grmat{G_1}{\rF_1}, \grmat{G_2}{\rF_2}$ is zero if either $G_1$ or $G_2$ is not an open cactus. Hence, in the remainder of the proof we focus on the case when both $G_1$ and $ G_2$ are open cacti. In this case, we use the characterization of $\pi$ in \eqref{eq:partial-cactus-pi} to simplify the correlation formula in \eqref{eq:pre-correlation-formula} to:
\begin{align} \label{eq:pre-correlation-formula-2}
    \lm \frac{\E\langle \grmat{G_1}{\rF_1},\grmat{G_2}{\rF_2}\rangle}{\dim} & = \sum_{\substack{\tau\in\calP_\times(P_1,P_2) \\ (P_1 \cup P_2)_\tau \text{ is cactus}}} \grmom{(G_1 \cup G_2)_{\pi_\tau},\omega}{f_1, f_2}{\mu} \; \text{ where } (P_1,P_2) \bydef (\path(G_1),\path(G_2)).
\end{align}
To finish the proof, we obtain a simplified formula for $\grmom{(G_1 \cup G_2)_{\pi_\tau},\omega}{f_1, f_2}{\mu}$ using $K_1, K_2$ as convenient shorthands to denote the cactus subgraphs of $G_1,G_2$:
\begin{align} \label{eq:graph-mom-simplified}
    \grmom{(G_1 \cup G_2)_{\pi_\tau},\omega}{f_1, f_2}{\mu} &\explain{(a)}{=} \prod_{C \in \cyc((G_1 \cup G_2)_{\pi_\tau})} \grmom{C,\omega}{f_1,f_2}{\mu} \nonumber \\ & \explain{(b)}{=} \left( \prod_{C \in \cyc(K_1)} \grmom{C}{f_1}{\mu} \right) \cdot \left( \prod_{C \in \cyc(K_2)} \grmom{C}{f_2}{\mu} \right) \cdot \left( \prod_{C \in \cyc((P_1 \cup P_2)_\tau)} \grmom{C,\omega}{f_1,f_2}{\mu}\right) \nonumber \\ & \explain{(a)}{=} \grmom{K_1}{f_1}{\mu} \cdot \grmom{K_2}{f_2}{\mu} \cdot \grmom{(P_1 \cup P_2)_{\tau},\omega}{f_1, f_2}{\mu},
\end{align}
where in the steps marked (a), we recalled the formula for the limiting graphical moments provided by \Cref{cor:F-lim} and in step (b), we used the partition of $\cyc((G_1 \cup G_2)_{\pi_\tau})$ provided in \eqref{eq:open-cactus-cycle-partition}. Combining \eqref{eq:graph-mom-simplified} and \eqref{eq:pre-correlation-formula-2} immediately gives the correlation formula claimed in \Cref{thm:inner}:
\begin{align*}
    \lm \frac{\E\langle \grmat{G_1}{\rF_1},\grmat{G_2}{\rF_2}\rangle}{\dim} & = \grmom{K_1}{f_1}{\mu} \cdot \grmom{K_2}{f_2}{\mu} \cdot \sum_{\substack{\tau\in\calP_\times(P_1,P_2)}}\grmom{(P_1 \cup P_2)_{\tau},\omega}{f_1, f_2}{\mu}.
\end{align*}
\end{proof}

\subsubsection{Proof of \texorpdfstring{\Cref{thm:matrix-graph-poly}}{thm:matrix-graph-poly}} Recall that given bi-rooted paths $G_1,G_2, \dotsc, G_k$ of length $\geq 2$, our goal is to characterize the limiting entry distribution of:
\begin{align*}
    (\rW, \rZ, \rG_1, \dotsc, \rG_k), \quad \text{where } (\rG_1, \dotsc, \rG_{k}) \bydef (\grmat{G_1}{\rF}, \dotsc, \grmat{G_k}{\rF}).
\end{align*}
In the above display, $\rW$ is a normalized rotationally invariant matrix, $\rZ$ is an independent $\GOE{\dim}$ matrix, and $\rF \bydef f\bullet(\rW,\rZ)$. Specifically, we would like to show that:
\begin{align} \label{eq:entry-dist-goal}
    (\rW, \rZ, \rG_1, \dotsc, \rG_k) \momc (\rw, \rz, \rg_1, \dotsc, \rg_k)
\end{align}
for a collection of centered Gaussian random variables $(\rw, \rz, \rg_{1:k})$ with $\rw,\rz \explain{i.i.d.}{\sim} \gauss{0}{1}$ and $\rz \indep (\rw,\rg_{1:k})$. We divide the proof into several steps.

\begin{figure}[htbp]
\centering
\selectcolormodel{rgb}

\definecolor{gBlue}{rgb}{0.1490,0.3294,0.4863}
\definecolor{gRed}{rgb}{0.9373,0.2784,0.4353}
\definecolor{gYellow}{rgb}{1.0000,0.8196,0.4000}
\definecolor{gPurple}{rgb}{0.5765,0.5059,1.0000}
\definecolor{gTeal}{rgb}{0.0235,0.8392,0.6275}
\definecolor{gOrange}{RGB}{255,130,73}

\def\panelStep{5.70}

\pgfmathsetlengthmacro{\graphUnit}{
  (.96*\linewidth-32pt)/(2*\panelStep+4.20)
}

\begin{tikzpicture}[
  x=\graphUnit,
  y=\graphUnit,
  black,
  line width=1.1pt,
  line cap=round,
  line join=round,
  dot/.style={
    circle,
    fill=#1,
    draw=none,
    inner sep=0pt,
    outer sep=0pt,
    minimum size=4.7pt
  },
  rim/.style={
    circle,
    draw=black,
    fill=white,
    line width=.77pt,
    inner sep=0pt,
    outer sep=0pt,
    minimum size=8.65pt
  },
  matching/.style={
    line width=.84pt,
    dash pattern=on 1.4pt off 1.85pt
  }
]

\foreach \k in {0,1,2}{

  \begin{scope}[shift={({\k*\panelStep},0)}]

    \coordinate (L) at (-2,0);
    \coordinate (R) at ( 2,0);

    \ifnum\k<2

      \draw (L) arc (195:-15:{2/sin(105)})
        coordinate[midway] (T);

    \else

      \path (L) arc (195:-15:{2/sin(105)})
        coordinate[midway] (T);

    \fi

    \ifnum\k<2

      \draw (L) arc (174:6:{2/sin(84)})
        coordinate[midway] (S);

      \draw (L) arc (150:30:{2/sin(60)})
        coordinate[pos=.18] (P)
        coordinate[pos=.36] (A)
        coordinate[pos=.64] (B)
        coordinate[pos=.82] (Q);

      \draw (L) arc (120:60:4)
        coordinate[pos=.34] (C)
        coordinate[midway] (Y)
        coordinate[pos=.66] (D);

    \else

      \pgfmathsetmacro{\halfSpan}{2/(1+sqrt(2))}
      \pgfmathsetmacro{\cycleR}{2-\halfSpan}

      \coordinate (A) at (-\halfSpan,\cycleR);
      \coordinate (B) at ( \halfSpan,\cycleR);

      \draw (L) arc (180:90:\cycleR)
        coordinate[midway] (P);

      \draw (L) arc (270:360:\cycleR);

      \draw (A) arc (135:45:\cycleR);

      \draw (A) arc (225:315:\cycleR)
        coordinate[midway] (Y);

      \draw (B) arc (90:0:\cycleR)
        coordinate[midway] (Q);

      \draw (B) arc (180:270:\cycleR);

    \fi

    \ifnum\k=0

      \def\labelX{-0.38}

      \begin{scope}[every node/.style={
        font=\scriptsize,
        inner sep=0pt,
        outer sep=0pt
      }]

        \foreach \i/\ang/\gap in {
          1/105/2.35,
          2/84/2.35,
          3/60/2.2,
          4/30/1.9,
          5/30/1.9,
          6/58/2.3,
          7/83/2.35
        }{

          \pgfmathsetmacro{\pathRadius}{
            2/sin(\ang)
          }

          \pgfmathsetmacro{\labelY}{
            sqrt(\pathRadius^2-(\labelX)^2)
            -\pathRadius*cos(\ang)
          }

          \ifnum\i<5

            \node[above=\gap pt]
              at (\labelX,\labelY) {$P_{\i}$};

          \else

            \node[below=\gap pt]
              at (\labelX,-\labelY) {$P_{\i}$};

          \fi

        }

      \end{scope}

    \fi

    \ifnum\k=1

      \draw[matching,gRed]
        (A) -- (C);

      \draw[matching,gTeal]
        (B) -- (D);

      \draw[matching,gOrange]
        (T) -- (S);

    \fi

    \node[dot=gPurple] at (P) {};
    \node[dot=gBlue]   at (Q) {};
    \node[dot=gYellow] at (Y) {};
    \node[dot=gRed]    at (A) {};
    \node[dot=gTeal]   at (B) {};
    \node[dot=gOrange] at (T) {};

    \ifnum\k<2

      \node[dot=gRed]    at (C) {};
      \node[dot=gTeal]   at (D) {};
      \node[dot=gOrange] at (S) {};

    \fi

    \draw (L) arc (240:300:4)
      node[pos=1/3,dot=black] {}
      node[pos=2/3,dot=black] {};

    \draw (L) arc (212:328:{2/sin(58)})
      node[pos=.25,dot=black] {}
      node[midway,dot=black] {}
      node[pos=.75,dot=black] {};

    \draw (L) arc (187:353:{2/sin(83)})
      node[
        pos=.62,
        above=2.9pt,
        inner sep=0pt,
        outer sep=0pt,
        font=\small
      ] {$e_{\bullet}$};

    \foreach \v in {L,R}{

      \node[rim] at (\v) {};
      \node[dot=black] at (\v) {};

    }

  \end{scope}

}

\end{tikzpicture}
\caption{Illustrations of $M$ (left), $\pi$ (middle), and $H$ (right) which saturate the Euler number bound in \Cref{prop:mixed-Hermite-monomial}. In the middle panel, the vertices of the same (non-black) color belong to the same block in the disassortative partition $\pi$ and are connected by a dashed line. The roots are marked with $\fatodot$.}\label{fig:mellon}
\end{figure}
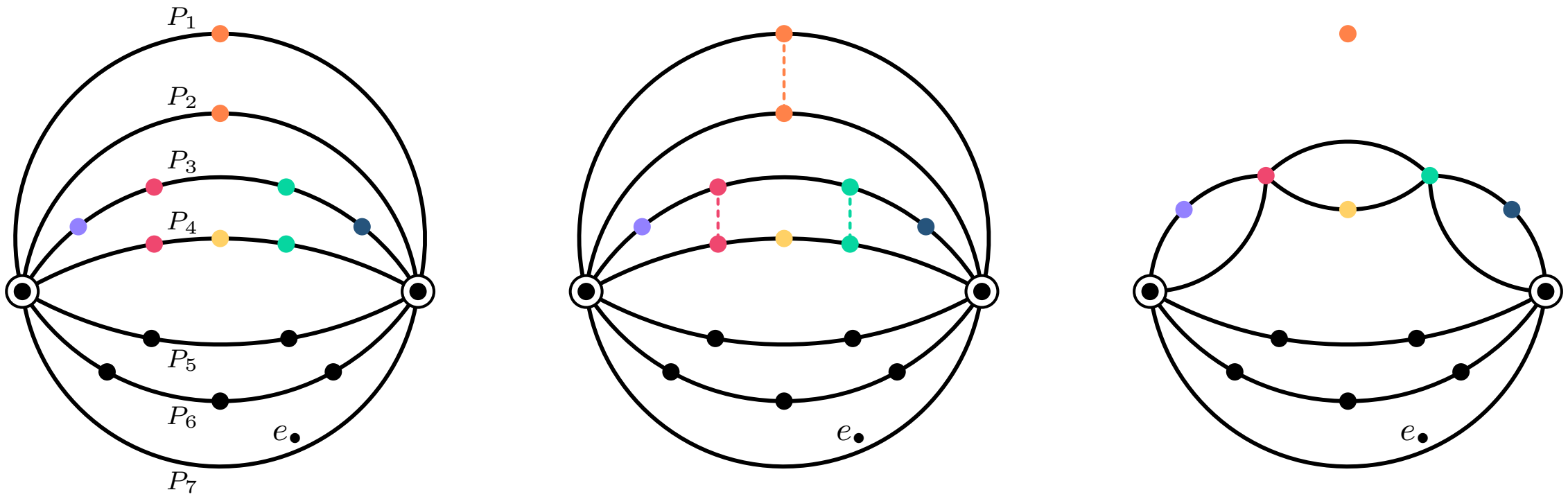

\paragraph{Step 1: A Simplification.} We first observe that it is enough to show the simpler result:
\begin{align} \label{eq:simpler-entry-dist}
    (\rW, \rG_1, \dotsc, \rG_k) \momc (\rw, \rg_1, \dotsc, \rg_{k}).
\end{align}
If we take \eqref{eq:simpler-entry-dist} for granted, \eqref{eq:entry-dist-goal} follows as an immediate corollary. Indeed, for any polynomial test function $h:\R^{k+2} \to \R,$ we have:
\begin{align*}
    \frac{1}{\dim(\dim-1)}\sum_{i\neq j} \E h(\sqrt{\dim}\rW[i,j],\sqrt{\dim}\rZ[i,j], \sqrt{\dim}\rG_{1:k}[i,j])
    &\explain{(a)}{=} \frac{1}{\dim(\dim-1)}\sum_{i\neq j} \E \bar{h}(\sqrt{\dim}\rW[i,j], \sqrt{\dim}\rG_{1:k}[i,j]) \\
    & \explain{(b)}{\rightarrow} \E \bar{h}(\rw,\rg_{1}, \dotsc, \rg_k) \explain{(c)}{=} \E h(\rw, \rz, \rg_{1}, \dotsc, \rg_k)
\end{align*}
where in step (a), we exploited the independence between $\rZ[i,j]$ and $(\rW[i,j], \rG_{1:k}[i,j])$ to take the expectation with respect to $\rZ[i,j]$ first and defined $\bar{h}(w,a_1,\dotsc,a_k)=\E_{\rz\sim \gauss{0}{1}} h(w,\rz,a_1,\dotsc,a_k)$. This independence crucially relies on the fact that the matrix graph polynomials were defined using injective labeling functions. In step (b), we exploited the assumed moment convergence in \eqref{eq:simpler-entry-dist}, and in step (c), we recalled the definition of $\overline{h}$. This proves that \eqref{eq:entry-dist-goal} is an immediate consequence of \eqref{eq:simpler-entry-dist}. The remainder of the proof is devoted to proving \eqref{eq:simpler-entry-dist} using the following variant of the moment method. 
\begin{lemma}\label{lem:mixed-Hermite-monomial} Let $(\rW,\rG_1, \rG_2, \dotsc, \rG_{k})$ be a collection of $\dim \times \dim$ random matrices. Assume that the diagonal entries of $\rG_1, \dotsc, \rG_k$ are zero. Suppose that for any $m,n \in \N_0$ and any $\ell_1, \ell_2, \dotsc, \ell_m \in [k]$, we have:
\begin{align*}
    &\lim_{\dim \rightarrow \infty} \E\left[\frac{1}{\dim(\dim-1)} \sum_{i \neq j} H_n(\sqrt{\dim} \rW[i,j]) \cdot \prod_{a = 1}^m \sqrt{\dim} \rG_{\ell_a}[i,j]  \right]  \\& \hspace{5cm}= \sqrt{n!} \cdot \lim_{\dim \rightarrow \infty} \sum_{\substack{S \subset [m] \\ |S| = m-n}} \sum_{\tau \in \calP_2(S)} \left( \prod_{\{a,b\} \in \tau} \frac{\E\ip{\rG_{\ell_a}}{\rG_{\ell_b}}}{\dim} \right) \cdot \left( \prod_{a \in S^c} \frac{\E\ip{\rG_{\ell_a}}{\rW}}{\dim} \right),
\end{align*}
where $\calP_2(S)$ denotes the set of all pairings of the set $S$ (partitions where each block has cardinality $2$). Then, $(\rW, \rG_1, \dotsc, \rG_k) \momc (\rw, \rg_1, \dotsc, \rg_k),$ where $(\rw, \rg_1, \dotsc, \rg_k)$ is a collection of centered Gaussian random variables. 
\end{lemma}
\begin{proof} The proof is a simple consequence of the following property of Hermite polynomials and a collection of centered Gaussian random variables $(\rw,\rg_{1:k})$ with $\rw \sim \gauss{0}{1}$:
\begin{align*}
    \E \left[ H_n(\rw) \cdot \rg_{\ell_1} \cdot \rg_{\ell_2} \dotsb \rg_{\ell_m} \right] & = \sqrt{n!}\sum_{\substack{S \subset [m] \\ |S| = m-n}} \sum_{\tau \in \calP_2(S)} \left(\prod_{\{a,b\} \in \tau} \E[\rg_{\ell_a} \rg_{\ell_b}] \right) \cdot \left( \prod_{a \in S^c} \E[\rw \rg_{\ell_a}] \right) \; \forall \; n,m \in \N_0, \; \ell_{1:m} \in [k].
\end{align*}
This can be viewed as a generalization of  Wick's or Isserlis's formula (which corresponds to the case $n=0$). Such identities are well-known in the literature (see, e.g., \citep{janson1997gaussian,jones2024fourier,gorini2026universality}). We provide a self-contained proof of this identity and use it to prove the claimed lemma in the appendix (\Cref{sec:mixed-Hermite-monomial}). 
\end{proof}
Thanks to this lemma, the proof boils down to verifying that for any $m,n \in \N_0$ and any $\ell_{1:m} \in [k]$:
\begin{align}
       &\lim_{\dim \rightarrow \infty} \E\left[\frac{1}{\dim(\dim-1)} \sum_{i \neq j} H_n(\sqrt{\dim} \rW[i,j]) \cdot \prod_{a = 1}^m \sqrt{\dim} \rP_{a}[i,j]  \right] = \label{eq:main-id} 
       \\&  \sqrt{n!}  \lim_{\dim \rightarrow \infty} \sum_{\substack{S \subset [m] \\ |S| = m-n}} \sum_{\tau \in \calP_2(S)} \left( \prod_{\{a,b\} \in \tau} \frac{\E\ip{\rP_{a}}{\rP_{b}}}{\dim} \right)  \left( \prod_{a \in S^c} \frac{\E\ip{\rP_{a}}{\rW}}{\dim} \right), \; \text{ where } \; (\rP_1, \dotsc, \rP_m) \bydef (\rG_{\ell_1}, \dotsc, \rG_{\ell_m}). \nonumber
\end{align}
\paragraph{Step 2: Reduction to Scalar Graph Polynomials.} The rest of the proof is devoted to proving \eqref{eq:main-id} when $n \geq 1$, and the case $n = 0$ follows from analogous arguments. Our strategy will be to express the LHS of \eqref{eq:main-id} in terms of scalar graph polynomials and use \Cref{prop:key-estimate} to analyze them. To this end, we recall that $(\rP_{1}, \dotsc, \rP_m)$ represent the matrix graph polynomials in $\rF$ corresponding to bi-rooted paths $(P_1, \dotsc, P_m) \bydef (G_{\ell_1}, \dotsc, G_{\ell_m})$. We will also find it helpful to view the matrix $H_n \bullet(\rW)$ which appears on the LHS of \eqref{eq:main-id} as a matrix graph polynomial corresponding to a trivial bi-rooted path $P_{m+1}$ consisting of a single edge connecting the two root vertices, which we denote as $e_{\bullet}$. Then, for any $i \neq j$:
\begin{align}
    &H_n\bullet(\rW)[i,j]\prod_{a = 1}^m \rP_a[i,j] \nonumber \\&\explain{(a)}{=}\sum_{\substack{\phi_1:V(P_1 )\hookrightarrow[\dim]\\\phi_1(\grt_1(P_1 ))=i\\\phi_1(\grt_2(P_1 ))=j}}\cdots \sum_{\substack{\phi_m:V(P_m )\hookrightarrow[\dim]\\\phi_m(\grt_1(P_m ))=i\\\phi_m(\grt_2(P_m ))=j}} H_n\bullet(\rW)[i,j]\Bigg(\prod_{\substack{e\in E(P_1 )\\\partial e= \{u,v\}}}\rF[\phi_1(u),\phi_1(v)]\Bigg)\cdots \Bigg(\prod_{\substack{e\in E(P_m)\\\partial e= \{u,v\}}}\rF[\phi_m(u),\phi_m(v)]\Bigg)\notag\\
    &\explain{(b)}{=}\sum_{\pi\in \calP_\times(P_{1:m+1})}\sum_{\substack{\phi:V(M_\pi )\hookrightarrow[\dim]\\\phi(\grt_1(M_\pi ))=i\\\phi(\grt_2(M_\pi ))=j}}H_n\bullet(\rW)[i,j] \prod_{\substack{e\in E(M_\pi )\backslash\{e_{\bullet}\}\\\partial e= \{u,v\}}}\rF[\phi(u),\phi(v)]\;\text{ where }M\bydef P_1\cup P_2\cup \dotsb \cup P_{m+1}\label{eq:prod-F},
\end{align}
where in step (a) we used the definition of matrix graph polynomials (Def. \ref{def:matrix-graph-poly}). To obtain the equality (b), we introduced a disassortative partition $\pi$ to account for overlaps between the labeling functions $\phi_{1:m}$ and used $M$ to denote the ``melon'' graph obtained by grafting the paths $P_{1:m+1}$ at their roots. Plugging this formula into the LHS of \eqref{eq:main-id} gives:
\begin{align}
    &\frac{1}{\dim(\dim-1)} \sum_{i \neq j} \E\left[ H_n(\sqrt{\dim} \rW[i,j]) \cdot \prod_{a = 1}^m \sqrt{\dim} \rP_{a}[i,j] \right] 
    \nonumber \\&\explain{(a)}{=} 
     \frac{\dim^{\frac{m}{2}}}{\dim(\dim-1)}\sum_{\pi\in \calP_\times(P_{1:m+1})}\sum_{\substack{\phi:V(M_\pi )\hookrightarrow[\dim]}} \E\Bigg[H_n(\sqrt{\dim} \rW[\phi(\grt_1),\phi(\grt_2)])\prod_{\substack{e\in E(M_\pi )\backslash\{e_{\bullet}\}\\\partial e= \{u,v\}}}\rF[\phi(u),\phi(v)] \Bigg]\notag\\
    &\explain{(b)}{=}\frac{\dim^{\frac{m+3}{2}}}{\dim(\dim-1)}\sum_{\pi\in \calP_\times(P_{1:m+1})}\E\grTr{M_\pi, \delta}{H_n\bullet(\rW),\rF},\quad\text{where }\delta(e)\bydef\begin{cases}
        1&\text{if }e=e_{\bullet}\\
        2&\text{if }e\in E(M_\pi)\backslash\{e_{\bullet}\}
    \end{cases}.\label{eq:HF}
\end{align}
Step (a) in the above display uses $\grt_1,\grt_2$ as shorthand notations to denote the roots of $M_\pi$, and step (b) follows from recalling the definition of scalar graph polynomials (Def. \ref{def:scalar-graph-pol}). To conclude this step, we apply \Cref{prop:key-estimate}(a) to express the expectations $\E\grTr{M_\pi, \omega}{H_n\bullet(\rW),\rF}$ in terms of traffic distribution of the Hermite matrices $H_{1:D}\bullet(\rW),$ where $D\bydef(|E(M_\pi)|-1)\cdot\mathrm{deg}(f)+n$ is the maximum degree needed for our calculation:
\begin{align}
    &\frac{1}{\dim(\dim-1)} \sum_{i \neq j} \E\Bigg[H_n(\sqrt{\dim} \rW[i,j]) \cdot \prod_{a = 1}^m \sqrt{\dim}\rF_a [i,j]  \Bigg]
    \explain{\eqref{eq:HF}}{=}\frac{\dim^{\frac{m+3}{2}}}{\dim(\dim-1)}\sum_{\pi\in \calP_\times(P_{1:m}+1)}\E\grTr{M_\pi, \delta}{H_n\bullet(\rW),\rF}\notag\\
    =& \sum_{\pi\in \calP_\times(P_{1:m+1})}\sum_{M_{\pi,1}\subset_r H\subset_r M_{\pi,\s}}\sum_{\substack{\omega:E(H)\rightarrow[D]\\ \omega(e_{\bullet}) = n}}\alpha(H, \omega)\cdot \underbrace{\frac{\dim^{\frac{m+1}{2}}}{\dim^2}\cdot \frac{\dim^{\cc(H)+\frac{|E(H)|}{2}}}{\dim^{\frac{|E(M_\pi)|}{2}}}\cdot \E \grTr{H,\omega}{H_{1:D}\bullet(\rW)}}_{\bydef T_{\dim}(\pi, H,\omega)},\label{eq:Hermite_H}
\end{align}
where we recall that $M_{\pi,\s}$ denotes the simplification of $M_\pi$ and $M_{\pi,1}$ is the multiplicity-1 restriction of $M_\pi$ (Def.\ref{def:simplification}),  and the coefficients $\alpha(H,\omega)$ were defined as:
\begin{multline}\label{eq:alpha-Hkappa}
    \alpha(H,\omega)\bydef \Bigg(\prod_{e\in E(H)\backslash\{e_{\bullet}\}}\E\Big[f(\rw,\rz)^{\mult{M_{\pi}}{e}} \cdot H_{\omega(e)}(\rw)\Big]\Bigg)
    \cdot \Bigg(\prod_{e\in E(M_{\pi,\s})\cap E(H)^c}\E\Big[f(\rw,\rz)^{\mult{M_{\pi}}{e}}\Big]\Bigg).
\end{multline}
In the above display, $\rw,\rz \explain{i.i.d}{\sim} \gauss{0}{1}$.
\paragraph{Step 3: Identifying Leading Order Terms.} Next, we identify configurations $(\pi, H, \omega)$ which make a leading order contribution to the sum in \eqref{eq:Hermite_H}. This requires us to estimate $T_\dim(\pi, H,\omega)$, which can be done by exploiting the estimate on the expected scalar graph polynomials from \Cref{prop:key-estimate}(c):
\begin{align}
    T_{\dim}(\pi,H,\omega)&\bydef\frac{\dim^{\frac{m+1}{2}}}{\dim^2}\cdot \frac{\dim^{\cc(H)+\frac{|E(H)|}{2}}}{\dim^{\frac{|E(M_\pi)|}{2}}}\cdot \E \grTr{H,\omega}{H_{1:D}\bullet(\rW)} \lesssim\frac{\dim^{\frac{m+1}{2}}}{\dim^2}\cdot \frac{\dim^{|V(H)| + \eulnum{H,\omega}}}{\dim^{\frac{\|\omega\|+|E(M_\pi)|}{2}}}\quad\text{[by Prop. \ref{prop:key-estimate}(c)]}.
\end{align}
To proceed, we rely on the following Euler number bound, whose proof is deferred to the appendix (\Cref{sec:melon-graph-proof}). This bound immediately guarantees that the estimate in the RHS above is $O(1)$.  \looseness=-1
\begin{proposition}\label{prop:mixed-Hermite-monomial} Let $P_1, P_2, \dotsc, P_{m+1}$ be a collection of bi-rooted paths such that the paths $P_1, P_2, \dotsc, P_m$ have length $|E(P_i)| \geq 2$ for all $i \in [m]$. Let $M_\pi$ be the quotient graph obtained by merging the vertices of the graph $M \bydef P_1 \cup P_2 \cup \dotsb \cup P_{m+1}$ according to a disassortative partition $\pi \in \calP_\times(P_1, \dotsc, P_{m+1})$. Let $M_{\pi,s}$ denote the simplification of $M_\pi$ and $M_{\pi,1}$ denote the multiplicity-$1$ restriction of $M_{\pi}$.  Then, for any graph $H$ which satisfies $M_{\pi,1} \subset_r H \subset_r M_{\pi,s}$, any indexing function $\omega: E(H) \to \N$, and any Euler decomposition $\calK$ of $(H,\omega)$, we have:
\begin{align} \label{eq:melon-eulernum}
    |\calK| & \leq \frac{|E(M_\pi)| + \|\omega\|}{2} - |V(H)| - \frac{m+1}{2} + 2.
\end{align}
Moreover, if $P_{m+1}$ is a path of length-$1$ with a single edge $e_{\bullet}$ connecting the two roots,\footnote{If $P_{m+1}$ is a path of length $\geq 2$, then  $(\pi, H,\omega, \calK)$ saturate the bound in \eqref{eq:melon-eulernum} if and only if the requirements (a-e) in \Cref{prop:mixed-Hermite-monomial} are satisfied with $S = [m+1]$. That is, there are no unpaired paths. This can be used to verify \eqref{eq:main-id} for the case $n = 0$ (which we omit to avoid analogous arguments). } then $(\pi, H,\omega, \calK)$ saturate the bound in \eqref{eq:melon-eulernum} if and only if (see \Cref{fig:mellon} for an illustration):
    \begin{enumerate}[(a)]
               \item There exists a subset $S \subset [m]$ of cardinality $|S| = m - \omega(e_{\bullet})$, a pairing $\tau \in \calP_2(S)$, and a collection of disassortative partitions $\calT = \{\tau_{ab} \in \calP_\times(P_a, P_b) \text{ for each pair } \{a,b\} \in \tau \}$ such that:
        \begin{align*}
            \pi & = \Pi_{\calT} \quad \text{where} \quad \Pi_{\calT} \bydef \left( \bigcup_{\{a,b\} \in \tau} \tau_{ab} \right) \cup \bigcup_{a \in S^c} \bigcup_{\substack{v \in V(P_a)}} \{v\}.
        \end{align*}
        That is, for each pair $\{a,b\} \in \tau$, $\pi$ merges the vertices of $V(P_a \cup P_b)$ according to the disassortative partition $\tau_{ab}$, while the vertices of the unpaired paths $\{P_a: a \in S^c\}$ are not merged with any other vertex. 
        \item For each pair $\{a,b\} \in \tau$, the $\tau_{ab}$-quotient of $P_a \cup P_b$ is a cactus. 
        \item Each edge $e \in E(M_\pi)$ has multiplicity $\mult{M_\pi}{e} \in \{1,2\}$ and the restriction $H$ consists of all multiplicity-$1$ edges of $M_\pi$. That is, $E(H) = \{e \in E(M_\pi): \mult{M_\pi}{e} = 1 \}$. 
        \item The indexing function $\omega$ satisfies $\omega(e) = 1$ for all $e \in E(H)$, $e \neq e_{\bullet}$.
        \item $\calK$ is a complete Euler decomposition of $(H,\omega)$ and is given by:
        \begin{align*}
            \calK & = \calK_{\calT} \text{ where } \calK_{\calT} \bydef \{\ind_C: C \in \cyc((P_a \cup P_b)_{\tau_{ab}}), |C| \geq 3, \{a,b\} \in \tau\} \cup \{\ind_{E(P_a) \cup \{e_{\bullet}\}}: a \in S^c\}.
        \end{align*}
    \end{enumerate}
\end{proposition}
\paragraph{Step 4: Analysis of Leading-Order Terms.} Now that we have identified the leading-order terms in \eqref{eq:Hermite_H}, we analyze their contributions. \Cref{prop:mixed-Hermite-monomial} shows that the only configurations $(\pi, H, \omega)$ that have non-negligible contribution to \eqref{eq:Hermite_H} satisfy the requirements (a-e) above. \Cref{prop:mixed-Hermite-monomial}(e) guarantees that all optimal Euler decompositions of $(H,\omega)$ which saturate the Euler number bound of \Cref{prop:mixed-Hermite-monomial} are complete, so  we can apply \Cref{prop:key-estimate}(d), which characterizes the leading order behavior of $\E\grTr{H,\omega}{H_{1:D}\bullet(\rW)}$ with the sharp constant to obtain:
\begin{align}
    \lm T_{\dim}(\pi, H,\omega) &\bydef \lm \frac{\dim^{\frac{m+1}{2}}}{\dim^2}\cdot \frac{\dim^{\cc(H)+\frac{|E(H)|}{2}}}{\dim^{\frac{|E(M_\pi)|}{2}}}\cdot \E \grTr{H,\omega}{H_{1:D}\bullet(\rW)}\notag \\ &=  \sqrt{\omega!}\sum_{\substack{\calK \in \ceuldecomp{H,\omega} \\ |\calK| = \eulnum{H,\omega}}}  \frac{\mathrm{perm}(\calK)}{|\calK|!} \cdot \prod_{ \kappa \in \calK} \frac{\frcum_{\|{\kappa} \|}(\mu) \cdot \cwk(H,{\kappa} )}{2\|{\kappa} \|} &&\text{[by \Cref{prop:key-estimate}(d)]}.\nonumber
\end{align}
Plugging this into \eqref{eq:Hermite_H}, we obtain:
\begin{align*}
     &\lm \frac{1}{\dim(\dim-1)} \sum_{i \neq j} \E\Bigg[H_n(\sqrt{\dim} \rW[i,j]) \cdot \prod_{a = 1}^m \sqrt{\dim}\rF_a [i,j]  \Bigg]
\\ & = \sum_{\pi\in \calP_\times(P_{1:m+1})}\sum_{M_{\pi,1}\subset_r H\subset_r M_{\pi,\s}}\sum_{\substack{\omega:E(H)\rightarrow[D]\\ \omega(e_{\bullet}) = n}}\alpha(H, \omega)\cdot \sqrt{\omega!}\sum_{\substack{\calK \in \ceuldecomp{H,\omega} \\ |\calK| = \eulnum{H,\omega}}}  \frac{\mathrm{perm}(\calK)}{|\calK|!} \cdot \prod_{ \kappa \in \calK} \frac{\frcum_{\|{\kappa} \|}(\mu) \cdot \cwk(H,{\kappa} )}{2\|{\kappa} \|},
\end{align*}
with the understanding that the sum above is restricted to $(\pi, H, \omega, \calK)$ which satisfy the requirements (a-e) of \Cref{prop:mixed-Hermite-monomial}. Since such configurations can be parameterized by a subset $(S,\tau, \calT)$ introduced in \Cref{prop:mixed-Hermite-monomial}, we can further simplify the above display  to:
\begin{align}
    &\lm \frac{1}{\dim(\dim-1)} \sum_{i \neq j} \E\Bigg[H_n(\sqrt{\dim} \rW[i,j]) \cdot \prod_{a = 1}^m \sqrt{\dim}\rF_a [i,j]  \Bigg]
\label{eq:main-id-close} \\ 
\explain{(a)}{=}& \sqrt{n!} \sum_{\substack{S \subset [m] \\ |S| = m-n}} \sum_{\tau \in \calP_2(S)} \sum_{\substack{\calT \\ \calT = \{\tau_{ab}: \{a,b\} \in \tau\}}} \alpha(H_{\calT}, \omega_{\calT})\cdot \frac{\mathrm{perm}(\calK_{\calT})}{|\calK_{\calT}|!} \cdot \prod_{ \kappa \in \calK_{\calT}} \frac{\frcum_{\|{\kappa} \|}(\mu) \cdot \cwk(H_{\calT},{\kappa} )}{2\|{\kappa} \|}.\notag \\
 \explain{(b)}{=}&\sqrt{n!} \sum_{\substack{S \subset [m] \\ |S| = m-n}} \sum_{\tau \in \calP_2(S)} \sum_{\substack{\calT \\ \calT = \{\tau_{ab}: \{a,b\} \in \tau\}}} \alpha(H_{\calT}, \omega_{\calT})\cdot \Bigg(\prod_{\{a,b\}\in \tau}\prod_{\substack{C\in \cyc((P_a\cup P_b)_{\tau_{ab}})\\|C|\geq 3}}\frcum_{|C|}(\mu)\Bigg) \cdot \Bigg(\prod_{a\in S^c} \frcum_{|E(P_a)|+1}(\mu)\Bigg).\label{eq:tau-structure}
\end{align}
In the above display:
\begin{itemize}
    \item In step (a), the third summation is understood to run over possible choices of collections of disassortative partitions $\calT = \{\tau_{ab}: \{a,b\} \in \tau\}$ which satisfy the requirements (a-b) of \Cref{prop:mixed-Hermite-monomial}. Moreover, we use $H_\calT$ as a convenient shorthand for the multiplicity-$1$ restriction $M_{\pi,1}$ for $\pi = \Pi_{\calT}$ as defined in \Cref{prop:mixed-Hermite-monomial}(a) and $\omega_{\calT}:E(H_\calT) \to [D]$ to denote the indexing function: $\omega_{\calT}(e_{\bullet}) = n$ and $\omega_{\calT}(e) = 1$ for all $e \neq e_{\bullet}$.
    \item In step (b), we recalled that \Cref{prop:mixed-Hermite-monomial}(e) defines $\calK_{\calT}$ as
\begin{align*}
    \calK_{\calT} & = \{\ind_C: C \in \cyc((P_a \cup P_b)_{\tau_{ab}}), |C| \geq 3, \{a,b\} \in \tau\} \cup \{\ind_{E(P_a) \cup \{e_{\bullet}\}}: a \in S^c\},
\end{align*}
and noted that for a cycle $C$, $\cwk(H_{\calT}, \ind_C) = 2|C|$ since there are $2|C|$ distinct walks on a cycle of length $|C|$: $|C|$ choices for the starting vertex and two choices of the direction for the walk (clockwise or anti-clockwise). 
\end{itemize}
Next, we compute $\alpha(H_{\calT}, \omega_{\calT}),$ recalling that $H_{\calT} \bydef M_{\pi,1}$ with $\pi = \Pi_{\calT}$ and $\omega_\calT(e) = 1$ for all $e \neq e_{\bullet}$:
\begin{align}
    &\alpha(H_{\calT},\omega_{\calT})\explain{\eqref{eq:alpha-Hkappa}}{=}  \Bigg(\prod_{e\in E(M_{\pi,1})\backslash\{e_{\bullet}\}}\E[f(\rw,\rz)^{\mult{M_{\pi}}{e}}\rw]\Bigg) \cdot \Bigg(\prod_{e\in E(M_{\pi,\s})\cap E(M_{\pi,1})^c}\E[f(\rw,\rz)^{\mult{M_{\pi}}{e}}]\Bigg)\notag\\
    & \explain{(a)}{=} \E[f(\rw,\rz)\rw]^{|E(M_{\pi,1})|-1} \cdot \E[f^2(\rw,\rz)]^{|E(M_{\pi,\s})\cap E(M_{\pi,1})^c|} \nonumber \\
    & \explain{(b)}{=}\Bigg(\prod_{\{a,b\}\in \tau}\prod_{\substack{C\in \cyc((P_a\cup P_b)_{\tau_{ab}})\\|C|\geq3}}\E[f(\rw,\rz)\rw]^{|C|}\prod_{\substack{C\in \cyc((P_a\cup P_b)_{\tau_{ab}})\\|C|=2}}\E[f^2(\rw,\rz)]\Bigg)  \Bigg(\prod_{a\in S^c} \E[f(\rw,\rz)\rw]^{|E(P_a)|}\Bigg),\notag
\end{align}
where in step (a), we used the fact that each edge of $M_{\pi}$ has multiplicity $1$ if it is a part of $M_{\pi,1}$ or has multiplicity $2$ otherwise (see \Cref{prop:mixed-Hermite-monomial}(c)). In step (b), we used the structure of $\pi = \Pi_{\calT}$ to partition the edges of $M_{\pi}$ as:
\begin{align*}
    E(M_{\pi}) & = \left(\bigsqcup_{\{a,b\} \in \tau} E( (P_a \cup P_b)_{\tau_{ab}})  \right) \sqcup \left( \bigsqcup_{a \in S^c} E(P_a) \right) \sqcup E(P_{m+1})
\end{align*}to match the structure of the RHS of \eqref{eq:tau-structure}. 
To finish this step, we will find it helpful to express the contribution of the configuration $(S,\tau,\calT)$ in \eqref{eq:tau-structure} in terms of the limiting graphical moments introduced in \Cref{cor:F-lim}. Plugging the above formula for $\alpha(H_\calT,\omega_{\calT})$ into \eqref{eq:tau-structure} gives:
\begin{align*}
    &\lm \frac{1}{\dim(\dim-1)} \sum_{i \neq j} \E\Bigg[H_n(\sqrt{\dim} \rW[i,j]) \cdot \prod_{a = 1}^m \sqrt{\dim}\rF_a [i,j]  \Bigg]\\
=& \sqrt{n!}\sum_{\substack{S \subset [m] \\ |S| = m-n}} \sum_{\tau \in \calP_2(S)} \sum_{\substack{\calT \\ \calT = \{\tau_{ab}: \{a,b\} \in \tau\}}}\left(\prod_{\{a,b\} \in \tau} \grmom{(P_a \cup P_b)_{\tau_{ab}}}{f}{\mu} \right) \cdot \prod_{a \in S^c} \grmom{P_a \cup P_{m+1},\eta}{f,H_1}{\mu},
\end{align*}
where we defined the indexing function $\eta$ as $\eta(e_{\bullet}) = 2$ and $\eta(e) = 1$ for any $e \neq e_\bullet$ and recalled the formulas for the limiting graphical moments from \Cref{cor:F-lim}:
\begin{align*}
    &\grmom{(P_a \cup P_b)_{\tau_{ab}}}{f}{\mu} =   \prod_{\substack{C \in \cyc((P_a \cup P_b)_{\tau_{ab}})\\ |C| \geq 3}} \frcum_{|C|}(\mu) \cdot \E[\rw f(\rw,\rz)]^{|C|} \prod_{\substack{C \in \cyc((P_a \cup P_b)_{\tau_{ab}})\\ |C| = 2}} \E[f^2(\rw,\rz)] \quad \forall \; \{a,b\} \in \tau \\
    &\grmom{P_a \cup P_{m+1},\eta}{f,H_1}{\mu}  = \frcum_{|E(P_a)|+1}(\mu) \E[\rw f(\rw,\rz)]^{|E(P_a)|} \quad \forall \; a \in S^c.
\end{align*}
Writing the sum of products $\sum_{\calT = \{\tau_{ab}\}} \prod_{\{a,b\} \in \tau}$ as a product of sums $\prod_{\{a,b\} \in \tau} \sum_{\tau_{ab}},$ we can further simplify the RHS above to obtain: 
\begin{align*}
    &\lm \frac{1}{\dim(\dim-1)} \sum_{i \neq j} \E\Bigg[H_n(\sqrt{\dim} \rW[i,j]) \cdot \prod_{a = 1}^m \sqrt{\dim}\rF_a [i,j]  \Bigg]\\
 =&\sqrt{n!} \sum_{\substack{S \subset [m] \\ |S| = m-n}} \sum_{\tau \in \calP_2(S)}  \left(\prod_{\{a,b\} \in \tau} \sum_{\substack{\tau_{ab} \in \calP_\times(P_a,P_b)}} \grmom{(P_a \cup P_b)_{\tau_{ab}}}{f}{\mu} \right) \cdot \left(\prod_{a \in S^c} \grmom{P_a \cup P_{m+1},\eta}{f,H_1}{\mu} \right) \\
=& \sqrt{n!}\sum_{\substack{S\subset[m]\\ |S|=m-n}}\sum_{\tau\in \calP_2(S)}\Big(\prod_{\{a,b\}\in\tau}\lm \frac{\E\langle\grmat{P_a}{\rF},\grmat{P_b}{\rF}\rangle}{\dim}\Big)\cdot\Big(\prod_{a\in S^c} \lm \frac{\E\langle\grmat{P_a}{\rF},\rW\rangle}{\dim}\Big),
\end{align*}
where in the last step, we used the correlation formula between graph matrices from \Cref{thm:inner}.  This completes the proof of the identity \eqref{eq:main-id} and hence concludes the proof of \Cref{thm:matrix-graph-poly}.

\section{AI Disclosure}\label{sec:AI}
We used AI (specifically, ChatGPT for Academic Researchers) on the following aspects of this paper:
\begin{itemize}
    \item \textbf{Literature Search.} The references found using AI tools include \citep{bai2007,bandeira2016sharp,bauschke2020correction,durmus2019analysis,ma2019missing,mcrae2021low,poltoratski2010hilbert,sarkar2026moment,fathi2017free,kriecherbauer2005existence}. Specifically, we sometimes used AI tools to look for a version of a standard/well-known/``folklore'' result that would be suitable to our setting or to find references for certain applications (like matrix completion). 
    \item \textbf{Exploration of Different Simulation Settings.} We used AI tools to find interesting simulation settings where there are discernible gaps between the performance of the 1-step, 2-step, and 3-step estimators. Specifically, we asked AI to create an interactive demo plotting the theoretical predictions for the estimation errors of the 1-step, 2-step, and 3-step estimators  for different choices of channel parameters, which we used to explore different simulation settings.
    \item \textbf{Creating Graph Diagrams.} We used AI tools to generate \verb|TikZ| codes for the graph diagrams in \Cref{fig:partial-cactus,fig:graft,fig:path,fig:Euler,fig:path-quotient,fig:mellon,fig:four-cases,fig:merge-optimal,fig:simple} based on our hand-drawn versions.
    \item \textbf{Customizing Plots.} We used AI tools to generate codes for customizing the visual aspects of our plots (e.g., font size, marker size, line width, etc). 
    \item \textbf{Data Cleaning.} We used AI tools to obtain the similarity matrix from the 1000 Genomes dataset. More details are provided in \Cref{app:implementation}.
    \item \textbf{Spelling and Grammar.} We used Grammarly (as a browser plugin) while writing our paper for checking spelling and grammar. 
\end{itemize} 
We did not use AI tools to generate the text in the paper, mathematical arguments, or codes for our simulations. \looseness=-1
\bibliographystyle{plainnat}
\bibliography{refs}
\appendix
\phantomsection 
\addcontentsline{toc}{section}{Appendix} 
\part{Appendix} 
\parttoc 
\section{Proof of \texorpdfstring{\Cref{prop:poly}}{prop:poly}} Recall that our goal is to derive properties of the normalized signal matrix $\rW$ and to show the existence of sequences of polynomial functions $\hat{g}_n, \hat{f}_{n}, \hat{\psi}_n$ for approximating $\rY,\hat{\rX}_1,\hat{\rX}_2,$ respectively. We prove the claims in order. 

\paragraph{Proof of (a).} Recall that our goal is to show:
\begin{align}
    &H_1\bullet(\rW) \approxN \rW \approxN H_1 \bullet(\rX) \approxN \rX\label{lem-approx-1-toshow-1}\\
    &\mu_{\rW} \text{ converges in moments to } \mu,\label{lem-approx-1-toshow-2}
\end{align}
where the normalized signal matrix $\rW$ was defined as:
\begin{align}\label{eq:W-def}
    \rW \bydef \frac{1}{\sqrt{v_{\dim}}}\left( \rX - \frac{\Tr[\rX]}{\dim} \mI_{\dim} \right),\quad\text{where }v_{\dim}\bydef \frac{\Tr[\rX^2]}{\dim} - \left( \frac{\Tr[\rX]} {\dim}\right)^2.
\end{align}
We prove the claims in order.\\
\textit{Proof of \eqref{lem-approx-1-toshow-1}.} We first show the following approximations:
\begin{align}\label{eq:approx-pair}
H_1\bullet(\rW)\approxN\rW,\quad \rW\approxN \rX,\quad H_1\bullet(\rW)\approxN H_1\bullet (\rX). 
\end{align}

\begin{itemize}
    \item \textit{Proof of $H_1\bullet(\rW)\approxN\rW.$} We have:
    \begin{align*}
        \lm \frac{\E\|H_1\bullet(\rW)-\rW\|_{\fr}^2}{\dim} \leq \lm \E\|H_1\bullet(\rW)-\rW\|^2=0,
    \end{align*}
    where the last equality holds since $\lm \E\|H_1\bullet(\rW)-\rW\|^q=0$ for any $q\in \N$ (see \Cref{claim:concentration}).
    \item \textit{Proof of $\rW\approxN \rX.$} We have:
    \begin{align*}
        \lm \frac{\E\|\rW-\rX\|_{\fr}^2}{\dim} &= \lm \frac{1}{\dim}\norm*{\left(1-\frac{1}{\sqrt{v_{\dim}}}\right)\rX + \frac{1}{\sqrt{v_{\dim}}}\cdot\frac{\Tr[\rX]}{\dim}\mI_{\dim}}_{\fr}^2\\
        &\explain{(a)}{\leq} 4\lm\left(\left(1-\frac{1}{\sqrt{v_{\dim}}}\right)^2 \frac{\Tr[\rX^2]}{\dim}+\left(\frac{1}{\sqrt{v_{\dim}}}\right)^2\left(\frac{\Tr[\rX]}{\dim}\right)^2\right)\\
        &\explain{(b)}{=} 0,
    \end{align*}
    where step (a) follows from the triangle inequality and the inequality $(a+b)^2\leq 4(a^2+b^2),$ and step (b) holds by the assumption that $\mu_{\rX}$ converges in moments to $\mu,$ whose mean and variance are 0 and 1, respectively (see \Cref{assump:signal}(b)).
    \item \textit{Proof of $H_1\bullet(\rW)\approxN H_1\bullet (\rX).$} We have:
    \begin{align*}
        \lm \frac{\E\|H_1\bullet(\rW)-H_1\bullet(\rX)\|^2_{\fr}}{\dim}&\leq  \lm \frac{\E\|\rW-\rX\|^2_{\fr}}{\dim}=0&&\text{[since $\rW\approxN \rX$]}.
    \end{align*}
\end{itemize}
Next, the transitivity of the approximation $\approxN$ (this is a direct consequence of \Cref{lem:poly}(a)) allows us to combine the approximations \eqref{eq:approx-pair} to conclude that $H_1\bullet(\rW) \approxN \rW\approxN \rX \approxN H_1 \bullet(\rX),$ as claimed.\\

\textit{Proof of \eqref{lem-approx-1-toshow-2}.} To show that $\mu_{\rW}$ converges in moments to $\mu,$ observe that for any $m\in\N:$ 
\begin{align*}
     \lm \int \lambda^m \diff\mu_{\rW}(\lambda)&= \lm \frac{\Tr[\rW^m]}{\dim}\\
     &\explain{\eqref{eq:W-def}}{=} \lm\frac{1}{v_{\dim}^\frac{m}{2}\cdot\dim}\cdot\Tr\left[\left(\rX-\frac{\Tr[\rX]}{\dim}\mI_{\dim}\right)^m\right]\\
     &= \lm \frac{1}{v_{\dim}^\frac{m}{2}}\cdot\int \left(\lambda - \frac{\Tr[\rX]}{\dim}\right)^m \diff \mu_{\rX}(\lambda)\\
     &= \int \lambda^m \diff\mu(\lambda),
\end{align*}
where the last step follows from the assumption that $\mu_{\rX}$ converges in moments to $\mu,$ which has mean 0 and variance 1 (see \Cref{assump:signal}(b)). 
\paragraph{Proof of (b).} Recall that our goal is to show the existence of a sequence of polynomials $\hat{g}_n:\R^2 \to \R$ such that $\rY_\pol \bydef \hat{g}_\pol \bullet(\rW, \rZ) \approxB \rY$ and
\begin{align*} 
    \lmp\E|g(\rw,\rz)-\hat{g}_\pol(\rw,\rz)|^2=0,\quad \text{where} \quad \rw, \rz \explain{i.i.d.}{\sim} \gauss{0}{1}.
\end{align*}
We will find it helpful to recall from \eqref{eq:inverse-transform-sampling} that 
\begin{align}\label{eq:g-def-recall}
    \rY & = g\bullet (\rX,\rZ),\quad\text{where }g(x,y)\bydef F_x^{-}(\Phi(y))\text{ with } F_x\bydef \text{CDF of }\nu(\cdot\mid x).
\end{align}
We first show that for an arbitrary sequence of polynomials $\hat{g}_\pol,$ we can bound the approximation error $\|\rY-\rY_\pol\|^2_{\fr}/\dim$ as follows:
\begin{align}
    \frac{\E\|\rY_\pol - \rY\|_{\fr}^2}{\dim}&\explain{\eqref{eq:g-def-recall}}{=}\frac{\E\|\hat{g}_\pol\bullet(\rW,\rZ)-g\bullet(\rX,\rZ)\|^2_{\fr}}{\dim}\notag\\
    &= \frac{1}{\dim^2}\sum_{i\neq j} \E|\hat{g}_\pol(\sqrt{\dim}\rW[i,j],\sqrt{\dim}\rZ[i,j]) - g(\sqrt{\dim}\rX[i,j],\sqrt{\dim}\rZ[i,j])|^2\notag\\
    &\explain{(a)}{=}\frac{\dim(\dim-1)}{\dim^2}\E|\hat{g}_\pol(\sqrt{\dim}\rW[1,2],\sqrt{\dim}\rZ[1,2]) - g(\sqrt{\dim}\rX[1,2],\sqrt{\dim}\rZ[1,2])|^2\notag\\
    &\explain{(b)}{\leq}\E|\hat{g}_\pol(\rw_{\dim},\rz) - g(\rx_{\dim},\rz)|^2,\label{eq:approx-g-ub1}
\end{align}
where step (a) follows from the observation that all off-diagonal entries of $\rX$ have the same distribution and likewise for $\rZ,$ and in step (b), we defined the random variables:
\begin{subequations}\label{eq:w-x-z-def}
\begin{align}  
    \rw_{\dim} &\bydef \sqrt{\dim}\rW[1,2],  \quad \rx_{\dim} \bydef \sqrt{\dim}\rX[1,2] \explain{\eqref{eq:W-def}}{=} \left( \frac{\Tr[\rX^2]}{\dim} - \left(\frac{\Tr[\rX]}{\dim} \right)^2 \right)^{\frac{1}{2}} \cdot \rw_{\dim}+\frac{\Tr[\rX]}{\dim} \mI_{\dim},  \\ \rz &\sim \gauss{0}{1} \text{ sampled independently of } \rx_{\dim}, \rw_{\dim}.
\end{align}
\end{subequations}
Hence, our goal reduces to constructing approximating polynomials $\hat{g}_{\pol}$ satisfying:
\begin{align} \label{eq:approx-step1-newgoal}
    \lmp \lm \E|g(\rx_{\dim},\rz)-\hat{g}_{\pol}(\rw_{\dim},\rz)|^2=0.
\end{align}
To show \eqref{eq:approx-step1-newgoal}, we exploit the following lemma, which is an immediate consequence of \Cref{prop:traffic-special-case} and shows that $\rw_{\dim} $ converges in moments to a $\gauss{0}{1}$ random variable $\rw.$ 
\begin{lemma}\label{lem:Xstar} For any $k \in \N$, $\lm\E\rw_{\dim}^k=\E\rw^k$, where $\rw \sim \gauss{0}{1}$.
\end{lemma}
By Skorokhod's theorem, we can further assume that $\rw_{\dim} \explain{a.s.}{\rightarrow} \rw$.\footnote{In more detail, by Skorokhod's theorem, there exists a probability space containing random variables $\rw \sim \gauss{0}{1}$ and $\rw^\prime_{\dim}$ for $\dim \in \N$ such that  $\rw'_{\dim}\explain{d}{=}\rw_{\dim}$ for each $\dim \in \N$ and  $\rw'_{\dim}$ converges almost surely to $\rw$. On this probability space, we define  $\rx'_{\dim}\bydef \sqrt{\frac{\Tr[\rX^2]}{\dim} - \left(\frac{\Tr[\rX]}{\dim} \right)^2} \cdot \rw_{\dim}'$ (cf. \eqref{eq:w-x-z-def}) for each $\dim \in \N$. We enlarge this probability space by sampling $\rz'\sim\gauss{0}{1}$ independently of $\{\rw'_{\dim}: \dim \in \N\}$ and $\rw.$ The new set of random variables satisfies $(\rx_{\dim}',\rw_{\dim}',\rz')\explain{d}{=}(\rx_{\dim},\rw_{\dim},\rz)$ for each $\dim \in \N$ \emph{and} $\rw'_{\dim} \explain{a.s.}{\rightarrow} \rw$. We denote  $\rx_{\dim}',\rw_{\dim}',\rz'$ as $\rx_{\dim},\rw_{\dim},\rz,$ respectively, in the remainder of the proof.} Recalling the relationship between $\rx_{\dim}$ and $\rw_{\dim}$ from \eqref{eq:w-x-z-def} and the assumptions that $\frac{\Tr[\rX^2]}{\dim} \rightarrow 1, \frac{\Tr[\rX]}{\dim} \rightarrow 0$ (\Cref{assump:signal}), we conclude that:
\begin{align} \label{eq:x_N-convergence}
    \rx_\dim  \rightarrow \rw \quad \text{ almost surely and in moments.}
\end{align}
Applying the triangle inequality with $\rw,$ we upper bound the LHS of \eqref{eq:approx-step1-newgoal} as:
\begin{align*}
    \E|g(\rx_{\dim},\rz)-\hat{g}_{\pol}(\rw_{\dim},\rz)|^2&\lesssim\underbrace{\E|g(\rx_{\dim},\rz)-g(\rw,\rz)|^2}_{(i)}+\underbrace{\E|g(\rw,\rz)-\hat{g}_{\pol}(\rw,\rz)|^2}_{(ii)} +\underbrace{\E|\hat{g}_{\pol}(\rw,\rz)-\hat{g}_{\pol}(\rw_{\dim},\rz)|^2}_{(iii)}.
\end{align*}
We show that for an appropriate choice of approximating polynomials $\hat{g}_{\pol}$, each of the terms $(i),(ii),(iii)$ converges to $0$ as $\dim,\pol \rightarrow \infty$.
\begin{itemize}
    \item \textit{Term $(i).$} It turns out that the term $(i)$ can be equivalently expressed as $\calW_2^2(\nu(\cdot \mid \rx_{\dim}),\nu(\cdot \mid \rw))$, the squared $2$-Wasserstein distance between $\nu(\cdot \mid \rx_{\dim})$ and $\nu(\cdot \mid \rw)$. Specifically, we rely on the following properties of Wasserstein distance:
    \begin{fact}[{Wasserstein distance \citep{santambrogio2015optimal,villani2021topics}}]\label{fact:Wass} \begin{enumerate}[(a)]
        \item For any two probability measures $\nu_1,\nu_2$ on $\R$ with CDFs $F_{\nu_1},F_{\nu_2}$, the squared $2$-Wasserstein distance between $\nu_1, \nu_2$ is given by:
    \begin{align*}
        \calW_2^2(\nu_1,\nu_2)=\int_0^1 |F^{-}_{\nu_1}(y)-F^{-}_{\nu_2}(y)|^2\diff y,
    \end{align*}
    where $F^{-}_{\nu_1}, F^{-}_{\nu_2}$ denote the generalized inverses of $F_{\nu_1}, F_{\nu_2}$.
    \item Let $\nu$ and $\nu_{\dim}$ for $\dim \in \N$ be probability measures on $\R.$ Then, $\calW_2(\nu_{\dim},\nu)\rightarrow0$ as $\dim\rightarrow\infty$ if and only if the following conditions hold:
    \begin{enumerate}
        \item $\nu_{\dim}\rightarrow\nu$ weakly.
        \item The second moment of $\nu_{\dim}$ converges to the second moment of $\nu$: $\lim_{\dim \rightarrow \infty} \E_{\ry_{\dim} \sim \nu_{\dim}}\ry_{\dim}^2  = \E_{\ry \sim \nu} \ry^2.$
    \end{enumerate}
    \end{enumerate}
    \end{fact}
    Recall from \eqref{eq:g-def-recall} that $g(x,z) = F_{x}^{-}(\Phi(z))$ where $F_{x}^{-}$ is the generalized inverse of the CDF of $\nu(\cdot \mid x)$ and $\Phi$ is the CDF of $\gauss{0}{1}$. Hence, thanks to \Cref{fact:Wass}(a),
    \begin{align}\label{eq:approx-Wass-reformul}
        (i)&=\E|F_{\rx_{\dim}}^{-}(\Phi(\rz))-F_{\rw}^{-}(\Phi(\rz))|^2= \E\calW_2^2(\nu(\cdot\mid\rx_{\dim}),\nu(\cdot\mid\rw)),
        \end{align}
    where we used the property that $\Phi(\rz)\sim \mathrm{Unif}(0,1)$ and $\rz$ is independent of $(\rx_{\dim},\rw).$ 
    To show that the RHS vanishes as $\dim \rightarrow \infty$, we appeal to \Cref{fact:Wass}(b) and \Cref{assump:outputchannel}:
\begin{itemize}
    \item First, we recall that \Cref{assump:outputchannel}(a) guarantees that for any deterministic sequence $x_\dim \rightarrow w$, $\nu(\cdot \mid x_\dim) \rightarrow \nu(\cdot \mid w)$ weakly for Lebesgue almost every $w.$ Consider any $w$ where this convergence holds, and note that for such a $w,$ we can upgrade this weak convergence to $\calW_2$ convergence using \Cref{fact:Wass}(b) by checking that: $$\lm \E_{\ry_{\dim} \sim \nu(\cdot \mid x_\dim)}\ry_{\dim}^2  =  \E_{\ry\sim \nu(\cdot \mid w)}\ry^2.$$ This indeed holds because $\ry_{\dim} \dc \ry,$ and \Cref{assump:outputchannel}(b) ensures that the sequence $\ry_{\dim}^2$ is uniformly integrable, providing constants $\epsilon > 0$ and $L \in (0,\infty)$ such that $$\limsup_{\dim \rightarrow \infty} \E_{\ry_{\dim} \sim \nu(\cdot \mid x_\dim)}|\ry_{\dim}|^{2+\epsilon} \leq \limsup_{\dim \rightarrow \infty} L(1+|x_{\dim}|^L)  =  L(1+ |w|^L) < \infty.$$
    Hence, for any deterministic sequence $x_\dim \rightarrow w$, $\calW_2^2(\nu(\cdot \mid x_\dim), \nu(\cdot \mid w)) \rightarrow 0$. Since this convergence holds for Lebesgue almost every $w,$ and since $\rx_\dim \explain{a.s.}{\rightarrow} \rw$ (see \eqref{eq:x_N-convergence}), where the distribution of $\rw$ is absolutely continuous with respect to the Lebesgue measure, we conclude that $\calW_2^2(\nu(\cdot \mid \rx_\dim), \nu(\cdot \mid \rw)) \explain{a.s.}{\rightarrow} 0$.
    \item To show that $\E\calW_2^2(\nu(\cdot \mid \rx_\dim), \nu(\cdot \mid \rw)) \rightarrow 0$, we check that $\calW_2^2(\nu(\cdot \mid \rx_\dim), \nu(\cdot \mid \rw))$ is uniformly integrable. Let $\epsilon > 0,$ $L < \infty$ be the constants provided by \Cref{assump:outputchannel}. Then, \begin{align*}
    &\E\calW_2^{2 + \epsilon}(\nu(\cdot\mid\rx_\dim),\nu(\cdot\mid\rw)) \\ & \qquad \qquad \leq \E|\ry-\ry_\dim|^{2+\epsilon}&\text{where }(\ry,\ry_\dim)\mid (\rw,\rx_{\dim})\sim \nu(\cdot\mid \rw)\otimes  \nu(\cdot\mid \rx_{\dim})\\
    & \qquad \qquad \lesssim \E[\E[|\ry|^{2+\epsilon}\mid\rw]]+\E[\E[|\ry_\dim|^{2+\epsilon}\mid\rx_{\dim}]]\\
    & \qquad \qquad  \lesssim 1+\E|\rw|^{L}+\E|\rx_{\dim}|^{L}&\text{[\Cref{assump:outputchannel}(b)]} \\
    & \qquad \qquad  \explain{}{\rightarrow} 1 + 2\E|\rw|^{L}<\infty \quad &\text{[by \eqref{eq:x_N-convergence}].}
\end{align*}
\end{itemize} Hence, $\calW_2^2(\nu(\cdot\mid\rw),\nu(\cdot\mid\rx_{\dim}))$ is uniformly integrable and so:
\begin{align} \label{eq:approx-step1-i}
 (i)&\explain{\eqref{eq:approx-Wass-reformul}}{=} \E\calW_2^2(\nu(\cdot\mid\rw),\nu(\cdot\mid\rx_{\dim})) \rightarrow 0 \quad \text{ as } \dim \rightarrow \infty.     
\end{align}
    \item \textit{Term $(ii).$} Recall that $(ii) \bydef \E|g(\rw,\rz)-\hat{g}_{\pol}(\rw,\rz)|^2$. We show that there exists a sequence of approximating polynomials $\hat{g}_{\pol}$ which ensures that $(ii)$ vanishes as $\pol \rightarrow \infty$. Since $\rw,\rz \explain{i.i.d.}{\sim} \gauss{0}{1}$, we use the fact that polynomials are dense in the Gaussian $L_2$ space to construct $g_\pol.$
\begin{fact}[{\citep[Definition 11.34, Proposition 11.36]{o2014analysis}}]\label{fact:Hermite} Let $h :\R\times \R\rightarrow\R$ be a function satisfying $\E h^2(\rw,\rz)<\infty,$ where $\rw,\rz \explain{i.i.d.}{\sim}\calN(0,1)$. For each $\pol\in\N,$ let $h_\pol: \R \times \R \to \R$ denote the polynomial defined as:
    \begin{align*}
        h_\pol(w,z) \bydef \sum_{\substack{i,j \in \N_0\\i+j\leq \pol}}\E[h(\rw,\rz) H_i(\rw) H_j(\rz)] \cdot H_i(w) H_j(z) \quad \forall \; w,z \; \in \; \R,
    \end{align*}
    where for each $i \in \N_0$, $H_i: \R \to \R$ denotes the degree $i$ Hermite polynomial.  Then, 
    \begin{align*}
        \E h_\pol(\rw,\rz) = \E h(\rw,\rz)\quad \text{and}\quad\lmp\E |h(\rw,\rz)-h_{\pol}(\rw,\rz)|^2=0.
    \end{align*}
\end{fact}
We apply this fact with $ h = g$. Note that our assumptions ensure that $g$ satisfies the requirement $\E g^2(\rw,\rz) < \infty$ since:
\begin{align*}
    \E g(\rw,\rz)^2 \explain{(a)}{=}  \E  \ry^2   \explain{(b)}{<} \infty,\quad\text{where }\rw \sim \gauss{0}{1},\; \ry\mid\rw \sim.\nu(\cdot \mid \rw),
\end{align*}
where in step (a), we recalled that the function $g$ was constructed to generate a sample $\ry \mid \rw \sim \nu(\cdot \mid \rw)$ using inverse-transform sampling (see \eqref{eq:g-def-recall}), and step (b) follows from \Cref{assump:outputchannel}(b). Hence,  \Cref{fact:Hermite} guarantees the existence of a sequence of polynomials $\hat{g}_{\pol}$ satisfying: 
\begin{align}\label{eq:approx-step-1-ii}
    \lmp (ii) & = \lmp \E |g(\rw, \rz)-\hat{g}_{\pol}(\rw, \rz)|^2=0.
\end{align}
\item \textit{Term $(iii).$} Recall that $(iii) \bydef \E|\hat{g}_{\pol}(\rw,\rz)-\hat{g}_{\pol}(\rw_{\dim},\rz)|^2.$ Since $\rw_{\dim}\explain{a.s.}{\rightarrow}\rw$ and $\hat{g}_{\pol}$ is a polynomial, the continuous mapping theorem implies that $\hat{g}_{\pol}(\rw_{\dim},\rz)-\hat{g}_{\pol}(\rw,\rz)\explain{a.s.}{\rightarrow} 0$. Next, since all moments of $\rw_{\dim},\rw,\rz$ are bounded (\Cref{lem:Xstar}) and $\hat{g}_{\pol}$ is a polynomial, the integrand  $|\hat{g}_{\pol}(\rw_{\dim},\rz)-\hat{g}_{\pol}(\rw,\rz)|^2$ is uniformly integrable and hence:
\begin{align}\notag
   \lm (iii) \bydef \lm \E|\hat{g}_{\pol}(\rw,\rz)-\hat{g}_{\pol}(\rw_{\dim},\rz)|^2 = 0.
\end{align}
\end{itemize}
Combining our analysis of the terms $(i), (ii), (iii)$ above, we conclude that:
\begin{align*}
    \lmp\lm\frac{\E\|\rY_\pol - \rY\|_{\fr}^2}{\dim} \explain{\eqref{eq:approx-g-ub1}}{\leq} \lmp\lm \E(g(\rx_{\dim},\rz)-\hat{g}_{\pol}(\rw_{\dim},\rz))^2 =0.
\end{align*}

\paragraph{Proof of (c).} 
Recall that our goal is to show the existence of a sequence of polynomials $\hat{f}_{n}:\R^2 \to \R$ satisfying $\hat{\rX}_{1,n} \bydef \hat{f}_n \bullet(\rW, \rZ) \approxB \hat{\rX}_1\bydef (f_1\circ g)\bullet (\rW,\rZ)$ and 
\begin{align*}
    \E\hat{f}_{\pol}(\rw, \rz)=0,\quad\E[\rw\hat{f}_{\pol}(\rw, \rz)] = \E[\rw f_1(\ry)] \quad \forall \; \pol \in \N, &\quad \lim_{\pol \rightarrow \infty} \E\hat{f}^2_{\pol}(\rw, \rz) = \E f_1^2(\ry), 
\end{align*}
where $\rw, \rz \explain{i.i.d.}{\sim} \gauss{0}{1}, \; \ry \mid \rw \sim \nu(\cdot \mid \rw)$. Since $f_1$ is Lipschitz continuous (\Cref{assump:denoisers}(a)), it can be shown that the output channel $\tilde{\nu}(\cdot\mid \cdot)$ defined by $\tilde{\nu}(\cdot\mid x)\bydef f_1\# \nu(\cdot \mid x)$ for any $x\in\R$ satisfies \Cref{assump:outputchannel}. Hence, applying  claim (b) with $f_1\circ g$ in place of $g$  immediately gives the existence of a sequence of approximating polynomials $\hat{f}_\pol$ satisfying: 
\begin{align*}
\E \hat{f}_\pol(\rw,\rz) &\explain{(a)}{=} \E (f_1\circ g) (\rw,\rz)\explain{(b)}{=} \E f_1(\ry) = 0\quad\forall\; \pol\in\N\\
    \E[\rw\hat{f}_{\pol}(\rw, \rz)]&\explain{(a)}{=}\E[\rw\cdot(f_1\circ g) (\rw,\rz)]\explain{(b)}{=}\E[\rw f_1(\ry)]\quad\forall\;\pol\in\N\\
    \lim_{\pol \rightarrow \infty} \E\hat{f}^2_{\pol}(\rw, \rz) &\explain{(a)}{=} \E(f_1\circ g)^2 (\rw,\rz) \explain{(b)}{=}\E f_1^2(\ry) = 0, 
\end{align*}
where the steps marked (a) follow from the properties of the approximating polynomials $\hat{f}_\pol$ as implied by \Cref{fact:Hermite}, and the steps marked (b) hold by our assumption that $\E f_1(\ry)=0$ when $\rw\sim \gauss{0}{1}$ and $\ry\mid \rw\sim\nu(\cdot\mid \rw)$ (see \Cref{assump:denoisers}(b)). 
\paragraph{Proof of (d).} Recall that our goal is to show the existence of a sequence of polynomials $\hat{\psi}_n:\R \to \R$ such that $\hat{\rX}_{2,n} \bydef \hat{\psi}_\pol(\hat{\rX}_{1,\pol})  \approxB \hat{\rX}_2$ and 
\begin{align} \label{eq:approx-prop-psi-prop}
    \lim_{\pol \rightarrow \infty} \int_{\R}  |\hat{\psi}_\pol(t) - \psi(t)|^2 \; \diff \mu_\rho \boxplus {\SC{\sigma_\pol}} (t) & = 0,
\end{align}
where $\rho \bydef \E[\rw f_1(\ry)]$ and $\sigma_\pol^2\bydef   \E\hat{f}^2_{\pol}(\rw, \rz) - \rho^2$ when $\rw,\rz \explain{i.i.d.}{\sim} \gauss{0}{1}$ and $\ry\mid \rw\sim \nu(\cdot\mid \rw).$ Let us define the shorthand notations
\begin{align*}
    \rF_{\pol}\bydef \hat{f}_{\pol}\bullet(\rW,\rZ),\quad\rF \bydef f\bullet g\bullet(\rX, \rZ),
\end{align*}
and note that for any sequence of polynomials $\hat{\psi}_\pol,$ we have:
\begin{align}
    \frac{\E\|\hat{\rX}_{2,\pol}-\hat{\rX}_2\|_{\fr}^2}{\dim} =  \frac{\E\|\hat{\psi}_{\pol}(\rF_{\pol})-\psi(\rF)\|_{\fr}^2}{\dim} \lesssim    \frac{\E\|\hat{\psi}_{\pol}(\rF_\pol)-\psi(\rF_{\pol})\|_{\fr}^2}{\dim}+  \frac{\E\|\psi(\rF_{\pol})-\psi(\rF)\|_{\fr}^2}{\dim},\label{eq:poly-bounds}
\end{align}
where the last step follows from applying the triangle inequality and the inequality $(a+b)^2\leq 4(a^2 + b^2).$ We show that for an appropriate choice of approximating polynomials $\hat{\psi}_{\pol}$, each of the terms vanishes as $\dim,\pol \rightarrow \infty$.
\begin{itemize}
    \item \textit{Analysis of $\E\|\psi(\rF_{\pol})-\hat{\psi}_{\pol}(\rF_\pol)\|_{\fr}^2/\dim.$} Since  $\E \hat{f}_\pol(\rw,\rz)=0$ when $\rw,\rz\explain{i.i.d.}{\sim}\gauss{0}{1}$ by claim (c), \Cref{ex:star-gauss-eq} ensures that 
\begin{align*}
    \hat{f}_\pol\bullet(\rW,\rZ)\stareq \rho\rW+\sigma_\pol\rZ.
\end{align*}
Then, \Cref{fact:application}(a) guarantees that the spectral measure $\mu_{\rF_\pol}$ of $\rF_\pol$ converges in expected moments to the limit (in expected moments) spectral measure of $\rho\rW+\sigma_\pol\rZ,$ which is $\mu_\rho \boxplus {\SC{\sigma_\pol}}$ (see \Cref{fact:RMT}(b)). Hence, for any sequence of polynomials $\hat{\psi}_{\pol},$ we have:
\begin{align*}
    \lm\frac{\E\|\psi(\rF_{\pol})-\hat{\psi}_{\pol}(\rF_{\pol})\|_{\fr}^2}{\dim}
    &= \lm\E \frac{1}{\dim}\sum_{i=1}^{\dim}|\psi(\lambda_i(\rF_{\pol}))-\hat{\psi}_{\pol}(\lambda_i(\rF_{\pol}))|^2\\
    &= \lm\E\int |\psi(\lambda)-\hat{\psi}_{\pol}(\lambda)|^2\diff \mu_{\rF_{\pol}}(\lambda)\\
    &\explain{(a)}{=}\E\int |\psi(\lambda)-\hat{\psi}_{\pol}(\lambda)|^2\diff \mu_\rho \boxplus {\SC{\sigma_\pol}}(\lambda) \\
    & \leq \underset{\lambda\in\mathrm{supp}(\mu_\pol)}{\sup}|\psi(\lambda)-\hat{\psi}_{\pol}(\lambda)|^2,
\end{align*}
where step (a) follows by observing that the function $\lambda \mapsto |\psi(\lambda) - \hat{\psi}_{\pol}(\lambda)|^2$ is a continuous and polynomially bounded function (since $\psi$ is a compactly supported continuous function and $\hat{\psi}_{\pol}$ is a polynomial) and that $\mu_{\rF_\pol}$ converges to $\mu_\pol$ in expected moments.  Since the limit measure $\mu_\pol$ has a compact support, the Stone–Weierstrass theorem guarantees the existence of a sequence of polynomials $\hat{\psi}_{\pol}$ such that: 
\begin{align*}
    \underset{x\in\mathrm{supp}(\mu_\pol)}{\sup}|\psi(x)-\hat{\psi}_{\pol}(x)|<\frac{1}{n}.
\end{align*}
This choice of $\hat{\psi}_\pol$ ensures that:
\begin{align*}
     \lim_{\pol \rightarrow \infty} \int_{\R}  |\hat{\psi}_\pol(t) - \psi(t)|^2 \; \diff \mu_\rho \boxplus {\SC{\sigma_\pol}} (t)  = 0,\quad \lmp \lm  \frac{\E\|\psi( \rF_\pol) -\hat{\psi}_{\pol}( \rF_\pol)\|_{\fr}^2}{\dim}  = 0,
\end{align*}
which proves \eqref{eq:approx-prop-psi-prop}.
    \item \textit{Analysis of $\E\|\psi(\rF)-\psi(\rF_\pol)\|_{\fr}^2/\dim.$}
We already know from claim (c) that $\E \| \rF - \rF_\pol \|_{\fr}^2/\dim$ vanishes as $\dim,\pol \rightarrow \infty$. Hence, we use a perturbation estimate to relate $\|\psi(\rF)-\psi(\rF_{\pol})\|^2_{\fr}$ to $\|\rF-\rF_{\pol}\|^2_{\fr},$  relying on a standard argument of \citet{kato2013perturbation}. This argument requires the function $\psi$ to be analytic, so we first approximate $\psi$ with a sequence of polynomials. By \Cref{assump:denoisers}(a), the support of $\psi$ is contained in $[-K,K]$ for some $K>0$ Hence, for any fixed approximation error $\epsilon>0$ (we will eventually send $\epsilon \rightarrow 0$),  the Stone–Weierstrass theorem provides a polynomial $\psi_\epsilon$ which satisfies:
    \begin{align}\label{eq:psi-ep}
        \underset{\lambda \in [-K,K]}{\sup}|\psi(\lambda)-\psi_\epsilon(\lambda)|<\epsilon.
    \end{align}
Since this approximating polynomial $\psi_{\epsilon}$ does not have a compact support,  we will find it helpful to use the clipping function:
\begin{align*}
    \mathrm{clip}(x)\bydef \mathrm{sign}(x)\cdot \min\{|x|,K\}\quad\forall x\in \R
\end{align*}
to threshold the eigenvalues of the matrices $\rF,\rF_\pol$ outside of $[-K,K]$ to $\pm K$. Since the support of $\psi$ is contained in $[-K,K]$, we have:
\begin{align}
    \frac{\E\|\psi(\rF)-\psi(\rF_{\pol})\|^2_{\fr}}{\dim}  & = \frac{\E\|\psi(\mathrm{clip}(\rF))-\psi(\mathrm{clip}(\rF_{\pol}))\|^2_{\fr}}{\dim} \notag\\
    & \leq 9\Bigg(\underbrace{\frac{\E\|\psi(\mathrm{clip}({\rF}))-\psi_\epsilon(\mathrm{clip}({\rF}))\|^2_{\fr}}{\dim}}_{(i)}+\underbrace{\frac{\E\|\psi_\epsilon(\mathrm{clip}({\rF}))-\psi_\epsilon(\mathrm{clip}({\rF}_\pol))\|^2_{\fr}}{\dim}}_{(ii)}\notag\\
    &\qquad +\underbrace{\frac{\E\|\psi_\epsilon(\mathrm{clip}({\rF}_\pol))-\psi(\mathrm{clip}({\rF}_\pol))\|^2_{\fr}}{\dim}}_{(iii)}\Bigg),\label{eq:step3-decomp}
\end{align}
where we can immediately bound the terms $(i),(iii)$ using \eqref{eq:psi-ep}:
    \begin{align}
        (i)&=\E\frac{1}{\dim} \sum_{i=1}^{\dim}|\psi \circ \mathrm{clip}(\lambda_i({\rF}))-\psi_\epsilon \circ \mathrm{clip}(\lambda_i({\rF}))|^2 \explain{\eqref{eq:psi-ep}}{\leq}\epsilon^2, \label{eq:step3-term-i}\\
        (iii) &=\E\frac{1}{\dim}\sum_{i=1}^{\dim}|\psi \circ \mathrm{clip}(\lambda_i({\rF_\pol}))-\psi_\epsilon \circ \mathrm{clip}(\lambda_i({\rF_\pol}))|^2\explain{\eqref{eq:psi-ep}}{\leq}\epsilon^2 \label{eq:step3-term-iii}.
    \end{align}
    Next, we bound $(ii)\bydef \E\|\psi_\epsilon(\mathrm{clip}({\rF}))-\psi_\epsilon(\mathrm{clip}({\rF}_\pol))\|^2_{\fr}/\dim$ using an argument of \citet{kato2013perturbation}. Let $\mGamma$ be a circle of radius $K+1$ on the complex plane centered at the origin, which encloses all  eigenvalues of $\mathrm{clip}(\rF)$ and $\mathrm{clip}(\rF_\pol)$. Since $\psi_\epsilon$ is a polynomial, and hence analytic,  Cauchy's formula gives:
    \begin{align*}
\psi_\epsilon(\mathrm{clip}({\rF}))&=\sum_{i=1}^{\dim}\psi_\epsilon\circ \mathrm{clip}(\lambda_i({\rF})) \cdot u_i(\mathrm{clip}({\rF})) \cdot u_i(\mathrm{clip}({\rF}))^\top \\
        &= \frac{1}{2\pi i}\sum_{i=1}^{\dim}\int_{\mGamma}\frac{\psi_\epsilon(z)}{z-\lambda_i(\mathrm{clip}({\rF}))}\diff z \cdot u_i(\mathrm{clip}({\rF})) \cdot u_i(\mathrm{clip}({\rF}))^\top&&\text{[Cauchy's formula]}\\
        &= \frac{1}{2\pi i}\int_{\mGamma}\psi_\epsilon(z)\sum_{i=1}^{\dim}\frac{u_i(\mathrm{clip}({\rF}))u_i(\mathrm{clip}({\rF}))^\top}{z-\lambda_i(\mathrm{clip}({\rF}))}\diff z \\
        &= \frac{1}{2\pi i}\int_{\mGamma}\psi_\epsilon(z)(z\mI_{\dim}-\mathrm{clip}({\rF}))^{-1}\diff z,
    \end{align*}
    and an analogous derivation gives:
    \begin{align*}
        \psi_\epsilon(\mathrm{clip}({\rF}_\pol))=\frac{1}{2\pi i}\int_{\mGamma}\psi_\epsilon(z)(z\mI_{\dim}-\mathrm{clip}({\rF}_\pol))^{-1}\diff z.
    \end{align*}
    Hence, we have:
    \begin{align*}
        &\|\psi_\epsilon(\mathrm{clip}({\rF}))-\psi_\epsilon(\mathrm{clip}({\rF}_\pol))\|_{\fr}\\
        =&\frac{1}{2\pi}\norm*{\int_{\mGamma}\psi_\epsilon(z)(z\mI_{\dim}-\mathrm{clip}({\rF}))^{-1}\diff z- \int_{\mGamma}\psi_\epsilon(z)(z\mI_{\dim}-\mathrm{clip}({\rF}_\pol))^{-1}\diff z}_{\fr}\\
        \leq&\frac{1}{2\pi}\int_{\mGamma}|\psi_\epsilon(z)| \cdot \norm*{(z\mI_{\dim}-\mathrm{clip}({\rF}))^{-1}-(z\mI_{\dim}-\mathrm{clip}({\rF}_\pol))^{-1}}_{\fr}\diff z\\
        \leq &(K+1) \cdot \underset{z\in \mGamma}{\max}\;|\psi_\epsilon(z)| \cdot \underset{z\in \mGamma}{\max}\;\norm*{(z\mI_{\dim}-\mathrm{clip}({\rF}))^{-1}-(z\mI_{\dim}-\mathrm{clip}({\rF}_\pol))^{-1}}_{\fr}.
        \end{align*}
        Now, a matrix inverse perturbation bound of \citet{wedin1973perturbation} states that for any two invertible matrices $A,B$ of compatible dimensions,
        \begin{align*}
           \| A^{-1} - B^{-1} \|_{\fr} \leq \|A^{-1}\| \|B^{-1}\| \|A-B\|_{\fr}. 
        \end{align*}
        The construction of the contour $\Gamma$ guarantees that $\|(z\mI_{\dim}-\mathrm{clip}({\rF}))^{-1}\| \leq 1,$ $\|(z\mI_{\dim}-\mathrm{clip}({\rF}_\pol))^{-1}\| \leq 1$. Hence,
        \begin{align}
         \|\psi_\epsilon(\mathrm{clip}({\rF}))-\psi_\epsilon(\mathrm{clip}({\rF}_\pol))\|_{\fr} &\explain{}{\leq} (K+1) \cdot \underset{z\in \mGamma}{\max}\;|\psi_\epsilon(z)| \cdot \|\mathrm{clip}({\rF})-\mathrm{clip}({\rF}_\pol)\|_{\fr} \nonumber \\
         & \leq (K+1) \cdot \underset{z\in \mGamma}{\max}\;|\psi_\epsilon(z)| \cdot \|{\rF}-{\rF}_\pol\|_{\fr}, \label{eq:step3-term-ii}
    \end{align}
    where the last step follows by  observing that the function $\lambda \mapsto \mathrm{clip}(\lambda)$ is 1-Lipschitz and a perturbation bound of \citep[Lemma 5.2]{bhatia1994matrix} shows that for any 1-Lipschitz function $\phi:\R \to \R$ and symmetric matrices $A,B$ of compatible dimensions, $\|\phi(A) - \phi(B)\|_{\fr} \leq \|A - B\|_{\fr}$. Hence,
    plugging the bounds on the terms $(i), (ii), (iii)$ into \eqref{eq:step3-decomp} gives:
    \begin{align*}
       \frac{\E\|\psi(\rF)-\psi(\rF_{\pol})\|^2_{\fr}}{\dim}  \leq 18\epsilon^2 + 9(K+1)^2 \cdot \underset{z\in \mGamma}{\max}\;|\psi_\epsilon(z)|^2 \cdot \frac{\E\|{\rF}-{\rF}_\pol\|_{\fr}^2}{\dim} .
        \end{align*}
Taking $\dim, \pol \rightarrow \infty$, we conclude that:
\begin{align*}
    \lmp \lm \frac{\E\|\psi(\rF)-\psi(\rF_{\pol})\|^2_{\fr}}{\dim}  &\leq 18\epsilon^2 + 9(K+1)^2 \cdot \underset{z\in \mGamma}{\max}|\psi_\epsilon(z)|^2 \cdot \lmp \lm \frac{\E\|{\rF}-{\rF}_\pol\|_{\fr}^2}{\dim}  \\
    & = 18\epsilon^2\qquad\text{[claim (c)]}.
\end{align*}
Since the above inequality holds for any $\epsilon>0,$ we can let $\epsilon \rightarrow 0$ to obtain the desired conclusion:
\begin{align*}
    \lmp \lm \frac{\E\|\psi(\rF)-\psi(\rF_{\pol})\|^2_{\fr}}{\dim} =0.
\end{align*}
\end{itemize}
Combining our above  analyses with \eqref{eq:poly-bounds}, we obtain that for some constant $C>0:$
\begin{align*}
    \lmp\lm\frac{\E\|\hat{\rX}_{2,\pol}-\hat{\rX}_2\|_{\fr}^2}{\dim} &
    \explain{\eqref{eq:poly-bounds}}{\leq}C\lmp\lm\frac{\E\|\psi(\rF)-\psi(\rF_\pol)\|_{\fr}^2}{\dim}+ \frac{\E\|\psi(\rF_\pol)-\hat{\psi}_{\pol}(\rF_\pol)\|_{\fr}^2}{\dim}=0,
\end{align*}
as claimed.
\section{Proof of \texorpdfstring{\Cref{lem:poly}}{lem:poly}} \label{sec:poly-proof}
Recall that our goal is to derive various properties of the notion of approximation $\approxB$ defined in \Cref{def:approxseq} for $\dim\times \dim$ matrices $(\hat{\rA}_{1,\pol}, \hat{\rA}_{2,\pol}, \dotsc, \hat{\rA}_{k,\pol})$ that approximate $\dim\times \dim$ matrices $(\rA_1, \rA_2,  \dotsc, \rA_k)$ as $\dim, \pol \rightarrow \infty.$ We prove the claims in order.
\paragraph{Proof of (a).} Fix any sequence of non-random vectors $\vv_\pol \in \R^k$ converging to a limit $\vv \in \R^k$ as $\pol \rightarrow \infty,$ and 
recall that our goal is to show:
\begin{align*}
    \sum_{i=1}^k \vv_\pol[i] \hat{\rA}_{i, \pol} & \approxB \sum_{i=1}^k \vv[i] \rA_i\quad\text{when}\quad\E \|\rA_i\|_{\fr}^2 \lesssim \dim\quad\forall\;i \in [k].
\end{align*}
By the triangle inequality, we have:
    \begin{align*}
        \norm*{\sum_{i=1}^k\vv_\pol[i]\hat{\rA}_{i,\pol}-\sum_{i=1}^k\vv[i]\rA_i}_{\fr}^2&\leq \E\Bigg(\sum_{i=1}^k|\vv_\pol[i]-\vv[i]|\cdot \|\hat{\rA}_{i,\pol}\|_{\fr}+|\vv[i]|\cdot\|\hat{\rA}_{i,\pol}-\rA_i\|_{\fr}\Bigg)^2\\
        &\lesssim \sum_{i=1}^k|\vv_\pol[i]-\vv[i]|^2\cdot \|\hat{\rA}_{i,\pol}\|_{\fr}^2+|\vv[i]|^2\cdot\|\hat{\rA}_{i,\pol}-\rA_i\|^2_{\fr}\\
        &\lesssim \sum_{i=1}^k|\vv_\pol[i]-\vv[i]|^2\cdot (\|\hat{\rA}_{i,\pol}-\hat{\rA}_i\|_{\fr}^2+ \|\hat{\rA}_i\|_{\fr}^2)+|\vv[i]|^2\cdot\|\hat{\rA}_{i,\pol}-\rA_i\|^2_{\fr}.
    \end{align*}
    Taking expectations of both sides of the inequality above gives:
    \begin{align*}
        \frac{1}{\dim}\cdot\E\norm*{\sum_{i=1}^k\vv_\pol[i]\hat{\rA}_{i,\pol}-\sum_{i=1}^k\vv[i]\rA_i}_{\fr}^2
        \lesssim \sum_{i=1}^k|\vv_\pol[i]-\vv[i]|^2+(|\vv_\pol[i]-\vv[i]|^2+|\vv[i]|^2)\cdot\frac{\E\|\hat{\rA}_{i,\pol}-\rA_i\|^2_{\fr}}{\dim},
    \end{align*}
    where we used the given assumption that $\E[\|\hat{\rA}_{i,\pol}\|_{\fr}^2]/\dim \lesssim 1.$ Finally, taking limits as $\dim,\pol\rightarrow\infty$ of both sides of the above inequality implies that for some $C>0:$
    \begin{align*}
        &\lmp\lm \frac{1}{\dim}\cdot\E\norm*{\sum_{i=1}^k\vv_\pol[i]\hat{\rA}_{i,\pol}-\sum_{i=1}^k\vv[i]\rA_i}_{\fr}^2\leq C\lmp\lm \sum_{i=1}^k|\vv_\pol[i]-\vv[i]|^2+|\vv[i]|^2\cdot\frac{\E\|\hat{\rA}_{i,\pol}-\rA_i\|^2_{\fr}}{\dim}=0,
    \end{align*}
    where the last step follows from applying the given assumptions that $\lmp \vv_\pol[i]=\vv[i]$ and $\hat{\rA}_{i, \pol}\approxB\rA_i$ for each $i\in [k].$ This concludes the proof of claim (a).
\paragraph{Proof of (b).} Fix any Lipschitz functions $h_1, h_2, \dotsc,h_k: \R \to \R,$ and recall that our goal is to show: $$(h_1(\hat{\rA}_{1,\pol}), h_2(\hat{\rA}_{2,\pol}), \dotsc, h_k(\hat{\rA}_{k, \pol})) \approxB (h_1(\rA_1), h_2(\rA_2), \dotsc, h_k(\rA_k)).$$ Fix any $i\in[k].$ Since $\hat{\rA}_{i,\pol},\rA_i$ are symmetric matrices, they have eigendecompositions:
\begin{align*}
    \hat{\rA}_{i,\pol}=\sum_{\ell=1}^{\dim} \hat{\lambda}_\ell\hat{\ru}_\ell\hat{\ru}_\ell^\top,\quad \rA_i=\sum_{\ell=1}^{\dim} \lambda_\ell \ru_\ell\ru_\ell^\top,\quad\text{where }\hat{\lambda}_\ell\bydef \lambda_\ell(\hat{\rA}_{i,\pol}),\; \hat{\ru}_\ell\bydef \vu_\ell(\hat{\rA}_{i,\pol}),\; \lambda_\ell\bydef \lambda_\ell(\rA_i),\; \ru_\ell\bydef \vu_\ell(\rA_i).
\end{align*}
Plugging the eigendecompositions above into the respective matrices gives:
\begin{align*}
    \frac{\|h_i(\hat{\rA}_{i,\pol})-h_i(\rA_i)\|^2_{\fr}}{\dim}
    &\overset{(\star)}{=}\frac{1}{\dim}\sum_{\ell,m}(h_i(\hat{\lambda}_\ell)-h_i(\lambda_m))^ 2\langle\hat{\ru}_\ell,\ru_m\rangle^2\\
    &\leq \frac{C}{\dim} \sum_{\ell,m}(\hat{\lambda}_\ell-\lambda_m)^ 2\langle\hat{\ru}_\ell,\ru_m\rangle^2\quad\text{for some $C>0$}&&\text{[since $h_i$ is Lipschitz]}\\
    &\overset{(\star)}{=}\frac{C\|\hat{\rA}_{i,\pol}-\rA_i\|_{\fr}^2}{\dim},
\end{align*}
where the steps marked $(\star)$ follow from properties of the overlap matrix $\mu_{\hat{\rA}_{i,\pol},\rA_i}$ (see \Cref{lem:overlap-measure-prop}). Next, taking expectations and limits as $\dim,\pol\rightarrow\infty$ of both sides above, we conclude:
\begin{align*}
    \lmp \lm \frac{\E\|h_i(\hat{\rA}_{i,\pol})-h_i(\rA_i)\|^2_{\fr}}{\dim}=C\lmp\lm \frac{\E\|\hat{\rA}_{i,\pol}-\rA_i\|_{\fr}^2}{\dim}=0&&\text{[since $\hat{\rA}_{i,\pol}\approxB \rA_i$]},
\end{align*}
as claimed.
\paragraph{Proof of (c).} Fix any $i,j\in[k],$ and recall that our goal is to show:
\begin{align}
    \plim_{\dim \rightarrow \infty} \frac{\langle\rA_i,\rA_j\rangle }{\dim} &= \sa_{i,j}\quad \text{when }\sa_{r,s}\bydef \lim_{\pol \rightarrow \infty}   \plim_{\dim \rightarrow \infty} \frac{\langle \hat{\rA}_{r,\pol},\hat{\rA}_{s,\pol}\rangle}{\dim}\text{ exists for all }r,s\in [k]\label{eq:lem-approx-inner-toshow-p}\\
    \lim_{\dim \rightarrow \infty} \frac{\E\langle \rA_i,\rA_j\rangle}{\dim} &= b_{i,j}\quad\text{when } b_{r,s}\bydef \lim_{\pol \rightarrow \infty}   \lim_{\dim \rightarrow \infty} \frac{\E\langle \hat{\rA}_{r,\pol},\hat{\rA}_{s,\pol}\rangle}{\dim}\text{ exists for all }r,s\in [k].\label{eq:lem-approx-inner-toshow-E}
\end{align}
We show the two claims in order.\\
\textit{Proof of \eqref{eq:lem-approx-inner-toshow-p}.} Fix any $\epsilon>0.$ We show:
\begin{align*}
    \lm\P\left(\left\vert \frac{\langle\rA_i,\rA_j\rangle }{\dim}-\sa_{i,j}\right\vert>\epsilon\right)=0.
\end{align*}
Let us define the shorthand notations 
\begin{align*}
    \sa_{r,s,\pol}\bydef \plim_{\dim \rightarrow \infty} \frac{\langle \hat{\rA}_{r,\pol},\hat{\rA}_{s,\pol}\rangle}{\dim}\quad\forall\; r,s\in [k],
\end{align*}
and note that the triangle inequality implies:
\begin{align}
    \lm\P\left(\left\vert \frac{\langle\rA_i,\rA_j\rangle }{\dim}-\sa_{i,j}\right\vert>\epsilon\right)&\leq   \lmp\lm\P\left(\left\vert \frac{\langle\rA_i,\rA_j\rangle }{\dim}-\frac{\langle \hat{\rA}_{i,\pol},\hat{\rA}_{j,\pol}\rangle}{\dim}\right\vert>\frac{\epsilon}{3}\right)\notag\\
    &\qquad +\P\left(\left\vert \frac{\langle \hat{\rA}_{i,\pol},\hat{\rA}_{j,\pol}\rangle}{\dim}-\sa_{i,j,\pol}\right\vert>\frac{\epsilon}{3}\right)+\P\left(|\sa_{i,j,\pol}-\sa_{i,j}|>\frac{\epsilon}{3}\right)\notag\\
    &= \lmp\lm\P\left(\left\vert \frac{\langle\rA_i,\rA_j\rangle }{\dim}-\frac{\langle \hat{\rA}_{i,\pol},\hat{\rA}_{j,\pol}\rangle}{\dim}\right\vert>\frac{\epsilon}{3}\right),\label{eq:lem-approx-inner-p-bound}
\end{align}
where the last step holds since $\langle \hat{\rA}_{i,\pol},\hat{\rA}_{j,\pol}\rangle/\dim$ converges in probability to $a_{i,j,\pol}$ as $\dim\rightarrow\infty$ and $a_{i,j,\pol}\rightarrow a_{i,j}$ as $\pol\rightarrow\infty$ by the given assumption (see  \eqref{eq:lem-approx-inner-toshow-p}). To further simplify the RHS above, observe that:
\begin{subequations}\label{eq:lem-approx-inner-diff-bound}
\begin{align}
     |\langle\rA_i,\rA_j\rangle -\langle \hat{\rA}_{i,\pol},\hat{\rA}_{j,\pol}\rangle|&\leq |\langle\rA_i,\rA_j-\hat{\rA}_{j,\pol}\rangle| +  |\langle \rA_i-\hat{\rA}_{i,\pol},\hat{\rA}_{j,\pol}\rangle|\\
     &\leq |\langle\rA_i-\hat{\rA}_{i,\pol},\rA_j-\hat{\rA}_{j,\pol}\rangle| + |\langle\hat{\rA}_{i,\pol},\rA_j-\hat{\rA}_{j,\pol}\rangle| + |\langle \rA_i-\hat{\rA}_{i,\pol},\hat{\rA}_{j,\pol}\rangle|\\
     &\leq \|\rA_i-\hat{\rA}_{i,\pol}\|_{\fr}\|\rA_j-\hat{\rA}_{j,\pol}\|_{\fr} + \|\hat{\rA}_{i,\pol}\|_{\fr}\|\rA_j-\hat{\rA}_{j,\pol}\|_{\fr}\\
     &\qquad + \|\rA_i-\hat{\rA}_{i,\pol}\|_{\fr}\|\hat{\rA}_{j,\pol}\|_{\fr},
\end{align}
\end{subequations}
which allows us to further bound the probability on the RHS above as:
\begin{multline}\label{eq:lem-approx-apply-triangle-P}
    \P\left(\left\vert \frac{\langle\rA_i,\rA_j\rangle }{\dim}-\frac{\langle \hat{\rA}_{i,\pol},\hat{\rA}_{j,\pol}\rangle}{\dim}\right\vert>\frac{\epsilon}{3}\right)\leq \underbrace{\P\left(\frac{\|\rA_i-\hat{\rA}_{i,\pol}\|_{\fr}}{\sqrt{\dim}}\frac{\|\rA_j-\hat{\rA}_{j,\pol}\|_{\fr}}{\sqrt{\dim}} >\frac{\epsilon}{9}\right)}_{(i)} \\
+\underbrace{\P\left(\frac{\|\hat{\rA}_{i,\pol}\|_{\fr}}{\sqrt{\dim}}\frac{\|\rA_j-\hat{\rA}_{j,\pol}\|_{\fr}}{\sqrt{\dim}}>\frac{\epsilon}{9}\right)}_{(ii)}+\underbrace{\P\left(\frac{\|\rA_i-\hat{\rA}_{i,\pol}\|_{\fr}}{\sqrt{\dim}}\frac{\|\hat{\rA}_{j,\pol}\|_{\fr}}{\sqrt{\dim}}>\frac{\epsilon}{9}\right)}_{(iii)}.
\end{multline}
We show that $(i),(ii)\rightarrow0$ as $\dim,\pol\rightarrow0,$ and the proof for $(iii)$ is analogous to that for $(ii).$ We have:
\begin{align*}
    \lmp\lm(i)&\leq \lmp\lm\P\left(\frac{\|\rA_i-\hat{\rA}_{i,\pol}\|_{\fr}}{\sqrt{\dim}}>\frac{\sqrt{\epsilon}}{3}\right)+\P\left(\frac{\|\rA_j-\hat{\rA}_{j,\pol}\|_{\fr}}{\sqrt{\dim}} >\frac{\sqrt{\epsilon}}{3}\right)=0,
\end{align*}
where the last equality follows from the following claim:
\begin{claim}\label{claim:lem-approx-Markov}
    Suppose the assumptions of \Cref{lem:poly} hold. Then, for any convergent deterministic sequence $\sa_\pol,$ 
    \begin{align*}
        \lmp\lm\P\left(a_{\pol}\cdot\frac{\|\rA_i-\hat{\rA}_{i,\pol}\|_{\fr}}{\sqrt{\dim}}>\delta\right)=0\quad\forall\;\delta>0,\; i\in [k].
    \end{align*}
\end{claim}
\begin{proof}[Proof of \Cref{claim:lem-approx-Markov}] Fix any $i\in[k],\delta>0.$ We have:
\begin{align*}
    \lmp\lm\P\left(a_{\pol}\cdot \frac{\|\rA_i-\hat{\rA}_{i,\pol}\|_{\fr}}{\sqrt{\dim}}>\delta\right)&= \lmp\lm\P\left(a_{\pol}^2\cdot\frac{\|\rA_i-\hat{\rA}_{i,\pol}\|^2_{\fr}}{\dim}>\delta\right)\\
    &\leq \lmp\lm\frac{a_\pol^2}{\delta}\cdot \frac{\E \|\rA_i-\hat{\rA}_{i,\pol}\|^2_{\fr}}{\dim}\qquad\text{[Markov's inequality]}\\
    &= 0\qquad\text{[$\hat{\rA}_{i,\pol}\approxB \rA_i,$ $a_\pol$ is convergent]}.
\end{align*}
\end{proof}
Next, we have:
\begin{align*}
    \lmp\lm(ii)&\explain{\eqref{eq:lem-approx-apply-triangle-P}}{=}\P\left(\frac{\|\hat{\rA}_{i,\pol}\|_{\fr}}{\sqrt{\dim}}\frac{\|\rA_j-\hat{\rA}_{j,\pol}\|_{\fr}}{\sqrt{\dim}}>\frac{\epsilon}{9}\right)\\
    &\leq \lmp\lm\P\left(\left(\frac{\|\hat{\rA}_{i,\pol}\|_{\fr}}{\sqrt{\dim}}-a_{i,i,\pol}\right)\frac{\|\rA_j-\hat{\rA}_{j,\pol}\|_{\fr}}{\sqrt{\dim}}>\frac{\epsilon}{18}\right)+\P\left(a_{i,i,\pol}\frac{\|\rA_j-\hat{\rA}_{j,\pol}\|_{\fr}}{\sqrt{\dim}}>\frac{\epsilon}{18}\right)\\
    &= \lmp\lm\P\left(\left(\frac{\|\hat{\rA}_{i,\pol}\|_{\fr}}{\sqrt{\dim}}-a_{i,i,\pol}\right)\frac{\|\rA_j-\hat{\rA}_{j,\pol}\|_{\fr}}{\sqrt{\dim}}>\frac{\epsilon}{18}\right)\qquad\text{[\Cref{claim:lem-approx-Markov} since $a_{i,i,\pol}\rightarrow a_{i,i}$]}\\
    &\leq \lmp\lm\P\left(\frac{\|\hat{\rA}_{i,\pol}\|_{\fr}}{\sqrt{\dim}}-a_{i,i,\pol}>\sqrt{\frac{\epsilon}{18}}\right)+\P\left(\frac{\|\rA_j-\hat{\rA}_{j,\pol}\|_{\fr}}{\sqrt{\dim}}>\sqrt{\frac{\epsilon}{18}}\right)\\
    &= \lmp\lm\P\left(\frac{\|\hat{\rA}_{i,\pol}\|_{\fr}}{\sqrt{\dim}}-a_{i,i,\pol}>\sqrt{\frac{\epsilon}{18}}\right)\qquad\text{[\Cref{claim:lem-approx-Markov}]}\\
    &= 0,
\end{align*}
where the last step holds since $\|\rA_j-\hat{\rA}_{j,\pol}\|_{\fr}/\sqrt{\dim}$ converges in probability to $a_{i,i,\pol}$ as $\dim\rightarrow\infty$ by the given assumption in \eqref{eq:lem-approx-inner-toshow-p}. Hence, combining the limits of $(i),(ii),(iii)$ with \eqref{eq:lem-approx-apply-triangle-P} and \eqref{eq:lem-approx-inner-p-bound}, we conclude that $\plim_{\dim \rightarrow \infty} \langle\rA_i,\rA_j\rangle /\dim = \sa_{i,j},$ as claimed. \\
\textit{Proof of \eqref{eq:lem-approx-inner-toshow-E}.} Recall that our goal is to show:
\begin{align}\label{eq:lem-approx-inner-toshow-E-recall}
    \lim_{\dim \rightarrow \infty} \frac{\E\langle \rA_i,\rA_j\rangle}{\dim} = b_{i,j}\quad\text{when } b_{r,s}\bydef \lim_{\pol \rightarrow \infty}\lim_{\dim \rightarrow \infty} \frac{\E\langle \hat{\rA}_{r,\pol},\hat{\rA}_{s,\pol}\rangle}{\dim}\text{ exists for all }r,s\in [k].
\end{align}
We start by defining the shorthand notation
\begin{align*}
    b_{r,s,\pol}\bydef \lim_{\dim \rightarrow \infty} \frac{\E\langle \hat{\rA}_{r,\pol},\hat{\rA}_{s,\pol}\rangle}{\dim}\quad\forall\; r,s\in [k],
\end{align*}
and apply the triangle inequality to obtain the bound:
\begin{align*}
    \lmp\lm\left\vert\frac{\E\langle \rA_i,\rA_j\rangle}{\dim} - b_{i,j}\right\vert&\leq \lmp\lm\left\vert\frac{\E\langle \rA_i,\rA_j\rangle}{\dim} - \frac{\E\langle \hat{\rA}_{i,\pol},\hat{\rA}_{j,\pol}\rangle}{\dim}\right\vert + \left\vert\frac{\E\langle \hat{\rA}_{i,\pol},\hat{\rA}_{j,\pol}\rangle}{\dim}-b_{i,j,\pol}\right\vert\\
    &\qquad + |b_{i,j,\pol}-b_{i,j}|\\
    &\explain{(a)}{=}\lmp\lm\left\vert\frac{\E\langle \rA_i,\rA_j\rangle}{\dim} - \frac{\E\langle \hat{\rA}_{i,\pol},\hat{\rA}_{j,\pol}\rangle}{\dim}\right\vert\\
    &\explain{(b)}{\leq} \lmp\lm\left\vert\frac{\E[ \|\rA_i-\hat{\rA}_{i,\pol}\|_{\fr}\|\rA_j-\hat{\rA}_{j,\pol}\|_{\fr} ]}{\dim}\right\vert + \left\vert\frac{\E [\|\hat{\rA}_{i,\pol}\|_{\fr}\|\rA_j-\hat{\rA}_{j,\pol}\|_{\fr} ]}{\dim} \right\vert\\
    &\qquad+ \left\vert\frac{\E [\|\rA_i-\hat{\rA}_{i,\pol}\|_{\fr}\|\hat{\rA}_{j,\pol}\|_{\fr}]}{\dim} \right\vert,
\end{align*}
where step (a) holds since $\E\langle \hat{\rA}_{i,\pol},\hat{\rA}_{j,\pol}\rangle/\dim\rightarrow a_{i,j,\pol}$ as $\dim\rightarrow\infty$ and $b_{i,j,\pol}\rightarrow b_{i,j}$ as $\pol\rightarrow\infty$ by the given assumption (see \eqref{eq:lem-approx-inner-toshow-E-recall}), and step (b) holds by the bound on $\langle \rA_i,\rA_j\rangle-\langle \hat{\rA}_{i,\pol},\hat{\rA}_{j,\pol}\rangle$ derived in \eqref{eq:lem-approx-inner-diff-bound}. Finally, we bound the RHS above using Cauchy-Schwartz inequality:
\begin{align*}
    &\lmp\lm\left\vert\frac{\E\langle \rA_i,\rA_j\rangle}{\dim} - b_{i,j}\right\vert\\
    \leq&\lmp\lm\sqrt{\frac{\E \|\rA_i-\hat{\rA}_{i,\pol}\|_{\fr}^2}{\dim}\frac{\E\|\rA_j-\hat{\rA}_{j,\pol}\|_{\fr}^2}{\dim}} + \sqrt{\frac{\E \|\hat{\rA}_{i,\pol}\|_{\fr}^2}{\dim}\frac{\E\|\rA_j-\hat{\rA}_{j,\pol}\|_{\fr}^2 }{\dim}} \\
    \qquad&+ \sqrt{\frac{\E\|\rA_i-\hat{\rA}_{i,\pol}\|_{\fr}^2}{\dim}\frac{\E \|\hat{\rA}_{j,\pol}\|_{\fr}^2}{\dim}}\\
    =&0,
\end{align*}
where the last step holds since $\hat{\rA}_{\ell,\pol}\approxB\rA_\ell$ for all $\ell\in [k],$ and the given assumption in \eqref{eq:lem-approx-inner-toshow-E-recall} implies that $\E \|\hat{\rA}_{\ell,\pol}\|_{\fr}^2/\dim\rightarrow b_{\ell,\ell,\pol}$ for each $\ell\in [k].$ This concludes the proof of \eqref{eq:lem-approx-inner-toshow-E-recall} and hence of claim (c).

\paragraph{Proof of (d).} Recall that our goal is to show:
\begin{align*}
    (\rA_1, \rA_2,  \dotsc, \rA_k) \wc (\ra_1, \ra_2, \dotsc, \ra_k) \quad\text{as}\quad\dim \rightarrow \infty\
\end{align*}
when for each $\pol \in \N$, $(\hat{\rA}_{1,\pol}, \hat{\rA}_{2,\pol}, \dotsc, \hat{\rA}_{k,\pol}) \wc (\ra_{1,\pol}, \ra_{2,\pol}, \dotsc, \ra_{k,\pol})$ as $\dim \rightarrow \infty,$ and 
$(\ra_{1,\pol}, \ra_{2,\pol}, \dotsc, \ra_{k,\pol})$ converge in $\calW_2$ to  $(\ra_1, \ra_2, \dotsc, \ra_{k})$ as $\pol \rightarrow \infty.$ To show the above claim, it suffices to check that for any constant $C>0$ and any function $h:\R^k\rightarrow\R$
satisfying $|h(a)-h(b)|\leq C\|a-b\|(1+\|a\|+\|b\|)$ (see \citep[Theorem 7.17]{feng2022unifying}),  
\begin{align*}
    \lm \E\sum_{i\neq j} \frac{h(\sqrt{\dim}\rA_1[i,j],\dotsc,\sqrt{\dim}\rA_k[i,j])}{\dim(\dim-1)} = \E h(\ra_1,\dotsc,\ra_k).
\end{align*}
By the triangle inequality, we have:
\begin{align}
    &\lmp\lm\Bigg\vert \E\sum_{i\neq j} \frac{h(\sqrt{\dim}\rA_{1:k}[i,j])}{\dim(\dim-1)}-\E h(\ra_{1:k})\Bigg\vert\notag\\
    \leq& \lmp\lm\Bigg\vert \E\sum_{i\neq j} \frac{h(\sqrt{\dim}\rA_{1:k}[i,j])-h(\sqrt{\dim}\rA_{1:k,\pol}[i,j])}{\dim(\dim-1)}\Bigg\vert+ \Bigg\vert \E\sum_{i\neq j} \frac{h(\sqrt{\dim}\rA_{1:k,\pol}[i,j])}{\dim(\dim-1)}-\E h(\ra_{1:k,\pol})\Bigg\vert\notag\\
    &\qquad + |\E h(\ra_{1:k,\pol})-\E h(\ra_{1:k})|\notag\\
    =&\lmp\lm T_{\dim,\pol},\quad\text{where }T_{\dim,\pol}\bydef \Bigg\vert \E\Bigg[\sum_{i\neq j} \frac{h(\sqrt{\dim}\rA_{1:k}[i,j])-h(\sqrt{\dim}\rA_{1:k,\pol}[i,j])}{\dim(\dim-1)}\Bigg]\Bigg\vert,
    \label{lem:approx-T}
\end{align}
where the last step holds by the given assumptions that $\hat{\rA}_{1:k, \pol}\wc \ra_{1:k,\pol}$ as $\dim \rightarrow \infty$ for each $\pol \in \N,$ and $\ra_{1:k,\pol}\wc \ra_{1:k}$ as $\pol\rightarrow\infty.$ Next, we further bound $T_{\dim,\pol}.$ By Jensen's inequality and the triangle inequality, we have:
\begin{align*}
    T_{\dim,\pol}&\leq  \E\sum_{i\neq j} \frac{|h(\sqrt{\dim}\rA_{1:k}[i,j])-h(\sqrt{\dim}\rA_{1:k,\pol}[i,j])|}{\dim(\dim-1)}\\
    &\leq C \E\sum_{i\neq j} \frac{\|\rA_{1:k}[i,j]-\rA_{1:k,\pol}[i,j] \|}{\sqrt{\dim}}\cdot\frac{(1+\sqrt{\dim}\|\rA_{1:k,\pol}[i,j]\| + \sqrt{\dim}\|\rA_{1:k}[i,j]\|)}{\dim-1},
\end{align*}
where the last step holds by our assumption that $|h(a)-h(b)|\leq C\|a-b\|(1+\|a\|+\|b\|).$ Next, we continue bounding the RHS above by applying Cauchy-Schwartz inequality twice:
\begin{align}
    T_{\dim,\pol}&\leq C\E\Bigg[\Bigg(\sum_{i\neq j} \frac{\|\rA_{1:k}[i,j]-\rA_{1:k,\pol}[i,j]\|^2}{\dim}\Bigg)^{\frac{1}{2}}\cdot \Bigg(\sum_{i\neq j}\frac{(1+\sqrt{\dim}\|\rA_{1:k,\pol}[i,j]\| + \sqrt{\dim}\|\rA_{1:k}[i,j]\|)^2}{(\dim-1)^2}\Bigg)^{\frac{1}{2}}\Bigg]\notag\\
    &\leq
    C\Bigg(\E\sum_{i\neq j} \frac{\|\rA_{1:k}[i,j]-\rA_{1:k,\pol}[i,j]\|^2}{\dim}\Bigg)^{\frac{1}{2}}\cdot \Bigg(\E\sum_{i\neq j}\frac{(1+\sqrt{\dim}\|\rA_{1:k,\pol}[i,j]\| + \sqrt{\dim}\|\rA_{1:k}[i,j]\|)^2}{(\dim-1)^2}\Bigg)^{\frac{1}{2}}\notag\\
    &\leq CC'\Bigg(\E\sum_{\ell\in[k]}\frac{\|H_1\bullet(\rA_{\ell})-H_1\bullet(\rA_{\ell,\pol})\|_{\fr}^2}{\dim}\Bigg)^{\frac{1}{2}}\notag\\
    &\qquad\cdot \Bigg(\E\sum_{\ell\in [k]}\frac{1+\dim\|H_1\bullet(\rA_{\ell,\pol})\|_{\fr}^2 + \dim\|H_1\bullet(\rA_\ell)-H_1\bullet(\rA_{\ell,\pol})\|^2_{\fr}}{(\dim-1)^2}\Bigg)^{\frac{1}{2}}\quad\text{for some $C'>0$},\notag
\end{align}
where the last step follows from the triangle inequality and the inequality $(a+b+c)^2\leq 9(a^2+b^2+c^2).$ Next, taking limit as $\dim\rightarrow\infty$ on both sides of the equality above, we obtain:
\begin{align*}
    \lm T_{\dim,\pol}&\leq CC'\lm \Bigg(\E\Bigg[\sum_{\ell\in[k]}\frac{\|H_1\bullet(\rA_{\ell})-H_1\bullet(\rA_{\ell,\pol})\|_{\fr}^2}{\dim}\Bigg]\Bigg)^{\frac{1}{2}}\\
    &\qquad\qquad \qquad \cdot\Bigg(1+\E\Bigg[\sum_{\ell\in [k]} \ra_{\ell,\pol}^2 + \sum_{\ell\in[k]}\frac{\|H_1\bullet(\rA_{\ell})-H_1\bullet(\rA_{\ell,\pol})\|^2_{\fr}}{\dim}\Bigg]\Bigg)^{\frac{1}{2}},
\end{align*} 
where we used our assumption that $\rA_{1:k,\pol}\wc \ra_{1:k,\pol}$ as $\dim\rightarrow\infty$ for each $\pol\in\N.$ Finally, taking limits $\pol\rightarrow\infty$ of both sides of the inequality above gives:
\begin{align}
    \lmp\lm T_{\dim,\pol}& C\leq\lmp\lm \Bigg(\E\Bigg[\sum_{\ell\in[k]}\frac{\|H_1\bullet(\rA_{\ell})-H_1\bullet(\rA_{\ell,\pol})\|_{\fr}^2}{\dim}\Bigg]\Bigg)^{\frac{1}{2}}\notag\\
    &\qquad\qquad\qquad\qquad \cdot\Bigg(1+\E\Bigg[\sum_{\ell\in [k]} \ra_{\ell}^2 + \sum_{\ell\in[k]}\frac{\|H_1\bullet(\rA_{\ell})-H_1\bullet(\rA_{\ell,\pol})\|^2_{\fr}}{\dim}\Bigg]\Bigg)^{\frac{1}{2}}\qquad\text{[since $\ra_{1:k,\pol}\wc \ra_{1:k}$]}\notag\\
    &=0\qquad\text{[since $\rA_{1:k,\pol}\approxN\rA_{1:k}$]}.\label{eq:approx-T-lim}
\end{align} 
Plugging this limit into the RHS of \eqref{lem:approx-T}, we conclude: 
\begin{align*}
\lmp\lm \Bigg\vert \E\sum_{i\neq j}\frac{ h(\sqrt{\dim}\rA_{1:k}[i,j])}{\dim(\dim-1)}-\E h(\ra_{1:k})\Bigg\vert
    \explain{\eqref{lem:approx-T}}{\leq}\lmp\lm T_{\dim,\pol}\explain{\eqref{eq:approx-T-lim}}{=}0,
\end{align*}
as claimed. 
\section{\texorpdfstring{Proof of \Cref{prop:sphint}}{prop:sphint}}\label{app:sphint} This appendix is devoted to the proof of \Cref{prop:sphint}. Consider any graph $G$, any function $\omega: E(G) \to \N_0,$ and any injective labeling function $\phi: V(G) \hookrightarrow [|V(G)|],$ and recall that our goal is to show:
\begin{align}\label{eq:sphint-goal}
    \limsup_{\dim \rightarrow \infty}\Big|\partial_{\mB}^{G,\omega,\phi} \; \err_{\dim}(\mB) \big|_{\mB = 0} \Big| < \infty\quad \text{for any symmetric matrix }\mB\in \R^{\rnk \times \rnk}_{\sym},
\end{align}
where we recall from \eqref{eq:error-def} that:
\begin{align}\label{eq:error-def-recall}
    \err_{\dim}(\mB)\bydef \frac{\sphint_{\dim}(B)}{e^{\dim\sphintlim_{\dim}(\mB)}},\quad\sphint_{\dim}(\mB) \bydef  \E \left[ e^{\frac{\dim}{2} \sum_{\kk,\ll=1}^\rnk \rW[\kk,\ll] \mB[\kk,\ll]} \right],\quad \sphintlim_{\dim} (\mB)\bydef\frac{1}{2} \sum_{\ii = 1}^\infty \frac{\frcum_i(\mu_{\rW})}{\ii} \cdot \Tr[\mB^i],
\end{align}
and $\partial^{G,\omega, \phi}_{B} \err_{\dim}(\mB)$ is defined as a shorthand notation for the derivative:
\begin{align*}
    \partial^{G,\omega, \phi}_{B} \err_{\dim}(\mB) \bydef \prod_{\substack{e \in E(G) \\ \partial e = \{u,v\}}} \partial_{B[\phi(u),\phi(v)]}^{\omega(e)}\; \err_{\dim}(\mB).
\end{align*}
We prove \eqref{eq:sphint-goal}  using a few intermediate results, which we introduce in the following paragraphs. 

\paragraph{Step 1: A Few Simplifications.} The following lemma uses the polarization identity to express the mixed partial derivatives  $\partial^{G,\omega,\phi}_{\mB} \;  \err_\dim(\mB) |_{B = 0}$ of the multiplicative error in terms of the directional derivatives $\{\partial_{\eta}^m \; \err_\dim(\eta\mB) |_{\eta = 0}:\mB\in \R^{n\times n}_{\sym}, m \in \N_0\}$. This will simplify our task to analyzing derivatives with respect to a scalar parameter $\eta,$ rather than a matrix $\mB$. 

\begin{lemma}\label{lem:polarization} Suppose that for any symmetric matrix $\mB\in\R^{\dim\times\dim}_{\sym}$ and any $\der\in\N_0,$ the directional derivative $\limsup_{\dim \rightarrow \infty} |\partial_\eta^\der\;\err_{\dim}(\eta\mB) |_{\eta = 0}|$ is finite. Then, for any graph $G,$ any function $\tau:E(G)\rightarrow \N_0$, and any injective labeling function $\phi: V(G) \hookrightarrow [|V(G)|],$ $ \limsup_{\dim \rightarrow \infty} |\partial^{G,\tau,\phi}_{\mB}\err_{\dim}(\mB)|_{B = 0}|$ is finite.
\end{lemma}
We defer the proof of \Cref{lem:polarization} to the end of this section (\Cref{app:polarization}). In light of this lemma, our new goal is to show that for any $\der \in \N_0$ and any $\rnk \times \rnk$ symmetric matrix $B$, $$\limsup_{\dim \rightarrow \infty} \big|\partial_\eta^\der\;\err_{\dim}(\eta\mB) |_{\eta = 0}\big| < \infty.$$
Recalling the definition of the multiplicative error $\err_\dim$ from \eqref{eq:error-def-recall} and the fact that the normalized signal matrix $\rW$ is rotationally invariant, it is not too hard to see that $\err_{\dim}(\eta\mB)$ depends on $\mB$ only through the eigenvalues of $\mB$. Hence, without loss of generality, we assume that $\mB$ is a diagonal matrix, which further simplifies our goal to showing
\begin{align*}
    \limsup_{\dim \rightarrow \infty} \big| \partial_\eta^\der\;\err_{\dim}(\eta\mB) |_{\eta = 0} \big|< \infty \quad \text{ for any } \mB = \diag(b_1, b_2, \dotsc, b_\rnk).
\end{align*}

\paragraph{Step 2: Change of Measure.} Before computing the derivatives of  $\err_\dim$, we rewrite it in a more convenient form using a change of measure argument of \citep{guionnet2005fourier}. Before stating the resulting formula, we introduce relevant properties of the R-transform, some of which were  already stated in \Cref{def:R-transform}. 
\begin{fact}[Properties of R-transform {\citep{guionnet2005fourier,nica2006lectures,mingo2017free}}]\label{fact:R} Let $\mu$ be a probability measure on $\R$, whose support lies in the interval $[-r,r]$ for some finite $r>0$. The R-transform of $\mu,$ denoted by $\calR_{\mu}:\mathbb{D}_r\bydef \{z \in \C: |z|<\tfrac{1}{6r}\}\rightarrow\R,$  satisfies the following properties:
\begin{enumerate}[(a)]
    \item $\calR_\mu$ is analytic.
    \item $\calR_\mu$ satisfies $S_\mu(\calR_\mu(z)+\frac{1}{z})=z$ for all $z \in \mathbb{D}_r\backslash \{0\},$ where $S_\mu$ is the Stieltjes transform of $\mu$ (see \Cref{def:R-transform}).
    \item $\calR_\mu$ has the convergent power series expansion $\calR_\mu(z)=\sum_{\ii=1}^\infty \frcum_i(\mu)z^{i-1}$ on $\mathbb{D}_r,$ where $\{\frcum_i(\mu): i \in \N\}$ are the free cumulants of $\mu$. 
    \item For any $z \in \C$ such that $|z| \leq \tfrac{1}{32r}$, $|\calR_\mu(x)| \leq 32 r$.
    \item  The integral of $\calR_\mu$ satisfies the following identity:
    \begin{align*}
        \int_0^{\vb} \calR_{\mu}(x)\diff x=\vb \calR_{\mu}(\vb)  - \int_{\R} \ln  (1+\vb \calR_{\mu}(b)-\vb\lambda)\diff \mu(\lambda)\quad\forall\; b \in \mathbb{D}_r.
    \end{align*}
\end{enumerate}
\end{fact}
\begin{proof} Claims (a,c) are proved in \citep[Theorem 17]{mingo2017free}, claim (d) follows by combining the standard free cumulant bound $|\frcum_i(\mu)| \leq 16 r$ \citep[Prop. 13.15]{nica2006lectures}  with claim (c), and claims (b,e) are proved in \citep[Property 12 and pg. 439]{guionnet2005fourier}.
\end{proof}
The change-of-measure argument from \citep{guionnet2005fourier} gives the following alternative formula for the multiplicative error. 

\begin{lemma} \label{lem:guionnet-error}  For any $\rnk \times \rnk$ diagonal matrix $\mB = \diag(b_1, \dotsc, b_\rnk)$, there exists $\epsilon > 0$ such that for any  sufficiently large $\dim$ and for any $\eta \in (-\epsilon, \epsilon)$:
\begin{subequations} \label{eq:giuonnet-error}
\begin{align}
    \err_\dim(\eta B) & = \frac{\E\left[ e^{\frac{\dim \rF(\eta)}{2}} \mathsf{cutoff}(\dim\|\tilde{\rS}(\eta) - \mI_\rnk\|_{\fr}^2) \right]}{\E[\mathsf{cutoff}(\dim\|{\rS} - \mI_\rnk\|_{\fr}^2)]}.
\end{align}
In the above display, the random variable $\rF(\eta)$ is defined as:
\begin{align}
    \rF(\eta) \bydef \eta \cdot  \langle\tilde{\rS}(\eta) - \mI_\rnk,\mB \Gamma(\eta)\rangle  +  \sum_{k=1}^\rnk \eta (b_k - b_{k+1}) \cdot \langle \tilde{\rS}_k(\eta)^{+} - \mI_k,\overline{\rS}_k(\eta)\rangle\quad\text{with }b_{n+1}\bydef 0,
\end{align}
where the random matrices $\rS, \tilde{\rS}(\eta), \overline{\rS}(\eta)$ are constructed using $\rz_1, \dotsc, \rz_\dim \explain{i.i.d.}{\sim} \gauss{0}{\mI_\rnk}$ as follows:
\begin{align}\label{eq:def-Sbar-Stilde}
    \rS \bydef \frac{1}{\dim} \sum_{i=1}^\dim \rz_i \rz_i^\top, \quad \tilde{\rS}(\eta) \bydef \frac{1}{\dim} \sum_{i=1}^\dim \mD_i(\eta) \cdot \rz_i \rz_i^\top \cdot  \mD_i(\eta), \quad  \overline{\rS}(\eta) \bydef \frac{1}{\dim} \sum_{i=1}^\dim \lambda_i \cdot  \mD_i(\eta) \cdot \rz_i \rz_i^\top \cdot  \mD_i(\eta).
\end{align}
\end{subequations}
We sometimes omit the dependence on $\eta$ in the notations for brevity. In the above equations, 
\begin{itemize}
    \item For each $k \in [\rnk]$, $\tilde{\rS}_k \bydef \tilde{\rS}[1:k,1:k]$ and $\overline{\rS}_k \bydef \overline{\rS}[1:k,1:k]$ denote the $k \times k$ matrices formed by the first $k$ rows and columns of $\tilde{\rS}, \overline{\rS}$, respectively, and $\tilde{\rS}_k^+$ denotes the pseudo-inverse of $\tilde{\rS}_k$.
    \item $\lambda_{1:\dim}$ denote the eigenvalues of the normalized signal matrix $\rW.$
    \item $\mGamma(\eta) \bydef \calR_{\mu_{\rW}}(\eta \mB) = \diag(\calR_{\mu_{\rW}}(\eta b_1), \dotsc, \calR_{\mu_{\rW}}(\eta b_\rnk))$, where $\calR_{\mu_{\rW}}$ denotes the R-transform of $\mu_{\rW}$, the empirical spectral measure of $\rW$. 
    \item For each $i \in [\dim]$, $\mD_i(\eta) \bydef (\mI_n + \eta \cdot B \Gamma(\eta) - \lambda_i \eta \cdot \mB)^{-\frac{1}{2}}$.
\end{itemize}
Lastly, the function $\mathsf{cutoff}:\R \to \R$ is any smooth cutoff function that satisfies:
    \begin{align*}
    \mathsf{cutoff}(x) = 1 \text{ if }x \leq 4 \rnk, \quad \mathsf{cutoff}(x) \in (0,1)  \text{ if } x \in (4 \rnk,8 \rnk), \quad \mathsf{cutoff}(x) = 0 \text{ if }x\in [8 \rnk,\infty).
\end{align*}
\end{lemma}
\begin{remark}\label{rem:guionnet} All quantities that appear in the formula given in \Cref{lem:guionnet-error} are well-defined.   To see this, note that \Cref{assump:signal}(b) guarantees that for all $\dim$ large enough, the eigenvalues of the normalized signal matrix $\rW$ are contained in  $[-r,r]$ for some $r \in [0,\infty)$, which does not depend on $\dim$. Hence, for sufficiently large $\dim$ and any $\eta \in (-\epsilon, \epsilon)$ with $\epsilon \bydef (64 r \max_{i \in [\rnk]} |b_i|)^{-1}$, the R-transform values $\calR_{\mu_{\rW}}(\eta b_1), \dotsc, \calR_{\mu_{\rW}}(\eta b_\rnk)$ are well-defined by \Cref{fact:R}(d). Moreover, for each $i \in [\dim]$, the diagonal matrix $\mI_n + \eta \cdot B \Gamma(\eta) - \lambda_i \eta \cdot \mB$ is strictly positive definite and so has well-defined inverse-square-root since for any $k \in [\rnk]$,
\begin{align} \label{eq:Dmat-lb}
    (\mI_n + \eta \cdot B \Gamma(\eta) - \lambda_i \eta \cdot \mB)[k,k] & \bydef 1 + \eta b_k \calR_{\mu_{\rW}}(\eta b_k) - \eta b_k \lambda_i \explain{}{\in} [\tfrac{1}{3}, 2] \quad \text{ by \Cref{fact:R}(d).}
\end{align}
\end{remark}

\paragraph{Step 3: Exchanging Derivatives and Expectation.} Using the formula for $\err_\dim(\eta \mB)$, we obtain the following formula for $\partial_\eta^\der \err_\dim(\eta \mB)$:
\begin{align} \label{eq:deriv-exchange}
    \partial_\eta^\der \err_\dim(\eta\mB) \big|_{\eta = 0} & =\frac{\E\Big[\partial_{\eta}^\der \Big( e^{\frac{\dim \rF(\eta)}{2}} \cdot \mathsf{cutoff}(\dim\|\tilde{\rS}(\eta) - \mI_\rnk\|_{\fr}^2)\Big) \Big|_{\eta = 0} \Big]}{\E[\mathsf{cutoff}(\dim\|{\rS} - \mI_\rnk\|_{\fr}^2)]},
\end{align}
where the exchange of the derivative and expectation is justified by the following technical lemma.

\begin{lemma} \label{lem:DCT} Let $\epsilon >0$ be the constant provided by \Cref{lem:guionnet-error}. Then, for all sufficiently large $\dim$, 
\begin{align*}
    \E\left[ \sup_{\eta \in [-\frac{\epsilon}{2},\frac{\epsilon}{2}]} \left| \partial_{\eta}^\der \left( e^{\frac{\dim \rF(\eta)}{2}} \cdot \mathsf{cutoff}(\dim\|\tilde{\rS}(\eta) - \mI_\rnk\|_{\fr}^2) \right) \right| \right] < \infty.
\end{align*}
\end{lemma}

\paragraph{Step 4: Derivative Estimates.} To complete the proof, we will need to estimate the derivatives of the functions $\eta \mapsto \rF(\eta)$ and $\eta \mapsto  \mathsf{cutoff}(\dim\|\tilde{\rS}(\eta) - \mI_\rnk\|_{\fr}^2)$ at $\eta = 0$, which is done in the following lemma.

\begin{lemma} \label{lem:deriv-est}For any $m \in \N_0$ and any $p \in \N$, 
\begin{align*}
    \left\| \frac{\diff^m}{\diff \eta^m} \; \rF(\eta) \bigg|_{\eta = 0} \right\|_{p} & \lesssim \dim^{-1}, \quad   \left\| \frac{\diff^m}{\diff \eta^m} \; \mathsf{cutoff}(\dim\|\tilde{\rS}(\eta) - \mI_\rnk\|_{\fr}^2) \bigg|_{\eta = 0} \right\|_{p} \lesssim 1.
\end{align*}
\end{lemma}

\paragraph{Step 5: Conclusion.} We can now complete the proof of \Cref{prop:sphint}, taking these intermediate results for granted. We continue our analysis from \eqref{eq:deriv-exchange}. First, we lower bound $\E[\mathsf{cutoff}(\dim\|{\rS} - \mI_\rnk\|_{\fr}^2)]$, which appears in the denominator of \eqref{eq:deriv-exchange}. Recalling the definition of $\mathsf{cutoff}: \R \to \R$ from \Cref{lem:guionnet-error} and using Markov's inequality, we have:
\begin{align*}
    \E[\mathsf{cutoff}(\dim\|{\rS} - \mI_\rnk\|_{\fr}^2)] & \geq \P(\dim\|{\rS} - \mI_\rnk\|_{\fr}^2 \leq 4 \rnk) \geq 1 - \frac{\dim \E[\|{\rS} - \mI_\rnk\|_{\fr}^2]}{4 \rnk} \explain{(a)}{=} 1 - \frac{2 \rnk}{4 \rnk} = \frac{1}{2},
\end{align*}
where step (a) follows by computing $\E[\|{\rS} - \mI_\rnk\|_{\fr}^2]$ for the Wishart matrix $\rS \bydef \tfrac{1}{\dim} \sum_i \rq_i \rq_i^\top$ (here $\rq_{1:\dim} \explain{i.i.d.}{\sim} \gauss{0}{\mI_\rnk}$). Plugging this bound into \eqref{eq:deriv-exchange}, we obtain:
\begin{align}
    &\left|\partial_\eta^\der \err_\dim(\eta,\mB) \big|_{\eta = 0} \right|  \lesssim  \left|\E\left[\partial_{\eta}^\der \left( e^{\frac{\dim \rF(\eta)}{2}} \cdot \mathsf{cutoff}(\dim\|\tilde{\rS}(\eta) - \mI_\rnk\|_{\fr}^2)\right) \bigg|_{\eta = 0} \right] \right| \nonumber \\
    & \qquad {\leq}  \left|\sum_{k = 0}^m \binom{m}{k} \E\left[ \partial_{\eta}^{k} e^{\frac{\dim \rF(\eta)}{2}} \big|_{\eta = 0} \cdot \partial_{\eta}^{m-k} \mathsf{cutoff}(\dim\|\tilde{\rS}(\eta) - \mI_\rnk\|_{\fr}^2) \big|_{\eta = 0}  \right]\right| &\text{[by product rule of derivatives]}\nonumber\\
    & \qquad\lesssim \sum_{k=0}^m \left\|\partial_{\eta}^{k} e^{\frac{\dim \rF(\eta)}{2}} \big|_{\eta = 0}\right\|_2 \cdot \left\| \partial_{\eta}^{m-k} \mathsf{cutoff}(\dim\|\tilde{\rS}(\eta) - \mI_\rnk\|_{\fr}^2) \big|_{\eta = 0} \right\|_2  & \text{[using Hölder's ineq.]} \nonumber\\
    & \qquad\lesssim \max_{k \in [m]} \left\|\partial_{\eta}^{k} e^{\frac{\dim \rF(\eta)}{2}} \big|_{\eta = 0}\right\|_2 & \text{[by \Cref{lem:deriv-est}]}. \label{eq:deriv-sub}
\end{align}
To simplify this bound further, we compute $\partial_{\eta}^{k} e^{\frac{\dim \rF(\eta)}{2}}$ using the chain rule (or the Faa di Bruno formula):
\begin{align*}
    \partial_{\eta}^{k} e^{\frac{\dim \rF(\eta)}{2}} & = \sum_{\substack{\pi \in \calP([k]) \\ \pi = \{B_1, B_2, \dotsc, B_{|\pi|}\}}} e^{\frac{\dim \rF(\eta)}{2}} \cdot \prod_{i=1}^{|\pi|} \frac{\dim \partial_{\eta}^{|B_i|} \rF(\eta)}{2},
\end{align*}
where the sum ranges over all partitions $\pi$ of $[k] = \{1, 2, \dotsc, k\},$ $|\pi|$ denotes the number of blocks in $\pi,$ and $B_1, B_2, \dotsc, B_{|\pi|}$ represent these blocks. We evaluate the derivative at $\eta = 0$, observe that $\rF(0) = 0$ (see \Cref{lem:guionnet-error}), and substitute the derivative formula in \eqref{eq:deriv-sub} to obtain the bound:
\begin{align*}
    \left|\partial_\eta^\der \err_\dim(\eta,\mB) \big|_{\eta = 0} \right|  &\lesssim \max_{k \in [m]} \max_{\substack{\pi \in \calP([k]) \\ \pi = \{B_1, B_2, \dotsc, B_{|\pi|}\}}} \left\| \prod_{i=1}^{|\pi|} \dim \cdot \partial_{\eta}^{|B_i|} \rF(\eta) \big|_{\eta=0}\right\|_2  \\ & \leq  \max_{k \in [m]} \max_{\substack{\pi \in \calP([k]) \\ \pi = \{B_1, B_2, \dotsc, B_{|\pi|}\}}} \left\| \frac{1}{|\pi|}\sum_{i=1}^{|\pi|} \dim^{|\pi|} \cdot \left|\partial_{\eta}^{|B_i|} \rF(\eta) \big|_{\eta=0} \right|^{|\pi|}\right\|_2 & \text{[by AM-GM ineq.]} \\  &\lesssim \max_{k \in [m]} \max_{\substack{\pi \in \calP([k]) \\ \pi = \{B_1, B_2, \dotsc, B_{|\pi|}\}}} \sum_{i=1}^{|\pi|} \left(\dim \cdot \left\|  \partial_{\eta}^{|B_i|} \rF(\eta) \big|_{\eta=0} \right\|_{2|\pi|}\right)^{|\pi|}  \\
    &  \lesssim 1 &\text{[by \Cref{lem:deriv-est}]},
\end{align*}
which completes the proof of \Cref{prop:sphint}. The remainder of this section is devoted to proving the intermediate results stated in \Cref{lem:guionnet-error,lem:DCT,lem:deriv-est}.

\subsection{Proof of \texorpdfstring{\Cref{lem:polarization}}{lem:polarization}}\label{app:polarization} 
\begin{proof} We will find it helpful to view a symmetric matrix $\mB\in\R^{\rnk\times\rnk}$ as a vector $\mathsf{vec}(\mB) \in \R^p$ with $p = n(n+1)/2$, whose entries consist of the upper triangular entries of the matrix $\mB:$
\begin{align*}
        \mathsf{vec}(\mB) \bydef (\mB_{1,1},\dotsc,\mB_{1,\rnk},\mB_{2,2},\dotsc, \mB_{2,\rnk},\dotsc,\mB_{\rnk\rnk})\in \R^{p}.
\end{align*}
Then, the function $\err_\dim(\mB)$ can be viewed as the function $f_\dim: \R^p \to \R$ defined by $f_\dim(\vb) \bydef \err_\dim(\mathsf{vec}^{-1}(\vb))$. With this new notation, our goal is to show that:
\begin{align}
 \limsup_{\dim \rightarrow \infty} \big|\partial_\eta^m f_\dim (\eta \vb) \big|_{\eta =0}  \big|<\infty \; &\forall \; \vb  \in  \R^p, \; m \in \N_0 \nonumber \\  
&  \implies \limsup_{\dim \rightarrow \infty} \big|\partial_{b_{k_1}} \partial_{b_{k_2}} \dotsb \partial_{b_{k_m}} f_\dim (\vb) \big|_{\vb=0}  \big| < \infty \; \forall \; m \in \N_0, \; k_1, \dotsc, k_m \in [p].  \label{eq:polarization-implication}
\end{align}
Note that if $m=0,$ then the implication in the RHS above immediately holds since $f_\dim(0)=\err_{\dim}(0)=1<\infty,$ recalling the definition of $\err_{\dim}$ from \eqref{eq:error-def-recall}. Hence, we assume $m\in\N$ in the remainder of the proof. The basic idea is to relate the mixed partial derivatives of $f_\dim$ to the directional derivatives using the polarization formula. Towards this goal, for any $\der \in \N$, we define the multi-linear map $T_\der$ as follows:
\begin{align*}
    T_\der:\underbrace{\R^{p}\times\cdots\times \R^{p}}_{\der}\rightarrow\R, \quad T_\der(\vu_1,\dotsc,\vu_\der)\bydef\sum_{\kk_1,\dotsc, \kk_\der=1}^p\partial_{b_{\kk_1}} \cdots \partial_{b_{\kk_\der}} f_{\dim}(b) \big|_{b = 0_p} \cdot \vu_1[\kk_1]\cdots \vu_\der[\kk_\der].
\end{align*}
This allows us to express any mixed partial derivative of order $\der$ of $f_{\dim}$ as:
\begin{align} \label{eq:polarization}
    \partial_{b_{\kk_1}} \cdots \partial_{b_{\kk_\der}} f_{\dim}(b) \big|_{b = 0_p} &=T_{\der}(\ve_{\kk_1},\dotsc,\ve_{\kk_\der}) \quad \text{ where $e_{1:p}$ denote the standard basis vectors in $\R^p$} \nonumber \\
    &= \frac{1}{\der!}\sum_{k=1}^\der (-1)^{\der-k}\sum_{\substack{E\subset [\der]:\\ |\mE|=k}}T_{\der}(e_E,\dotsc,e_E),\quad\text{where }e_E\bydef \sum_{\ell\in E}\ve_{k_\ell},
\end{align}
where the last equality follows from the polarization formula \citep{thomas2014polarization}, which we can apply since $T_m$ is multi-linear and symmetric in the inputs. Note that each term   $T_\der(e_E,\dotsc,e_E)$ which appears on the RHS is exactly the directional derivative of $f_{\dim}$ of order $\der$ at 0 along $e_E:$ 
\begin{align*}
   T_\der(e_E,\dotsc,e_E)\bydef \sum_{\kk_1,\dotsc, \kk_\der=1}^p\partial_{b_{\kk_1}} \cdots \partial_{b_{\kk_\der}} f_{\dim}(b) \big|_{b = 0} \cdot e_E[\kk_1]\cdots e_E[\kk_\der] = \partial_{\eta}^m f_\dim(\eta \cdot e_{E}) \big|_{\eta = 0},
\end{align*}
which is $O(1)$ by the assumption in \eqref{eq:polarization-implication}. Hence, the implication \eqref{eq:polarization-implication} is immediate. 
\end{proof}

\subsection{Proof of \texorpdfstring{\Cref{lem:guionnet-error}}{lem:guionnet-error}}
\begin{proof} The proof closely follows the argument in \citep{guionnet2005fourier}.  Consider a diagonal symmetric matrix $\mB\in\R^{\rnk \times \rnk} = \diag(b_1, b_2, \dotsb, b_\rnk)$ and  $\eta \in [-\epsilon,\epsilon]$, where $\epsilon$ is as defined in \Cref{rem:guionnet}. Our goal is to study the multiplicative error $\err_\dim(\eta \mB)$ between the spherical integral $\sphint_\dim(\eta \mB)$ and its asymptotic approximation $e^{\dim \sphintlim_\dim(\eta \mB)}$, where:
\begin{align}\label{eq:guionnet-recall}
   \err_{\dim}(\eta\mB) \bydef \frac{\sphint_{\dim}(\eta B)}{e^{\dim\sphintlim_{\dim}(\eta \mB)}}, \quad  \sphint_{\dim}(\eta B) \bydef \E \left[ e^{\frac{\eta\dim}{2} \sum_{\kk,\ll=1}^\rnk \rW[\kk,\ll] \mB[\kk,\ll]} \right], \quad \sphintlim_{\dim}(\mB)\bydef \frac{1}{2} \sum_{\ii= 1}^\infty \frac{\frcum_i(\mu_{\rW})}{\ii} \cdot  \Tr[\mB^\ii],
\end{align}
where $\rW$ denotes the normalized signal matrix with eigendecomposition $\rW = \rO \diag(\lambda_{1:\dim}) \rO^\top$.
\paragraph{Step 1: Sampling a Haar Matrix Using a Gaussian Matrix.}Let $\rQ \bydef \rO[1:\dim, 1: \rnk] \in \R^{\dim \times \rnk}$ denote the first $\rnk$ eigenvectors of $\rW$. Then,  we can write $\sphint_\dim(\eta \mB)$ as:
\begin{align}\label{eq:sphint_numer}
    \sphint_{\dim}(\eta B)\bydef\E \left[ e^{\frac{\eta\dim}{2} \sum_{\kk,\ll=1}^\rnk \rW[\kk,\ll] \mB[\kk,\ll]} \right]=\E \left[ e^{\frac{\eta\dim}{2} \ip{\rQ^\top \mLambda \rQ}{\mB}} \right].
\end{align}
Note that since $\rQ$ is formed by picking the first $n$ columns of a uniformly random orthogonal matrix $\rO \sim \unif{\O(\dim)}$, we have that $\rV \sim \unif{\O(\dim,\rnk)}$. We will find it helpful to sample $\rQ$ by orthogonalizing a Gaussian matrix $\rZ$. Specifically, we introduce:
\begin{align} \label{eq:QR-Z}
    \rZ = \rQ \rR, \text{ the QR decomposition of } \rZ \bydef \begin{bmatrix}
        \rz_1& \rz_2& \dotsc&\rz_{\dim}\end{bmatrix}^\top, 
\end{align}
where we recall that $\rz_{1:\dim} \explain{i.i.d.}{\sim} \gauss{0}{I_\rnk}.$ It is well-known that (see, e.g., \citep[Proposition 4]{tropp2012comparison}) the matrix $\rQ$ generated using the above procedure satisfies:
\begin{align}\label{eq:QR}
    \rQ\sim\mathrm{Unif}(\O(\dim,\rnk)),\quad \text{ $\rQ, \rS\explain{\eqref{eq:def-Sbar-Stilde}}{=}\frac{1}{\dim} \sum_{i=1}^\dim \rz_i \rz_i^\top$ are independent.}
\end{align}
Hence, combining \eqref{eq:guionnet-recall} and \eqref{eq:sphint_numer}, we can write $\err_\dim(\eta \mB)$ as:
\begin{align} \label{eq:err-com}
    \err_\dim(\eta \mB) \bydef e^{-\dim \sphintlim_\dim(\eta \mB)} \cdot \E\left[ e^{\frac{\eta\dim}{2} \ip{\rQ^\top \mLambda \rQ}{\mB}} \right],
\end{align}
where $\rQ$ has been generated as in \eqref{eq:QR-Z}.  Since the QR decomposition of $\rZ$ can be unstable when the covariance matrix $\rS \bydef \tfrac{1}{\dim}\sum_{i} \rz_i \rz_i^\top$ in \eqref{eq:QR-Z} is ill-conditioned, we will find it helpful to restrict the expectation above to the event where the matrix $\rS$ close to its expectation $\E[\rS] = \mI_\rnk$, and hence, is well-conditioned.\footnote{This will play an important role in ensuring that the derivative and expectation can be safely exchanged when we differentiate $\err_{\dim}(\eta \mB)$ with respect to $\eta;$ see \Cref{lem:DCT}.} To this end, we use the smooth cut-off function $\mathsf{cutoff}:\R \to \R$ introduced in the statement of \Cref{lem:guionnet-error}, whose properties are restated below:
    \begin{align*}
    \mathsf{cutoff}(x) = 1 \text{ if }x \leq 4 \rnk, \quad \mathsf{cutoff}(x) \in (0,1)  \text{ if } x \in (4 \rnk,8 \rnk), \quad \mathsf{cutoff}(x) = 0 \text{ if }x\in [8 \rnk,\infty).
\end{align*}
Since $\rS, \rQ$ are independent (recall \eqref{eq:QR}), we can write \eqref{eq:err-com} as:
\begin{align*}
     \err_\dim(\eta \mB) \bydef \frac{e^{-\dim \sphintlim_\dim(\eta \mB)}}{\E[\mathsf{cutoff}(\dim\|{\rS} - \mI_\rnk\|_{\fr}^2)]} \cdot \E\left[ e^{\frac{\eta\dim}{2} \ip{\rQ^\top \mLambda \rQ}{\mB}} \cdot \mathsf{cutoff}(\dim\|{\rS} - \mI_\rnk\|_{\fr}^2)\right].
\end{align*}
\paragraph{Step 2: Change of Measure.} Following \citep{guionnet2005fourier}, rather than expressing $\err_\dim$ in terms of the i.i.d. standard Gaussian random vectors $\rz_{1:\dim}$ in \eqref{eq:QR-Z}, we will rewrite it in terms of independent Gaussian random vectors $\tilde{\rz}_{1:\dim}$ with a covariance matrix chosen through a change-of-measure argument. Specifically, we introduce the random variables (cf. \eqref{eq:QR-Z}):
\begin{subequations} \label{eq:QR-change-of-measure}
\begin{align}
    \tilde{\rz}_{i}(\eta) &\explain{$\indep$}{\sim} \gauss{0}{\mD_i^2(\eta)} \; \forall \; i \in [\dim], \quad \tilde{\rS}(\eta) \bydef \frac{1}{\dim} \sum_{i=1}^\dim \tilde{\rz_i}(\eta) \tilde{\rz_i}(\eta)^\top, \\ \tilde{\rZ}(\eta) &= \tilde{\rQ}(\eta) \tilde{\rR}(\eta), \text{ the QR decomposition of } \tilde{\rZ}(\eta) \bydef [\tilde{\rz}_1(\eta), \tilde{\rz}_2(\eta), \dotsc, \tilde{\rz}_{\dim}(\eta)]^\top,
\end{align}
where the matrices $\mD_1(\eta), \dotsc, \mD_\dim(\eta)$ are as defined in the statement of \Cref{lem:guionnet-error}:
\begin{align} \label{eq:D_i-recall}
   \mD_i(\eta) \bydef (\mI_n + \eta \cdot B \Gamma(\eta) - \lambda_i \eta \cdot \mB)^{-\frac{1}{2}} \; \forall \; i \in [\dim], \text{ with } \mGamma(\eta) \bydef \calR_{\mu_{\rW}}(\eta \mB) = \diag(\calR_{\mu_{\rW}}(\eta b_1), \dotsc, \calR_{\mu_{\rW}}(\eta b_\rnk)).
\end{align}
Here, $\lambda_{1:\dim}$ represent the eigenvalues of $\rW,$ and $\calR_{\mu_{\rW}}$ denotes the R-transform of $\mu_{\rW}$, the empirical spectral measure of $\rW$. 
\end{subequations}
The likelihood ratio between the distributions of $\tilde{\rz}_{1:\dim}(\eta)$ and $\rz_{1:\dim}$ is given by:
\begin{align} 
   &\frac{\diff \gauss{0}{\mD_1^2(\eta)} \otimes \dotsb \otimes \gauss{0}{\mD_\dim^2(\eta)}}{\diff \gauss{0}{\mI_\rnk} \otimes \dotsb \otimes \gauss{0}{\mI_\rnk}}(\tilde{z}_1, \dotsc, \tilde{z}_\dim) = \exp\left( \frac{1}{2}  \left(\sum_{i=1}^\dim   \|\tilde{z}_i\|^2 -  \tilde{z}_i^\top D_i(\eta)^{-2}\tilde{z}_i - \ln \det(\mD_i^2(\eta)) \right)
\right) \nonumber\\
& \explain{\eqref{eq:D_i-recall}}{=} \exp\left( \frac{1}{2}  \left(\sum_{i=1}^\dim  \eta   (\lambda_i  \tilde{z}_i^\top  \mB  \tilde{z_i} -  \tilde{z_i}^\top \mB \Gamma(\eta) \tilde{z_i}) - \ln \det(\mD_i^2(\eta)) \right)
\right) \nonumber \\ 
   & =  \exp\left( \frac{\eta}{2} \left( \sum_{i=1}^\dim \lambda_i  \cdot \tilde{z}_i^\top  \mB  \tilde{z_i} -  \tilde{z_i}^\top \mB \Gamma(\eta) \tilde{z_i} \right) - \dim \sphintlim_\dim(\eta \mB) + \frac{\dim \eta \ip{\mB}{\mGamma(\eta)}}{2}\right), \label{eq:likelihood}
\end{align}
where the last step follows by recalling the formula for $\mD_{1:\dim}^2(\eta)$ from \eqref{eq:D_i-recall} and noting that:
\begin{align*}
   - \sum_{i=1}^\dim \ln\det(D_i^2(\eta))   &\explain{\eqref{eq:D_i-recall}}{=} \sum_{i=1}^ \dim \ln \det(\mI_\rnk + \eta \mB \Gamma(\eta) - \lambda_i \eta \mB) \\ &\explain{\eqref{eq:D_i-recall}}{=} \sum_{k=1}^\rnk \sum_{i=1}^\dim \ln(1+ \eta b_k \calR_{\mu_{\rW}}(\eta b_k) - \lambda_i \eta b_k) \\
   & = \dim \sum_{k=1}^\rnk \int_{\R} \ln(1+ \eta b_k \calR_{\mu_{\rW}}(\eta b_k) - \lambda \eta b_k) \diff \mu_{\rW}(\lambda)\\
   & = \dim \sum_{k=1}^\rnk \left(  \eta b_k \calR_{\mu_{\rW}}(\eta b_k) - \int_0^{\eta b_k} \calR_{\mu_{\rW}}(x) \diff x \right)  &\text{[by \Cref{fact:R}(e)]} \\
   &= \dim \eta\ip{\mB}{ \mGamma(\eta)} - \dim \sum_{k=1}^\rnk \sum_{i=1}^\infty \frac{\frcum_i(\mu_\dim)}{i} \cdot (\eta b_k)^{i} &\text{[by \Cref{fact:R}(c)]} \\
   & \explain{\eqref{eq:guionnet-recall}}{=}   \dim \eta \ip{\mB}{ \mGamma(\eta)} - 2\dim \sphintlim_\dim(\eta \mB).
\end{align*}
Using the likelihood ratio in \eqref{eq:likelihood} to transform the random variables $\rz_{1:\dim}, \rQ, \rR$ from \eqref{eq:QR-Z} to the random variables $\tilde{\rz}_{1:\dim}(\eta), \tilde{\rQ}(\eta), \tilde{\rR}(\eta)$ defined in \eqref{eq:QR-change-of-measure}, we arrive at the following formula for $\err_\dim(\eta \mB)$:
\begin{subequations}\label{eq:pre-cleanup}
\begin{align} 
    \err_\dim(\eta \mB) \bydef \frac{\E\left[ e^{ \frac{\dim \rF(\eta)}{2} } \mathsf{cutoff}(\dim\|{\tilde{\rS}(\eta)} - \mI_\rnk\|_{\fr}^2) \right]}{\E[\mathsf{cutoff}(\dim\|{\rS} - \mI_\rnk\|_{\fr}^2)]}, 
\end{align}
where:
\begin{align}
    \rF(\eta) \bydef \eta \cdot \bigg( - \ip{\mGamma(\eta)}{\mB} +  \underbrace{\ip{\tilde{\rQ}(\eta)^\top \mLambda \tilde{\rQ}(\eta)}{\mB}}_{(\spadesuit)}   -  \underbrace{ \frac{1}{\dim} \sum_{i=1}^\dim \tilde{z}_i^\top ( \lambda_i \mB - \mB \Gamma(\eta)) \tilde{\rz_i}}_{(\diamondsuit)} \bigg).
\end{align}
\end{subequations}
\paragraph{Step 3: Conclusion.} Finally, we clean up the formula in \eqref{eq:pre-cleanup} so that it is more conducive to differentiating with respect to $\eta$:
\begin{itemize}
    \item First, note that the term $(\spadesuit)$ depends on $\tilde{\rQ}(\eta)$, which was the $Q$-factor in the QR decomposition of the matrix $\tilde{\rZ} \bydef [\tilde{\rz}_{1:\dim}(\eta)]^\top$ (recall \eqref{eq:QR-change-of-measure}). Since the derivatives of $Q$-factors are not easy to work with, we will eliminate $\rQ(\eta)$ by expressing $\mB$ as a telescoping sum:
    \begin{align*}
        \mB & = \diag(b_1, b_2, \dotsc, b_\rnk) = \sum_{k=1}^{\rnk} (b_k - b_{k+1}) \cdot \mI_{\rnk,k}  \text{ where } b_{\rnk+1} \bydef 0, \; \mI_{\rnk,k} \bydef \begin{bmatrix} \mI_{k} & 0 \\ 0 & 0 \end{bmatrix} \in \R^{\rnk \times \rnk} \text{ $\forall$ } k \in [\rnk].
    \end{align*}
    Hence, the term $(\spadesuit)$ in \eqref{eq:pre-cleanup} can be written as:
    \begin{align*}
        (\spadesuit) \bydef \ip{\rQ(\eta)^\top \mLambda \rQ(\eta)}{\mB} &= \sum_{k = 1}^{\rnk} (b_k - b_{k+1})  \ip{\tilde{\rQ}(\eta)^\top \mLambda \tilde{\rQ}(\eta)}{\mI_{\rnk,k}}  = \sum_{k = 1}^{\rnk} (b_k - b_{k+1})  \ip{\mLambda}{\tilde{\rQ}(\eta) \mI_{\rnk,k} \tilde{\rQ}(\eta)^\top}.
    \end{align*}
    Since the columns of $\tilde{\rQ}(\eta)$ provide an orthonormal basis for the column span of $\tilde{\rZ}(\eta) \bydef [\rz_{1:\dim}(\eta)]^\top$, $\tilde{\rQ}(\eta) \mI_{\rnk,k} \tilde{\rQ}(\eta)^\top$ is the projection matrix that projects onto the column span of $\tilde{\rZ}_k(\eta) \in \R^{\dim \times k}$, the matrix formed by picking the first $k$ columns of $\tilde{\rZ}_k(\eta)$. Using the usual least squares formula for the projection matrix, we find that $\tilde{\rQ}(\eta) \mI_{\rnk,k} \tilde{\rQ}(\eta)^\top = \tilde{\rZ}_k(\eta) (\tilde{\rZ}_k(\eta)^\top \tilde{\rZ}_k(\eta))^{+} \tilde{\rZ}_k(\eta)^\top$ (where $^+$ denotes the pseudo-inverse). Hence,
    \begin{align}
          (\spadesuit) \bydef \ip{\rQ(\eta)^\top \mLambda \rQ(\eta)}{\mB} &= \sum_{k=1}^\rnk (b_k - b_{k+1}) \ip{\tilde{\rZ}_k^\top(\eta) \mLambda \tilde{\rZ}_k(\eta)}{(\tilde{\rZ}_k(\eta)^\top \tilde{\rZ}_k(\eta))^{+}}  \nonumber \\
          & = \sum_{k = 1}^\rnk (b_k - b_{k+1}) \cdot \ip{\overline{\rS}_k(\eta)}{\tilde{\rS}_k(\eta)^{+}}, \label{eq:spade-simplify}
    \end{align}
    where the last step holds by recalling that for each $k \in [\rnk]$, the matrices $\overline{\rS}_k(\eta), \tilde{\rS}_k(\eta)$ were defined in \Cref{lem:guionnet-error} as the $k \times k$ matrices formed by selecting the first $k$ rows and columns of the matrices $\overline{\rS}(\eta), \tilde{\rS}(\eta),$ where:
    \begin{align*}
        \tilde{\rS}(\eta) &\explain{\eqref{eq:def-Sbar-Stilde}}{=}\frac{1}{\dim} \sum_{i=1}^\dim  \mD_i(\eta) \cdot {\rz}_i {\rz}_i^\top \cdot  \mD_i(\eta)\explain{(\#)}{=} \frac{1}{\dim} \sum_{i=1}^\dim  \tilde{\rz}_i(\eta) \tilde{\rz}_i(\eta)^\top\\
        \overline{\rS}(\eta)  &\explain{\eqref{eq:def-Sbar-Stilde}}{=}\frac{1}{\dim} \sum_{i=1}^\dim \lambda_i \cdot \mD_i(\eta) \cdot {\rz}_i {\rz}_i^\top \cdot  \mD_i(\eta)\explain{(\#)}{=} \frac{1}{\dim} \sum_{i=1}^\dim \lambda_i \cdot \tilde{\rz}_i(\eta) \tilde{\rz}_i(\eta)^\top.
    \end{align*}
    In the above display, the steps marked $(\#)$ follow from making the dependence of the Gaussian vectors $\tilde{\rz}_{1:\dim}(\eta)$ on $\eta$ explicit by writing:
    \begin{align*}
        \tilde{\rz}_i(\eta)  = \mD_i(\eta) \rz_i \; \forall \; i \in [\dim], \quad \text{ where } {\rz}_{1:\dim} \explain{i.i.d.}{\sim} \gauss{0}{\mI_\rnk}.
    \end{align*}
\item Next, we observe that the term $(\diamondsuit)$ in \eqref{eq:pre-cleanup} can also be written in terms of $\tilde{\rS}(\eta),\bar{\rS}(\eta):$
    \begin{align} \label{eq:diamondsuit}
        (\diamondsuit) & \bydef \frac{1}{\dim} \sum_{i=1}^\dim \lambda_i  \cdot \tilde{\rz}_i(\eta)^\top  \mB  \tilde{\rz_i}(\eta) -  \tilde{\rz_i}(\eta)^\top \mB \Gamma(\eta) \tilde{\rz_i}(\eta) = \langle \mB,\overline{\rS}(\eta)\rangle - \langle\mB \Gamma(\eta),\tilde{\rS}(\eta)\rangle.
    \end{align}

\end{itemize}
Combining the simplified expressions for the terms $(\spadesuit), (\diamondsuit)$ in \eqref{eq:spade-simplify} and \eqref{eq:diamondsuit}, we obtain the following formula for $\err_\dim(\eta \mB)$:
\begin{align*} 
    \err_\dim(\eta \mB) \bydef \frac{\E\left[ e^{ \frac{\dim \rF(\eta)}{2} } \mathsf{cutoff}(\dim\|{\tilde{\rS}(\eta)} - \mI_\rnk\|_{\fr}^2) \right]}{\E[\mathsf{cutoff}(\dim\|{\rS} - \mI_\rnk\|_{\fr}^2)]}, 
\end{align*}
where:
\begin{align*}
    \rF(\eta) &\bydef  -\eta \ip{\mGamma(\eta)}{\mB} +{\eta} \cdot \sum_{k = 1}^\rnk (b_k - b_{k+1}) \cdot \ip{\overline{\rS}_k(\eta)}{\tilde{\rS}_k(\eta)^{+}}  - \eta \ip{\mB}{\overline{\rS}(\eta)} + \eta \ip{\mB \Gamma(\eta)}{\tilde{\rS}(\eta)} \\
    & = \eta \ip{\mB \Gamma(\eta)}{\tilde{\rS}(\eta)-\mI_{\rnk}} +{\eta} \cdot \sum_{k = 1}^\rnk (b_k - b_{k+1}) \cdot \ip{\overline{\rS}_k(\eta)}{\tilde{\rS}_k(\eta)^{+}-\mI_{k}}, 
\end{align*}
as claimed. 
\end{proof}

\subsection{Proof of \Cref{lem:DCT}}
\begin{proof}[Proof of \Cref{lem:DCT}] Let $\epsilon >0$ be the constant provided by \Cref{lem:guionnet-error}. Our goal is to show that for any sufficiently large $\dim$, 
\begin{align*}
     \E\Bigg[ \sup_{\eta \in [-\frac{\epsilon}{2},\frac{\epsilon}{2}]} \Big| \partial_{\eta}^\der \Big( e^{\frac{\dim \rF(\eta)}{2}} \cdot \mathsf{cutoff}(\dim\|\tilde{\rS}(\eta) - \mI_\rnk\|_{\fr}^2) \Big) \Big| \Bigg] < \infty.
\end{align*}
Recalling the formula for $\rF(\eta)$ from \Cref{lem:guionnet-error}, we can write $e^{\frac{\dim \rF(\eta)}{2}} \cdot \mathsf{cutoff}(\dim\|\tilde{\rS}(\eta) - \mI_\rnk\|_{\fr}^2)$ as:
\begin{align} \label{eq:calG-intro}
    e^{\frac{\dim \rF(\eta)}{2}} \cdot \mathsf{cutoff}(\dim\|\tilde{\rS}(\eta) - \mI_\rnk\|_{\fr}^2) = \mathcal{G}(\eta, \rQ),
\end{align}
where $\rQ \in \R^{\dim \times \rnk}$ is the matrix whose rows are the standard Gaussian random vectors $\rq_{1:\dim}$, and the function $\mathcal{G}: (-\epsilon, \epsilon) \times \R^{\dim \times \rnk}$ is defined as:
\begin{align} \label{eq:mathcal-G}
    &G(\eta, \mQ) \bydef  \\ & \;  \exp\left(\eta  \ip{\tilde{S}(\eta, \mQ) - \mI_\rnk}{\mB \Gamma(\eta)}  +  \sum_{k=1}^\rnk \eta (b_k - b_{k+1})  \ip{\tilde{S}_k(\eta,Q)^{+} - \mI_k}{\overline{S}_k(\eta,Q)} \right) \cdot \mathsf{cutoff}(\dim \|\tilde{S}(\eta,\mQ) - \mI_\rnk\|_{\fr}^2), \nonumber
\end{align}
where the matrices $\tilde{S}(\eta,\mQ), \overline{S}(\eta,\mQ)$ are defined as:
\begin{align} \label{eq:tilde-S-mat-func}
    \tilde{S}(\eta, \mQ) \bydef \frac{1}{\dim} \sum_{i=1}^\dim D_i(\eta) \cdot q_i q_i^\top \cdot D_i(\eta), \quad  \overline{S}(\eta, \mQ) \bydef \frac{1}{\dim}  \sum_{i=1}^\dim \lambda_i \cdot D_i(\eta) \cdot q_i q_i^\top \cdot  D_i(\eta).
\end{align}
In the above equations, $q_{1:\dim}$ denote the rows of $\mQ$. Moreover, for each $k \in \rnk$, $\tilde{S}_k(\cdot), \overline{S}_k(\cdot)$ denote the $k \times k$ submatrices of $\tilde{S}(\cdot), \overline{S}(\cdot)$ formed by the first $k$ rows and columns, and $\tilde{S}_k(\cdot)^+$ denotes the pseudo-inverse of $\tilde{S}_k(\cdot)$. Note that the function $\mathcal{G}$ is a smooth (infinitely differentiable) function on the domain $(-\epsilon,\epsilon) \times \R^{\dim \times \rnk}$. Indeed,  for any $\eta_0 \in (-\epsilon, \epsilon)$ and any $\mQ_0 \in \R^{\dim \times \rnk}$, one of the following two cases holds:
\begin{itemize}
    \item \textbf{Case 1:} $\mathsf{cutoff}(\dim \|\tilde{S}(\eta_0,\mQ_0) - \mI_\rnk\|_{\fr}^2) \neq 0$. Recalling the definition of the $\mathsf{cutoff}$ function from \Cref{lem:guionnet-error}, this happens if $\|\tilde{S}(\eta_0,\mQ_0) - \mI_\rnk\|_{\fr}^2 \leq \tfrac{8\rnk}{\dim}$. If $\dim > 8 \rnk$, then $\tilde{S}(\eta_0,\mQ_0)$ is invertible. By the continuity of the function $(\eta, \mQ) \mapsto \tilde{S}(\eta, \mQ)$, we can find an open neighborhood $\mathcal{N}$ around $(\eta_0,\mQ_0)$ such that $S(\eta, \mQ)$ is invertible in this neighborhood. Hence, in this neighborhood, we can safely replace the pseudo-inverse in the definition of $\mathcal{G}$ in \eqref{eq:mathcal-G} by the matrix inverse $\tilde{S}(\eta,\mQ)^{-1}$. An inspection of \eqref{eq:mathcal-G} shows that $\mathcal{G}$ is a composition of smooth functions on $\mathcal{N}$, and hence is also smooth on $\mathcal{N}$.  
    \item \textbf{Case 2:} $\mathsf{cutoff}(\dim \|\tilde{S}(\eta_0,\mQ_0) - \mI_\rnk\|_{\fr}^2)  = 0$. Recalling the definition of the $\mathsf{cutoff}$ function from \Cref{lem:guionnet-error}, this happens if $\|\tilde{S}(\eta_0,\mQ_0) - \mI_\rnk\|_{\fr}^2 > \tfrac{8\rnk}{\dim}$. By the continuity of the map $(\eta,\mQ) \mapsto \|\tilde{S}(\eta,\mQ) - \mI_\rnk\|_{\fr}^2$, we can find an open neighborhood $\mathcal{N}$ containing $(\eta_0,\mQ_0)$ so that $\|\tilde{S}(\eta,\mQ) - \mI_\rnk\|_{\fr}^2 > \tfrac{8\rnk}{\dim}$ in this neighborhood, and so $\mathcal{G}(\eta,\mQ)$ is identically zero in this neighborhood. Consequently, all derivatives of $\mathcal{G}(\eta,\mQ)$ exist and are identically zero in $\mathcal{N}$.
\end{itemize}
This case-analysis shows that for any $\der \in \N$, and for any $\eta$ such that $|\eta| \leq \tfrac{\epsilon}{2}$, $\partial_{\eta}^\der \mathcal{G}(\eta,\mQ)$ exists and is non-zero only on the set:
\begin{align} \label{eq:mathcal-S}
    \mathcal{S}_\dim \bydef \left\{(\eta,\mQ) \in [-\tfrac{\epsilon}{2},\tfrac{\epsilon}{2}] \times \R^{\dim \times \rnk} : \|\tilde{S}(\eta,\mQ) - \mI_\rnk\|_{\fr}^2 \leq \tfrac{8\rnk}{\dim}\right\}.
\end{align}
Hence,
\begin{align*}
    \E\left[ \sup_{\eta \in [-\frac{\epsilon}{2},\frac{\epsilon}{2}]} \left| \partial_{\eta}^\der \left( e^{\frac{\dim \rF(\eta)}{2}} \cdot \mathsf{cutoff}(\dim\|\tilde{\rS}(\eta) - \mI_\rnk\|_{\fr}^2) \right) \right| \right] & \explain{\eqref{eq:calG-intro}}{=}  \E\left[ \sup_{\eta \in [-\frac{\epsilon}{2},\frac{\epsilon}{2}]} \left|  \partial^\der_\eta \mathcal{G}(\eta,\rQ) \right| \right] \leq \sup_{(\eta,\mQ) \in \mathcal{S}_\dim} \left|  \partial^\der_\eta \mathcal{G}(\eta,\mQ) \right|.
\end{align*}
Since continuous functions are uniformly bounded on compact sets, the above upper bound is guaranteed to be finite if we can check that $\mathcal{S}_\dim$ is compact. The definition of $\mathcal{S}_\dim$ in \eqref{eq:mathcal-S} guarantees that it is closed. For boundedness, we observe that for any $(\eta,\mQ) \in \mathcal{S}_\dim$, we have: 
\begin{align*}
    \|\mQ\|_{\fr}^2  &= \sum_{i=1}^\dim \|\vq_i\|^2  \leq \tfrac{4}{3}\sum_{i=1}^\dim \vq_i^\top \mD_i(\eta)^2 \vq_i & \text{[by \Cref{rem:guionnet}, $\mD_i^2(\eta) \succeq \tfrac{3}{4} \mI_\rnk$]} \\
    &  \explain{\eqref{eq:tilde-S-mat-func}}{=} \tfrac{4\dim}{3} \Tr[\tilde{\mS}(\eta,\mQ)]  \\& \leq \tfrac{4\dim}{3}\left( \rnk + \sqrt{\rnk} \|\tilde{\mS}(\eta,\mQ) - \mI_\rnk\|_{\fr} \right) & \text{[since $|\Tr[\tilde{\mS}(\eta,\mQ)] - \Tr[\mI_\rnk]| \leq \sqrt{\rnk} \|\tilde{\mS}(\eta,\mQ) - \mI_\rnk\|_{\fr}$]} \\
    & \explain{\eqref{eq:mathcal-S}}{\leq} \tfrac{4\dim}{3}  \left( \rnk + \tfrac{\sqrt{8\rnk^2}}{\sqrt{\dim}} \right) <\infty.
\end{align*}
This confirms that $\mathcal{S}_\dim$ is compact and completes the proof of the lemma. 
\end{proof}

\subsection{Proof of \Cref{lem:deriv-est}}
\begin{proof} Recall that our goal is to show that for any  $m \in \N_0$ and any $p \in \N$, 
\begin{align} \label{eq:deriv-est-goal}
    \left\| \frac{\diff^m}{\diff \eta^m} \; \rF(\eta) \bigg|_{\eta = 0} \right\|_{p} & \lesssim \dim^{-1}, \quad   \left\| \frac{\diff^m}{\diff \eta^m} \; \mathsf{cutoff}(\dim\|\tilde{\rS}(\eta) - \mI_\rnk\|_{\fr}^2) \bigg|_{\eta = 0} \right\|_{p} \lesssim 1.
\end{align}
The function $\rF(\eta)$ is defined as:\footnote{Note that we replaced pseudo-inverses $\tilde{\rS}_k(\eta)^{+}_k$ with the matrix inverses $\tilde{\rS}_k(\eta)^{-1}$. This is because $\tilde{\rS}_k(\eta)$ is invertible with probability $1$. To see this, note that $\tilde{\rS}_k(\eta) = \tfrac{1}{\dim} \tilde{\rZ}_k(\eta)^\top \tilde{\rZ}_k(\eta)$ where $\tilde{\rZ}_k(\eta)$ denotes the $\dim \times k$ matrix formed by picking the first $k$ columns of the matrix $\tilde{\rZ} \bydef [\tilde{\rz}_1(\eta), \dotsc, \tilde{\rz}_\dim(\eta)]^\top$. Since the matrix $\tilde{\rZ}_k(\eta)$ has independent Gaussian entries, it has a density with respect to the Lebesgue measure and hence has full column rank with probability $1$, which guarantees the almost sure invertibility of $\tilde{\rS}_k(\eta) = \tfrac{1}{\dim} \tilde{\rZ}_k(\eta)^\top \tilde{\rZ}_k(\eta).$ } \begin{align} \label{eq:rF-recall}
    \rF(\eta) \bydef \eta \cdot  \ip{\tilde{\rS}(\eta) - \mI_\rnk}{\mB \Gamma(\eta)}  +  \sum_{k=1}^\rnk \eta (b_k - b_{k+1}) \cdot \ip{\tilde{\rS}_k(\eta)^{-1} - \mI_k}{\overline{\rS}_k(\eta)},
\end{align}
where the random matrices $\rS, \tilde{\rS}(\eta), \overline{\rS}(\eta)$ are constructed using $\rz_1, \dotsc, \rz_\dim \explain{i.i.d.}{\sim} \gauss{0}{\mI_\rnk}$ as follows:
\begin{align} \label{eq:rS-recall}
    \rS \bydef \frac{1}{\dim} \sum_{i=1}^\dim \rz_i \rz_i^\top, \quad \tilde{\rS}(\eta) \bydef \frac{1}{\dim} \sum_{i=1}^\dim \mD_i(\eta) \cdot \rz_i \rz_i^\top \cdot  \mD_i(\eta), \quad  \overline{\rS}(\eta) \bydef \frac{1}{\dim} \sum_{i=1}^\dim \lambda_i \cdot  \mD_i(\eta) \cdot \rz_i \rz_i^\top \cdot  \mD_i(\eta),
\end{align}
In the above equations, 
\begin{itemize}
    \item For each $k \in [\rnk]$, $\tilde{\rS}_k \bydef \tilde{\rS}[1:k,1:k]$ and $\overline{\rS}_k \bydef \overline{\rS}[1:k,1:k]$ denote the $k \times k$ matrices formed by the first $k$ rows and columns of $\tilde{\rS}, \overline{\rS}$, and $\tilde{\rS}_k^+$ denotes the pseudo-inverse of $\tilde{\rS}_k$.
    \item $\lambda_{1:\dim}$ denote the eigenvalues of the normalized signal matrix $\rW.$
    \item $\mGamma(\eta) \bydef \calR_{\mu_{\rW}}(\eta \mB) = \diag(\calR_{\mu_{\rW}}(\eta b_1), \dotsc, \calR_{\mu_{\rW}}(\eta b_\rnk))$, where $\calR_{\mu_{\rW}}$ denotes the R-transform of $\mu_{\rW}$, the empirical spectral measure of $\rW.$ 
    \item For each $i \in [\dim]$, $\mD_i(\eta) \bydef (\mI_n + \eta \cdot B \Gamma(\eta) - \lambda_i \eta \cdot \mB)^{-\frac{1}{2}}$.
    \item $\mathsf{cutoff}:\R \to [0,1]$ is a compactly supported smooth function.
\end{itemize}
Most of the work will be involved in showing the derivative estimates for $\rF(\eta)$ in \eqref{eq:deriv-est-goal}, and the derivative estimates for $\mathsf{cutoff}(\dim\|\tilde{\rS}(\eta) - \mI_\rnk\|_{\fr}^2)$ will follow as a byproduct.  To analyze $\rF(\eta)$, we will find it helpful to center the random matrices that appear in \eqref{eq:rF-recall} by their expectations, which are computed in the following claim.
\begin{claim} \label{claim:deriv-E} We have, $\E[\rS] = \E[\tilde{\rS}(\eta)] = \mI_\rnk$ and $\E[\overline{\rS}(\eta)] = \Gamma(\eta)$.
\end{claim}
These formulas follow from simple computations, which we postpone to the end of the proof. To provide some intuition regarding the upcoming calculations, note that the random matrices $\rS, \tilde{\rS}(\eta), \overline{\rS}(\eta)$ are averages of $\dim$ independent, mean zero random matrices, so we expect that:
\begin{align*}
   \| \rS - \mI_{\dim} \|_{\fr} & = O_{\P}\left( \tfrac{1}{\sqrt{\dim}} \right), \quad  \|\tilde{\rS}(\eta) - \mI_{\dim}\|_{\fr}  = O_{\P}\left( \tfrac{1}{\sqrt{\dim}} \right), \quad  \|\overline{\rS} - \Gamma(\eta)\|_{\fr} = O_{\P}\left( \tfrac{1}{\sqrt{\dim}} \right),
\end{align*}
and so
\begin{align*}
    |\rF(\eta)| & \leq |\eta| \cdot  \|\tilde{\rS}(\eta) - \mI_\rnk\|_{\fr}\|\mB \Gamma(\eta)\|_{\fr}  +  \sum_{k=1}^\rnk |\eta| |b_k - b_{k+1}| \cdot \|\tilde{\rS}_k(\eta)^{+} - \mI_k\|_{\fr}\|\overline{\rS}_k(\eta)\|_{\fr} =  O_{\P}\left( \tfrac{1}{\sqrt{\dim}} \right).
\end{align*}
This estimate seems inadequate to obtain the bound claimed in \eqref{eq:deriv-est-goal}, which seems to require an improved estimate of the form $\rF(\eta) = O_\P(\tfrac{1}{\dim})$. To obtain such an estimate, we rewrite $\rF(\eta)$ as:
\begin{align*}
      \rF(\eta) \bydef \eta \cdot  \ip{\tilde{\rS}(\eta) - \mI_\rnk}{\mB \Gamma(\eta)}  +  \sum_{k=1}^\rnk \eta (b_k - b_{k+1}) \cdot \ip{\mI_k - \tilde{\rS}_k(\eta) + \rE_k(\eta)}{\overline{\rS}_k(\eta)},
\end{align*}
by decomposing $\tilde{\rS}_k(\eta)^{-1}$ into its first-order approximation and a second-order error term $\rE_k(\eta)$:
\begin{align*}
    \tilde{\rS}_k(\eta)^{-1}  & = (\mI_k + \tilde{\rS}_k(\eta) - \mI_k)^{-1} = \mI_{k} - (\tilde{\rS}_k(\eta) - \mI_k) + \rE_k(\eta) \text{ where } \rE_k(\eta) \bydef \tilde{\rS}_k(\eta)^{-1} + \tilde{\rS}_k(\eta) - 2 \mI_k \; \forall \; k \in [\rnk].
\end{align*}
We also center the matrix $\overline{\rS}_k(\eta)$ by its expectation $\Gamma_k(\eta)$ (see \Cref{claim:deriv-E}) to obtain:
\begin{align}
    \rF(\eta) & = \eta \cdot  \ip{\tilde{\rS}(\eta) - \mI_\rnk}{\mB \Gamma(\eta)}  +  \sum_{k=1}^\rnk \eta (b_k - b_{k+1}) \cdot \ip{\mI_k - \tilde{\rS}_k(\eta)}{\overline{\rS}_k(\eta)} + \sum_{k=1}^\rnk \eta (b_k - b_{k+1}) \cdot \ip{\rE_k(\eta)}{\overline{\rS}_k(\eta)} \nonumber \\
    & = \sum_{k=1}^\rnk \eta (b_k - b_{k+1}) \cdot \ip{\mI_k - \tilde{\rS}_k(\eta)}{\overline{\rS}_k(\eta) - \Gamma_k(\eta)} + \sum_{k=1}^\rnk \eta (b_k - b_{k+1}) \cdot \ip{\rE_k(\eta)}{\overline{\rS}_k(\eta)}, \label{eq:rF-centered}
\end{align}
where $\Gamma_k(\eta)$ is the $k \times k$ submatrix formed by the first $k$ rows and columns of $\Gamma(\eta)$. To finish the proof we will need the following derivative estimates for the error terms $\rE_k(\eta), \tilde{\rS}_k(\eta) - \mI_k, \overline{\rS}_k(\eta) - \Gamma_k(\eta).$ 
\begin{claim}\label{claim:deriv} For any $m \in \N_0$ and any $p \in \N$, 
\begin{align*}
   \left\| \|  \rS -  \mI_\rnk  \|_{\fr} \right\|_{p} \lesssim \dim^{-1/2}, \quad  \left\| \|  \tilde{\rS}^{(\der)}(0) - \ind_{\der = 0} \cdot \mI_\rnk  \|_{\fr} \right\|_{p} \lesssim \dim^{-1/2}, \quad  \left\|  \|  \overline{\rS}^{(m)}(0) - \mGamma^{(m)}(0)   \|_{\fr} \right\|_p \lesssim \dim^{-1/2},
\end{align*}
where $\tilde{\rS}^{(\der)}(0),  \overline{\rS}^{(\der)}(0)$ denote the $\der$th derivatives of $\tilde{\rS}^{(\der)}(\eta),  \overline{\rS}^{(\der)}(\eta)$ at $\eta = 0$ and $\ind_{\der = 0}$ denotes the indicator function which evaluates to $1$ when $\der = 0$ and is zero otherwise. 
\end{claim}
\begin{claim}\label{claim:deriv-2} For any $m \in \N_0, p \in \N, k \in [\rnk]$, $\left\| \|  \rE_k^{(m)}(0)  \|_{\fr} \right\|_{p} \lesssim \dim^{-1}$.
\end{claim}
We first finish the proof of \Cref{lem:deriv-est} taking these claims for granted. To obtain the derivative estimate for $\rF(\eta)$ claimed in \eqref{eq:deriv-est-goal}, we differentiate \eqref{eq:rF-centered} using the product rule for derivatives:
\begin{align} 
    &\rF^{(m)}(0)   = m  \sum_{k=1}^\rnk (b_k - b_{k+1}) \cdot \partial_{\eta}^{m-1} \left(\ip{\mI_k - \tilde{\rS}_k(\eta)}{\overline{\rS}_k(\eta) - \Gamma_k(\eta)} \right) \bigg|_{\eta = 0} \nonumber \\& \hspace{8cm} + m \sum_{k=1}^\rnk (b_k - b_{k+1}) \cdot \partial_{\eta}^{m-1} \left( \ip{\rE_k(\eta)}{\overline{\rS}_k(\eta)} \right) \bigg|_{\eta = 0} \nonumber \\
    & = \sum_{k=1}^\rnk \sum_{\ell=0}^{m-1} m  \binom{m-1}{\ell} (b_k - b_{k+1})  \left( \ip{\ind_{\ell=0} \cdot \mI_l- \tilde{\rS}_k^{(\ell)}}{\overline{\rS}_k^{(\der-\ell-1)}(0) - \Gamma_k^{(\der - \ell - 1)}(0)} + \ip{\rE_k^{(\ell)}(0)}{\overline{\rS}^{(m-\ell-1)}_k(0)} \right). \label{eq:rF-deriv-formula-final}
\end{align}
In both of the two steps above, we used the product rule for derivatives: for any two functions $G_1, G_2 : \R \to \R^{\rnk \times \rnk}$,
\begin{align*}
    \partial_{\eta}^{\der} \ip{G_1(\eta)}{G_2(\eta)} & = \sum_{\ell =0}^m \binom{m}{\ell} \cdot \ip{G_1^{(\ell)}(\eta)}{G_2^{(m-\ell)}(\eta)}.
\end{align*}
Using the above formula for $\rF^{(m)}(0)$, we can easily bound $\|\rF^{(m)}(0)\|_{p}$:
\begin{align*}
  \|  \rF^{(m)}(0)\|_{p} & \lesssim  \sum_{k=1}^\rnk \sum_{\ell=0}^{m-1}\left\| \|\tilde{\rS}_k^{(\ell)}-\ind_{\ell=0} \cdot \mI_\ell\|_{\fr} \right\|_{2p} \cdot \left\|\|\overline{\rS}_k^{(\der-\ell-1)}(0) - \Gamma_k^{(\der - \ell - 1)}(0)\|_{\fr}\right\|_{2p} \\ & \hspace{2cm} + \sum_{k=1}^\rnk \sum_{\ell=0}^{m-1} \left\|\|\rE_k^{(\ell)}(0)\|_{\fr}\right\|_{2p} \cdot \left\|\|\overline{\rS}^{(m-\ell-1)}_k(0)\|_{\fr}\right\|_{2p} & \text{[by Hölder's Ineq.]} \\
  & \lesssim \dim^{-1}  & \text{[by \Cref{claim:deriv,claim:deriv-2}]},
\end{align*}
which is exactly the estimate claimed in \Cref{lem:deriv-est}. To finish the proof of \Cref{lem:deriv-est}, we only need to prove \Cref{claim:deriv-E,claim:deriv,claim:deriv-2}.
\paragraph{Proof of \Cref{claim:deriv-E}.} Recall from \eqref{eq:rS-recall} that:
\begin{align} \label{eq:rS-recall-again}
     \rS \bydef \frac{1}{\dim} \sum_{i=1}^\dim \rz_i \rz_i^\top, \quad \tilde{\rS}(\eta) \bydef \frac{1}{\dim} \sum_{i=1}^\dim \mD_i(\eta) \cdot \rz_i \rz_i^\top \cdot  \mD_i(\eta), \quad  \overline{\rS}(\eta) \bydef \frac{1}{\dim} \sum_{i=1}^\dim \lambda_i \cdot  \mD_i(\eta) \cdot \rz_i \rz_i^\top \cdot  \mD_i(\eta),
\end{align}
where $\rz_{1:\dim} \explain{i.i.d.}{\sim} \gauss{0}{\mI_{\rnk}}$, we have:
\begin{align*}
    \E[\rS] & = \mI_{\dim}, \quad \E \tilde{\rS}(\eta)= \frac{1}{\dim} \sum_{i=1}^\dim \mD_i(\eta)^2, \quad  \E\overline{\rS}(\eta) \bydef \frac{1}{\dim} \sum_{i=1}^\dim \lambda_i \cdot  \mD_i(\eta)^2.
\end{align*}
To further simplify $ \E \tilde{\rS}(\eta), \E\overline{\rS}(\eta)$, we recall from \eqref{eq:rS-recall} that $\mD_i^2(\eta) \bydef (\mI_n + \eta \cdot B \calR_{\mu_{\rW}}(\eta \mB) - \lambda_i \eta \cdot \mB)^{-1}$, where $\mB = \diag(b_{1:\rnk})$ and $\calR_{\mu_{\rW}}(\cdot)$ denotes the R-transform of $\mu_{\rW} \bydef \tfrac{1}{\dim} \sum_i \delta_{\lambda_i}$.  Hence,
\begin{align*}
    &\E \tilde{\rS}(\eta)= \diag\left( \frac{1}{\dim} \sum_{i=1}^\dim \frac{1}{1 + \eta b_1 \calR_{\mu_{\rW}}(\eta b_1) - \lambda_i \eta b_1}, \dotsc,  \frac{1}{\dim} \sum_{i=1}^\dim\frac{1}{1 + \eta b_\rnk \calR_{\mu_{\rW}}(\eta b_\rnk) - \lambda_i \eta b_\rnk} \right) \\
     &=  \diag\left( \frac{\calS_{\mu_{\rW}}(\tfrac{1}{\eta b_1} + \calR_{\mu_{\rW}}(\eta b_1))}{\eta b_1}, \dotsc, \frac{\calS_{\mu_{\rW}}(\tfrac{1}{\eta b_\rnk} + \calR_{\mu_{\rW}}(\eta b_\rnk))}{\eta b_\rnk} \right) \hspace{2cm} \text{\bigg[since $\calS_{\mu_{\rW}}(x) \bydef \frac{1}{\dim} \sum_{i=1}^\dim \frac{1}{x-\lambda_i}$\bigg]} \\
     & = \mI_\dim \hspace{8.7cm} \text{[since $\calS_{\mu_{\rW}}^{-1}(x) = \calR_{\mu_{\rW}}(x) + \tfrac{1}{x}$  by \Cref{fact:R} (2)]}.
\end{align*}
The claimed formula for $\E\overline{\rS}(\eta)$ follows by an analogous computation:
\begin{align*}
    &\E \tilde{\rS}(\eta)= \diag\left( \frac{1}{\dim} \sum_{i=1}^\dim \frac{\lambda_i}{1 + \eta b_1 \calR_{\mu_{\rW}}(\eta b_1) - \lambda_i \eta b_1}, \dotsc,  \frac{1}{\dim} \sum_{i=1}^\dim\frac{\lambda_i}{1 + \eta b_\rnk \calR_{\mu_{\rW}}(\eta b_\rnk) - \lambda_i \eta b_\rnk} \right) \\ & = \diag\left( - \frac{1}{\eta b_1} + \frac{1}{\dim} \sum_{i=1}^\dim \frac{(\tfrac{1}{\eta b_1} + \calR_{\mu_{\rW}}(\eta b_1))}{1 + \eta b_1 \calR_{\mu_{\rW}}(\eta b_1) - \lambda_i \eta b_1}, \dotsc,  - \frac{1}{\eta b_\rnk} + \frac{1}{\dim} \sum_{i=1}^\dim \frac{(\tfrac{1}{\eta b_\rnk} + \calR_{\mu_{\rW}}(\eta b_\rnk))}{1 + \eta b_\rnk \calR_{\mu_{\rW}}(\eta b_\rnk) - \lambda_i \eta b_\rnk} \right)  \\
     &=  \diag\left( \frac{\calS_{\mu_{\rW}}(\tfrac{1}{\eta b_1} + \calR_{\mu_{\rW}}(\eta b_1)) \cdot (\tfrac{1}{\eta b_1} + \calR_{\mu_{\rW}}(\eta b_1)) - 1}{\eta b_1}, \dotsc, \frac{\calS_{\mu_{\rW}}(\tfrac{1}{\eta b_\rnk} + \calR_{\mu_{\rW}}(\eta b_\rnk)) \cdot (\tfrac{1}{\eta b_\rnk} + \calR_{\mu_{\rW}}(\eta b_\rnk))-1}{\eta b_\rnk} \right)  \\
     & = \diag(\calR_{\mu_{\rW}}(\eta b_1), \dotsc, \calR_{\mu_{\rW}}(\eta b_1)) \bydef \mGamma(\eta) \hspace{3cm} \text{[since $\calS_{\mu_{\rW}}^{-1}(x) = \calR_{\mu_{\rW}}(x) + \tfrac{1}{x}$  by \Cref{fact:R} (2)]}.
\end{align*}
This proves \Cref{claim:deriv-E}.
\paragraph{Proof of \Cref{claim:deriv}.} We will prove the estimate claimed for $\overline{\rS}(\eta)$, the argument for $\rS, \tilde{\rS}(\eta)$ is identical. Recall from \eqref{eq:rS-recall-again} that:
\begin{align*}
    \overline{\rS}(\eta) -\mGamma(\eta) \explain{\Cref{claim:deriv-E}}{=} \frac{1}{\dim} \sum_{i=1}^\dim \lambda_i \cdot \mD_i(\eta) \cdot (\rz_i \rz_i^\top - \mI_\rnk) \cdot  \mD_i(\eta). 
\end{align*}
Differentiating the above expression using the product rule, we find that:
\begin{align*}
     \overline{\rS}^{(\der)}(0) -\mGamma^{(\der)}(0) \explain{\Cref{claim:deriv-E}}{=}  \sum_{j = 0}^m \binom{m}{j} \cdot \frac{1}{\dim} \sum_{i=1}^\dim \lambda_i \cdot \mD_i^{(j)}(0) \cdot (\rz_i \rz_i^\top - \mI_\rnk) \cdot  \mD_i^{(\der-j)}(0),
\end{align*}
and so,
\begin{align*}
    &\left\|\|  \overline{\rS}^{(\der)}(0) -\mGamma^{(\der)}(0)\|_{\fr} \right\|_{p} \lesssim \max_{j \in \{0, 1, \dotsc, m\}}  \left\|\bigg\| \frac{1}{\dim} \sum_{i=1}^\dim \lambda_i \cdot \mD_i^{(j)}(0) \cdot (\rz_i \rz_i^\top - \mI_\rnk) \cdot  \mD_i^{(\der-j)}(0)\bigg\|_{\fr} \right\|_{p} \\
    & \quad \lesssim \max_{j \in \{0, 1, \dotsc, m\}} \max_{k, \ell \in [\rnk]}  \left\|\frac{1}{\dim} \sum_{i=1}^\dim \lambda_i \cdot \mD_i^{(j)}(0)[k,k] \cdot (\rz_i[k] \rz_i[\ell] - \delta_{kl}) \cdot  \mD_i^{(\der-j)}(0)[\ell] \right\|_{p}.
\end{align*}
Note that the expression inside $\|\cdot\|_{p}$ is a weighted linear combination of independent and centered sub-exponential random variables. The weights are uniformly bounded by a $\dim$-independent constant since:
\begin{itemize}
    \item \Cref{assump:signal}(a) guarantees $\max_{i \in [\dim]}|\lambda_i|$ is bounded by a $\dim$-independent constant for sufficiently large $\dim$.
    \item \Cref{rem:guionnet} guarantees the existence of a $\dim$-independent $\epsilon > 0$ such that for all sufficiently large $\dim$, $D_i(\eta)[k,k]$ is analytic on $\{z \in \C: |z| < \epsilon\}$, and so by Cauchy's formula,
    \begin{align*}
       |\mD_i^{(j)}(0)[k,k]| & = \frac{j!}{2\pi}\left|\oint_{|z| = \frac{\epsilon}{2}} \frac{\mD_i(z)[k,k]}{z^{j+1}} \diff z\right| \leq \frac{j! 2^j}{\epsilon^j} \sup_{z \in \C: |z| = \tfrac{\epsilon}{2}} |\mD_i(z)[j,j]| \explain{(a)}{\leq} \frac{j! 2^j}{\epsilon^j} \cdot \sqrt{\frac{4}{3}},
    \end{align*}
    where step (a) follows from \Cref{rem:guionnet} and \eqref{eq:Dmat-lb}. 
\end{itemize}
Now, applying standard moments bounds for sums of centered sub-exponential random variables (e.g., the subexponential Khintchine inequality \citep[Exercise 2.46]{Vershynin_2026}) gives:
\begin{align*}
    \left\|\|  \overline{\rS}^{(\der)}(0) -\mGamma^{(\der)}(0)\|_{\fr} \right\|_{p} &\lesssim \max_{j \in \{0, 1, \dotsc, m\}} \max_{k, \ell \in [\rnk]}  \left\|\frac{1}{\dim} \sum_{i=1}^\dim \lambda_i \cdot \mD_i^{(j)}(0)[k,k] \cdot (\rz_i[k] \rz_i[\ell] - \delta_{kl}) \cdot  \mD_i^{(\der-j)}(0)[\ell] \right\|_{p} \\ &\lesssim \dim^{-1/2}.
\end{align*}
This proves \Cref{claim:deriv}.
\paragraph{Proof of \Cref{claim:deriv-2}.}  Recall that for any $k \in [\rnk]$, $\rE_k(\eta) \bydef \tilde{\rS}_k(\eta)^{-1} + \tilde{\rS}_k(\eta) - 2 \mI_k$, where $\tilde{\rS}_k(\eta)$ denotes the $k \times k$ submatrix formed by the first $k$ rows and columns of $\tilde{\rS}(\eta)$. Our goal is to show that:
\begin{align*}
    \left\| \| \rE_k^{(\der)}(0)\|_{\fr}  \right\|_p \lesssim \dim^{-1} \quad \forall \; k \in [\rnk], \; \der \in \N_0, \; p \in \N.
\end{align*}
We consider two cases $\der = 0$ and $\der \geq 1$.
\begin{description}
    \item[Case 1: $\der = 0$.] In this situation, we need to estimate the norm of $\rE_k(\eta) \bydef \tilde{\rS}_k(\eta)^{-1} + \tilde{\rS}_k(\eta) - 2 \mI_k$. Recall from \eqref{eq:rS-recall-again} that $$\tilde{\rS}(\eta) \bydef \frac{1}{\dim} \sum_{i=1}^\dim \mD_i(\eta) \rz_i \rz_i^\top   \mD_i(\eta) \text{ where } \mD_i^2(\eta) \bydef (\mI_n + \eta \cdot B \calR_{\mu_{\rW}}(\eta \mB) - \lambda_i \eta \cdot \mB)^{-1}.$$ In particular when $\eta = 0$, these formulas simplify considerably since $\mD_i(0) = \mI_\rnk$, and so we have:
    \begin{align} \label{eq:eta-zero-simp}
        \tilde{\rS}(0) = \rS \bydef \frac{1}{\dim} \sum_{i=1}^\dim \rz_i \rz_i^\top, \quad \tilde{\rS}_k(0) = \rS_k,
    \end{align}
    where $\tilde{\rS}_k(0), \rS_k$ are the $k \times k$ matrices formed by picking the first $k$ rows and columns of $\tilde{\rS}(0), \rS$. Hence,
    \begin{align*}
        \rE_k(0) & = \rS_k^{-1} + \rS_k - 2 \mI_k.
    \end{align*}
    Then, we can express $\|\rE_k(0)\|_{\fr}^2$ as:
    \begin{align*}
    \|\rE_k(0)\|^2_{\fr}=\sum_{i=1}^k \frac{|\lambda_i(\rS_k)-1|^4}{\lambda_i^2(\rS_k)} \leq \frac{(\sum_{i=1}^k {|\lambda_i(\rS_k)-1|^2)^2}}{\lambda_{\rnk}^2(\rS)}  = \frac{\|\rS_k - \mI_k\|_{\fr}^4}{\lambda_{\rnk}^2(\rS)}  \leq \frac{\|\rS - \mI_\rnk\|_{\fr}^4}{\lambda_{\rnk}^2(\rS)}. 
\end{align*}
Using this estimate, we can obtain the desired bound on $\|\|\rE(0)\|_{\fr}\|_{p}$: \begin{align*}
    \|\|\rE(0)\|_{\fr}\|_{p} & =  \left\| \frac{\|\rS - \mI_\rnk\|_{\fr}^2}{\lambda_{\rnk}(\rS)}\right\|_{p} \explain{(a)}{\leq}  \left\| \frac{1}{\lambda_{\rnk}(\rS)}\right\|_{2p} \cdot \left\| \|\rS - \mI_\rnk\|_{\fr} \right\|_{4p}^2  \explain{(b)}{\lesssim} \frac{1}{\dim} \cdot \left\| \frac{1}{\lambda_{\rnk}(\rS)}\right\|_{2p} \explain{(c)}{\lesssim} \dim^{-1}.
\end{align*}
In the above display, step (a) used the Cauchy-Schwarz inequality, in step (b) we used the estimate $\left\| \|\rS - \mI_\rnk\|_{\fr} \right\|_{4p} \lesssim \dim^{-1/2}$ derived in the \Cref{claim:deriv}. Lastly in step (c), we used the bound:
\begin{align} \label{eq:wishart-condno}
    \| {\lambda_{\rnk}(\rS)}^{-1}\|_{2p} \lesssim 1
\end{align}on the inverse moments of the smallest eigenvalue of a Wishart matrix $\rS = \tfrac{1}{\dim} \sum_{i} \rz_i \rz_i^\top$, obtained in \citep[Thm. 2.2]{sarkar2026moment}. This proves the claimed estimate when $\der = 0$.
    \item [Case 2: $\der \geq 1$.] We first compute the derivatives of $\rE_k(\eta) \bydef  \tilde{\rS}_k(\eta) + \tilde{\rS}_k(\eta)^{-1} - 2 \mI_k$ using the derivative formula for matrix inverse (see, e.g., \citep[Cor. 24.10]{kriecherbauer2005existence}):
\begin{align*}
    \rE_k^{(\der)}(0) &= \tilde{\rS}_k^{(\der)}(0)   \\ & \quad + \sum_{\ell = 1}^m \sum_{\substack{j_{1:\ell} \in \N \\ j_1 + \dotsb + j_\ell = m}} (-1)^\ell \binom{m}{j_{1:\ell}} \cdot \tilde{\rS}_k(0)^{-1}  \tilde{\rS}_k^{(j_1)}(0) \tilde{\rS}_k(0)^{-1}  \tilde{\rS}_k^{(j_2)}(0)  \tilde{\rS}_k(0)^{-1} \dotsb \tilde{\rS}_k^{(j_\ell)}(0) \tilde{\rS}_k(0)^{-1} \\
    & \explain{\eqref{eq:eta-zero-simp}}{=} \tilde{\rS}_k^{(\der)}(0) - \rS_k^{-1} \tilde{\rS}_k^{(m)} \rS_k^{-1}  \\ & \quad + \sum_{\ell = 2}^m \sum_{\substack{j_{1:\ell} \in \N \\ j_1 + \dotsb + j_\ell = m}} (-1)^\ell \binom{m}{j_{1:\ell}} \cdot {\rS}_k^{-1}  \tilde{\rS}_k^{(j_1)}(0) \dotsb {\rS}_k^{-1}   \tilde{\rS}_k^{(j_\ell)}(0) {\rS}_k^{-1}.
\end{align*}
Using the triangle and Hölder's inequality we obtain,
\begin{align*}
    &\left\|\|\rE_k^{(\der)}(0)\|_{\fr}\right\|_{p} \\ &\lesssim  \left\|\|\tilde{\rS}_k^{(\der)}(0) - \rS_k^{-1} \tilde{\rS}_k^{(m)} \rS_k^{-1}\|_{\fr}\right\|_{p}  + \sum_{\ell = 2}^m  \sum_{\substack{j_{1:\ell} \in \N \\ j_1 + \dotsb + j_\ell = m}}  \left\| \| {\rS}_k^{-1} \tilde{\rS}_k^{(j_1)}(0) \dotsb \tilde{\rS}_k^{-1} \tilde{\rS}_k^{(j_\ell)}(0) {\rS}_k^{-1}\|_{\fr} \right\|_{p} \\
    & \lesssim \left\|\| \rS_k\tilde{\rS}_k^{(\der)}(0) \rS_k -  \tilde{\rS}_k^{(m)} \|_{\fr}\right\|_{3p} \cdot \left\| \|\rS_k^{-1}\|_{\fr} \right\|_{3p}^2 \\ & \qquad + \sum_{\ell = 2}^m  \sum_{\substack{j_{1:\ell} \in \N \\ j_1 + \dotsb + j_\ell = m}} \left\|  \|\rS_k^{-1}\|_{\fr} \right\|_{(2\ell+1)p}^{\ell + 1} \cdot  \left\|  \| \tilde{\rS}_k^{(j_1)}(0) \|_{\fr} \right\|_{(2\ell+1)p} \dotsb \left\|  \| \tilde{\rS}_k^{(j_\ell)}(0) \|_{\fr} \right\|_{(2\ell+1)p}.
    \end{align*}
We can simplify the above bound using \eqref{eq:wishart-condno} and the fact that for any $j \geq 1$,  $\|  \| \tilde{\rS}_k^{(j)}(0) \|_{\fr} \|_{p} \lesssim \dim^{-1/2}$ (see \Cref{claim:deriv}). Hence,
    \begin{align*}
    \left\|\|\rE_k^{(\der)}(0)\|_{\fr}\right\|_{p} & \lesssim \left\|\| \rS_k\tilde{\rS}_k^{(\der)}(0) \rS_k-  \tilde{\rS}_k^{(m)} \|_{\fr}\right\|_{3p}  + \sum_{\ell = 2}^m    \dim^{-\ell/2}  \lesssim  \underbrace{\left\|\| \rS_k\tilde{\rS}_k^{(\der)}(0) \rS_k -  \tilde{\rS}_k^{(m)} \|_{\fr}\right\|_{3p}}_{(\star)}  + \dim^{-1}.
\end{align*}
To estimate $(\star)$, we decompose $\rS_k$ as $\mI_k + {\rDelta}_k$ with $\rDelta_k \bydef \rS_k - \mI_k$ and obtain:
\begin{align*}
      &\left\|\|\rE_k^{(\der)}(0)\|_{\fr}\right\|_{p}  \lesssim \left\|\| \tilde{\rS}_k^{(\der)}(0) \rDelta_k + \rDelta_k \tilde{\rS}_k^{(\der)}(0) + \rDelta_k \tilde{\rS}_k^{(\der)}(0) \rDelta_k \|_{\fr}\right\|_{3p}  + \dim^{-1} \\
      & \lesssim  \left\|\| \tilde{\rS}_k^{(\der)}  \|_{\fr}\right\|_{6p} \cdot \left( \left\|\| \rDelta_k  \|_{\fr}\right\|_{6p} + \left\|\| \rDelta_k  \|_{\fr}\right\|_{12p}^2 \right) + \dim^{-1} &&\text{[by Hölder's inequality]} \\
      & \lesssim \left\|\| \tilde{\rS}_k^{(\der)}  \|_{\fr}\right\|_{6p} \cdot \left( \left\|\| \rS - \mI  \|_{\fr}\right\|_{6p} + \left\|\| \rS - \mI  \|_{\fr}\right\|_{12p}^2 \right) + \dim^{-1}  &&\text{[since $\rDelta_k \bydef \rS_k - \mI_k$]} \\
      & \lesssim \dim^{-1}   &&\text{[by \Cref{claim:deriv}]},
\end{align*}
which proves the desired estimate for $\der \geq 1$ and concludes the proof of \Cref{claim:deriv-2}.
\end{description}
\end{proof}
\section{Proofs of Graph Theoretic Results}\label{app:graph}
This section is devoted to the proofs of the various graph-theoretic results used in this paper.

\subsection{Preliminaries}
In this subsection, we present some preliminary results which are needed to prove the graph-theoretic results used in this paper. 
\paragraph{Cycle Space of a Graph.} We will frequently use a well-known formula relating the number of edges, vertices,  and connected components of a graph. To state this formula, we will need the following definition of the cycle space of a graph. We refer the reader to the textbooks by \citet[Chapter 5]{wallis2007beginner} or \citet[Chapter 4]{gross2018graph} for an accessible introduction to these concepts.
\begin{definition}[Cycle Space of a Graph and Linear Independence of Cycles {\citep[Section 4.6]{gross2018graph}}] Let $G$ be a graph. For any subset of edges $S \subset E(G)$, we can associate a vector $\ind_{S} \in \F_2^{E(G)}$, whose entries are indexed by the edges in the graph and are given by:
\begin{align*}
    \ind_S(e) & = \begin{cases}1 &\text{if } e \in S \\ 0 &\text{if } e \not\in S \end{cases} \quad \forall \; e \; \in \; E(G).
\end{align*}
The cycle space of a graph,  denoted by $\csp(G),$ is the subspace of $\F_2^{E(G)}$ spanned by the vectors $\{\ind_{C}: C \in \cyc(G)\}$, where $\cyc(G)$ denotes the set of all cycles of $G$. A collection of cycles $\calS \subset \cyc(G)$ is linearly independent if the associated vectors $\{\ind_C: C \in \calS \}$ are linearly independent elements of $\F_2^{E(G)}$.
\end{definition}
\begin{fact}[{\citep[Corollary 4.6.7]{gross2018graph}}]\label{fact:cyclomatic} For any graph $G$, $\mathrm{dim}(\csp(G)) = |E(G)| - |V(G)| + \cc(G)$.
\end{fact} 
\paragraph{A Useful Characterization of Partial Cactus Graphs.} Partial cactus graphs (\Cref{def:cactus}) play an important role in this paper. We will often use the following simple characterization to prove that a graph is a partial cactus.

\begin{lemma}\label{lem:partial-cactus-characterization} \begin{enumerate}[(a)] \item Let $G$ be a graph and let $\calS \subset \cyc(G)$ be a collection of edge-disjoint cycles of $G$ with $|S| = \mathrm{dim}(\csp(G)) =|E(G)|  - |V(G)| + \cc(G)$. Then, $\calS$ contains all cycles present in $G$ $(\calS = \cyc(G))$, and $G$ is a partial cactus. 
\item For any partial cactus $G$, $|\cyc(G)| = \mathrm{dim}(\csp(G)) = |E(G)|  - |V(G)| + \cc(G).$
\end{enumerate}
\end{lemma} 
\begin{proof} We prove claims (1) and (2) separately. \begin{enumerate} \item Note that since the cycles in $\calS$ are disjoint, they are linearly independent and so, by the hypothesis $|S| = \mathrm{dim}(\csp(G))$, $\mathrm{Span}(\{\ind_C: C  \in \calS\})$ is a subspace of $\csp(G)$ with dimension equal to the dimension of $\csp(G)$, which means that:
\begin{align*}
    \csp(G) =  \mathrm{Span}(\{\ind_C: C  \in \calS\}).
\end{align*}
Now, to show that any cycle $B \in \cyc(G)$ lies in $\calS$, we observe that $\ind_{B} \in \csp(G) = \mathrm{Span}(\{\ind_C: C  \in \calS\})$, so we can write $\ind_{B}$ as a sum of vectors in  $\mathrm{Span}(\{\ind_C: C  \in \calS\})$: 
\begin{align*}
    \ind_B & = \sum_{C \in \mathcal{A}} \ind_C \quad \text{ for some } \mathcal{A} \subset \calS.
\end{align*}
The LHS is an indicator function for a single cycle whereas the RHS is an indicator function of a union of $|\mathcal{A}|$ disjoint cycles. As a result, we must have $|\mathcal{A}| = 1$ and $\ind_B = \ind_C$ for some $C \in \calS$, which means $B \in \calS$. This shows that $\calS$ contains all cycles of $G$. From this we can also conclude that any two distinct cycles of $G$ are edge-disjoint, and so an edge can be a part of at most one cycle, which proves that $G$ is a partial cactus. 
\item Recall that $\csp{(G)} \bydef \mathrm{Span}\{\ind_C: C \in \cyc(G)\}$. Since the cycles of a partial cactus are edge-disjoint and hence linearly independent, we have that $\mathrm{dim}(\csp(G)) = |\cyc(G)|$, as claimed. 
\end{enumerate}
\end{proof}

\paragraph{Cycle Decomposition for Even Graphs.} We will frequently use the following well-known result, called Veblen's theorem.

\begin{fact}[Veblen's Theorem, see, e.g., {\citep[Theorem 1]{bollobas1998modern}}] \label{fact:veblen} The edge set of a graph $G$ can be written as a union of edge-disjoint cycles if and only if the degree of each vertex in the graph is even.
\end{fact}

\subsection{Proof of \Cref{prop:euler}}
\paragraph{Setup.} Recall that we are given a simple graph $G$ and an indexing function $\omega: E(G) \to \N$ on $G$. Our goal is to prove that the number of walks in any \underline{optimal} Euler decomposition $\calK$ of $(G,\omega)$ is bounded by:
\begin{align} \label{eq:graph-theory-goal}
         |\calK| \leq \cc(G) + \frac{|E(G)| + \|\omega\|}{2}  - |V(G)| \iff \cc(G) + \frac{|E(G)| + \|\omega\|}{2}  - |V(G)| - |\calK| \geq 0.
\end{align}
We introduce the main ideas involved in the proof as a few intermediate results in the following paragraphs.
By \Cref{fact:cyclomatic}, we can eliminate $|V(G)|$ from \eqref{eq:graph-theory-goal}, which reduces our task to showing that for any optimal Euler decomposition $\calK$ of $(G,\omega)$,
\begin{align} \label{eq:graph-theory-newgoal}
             \frac{\|\omega\|- |E(G)|}{2}  + \mathrm{dim}(\csp(G)) - |\calK| \geq 0.
\end{align}
\paragraph{A Partition of the Edge Set $E(G)$.}  To each walk $\kappa \in \calK$ in the Euler decomposition, we can associate a restriction $G_\kappa \subset_r G$ of $G$, formed by keeping only those edges which are visited by the walk associated with $\kappa$ at least once. That is,
\begin{align*}
    V(G_\kappa) = V(G), \quad E(G_\kappa) & = \{e \in E(G): \kappa(e) \geq 1\}.
\end{align*}
Similarly, we define $G_0 \subset_r G$ to be the restriction of $G$ whose edge set consists of the edges of $G$ that are not visited by any of the walks $\kappa \in \calK$ in the Euler decomposition:
\begin{align} \label{eq:G_0-def}
     V(G_0) = V(G), \quad E(G_0) & = \{e \in E(G): \kappa(e) = 0 \; \forall \; \kappa \in  \calK\}.
\end{align}
Note that the edge sets $\{E(G_\kappa): \kappa \in \calK\}$ need not be disjoint since an edge $e \in E(G)$ might be visited by two or more walks in the Euler decomposition. To avoid ``overcounting'' caused by these overlaps, we will find it helpful to pick for each restriction $G_\kappa$, a collection of edges $E^\star(G_\kappa) \subset E(G_\kappa)$  such that:
\begin{align} \label{eq:E(G)-partition-construction}
    \{E^\star(G_\kappa): \kappa \in \calK \} \cup \{ E(G_0) \} \text{ is a partition of } E(G).
\end{align} 
The exact construction of $E^\star(G_\kappa)$ will not be important as long as the above requirement is met. For instance, we could enumerate the walks in the Euler decomposition $\calK$ as $\{\kappa_1, \kappa_2, \dotsc, \kappa_{|\calK|}\}$ and then construct $E^\star(G_\kappa)$ by placing an edge $e \in E(G)$ in the set $E^\star(G_\kappa)$ if $\kappa$ is the first walk in the Euler decomposition  that visits this edge:
\begin{align*}
   \text{$\forall \; i \in [|\calK|]$, } e \in E^\star(G_{\kappa_i}) \quad \text{ if and only if } \quad i = \min\{j \in [|\calK|]: e \in E(G_{\kappa_j})\}.
\end{align*}
We will call the edges in $E^\star(G_\kappa)$ the $\star$-edges of the graph $G_\kappa$. Thanks to  this partitioning of edges, we have:
\begin{align} \label{eq: edge-decomp}
    |E(G)| & = |E(G_0)| +  \sum_{\kappa \in \calK} |E^\star(G_\kappa)|.
\end{align}
Similarly, by the definition of an Euler decomposition, $\sum_{\kappa} \kappa(e) \leq \omega(e) $ for all $ e \in E(G),$ so we can decompose $\|\omega\|$ as:
\begin{align} \label{eq: omega-decomp}
    \|\omega\| & = \sum_{\kappa \in \calK} \|\kappa\| + \|\delta\|, \quad \text{ where}\quad \delta: E(G) \to \N_0,\quad\delta(e) \bydef \omega(e) - \sum_{\kappa \in \calK} \kappa(e) \quad \forall \; e \in E(G).
\end{align}
Plugging \eqref{eq: edge-decomp} and \eqref{eq: omega-decomp} into the LHS of  \eqref{eq:graph-theory-newgoal}, we obtain:
\begin{align} \label{eq:graph-theory-decomp}
     \frac{\|\omega\|- |E(G)|}{2}  + \mathrm{dim}(\csp(G)) - |\calK| & = \underbrace{\mathrm{dim}(\csp(G)) +  \sum_{\kappa \in \calK} \left( \frac{\|\kappa\| - |E^\star(G_\kappa)|}{2} - 1 \right)}_{(i)} + \underbrace{\frac{\|\delta\| - |E(G_0)|}{2}}_{(ii)}. 
\end{align}
To show that \eqref{eq:graph-theory-decomp} is non-negative, we will argue that both the terms $(i)$ and $(ii)$ are non-negative. 
\paragraph{Identifying Linearly Independent Cycles.} To show the term $(i)$ in \eqref{eq:graph-theory-decomp} is non-negative, our strategy will be to identify a set of linearly independent cycles in $G,$ each coming from a graph $G_\kappa$ with a negative contribution $\tfrac{\|\kappa\| - |E^\star(G_\kappa)|}{2} - 1 < 0$ to \eqref{eq:graph-theory-decomp}. These cycles are identified in the following lemma, which characterizes the structure of optimal Euler decompositions. 
\begin{lemma} \label{lem:find-cycles} Let $G$ be a simple graph with indexing function $\omega: E(G) \to \N.$ Any optimal Euler decomposition $\calK$ can be partitioned into 4 disjoint subsets $\calK_0, \calK_1, \calK_{2}, \calK_{3}$ which satisfy the following:
\begin{enumerate}[(a)]
    \item For any walk $\kappa \in \calK_0$, $\|\kappa\| - |E^\star(G_\kappa)| = 0$. All edges of $G_\kappa$ are $\star$-edges $(E^\star(G_\kappa) = E(G_\kappa))$,  $\kappa = \ind_{E(G_\kappa)}$, and the edges $E(G_\kappa)$ form a single cycle of length $\geq 3$.
    \item For any walk $\kappa \in \calK_1$, $\|\kappa\| - |E^\star(G_\kappa)| = 1$ Morever, $\calK_1$ can be partitioned into two disjoint sets $\calK_{1a}, \calK_{1b}$ which satisfy:
    \begin{enumerate}[(i)]
        \item For any $\kappa \in \calK_{1a}$, $G_\kappa$ has exactly $1$ non-$\star$ edge $(|E(G_\kappa) \cap E^\star(G_\kappa)^c| = 1)$, the edges $E(G_\kappa)$ form a single cycle of length $\geq 3$, and $\kappa = \ind_{E(G_\kappa)}$.
        \item For any $\kappa \in \calK_{1b}$, all edges of $G_\kappa$ are $\star$-edges $(E(G_\kappa) = E^\star(G_\kappa)),$ and  $G_\kappa$ contains a cycle $C_\kappa \subset E^\star(G_\kappa)$ of length $\geq 3$.
    \end{enumerate}
    \item For any walk $\kappa \in \calK_{2},$  $\|\kappa\| - |E^\star(G_\kappa)| = 2$ and  $|E(G_\kappa) \cap E^\star(G_\kappa)^c| \leq 2$. Moreover, $\calK_{2}$ can be partitioned into two disjoint sets $\calK_{2a}, \calK_{2b}$ which satisfy:
    \begin{enumerate}[(i)]
        \item If $\kappa \in \calK_{2a}$, $G_\kappa$ has a cycle $C_\kappa \subset E(G_\kappa)$ with at least one $\star$-edge $(|C_\kappa \cap E^\star(G_\kappa)| \geq 1)$.
        \item If $\kappa \in \calK_{2b}$, $G_\kappa$ consists of exactly two edges $e_1, e_2$, both of which are $\star$-edges $(E(G_\kappa) = E^\star(G_\kappa) = \{e_1, e_2\})$ and are incident on a common vertex $(|\partial e_1 \cap \partial e_2| = 1)$. Moreover $\kappa = 2 \ind_{E(G_\kappa)}$. 
    \end{enumerate}
    \item For any $\kappa \in \calK_3$, $\|\kappa\| - |E^\star(G_\kappa)| \geq 3$.
\item The cycles $\{E(G_\kappa): \kappa \in \calK_0 \cup \calK_{1a}\} \cup \{C_\kappa: \kappa \in \calK_{1b}\}$ are linearly independent.
\end{enumerate}
\end{lemma}
We defer the proof of this intermediate lemma to the end of this subsection (\Cref{sec:find-cycles}) and present the proof of \Cref{prop:euler} taking this lemma for granted. 
\begin{proof}[Proof of \Cref{prop:euler}] Recall from \eqref{eq:graph-theory-decomp} that our goal is to show: 
\begin{align} \label{eq:graph-theory-decomp-recall}
    \frac{\|\omega\|- |E(G)|}{2}  + \mathrm{dim}(\csp(G)) - |\calK| & \explain{\eqref{eq:graph-theory-decomp} }{=}\underbrace{\mathrm{dim}(\csp(G)) +  \sum_{\kappa \in \calK} \left( \frac{\|\kappa\| - |E^\star(G_\kappa)|}{2} - 1 \right)}_{(i)} + \underbrace{\frac{\|\delta\| - |E(G_0)|}{2}}_{(ii)}
\end{align}
is non-negative and characterize the structure of $(G,\omega,\calK)$ when the above display is $0$. We will show that both $(i)$ and $(ii)$ are non-negative.

\paragraph{Step 1: Analysis of Term $(i)$.} To show that the term $(i)$ is non-negative, we use \Cref{lem:find-cycles}(a-d) to partition $\calK$ as $\calK_0 \cup \calK_1 \cup \calK_{2a} \cup \calK_{2b} \cup \calK_{3}$ and observe that:
\begin{align*}
    \frac{\|\kappa\| - |E^\star(G_\kappa)|}{2} - 1 &  \begin{cases} = -1 & \text{ if } \kappa \in \calK_0 \\ = -\frac{1}{2} & \text{ if } \kappa \in \calK_1 \\ = 0 & \text{ if } \kappa \in \calK_{2a} \cup \calK_{2b} \\ \geq \frac{1}{2} & \text{ if } \kappa \in \calK_3  \end{cases}.
\end{align*}
This gives us the following lower bound on $(i)$:
\begin{align} \label{eq:(i)-bound}
    (i) \bydef \mathrm{dim}(\csp(G)) +  \sum_{\kappa \in \calK} \left( \frac{\|\kappa\| - |E^\star(G_\kappa)|}{2} - 1 \right) \geq \mathrm{dim}(\csp(G)) - |\calK_0| - \frac{|\calK_1|}{2} + \frac{|\calK_3|}{2} \explain{(a)}{\geq} \frac{|\calK_1| +|\calK_3|}{2} \geq 0,
\end{align}
where in step (a), we invoked \Cref{lem:find-cycles}(e), which provides a linearly independent cycle $C_\kappa$ for each $\kappa \in \calK_0 \cup \calK_1$ and so $\mathrm{dim}(\csp(G)) \geq |\calK_0| + |\calK_1|$. This shows that $(i) \geq 0$. 

\paragraph{Step 2: Analysis of Term $(ii)$.} Next, we analyze the term $(ii)$ in \eqref{eq:graph-theory-decomp-recall} and show that it is non-negative. We can decompose $(ii)$ into contributions coming from each edge as follows:
\begin{align*}
    (ii) & \bydef \frac{\|\delta\| - |E(G_0)|}{2} = \frac{1}{2} \sum_{e \in E(G)} (\delta(e) - \ind_{e\in E(G_0)}).
\end{align*}
We will argue that each term $\delta(e) - \ind_{e\in E(G_0)}$ in the above sum is non-negative by considering the two cases.
\begin{itemize}
    \item \emph{Case 1: $e \in E(G_0)$.}  Recall from the definition of $G_0$ and $\delta$ in \eqref{eq:G_0-def} and \eqref{eq: omega-decomp} that if $e \in E(G_0)$, then $\delta(e) = \omega(e) - \sum_{\kappa \in \calK} \kappa(e) = \omega(e)\geq 1$, so $\delta(e) - \ind_{e\in E(G_0)} = \omega(e) -1 \geq 0$ in this case.
    \item \emph{Case 2: $e \notin E(G_0)$.} In this case $\delta(e) - \ind_{e\in E(G_0)} = \delta(e) \geq 0$. 
\end{itemize}
Hence $(ii)  \geq 0$. We will also find it helpful to record the conditions under which $(ii) = 0$, which will help us characterize the structure of graphs which saturate the Euler number bound stated in \Cref{prop:euler}. Inspecting the tightness conditions in the above two cases, we find that:
\begin{align} \label{eq:(ii)-tightcase}
    (ii) = 0 \implies \delta(e) = \begin{cases}  1 & \text{ if } e\in E(G_0) \\ 0 & \text{ if } e \notin E(G_0) \end{cases}.
\end{align}

\paragraph{Step 3: Analysis of the Tight Case.} Recall from \eqref{eq:graph-theory-decomp-recall} that:
\begin{align*}
     \frac{\|\omega\|- |E(G)|}{2}  + \mathrm{dim}(\csp(G)) - |\calK| & = (i) + (ii),
\end{align*}
where $(i),(ii)$ are as defined in \eqref{eq:graph-theory-decomp-recall}. Since we have shown that $(i) \geq 0$ and $(ii) \geq 0$, this shows that the LHS of the above display is non-negative, which proves the bound claimed in \Cref{prop:euler}. Lastly, in the case where $(G,\omega)$ satisfies the condition that:
\begin{align}\label{eq:graph-bound-even-assump}
    \sum_{e\in \partial v}\omega(e)\text{ is even for each }v\in V(G),
\end{align}
we analyze the structure of $(G,\omega,\calK)$ in the tight case for this bound, when both  $(i) = 0$ and $(ii) = 0,$ and prove each of the characterizations claimed in \Cref{prop:euler}.
\begin{enumerate}[(a)]
    \item First, we argue the graph $G$ must be a partial cactus. Since the term $(i) = 0$, the inequalities \eqref{eq:(i)-bound} must be tight, which means that:
\begin{align} \label{eq:term-(i)-tightcase-1}
    \calK_1 = \calK_3 = \emptyset, \quad  \mathrm{dim}(\csp(G)) = |\calK_0|.
\end{align}
Since \Cref{lem:find-cycles}(a) guarantees that for each $\kappa \in \calK_0$, $E(G_{\kappa}) = E^\star(G_{\kappa})$ is a cycle, we have identified $|\calK_0| =  \mathrm{dim}(\csp(G))$ disjoint cycles in $G$, and so by the characterization of partial cactus graphs provided by \Cref{lem:partial-cactus-characterization}(a), we conclude that:
\begin{align} \label{eq:term-(i)-tightcase-2}
    \text{$G$ is a partial cactus with $\cyc(G) = \{ E^\star(G_{\kappa}): \kappa \in \calK_0\}$}.
\end{align}
\item Next, we argue that the Euler decomposition $\calK$ must be complete: $\omega(e) = \sum_{\kappa} \kappa(e)$ for all $e \in E(G)$, which is equivalent to showing that $\delta(e) = 0$ for all $e \in E(G)$. Thanks to the formula for $\delta$ provided in \eqref{eq:(ii)-tightcase} this boils down to arguing that $E(G_0) = \emptyset$. Towards this goal, recall from \eqref{eq:E(G)-partition-construction} that we had partitioned the edge set of $G$ as follows:
\begin{align} \label{eq:E(G)-partition}
    E(G) & = \underbrace{\left( \bigsqcup_{\kappa \in \calK_0} E^\star(G_\kappa) \right)}_{\cyc(G)} \sqcup \underbrace{\left(  \bigsqcup_{\kappa \notin \calK_0} E^\star(G_\kappa) \right) \sqcup E(G_0)}_{\cutedges(G)},
\end{align}
where we use the notation $\sqcup$ to emphasize that the sets involved in the above union are disjoint.  Since the first term in the above display contains all cycles of $G$ (recall \eqref{eq:term-(i)-tightcase-2}), the edges in $\{E^\star(G_\kappa): \kappa \notin \calK_0\}$ and $E(G_0)$ must be cut edges of $G$.  Since all edges of $G_0 \subset_r G$ are cut edges of $G$, $G_0$ must be a forest. If $E(G_0)$ were non-empty, then the graph $G_0$ would have a leaf (or a degree-$1$ vertex) $v$ with $\partial_{G_0}(v) = \{e_0\}$. We will argue that for this vertex, $\sum_{e \in \partial_G(v)} \omega(e)$ must be odd, which contradicts the assumption \eqref{eq:graph-bound-even-assump}. Indeed, using the decomposition $\omega(e) = \sum_{\kappa\in \calK} \kappa(e) + \delta(e)$, we can write:
\begin{align*}
\sum_{e \in \partial_G(v)} \omega(e) & =  \sum_{\kappa \in \calK} \sum_{e \in \partial_{G_\kappa}(v)} \kappa(e) + \sum_{e \in \partial_{G}(v)}\delta(e) \explain{\eqref{eq:(ii)-tightcase}}{=} \sum_{\kappa \in \calK} \sum_{e \in \partial_{G_\kappa}(v)} \kappa(e) +1.
\end{align*}
Note that for any closed walk $\kappa\in \calK$, the inner sum  $\sum_{e \in \partial_{G_\kappa}(v)} \kappa(e)$ in the above display simply counts the number of times a closed walk visits the edges connected to a vertex $v$, which must be even since each visit to a vertex contributes two edge visits (one to ``arrive'' at the vertex and one to ``exit'' it). So the expression in the display above is odd, thereby providing the desired contradiction. Hence, we have argued that $\calK$ is a complete Euler decomposition.
\item Next, we analyze the structure of $\calK$. Recall from \Cref{lem:find-cycles}, that we had partitioned $\calK$ as $\calK = \calK_{0} \sqcup \calK_1 \sqcup \calK_{2a} \sqcup \calK_{2b} \sqcup \calK_{3}$. From \eqref{eq:term-(i)-tightcase-1}, we know that $\calK_1 = \calK_3 = \emptyset$, so $\calK = \calK_0 \sqcup \calK_{2a} \sqcup \calK_{2b}$.  In fact, we can also deduce that $\calK_{2a} = \emptyset$. To see this, we again recall the partition of the edges of $G$ from \eqref{eq:E(G)-partition}:
\begin{align*}
    E(G) & = \underbrace{\left( \bigsqcup_{\kappa \in \calK_0} E^\star(G_\kappa) \right)}_{\cyc(G)} \sqcup \underbrace{\left(  \bigsqcup_{\kappa \in \calK_{2a}} E^\star(G_\kappa) \right) \sqcup \left(  \bigsqcup_{\kappa \in \calK_{2b}} E^\star(G_\kappa) \right)}_{\cutedges(G)}.
\end{align*}
If $\calK_{2a}$ were non-empty, for any $\kappa \in \calK_{2a}$, \Cref{lem:find-cycles}(c(i)) provides us with an edge $e_\star \in  E^\star(G_{\kappa})$, which is part of a cycle and hence cannot be a cut edge of $G$, which contradicts the display above. Hence, $\calK_{2a} = \emptyset$ and the partition of $E(G)$ in the above display can be simplified to:
\begin{align} \label{eq:E(G)-partition-final}
    E(G) & = \left( \bigsqcup_{\kappa \in \calK_0} E^\star(G_\kappa) \right) \sqcup  \left(  \bigsqcup_{\kappa \in \calK_{2b}} E^\star(G_\kappa) \right)  = \underbrace{\left( \bigsqcup_{\kappa \in \calK_0} E(G_\kappa) \right)}_{\cyc(G)} \sqcup  \underbrace{\left(  \bigsqcup_{\kappa \in \calK_{2b}} E(G_\kappa) \right)}_{\cutedges(G)},
\end{align}
where the second equality holds by recalling from \Cref{lem:find-cycles}(a, c(ii)) that $E(G_\kappa) = E^\star(G_\kappa)$ for any $\kappa \in \calK_0 \cup \calK_{2b}$. Combining this simplified partition of $E(G)$ with the characterizations of walks in $\calK_0$ and $\calK_{2a}$ from \Cref{lem:find-cycles}(a, c(ii)), we conclude that:
\begin{align} \label{eq:calT-structure}
    \calK = \calK_0 \sqcup \calK_{2b}\quad \text{with}\quad  \calK_0 = \{\ind_C: C \in \cyc(G)\}, \quad \calK_{2b} = \{2\ind_{P}: P \in \pi\}
\end{align}
for some pairing $\pi \in \calP_2(\cutedges(G))$ of the cut edges of $G$ with the property that each pair of cut edges is incident on a common vertex. This is exactly the characterization of $\calK$ claimed in \Cref{prop:euler}.
\item Lastly, we characterize the indexing function $\omega:E(G) \to \N$ in the tight case. Since we have already argued that $\calK = \calK_0 \sqcup \calK_{2b}$ is a complete Euler decomposition, for any edge $e \in E(G)$, we can compute $\omega(e)$ as: $$\omega(e) = \sum_{\kappa \in \calK} \kappa(e).$$ From \eqref{eq:E(G)-partition-final}, we know that the different walks in $\calK$ are edge-disjoint, so only one walk contributes to the above sum. If $e$ is a cut edge of $G$, then the contributing walk is $\kappa \in \calK_{2b},$ and so $\omega(e) = \kappa(e) = 2$ (see \eqref{eq:calT-structure}). If $e$ is not a cut edge, then the contribution walk is $\kappa \in \calK_0,$ so $\omega(e) = \kappa(e) = 1$ (see \eqref{eq:calT-structure}). 
\end{enumerate}
\paragraph{Step 4: Proof of the Converse Result.} So far, we have only shown that if $(G,\omega)$ saturates the bound claimed in \Cref{prop:euler}, then it satisfies the properties claimed in \Cref{prop:euler}. Lastly, we check that if $(G,\omega)$ satisfies these properties, then it saturates the bound claimed in \Cref{prop:euler}, that is:
\begin{align*}
    |\calK| & = \frac{\|\omega\|- |E(G)|}{2}  + \mathrm{dim}(\csp(G)) 
\end{align*}
for any optimal Euler decomposition $\calK$. Since every optimal decomposition of $(G,\omega)$  takes the form $\calK = \{\ind_{C}: C \in \cyc(G)\} \cup \{2 \ind_{P} : P \in \pi\}$ for some pairing $\pi$ of the cut edges of $G$, we can compute the number of walks in $\calK$ as:
\begin{align*}
    |\calK| & = \frac{|\cutedges(G)|}{2} + |\cyc(G)| \explain{(a)}{=} \frac{|\cutedges(G)|}{2} + \mathrm{dim}(\csp(G))  \explain{(b)}{=} \frac{\|\omega\|- |E(G)|}{2}  + \mathrm{dim}(\csp(G)),
\end{align*}
where in step (a), we used the fact that since $G$ is a partial cactus, $|\cyc(G)| = \mathrm{dim}(\csp(G))$ (\Cref{lem:partial-cactus-characterization}(b)), and in step (b) we observed that since $\omega(e) = 2$ for every cut edge and $\omega(e) = 1$ otherwise, $|\cutedges(G)| = \|\omega\| - |E(G)|$. This completes the proof of all  claims of \Cref{prop:euler}.
\end{proof}
We end this subsection by presenting the proof of \Cref{lem:find-cycles}, which we took for granted.
\subsubsection{Proof of \Cref{lem:find-cycles}} \label{sec:find-cycles}
Recall that we are given a simple graph $G$ with an indexing function $\omega: E(G) \to \N$, and an optimal Euler decomposition $\calK$ of $(G,\omega)$. For each walk $\kappa \in \calK$, we had identified a graph $G_\kappa \subset_r G$ and a subset of $\star$-edges $E^\star(G_\kappa) \subset E(G_\kappa)$ which satisfy:
\begin{align} \label{eq:G_kappa-recall}
    E(G_\kappa) \bydef \{e \in E(G): \kappa(e) \geq 1\} \; \forall \; \kappa \in \calK, \quad \{E^\star(G_\kappa): \kappa \in \calK\} \text{ are pairwise-wise disjoint.}
\end{align}
Our goal is to analyze the structure of $\calK$. We begin by proving the following simple claim, which we will use repeatedly in the proof.
\begin{claim} \label{claim:eulerian-cycle} Consider a walk $\kappa$ in a Euler decomposition $\calK$ of $(G,\omega)$. \begin{enumerate}[(a)]
    \item If $\kappa(e) = 1$ for some edge $e \in E(G_\kappa)$, there exists a subset of edges $C \subset E(G_\kappa)$ which form a cycle of length $|C| \geq 3$.
    \item Suppose that the Euler decomposition $\calK$ is optimal. If $\kappa(e) = 1$ for all edges $e \in E(G_\kappa)$, then all of the edges $E(G_\kappa)$ form a single cycle of length $|E(G_\kappa)| \geq 3$.  
\end{enumerate}
\end{claim}
\begin{proof} \begin{enumerate}[(a)]
    \item Let $e \in E(G_\kappa)$ denote the edge with $\kappa(e) = 1$ and let $u,v \in V(G)$ denote the two vertices connected by $e$. Recalling the definition of an Euler decomposition, we know that $G_\kappa$ has a $\kappa$-closed walk. Without loss of generality, we can assume that the $\kappa$-closed walk of this graph is given by $u - v - w_1 -  \dotsb - w_{k-1} - u$ (that is, the edge $e$ is the first edge in the $\kappa$-closed walk). Consider the graph $\tilde{G}_\kappa \subset_r G_\kappa$ obtained by deleting the edge $e$ from $G_\kappa$. Note that the vertices $u,v$ remain connected in $\tilde{G}_\kappa$ via the path $v - w_1 -\dotsb - w_{k-1} - u$ (indeed, no edge in this path is affected by the deletion of edge $e$, since the edge $e$ is visited only once by the $\kappa$-closed walk since $\kappa(e) = 1$). Let $v - x_1 - x_2 \dotsb - x_{\ell} - u$ be the shortest path between $u,v$ in $\tilde{G}_\kappa$. Since this is the shortest path, the vertices on this path are distinct. Since $\tilde{G}_\kappa$ is a restriction of $G_\kappa$, this is also a path in $G_\kappa$. Combining this path with the edge $e$ gives us the desired cycle in $G_\kappa$: $v - x_1 - x_2 \dotsb - x_{\ell} - u - v$. Since the graph $G_\kappa$ is simple, this cycle $C$ must have length $|C| \geq 3$.
    \item If $\kappa(e) = 1$ for all edges $e \in E(G_\kappa)$, note that the degree of each vertex $v \in V(G_\kappa)$ is even because we can express $ |\partial_{G_\kappa}(v)|$ as:
    \begin{align*}
        |\partial_{G_\kappa}(v)| & = \sum_{e \in \partial_{G_\kappa}(v)} \kappa(e).
    \end{align*}
    The sum on the RHS in the above display simply counts the number of times the closed walk $\kappa$ visits the edges connected to a vertex $v$, which must be even since each visit to a vertex contributes two edge visits (one to ``arrive'' at the vertex and one to ``exit'' it). Hence $G_\kappa$ is an even graph (i.e., all vertices of $G_\kappa$ have even degrees). By Veblen's theorem (see \Cref{fact:veblen}), the edge set of $G_\kappa$ can be partitioned into edge-disjoint cycles $C_1, \dotsc, C_n$: $E(G_\kappa) = C_1 \sqcup C_2 \sqcup \dotsb \sqcup C_n$ (where $\sqcup$ emphasizes that the cycles involved in the union are edge-disjoint).  If $n \geq 2$, note we can obtain a Euler decomposition $\tilde{\calK}$ with a greater number of walks by splitting the walk $\kappa$ into $n$ walks corresponding to each cycle:
    \begin{align*}
        \tilde{\calK} = \left( \calK \backslash \{\kappa\} \right) \cup \{\ind_{C_i}: i \in [n] \}.
    \end{align*}
    Since $G$ is a simple graph, the cycles $C_{1:n}$ must have length $\geq 3$, and so $\tilde{\calK}$ is indeed a valid Euler decomposition of $(G,\omega)$ with more walks than $\calK$,  which contradicts the optimality of $\calK$. Hence, we must have $n = 1$. That is,  $E(G_\kappa) = C_1$, which means that the edges of $G_\kappa$ form a single cycle, which must be of length $\geq 3$ since $G_\kappa$ is a simple graph.  
\end{enumerate}
This concludes the proof of \Cref{claim:eulerian-cycle}.
\end{proof}
We now present the proof of \Cref{lem:find-cycles}.
\begin{proof}[Proof of \Cref{lem:find-cycles}] We first observe that for any walk $\kappa \in \calK$,
\begin{align} \label{eq:kappa-E-star}
    \|\kappa \| - E^\star(G_\kappa) & = \sum_{e \in E(G_\kappa)} \kappa(e) - \ind_{E^\star(G_\kappa)}(e) \geq 0 \quad \text{ since } \kappa(e) \geq 1 \; \forall \; e \in E(G_\kappa) \text{ by \eqref{eq:G_kappa-recall}}.
\end{align}
Hence, any $\kappa \in \calK$ must have $\|\kappa\| - E^\star(G_\kappa) = 0$ or $\|\kappa\| - E^\star(G_\kappa) = 1$ or $\|\kappa\| - E^\star(G_\kappa) = 2$ or $\|\kappa\| - E^\star(G_\kappa) \geq 3$. We will use these cases to construct the desired partitioning of $\calK$ below. 
\paragraph{Case 1: $\|\kappa\| - |E^\star(G_\kappa)| = 0.$} We define $\calK_0 \bydef \{\kappa \in \calK: \|\kappa\| - |E^\star(G_\kappa)| = 0\}$ and prove the claims made in \Cref{lem:find-cycles}(a) about any $\kappa \in \calK_0$.  For any such $\kappa$, the inequalities used in the bound \eqref{eq:kappa-E-star} must be tight, from which we conclude:
\begin{align*}
   \kappa(e) = 1 \;\forall \; e \in E(G_\kappa) \quad \text{ and } \quad  E^\star(G_\kappa) = E(G_\kappa).
\end{align*}
Appealing to \Cref{claim:eulerian-cycle}(b), we conclude that the edges of $G_\kappa$ form a single cycle of length $\geq3,$ which proves the first claim of \Cref{lem:find-cycles}. 
\paragraph{Case 2: $\|\kappa\| - |E^\star(G_\kappa)| = 1.$} We define $\calK_{1} = \{\kappa \in \calK: \|\kappa\| - |E^\star(G_\kappa)| = 1\}$. Next, we observe that $G_\kappa$ can have at most only one non-$\star$ edge since:
\begin{align*}
     |E(G_\kappa)  \cap E^\star(G_\kappa)^c| = |E(G_\kappa)|-|E^\star(G_\kappa)| \leq  \|\kappa\| - |E^\star(G_\kappa)|  = 1.
\end{align*} 
To proceed further, we divide our analysis into two cases depending on whether $ |E(G_\kappa)  \cap E^\star(G_\kappa)^c| = 0$ or $ |E(G_\kappa)  \cap E^\star(G_\kappa)^c| = 1$.
\begin{itemize}
    \item \emph{Case 2a: $|E(G_\kappa)  \cap E^\star(G_\kappa)^c| = 1$.} We define $\calK_{1a}$ to be the set of all walks which satisfy the requirement of this case. In this case, we observe that $\kappa(e) = 1$ for any edge $e \in E(G_\kappa)$ since:
    \begin{align*}
        1 = \|\kappa\| - |E^\star(G_\kappa)| \explain{(a)}{\geq} |E(G_\kappa)| - |E^\star(G_\kappa)| = |E(G_\kappa)  \cap E^\star(G_\kappa)^c| = 1,
    \end{align*}
    which implies that $\|\kappa\|=|E^\star(G_\kappa)|+1=|E(G_\kappa)|.$ In particular, this means that the inequality (a) must be tight, which implies $\kappa = \ind_{E(G_\kappa)}$. Now, we can apply \Cref{claim:eulerian-cycle}(b) to conclude that the edges of $G_\kappa$ form a single cycle of length $\geq 3$. This proves item (b(i)) of \Cref{lem:find-cycles}. 
    \item \emph{Case 2b: $|E(G_\kappa)  \cap E^\star(G_\kappa)^c| = 0$.} We define $\calK_{1b}$ to be the set of all walks which satisfy the requirement of this case. We first prove, by contradiction, that $G_\kappa$ must contain at least one edge $e$ with $\kappa(e) = 1$. If $\kappa(e) \geq 2$ for each $e \in E(G_\kappa)$, then since each edge contributes a weight of at least $2$ to $\|\kappa\|,$ we have:
\begin{align*}
    1 = \|\kappa\| - |E^\star(G_\kappa)| \geq 2 |E^\star(G_\kappa)| - |E^\star(G_\kappa)| \implies |E^\star(G_\kappa)| \leq 1 \implies \|\kappa\| = |E^\star(G)| +1 \leq 2,
\end{align*}
which contradicts the requirement that $\kappa$ is a closed walk of length $\|\kappa\| \geq 3$ (see \Cref{def:euler-decomp}). Hence, for any $\kappa \in \calK_{1b}$, $G_\kappa$ must have an edge $ e$ with $\kappa(e) = 1$. Now,  \Cref{claim:eulerian-cycle}(a) guarantees  that $G_\kappa$ contains a  cycle $C_\kappa \subset E(G_\kappa)$. This proves item b(ii) of  \Cref{lem:find-cycles}.
\end{itemize}
\paragraph{Case 3: $\|\kappa\| - |E^\star(G_\kappa)| = 2.$} We further divide this case into two sub-cases.
\begin{itemize}
    \item \textit{Case 3a: $G_\kappa$ contains an edge $e$ with $\kappa(e)=1.$} We define $\calK_{2a}$ to be the set of walks which satisfy the requirements of this case. Since $G_\kappa$ has an edge $e$ with $\kappa(e) = 1$, \Cref{claim:eulerian-cycle}(a) immediately implies that it contains a cycle $C_\kappa \subset E(G_\kappa)$ with length $|C_\kappa| \geq 3$. Note that $G_\kappa$ can have at most two edges that are not $\star$-edges since: 
    \begin{align*}
        |E(G_\kappa) \cap E^\star(G_\kappa)^c| = |E(G_\kappa)|-|E^\star(G_\kappa)|\leq \|\kappa\|-|E^\star(G_\kappa)|=2.
    \end{align*}
   Hence, the cycle $C_\kappa$, which is of length $\geq 3$, must contain at least one $\star$ edge. This proves the claims made in item c(i) of \Cref{lem:find-cycles}. 
    \item \textit{Case 3b: $G_\kappa$ does not contain an edge $e$ with $\kappa(e)=1$.} We define $\calK_{2b}$ to denote the set of all walks which satisfy the requirement of this case. For any $\kappa \in \calK_{2b}$, since $\kappa(e)\geq 2$ for each $e\in E(G_\kappa),$ $G_\kappa$ has at most two edges because:
    \begin{align}\label{eq:case3}
        2 = \|\kappa\| - |E(G_\kappa)| \geq 2 |E(G_\kappa)| - |E(G_\kappa)| \implies |E(G_\kappa)| \leq 2.
    \end{align}
  To analyze this case further, we consider the various possibilities for the number of $\star$-edges:
    \begin{itemize}
            \item Suppose $|E^\star(G_\kappa)|=0$. Then, $\|\kappa\|=|E^\star(G_\kappa)|+2=2,$ which contradicts the requirement that $\kappa$ is a closed walk of length $\|\kappa\|\geq 3$ (see \Cref{def:euler-decomp}). Hence, $|E^\star(G_\kappa)|=0$ is not a valid possibility. 
        \item Suppose $|E^\star(G_\kappa)|=1$. Then,  $\|\kappa\|=|E^\star(G_\kappa)|+2=3,$ which is not possible since a graph with less than three edges cannot have a closed walk of length $\|\kappa\|=3.$ 
        \item Suppose $|E^\star(G_\kappa)|=2.$ Then, $|E(G_\kappa)|=2$ and $\|\kappa\|=|E^\star(G_\kappa)|+2=4.$ Hence, each edge $e$ is a $\star$-edge and satisfies $\kappa(e)=2$. Moreover, the two edges must be incident on a common vertex to ensure that $G_\kappa$ has a $\kappa$-closed walk. In this situation, $G_\kappa$ satisfies all the claims made in item c(ii) of \Cref{lem:find-cycles}.
    \end{itemize}
\end{itemize}
\paragraph{Linear Independence of Identified Cycles.} Recall that in Cases 1 and 2, for each walk $\kappa \in \calK_0 \cup \calK_1$, we identified a cycle $C_\kappa \subset E(G_\kappa)$ such that:
\begin{align} \label{eq:cycles-T-01-recall}
    C_\kappa  =  E^\star(G_\kappa) \; \forall \; \kappa \in \calK_0 \quad \text{ and } \quad |C_\kappa \cap E^\star(G_\kappa)^c| \leq 1 \; \forall \; \kappa \in \calK_1.
\end{align}
We now prove that these cycles are linearly independent, that is, for a subset $\calS \subset \calK_0 \cup \calK_1:$
\begin{align*}
    \sum_{\kappa \in \calS} \ind_{C_\kappa}  = \vzero \implies \calS = \emptyset,
\end{align*}
where the vectors are added modulo-$2$. Decomposing $\ind_{C_\kappa}$ as $\ind_{C_\kappa \cap E^\star(G_\kappa)} + \ind_{C_\kappa \cap E^\star(G_\kappa)^c}$, we have:
\begin{align} \label{eq:contradiction}
     \sum_{\kappa\in \calS} \ind_{C_\kappa \cap E^\star(G_\kappa)} & =  \sum_{\kappa\in \calS} \ind_{C_\kappa\cap E^\star(G_\kappa)^c}.
\end{align}
For a vector $\vv \in \F_2^{E(G_\kappa)}$, let $\|v\|_0$ denote the number of non-zero coordinates of $\vv$. Note that the number of non-zero coordinates for the vector on the LHS is at least:
\begin{align} \label{eq:contra-ub}
    \left\|\sum_{\kappa\in \calS} \ind_{C_\kappa \cap E^\star(G_\kappa)} \right\|_0  \explain{(a)}{=} \sum_{\kappa\in \calS} |{C_\kappa \cap E^\star(G_\kappa)}| \explain{(b)}{\geq} 2 |\calS|,
\end{align}
where (a) follows from recalling that the sets $\{C_\kappa \cap \mE^\star(G_\kappa): \kappa \in \calK\}$ are disjoint (since $\{\mE^\star(G_{\kappa}):\kappa \in \calK\}$ are disjoint), and (b) holds by recalling that each cycle $C_\kappa$ satisfies $|C_\kappa| \geq 3$ (2-cycles are not permitted since the graph $G$ does not have multi-edges) and $|C_\kappa \cap E^\star(G_\kappa)^c| \leq 1$. On the other hand, we can upper bound the number of non-zero coordinates of the vector on the RHS of \eqref{eq:contradiction} as:
\begin{align} \label{eq:contra-lb}
     \left\|\sum_{\kappa\in \calS} \ind_{C_\kappa\cap E^\star(G_\kappa)^c} \right\|_0 &\leq \sum_{\kappa\in \calS} |{C_\kappa\cap E^\star(G_\kappa)^c}| \leq |\calS| &\text{[since $ |{C_\kappa \cap E^\star(G_\kappa)^c}| \leq 1$ by \eqref{eq:cycles-T-01-recall}]}.
\end{align}
Combining \eqref{eq:contradiction}, \eqref{eq:contra-ub} and \eqref{eq:contra-lb}, we conclude that $|\calS| \geq 2 |\calS|$, which implies that $\calS = \emptyset$ and that the cycles $\{C_\kappa: \kappa \in \calK_0 \cup \calK_1\}$ are linearly independent. This concludes the proof of \Cref{lem:find-cycles}.
\end{proof}
\subsection{Proof of \Cref{lem:cc-edge}} \label{appendix:cc-edge-proof}
Recall that given an arbitrary graph $G$ and a restriction $H$ which satisfies: $G_1 \subset_r H \subset G_\s$ (here, $G_1$ is the multiplicity-$1$ restriction of $G,$ and $G_\s$ is the simplification of the graph $G;$ see \Cref{def:simplification} for definitions), our goal is to prove the inequality:
\begin{align} \label{eq:cc-edge}
     \frac{|E(G)|-|E(H)|}{2} + \cc(G) -  \cc(H)\geq 0
\end{align}
and, in the special case where $H$ is a partial cactus, identify conditions when this inequality is saturated. To prove this inequality, we lower bound the LHS of the above display as follows:
\begin{align*}
     \frac{|E(G)|-|E(H)|}{2} + \cc(G) -  \cc(H)  &\explain{(a)}{=}   \frac{|E(G)|-|E(H)|}{2} + \cc(G_\s) -  \cc(H) \\
     & \explain{(b)}{\geq} \frac{|E(G)|-|E(H)|}{2} - (|E(G_\s)| -|E(H)|) = \frac{|E(G)|+ |E(H)|}{2} - |E(G_\s)|,
\end{align*}
where in step (a) we observed that a graph and its simplification have the same number of connected components. In step (b), we observed that $H$ is obtained by deleting $|E(G_\s)| - |E(H)|$ edges from the graph $G_\s$, and deleting one edge increases the number of connected components by at most one. To analyze the rightmost side of the above display, we decompose it into a sum of contributions from each edge of $G_\s$:
\begin{align*}
    \frac{|E(G)|-|E(H)|}{2} + \cc(G) -  \cc(H) \geq  \frac{1}{2}\sum_{e \in E(G_\s)} (\mult{G}{e} + \ind_{e\in E(H)} - 2) \explain{(c)}{\geq} 0,
\end{align*}
where in step (c) we observed that the contribution $(\mult{G}{e} + \ind_{e\in E(H)} - 2)$ of any edge $e \in E(G_\s)$ is non-negative. Indeed:
\begin{itemize}
    \item If $\mult{G}{e} = 1$, then $e \in E(H)$ since $G_1 \subset_r H$ by assumption. This makes the contribution of this edge $0$. \looseness=-1
    \item If $\mult{G}{e} \geq 2$, then the contribution of this edge is clearly non-negative. 
\end{itemize}
This proves the inequality claimed in \eqref{eq:cc-edge}. Next, we analyze the case where the inequality is tight, which occurs when both inequalities in steps (b) and (c) are tight: 
\begin{align*}
    &\cc(H) + \tfrac{|E(H)|}{2} = \cc(G) + \tfrac{|E(G)|}{2}\\ \iff& \underbrace{\cc(H) = \cc(G_\s) + |E(G_\s)| - |E(H)|}_{\text{tightness cond. for step (b)}}, \; \underbrace{H = G_1, \; \mult{G}{e} \in \{1,2\} \; \forall \; e \in E(G)}_{\text{tightness cond. for step (c)}} \\
     \explain{(a)}{\iff} &\cc(H) = \cc(G) + \tfrac{|E(G)| - |E(G_1)|}{2}, \; H = G_1, \; \mult{G}{e} \in \{1,2\} \; \forall \; e \in E(G) \\
    \explain{(b)}{\iff}& \mathrm{dim}(\csp(G)) = \mathrm{dim}(\csp(H)) + \tfrac{|E(G)| - |E(G_1)|}{2}, \; H = G_1, \; \mult{G}{e} \in \{1,2\} \; \forall \; e \in E(G), 
\end{align*}
where in step (a) we used the fact that the tightness conditions on the RHS guarantee that $H = G_1$ is obtained by removing multiplicity-2 edges from $G$, and so $|E(G_\s)| - |E(H)| = \frac{|E(G)|-|E(G_1)|}{2}$. In step (b), we recalled the formula $\mathrm{dim}(\csp(G)) = |E(G)| - |V(G)| + \cc(G)$ for any graph $G$ (see \Cref{fact:cyclomatic}). Under the additional assumption that $H=G_1$ is a partial cactus, $\mathrm{dim}(\csp(G_1)) = \cyc(G_1)$ (by 
\Cref{lem:partial-cactus-characterization}(b)) and so the tightness condition above can be rewritten as:
\begin{align}
    &\cc(H) + \tfrac{|E(H)|}{2} = \cc(G) + \tfrac{|E(G)|}{2}\notag\\
    \iff  &\mathrm{dim}(\csp(G)) = |\cyc(G_1)| + \tfrac{|E(G)| - |E(G_1)|}{2}, \; H = G_1, \; \mult{G}{e} \in \{1,2\} \; \forall \; e \in E(G).\label{eq:partial-cactus-suff}
\end{align}
Let $\calS$ denote the collection of edge-disjoint cycles in $G$ formed by the pairs of double edges and the edge-disjoint cycles of the partial cactus $G_1$. Note that $|\calS| = |\cyc(G_1)| + \tfrac{|E(G)| - |E(G_1)|}{2}$, and so by the characterization of partial cacti in \Cref{lem:partial-cactus-characterization}(a), $$|\calS|=  |\cyc(G_1)| + \tfrac{|E(G)| - |E(G_1)|}{2} \explain{\eqref{eq:partial-cactus-suff}}{=}\mathrm{dim}(\csp(G))$$ is equivalent to saying that $G$ is a partial cactus:
\begin{align}
     \cc(H) + \tfrac{|E(H)|}{2} = \cc(G) + \tfrac{|E(G)|}{2} &\iff  \text{$G$ is partial cactus, }  \; H = G_1, \; \mult{G}{e} \in \{1,2\} \; \forall \; e \in E(G) \nonumber \\
     & \iff  \text{$G$ is partial cactus and }  \; H = G_1. \label{eq:lemma-claimed-tightness-condition}
\end{align}
In the last step, we observed that a partial cactus cannot have an edge of multiplicity $>2$ (otherwise that edge would be part of two or more $2$-cycles formed by the edge and its duplicates), and so the multiplicity constraint is redundant.  \eqref{eq:lemma-claimed-tightness-condition} is precisely the tightness condition claimed in \Cref{lem:cc-edge}. Hence, the proof of \Cref{lem:cc-edge} is complete. 
\subsection{Proof of \Cref{prop:cactus-graft}}
Recall that in \Cref{prop:cactus-graft}, we are given two relevant bi-rooted graphs $G_1$ and $G_2.$ For a disassortative partition $\pi \in \calP_\times(G_1, G_2),$ our goal is to understand the conditions under which the $\pi$-quotient graph $H \bydef (G_1 \cup G_2)_\pi$ is a cactus. We prove \Cref{prop:cactus-graft} in two steps.

\paragraph{Step 1.} We first assume that $(G_1 \cup G_2)_\pi$ is a  cactus and show that $(\pi, G_1, G_2)$ satisfies the various properties claimed in \Cref{prop:cactus-graft}.
\begin{enumerate}
    \item  \emph{Property 1: $G_1, G_2$ are open cacti.} We focus on proving that $G_1$ is an open cactus, and the same argument can be used to show that $G_2$ is an open cactus. Recall that a bi-rooted graph is an open cactus (\Cref{def:bi-rooted}) if it is a partial cactus (\Cref{def:cactus}) whose cut edges form a path between the two root vertices. Hence, we prove this property in two steps.
    \begin{enumerate}
        \item \emph{Property 1(a): $G_1$ is a partial cactus.}   We prove the contrapositive statement that if $G_1$ is not a partial cactus, then $(G_1 \cup G_2)_\pi$ is not a cactus.  If $G_1$ is not a partial cactus, then we can find an edge $e \in E(G_1)$ such that $e$ lies in two distinct cycles $C_1, C_2 \in \cyc(G_1)$. Since a disassortative partition $\pi$ is not permitted to merge the vertices of $G_1$ among themselves, $C_1, C_2$ are also distinct cycles of $(G_1 \cup G_2)_\pi$. It follows that $(G_1 \cup G_2)_\pi$ has an edge $e$ which is a part of two distinct cycles $C_1, C_2,$ and hence $(G_1 \cup G_2)_\pi$ also cannot be a partial cactus and hence an open cactus. This proves Property 1(a).
        \item \emph{Property 1(b): The cut edges $\cutedges(G_1)$ form a path between the two roots of $G_1.$} Let $F_1 \subset_r G_1$ be the restriction of $G_1$ obtained by keeping only the cut edges of $G_1$. Note that $F_1$ is a forest. Moreover, for any vertex $u \in V(G_1)$, the degree of $ u$ in $F_1$ and $ G_1$ have the same parity. This is because $G_1$ is a partial cactus, and so $F_1$ is simply the graph obtained by deleting all cycles from $G_1$. Recall that all cycles of $G_1$ are edge-disjoint, and note that deleting a cycle from a graph decreases the degrees of the vertices involved in the cycle by exactly $2$ and hence does not affect the parities of the vertex degrees. Since the two root vertices of $G_1$ have odd degrees and all non-root vertices of $G_1$ have even degrees, the same is true for $F_1$. However, any non-empty forest must have at least two leaves (degree $1$ vertices), and the only forests with exactly two leaves are graphs whose edges form a single path connecting the two leaves. Hence, we conclude that the cut edges  $\cutedges(G)$ form a path connecting the two roots (which are the only vertices which can have odd degrees), which proves Property 1(b).
    \end{enumerate}
    \item \emph{Property 2: If $G_1, G_2$ are open cacti, then the disassortative partition $\pi \in \calP_\times(G_1, G_2)$ has the form:
    \begin{align} \label{eq:cactus-inducing-pi}
        \pi & = \tau  \cup \left( \bigcup_{u \in V(G_1) \cap V(P_1)^c} \{u\} \right) \cup \left( \bigcup_{v \in V(G_2) \cap V(P_2)^c} \{v\} \right)
    \end{align}
    for some $\tau \in \calP_\times(P_1, P_2)$ such that $(P_1 \cup P_2)_\tau$ is a cactus. Here, $P_1 \bydef \path(G_1), P_2 \bydef \path(G_2)$ denote the path sub-graphs of $G_1, G_2,$ respectively.} 
    
    Note that \eqref{eq:cactus-inducing-pi} simply states that any vertex $u \in V(G_1) \cap V(P_1)^c$, which is not a part of the path graph $P_1$, is not merged with any other vertex by $\pi$ (and analogously for $P_2$). To show this, we proceed by contradiction and argue that if any vertex $u \in V(G_1) \cap V(P_1)^c$ was merged with another vertex $v \neq u$ by $\pi$, then the resulting quotient graph $H \bydef (G_1 \cup G_2)_\pi$ would not be a partial cactus. To show this, we identify an edge $e_\star \in E(H)$ which is part of two distinct cycles.  Towards this goal, let $S \subset E(G_1 \cup G_2)$ denote the shortest path between the vertices $u,v$ in $G_1 \cup G_2$. Let $e_\star \in S \cap E(G_1)$ be the unique edge in $S$ that is connected to $u$. We will show that this edge $e_\star$ is part of two distinct cycles of $H$:
    \begin{itemize}
        \item To identify the first cycle, note that since $u \in V(G_1) \cap V(P_1)^c$ is not part of the path graph $P_1$ formed by the cut edges of $G_1$, $e_\star$ is also not a part of the edge set of $P_1$. This means that $e_\star$ is not a cut edge of $G_1$ and must be a part of a cycle $C \in \cyc(G_1)$. Moreover, the edges in $C$ will also form a cycle of $H = (G_1 \cup G_2)_\pi$ since a disassortative partition is not permitted to merge any vertices of $V(G_1)$ with each other. Hence, we have identified one cycle $C \in \cyc(H)$ that  contains $e_\star$. We also record the observation that the cycle $C$ is not a subset of the shortest path $S$ since shortest paths cannot contain cycles:
        \begin{align} \label{eq:cycle-not-in-path}
            e_\star  \in C \not\subset S.
        \end{align}
        We will use this observation later to distinguish $C$ from another cycle we identify below.
        \item Next, we identify the second cycle. Let $G_S$ denote the restriction of $G_1 \cup G_2$ formed by only keeping the edges in $S$ (the shortest path connecting $u,v$ in $G_1 \cup G_2$). Note that $G_{S,\pi}$, the $\pi$-quotient of $G_S$, is an even graph. This can be seen by observing that when the partition $\pi$ merges the two endpoints of the path $S$, it transforms $S$ into a cycle, which is an even graph. Any subsequent vertex mergings made by $\pi$ will not change the vertex degree parities, and so $G_{S,\pi}$ will also be an even graph. By Veblen's theorem (see \Cref{fact:veblen}), the edge set of any even graph can be partitioned into a union of disjoint cycles, and so:
        \begin{align*}
            S = E(G_{S,\pi}) = C_1 \cup C_2 \cup \dotsb \cup C_n \text{ for some } C_1, C_2, \dotsc, C_n \in \cyc(G_{S,\pi}).
        \end{align*}
        Since $e_\star \in S$, for some $i \in [n]$,
        \begin{align}  \label{eq:cycle-in-path}
            e_\star \in C_i \subset S.
        \end{align}
        Since $G_{S,\pi}$ is a restriction of $H\bydef(G_1 \cup G_2)_\pi$, $C_i \in \cyc(G_{S,\pi})$ is also a cycle of $H$. 
    \end{itemize}
    From \eqref{eq:cycle-not-in-path} and \eqref{eq:cycle-in-path}, we conclude that we have found two distinct cycles $C,C_i \in \cyc(H)$ containing $e_\star$, and so $H$ is not a partial cactus. This proves $\pi$ has the form claimed in \eqref{eq:cactus-inducing-pi}:
    \begin{align*}
         \pi & = \tau  \cup \left( \bigcup_{u \in V(G_1) \cap V(P_1)^c} \{u\} \right) \cup \left( \bigcup_{v \in V(G_2) \cap V(P_2)^c} \{v\} \right)
    \end{align*}
    for some $\tau \in \calP(V(P_1 \cup P_2))$. Since $\pi$ is a disassortative partition, $\tau$ must also be disassortative, so $\tau \in \calP_\times(P_1, P_2)$. Moreover, since $(P_1 \cup P_2)_\tau$ is a subgraph of the cactus $(G_1 \cup G_2)_\pi$, it is a partial cactus. In fact, we can deduce that $(P_1 \cup P_2)_\tau$ must be a cactus since $P_1 \cup P_2$ is a cycle graph, so it has no cut edges, and merging vertices cannot create new cut edges. This completes the proof of  Property 2. 
\end{enumerate}
\paragraph{Step 2.} Next, we assume that $(G_1, G_2, \pi)$ satisfies Properties (1-2) above and show that $H \bydef (G_1 \cup G_2)_\pi$ is a cactus. To prove this, we begin by observing that $H$ can be decomposed into 3 edge-disjoint cacti: 
\begin{align} \label{eq:cactus-decomp}
    E(H) & = E(C_1) \sqcup E(C_2) \sqcup E((P_1 \cup  P_2)_\tau),
\end{align}
where $C_1 \bydef \cactus(G_1), C_2 \bydef \cactus(G_2)$ denote the cactus subgraphs of $G_1, G_2$, respectively, $P_1 \bydef \path(G_1), P_2 \bydef \path(G_2)$ denote the path subgraphs of $G_1, G_2$, respectively, and $\sqcup$ indicates that the edge sets involved in the above union are disjoint. In particular, this means that there are no cut edges in $H$ since each edge of $H$ lies in one of these cacti, and hence is a part of at least one cycle.  As a consequence, we only need to prove that $H$ is a partial cactus, which we will deduce using the characterization of partial cacti given in \Cref{lem:partial-cactus-characterization}(a). This requires us to identify a collection of edge-disjoint cycles $\calC$ in $H$ of cardinality:
\begin{align} \label{eq:disj-cycles-crit}
    |\calC| & =|E(H)| - |V(H)| + 
    1. 
\end{align}
We take $\calC$ to be the edge-disjoint cycles obtained from each of the edge-disjoint cacti in \eqref{eq:cactus-decomp}:
\begin{align*}
    \calC & = \cyc(C_1) \cup \cyc(C_2) \cup \cyc((P_1 \cup P_2)_\tau).
\end{align*}
Next, we verify that $\calC$ satisfies the requirement \eqref{eq:disj-cycles-crit}. We can compute $|\calC|$ as follows:
\begin{align*}
    |\calC| & = |\cyc(C_1)| + |\cyc(C_2)| + |\cyc((P_1 \cup P_2)_\tau)|   \explain{(a)}{=} |\cyc(G_1)| + |\cyc(G_2)| + |\cyc((P_1 \cup P_2)_\tau))|,
\end{align*}
where in step (a), we recalled that $G_1$ is an open cactus, so the set of cycles in $G_1$ is the set of cycles in its cactus subgraph (and analogously for $G_2$).  Since for a partial cactus, the number of cycles in the graph is the same as the dimension of the cycle space (see \Cref{lem:partial-cactus-characterization}(b)), we can further simplify the above formula to:
\begin{align*}
    |\calC| & = \left(  |E(G_1)| - |V(G_1)| + 1 \right) + \left( |E(G_2)| - |V(G_2)| + 1 \right) + \left(|E((P_1 \cup P_2)_\tau)| - |V((P_1 \cup P_2)_\tau)| + 1 \right) \\
    & = \left( |E(G_1)| + |E(G_2)| + |E(P_1 \cup P_2)| \right) - (|V(G_1)| + |V(G_2)| + |\tau|)  + 3 \\
    & =  \left( |E(G_1 \cup G_2)| + |E(P_1)|+  |E(P_2)| \right) - (|V(G_1)| + |V(G_2)| + |\tau|)  + 3 \\ 
    & \explain{(a)}{=} |E(G_1 \cup G_2)| - \left(  |V(G_1) \cap V(P_1)^c| + |V(G_2) \cap V(P_2)^c| + |\tau| \right) +1 \\
    & \explain{(b)}{=} |E(G_1 \cup G_2)| -  |\pi| +1 \\
    & \explain{(c)}{=} |E(H)| - |V(H)| + 1,
\end{align*}
where in step (a) we used the fact that for any path graph $P$, $|V(P)| = |E(P)| + 1$, in step (b) we used the formula for $\pi$ given in Property 2, and in step (c) we recalled that $H = (G_1 \cup G_2)_\pi$. Hence, we have identified a collection of edge disjoint cycles $\calC$ in $H$ with $|\calC| = |E(H)| - |V(H)| + 1$, and so by \Cref{lem:partial-cactus-characterization}(a), we conclude that $H$ is a cactus graph with:
\begin{align*}
    \cyc(H) = \calC = \cyc(C_1) \cup \cyc(C_2) \cup \cyc((P_1 \cup P_2)_\tau),
\end{align*}
which completes the proof of \Cref{prop:cactus-graft}. 
\subsection{Proof of \Cref{prop:mixed-Hermite-monomial}} \label{sec:melon-graph-proof}
\paragraph{Setup.} Recall that we are given:
\begin{itemize}
    \item A collection of bi-rooted path graphs $P_1, P_2, \dotsc, P_{m+1},$ where the first $m$ paths $P_1, P_2, \dotsc, P_{m}$ have length $\geq 2,$ and $P_{m+1}$ is a path of length $1$ with edge set given by $E(P_{m+1})=\{e_\bullet\}.$
    \item A disassortative partition $\pi \in \calP_\times(P_1, \dotsc, P_{m+1}).$
    \item A simple graph $H$ which satisfies $M_{\pi,1} \subset H \subset M_{\pi,s}$. Here,  $M_{\pi}$  is  $\pi$-quotient graph obtained by merging the vertices of $M \bydef P_1 \cup P_2 \cup \dotsb P_{m+1}$ according to the disassortative partition $\pi,$ and $M_{\pi, 1}, M_{\pi,s}$ denote the multiplicity-$1$ restriction and simplification of  $M_{\pi}$, respectively (see \Cref{def:simplification}).  
    \item An indexing function $\omega:E(H) \to \N$.
\end{itemize} 
Our goal is to show that the number of walks in any optimal Euler decomposition $\calK$ of $(H,\omega)$ is bounded by:
\begin{align} \label{eq:euler-estimate-melon}
    |\calK| & \leq  \frac{|E(M_\pi)| + \|\omega\|}{2} - |V(H)| - \frac{m+1}{2} + 2
\end{align}
and to show that $(\pi, H, \omega, \calK)$ saturate this bound if and only if they satisfy a certain graph structure. 
We include in remarks throughout the proof how the proof of \Cref{prop:mixed-Hermite-monomial} changes when $P_{m+1}$ is a path of length $\geq 2.$ We split the proof into two lemmas: \Cref{lem:melon-estimate}, which proves the claimed Euler number bound in \eqref{eq:melon-eulernum}, and \Cref{lem:disj-cycles}, which analyzes the structure of $(\pi, H, \omega, \calK)$ that saturate this bound.  
\begin{lemma} \label{lem:melon-estimate}  Assume that $P_{m+1}$ is a path of length-$1$ consisting of a single edge $e_{\bullet}$ connecting the two root vertices. We have
\begin{align} \label{eq:lem-melon-estimate}
    |\calK| & \leq  \frac{|E(M_\pi)| + \|\omega\|}{2} - |V(H)| - \frac{m+1}{2} + 2.
\end{align}
Moreover, if $(\pi, H, \omega, \calK)$ saturate the above bound, then:
\begin{enumerate}[(a)]
    \item Each edge $e \in E(M_\pi)$ has multiplicity $\mult{M_\pi}{e} \in \{1,2\}$ and $H = M_{\pi,1}$, where $M_{\pi,1}$ denotes the multiplicity-$1$ restriction of $M_\pi$ (see \Cref{def:simplification}).
     \item There exists a partition of the walks in $\calK$ into two disjoint sets $\calK_{\mathrm{cycle}}$ and $\calK_{\mathrm{path}}$ such that: 
    \begin{enumerate}[(i)]
        \item For each walk $\kappa \in \calK_{\mathrm{cycle}}$, $\kappa = \ind_{S_\kappa}$ for some cycle $S_\kappa \in \cyc(H)$. 
        \item For each walk $\kappa \in \calK_{\mathrm{path}}$, $\kappa = 2 \cdot \ind_{S_\kappa}$ for some subset $S_\kappa = \{e_1, e_2\} \subset E(H) \backslash \{e_{\bullet}\}$ consisting of two edges $e_1, e_2$ which share a common vertex: $|\partial_H(e_1) \cap \partial_H(e_2)| = 1$.  
    \end{enumerate}
    \item The collection of edge sets $\{S_\kappa \backslash \{e_{\bullet}\}: \kappa \in \calK_{\mathrm{cycle}}\} \cup \{S_\kappa : \kappa \in \calK_{\mathrm{path}}\}$ are disjoint, and so the edge set of $H$ can be partitioned as:
    \begin{align*}
        E(H) & = \{e_{\bullet}\} \sqcup \left( \bigsqcup_{\kappa \in \calK_{\mathrm{cycle}}} S_\kappa \backslash \{e_{\bullet}\} \right) \sqcup \left( \bigsqcup_{\kappa \in \calK_{\mathrm{path}}} S_\kappa \right) \sqcup E_0(H),
    \end{align*}
    where $E_0(H) = \{e \in E(H)\backslash \{e_{\bullet}\}: \kappa(e) = 0 \; \forall \; \kappa \in \calK \}$ denotes the set of remaining edges that are not visited by any walk in $\calK$.
    \item For any walk $\kappa \in \calK$ and any edge $e \in S_\kappa \backslash \{e_{\bullet}\},$ we have:
    \begin{align*}
        \omega(e) = \kappa(e) =  \begin{cases} 1 & \text{ if  $e \in S_\kappa \backslash \{e_{\bullet}\}$ and $\kappa \in \calK_{\mathrm{cycle}}$} \\ 2 & \text{ if  $e \in S_\kappa$ and $\kappa \in \calK_{\mathrm{path}}$}  \end{cases}.
    \end{align*}.
\end{enumerate}
\end{lemma}
\begin{remark} When $P_{m+1}$ is a path of length $\geq 2$, there is no single edge connecting the two root vertices of $M = P_1 \cup P_2 \cup \dotsb \cup P_{m+1}$, and consequently, the same is true for the quotient graph $M_\pi$. In this setting, the above lemma continues to hold after replacing $\{e_{\bullet}\}$ (the singleton consisting of the edge connecting the two root vertices of $M_\pi$) with the empty set $\emptyset$.
\end{remark}
\paragraph{Analysis of the Tight Case.} Note that \Cref{lem:melon-estimate} already proves the main Euler number estimate \eqref{eq:euler-estimate-melon} claimed in \Cref{prop:mixed-Hermite-monomial}. It also characterizes some structural properties of $(\pi, H, \omega, \calK)$ which saturate this estimate, but some of these structural properties are weaker than those claimed in \Cref{prop:mixed-Hermite-monomial}. To strengthen them, we will exploit the fact that \Cref{lem:melon-estimate} identifies a collection of cycles $\{S_\kappa: \kappa \in \calK_{\mathrm{cycle}}\}$ which are ``nearly'' edge-disjoint in the sense that they can only overlap on the single edge $e_{\bullet}$ connecting the two roots (\Cref{lem:melon-estimate}(e)). We will argue that if the estimate in \eqref{eq:euler-estimate-melon} is tight, then the following bound on the number of ``nearly'' disjoint cycles must also be saturated, which will allow us to infer the claimed structural properties of $(\pi, H, \omega, \calK)$. 

\begin{lemma} \label{lem:disj-cycles} Assume that $P_{m+1}$ is a path of length-$1$ consisting of a single edge $e_{\bullet}$ connecting the two root vertices. Let $\calK$ be an Euler decomposition of $(H,\omega)$ which saturates the bound \eqref{eq:lem-melon-estimate} in \Cref{lem:melon-estimate}. Then,
\begin{align} \label{eq:disj-cycle-bound}
    |\calK_{\mathrm{Cycle}}| + |\cyc_2(M_\pi)| & \leq \frac{m+\omega(e_{\bullet})}{2} + |V(M)|  - |\pi|,
\end{align}
where $\cyc_2(M_\pi) = \{C \in \cyc(M_\pi): |C| = 2\}$ denotes the set of cycles of length $2$ in $M_\pi$. Moreover, if $(\pi, H, \omega,\calK)$ saturate this bound, then we must have:
\begin{enumerate}[(a)]
\item There exists a subset $S \subset [m]$ of cardinality $|S| = m - \omega(e_{\bullet})$, a pairing $\tau \in \calP_2(S)$, and disassortative partitions $\tau_{ab} \in \calP_\times(P_a, P_b)$ for each pair $\{a,b\} \in \tau$ such that:
        \begin{align*}
            \pi & = \left( \bigcup_{\{a,b\} \in \tau} \tau_{ab} \right) \cup \bigcup_{a \in S^c} \bigcup_{\substack{v \in V(P_a)}} \{v\}.
        \end{align*}
        That is, for each pair $\{a,b\} \in \tau$, $\pi$ merges the vertices of $V(P_a \cup P_b)$ according to the disassortative partition $\tau_{ab}$, while the vertices of the unpaired paths $\{P_a: a \in S^c\}$ are not merged with any other vertex. 
        \item For each pair $\{a,b\} \in \tau$, the $\tau_{ab}$-quotient of $P_a \cup P_b$ is a cactus. 
    \item $\calK_{\mathrm{path}} = \emptyset$ and $E_0(H) = \emptyset$. 
    \item $\calK_{\mathrm{cycle}}$ is given by:
    \begin{align*}
        \calK_{\mathrm{cycle}} = \{\ind_C: C \in \cyc((P_a \cup P_b)_{\tau_{ab}}), |C| \geq 3,  \{a,b\} \in \tau\} \cup \{\ind_{E(P_a) \cup \{e_{\bullet}\}}: a \in S^c\}
    \end{align*}
\end{enumerate}
\end{lemma}

\begin{remark} If $P_{m+1}$ is a path of length $\geq 2$, then the bound in \eqref{eq:disj-cycle-bound} becomes:
\begin{align*}
    |\calK_{\mathrm{Cycle}}| + |\cyc_2(M_\pi)| & \leq \frac{m+1}{2} + |V(M)|  - |V(H)|.
\end{align*}
If $(\pi, H, \omega, \calK)$ saturate this bound, then the structural properties claimed in items (1-4) of \Cref{lem:disj-cycles} continue to hold with $S = [m+1]$ and $S^c = \emptyset$.
\end{remark}

We now prove \Cref{prop:mixed-Hermite-monomial}, assuming the two lemmas above. 
\begin{proof}[Proof of \Cref{prop:mixed-Hermite-monomial}] \Cref{prop:mixed-Hermite-monomial} claims that the number of walks in an optimal Euler decomposition $\calK$ is bounded by:
\begin{align*}
      |\calK| & \leq  \frac{|E(M_\pi)| + \|\omega\|}{2} - |V(H)| - \frac{m+1}{2} + 2.
\end{align*}
This estimate follows from \Cref{lem:melon-estimate}. Next, we consider the setting where $(\pi, H, \omega, \calK)$ saturate the above bound, that is:
\begin{align} \label{eq:saturation}
     \frac{|E(M_\pi)| + \|\omega\|}{2} - |V(H)| - \frac{m+1}{2} + 2 - |\calK| & = 0.
\end{align}
In this case, \Cref{prop:mixed-Hermite-monomial} claims that the above identity is equivalent to $(\pi, H, \omega, \calK)$ satisfying the following set of conditions:
\begin{enumerate}[(a)]
               \item There exists a subset $S \subset [m]$ of cardinality $|S| = m - \omega(e_{\bullet})$, a pairing $\tau \in \calP_2(S)$, and a collection of disassortative partitions $\calT = \{\tau_{ab} \in \calP_\times(P_a, P_b) \text{ for each pair } \{a,b\} \in \tau \}$ such that:
        \begin{align*}
            \pi & = \Pi_{\calT} \quad \text{where} \quad \Pi_{\calT} \bydef \left( \bigcup_{\{a,b\} \in \tau} \tau_{ab} \right) \cup \bigcup_{a \in S^c} \bigcup_{\substack{v \in V(P_a)}} \{v\}.
        \end{align*}
        That is, for each pair $\{a,b\} \in \tau$, $\pi$ merges the vertices of $V(P_a \cup P_b)$ according to the disassortative partition $\tau_{ab}$, while the vertices of the unpaired paths $\{P_a: a \in S^c\}$ are not merged with any other vertex. 
        \item For each pair $\{a,b\} \in \tau$, the $\tau_{ab}$-quotient of $P_a \cup P_b$ is a cactus. 
        \item Each edge $e \in E(M_\pi)$ has multiplicity $\mult{M_\pi}{e} \in \{1,2\}$ and the restriction $H$ consists of all multiplicity-$1$ edges of $M_\pi$. That is, $E(H) = \{e \in E(M_\pi): \mult{M_\pi}{e} = 1 \}$. 
        \item The indexing function $\omega$ satisfies $\omega(e) = 1$ for all $e \in E(H)$, $e \neq e_{\bullet}$.
        \item $\calK$ is complete and is given by:
        \begin{align*}
            \calK & = \{\ind_C: C \in \cyc((P_a \cup P_b)_{\tau_{ab}}), |C| \geq 3, \{a,b\} \in \tau\} \cup \{\ind_{E(P_a) \cup \{e_{\bullet}\}}: a \in S^c\}.
        \end{align*}
    \end{enumerate}
We first show that \eqref{eq:saturation} implies the above conditions, and then prove the converse. Suppose \eqref{eq:saturation}  holds, and note that in this case the tightness conditions of \Cref{lem:melon-estimate} hold. We will argue that the tightness conditions of \Cref{lem:disj-cycles} also hold. To  this end, we analyze the various terms that appear on the LHS of \eqref{eq:saturation}:
\begin{itemize}
    \item We compute $\|\omega\|$ using the partition of $E(H)$ provided in \Cref{lem:melon-estimate}(c):
\begin{align*} 
     E(H) & = \{e_{\bullet}\} \sqcup \left( \bigcup_{\kappa \in \calK_{\mathrm{cycle}}} S_\kappa \backslash \{e_{\bullet}\} \right) \sqcup \left( \bigcup_{\kappa \in \calK_{\mathrm{path}}} S_\kappa \right) \sqcup E_0(H).
\end{align*}
Since $\|\omega\| = \sum_{e \in E(H)} \omega(e)$, each edge in the RHS above contributes at least $1$ to $\|\omega\|$ (recall $\omega: E(H) \to \N$). The edge $e_{\bullet}$ has an extra contribution of $\omega(e_{\bullet}) - 1$ and for each $\kappa \in \calK_{\mathrm{path}}$, the two edges in $S_\kappa$ have an additional contribution of $1$ per edge (since $\omega(e) = 2$ for any $e \in S_\kappa$ and $\kappa \in \calK_{\mathrm{path}}$, see \Cref{lem:melon-estimate}(e)).  Hence, we have the lower bound:
\begin{align} \label{eq:omega-lb}
    \|\omega\| & \geq |E(H)| + 2 |\calK_{\mathrm{path}}| + \omega(e_{\bullet}) - 1.
\end{align}
Moreover, recall from \Cref{lem:melon-estimate}(a) that $E(M_\pi)$ can be partitioned into $E(H)$ and the set of edges of $M_\pi$ which form $2$-cycles (or double edges), and so:
\begin{align*}
    |E(M_\pi)| = |E(H)| + 2 |\cyc_2(M_\pi)| \iff |E(H)| = |E(M_\pi)| - 2 |\cyc_2(M_\pi)|.
\end{align*}
Plugging this into the inequality in \eqref{eq:omega-lb}, we obtain:
\begin{subequations} \label{eq:saturation-simplification}
\begin{align}
     \|\omega\| & \geq |E(M_\pi)|  + 2 |\calK_{\mathrm{path}}| + \omega(e_{\bullet}) - 2 |\cyc_2(M_\pi)| - 1.
\end{align}
\item By \Cref{lem:melon-estimate}(b), the Euler decomposition $\calK$ can be partitioned as $\calK_{\mathrm{path}} \sqcup \calK_{\mathrm{cycle}}$, and so:
\begin{align}
    |\calK| & = |\calK_{\mathrm{path}}| + |\calK_{\mathrm{cycle}}|.
\end{align}
\item Finally, we compute $|E(M_\pi)| = |E(M)|$ by recalling that $M = P_1 \cup P_2 \cup \dotsb \cup P_{m+1}$ and hence:
\begin{align}
    |E(M_\pi)| = |E(M)| = \sum_{i=1}^{m+1}|E(P_i)| \explain{(a)}{=} \sum_{i=1}^{m+1} (|V(P_i)| - 1) \explain{(b)}{=} |V(M)| + 2m - (m+1) = |V(M)| + m - 1,
\end{align}
\end{subequations}
where in step (a) we used the observation that the number of vertices in any path graph is greater than its number of edges by 1. In step (b), we recalled that the graft $M$ of the paths $P_1, \dotsc, P_{m+1}$ merges the first roots of $P_{1:m+1}$ into a single vertex and likewise for the second root, so it has $2m$ less roots than the disjoint union $P_1\sqcup\cdots \sqcup P_{m+1}.$
\end{itemize}
Lower-bounding the LHS of \eqref{eq:saturation} using \eqref{eq:saturation-simplification}, we conclude that  $(\pi, H, \omega, \calK)$ satisfy the inequality: 
\begin{align*}
     0 &\geq  \frac{m+\omega(e_{\bullet})}{2} + |V(M)|  - |V(H)| - (|\calK_{\mathrm{cycle}}| + |\cyc_2(M_\pi)|) \\
     & = \frac{m+\omega(e_{\bullet})}{2} + |V(M)|  - |\pi| - (|\calK_{\mathrm{cycle}}| + |\cyc_2(M_\pi)|) & \text{[since $V(H) = |\pi|$ because $H \subset_r M_{\pi}$]} \\
     &\explain{(a)}{\geq} 0,
\end{align*}
where the inequality in step (a) follows from \Cref{lem:disj-cycles}. This means that $(\pi, H, \omega, \calK)$ also saturate the inequality in \Cref{lem:disj-cycles} and hence satisfy the tightness conditions stated there. Now, each of the structural properties of $(\pi, H, \omega, \calK)$ claimed in \Cref{prop:mixed-Hermite-monomial} follows easily from the tightness conditions of \Cref{lem:melon-estimate} and \Cref{lem:disj-cycles}:
\begin{itemize}
    \item \emph{\Cref{prop:mixed-Hermite-monomial}(a,b):} The claimed formula for the disassortative partition $\pi$ corresponds to items \Cref{lem:disj-cycles}(a,b). 
    \item  \emph{\Cref{prop:mixed-Hermite-monomial}(c):} The claim that the multiplicity of any edge in $M_\pi$ is $1$ or $2$ and that $H$ corresponds to the restriction of $M_\pi$ formed by the multiplicity-$1$ edges (\Cref{prop:mixed-Hermite-monomial}(c)) was proved in of \Cref{lem:melon-estimate}(a). 
    \item \emph{\Cref{prop:mixed-Hermite-monomial}(d):} Next, we deduce the assertion that $\omega(e) = 1$ for any edge $e \in E(H) \backslash \{e_{\bullet}\}$. Recall from \Cref{lem:melon-estimate}(c)) that the edges of $H$ can be partitioned as:
    \begin{align*}
         E(H) & = \{e_{\bullet}\} \sqcup \left( \bigsqcup_{\kappa \in \calK_{\mathrm{cycle}}} S_\kappa \backslash \{e_{\bullet}\} \right) \sqcup \left( \bigsqcup_{\kappa \in \calK_{\mathrm{path}}} S_\kappa \right) \sqcup E_0(H) \explain{(a)}{=}  \{e_{\bullet}\} \sqcup \left( \bigsqcup_{\kappa \in \calK_{\mathrm{cycle}}} S_\kappa \backslash \{e_{\bullet}\} \right),
    \end{align*}
    where in step (a) we used the fact that $E_0(H) = \calK_{\mathrm{path}} = \emptyset$ (see \Cref{lem:disj-cycles}(c)). Hence any edge $e \in E(H)$ such that $e \neq e_{\bullet}$ lies in the set $S_\kappa$ for some $\kappa \in \calK_{\mathrm{cycle}},$ so by \Cref{lem:melon-estimate}(d), we have $\omega(e) = 1$. 
    \item \emph{\Cref{prop:mixed-Hermite-monomial}(e):} Next, we analyze the structure of the Euler decomposition $\calK$. From \Cref{lem:melon-estimate}(b), we know that the Euler decomposition $\calK$ can be partitioned as $\calK_{\mathrm{cycle}} \sqcup \calK_{\mathrm{path}}$. \Cref{lem:disj-cycles}(c) shows that $\calK_{\mathrm{path}} = \emptyset$ and \Cref{lem:disj-cycles}(d) provides a formula for $\calK_{\mathrm{cycle}}$, and so we conclude that:
    \begin{align} \label{eq:melon-eulerdecomp}
         \calK = \{\ind_C: C \in \cyc((P_a \cup P_b)_{\tau_{ab}}), |C| \geq 3,  \{a,b\} \in \tau\} \cup \{\ind_{E(P_a) \cup \{e_{\bullet}\}}: a \in S^c\}.
    \end{align}
    Finally, we check that $\calK$ is a complete Euler decomposition, that is:
    \begin{align*}
        \omega(e) & = \sum_{\kappa \in \calK} \kappa(e) \quad \forall \;e \; \in \; E(H).
    \end{align*}
    For $e \neq e_{\bullet}$ this follows from \Cref{lem:melon-estimate}(d), which shows that $\omega(e) = \kappa(e)$ if $e \in S_\kappa$ and $\kappa \in \calK$. For $e = e_{\bullet}$, we observe from \eqref{eq:melon-eulerdecomp} that exactly $|S^c| = \omega(e_{\bullet})$ walks pass through $e_{\bullet}$, and so 
    \begin{align*}
        \omega(e_\bullet)=|S^c|\leq \sum_{\kappa}\kappa(e_\bullet)\leq\omega(e_\bullet)\implies \omega(e_\bullet)=\sum_{\kappa}\kappa(e_\bullet).
    \end{align*}
\end{itemize}
Next, we prove the converse: we assume that $(\pi, H, \omega, \calK)$ satisfy the conditions (a-e) above and show \eqref{eq:saturation}, which we recall below:
\begin{align}\label{eq:mellon-converse}
     |\calK|=\frac{|E(M_\pi)| + \|\omega\|}{2} - |V(H)| - \frac{m+1}{2} + 2.
\end{align}
Note that the conditions (c),(e) immediately imply:
\begin{align*}
    H=M_{\pi,1},\quad |\calK|=n_\tau + |S^c|,\quad \text{where }n_\tau\bydef |\{\ind_C: C \in \cyc((P_a \cup P_b)_{\tau_{ab}}), |C| \geq 3, \{a,b\} \in \tau\}|.
\end{align*}
Hence, the identity \eqref{eq:mellon-converse} reduces to:
\begin{align*}
     n_\tau + |S^c|=\frac{|E(M_\pi)| + \|\omega\|}{2} - |V(M_{\pi,1})| - \frac{m+1}{2} + 2.
\end{align*}
Since $n_\tau$ is the number of cycles in $\cup_{\{a,b\}\in\tau}\cyc((P_a \cup P_b)_{\tau_{ab}})$ that are not 2-cycles and since $\mult{M_\pi}{e} \in \{1,2\}$ by condition (c), we have:
\begin{align}
    n_\tau+|S^c|&=|\cup_{\{a,b\}\in\tau}\cyc((P_a \cup P_b)_{\tau_{ab}})| - \frac{|E(M)|-|E(M_{\pi,1})|}{2}+|S^c|\notag\\
    &\explain{(a)}{=}\frac{m-\omega(e_\bullet)}{2}+|V(M)|-|V(M_{\pi,1})|- \frac{|E(M)|-|E(M_{\pi,1})|}{2}+|S^c|\notag\\
    &\explain{(b)}{=}\frac{m-\omega(e_\bullet)}{2}+|E(M)|-(m+1)+2-|V(M_{\pi,1})|- \frac{|E(M)|-|E(M_{\pi,1})|}{2}+|S^c|\notag\\
    &\explain{(c)}{=} \frac{|E(M_\pi)|+\|\omega\|}{2} -|V(M_{\pi,1})|-\frac{m+1}{2}+2\underbrace{- \frac{\|\omega\|}{2}-\frac{m+1}{2}+\frac{m-\omega(e_\bullet)}{2}+\frac{|E(M_{\pi,1})|}{2}+|S^c|}_{(\star)},\label{eq:mellon-star}
\end{align}
where we explain the steps (a-c) below:
\begin{itemize}
    \item Step (a) follows from noting that the cycles in $\cup_{\{a,b\}\in\tau}\cyc((P_a \cup P_b)_{\tau_{ab}})$ consist of the cycles that were originally in $M$ and the additional cycles formed through the disassortative partitions $\tau_{a,b}$s. Here, condition (a) ensures that $m-\omega(e_\bullet)$ is even.
    \item Step (b) holds since the number of vertices in a path is one more than the number of edges in the path, and the two root vertices are shared:
\begin{align*}
    |V(M)|=|E(M)|+(m+1)-2(m+1) + 2=|E(M)|-(m+1)+2.
\end{align*}
\item Step (c) follows from noting that $|E(M)|=|E(M_\pi)|,$ adding and subtracting $\|\omega\|/2,$ and rearranging the terms. 
\end{itemize}
Next, we simplify $(\star)$ as:
\begin{align*}
    (\star)&=- \frac{\|\omega\|}{2}-\frac{m+1}{2}+\frac{m-\omega(e_\bullet)}{2}+\frac{|E(M_{\pi,1})|}{2}+|S^c|&&\text{[\eqref{eq:mellon-star}]}\\
    &= - \frac{|E(M_{\pi,1})|+\omega(e_\bullet)-1}{2}-\frac{m+1}{2}+\frac{m-\omega(e_\bullet)}{2}+\frac{|E(M_{\pi,1})|}{2}+|S^c|&&\text{[condition (d)]}\\
    &= -\frac{\omega(e_\bullet)}{2}-\frac{m}{2}+\frac{m-\omega(e_\bullet)}{2}+|S^c|\\
    &= -\frac{\omega(e_\bullet)}{2}-\frac{m}{2}+\frac{m-\omega(e_\bullet)}{2}+\omega(e_\bullet)&&\text{[condition (a)]}\\
    &= 0.
\end{align*}

This concludes the proof of \Cref{prop:mixed-Hermite-monomial}. In the next two subsections, we prove \Cref{lem:melon-estimate} and \Cref{lem:disj-cycles}, which we took for granted.
\end{proof}

\subsubsection{Proof of \Cref{lem:melon-estimate}}

A key ingredient is the following claim, which provides a useful upper bound on $|\calK|$ by extending the arguments used in the proof of \Cref{prop:euler}. 

\begin{claim} \label{claim:cyclomatic-melon} Let $\calK$ be any optimal Euler decomposition of $(H,\omega)$. Then, for any $r \in \{\grt_1(M_\pi), \grt_2(M_\pi)\},$
\begin{align} \label{eq:melon-cyclomatic-estimate}
    |\calK| & \leq \frac{\|\omega\| - |E(H)|}{2} + \mathrm{dim}(\csp(M_{\pi,s}^{-r})) + \frac{\deg{H}{r}}{2},
\end{align}
where $M_{\pi,s}$ denotes the simplification of $M_{\pi}$ (recall \Cref{def:simplification}) and $M_{\pi,s}^{-r}$ denotes the restriction of $M_{\pi,s}$ obtained by deleting all edges attached to $r$. Moreover, if $\calK$ saturates this bound for both choices of $r \in \{\grt_1(M_\pi), \grt_2(M_\pi)\}$, then $\calK$ satisfies:
\begin{enumerate}
    \item  There exists a partition of the walks in $\calK$ into two disjoint sets $\calK_{\mathrm{cycle}}$ and $\calK_{\mathrm{path}}$ such that: 
    \begin{enumerate}
        \item For each walk $\kappa \in \calK_{\mathrm{cycle}}$, $\kappa = \ind_{S_\kappa}$ for some cycle $S_\kappa \in \cyc(H)$. 
        \item For each walk $\kappa \in \calK_{\mathrm{path}}$, $\kappa = 2 \cdot \ind_{S_\kappa}$ for some subset $S_\kappa = \{e_1, e_2\} \subset E(H) \backslash \{e_{\bullet}\}$ consisting of two edges $e_1, e_2$ that share a common vertex: $|\partial_H(e_1) \cap \partial_H(e_2)| = 1$.  
    \end{enumerate}
    \item The collection of edge sets $\{S_\kappa \backslash \{e_{\bullet}\}: \kappa \in \calK_{\mathrm{cycle}}\} \cup \{S_\kappa : \kappa \in \calK_{\mathrm{path}}\}$ are disjoint.
    \item For any $\kappa \in \calK$ and any edge $e \in S_\kappa \backslash \{e_{\bullet}\},$ $\omega(e) = \kappa(e)$.
\end{enumerate}
\end{claim}
If one takes this claim for granted, the proof of \Cref{lem:melon-estimate} is straightforward.
\begin{proof}[Proof of \Cref{lem:melon-estimate}] We first prove the claimed upper bound on $|\calK|$, that is:
\begin{align*} 
  (\star) \bydef \frac{|E(M_\pi)| + \|\omega\|}{2} - |V(H)| - \frac{m+1}{2} + 2 - |\calK| \geq 0.
\end{align*}
Let us pick any $r \in \{\grt_1(M_\pi), \grt_2(M_\pi)\}$ and bound $|\calK|$ using \Cref{claim:eulerian-cycle}, which gives:
\begin{align} \label{eq:melon-bound-final-goal}
   (\star) \geq  \frac{|E(M_\pi)| + \|\omega\|}{2} - |V(H)| - \frac{m+1}{2} + 2 - \left(\frac{\|\omega\| - |E(H)|}{2} + \mathrm{dim}(\csp(M_{\pi,s}^{-r})) + \frac{\deg{H}{r}}{2}  \right).
\end{align}
We can simplify the RHS by computing $\mathrm{dim}(\csp(M_{\pi,s}^{-r}))$ using \Cref{fact:cyclomatic}:
\begin{align*}
    \mathrm{dim}(\csp(M_{\pi,s}^{-r})) & = |E(M_{\pi,s}^{-r})|  -  |V(M_{\pi,s}^{-r})|  + \cc(M_{\pi,s}^{-r}) \explain{(a)}{=} |E(M_{\pi,s}^{-r})|  -  |V(H)|  + 2,
\end{align*}
where in step (a), we recalled that $M_{\pi,s}^{-r}$ is the restriction of $M_{\pi,s}$ (the simplification of $M_\pi$) obtained by deleting all edges connected to $r$ and so it has two connected components: one consisting of the isolated vertex $r$ and the other consisting of all remaining vertices. We also observed that the two graphs $M_{\pi,s}^{-r}$ and $H$ have the same vertex sets. Plugging this formula for $\mathrm{dim}(\csp(M_{\pi,s}^{-r}))$ into \eqref{eq:melon-bound-final-goal}, we obtain:
\begin{align}\label{eq:star-lb}
    (\star) \geq \frac{|E(M_\pi)| + |E(H)|}{2} - |E(M_{\pi,s}^{-r})|  - \frac{m+1 + \deg{H}{r}}{2}. 
\end{align}
To show that the RHS is non-negative, we write it as a sum of the contributions coming from the edges in $E(M_{\pi,s})$ and argue that the contribution of each edge is non-negative:
\begin{align*}
     (\star) &\explain{\eqref{eq:star-lb}}{\geq}\frac{|E(M_\pi)| + |E(H)|}{2} - |E(M_{\pi,s}^{-r})|  - \frac{m+1 + \deg{H}{r}}{2}  \\ &  = \frac{1}{2} \sum_{e \in E(M_{\pi,s})} \mult{M_\pi}{e} + \ind_{e\in E(H)} -  2\ind_{e \notin \partial_{M_\pi}(r)} - \mult{M_\pi}{e} \cdot \ind_{e \in \partial_{M_\pi}(r)} -  \ind_{e \in E(H) \cap \partial_{M_\pi}(r)},
\end{align*}
where $\mult{M_{\pi}}{e}$  is the multiplicity of the edge $e$ in the graph $M_{\pi}$ and $\partial_{M_\pi}(r)$ denotes the set of edges incident on $r$ in $M_\pi$. To check that each summand in the above display has a non-negative contribution, we consider two cases:
\begin{description}
    \item[Case 1: $e \notin \partial_{M_\pi}(r)$.] Such an edge contributions $\mult{}{e} + \ind_{e\in E(H)} - 2$. If $e \in E(H)$, the contribution simplifies to $\mult{}{e} - 1$, which is indeed non-negative since the multiplicity of any edge is $\geq 1$.  If $e \notin E(H)$, the contribution simplifies to $\mult{}{e} - 2$, which is also non-negative since such an edge $e$ has multiplicity at least 2, recalling that \Cref{prop:mixed-Hermite-monomial} requires that all edges of multiplicity $1$ are retained in $H$. 
    \item[Case 2: $e \in \partial_{M_\pi}(r)$.]  The contribution of such an edge simplifies to $0$.
\end{description}
Hence, we have proved that $(\star) \geq 0$, which gives the claimed bound on $\calK$:
\begin{align*}
    (\star) \bydef \frac{|E(M_\pi)| + \|\omega\|}{2} - |V(H)| - \frac{m+1}{2} + 2 - |\calK| \geq 0 \iff |\calK| \leq \frac{|E(M_\pi)| + \|\omega\|}{2} - |V(H)| - \frac{m+1}{2} + 2.
\end{align*}
Now, we analyze the case where $(\pi, H, \omega, \calK)$ saturate this bound. This can only happen when the bound from \Cref{claim:cyclomatic-melon} and the analyses in Case 1 and Case 2 are tight for both choices of $r \in \{\grt_1(M_{\pi}), \grt_2(M_{\pi})\}$. These tightness conditions give us all the structural properties claimed in \Cref{lem:melon-estimate}:
\begin{itemize}
    \item \emph{\Cref{lem:melon-estimate}(a):} An inspection of Case 1 shows that the analysis is tight if for any edge $e \notin \partial_{M_{\pi}}(r)$, we have:
    \begin{align*}
        \mult{M_{\pi}}{e} & = \begin{cases} 1 & \text{ if } e \in E(H) \\ 2 & \text{ if } e \notin E(H)  \end{cases}.
    \end{align*}
    Since the choice of $r \in \{\grt_1(M_\pi), \grt_2(M_\pi)\}$ is arbitrary, the above condition should hold for all edges except those connecting the two roots of $M_\pi.$  Since a disassortative partition $\pi$ cannot merge a root vertex with any other vertex, there is exactly one edge connecting the two roots, namely $e_{\bullet}$, which has multiplicity $1$. Recalling that \Cref{prop:mixed-Hermite-monomial} assumes that $H$ satisfies the requirement $M_{\pi,1} \subset_r H$, we conclude that:
    \begin{align*}
        \mult{M_\pi}{e} \in \{1,2\} \; \forall \;e \in E(M_\pi), \quad H = M_{\pi,1},
    \end{align*}
    as claimed in \Cref{lem:melon-estimate}(a).
    \item  \emph{\Cref{lem:melon-estimate}(b,c,d):} These are exactly the tightness conditions (a,b,c) in \Cref{claim:cyclomatic-melon}. 
\end{itemize}
\end{proof}
We conclude the proof of \Cref{lem:melon-estimate} with the proof of \Cref{claim:cyclomatic-melon}. 
\begin{proof}[Proof of \Cref{claim:cyclomatic-melon}] Let $r \in \{\grt_1(M_\pi), \grt_2(M_\pi)\}$ be any one of the two roots of $M_{\pi}$. Our goal is to show that:
\begin{align} \label{eq:claim-cyclomatic-melon-goal}
   (\diamond) \bydef  \frac{\|\omega\| - |E(H)|}{2} - |\calK|  + \mathrm{dim}(\csp(M_{\pi,s}^{-r})) + \frac{\deg{H}{r}}{2}  \geq 0.
\end{align}
The proof is organized into steps and re-uses many of the arguments used in the proof of \Cref{prop:euler}. 
\paragraph{Step 1: A Partition of $E(H)$.} As in the proof of \Cref{prop:euler}, we partition the edge set of $H$.  For each walk $\kappa \in \calK$, we define $H_\kappa \subset_r H$ as the restriction of $H$ induced by the edges visited by the walk associated with $\kappa$ at least once:
\begin{align*}
    V(H_\kappa) = V(H), \quad E(H_\kappa) & = \{e \in E(H): \kappa(e) \geq 1\}.
\end{align*}
Similarly, we define $H_0 \subset_r H$ to be the restriction induced by the edges that are not visited by any of the walks in the Euler decomposition:
\begin{align}  \label{eq:H_0-def}
     V(H_0) = V(H), \quad E(H_0) & = \{e \in E(H): \kappa(e) = 0 \; \forall \; \kappa \in  \calK\}.
\end{align}
As in the proof of \Cref{prop:euler}, we will find it helpful to partition $\cup_{\kappa \in \calK} E(H_\kappa)$ by picking for each restriction $H_\kappa$, a collection of edges $E^\star(H_\kappa) \subset E(H_\kappa)$  such that $\{E^\star(H_\kappa): \kappa \in \calK\}$ form a partition of $\cup_{\kappa \in \calK} E(H_\kappa)$. The exact construction of $E^\star(H_\kappa)$ will not be important. This gives us the following partition for $E(H)$:
\begin{align*}
    E(H) & = E(H_0) \sqcup\bigsqcup_{\kappa \in \calK} E^\star(H_\kappa).
\end{align*}
We refer to the edges in $E^\star(H_\kappa)$ as the $\star$-edges of the graph $H_\kappa$. Using this partition, we can express  the terms $|E(H)|$ and $\|\omega\|$ that appear in the expression for $(\diamond)$ in \eqref{eq:claim-cyclomatic-melon-goal} as:
\begin{align*}
    |E(H)| & = |E(H_0)| + \sum_{\kappa \in \calK} |E^\star(H_\kappa)|, \quad \|\omega\| = \|\delta\| + \sum_{\kappa \in \calK} \|\kappa\|,
\end{align*}
where:
\begin{align} \label{eq:delta-def-2}
    \delta(e) \bydef \omega(e) - \sum_{\kappa \in \calK} \kappa(e) \quad \forall \;e \; \in \; E(H).
\end{align}
Plugging the above formulas for $|E(H)|, \|\omega\|$ into \eqref{eq:claim-cyclomatic-melon-goal}, we obtain:
\begin{align} \label{eq:diamond}
    (\diamond) & =    \mathrm{dim}(\csp(M_{\pi,s}^{-r})) + \frac{\deg{H}{r}}{2} + \frac{\|\delta\| - |E(H_0)|}{2} + \sum_{\kappa \in \calK}\left( \frac{\|\kappa\| - |E^\star(H_\kappa)|}{2}  - 1\right).
\end{align}
\paragraph{Step 2: Classification of Walks in an Optimal Euler Decomposition.} Recall that while proving \Cref{prop:euler}, we had classified the walks in an optimal Euler decomposition into several disjoint subsets, which we recall below.

\begin{fact}[Restatement of \Cref{lem:find-cycles}] \label{fact:classification} Any optimal Euler decomposition $\calK$ can be partitioned into 4 disjoint subsets $\calK_0, \calK_1, \calK_{2}, \calK_{3}$ which satisfy the following:
\begin{enumerate}[(a)]
    \item For any walk $\kappa \in \calK_0$, $\|\kappa\| - |E^\star(H_\kappa)| = 0$. All edges of $H_\kappa$ are $\star$-edges $(E^\star(H_\kappa) = E(H_\kappa))$,  $\kappa = \ind_{E(H_\kappa)}$, and the edges in $E(H_\kappa)$ form a single cycle of length $\geq 3$.
    \item For any walk $\kappa \in \calK_1$, $\|\omega_\kappa\| - |E^\star(H_\kappa)| = 1.$ Moreover, $\calK_1$ can be partitioned into two disjoint sets $\calK_{1a}, \calK_{1b}$ which satisfy:
    \begin{enumerate}[(i)]
        \item For any $\kappa \in \calK_{1a}$, $H_\kappa$ has exactly $1$ non-$\star$ edge $(|E(H_\kappa) \cap E^\star(H_\kappa)^c| = 1)$, the edges $E(H_\kappa)$ form a single cycle of length $\geq 3$, and $\kappa = \ind_{E(H_\kappa)}$.
        \item For any $\kappa \in \calK_{1b}$, all edges of $H_\kappa$ are $\star$-edges $(E(H_\kappa) = E^\star(H_\kappa)),$ and  $H_\kappa$ contains a cycle $C_\kappa \subset E^\star(H_\kappa)$ of length $\geq 3$.
    \end{enumerate}
    \item For any walk $\kappa \in \calK_{2} \cup \calK_{2b}$,  $\|\kappa\| - |E^\star(H_\kappa)| = 2$ and  $|E(H_\kappa) \cap E^\star(H_\kappa)^c| \leq 2$. Moreover, $\calK_{2}$ can be partitioned into two disjoint sets $\calK_{2a}, \calK_{2b}$ which satisfy:
    \begin{enumerate}[(i)]
        \item If $\kappa \in \calK_{2a}$, $H_\kappa$ has a cycle $C_\kappa \subset E(H_\kappa)$ with at least one $\star$-edge $(|C_\kappa \cap E^\star(H_\kappa)| \geq 1)$.
        \item If $\kappa \in \calK_{2b}$, $H_\kappa$ consists of exactly two edges $e_1, e_2.$  Both are $\star$-edges $(E(H_\kappa) = E^\star(H_\kappa) = \{e_1, e_2\}),$ and they are incident on a common vertex $(|\partial e_1 \cap \partial e_2| = 1)$. Moreover, $\kappa = 2 \ind_{E(H_\kappa)}$. 
    \end{enumerate}
    \item For any $\kappa \in \calK_3$, $\|\kappa\| - |E^\star(H_\kappa)| \geq 3$.
\item The cycles $\{E(H_\kappa): \kappa \in \calK_0 \cup \calK_{1a}\} \cup \{C_\kappa: \kappa \in \calK_{1b}\}$ are linearly independent.
\end{enumerate}
\end{fact}
Using the above classification, we observe that:
\begin{align*}
    \frac{\|\kappa\| - |E^\star(H_\kappa)|}{2} - 1 &  \begin{cases} = -1 & \text{ if } \kappa \in \calK_0 \\ = -\frac{1}{2} & \text{ if } \kappa \in \calK_1 \\ = 0 & \text{ if } \kappa \in \calK_{2a} \cup \calK_{2b} \\ \geq \frac{1}{2} & \text{ if } \kappa \in \calK_3  \end{cases}.
\end{align*}
Plugging the above into \eqref{eq:diamond}, we obtain:
\begin{align} \label{eq:diamond-reformulate}
    (\diamond) \geq  \mathrm{dim}(\csp(M_{\pi,s}^{-r})) + \frac{\deg{H}{r}}{2} + \frac{\|\delta\| - |E(H_0)|}{2} - |\calK_0| - \frac{|\calK_1|}{2} + \frac{|\calK_3|}{2}.
\end{align}
To prove that the RHS is non-negative, as in the proof of \Cref{prop:euler}, we exploit the fact that each walk $\kappa \in \calK_0 \cup \calK_1$ contributes a linearly independent cycle (\Cref{fact:classification}(a,b)):
\begin{itemize}
    \item If this cycle does not pass through the root $r$, it will be in $M_{\pi,s}^{-r}$ (recall that $M_{\pi,s}^{-r}$ is the restriction of $M_{\pi,s}$ formed by deleting all edges attached to the root $r$), and its negative contribution can be offset by $\mathrm{dim}(\csp(M_{\pi,s}^{-r}))$. 
    \item If this cycle passes through $r$, we will argue that its contribution is offset by $\deg{H}{r}$. 
\end{itemize}
To implement this argument, we define:
\begin{align*}
    \calK_{r} &\bydef \{\kappa \in \calK_0 \cup \calK_1 \cup \calK_{2a}: \text{cycle $C_\kappa$ passes through root $r$}\}, \\  \calK_{-r} &\bydef \{\kappa \in \calK_0 \cup \calK_1 \cup \calK_{2a}: \text{cycle $C_\kappa$ does not pass through root $r$}\},
\end{align*}
where for each $\kappa \in \calK_0 \cup \calK_1 \cup \calK_{2a}$, $C_\kappa$ denotes the cycle identified by \Cref{fact:classification}. With these definitions, we can re-write \eqref{eq:diamond-reformulate} as:
\begin{align} \label{eq:diamond-final-formulation}
    (\diamond)  &\geq  \underbrace{\left(  \mathrm{dim}(\csp(M_{\pi,s}^{-r})) - |\calK_0 \cap \calK_{-r}| - \frac{|\calK_1 \cap \calK_{-r}|}{2}  \right)}_{T_1(r)} \nonumber \\ & \hspace{2cm} + \underbrace{\left( \frac{\deg{H}{r}}{2} - |\calK_0 \cap \calK_{r}| - \frac{|\calK_1 \cap \calK_{r}|}{2}\right)}_{T_2(r)} + \underbrace{\frac{\|\delta\| - |E(H_0)|}{2}}_{T_3}  + \frac{|\calK_3|}{2}.
\end{align}
We will argue that each of the terms $T_1(r), T_2(r), T_3$ in the above display is non-negative. 
\paragraph{Step 3: Analysis of $T_1(r)$.} For any $\kappa \in (\calK_0 \cup \calK_1) \cap \calK_{-r}$, \Cref{fact:classification}  identifies a cycle $C_\kappa \in \cyc(H_\kappa)$ that does not pass through the root $r,$ and the identified cycles $C_\kappa$ for $\kappa \in (\calK_0 \cup \calK_1) \cap \calK_{-r}$ are linearly independent. Since these cycles do not pass through the root $r$, they are also linearly independent cycles of $M_{\pi,s}^{-r}$, and so:
\begin{align*}
    T_1(r) &\bydef \mathrm{dim}(\csp(M_{\pi,s}^{-r})) - |\calK_0 \cap \calK_{-r}| - \frac{|\calK_1 \cap \calK_{-r}|}{2}  \\ &\geq ( |\calK_0 \cap \calK_{-r}| + |\calK_1 \cap \calK_{-r}|) - |\calK_0 \cap \calK_{-r}| - \frac{|\calK_1 \cap \calK_{-r}|}{2} \\ &= \frac{|\calK_1 \cap \calK_{-r}|}{2} \geq 0.
\end{align*}
This shows that $T_1(r) \geq 0$. We will also find it helpful to analyze the tight case where $T_1(r) = 0$, which occurs only when the inequalities in the above display are tight:
\begin{align*}
   \calK_1 \cap \calK_{-r} = \emptyset, \quad \mathrm{dim}(\csp(M_{\pi,s}^{-r})) = |\calK_0 \cap \calK_{-r}|.
\end{align*}
Hence, we have identified a collection of edge-disjoint cycles $\{E^\star(H_\kappa): \kappa \in \calK_0 \cap \calK_{-r}\}$ in $M_{\pi,s}^{-r}$ with cardinality $\mathrm{dim}(\csp(M_{\pi,s}^{-r}))$. By the characterization of partial cacti given in \Cref{lem:partial-cactus-characterization}, we conclude that:
\begin{align} \label{eq:term-1-tightcase}
     T_1(r) = 0 \implies M_{\pi,s}^{-r} \text{ is a partial cactus,} \quad \cyc(M_{\pi,s}^{-r}) = \{E^\star(H_\kappa): \kappa \in \calK_0 \cap \calK_{-r} \}, \quad \calK_1 \cap \calK_{-r} = \emptyset.
\end{align}
\paragraph{Step 4: Analysis of $T_2(r)$.} To analyze $T_2(r)$, we compute $\deg{H}{r}$ by exploiting the partition $E(H) = E(H_0) \sqcup (\sqcup_{\kappa \in \calK} E^\star(H_\kappa))$:
\begin{align*}
    T_2(r) &\explain{\eqref{eq:diamond-final-formulation}}{=} \frac{|\deg{H}{r}|}{2} - |\calK_0 \cap \calK_{r}| - \frac{|\calK_1 \cap \calK_{r}|}{2} \\
    & = \frac{1}{2} \sum_{\kappa \in \calK} (|\partial_{H}(r) \cap E^\star(H_\kappa)| + |\partial_{H}(r) \cap E(H_0)|) - |\calK_0 \cap \calK_{r}| - \frac{|\calK_1 \cap \calK_{r}|}{2} \\
    & \explain{(a)}{\geq} \frac{2|\calK_0 \cap \calK_r| + |\calK_{1a} \cap \calK_r| + 2|\calK_{1b} \cap \calK_r|}{2} - |\calK_0 \cap \calK_{r}| - \frac{|\calK_1 \cap \calK_{r}|}{2} \\
    & = \frac{|\calK_{1b} \cap \calK_r|}{2} \geq 0,
\end{align*}
where in step (a), we recalled that \Cref{fact:classification}(a,b) guarantees a cycle $C_\kappa$ for each $\kappa \in (\calK_0 \cup \calK_{1a} \cup \calK_{1b})\cap \calK_r,$ which passes through the root $r$ and contributes 2 $\star$-edges to $\deg{H}{r}$ if $\kappa \in \calK_0$, at least $1$ $\star$-edge if $\kappa \in \calK_{1a},$ and $2$ $\star$-edges if $\kappa \in \calK_{1b}$. Hence, we have shown that $T_2(r) \geq 0$. We will also find it helpful to analyze the case where $T_2(r) = 0$, where all  inequalities in the above display are tight. In particular, we record that:
\begin{align} \label{eq:T2-tightcase}
    T_2(r) = 0 \implies \calK_{1b} \cap \calK_r = \emptyset, \; |\partial_{H}(r) \cap E^\star(H_\kappa)| = \begin{cases} 1 & \text{ if } \kappa \in \calK_{1a} \\ 0 & \text{ if } \kappa \in \calK_2\end{cases},
\end{align}
which we will use a bit later in the proof. 
\paragraph{Step 5: Analysis of $T_3$.}  We can decompose $T_3$ into contributions coming from each edge as follows:
\begin{align*}
    T_3 & \bydef \frac{\|\delta\| - |E(H_0)|}{2} = \frac{1}{2} \sum_{e \in E(H)} (\delta(e) - \ind_{e \in E(H_0)}).
\end{align*}
We argue that each term $\delta(e) - \ind_{e\in E(H_0)}$ in the sum above is non-negative by considering two cases.
\begin{itemize}
    \item \emph{Case 1: $e \in E(H_0)$.}  Recall from the definition of $H_0$ and $\delta$ in \eqref{eq:H_0-def} and \eqref{eq:delta-def-2} that if $e \in E(H_0)$, then $\delta(e) = \omega(e) - \sum_{\kappa \in \calK} \kappa(e) = \omega(e)\geq 1$, so $\delta(e) - \ind_{e \in E(H_0)} = \omega(e) -1 \geq 0$ in this case.
    \item \emph{Case 2: $e \notin E(H_0)$.} In this case $\delta(e) - \ind_{e\in E(H_0)} = \delta(e) \bydef \omega(e) - \sum_{\kappa \in \calK} \kappa(e) \geq 0$. 
\end{itemize}
Hence $(T_3)  \geq 0$. We will also find it helpful to record the conditions under which $T_3 = 0$. Inspecting the tightness conditions in the above two cases, we find that:
\begin{align} \label{eq:T3-tightcase}
    T_3 = 0 \implies \omega(e) = \sum_{\kappa \in \calK} \kappa(e) \quad \forall \; e \; \in \; \bigcup_{\kappa \in \calK} E(H_\kappa).
\end{align}
\paragraph{Step 6: Analysis of the tight case.} From \eqref{eq:diamond-final-formulation} and our analysis of the terms $T_1(r), T_2(r), T_3$ above, we conclude that for any choice of $r \in \{\grt_1(M_\pi), \grt_2(M_\pi)\},$
\begin{align}
     (\diamond) &\bydef  \frac{\|\omega\| - |E(H)|}{2} - |\calK|  + \mathrm{dim}(\csp(M_{\pi,s}^{-r})) + \frac{\deg{H}{r}}{2}  \geq T_1(r) + T_2(r) + T_3  + \frac{|\calK_3|}{2} \geq 0 \nonumber \\
     & \implies |\calK| \leq \frac{\|\omega\| - |E(H)|}{2}  + \mathrm{dim}(\csp(M_{\pi,s}^{-r})) + \frac{\deg{H}{r}}{2}, \label{eq:proved-bound-claim}
\end{align}
which proves the bound on $|\calK|$ claimed in \Cref{claim:cyclomatic-melon}. Next, we analyze the case where this bound is saturated. In this case, the above display implies:
\begin{align} \label{eq:K3-tightness}
    \calK_3 = \emptyset, \quad T_1(r) = T_2(r) = T_3=0 \quad \forall \; r \; \in\; \{\grt_1(G), \grt_2(G)\}.
\end{align}
From this, we can infer the claimed structural properties of $(H,\omega, \calK)$. First, let us analyze the structure of the Euler decomposition $\calK$. By \Cref{fact:classification}, we know that $\calK$ can be partitioned as $\calK = \calK_0 \sqcup \calK_1 \sqcup \calK_2 \sqcup \calK_3,$ where the sets $\calK_0,\calK_1,\calK_2,\calK_3$ satisfy the following.
\begin{subequations} \label{eq:walk-classification-tightcase}
\begin{itemize}
    \item From \Cref{fact:classification}(a), we know that any walk $\kappa \in \calK_0$ satisfies:
    \begin{align}
    \kappa = \ind_{E^\star(H_\kappa)}\quad \text{where }  E^\star(H_\kappa) \in \cyc(H) \; \forall \; \kappa \; \in \; \calK_0.
    \end{align}
    \item The walks in $\calK_1$ can be further partitioned into $\calK_{1a} ,\calK_{1b}$ (\Cref{fact:classification}(b)), which we analyze below:
    \begin{enumerate}[(a)]
        \item Recall from \Cref{fact:classification} that any walk $\kappa \in \calK_{1a}$ is of the form $\kappa = \ind_{E(H_\kappa)}$ where the edges $E(H_\kappa)$ form a cycle and $H_\kappa$ has only one non-star edge: $|E(H_\kappa) \cap E^\star(H_\kappa)| = 1$.  Since $T_1(r) = 0$ for any choice of $r \in \{\grt_1(M_\pi), \grt_2(M_\pi)\}$, from \eqref{eq:term-1-tightcase}, we know that $\calK_{1a} \cap \calK_{-r} = \emptyset$ for any  $r \in \{\grt_1(M_\pi), \grt_2(M_\pi)\}$, so the cycle $E(H_\kappa)$ must pass through both of the two roots. At the same time, \eqref{eq:T2-tightcase} implies that this cycle contributes exactly 1 $\star$-edge to the degree of each of the two roots:
        \begin{align*}
            |\partial_{H}(r) \cap E^\star(H_\kappa)| = 1 \quad \forall \; r \; \in \; \{\grt_1(M_\pi), \grt_2(M_\pi)\}.
        \end{align*}
        Note that the cycle has  two edges connected to each root and at most one non-$\star$ edge, which is possible only if the cycle passes through $e_{\bullet}$, the unique edge connecting the two roots in $M_{\pi}$, and $e_{\bullet}$ is the unique non-$\star$ edge in this walk. Hence, any $\kappa \in \calK_{1a}$ is of the form:
        \begin{align}
        \kappa = \ind_{E^\star(H_\kappa) \cup \{e_{\bullet}\}}\quad \text{ where $E^\star(H_\kappa) \cup \{e_{\bullet}\} \in \cyc(H)$ }\quad \forall \; \kappa \; \in \; \calK_{1a}. 
        \end{align}
        \item We have that $\calK_{1b} = \emptyset$ since \eqref{eq:term-1-tightcase} guarantees that $\calK_{1b} \cap \calK_{-r} = \emptyset$, whereas \eqref{eq:T2-tightcase} guarantees that $\calK_{1b} \cap \calK_{r} = \emptyset$ for either choice of $r \in \{\grt_1(M_\pi), \grt_2(M_\pi)\}$.
    \end{enumerate}
    \item The walks in $\calK_{2}$ can be further partitioned into $\calK_{2a},\calK_{2b}$ (\Cref{fact:classification}(c)), which we analyze below. 
    \begin{enumerate}[(a)]
        \item We claim that $\calK_{2a} = \emptyset$. For the sake of contradiction, let us assume that $\calK_{2a}$ is non-empty,4 and let ${\kappa}$ be a walk in $\calK_{2a}$. Then  \Cref{fact:classification}(c) guarantees that $\kappa$ passes through a cycle $C_\kappa \subset E(H_\kappa)$ containing at most 2 non-$\star$ edges ($|C_\kappa \cap E^\star(H_\kappa)^c| \leq 2$) and at least 1 $\star$-edge ($|C_\kappa \cap E^\star(H_\kappa)| \geq 1$). We divide our analysis into two possible cases and arrive at a contradiction in each case. 
        \begin{description}
            \item[Case 1:] The cycle $C_\kappa$ passes through both roots. Since $H$ is simple, this cycle has at least 3 edges connected to at least one root. At most 2 of these edges can be non-$\star$ edges, so at least one must be a $\star$-edge connected to a root, contradicting \eqref{eq:T2-tightcase}, which requires this walk to satisfy:
        \begin{align*}
            \partial_{H}(r) \cap E^\star(H_\kappa) = 0 \quad \forall \; r \; \in \; \{\grt_1(M_\pi), \grt_2(M_\pi)\}.
        \end{align*} 
         \item[Case 2:] The cycle $C_\kappa$ passes through only one of the two roots.  Let $r \in \{\grt_1(M_\pi), \grt_2(M_\pi)\}$ be the root vertex which is not incident to any of the edges in the cycle $C_\kappa$. Hence, $C_\kappa$ is a cycle in $M_{\pi,s}^{-r}$, the restriction of $M_{\pi,s}$ (simplification of $M_{\pi}$) formed by deleting all edges attached to $r$. Moreover, $C_\kappa$ contains at least one $\star$-edge ($|C_\kappa \cap E^\star(H_\kappa)| \geq 1$). But this contradicts \eqref{eq:term-1-tightcase}, which identifies all cycles of $M_{\pi,s}^{-r}$ as:
         \begin{align*}
              \cyc(M_{\pi,s}^{-r}) = \{E^\star(H_{\kappa^\prime}): \kappa^\prime \in \calK_0 \cap \calK_{-r} \},
         \end{align*}
         and $C_\kappa$ is not included in the above display since $C_\kappa \cap E^\star(H_\kappa) \neq \emptyset$ (recall that the sets of $\star$-edges of different walks in the Euler decomposition are disjoint). 
        \end{description}
        This confirms that $\calK_{2a} = \emptyset$. 
       \item By \Cref{fact:classification}(3(ii)) and \eqref{eq:T2-tightcase}, any walk $\kappa \in \calK_{2b}$ takes the form:
       \begin{align}
           \kappa =  2 \ind_{E^\star(H_\kappa)} \text{ where } e_{\bullet} \notin E^\star(H_\kappa) \text{ and $E^\star(H_\kappa)$ is a path of length $2$.}
       \end{align}
    \end{enumerate}
    \item $\calK_3 =  \emptyset$ by \eqref{eq:K3-tightness}.
\end{itemize}
Summarizing our analysis above, we conclude the following.
\begin{enumerate}
    \item The walks in the Euler decomposition can be partitioned as $\calK = \calK_{\mathrm{cycle}} \sqcup \calK_{\mathrm{path}}$, where $\calK_{\mathrm{cycle}} = \calK_0 \sqcup \calK_{1a}$ and $\calK_{\mathrm{path}} = \calK_{2b}$ so that:
    \begin{enumerate}
        \item For each walk $\kappa \in \calK_{\mathrm{cycle}}$, $\kappa = \ind_{S_\kappa}$ for some cycle $S_\kappa  \in \cyc(H)$, where $S_\kappa \bydef E^\star(H_\kappa)$ if $\kappa \in \calK_0$ and $S_\kappa \bydef E^\star(H_\kappa) \cup \{e_{\bullet}\}$ if $\kappa \in \calK_{1a}$.  
        \item For each walk $\kappa \in \calK_{\mathrm{path}}$, $\kappa = 2 \cdot \ind_{S_\kappa}$ where $S_\kappa \bydef E^\star(H_\kappa)  \subset E(H) \backslash \{e_{\bullet}\}$  is a path of length-$2$.  
    \end{enumerate}
    This proves the assertion made in \Cref{claim:cyclomatic-melon}(a). 
    \item The edge sets $\{S_\kappa \backslash \{e_{\bullet}\}: \kappa \in \calK_{\mathrm{cycle}}\} \cup \{S_\kappa : \kappa \in \calK_{\mathrm{path}}\}$ are indeed disjoint since $\{E^\star(H_\kappa): \kappa \in \calK\}$ are disjoint, which proves the assertion made in \Cref{claim:cyclomatic-melon}(b). 
    \item For any $\kappa\in\calK$ and any edge $e \in S_\kappa \backslash \{e_{\bullet}\},$ \eqref{eq:T3-tightcase} guarantees that $\omega(e) = \sum_{\kappa^\prime \in \calK} \kappa^\prime(e)$. However, since the different walks can only overlap on the edge $e_\bullet$ and $e \neq e_\bullet$, only one walk, namely $\kappa$, has a non-zero contribution in this sum, and so $\omega(e) = \kappa(e)$, as claimed in \Cref{claim:cyclomatic-melon}(c). 
\end{enumerate}
\end{subequations}
This concludes the proof of \Cref{claim:cyclomatic-melon}. 
\end{proof}

\subsubsection{Proof of \Cref{lem:disj-cycles}}
\paragraph{Setup.} We now prove \Cref{lem:disj-cycles}. Recall that we are given: \begin{itemize}
    \item A collection of bi-rooted path graphs $P_1, P_2, \dotsc, P_{m+1},$ where the  first $m$ paths $P_1, P_2, \dotsc, P_{m}$ have length $\geq 2,$ and $P_{m+1}$ is a path of length $1$ with a single edge $e_{\bullet}$ connecting the two roots. 
    \item A disassortative partition $\pi \in \calP_\times(P_1, \dotsc, P_{m+1}).$
    \item A simple graph $H$ which satisfies $M_{\pi,1} \subset H \subset M_{\pi,s}$. Here,  $M_{\pi}$  is  $\pi$-quotient graph obtained by merging the vertices of $M \bydef P_1 \cup P_2 \cup \dotsb P_{m+1}$ according to the disassortative partition $\pi$ and $M_{\pi, 1}, M_{\pi,s}$ denote the multiplicity-$1$ restriction and simplification of  $M_{\pi}$, respectively (see \Cref{def:simplification}).  
    \item An indexing function $\omega:E(H) \to \N$.
    \item An optimal Euler decomposition $\calK$ of $(H,\omega)$ that saturates the bound of \Cref{lem:melon-estimate}:
    \begin{align*}
        |\calK| & =   \frac{|E(M_\pi)| + \|\omega\|}{2} - |V(H)| - \frac{m+1}{2} + 2.
    \end{align*}
\end{itemize}
\Cref{lem:melon-estimate} guarantees that in this setting, we have:
\begin{enumerate}
    \item The multiplicity of any edge $e \in M_\pi$ is either $1$ or $2,$ and $H = M_{\pi,1}$. 
    \item The Euler decomposition $\calK$ can be partitioned as $\calK_{\mathrm{cycle}} \sqcup \calK_{\mathrm{path}},$ where $\calK_{\mathrm{cycle}},\calK_{\mathrm{path}}$ satisfy:
    \begin{enumerate}[(a)]
        \item For any walk $\kappa \in \calK_{\mathrm{cycle}}$, $\kappa = \ind_{S_\kappa}$ for some cycle $S_{\kappa} \in \cyc(H)$. 
        \item For any walk $\kappa \in \calK_{\mathrm{path}}$, $\kappa = 2\ind_{S_\kappa}$ for some path $S_{\kappa} \subset E(H) \backslash \{e_{\bullet}\}$ of length $2$.
    \end{enumerate}
    Moreover, the edge sets in $\{S_{\kappa}\backslash \{e_{\bullet}\}: \kappa \in  \calK_{\mathrm{cycle}}\} \cup \{S_{\kappa}: \kappa \in  \calK_{\mathrm{path}}\}$ are disjoint, so the edges of $H = M_{\pi,1}$ can be partitioned as:
    \begin{align*}
        E(H) = \left( \bigsqcup_{\kappa \in \calK_{\mathrm{cycle}}} S_{\kappa} \backslash \{e_{\bullet}\} \right) \sqcup \left( \bigsqcup_{\kappa \in \calK_{\mathrm{path}}} S_{\kappa}\right) \sqcup E_0(H) \sqcup \{e_{\bullet}\},
    \end{align*}
    where $E_0(H) \bydef \{e \in E(H): e \neq e_{\bullet}, \kappa(e) = 0 \; \forall \; \kappa \in \calK\}$  denotes the set of edges of $H$ that are not visited by any walk in the Euler decomposition. 
\end{enumerate}
Combining items (1-2) above, we can partition the edges of $M_{\pi}$ into multiplicity-1 edges (which are exactly the edges of $H$) and pairs of double edges (cycles of length $2$):
\begin{align} \label{eq:M-pi-edgepartition}
    E(M_\pi) & = \cyc_2(M_{\pi}) \sqcup \left( \bigsqcup_{\kappa \in \calK_{\mathrm{cycle}}} S_{\kappa} \backslash \{e_{\bullet}\} \right) \sqcup \left( \bigsqcup_{\kappa \in \calK_{\mathrm{path}}} S_{\kappa}\right) \sqcup E_0(H) \sqcup \{e_{\bullet}\}.
\end{align}
Our goal is to show that:
\begin{align*}
    |\calK_{\mathrm{Cycle}}| + |\cyc_2(M_\pi)| & \leq \frac{m+\omega(e_{\bullet})}{2} + |V(M)|  - |\pi|,
\end{align*}
and to characterize the structure of $(\pi, H, \omega, \calK)$ when this bound is saturated. We begin by noticing that \eqref{eq:M-pi-edgepartition} guarantees that: 
\begin{align} \label{eq:calC}
    \calC \bydef \{S_{\kappa}: \kappa \in \calK_{\mathrm{cycle}} \}\cup \cyc_2(M_{\pi})
\end{align}
is a collection of nearly edge-disjoint cycles of $M_{\pi}$ in the sense that the cycles can only overlap at a single edge, namely $e_{\bullet}.$
\paragraph{Eliminating Overlap Between Cycles.} Since any Euler decomposition satisfies $\sum_{\kappa \in \calK} \kappa(e_\bullet) \leq \omega(e_{\bullet})$, at most $\omega(e_\bullet)$ walks in $\calK_{\mathrm{cycle}}$ pass through $e_{\bullet}$. To eliminate the overlap between the cycles in $\calC$, we define two new graphs:
\begin{subequations} \label{eq:tilde-graphs}
\begin{align} 
    \tilde{M} &\bydef \text{ graph formed by adding $\omega(e_{\bullet})-1$ additional copies of $e_{\bullet}$ between the two roots} \\
    & = P_1 \cup P_2 \cup \dotsb \cup P_{m} \cup P_{m+1}^{(1)} \cup \dotsb \cup P_{m+1}^{(\omega(e_\bullet))},\\
    \tilde{M}_\pi &\bydef \text{ $\pi$-quotient of $\tilde{M}$},
\end{align}
\end{subequations}
where $ P_{m+1}^{(1:\omega(e_\bullet))}$ are $\omega(e_\bullet)$ copies of the path $e_\bullet$ of length $1$. Then, the ``nearly'' edge-disjoint cycles in $\calC$ can be naturally transformed into a collection of edge-disjoint cycles in $\tilde{M}_\pi$ obtained by ensuring that each walk $\kappa \in \calK_{\mathrm{cycle}}$ passing through $e_{\bullet}$ uses a distinct copy of $e_{\bullet}$ in $\tilde{M}_\pi$:
\begin{align} \label{eq:tilde-C}
    \tilde{\cal{C}} \bydef \cyc_2(M_\pi) \cup \{S_\kappa: \kappa \in \calK_{\mathrm{cycle}}, e_{\bullet} \notin S_\kappa\} \cup \{(S_{\kappa_1} \backslash \{e_{\bullet}\}) \cup E(P_{m+1}^{(1)}), (S_{\kappa_2} \backslash \{e_{\bullet}\}) \cup E(P_{m+1}^{(2)}),  \dotsc \},
\end{align}
where $\{\kappa_1, \kappa_2, \dotsc \}$ is any enumeration of walks $\kappa \in \calK_{\mathrm{cycle}}$ that pass through $e_{\bullet}$. Combining this construction with \eqref{eq:M-pi-edgepartition}, we have identified the following collection of disjoint subsets of $E(\tilde{M}_\pi)$:
\begin{align} \label{eq:tilde-M-pi-disjoint}
     \left( \bigsqcup_{C \in \tilde{\calC}} C \right) \sqcup \left( \bigsqcup_{\kappa \in \calK_{\mathrm{path}}} S_{\kappa}\right) \sqcup E_0(H) \subset E(\tilde{M}_\pi).
\end{align}

\paragraph{An Iterative Construction of $\tilde{M}_\pi$.} Since the two root vertices lie on all paths $P_{1}, \dotsc, P_{m+1}$,  a disassortative partition $\pi \in \calP_{\times}(P_{1}, \dotsc, P_{m+1})$ cannot merge the two roots (the only two vertices of $\tilde{M}$ whose degree may not be $2$) with any other vertex. In other words, $\pi$ only merges degree-$2$ vertices with other degree-$2$ vertices. Hence, we can obtain $\tilde{M}_\pi$ from $\tilde{M}$ using the following iterative procedure, which constructs $\tilde{M}_\pi$ from $\tilde{M}$ in a series of steps, where each step merges a degree-$2$ vertex in the current graph with another vertex in the graph.  \\

\noindent
\fbox{%
\begin{minipage}{0.985\linewidth}
\captionof{algorithm}{Forward Pass}
\label{alg:algo-merge}\vspace{-3mm}
\begin{enumerate}
    \item Set $G_0 \bydef \tilde{M}$.
    \item For $t = 1, 2, \dotsc, T$ with $T \bydef |V(M)| - |\pi|$:
    \begin{enumerate}
        \item Pick a degree-$2$ vertex $u_t \in V(G_{t-1})$ and another vertex $v_t \in V(G_{t-1})$  with $v_t \neq u_t$. 
        \item Construct graph $G_t$ by merging $u_t, v_t$ into a single vertex.
    \end{enumerate}
    \item Return $G_T$
\end{enumerate}
\end{minipage}%
}
\\$\text{ }$ \\
Since each step of \Cref{alg:algo-merge} reduces the number of vertices by $1$, it is possible to choose the vertices $\{(u_t,v_t): t \in [T]\}$ (the exact details of the choice will not be important) so that \Cref{alg:algo-merge} returns $G_T = \tilde{M}_\pi$ as its output after $T = |V(\tilde{M})| - |V(\tilde{M}_\pi)| = |V(M)| - |\pi|$ steps. In fact, to prove \Cref{lem:disj-cycles}, we will find it helpful to run \Cref{alg:algo-merge} in reverse and track how the number of disjoint cycles in the graph changes across the steps of the algorithm. The reversed algorithm is given below. \\

\begin{figure}[H]
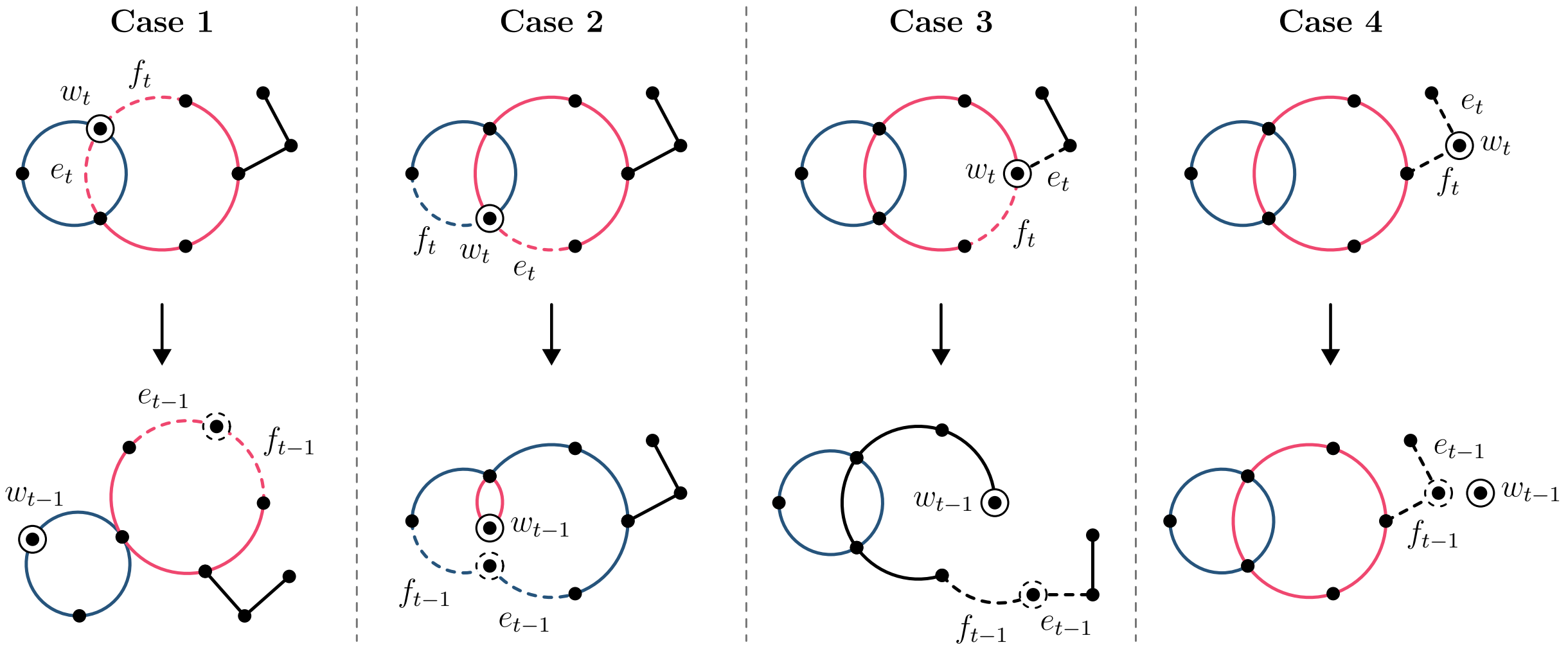

\centering
\resizebox{0.98\linewidth}{!}{%
\begin{notegraphs}
\begin{scope}[scale={1/\ngScale}]

  \def\dx{5.10}
  \def\dy{4.55}

  \tikzset{
    lab/.style={
      font=\large,
      inner sep=1pt,
      text=black
    }
  }

  \foreach \i in {1,2,3,4}{

    \begin{scope}[shift={({(\i-1)*\dx},0)}]

      \node[font=\large\bfseries]
        at (0,2.00) {Case~\i};

      \draw[
        black,
        line width=1.1pt,
        -{Triangle[
          angle=60:2.5mm,
          fill=black,
          line width=0pt
        ]}
      ]
        (0,{-.5*\dy+.56}) -- ++(0,-.80);

    \end{scope}

  }

  \foreach \i in {1,2,3}{

    \draw[
      black!55,
      line width=.70pt,
      dash pattern=on 3pt off 3pt
    ]
      ({(\i-.5)*\dx},2.18)
      -- ++(0,{-\dy-3.75});

  }

  \begin{scope}[
    rTop/.style={dash edge},
    rLeft/.style={dash edge}
  ]

    \ngPair
    \ngArm{A}
    \ngRoot{C}

    \node[lab] at (-.29,1.30) {$f_t$};
    \node[lab] at (-1.31,0) {$e_t$};
    \node[lab] at (-1.13,1.02) {$w_t$};

    \begin{scope}[
      shift={(-1.1,{-\dy-.563})},
      rotate=91.5
    ]

      \ngBlue
      \ngRoot{U}

      \node[lab,above=10pt,xshift=1pt]
        at (U) {$w_{t-1}$};

      \begin{scope}[
        shift={(300:1.67872)},
        rotate=192
      ]

        \ngRed
        \ngArm{A}
        \ngRoot[ghost]{C}

        \node[lab] at (105:1.52) {$f_{t-1}$};
        \node[lab] at (180:1.31) {$e_{t-1}$};

      \end{scope}

    \end{scope}

  \end{scope}

  \begin{scope}[
    shift={(\dx,0)},
    bLow/.style={dash edge},
    rLow/.style={dash edge}
  ]

    \ngPair
    \ngArm{A}

    \node[lab] at (-1.66,-.88) {$f_t$};
    \node[lab] at (-.35,-1.27) {$e_t$};

    \ngRoot{D}

    \node[lab] at (-1,-1.05) {$w_t$};

    \begin{scope}[
      shift={(0,-\dy)},
      bInner/.style={draw=none},
      rLeft/.style={draw=none}
    ]

      \colorlet{innerCycle}{gRed}
      \colorlet{gRed}{gBlue}

      \ngPair
      \ngArm{A}

      \node[lab] at (-1.66,-.95) {$f_{t-1}$};
      \node[lab] at (-.35,-1.34) {$e_{t-1}$};

      \path (C) ++(0,-.68) coordinate (J);

      \draw[innerCycle]
        (C) to[bend left=57] (J)
            to[bend left=57] (C);

      \ngDots{C}
      \ngRoot{J}
      \ngRoot[ghost]{D}

      \node[lab,right=6pt] at (J) {$w_{t-1}$};

    \end{scope}

  \end{scope}

  \begin{scope}[
    shift={({2*\dx},0)},
    rEnd/.style={dash edge},
    armA/.style={dash edge}
  ]

    \ngPair
    \ngArm{A}
    \ngRoot{A}

    \node[lab] at (1.09,-.79) {$f_t$};
    \node[lab] at (1.54,-.105) {$e_t$};
    \node[lab,left=6pt] at (A) {$w_t$};

    \begin{scope}[
      shift={(-.296,{-\dy+.24})},
      rEnd/.style={draw=none}
    ]

      \colorlet{gRed}{black}

      \ngPair

      \draw[black,dash edge]
        (E) to[bend right=38]
        ++(-12:1.22) coordinate (F);

      \draw[black,dash edge]
        (F) -- ++(0:.78) coordinate (M);

      \draw[black]
        (M) -- ++(90:.78) coordinate (N);

      \ngDots{E,F,M,N}
      \ngRoot{A}
      \ngRoot[ghost]{F}

      \node[lab] at (.83,-1.66) {$f_{t-1}$};
      \node[lab] at (1.94,-1.62) {$e_{t-1}$};
      \node[lab,left=6pt] at (A) {$w_{t-1}$};

    \end{scope}

  \end{scope}

  \begin{scope}[
    shift={({3*\dx},0)},
    armA/.style={dash edge},
    armB/.style={dash edge}
  ]

    \ngPair
    \ngArm{A}

    \node[lab] at (1.54,-.105) {$f_t$};
    \node[lab] at (1.86,.91) {$e_t$};

    \ngRoot{M}

    \node[lab,right=6pt] at (M) {$w_t$};

    \begin{scope}[shift={(-.275,-\dy)}]

      \ngPair
      \ngArm{A}

      \node[lab] at (1.62,-.18) {$f_{t-1}$};
      \node[lab] at (1.97,.93) {$e_{t-1}$};

      \ngRoot[ghost]{M}

      \path (M) ++(.55,0) coordinate (S);

      \ngRoot{S}

      \node[lab,right=6pt] at (S) {$w_{t-1}$};

    \end{scope}

  \end{scope}

\end{scope}
\end{notegraphs}%
}
\caption{Illustrations of the above four cases. The vertex $w_t$ at which the two edges $e_t,f_t$ are detached is marked by an additional circle.}\label{fig:four-cases}
\end{figure}

\noindent
\fbox{%
\begin{minipage}{0.985\linewidth}
\captionof{algorithm}{Backward Pass}
\label{alg:algo-split}\vspace{-3mm}
\begin{enumerate}
    \item Set $T = |V(M)| - |\pi|$ and $G_T \bydef \tilde{M}_\pi$.
    \item For $t = T, T-1,\dotsc, 2,1$:
    \begin{enumerate}
        \item Pick a vertex $w_t \in V(G_{t})$ of degree $\geq 4$ and two edges $e_t, f_t \in \partial_{G_t}(w_t)$ attached to it. 
        \item Construct the graph $G_{t-1}$ by detaching the edges $e_t, f_t$ from $w_t$, and re-attaching them to a newly created vertex. 
    \end{enumerate}
    \item Return $G_0.$
\end{enumerate}
\end{minipage}%
}
\\$\text{ }$ \\
We can choose the vertices $\{w_t: t \in [T]\}$ and edges $\{(e_t,f_t): t\in [T]\}$ selected in \Cref{alg:algo-split} (the exact details of the choice will not be important), so that \Cref{alg:algo-split} returns $G_0 = \tilde{M}$ as its output after $T = |V(\tilde{M})| - |V(\tilde{M}_\pi)| = |V(M)| - |\pi|$ steps. We augment \Cref{alg:algo-split} so that in each step $t \in [T] \cup \{0\},$ we keep track of the following:
\begin{align*}
    \tilde{\calC}_t&: \text{ a collection of edge-disjoint cycles in $G_t$}. \\
    \tilde{R}_t &\bydef \{e \in E(G_t): e \notin C \; \forall \; C \; \in \; \tilde{\calC}_t\}: \text{ the set of the ``remaining edges'' not covered by the cycles in $\tilde{\calC}_t$.}
\end{align*}
At $t = T$, we initialize by setting $\tilde{\calC}_T = \tilde{\calC}$, the collection of disjoint cycles in $G_T = \tilde{M}_\pi$ identified in \eqref{eq:tilde-C} and  setting $\tilde{R}_T$ as the edges of $\tilde{M}_\pi$ not covered by these disjoint cycles. In particular, \eqref{eq:tilde-M-pi-disjoint} guarantees that:
\begin{align} \label{eq:residual}
    \left(\bigsqcup_{\kappa \in \calK_{\mathrm{path}}} S_{\kappa} \right) \sqcup E_0(H) \subset \tilde{R}_T.
\end{align}
At each step $t \leq T$, we can update $(\tilde{C}_t, \tilde{R}_t)$ according to which of the following cases applies to the edge pair $(e_t, f_t)$ selected by \Cref{alg:algo-split}.
\begin{subequations} \label{eq:cycle-update-rules}
\begin{description}
    \item[Case 1: $e_t, f_t$ are part of the same cycle in $\tilde{\calC}_t$.] If $e_t, f_t \in C$ for some cycle $C \in \tilde{\calC}_{t}$, then detaching $e_t, f_t$ from $w_t$ and re-attaching it to a newly created vertex does not ``break'' the cycle $C$, or any other cycle in $\tilde{\calC}_t.$ That is, $\tilde{\calC}_t$ continues to be a collection of edge-disjoint cycles in $G_{t-1}$, so we can simply set:
    \begin{align}
        \tilde{\calC}_{t-1} & = \tilde{\calC}_t, \quad \tilde{R}_{t-1} = \tilde{R}_t.
    \end{align}
    This is illustrated in \Cref{fig:four-cases}, where the cycles are distinguished by (non-black) colors, and the remaining edges are in black. Note that detaching $e_t,f_t$ from $w_t$ does not break the red cycle, and both the blue and red cycles remain in $G_{t-1}.$
    \item[Case 2: $e_t, f_t$ are part of two different cycles in $\tilde{\calC}_t$.] If $e_t \in C_1$ and $f_t \in C_2$ for two different cycles $C_1, C_2 \in \tilde{\calC}_t$, then detaching these edges from $w_t$ and re-attaching them to a newly created vertex ``breaks'' these cycles in the sense that the edge sets $C_1, C_2$ no longer form cycles in $G_{t-1}$. For example, the two cycles in $G_t$ in the second panel of \Cref{fig:four-cases} are no longer cycles in $G_{t-1}.$ However, note that the restriction of $G_{t-1}$ formed by keeping only the edges in $C_1 \cup C_2$ is an even graph (all vertices have even degrees) and so, by Veblen's theorem (see \Cref{fact:veblen}), we can write $C_1 \cup C_2$ as a union of edge-disjoint cycles $A_1, A_2, \dotsc, A_k \in \cyc(G_{t-1})$ for some $k \in \N$. We can now update $\tilde{\calC}_{t-1}, \tilde{R}_{t-1}$ as:
    \begin{align}
        \tilde{\calC}_{t-1} = ( \tilde{\calC}_{t} \backslash \{C_1, C_2\} ) \cup \{A_1, \dotsc, A_k\}, \quad \tilde{R}_{t-1} = \tilde{R}_{t}.
    \end{align}
    \item[Case 3: $e_t$ is a part of a cycle in $\tilde{\calC}_t$ and $f_t \in \tilde{R}_t$ (or vice-versa).] As shown in \Cref{fig:four-cases}, if $e_t \in C$ for some cycle $C \in \tilde{\calC}_t$ and $f_t \in \tilde{R}_t$, then detaching $e_t, f_t$ from $w_t$ and re-attaching them to a newly created vertex breaks the cycle $C$ in the sense that the edge set $C$ no longer forms a cycle in the updated graph $G_{t-1}.$ The other cycles in $\tilde{\cal{C}}_t$ are not affected. Hence, we update $\tilde{C}_{t-1},\tilde{R}_{t-1}$ as:
    \begin{align}
        \tilde{\calC}_{t-1} & = \tilde{\calC}_{t} \backslash \{C\}, \quad \tilde{R}_{t-1} = \tilde{R}_t \cup C.
    \end{align}
    \item[Case 4: Both $e_t, f_t \in \tilde{R}_t$.]  If $e_t, f_t \in \tilde{R}_t$, then detaching $e_t, f_t$ from $w_t$ and re-attaching them to a newly created vertex does not affect any cycle in $\tilde{\calC}_t$. That is, $\tilde{\calC}_t$ continues to be a collection of edge-disjoint cycles in $G_{t-1}$, so we can simply set:
    \begin{align}
        \tilde{\calC}_{t-1} & = \tilde{\calC}_t, \quad \tilde{R}_{t-1} = \tilde{R}_t,
    \end{align}
    as shown in the rightmost panel of \Cref{fig:four-cases}.
\end{description}
\end{subequations}

\begin{figure}[htbp]
\centering
\selectcolormodel{rgb}

\definecolor{gBlue}{rgb}{0.1490,0.3294,0.4863}
\definecolor{gRed}{rgb}{0.9373,0.2784,0.4353}

\resizebox{.70\linewidth}{!}{%

\begin{tikzpicture}[
  scale=1.30,
  black,
  line width=1.2pt,
  line cap=round,
  line join=round,
  marked/.style={
    dash pattern=on 2.8pt off 3.2pt
  },
  dot/.style={
    circle,
    fill=black,
    inner sep=0pt,
    minimum size=5pt
  },
  ring/.style={
    circle,
    draw=black,
    fill=white,
    line width=.75pt,
    inner sep=0pt,
    minimum size=10pt
  },
  edge label/.style={
    anchor=base,
    inner sep=0pt,
    font=\normalsize
  }
]

\foreach \x/\gap/\col/\idx in {
  0/0/gRed/t,
  5.65/.39/gBlue/{t-1}
}{

  \begin{scope}[shift={(\x,0)}]

    \pgfmathsetmacro{\aSmall}{asin(\gap/.68)}
    \pgfmathsetmacro{\aLarge}{asin(\gap)}

    \coordinate (P) at (0,\gap);
    \coordinate (Q) at (0,-\gap);


    \draw[gBlue,marked]
      (P) arc (\aSmall:120:.68)
      coordinate (U);

    \draw[gBlue]
      (U) arc (120:240:.68)
      coordinate (V)
      arc (240:{360-\aSmall}:.68);


    \draw[\col,marked]
      (P) arc ({180-\aLarge}:108:1)
      coordinate (B);

    \draw[\col]
      (B) arc (108:36:1)
      coordinate (A)
      arc (36:-36:1)
      coordinate (E)
      arc (-36:-108:1)
      coordinate (D)
      arc (-108:{-180+\aLarge}:1);

    \draw[black]
      (E) -- ++(10:.78) coordinate (M)
          -- ++(100:.78) coordinate (N);

    \foreach \v in {U,V,B,A,E,D,M,N}{
      \node[dot] at (\v) {};
    }


    \ifdim\gap pt>0pt

      \node[
        ring,
        dash pattern=on 2pt off 2.9pt
      ] at (P) {};

      \node[dot] at (P) {};

    \fi

    \node[ring] at (Q) {};
    \node[dot] at (Q) {};

    \node[edge label]
      at (-.51,.83) {$e_t$};

    \node[edge label]
      at ({.16-.21*\gap},.83) {$f_t$};

    \node[
      font=\large,
      anchor=base
    ] at (.62,-1.49) {$G_{\idx}$};

  \end{scope}

}

\draw[
  black,
  line width=1.1pt,
  -{Triangle[
    angle=60:2.5mm,
    fill=black,
    line width=0pt
  ]}
]
  (3.00,0) -- (3.99,0);

\end{tikzpicture}%
}
\caption{Illustration of ``fusing" between two cycles.}\label{fig:merge-optimal}
\end{figure}
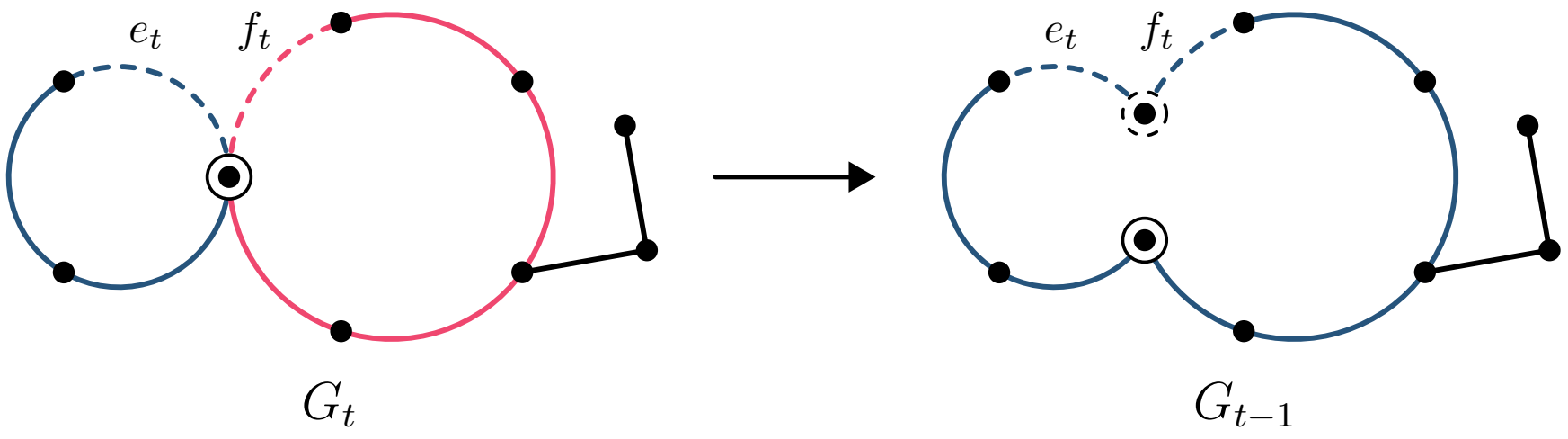

Inspecting the update rules for $\tilde{C}_t, \tilde{R}_t$ in \eqref{eq:cycle-update-rules}, we can deduce that in all of the four cases above, we have:
\begin{align} \label{eq:disj-cycles-inductive-bound}
    |\tilde{\calC}_t| \leq |\tilde{\calC}_{t-1}| + 1, \quad \tilde{R}_t \subset \tilde{R}_{t-1} \quad \forall \; t \; \in \; [T].
\end{align}
Unrolling this inductive bound on $\tilde{\calC}_{t}$, we conclude that $|\tilde{\calC}_T| \leq |\tilde{\calC}_0| + T$. Recall that $T = |V(M)| - |\pi|$ and that we initialized $\tilde{\calC}_T$ by setting it to be the set of disjoint cycles $\tilde{\calC}$ identified in \eqref{eq:tilde-M-pi-disjoint}. Hence,
\begin{align*}
    |\tilde{\calC}| \explain{\eqref{eq:tilde-M-pi-disjoint}}{=} |\calK_{\mathrm{cycle}}| + \cyc_2(M_\pi)  \leq |\tilde{\calC}_0| + |V(M)| - |\pi|.
\end{align*}
To bound $|\tilde{\calC}_0|$, we recall that $\tilde{\calC}_0$ is a collection of edge-disjoint cycles in $\tilde{M}$, the graph formed by $m + \omega(e_\bullet)$ parallel paths between two roots. The maximum number of edge-disjoint cycles in $\tilde{M}$ is upper-bounded by $\tfrac{m + \omega(e_\bullet)}{2},$  obtained by pairing the parallel paths. Hence, 
\begin{align*}
    |\calK_{\mathrm{cycle}}| + \cyc_2(M_\pi)  \leq \frac{m + \omega(e_\bullet)}{2} +  |V(M)| - |\pi|.
\end{align*}
This is exactly the bound claimed in \Cref{lem:disj-cycles}. 
\paragraph{Analysis of the Tight Case.} Next, we analyze the tight case where the above bound is saturated. This happens when the inductive bound in \eqref{eq:disj-cycles-inductive-bound} is tight for each $t\in[T],$ and $\tilde{C}_0 = \tilde{\calC}$ is a maximal collection of edge disjoint cycles in $\tilde{M}$ with cardinality $\tfrac{m + \omega(e_{\bullet})}{2}$, which also requires $m + \omega(e_{\bullet})$ to be even:
\begin{align*}
    |\tilde{\calC}_t| = |\tilde{\calC}_{t-1}| + 1, \quad |\tilde{\calC}| = |\tilde{\calC}_0| = \frac{m + \omega(e_{\bullet})}{2}.
\end{align*}
When $m + \omega(e_{\bullet})$ is even,  the maximal collection of edge-disjoint cycles in $\tilde{M}$ (formed by dividing the $m + \omega(e_{\bullet})$ paths into pairs) covers all edges of $\tilde{M}$. So the set of remaining edges is empty: $\tilde{R}_0 = \emptyset$. Combining this analysis with \eqref{eq:disj-cycles-inductive-bound}, we deduce that:
\begin{align} \label{eq:residual-empty}
    \tilde{R}_0 = \tilde{R}_1 = \dotsb \tilde{R}_T = \emptyset. 
\end{align}
Revisiting our case analysis of \Cref{alg:algo-split} (backward pass) in \eqref{eq:cycle-update-rules}, the inductive bound is saturated only if at each step $t$, the edge pair $(e_t, f_t)$ picked by \Cref{alg:algo-split} satisfies the requirements of Case 2: namely $e_t \in C_1, f_t \in C_2$ for two different cycles $C_1, C_2 \in \tilde{\calC}_t$. Moreover, detaching $e_t, f_t$ from $w_t$  and re-attaching them to a newly created vertex should ``fuse'' the two cycles into a single cycle $C_1 \cup C_2 \in \cyc(G_{t-1}),$ as shown in \Cref{fig:merge-optimal}, where detaching the edge $e_t$ from the blue cycle and the edge $f_t$ from the red cycle in $G_t$ results in a single red cycle in $G_{t-1}.$

In this case, the forward pass (\Cref{alg:algo-merge}) specializes as follows.   \\

\noindent
\fbox{%
\begin{minipage}{0.985\linewidth}
\captionof{algorithm}{Forward Pass (Specialized to the Tight Case)}
\label{alg:algo-merge-tight}\vspace{-3mm}
\begin{enumerate}
    \item Set $G_0 \bydef \tilde{M},$  and set $\tilde{C}_0$ to be a maximal collection of edge-disjoint cycles in $\tilde{M}$ with $|\tilde{C}_0| = \tfrac{m+\omega(e_{\bullet})}{2}.$ 
    \item For $t = 1, 2, \dotsc, T$ with $T \bydef |V(M)| - |\pi|$:
    \begin{enumerate}
        \item Pick a degree-$2$ vertex $u_t \in V(G_{t-1})$ and another vertex $v_t \in V(G_{t-1})$ such that $u_t,v_t$ lie on some cycle $C_t \in \tilde{\calC}_{t-1}$.
        \item Construct the graph $G_t$ by merging $u_t, v_t$ into a single vertex.
        \item This splits $C_t$ into two edge-disjoint cycles $C_{1}, C_{2} \in \cyc(G_{t})$. So, we  update $\tilde{\calC}_t$ as: $\tilde{\calC}_t = (\tilde{\calC}_{t-1} \backslash \{C_t\})  \cup \{C_1, C_2\}.$
    \end{enumerate}
    \item Return $G_T.$
\end{enumerate}
\end{minipage}%
}
\\$\text{ }$ \\

From this, we can deduce all of the claims made in \Cref{lem:disj-cycles}.
\begin{enumerate}
    \item First, we analyze the structure of the disassortative partition $\pi$. Observe that \Cref{alg:algo-merge-tight} starts with a collection of disjoint cycles and at each step, merges two vertices on the same cycle, splitting it into two smaller cycles. In particular, this means that the cycle collections $\{\tilde{C}_t: t\in [T] \cup \{0\}\}$, viewed as partitions of the edges, are ``nested'' in the sense that $\tilde{C}_t$ is a finer partition than $\tilde{C}_{t-1}$. This implies that all vertex mergings made by $\pi$ occur between vertices which lie on the same cycle of $\tilde{C}_0$ (the initial coarsest partition). We further observe that:
    \begin{itemize}
        \item Since $\tilde{C}_0$ is a maximal collection of edge-disjoint cycles in $M = P_1 \cup \dotsb \cup P_{m} \cup P_{m+1}^{(1)} \cup \dotsb \cup P_{m+1}^{\omega(e_{\bullet})}$, it must be formed by dividing these $m + \omega(e_{\bullet})$ parallel paths into pairs. 
        \item The length-$1$ paths $P_{m+1}^{(1:\omega(e_{\bullet}))}$ cannot be paired with each other. If they were, they would form a $2$-cycle (or a double edge) between the two roots. Since the roots cannot be merged by a disassortative partition, this cycle would survive in the final collection $\tilde{C}_T = \tilde{C}$, where $\tilde{C}$ is the collection of disjoint cycles of $\tilde{M}_\pi$ identified in \eqref{eq:M-pi-edgepartition}. This is not possible since  the construction of $\tilde{C}$ in  \eqref{eq:M-pi-edgepartition} makes it clear that none of the cycles in $\tilde{C}$ is a 2-cycle formed by duplicated copies of $P_{m+1}$. 
        \item Hence, the collection of cycles $\tilde{C_0}$ is obtained by pairing a subset $S \subset [m]$ of paths  among $P_{1:m}$ of size $|S| = m-\omega(e_{\bullet})$  among themselves and then pairing the remaining $\omega(e_{\bullet})$ paths $\{P_{i} : i \in [m] \cap S^c\}$ with the $\omega(e_{\bullet})$ paths of length $1$ (copies of $P_{m+1}$):
        \begin{align} \label{eq:C_0-final}
            \tilde{C}_0 = \{E(P_{i_\ell} \cup P_{m+1}^{(\ell)}): \ell \in [\omega(e_{\bullet})]\} \cup \{E(P_a \cup P_b): a,b \in \tau\},
        \end{align}
        where $(i_1, i_2, \dotsc, i_{\omega(e_{\bullet})})$ is some enumeration of the elements of $[m] \cap S^c$. 
        \item Since $\pi$ can only merge vertices that lie on the same cycle of $\tilde{C}_0$, we can represent $\pi$ by its action on each individual cycle in $\tilde{C}_0$. Due to the disassortativity constraint on $\pi$, it cannot merge any vertices in the cycles  $\{P_{i_\ell} \cup P_{m+1}^{(\ell)}: \ell \in [\omega(e_\bullet)]\}$. On the other hand, for any pair $\{a,b\} \in \tau$, $\pi$ can merge the vertices of the cycle $P_a \cup P_b$, and we can represent these mergings using a partition $\tau_{ab} \in \calP_{\times}(P_a, P_b)$. Hence,
        \begin{align*}
           \pi & = \left( \bigcup_{\{a,b\} \in \tau} \tau_{ab} \right) \cup \bigcup_{a \in S^c} \bigcup_{\substack{v \in V(P_a)}} \{v\},
        \end{align*}
        as claimed in \Cref{lem:disj-cycles}. 
    \end{itemize}
    This proves \Cref{lem:disj-cycles}(a). 
    \item Next, we argue that for each pair $\{a,b\} \in \tau$,  the $\tau_{ab}$ quotient of $P_a \cup P_b$ must be a cactus (see \Cref{def:cactus}). We use the notation $(P_{a} \cup P_{b})_{\tau_{ab}}$ to denote this quotient graph. Observe that $P_a \cup P_b$ is a cycle and does not have any cut edges. Since merging vertices cannot create cut edges, $(P_{a} \cup P_{b})_{\tau_{ab}}$ also does not have any cut edges. Hence, we only need to argue that $(P_{a} \cup P_{b})_{\tau_{ab}}$ is a partial cactus (see \Cref{def:cactus}), which we will show by using the characterization of partial cacti provided in \Cref{lem:partial-cactus-characterization}. We first compute the cycle space dimension for $(P_{a} \cup P_{b})_{\tau_{ab}}$:
    \begin{align*}
        \mathrm{dim}(\csp((P_{a} \cup P_{b})_{\tau_{ab}}))& =  |E((P_{a} \cup P_{b})_{\tau_{ab}})| - |V((P_{a} \cup P_{b})_{\tau_{ab}})| + 1 \\
        & = |E(P_{a} \cup P_{b})| - |\tau_{ab}| + 1 \\
        & = |V(P_{a} \cup P_{b})| - |\tau_{ab}| + 1 & \text{[since $P_a \cup P_b$ is a cycle]}.
    \end{align*}
    Next, we observe that \Cref{alg:algo-merge-tight} obtains $(P_{a} \cup P_{b})_{\tau_{ab}}$ from $P_{a} \cup P_{b}$ by applying $|V(P_a \cup P_b)| - |\tau_{ab}|$ merge steps to $V(P_a \cup P_b)$ (since each merge step decreases the number of vertices by $1$). Moreover, each merge splits an existing cycle into two smaller cycles, increasing the number of disjoint cycles by $1$ in each step. Hence, \Cref{alg:algo-merge-tight} partitions the edges of $(P_{a} \cup P_{b})_{\tau_{ab}}$ into $|V(P_a \cup P_b)| - |\tau_{ab}| + 1 = \mathrm{dim}(\csp((P_{a} \cup P_{b})_{\tau_{ab}}))$ edge-disjoint cycles, which proves that $(P_{a} \cup P_{b})_{\tau_{ab}}$ is a partial cactus by \Cref{lem:partial-cactus-characterization}(a). Lastly, we observe that the final collection of disjoint cycles $\tilde{\calC}_T = \tilde{\calC}$ generated by \Cref{alg:algo-merge-tight} can be obtained by collecting the cycles generated from splitting each cycle $C \in \tilde{\calC}_0$ in the initial collection of cycles  \eqref{eq:C_0-final}, and so:
    \begin{align} \label{eq:tilde-C-final}
        \tilde{C}_T = \tilde{C} =  \{E(P_{i_\ell} \cup P_{m+1}^{(\ell)}): \ell \in [\omega(e_{\bullet})]\} \cup \{\cyc((P_a \cup P_b)_{\tau_{ab}}): a,b \in \tau\}.
    \end{align}
    This proves \Cref{lem:disj-cycles}(b). 
    \item Finally, we analyze the structure of the Euler decomposition $\calK$, which we had partitioned as $\calK = \calK_{\mathrm{cycle}} \sqcup \calK_{\mathrm{path}}$. Moreover, recall from \eqref{eq:residual} that the edges visited by the walks in $\calK_{\mathrm{path}}$ and the edges in $E_0(H)$ (which are not visited by any walk in $\calK$) were contained in the residual edge set $\tilde{R}_T$. However, \eqref{eq:residual-empty} shows that $\tilde{R}_T = \emptyset$, and so we conclude that $\calK_{\mathrm{path}} = \emptyset$ and $E_0(H) = \emptyset$, as claimed in \Cref{lem:disj-cycles}(c). 
    \item Finally, we characterize $\calK_{\mathrm{cycles}}$. Recall that a walk in $ \kappa \in \calK_{\mathrm{cycles}}$ was of the form $\kappa=\ind_{S_{\kappa}}$ for some cycle $S_{\kappa}$  in $H$. The cycles $\{S_{\kappa}: \kappa \in \calK_{\mathrm{cycles}}\}$ were of length $\geq 3$ and ``nearly'' edge disjoint in the sense that two distinct cycles could only overlap on $P_{m+1}$, the path of length-$1$ connecting the two roots. By introducing duplicate copies of $P_{m+1}$, we had eliminated these overlaps, and additionally added the double edges (2-cycles) of $M_{\pi}$ to this collection to create the  collection of disjoint cycles $\tilde{C}$ in \eqref{eq:tilde-C}. Hence, we can recover $\calK_{\mathrm{cycle}} = \{\ind_{S_{\kappa}}: \kappa \in \calK_{\mathrm{cycle}}\}$ from the formula for $\tilde{C}$ obtained in \eqref{eq:tilde-C-final} by undoing the duplication step and removing cycles of length-$2$, which gives:
    \begin{align*}
        \calK_{\mathrm{cycles}} = \{\ind_C: C \in \cyc((P_a \cup P_b)_{\tau_{ab}}), |C| \geq 3,  \{a,b\} \in \tau\} \cup \{\ind_{E(P_a) \cup \{e_{\bullet}\}}: a \in S^c\},
    \end{align*}
    as claimed in \Cref{lem:disj-cycles}(d).
\end{enumerate}
This completes the proof of \Cref{lem:disj-cycles}. 
\section{Miscellaneous Results}

\subsection{Random Matrix Theory}
\subsubsection{Proof of \Cref{fact:RMT}}
\begin{proof} We provide references for each claim below.
\begin{enumerate}[(a)]
    \item  This claim is a special case of \citep[Theorem 5.1.2]{anderson2010introduction}. 
    \item This claim follows from \citep[Theorem 5.1.2 and Definition 5.3.20]{anderson2010introduction}.  
    \item This claim is an immediate consequence of combining \citep[Theorem 5.1.2]{anderson2010introduction} with \citep[Proposition 9.1]{fevrier2024free}. 
    \item \begin{enumerate}[(i)] \item The formula for $\E[\rs\mid\rt]$ in terms of the Hilbert transform is provided in \citep[Example 6.7]{fevrier2024free}. The continuity of the Hilbert transform of $\mu_{\rho} \boxplus \SC{\sigma}$ was proved in \citep[Corollaries 1 and 2]{biane1997free}.
    \item Suppose that $\rho_\pol \rightarrow \rho \in \R$ and $\sigma_\pol \rightarrow \sigma \in (0,\infty)$ as $\pol \rightarrow \infty$. We focus on showing that $\ov{\rho_\pol}{\sigma_\pol} \rightarrow \ov{\rho}{\sigma}$ in moments. This gives $\mu_{\rho_n} \boxplus \SC{\sigma_n} \rightarrow \mu_{\rho} \boxplus \SC{\sigma}$ as an immediate corollary since $\mu_{\rho_n} \boxplus \SC{\sigma_n}, \mu_{\rho} \boxplus \SC{\sigma}$ are marginal distributions of the overlap measures $\ov{\rho_\pol}{\sigma_\pol}, \ov{\rho}{\sigma}$. 

    In fact, it suffices to show that $\ov{\rho_\pol}{\sigma_\pol} \rightarrow \ov{\rho}{\sigma}$ weakly, since these measures are supported on a compact set. To show weak convergence, it is sufficient to check that for two bounded Lipschitz functions $h_1, h_2: \R \to \R$, we have \citep[Cor. 1.4.5]{wellner2013weak}:
    \begin{align*}
        \lim_{\pol \rightarrow \infty} \int_{\R^2} h_1(s) h_2(t) \diff \ov{\rho_\pol}{\sigma_\pol}(s,t) = \int_{\R^2} h_1(s) h_2(t) \diff \ov{\rho}{\sigma}(s,t). 
    \end{align*}
    From item (c), we know that $\ov{\rho_\pol}{\sigma_\pol}$ and $\ov{\rho}{\sigma}$ are limiting overlap measures for $(\rX, \rho_\pol \rX + \sigma_\pol \rZ)$ and $(\rX, \rho \rX + \rZ)$ and so showing the above is equivalent to proving:
    \begin{align} \label{eq:weak-conv-rho-n}
        \lim_{\pol \rightarrow \infty} \lim_{\dim \rightarrow \infty}  \frac{\E\ip{h_1(\rX)}{h_2(\rho_\pol \rX + \sigma_\pol \rZ)}}{\dim}  & =  \lim_{\dim \rightarrow \infty}  \frac{\E\ip{h_1(\rX)}{h_2(\rho \rX + \sigma \rZ)}}{\dim}.
    \end{align}
    To prove this, we show that the discrepancy between the LHS and RHS vanishes as $\dim, \pol \rightarrow \infty$:
    \begin{align} \label{eq:n-mom-conv}
       \lim_{\pol \rightarrow \infty} \limsup_{\dim \rightarrow \infty} \frac{ \E |\ip{h_1(\rX)}{h_2(\rho_\pol \rX + \sigma_\pol \rZ) - h_2(\rho \rX + \sigma \rZ)}|}{\dim} \cdot & = 0.
    \end{align}
    Indeed, if we define $B \bydef \max_{s \in \R}|h_1(s)|$ and $L$ to denote the Lipschitz constant of $h_2$, we have:
    \begin{align*}
        &\frac{ \E |\ip{h_1(\rX)}{h_2(\rho_\pol \rX + \sigma_\pol \rZ) - h_2(\rho \rX + \sigma \rZ)}|}{\dim}  \\ & \leq \left(\frac{\E \|h_1(\rX)\|_{\fr}^2 }{\dim} \right)^{\frac{1}{2}} \cdot \left( \frac{\E \|h_2(\rho_\pol \rX + \sigma_\pol \rZ) - h_2(\rho \rX + \sigma \rZ) \|_{\fr}^2}{\dim}\right)^{\frac{1}{2}} \qquad \text{[by Cauchy-Schwarz ineq.]} \\
        &  \explain{(a)}{\leq} BL \cdot \left(\frac{\E\|(\rho_\pol - \rho) \rX + (\sigma_\pol - \sigma)\rZ \|_{\fr}^2}{\dim} \right)^{\frac{1}{2}} \leq BL \cdot \left( 2(\rho_\pol - \rho)^2 \cdot \frac{\E \|\rX\|_{\fr}^2}{\dim} + 2(\sigma_\pol - \sigma)^2 \cdot \frac{\E \|\rZ\|^2_{\fr}}{\dim} \right)^{\frac{1}{2}} \\
        & \stackrel{\dim \rightarrow \infty}{\longrightarrow} BL \cdot (2(\rho_\pol - \rho)^2+ 2(\sigma_\pol - \sigma)^2)^{\frac{1}{2}} \stackrel{\pol \rightarrow \infty}{\longrightarrow} 0, 
    \end{align*}
    which proves the desired claim from \eqref{eq:n-mom-conv}. In the above display, the step marked (a) used the following perturbation bound for two symmetric matrices $\mM,\hat{\mM}$ with eigen-decompositions $\mM = \sum_i \lambda_i u_i u_i^\top$ and $\hat{\mM} = \sum_i \hat{\lambda}_i \hat{u}_i \hat{u}_i^\top$:
    \begin{align*}
        \|h_2(M_1) - h_2(M_2)\|_{\fr}^2 & \explain{Lem. \ref{lem:overlap-measure-prop}}{=} \sum_{i,j} (h(\lambda_i) - h(\hat{\lambda}_j))^2 \cdot \ip{u_i}{\hat{u}_j}^2 \\ &\leq L^2 \sum_{i,j} (\lambda_i - \hat{\lambda}_j)^2 \cdot \ip{u_i}{\hat{u}_j}^2 \explain{Lem. \ref{lem:overlap-measure-prop}}{=} L^2 \|\mM - \hat{\mM}\|_{\fr}^2.
    \end{align*}
    \end{enumerate}
\end{enumerate}
This concludes the proof of \Cref{fact:RMT}. 
\end{proof}
\subsubsection{Proof of \Cref{claim:local-law}} \label{sec:local-law} Recall that for a normalized rotationally invariant matrix $\rW$ and an independent $\GOE{\dim}$ matrix $\rZ,$ our goal is to show that:
\begin{align*}
     \E\left[  \frac{1}{\dim} \sum_{i=1}^\dim \rM[i,i]^2 \right] =  \left(\frac{\E \Tr[\rM]}{\dim}\right)^2 + o(1) \quad \text{ where } \quad \rM \bydef (\rho \rW + \sigma \rZ)^m
\end{align*}
for any $\rho,\sigma \in \R$ and any $m \in \N$. We can compute the expectation on the LHS by exploiting that $\rM$ is a rotationally invariant matrix in the sense that $\rM \explain{d}{=} \mO \rM \mO^\top$ for any orthogonal matrix $\mO$. It is well-known that such rotationally invariant matrices have the property that $\rM \explain{d}{=} \rU \diag(\lambda_{1:\dim}(\rM)) \rU^\top$, where $\rU \sim \unif{\O(\dim)}$ is a uniformly random orthogonal matrix sampled independently of $\rM$ and $\lambda_{1:\dim}(\rM)$ denote the eigenvalues of $\rM$ (see e.g., \citep[Example 7.16]{eaton2007multivariate}). We  use this distributionally equivalent representation of $\rM$ to compute the expectation on the RHS:
\begin{align*}
    \E\left[  \frac{1}{\dim} \sum_{i=1}^\dim \rM[i,i]^2 \right]  \explain{(a)}{=} \E \rM[1,1]^2 &\explain{(b)}{=} \E \left(\sum_{i=1}^\dim \rU[1,i]^2 \cdot  \lambda_i(\rM) \right)^2,
\end{align*}
where in step (a) we observed that the diagonal entries of $\rM$ are exchangeable and in step (b) we used the fact that $\rM \explain{d}{=} \rU \diag(\lambda_{1:\dim}(\rM)) \rU^\top$ mentioned previously.  Expanding the square on the RHS, we have:
\begin{align*}
     \E\left[  \frac{1}{\dim} \sum_{i=1}^\dim \rM[i,i]^2 \right]  &=  \sum_{i,j=1}^\dim \E[\lambda_i(\rM) \lambda_j(\rM)] \cdot \E\rU[1,i]^2 \rU[1,j]^2 \explain{(c)}{=}   \frac{\E \Tr^2[\rM]}{\dim(\dim+1)} + \underbrace{\frac{2 \E \Tr[\rM^2]}{\dim(\dim+1)}}_{(i)} \\
     & \explain{(d)}{=}   \E\left[ \left( \frac{\Tr\rM}{\dim} \right)^2 \right] + o(1)  = \left(\frac{\E \Tr\rM}{\dim}\right)^2 + \Var\left[ \frac{\Tr\rM}{\dim} \right] \explain{(e)}{=} \left(\frac{\E \Tr[\rM]}{\dim}\right)^2 + o(1). 
\end{align*}
In step (c) of the above display, we used the fact that $\E \rU[1,i]^2 \rU[1,j]^2 = \tfrac{1 + 2 \ind_{i=j}}{\dim(\dim+1)}$ (see e.g., \citep[Lem. 2.22]{meckes2019random}). In Step (d), we used \Cref{fact:RMT}(b) to deduce that $\tfrac{\E \Tr[\rM^2]}{\dim}$ converges to a finite limit as $\dim \rightarrow \infty$, so the term (i) in the above display is $o(1)$. Finally, in step (e), we used a standard concentration estimate \citep[Lem. 5.4.9]{anderson2010introduction} for the trace of a matrix polynomial in $(\rW,\rZ)$ which guarantees $\Var[\tfrac{\Tr\rM}{\dim}]$ is $o(1)$. This proves \Cref{claim:concentration}. 

\subsubsection{Proof of \Cref{lem:pert-star-dist}} \label{sec:pert-star-dist-proof}
\begin{proof}[Proof of \Cref{lem:pert-star-dist}.] Recall that our goal is to show that $(\rA_1 + \rE_1, \dotsc, \rA_k + \rE_k) \stareq (\rA_1, \dotsc, \rA_k)$, which requires us to prove:
\begin{subequations} \label{eq:per-star-toshow}
\begin{align} 
    \lm \E\grTr{G,\omega}{\rA_1+\rE_1, \dotsc, \rA_k+\rE_k}&=\lm \E \grTr{G,\omega}{\rA_1, \dotsc, \rA_k}, \\
     \plim_{\dim \rightarrow \infty} \grTr{G,\omega}{\rA_1+\rE_1, \dotsc, \rA_k+\rE_k}&=\plim_{\dim \rightarrow \infty}  \grTr{G,\omega}{\rA_1, \dotsc, \rA_k},
\end{align}
\end{subequations}
where the limits on the RHS are guaranteed to exist since $(\rA_1, \dotsc, \rA_k)$ has a limiting $\star$-distribution. To simplify the LHS, note that we can express $\grTr{G,\omega}{\rA_1+\rE_1, \dotsc, \rA_k+\rE_k}$ in terms of scalar graph polynomials in the matrices  $(\rA_1, \dotsc, \rA_k, \rE_1, \dotsc, \rE_k)$ as follows:
\begin{align}\label{eq:term-error}
    \grTr{G,\omega}{\rA_1+\rE_1, \dotsc, \rA_k+\rE_k}=\grTr{G,\omega}{\rA_1, \rA_2, \dotsc, \rA_k} + \underbrace{\sum_{\kappa\in \calK} {\grTr{G,\kappa}{\rA_1,\dotsc, \rA_k,\rE_1,\dotsc,\rE_k}}}_{\text{error terms}},
\end{align}
where: $\calK\bydef \{\kappa:E(G)\rightarrow[2k]:\kappa(e)\in \{\omega(e),\omega(e)+k\}\;\forall e\in E(G)\quad\text{and}\quad\exists\; e\in E(G)\text{ s.t. }\kappa(e)\neq \omega(e)\}$. Now, the claims in \eqref{eq:per-star-toshow} are immediate if we can show that each error term in the above display vanishes in the sense that:
\begin{align*}
    \lim_{\dim \rightarrow \infty} \E |\grTr{G,\kappa}{\rA_1,\dotsc, \rA_k,\rE_1,\dotsc,\rE_k}| & = 0 \quad \forall \; \kappa \in \calK.
\end{align*}
This is a simple consequence of a well-known bound on scalar graph polynomials, due to \citet{mingo2012sharp}, stated in the  following fact.
\begin{fact}[{\citet[Theorem 6]{mingo2012sharp}}]\label{fact:graph-poly-ub} For any collection of $\dim \times \dim$ random matrices $(\rB_1,\rB_2,\dotsc,\rB_k)$, any even graph $G$ and any indexing function $\omega:E(G) \to [k]$, we have\footnote{This result is a minor variant of \citet{mingo2012sharp}'s result, but is readily derived from their result. Specifically, \citep[Thm. 6]{mingo2012sharp} provides a bound on the ``non-injective'' scalar graph polynomials, where one sums over all labeling functions $\phi: V(G) \to [\dim]$, rather than only the injective ones. However, scalar graph polynomials can be expressed as a linear combination of the ``non-injective'' scalar graph polynomials (see, e.g., \citep[Lem. 2.6]{male2020traffic}). Moreover, the bound in \citep[Thm. 6]{mingo2012sharp} applies to general graphs (not just even graphs) and requires one to normalize scalar graph polynomials by a different graph parameter, denoted as $\mathfrak{r}(G)$ in \citep{mingo2012sharp}, rather than $\cc(G)$ (as done in this paper). However, for even graphs (which have no cut-edges), $\mathfrak{r}(G) =\cc(G)$. }:
    \begin{align*}
        \E|\grTr{G,\omega}{\rB_1,\rB_2,\dotsc,\rB_k}|&\leq C \cdot \left(\prod_{e\in E(G)}\E\bigg[\|\rB_{\omega(e)}\|^{|E(G)|}\bigg]\right)^{\frac{1}{|E(G)|}}
    \end{align*}
for some constant  $C$, which does not depend on $\dim$.
\end{fact}
Applying \Cref{fact:graph-poly-ub}, we can bound the $L_1$ norm of each error term in \eqref{eq:term-error} by:
\begin{align}
    \E|\grTr{G,\kappa}{\rA_{1:k},\rE_{1:k}}|&\leq C\cdot \Bigg(\prod_{\substack{e\in E(G) \\ \kappa(e) = \omega(e)}}\left(\E\left[\|\rA_{\omega(e)}\|^{|E(G)|}\right]\right)^{\frac{1}{|E(G)|}} \Bigg) \cdot \Bigg( \prod_{\substack{e\in E(G)\\ \kappa(e) \neq \omega(e)}}\left(\E\left[\|\rE_{\omega(e)}\|^{|E(G)|}\right]\right)^{\frac{1}{|E(G)|}}\Bigg) \nonumber \\
    & \explain{}{\longrightarrow} 0 \text{ as } \dim \rightarrow \infty,
\end{align}
where in last step, we used the assumptions $\max_{i \in [k]}\E\|\rA_i\|^q \lesssim 1$ and $\max_{i \in [k]} \E\|\rE_i\|^q \rightarrow 0$ for any $q \in \N$ and recalled that $\kappa$ is guaranteed to disagree with $\omega$ on at least one edge. This proves \Cref{lem:pert-star-dist}. 
\end{proof}

\subsubsection{Proof of \Cref{claim:concentration}} \label{sec:concentration-proof}
\begin{proof}[Proof of \Cref{claim:concentration}] Fix any $q\in\N$. We prove the claim in several steps.
\paragraph{Step 1: Bounding $\E \|\rW - H_1 \bullet(\rW)\|^q$.} We first prove the estimate on $\rE_1 \bydef \rW - H_1 \bullet(\rW)$:
    \begin{subequations}\label{eq:error-W}
    \begin{align}\label{eq:W-diag-1}
        \E\|\rE_1\|^q\bydef \E\underset{j\in [\dim]}{\max}|\rW[j,j]|^q \explain{(a)}{\leq} \Big(\E\underset{j\in [\dim]}{\max}|\rW[j,j]|^{4 q}\Big)^{\frac{1}{4}}\leq \Big(\sum_{j=1}^{\dim}\E|\rW[j,j]|^{4q}\Big)^{\frac{1}{4}}\explain{(b)}{=}\dim^{\frac{1}{4}}(\E|\rW[1,1]|^{4 q})^{\frac{1}{4}},
    \end{align}
    where step (a) follows from Jensen's inequality and step (b) holds since permutation invariance of $\rW$ implies that the diagonal entries of $\rW$ are identically distributed. Next, letting $\rW=\begin{bmatrix}
        \ru_1\cdots \ru_\dim
    \end{bmatrix}^\top\mLambda\begin{bmatrix}
        \ru_1\cdots \ru_\dim
    \end{bmatrix}$ denote the eigendecomposition of $\rW$ and recalling that $\ru_1\explain{d}{=}\rg/\|\rg\|$ when $\rg\sim \gauss{0_{\dim}}{\mI_{\dim}},$ we bound the expectation $\E|\rW[1,1]|^{4 q}$ as:
    \begin{align}\label{eq:W-diag}
        \E|\rW[1,1]|^{4 q}=\E|\ru_1^\top\mLambda \ru_1|^{4q}=\E\frac{|\rg^\top \mLambda\rg|^{4q}}{\|\rg\|^{8q}}\explain{(a)}{=}\frac{\E[|\rg^\top \mLambda\rg|^{4q}]}{\E[\|\rg\|^{8q}]} \; \explain{Jensen's Ineq.}{\leq} \; \frac{\E[|\rg^\top \mLambda\rg|^{4q}]}{(\E[\|\rg\|^{2}])^{4q}},
    \end{align}
    where step (a) follows from the property  $\rg/\|\rg\|\indep \|\rg\|,$ which implies:
    \begin{align}
        \E[|\rg^\top \mLambda\rg|^{4q}]=\E\frac{|\rg^\top \mLambda\rg|^{4q}}{\|\rg\|^{8q}}\E[\|\rg\|^{8q}]\implies \E\frac{|\rg^\top \mLambda\rg|^{4q}}{\|\rg\|^{8q}}=\frac{\E[|\rg^\top \mLambda\rg|^{4q}]}{\E[\|\rg\|^{8q}]}.
    \end{align}
    We next further simplify the RHS of \eqref{eq:W-diag}. Since $\rg^\top\mSigma\rg$ is a sum of centered sub-exponential random variables, the subexponential Khintchine inequality (see \citep[Exercise 2.46]{Vershynin_2026}) immediately implies that $\E|\rg^\top \mLambda\rg|^{4 q}\lesssim (\sum_{i=1}^{\dim}\lambda_i^2)^{2q}\lesssim \dim^{2q},$ where the second inequality holds since $\rW$ is a normalized rotationally invariant matrix (\Cref{def:normalized-inv}), so its eigenvalues satisfy: $\frac{1}{\dim}\sum_{i=1}^{\dim}\lambda_i^2\lesssim 1$. Hence, we have:
    \begin{align}
        \E|\rW[1,1]|^{4 q}\explain{\eqref{eq:W-diag}}{=}\frac{\E[|\rg^\top \mLambda\rg|^{4q}]}{(\E[\|\rg\|^{2}])^{4q}}\lesssim \frac{\dim^{2q}}{(\E[\|\rg\|^{2}])^{4q}}=\frac{1}{\dim^{2q}}\implies \E\|\rE_1\|^q \explain{\eqref{eq:W-diag-1}}{\lesssim}\dim^{\frac{1}{4}}(\E|\rW[1,1]|^{4 q})^{\frac{1}{4}}\lesssim \frac{1}{\dim^{\frac{q}{2}-\frac{1}{4}}},
    \end{align}
    which immediately gives the claimed estimate $\lm\E\|\rE_1\|^q= \E\|\rW - H_1 \bullet(\rW)\|^q \rightarrow 0$.  
    \end{subequations}
     \paragraph{Step 2: Bounding $\E \|\rZ - H_1 \bullet(\rZ)\|^q$.} Next, we prove the claimed estimate on $\rE_2 \bydef \rZ - H_1 \bullet(\rZ)$. A computation analogous to \eqref{eq:W-diag-1} gives:
    \begin{align*}
        \E\|\rE_2\|^q\leq\Big(\sum_{j=1}^{\dim}\E|\rZ[j,j]|^{2q}\Big)^{\frac{1}{2}}\explain{(a)}{=} \dim^{\frac{1}{2}}(\E|\rZ[1,1]|^{2 q})^{\frac{1}{2}}\explain{(b)}{=}\frac{2^q}{\dim^{2q-\frac{1}{2}}}(\E_{\rz\sim \gauss{0}{1}}|\rz|^{2 q})^{\frac{1}{2}}\lesssim \frac{1}{\dim^{2q-\frac{1}{2}}},
    \end{align*}
    where (a) holds since the diagonal entries of $\rZ_2$ are identically distributed, and (b) follows from recalling that $\rZ[1,1]\sim \gauss{0}{2/\dim}.$ Hence, $\lm\E\|\rE_2\|^q= \lm \E\|\rZ - H_1 \bullet(\rZ)\|^q = 0$, as claimed.   
\paragraph{Step 3: Bounding $\E \|H_1 \bullet(\rW)\|_{\op}^q$ and $\E \|H_1 \bullet(\rZ)\|_{\op}^q$.} Finally we bound  $\E \|H_1 \bullet(\rW)\|_{\op}^q$ and $\E \|H_1 \bullet(\rZ)\|_{\op}^q$ using the triangle inequality and our previous estimates:
\begin{align*}
    \E[\|H_1\bullet(\rW)\|^q]& \; \explain{$\Delta$ Ineq.}{\lesssim} \; \E[(\|\rW\|+\|\rE_1\|)^q]\lesssim \E[\|\rW\|^q] + \E[\|\rE_1\|^q]\explain{(a)}{\lesssim} \E[\|\rW\|^q] \explain{(b)}{\lesssim} 1\\
    \E[\|H_1\bullet(\rZ)\|^q]&  \; \explain{$\Delta$ Ineq.}{\lesssim} \; \E[(\|\rZ\|+\|\rE_2\|)^q]\lesssim \E[\|\rZ\|^q] + \E[\|\rE_2\|^q] \explain{(a)}{\lesssim} \E[\|\rZ\|^q] \explain{(c)}{\lesssim} 1,
\end{align*}
where the steps marked (a) use our estimates on $\E\|\rE_1\|^q, \E \|\rE_2\|^q$ derived in Steps (1) and (2). In step (b), we used the fact that $\rW$ is a normalized rotationally invariant matrix (\Cref{def:normalized-inv}), which guarantees that $\|\rW\|_{\op} \leq C$ for some finite non-random constant $C$, for all sufficiently large $\dim$. In step (c), we used well-known moment bounds on the operator norm of a $\GOE{\dim}$ matrix $\rZ$ (see, e.g., \citep[Lemma 2.2]{bandeira2016sharp}). 
\end{proof}

\subsubsection{Proof of \Cref{lem:mixed-Hermite-monomial}} \label{sec:mixed-Hermite-monomial}
\begin{proof}[Proof of \Cref{lem:mixed-Hermite-monomial}.] Recall that we are given matrices $(\rW, \rG_1, \dotsc, \rG_k)$, which satisfy:
\begin{multline}\label{eq:iter3-assump}
    \lim_{\dim \rightarrow \infty} \E\left[\frac{1}{\dim(\dim-1)} \sum_{i \neq j} H_n(\sqrt{\dim} \rW[i,j]) \cdot \prod_{a = 1}^m \sqrt{\dim} \rG_{\ell_a}[i,j]  \right] \\
    = \sqrt{n!} \cdot \lim_{\dim \rightarrow \infty} \sum_{\substack{S \subset [m] \\ |S| = m-n}} \sum_{\tau \in \calP_2(S)} \Bigg( \prod_{\{a,b\} \in \tau} \frac{\E\ip{\rG_{\ell_a}}{\rG_{\ell_b}}}{\dim} \Bigg) \cdot \Bigg( \prod_{a \in S^c} \frac{\E\ip{\rG_{\ell_a}}{\rW}}{\dim} \Bigg)
\end{multline}
for any $m,n \in \N_0$ and $\ell_{1:m}\in [k]$. Our goal is to show that $(\rW_1, \rG_1, \dotsc, \rG_k) \momc (\rw, \rg_1, \dotsc, \rg_k)$, where $(\rw, \rg_1, \dotsc, \rg_k)$ is a collection of centered Gaussian random variables with covariances:
\begin{align}\label{eq:iter-3-identities}
    \E\rw^2 = 1, \quad \E[\rg_i \rw] = \lim_{\dim \rightarrow \infty} \frac{\E\ip{\rG_i}{\rW}}{\dim}, \quad \E[\rg_i \rg_j] =  \lim_{\dim \rightarrow \infty} \frac{\E\ip{\rG_i}{\rG_j}}{\dim} \quad \forall \; i,j \in [k].
\end{align}
To prove this, we need to show that for any polynomial test function $h:\R^{k+1} \to \R$, we have: \looseness=-1
\begin{align}\label{thm:iter3-toshow}
    \lim_{\dim \rightarrow \infty} \E \left[ \frac{1}{\dim(\dim-1)} \sum_{i \neq j} h(\sqrt{\dim} \rW[i,j], \rG_1[i,j]\dotsc, \sqrt{\dim} \rG_k[i,j]) \right] & = \E h(\rw_1, \rg_1,\dotsc, \rg_k).
\end{align}
In fact, it suffices to check this for test functions of the form $h:\R^{k+1}\rightarrow\R$:
\begin{align*}
    h(w,g_{1:k})=H_n(w)\prod_{a=1}^m g_{\ell_a}\quad\text{for some}\quad m,n\in\N_0,\;\ell_{1:m}\in [k],
\end{align*}
since functions of such forms form a basis for the set of polynomials on $\R^{k+1}$. For a test function of this form, \eqref{thm:iter3-toshow} boils down to verifying:
\begin{multline}\label{eq:iter3-final-goal}
    \lim_{\dim \rightarrow \infty} \E\left[\frac{1}{\dim(\dim-1)} \sum_{i \neq j} H_n(\sqrt{\dim} \rW[i,j]) \cdot \prod_{a = 1}^m \sqrt{\dim} \rG_{\ell_a}[i,j]  \right] \\
    = \sqrt{n!}\cdot\sum_{\substack{S\subset [m]\\ |S|=m-n}} \sum_{\tau\in \calP_2(S)}\Big(\prod_{\{a,b\}\in \tau}\E[\rg_{\ell_a}\rg_{\ell_b}]\Big)\cdot \Big(\prod_{a\in S^c} \E[\rg_{\ell_a}\rw]\Big).
\end{multline} Thanks to \eqref{eq:iter3-assump} and \eqref{eq:iter-3-identities}, this is equivalent to showing the following identity for Gaussian random variables $(\rw,\rg_1, \dotsc, \rg_k)$:
\begin{align*}
    \E\left[H_n(\rw)\prod_{a=1}^m \rg_{\ell_a}\right] = \sqrt{n!}\cdot\sum_{\substack{S\subset [m]\\ |S|=m-n}} \sum_{\tau\in \calP_2(S)}\Big(\prod_{\{a,b\}\in \tau}\E[\rg_{\ell_a}\rg_{\ell_b}]\Big)\cdot \Big(\prod_{a\in S^c} \E[\rg_{\ell_a}]\Big).
\end{align*}
The remainder of the proof proves this identity. We begin by expressing $H_n$ using the generating function of Hermite polynomials (see \Cref{fact:gf-hermite}):
\begin{align}
    \E \left[H_n(\rw)\prod_{a=1}^m \rg_{\ell_a}\right]
    &=\frac{1}{\sqrt{n!}}\cdot \E \left[\partial_{c}^n e^{c\rw - \frac{c^2}{2}} \big|_{c = 0}\prod_{a=1}^m \rg_{\ell_a}\right]\notag\\
    &=\frac{1}{\sqrt{n!}}\cdot \E \left[\partial_{c}^n e^{c\rw - \frac{c^2}{2}} \big|_{c = 0}\prod_{a=1}^m \partial_{t_a} e^{t_a\rg_{\ell_a}}\big|_{t_a= 0}\right]\notag\\
    &=\frac{1}{\sqrt{n!}}\cdot\partial_{c}^n \partial_{t_1}\partial_{t_2}\cdots \partial_{t_m}\E \left[e^{c\rw - \frac{c^2}{2}+\sum_{a=1}^m t_a\rg_{\ell_a}} \right]\big|_{c=0,t_{1:m}= 0}\notag\\
    &=\frac{1}{\sqrt{n!}}\cdot \partial_{c}^n \partial_{t_1}\partial_{t_2}\cdots \partial_{t_m} e^{\langle t,\vv \rangle c} \cdot e^{\frac{1}{2}t^\top\mSigma t}\big|_{c=0,t_{1:m}= 0}\label{eq:iter-3-mgf},
\end{align}
where in the last step, we used the MGF formula for Gaussian random variables and defined:
\begin{align}\label{eq:tvSigma}
    t\bydef (t_1,t_2,\dotsc,t_m)^\top,\quad \vv\bydef (\E[\rg_{\ell_1}\rw],\E[\rg_{\ell_2}\rw],\dotsc,\E[\rg_{\ell_m}\rw])^\top,\quad\mSigma\bydef [\E[\rg_{\ell_a}\rg_{\ell_b}]]_{a,b\in [m]}.
\end{align}
We further simplify the RHS above by observing that $\partial_{c}^n e^{\langle t,\vv \rangle c} = \ip{t}{v}^n e^{\langle t,\vv \rangle c}$ to obtain:
\begin{align*}
   \E \left[H_n(\rw)\prod_{a=1}^m \rg_{\ell_a}\right]&\explain{\eqref{eq:iter-3-mgf}}{=} 
     \frac{1}{\sqrt{n!}}\cdot \partial_{t_1}\partial_{t_2}\cdots \partial_{t_m} e^{\langle t,\vv \rangle c} \cdot \langle t,\vv \rangle^n\cdot e^{\frac{1}{2}t^\top\mSigma t}\big|_{c=0,t_{1:m}= 0}.
\end{align*}
Next, we use the product rule to further simplify this formula:
\begin{align} \label{eq:hermite-plugin-here}
     \E \left[H_n(\rw)\prod_{a=1}^m \rg_{\ell_a}\right]& = \frac{1}{\sqrt{n!}} \sum_{\substack{Q,R,S\\ Q\sqcup R\sqcup S=[m]}} \Big(\partial_{t_{Q}} e^{\langle t,\vv \rangle c}\Big)\cdot\Big(\partial_{t_{R}} \langle t,\vv \rangle^n\Big)\cdot \Big(\partial_{t_{S}}  e^{\frac{1}{2}t^\top\mSigma t}\Big)\Big|_{c=0,t_{1:m}= 0},
\end{align}
where the sum ranges over all partitions of $[m]$ into 3 disjoint subsets $Q,R,S$ and for a function $f$ on $\R^m$ and an index set $I\subset [m],$ we define $\partial_{t_I} f(t)\bydef(\prod_{a\in I}\partial_{t_{a}}) f(t)$.  Next, we observe that all the mixed partial derivatives appearing in the above formula can be computed readily:
\begin{align*}
    \partial_{t_{Q}} e^{\langle t,\vv \rangle c}\Big|_{c=0,t_{1:m}= 0}=\ind_{Q=\emptyset}, \quad  
    \partial_{t_{R}} \langle t,\vv \rangle^n\Big|_{t_{1:m}= 0}&=  n! \cdot \left(\prod_{a\in R} v_{a} \right) \cdot \ind_{{|R|=n}} \explain{\eqref{eq:tvSigma}}{=} n! \cdot \left(\prod_{a\in R} \E[\rg_{\ell_a}\rw] \right) \cdot \ind_{|R|=n},\\
    \partial_{t_{S}}  e^{\frac{1}{2}t^\top\mSigma t}\Big|_{t_{1:m}= 0}&=\E\Big[\prod_{a\in S} \rg_{\ell_a}\Big].
\end{align*}
To obtain the last identity, we used the relationship between the derivatives of the Gaussian MGF at $0$ and the moments of the Gaussian random variables. Substituting these derivative formulas into \eqref{eq:hermite-plugin-here}, we obtain:
\begin{align*}
    \E \left[H_n(\rw)\prod_{a=1}^m \rg_{\ell_a}\right]&= \sqrt{n!} \sum_{\substack{S\subset [m]\\ |S|=m-n}} \E\Bigg[\prod_{a\in S} \rg_{\ell_a}\Bigg]\prod_{a\in S^c} \E[\rg_{\ell_a}\rw]\\
    &= \sqrt{n!}\cdot\sum_{\substack{S\subset [m]\\ |S|=m-n}} \sum_{\tau\in \calP_2(S)}\Big(\prod_{\{a,b\}\in \tau}\E[\rg_{\ell_a}\rg_{\ell_b}]\Big)\cdot \prod_{a\in S^c} \E[\rg_{\ell_a}\rw]\notag,
\end{align*}
where the last step holds by the standard Wick's or Isserlis' formula for the moments of a collection of Gaussian random variables, recalled in the fact below. 
\begin{fact}[{Isserlis' Theorem \citep[Equation (6)]{isserlis1918formula}}]\label{fact:Isserlis} Let $(\rg_1,\rg_2,\dotsc,\rg_k)^\top$ be a Gaussian random vector satisfying $\E[\rg_i]=0$ for each $i\in [k].$ Then, for any $S\subset [k]$ and $\ell_{1:m}\in S,$
\begin{align*}
    \E\Big[\prod_{a\in S}\rg_{\ell_a}\Big] = \sum_{\tau \in \calP_2(S)}\prod_{\{a,b\}\in \tau}\E[\rg_{\ell_a}\rg_{\ell_b}].
\end{align*}
\end{fact}
This concludes the proof of \Cref{lem:mixed-Hermite-monomial}.
\end{proof}
\subsection{Asymptotics}

\subsubsection{Proof of \Cref{fact:W2}} \label{appendix:W2-proof}
\begin{proof} If $\rchi_\dim \wc \chi$, it is easy to check that the conditions stated in items (a) and (b) in \Cref{fact:W2} hold. We focus on proving the converse, namely that if:
\begin{subequations} \label{eq:w2-prod-h}
\begin{align}
    \int_{\R^k} h_1(x_1) h_2(x_2) \dotsb h_k(x_k) \diff \rchi_\dim(x_1, \dotsc, x_k) &\pc \int_{\R^k} h_1(x_1) h_2(x_2) \dotsb h_k(x_k) \diff \chi(x_1, \dotsc, x_k), \label{eq:w2-prod-h1} \\
     \int_{\R^k} \|x\|^2 \diff \rchi_\dim(x) &\pc \int_{\R^k} \|x\|^2 \diff \chi(x) \label{eq:w2-prod-h2}
\end{align}
\end{subequations}
 for any compactly supported Lipschitz functions $h_1, \dotsc, h_k: \R \to \R$, then $\rchi_\dim \pc \chi.$   Towards this goal, we consider any continuous test function $H: \R^k \to \R$  with quadratic growth, and our goal is to show that:
\begin{align} \label{eq:W2-product}
    \int_{\R^k} H(x) \diff \rchi_\dim(x) - \int_{\R^k} H(x) \diff \chi(x) &\pc 0.
\end{align}
To show this, we will approximate $H$ by a sequence of polynomial functions $\{H_n:n \in \N\}$ on compact sets of increasing size. To construct this approximation, for each $n \in \N$, we let $\phi_n:\R \to [0,1]$ denote a smooth approximation to the indicator function of the interval $[-n,n]$ which satisfies:
\begin{align*}
    \phi_n(x) & = 1 \; \forall \; x \in [-n,n], \quad \phi_n(x) = 0 \; \forall \; x \; \notin \; [-2n,2n].
\end{align*}
Moreover, for each $n \in \N$, let $H_n$ be a polynomial approximation for $H$ with the property that:
\begin{align} \label{eq:approx-guarantee-H_n}
    \sup_{x \in [-2n,2n]^k} |H(x) - H_n(x)| & \leq \frac{1}{\pol}.
\end{align}
The existence of such an approximation is guaranteed by the Stone-Weierstrass theorem. Now, we can decompose the test function $H$ as:
\begin{align} \label{eq:capPhi}
    H & = H_n \Phi_n + (H-H_n)\Phi_n + H (1-\Phi_n) \quad \text{ where } \Phi_n(x_1, \dotsc, x_k) \bydef \prod_{i=1}^k \phi_n(x_i).
\end{align}
Plugging this decomposition into \eqref{eq:W2-product} gives the following bound for the left-hand side of \eqref{eq:W2-product}:
\begin{align*}
   &\left| \int_{\R^k} H(x) \diff \rchi_\dim(x) - \int_{\R^k} H(x) \diff \chi(x) \right|   \\
   & \explain{(a)}{\leq} |T_1| + \int_{\R^k} |H-H_n| \Phi_n \diff \rchi_\dim +  \int_{\R^k} |H-H_n| \Phi_n \diff \chi + \int_{\R^k} |H(1-\Phi_n)| \diff \chi + \int_{\R^k} |H(1-\Phi_n)| \diff \rchi_\dim \\
   & \explain{\eqref{eq:approx-guarantee-H_n}}{\leq} |T_1| + \tfrac{2}{n} + \int_{\R^k} |H(1-\Phi_n)| \diff \chi + \int_{\R^k} |H(1-\Phi_n)| \diff \rchi_\dim \\
   & \explain{(b)}{\leq} |T_1| + \tfrac{2}{n} + C \underbrace{\int_{\R^k} (1+\|x\|^2) (1 - \Phi_n(x)) \diff \chi(x)}_{(T_2)} + C\underbrace{\int_{\R^k} (1+\|x\|^2) (1 - \Phi_n(x)) \diff \rchi_\dim(x)}_{(T_3)},
\end{align*}
where in step (a), we defined the terms $T_1$ as:
\begin{align*}
     T_1 &\bydef \int_{\R^k} H_n(x) \Phi_n(x) \diff \rchi_\dim(x) - \int_{\R^k} H_n(x) \Phi_n(x) \diff \chi(x),
\end{align*}
and in step (b) we recalled that since the test function $H$ is assumed to have quadratic growth: $|H(x)| \leq C (1+\|x\|^2)$ for a suitably large constant $C$. Hence proving \eqref{eq:W2-product} boils down to showing that the terms $T_1, T_2, T_3$ satisfy:
\begin{align*}
  \lim_{n \rightarrow \infty}  \plim_{\dim \rightarrow \infty} T_i & = 0 \quad \forall \; i \in \{1,2,3\}.
\end{align*}
We analyze the terms one by one below.
\begin{description}
    \item[Term $T_1$. ] Observe that the test function $x \mapsto H_n(x) \Phi_n(x)$ can be written as a linear combination of compactly supported product functions of the form $h_1(x_1)h_2(x_2) \dotsb h_k(x_k)$ by expressing the polynomial $H_n$ as a linear combination of monomials, which are product functions. Hence, $\plim_{\dim \rightarrow \infty} T_1 = 0$ by the hypothesis in \eqref{eq:w2-prod-h1}.  
     \item[Term $T_2$. ] The term $T_2$ is non-random and does not depend on $\dim$. Since $\Phi_n(x) \rightarrow 1$ pointwise as $n \rightarrow \infty$ and $\int_{\R^k} \|x\|^2 \diff \chi(x) < \infty$, $T_2 \rightarrow 0$ as $n \rightarrow \infty$ by the dominated convergence theorem.  
     \item[Term $T_3$.] For the term $T_3$, we have:
     \begin{align*}
         \plim_{\dim \rightarrow \infty} T_3 & =  1 + \plim_{\dim \rightarrow \infty}  \left(  \int_{\R^k} (\|x\|^2  - \Phi_n(x) - \|x\|^2 \Phi_n(x)) \diff \rchi_\dim(x)  \right)\\ & \explain{(a)}{=} 1 +  \left(  \int_{\R^k} (\|x\|^2  - \Phi_n(x) - \|x\|^2 \Phi_n(x)) \diff \chi(x)  \right) \\
         & = \int_{\R^k} (1+\|x\|^2)(1-\Phi_n(x)) \diff \chi(x) \explain{(b)}{=} T_2.
     \end{align*}
     In the above display, step (a) follows from observing that the functions $x \mapsto \Phi_n(x)$ and $x \mapsto \|x\|^2 \Phi_n(x)$ can be expressed as a linear combination of compactly supported product functions and using the hypotheses in \eqref{eq:w2-prod-h}. In step (b), we recalled the definition of the term $T_2$. Since we already deduced that $\lim_{n \rightarrow \infty} T_2 = 0$, we conclude that $\lim_{n \rightarrow \infty} \plim_{\dim \rightarrow \infty} T_3 = 0$, as desired. 
\end{description} 
This concludes the proof of \Cref{fact:W2}. 
\end{proof}

\section{Implementation Details}\label{app:implementation}
The codes that are used to generate \Cref{fig:spectrum}, \Cref{fig:GaussEquiv}, \Cref{fig:debiased}, and \Cref{fig:ee} can be found on the GitHub page \verb|https://github.com/yjyun97/MD|.
\paragraph{Construction of Signal Matrix $\rX.$} \Cref{fig:spectrum}, \Cref{fig:GaussEquiv}, \Cref{fig:debiased}, and \Cref{fig:ee} (Settings 1 and 2) use a rotationally invariant signal matrix derived from the 1000 Genomes dataset, which can be obtained by following the tutorial of \citet{biostars}. The tutorial outputs a dataset that contains 466,457
single-nucleotide polymorphisms (SNPs) of $\dim=2504$ individuals, among which $p=309,650$ SNPs are biallelic
autosomal SNPs. We subset the 1000 Genomes dataset to these SNPs, and we denote this sub-dataset as the matrix $\mG\in \R^{\dim\times p}$ in the following discussion. We first computed a similarity matrix between the $\dim$ individuals using the formula of \citep[Supplementary Information Section 9.10]{10002015global}:
\begin{align*}
    \mS[i,j]\bydef\sum_{k=1}^{p}\frac{(\mG[i,k]-\bar{\mG}_k)(\mG[j,k]-\bar{\mG}_k)}{2 \bar{\mG}_k(1-\bar{\mG}_k)}\quad\forall \; i,j\in [\dim],\quad\text{where }\bar{\mG}_k\bydef \frac{1}{\dim}\sum_{\ell=1}^\dim \mG[\ell,k].
\end{align*}
As mentioned in \Cref{sec:AI}, we used AI tools to obtain the above similarity matrix $\mS$, since the entire 1000 Genomes dataset was too big for the authors' computers. We further preprocessed $\mS$ as follows:
\begin{itemize}
    \item \textit{Outlier removal, Centering, and Normalization.} To remove outliers, we zeroed out the top 10\% of the eigenvalues of $\mS$ with the largest absolute values, and then centered and normalized the resulting eigenvalues to obtain a diagonal matrix $\mL$ of eigenvalues which satisfies $\Tr[\mL] = 0$ and $\Tr[\mL^2] = \dim$.  
    \item \textit{Conjugation by Uniformly Random Orthogonal Matrix.} We construct the orthogonally invariant matrix signal matrix $\rX$ by setting $\rX\bydef\rO\mL \rO^\top,$ where $\rO\sim \unif{\O(\dim)}$.
\end{itemize}
The above preprocessing procedure ensures that $\rX$ satisfies \Cref{assump:signal}. Next, we provide more details regarding our implementation of the optimal denoisers used in \Cref{fig:ee}. 
\paragraph{Estimation of Optimal 2-step Estimator $\psi^\star.$} Recall from \eqref{eq:psi-explicit} that the optimal 2-step estimator takes the form:
\begin{align*}
    \psi^\star(\st) =\; \tfrac{1}{\rho} \cdot (\st - 2 \pi \sigma^2  \cdot \calH_{\mu_\rho \boxplus \SC{\sigma}}(\st) )\quad\forall\; t\in \R,\quad\text{where }\rho\bydef\rho(f_1^\star),\quad\sigma\bydef \sigma(f_1^\star).
\end{align*}
Note that to compute $\psi^\star,$ we need to compute the Hilbert transform $\calH_{\mu_\rho \boxplus \SC{\sigma}}$. We estimate it using a nonparametric procedure proposed by \citet{ledoit2020analytical}.  Since $\mu_\rho \boxplus \SC{\sigma}$ is the limiting empirical distribution of the eigenvalues of $\rF_1 \bydef f_1\bullet(\rY)$, their idea is to first construct a kernel density estimator for $\mu_\rho \boxplus \SC{\sigma}$ using  the eigenvalues of $\rF_1$: 
\begin{align*}
    \rvar{m}_\dim(x) \bydef \frac{1}{\dim b_{\dim}}\sum_{i=1}^{\dim}k\left(\frac{x-\lambda_i(\rF_1)}{b_{\dim}}\right)\quad\forall\; x\in \R,
\end{align*}
and then estimate the Hilbert transform $\calH_{\mu_\rho \boxplus \SC{\sigma}}$ using the plug-in estimator:
\begin{align*}
    \calH_{\mu_\rho \boxplus \SC{\sigma}}\approx \calH_{\rvar{m}_\dim}.
\end{align*}
We observed that for our problem, setting the bandwidth as $b_\dim=\dim^{-\frac{1}{3}}$ and using the quartic kernel $k(\cdot)$ (see \citep[Supplementary Material Section D.5.3.]{ledoit2020analytical} for the definition) works well. 

\paragraph{Computation of Optimal Estimators $f_1^\star,f_2^\star.$} In each of the 3 settings used in \Cref{fig:ee}, the optimal 1-step and 2-step estimators $f_1^\star,f_2^\star$ have closed-form formulas. The details of the formulas can be found in the codes.

\paragraph{Estimation of $\rho,\sigma$ and Theoretical Predictions.} To compute  $\rho \bydef \E[\rx f_1^\star(\ry)]$ and $\sigma^2 \bydef \E[f_1^\star(\ry)^2] - \rho^2,$ where $\rx \sim \gauss{0}{1}, \; \ry \mid \rx \sim \nu(\cdot \mid \rx)$, we generated 100,000 i.i.d. samples of $(\rx,\ry)$ and computed the expectations $\E[\rx f_1^\star(\ry)]$  and $\sigma^2 \bydef \E[f_1^\star(\ry)^2] - \rho^2$ using Monte Carlo approximation. For the theoretical estimation errors of the 1-step and 3-step estimators $f_1^\star,$ $f_2^\star$, we use Monte Carlo approximation based on 100,000 samples. We used a similar Monte Carlo approximation to compute all expectations involved in our theoretical predictions of the estimation errors. 
\end{document}